\documentclass[11pt]{amsart}
\usepackage{amssymb,amsmath,color}
\usepackage[margin=2.6cm]{geometry}
\usepackage[colorlinks=true,linkcolor=blue,citecolor=blue,urlcolor=blue,hypertexnames=false]{hyperref}

\newcommand{\redtext}[1]{{\color{red}#1}}
\newcommand{\oeis}[1]{\href{https://oeis.org/#1}{#1}}
\newcommand{\F}{\mathbb{F}}
\newcommand{\Z}{\mathbb{Z}}
\newcommand{\Q}{\mathbb{Q}}
\newcommand{\ev}{^{\mathrm{e}}}
\newcommand{\od}{^{\mathrm{o}}}
\newcommand{\Tr}{\operatorname{Tr}}
\newcommand{\cL}{\mathcal{L}}
\newcommand{\dg}[1]{^{\langle #1\rangle}}
\newcommand{\Res}{\operatorname{Res}}
\newcommand{\pa}[2]{\langle #1,#2\rangle}
\newcommand{\Lt}{L_\tau}
\newcommand{\lift}[1]{[#1]}
\newcommand{\etwo}{\mathrm{e}_2}
\newcommand{\adj}{\operatorname{adj}}
\newcommand{\Ev}{\mathcal{E}}
\newcommand{\T}{^{\mathsf T}}
\newcommand{\vv}{\nu_2}
\DeclareMathOperator{\val}{val}

\newtheorem{ITheorem}{Theorem}
\newtheorem{MTheorem}{Theorem}
\newtheorem{MTheoremSub}{Theorem}

\newtheorem{MTheoremSeven}{Theorem}

\newtheorem{Lemma}{Lemma}[section]
\newtheorem{Theorem}[Lemma]{Theorem}
\newtheorem{Proposition}[Lemma]{Proposition}
\newtheorem{Corollary}[Lemma]{Corollary}
\newtheorem{Conjecture}[Lemma]{Conjecture}
\theoremstyle{definition}
\newtheorem{Example}[Lemma]{Example}
\theoremstyle{remark}
\newtheorem{Remark}[Lemma]{Remark}
\numberwithin{equation}{section}

\newcommand{\startcase}[1]{\clearpage
  \setcounter{part}{\numexpr`#1-`A\relax}%
  \setcounter{section}{0}\setcounter{MTheorem}{0}%
  \renewcommand{\theMTheorem}{#1\arabic{MTheorem}}}
\makeatletter
\def\part{\@startsection{part}{0}%
  \z@{\linespacing\@plus\linespacing}{2\linespacing}%
  {\normalfont\Large\bfseries\centering}}
\makeatother

\begin{document}

\title[Nonvanishing of the Hankel determinants of Mahler products]{Nonvanishing of the Hankel determinants of Mahler products}
\author{Guo-Niu Han}
\address{I.R.M.A., UMR 7501, Universit\'e de Strasbourg et CNRS,
7 rue Ren\'e-Descartes, F-67084 Strasbourg, France}
\email{guoniu.han@unistra.fr}
\thanks{Draft, December 2026. The proofs have not yet been fully checked by the author; this will be done before the final version.}
\date{December 26, 2026}


\begin{abstract}
Let $b\ge2$ be an integer and let $\rho(x)$ be a polynomial with integer coefficients and constant term~$1$. The Mahler product
$G(x)=\prod_{k\ge0}\rho(x^{b^k})$ gives, for $b=2$, the generating functions of the Thue--Morse sequence and, up to a factor~$x$, of Stern's diatomic sequence. The
Hankel determinants of these two sequences are known to be nonzero, apart from a trivial zero for the second one. We study in a systematic way, for $b=2,3,5$ and for the three series $G$, $(G-1)/x$ and $xG$, the polynomials~$\rho$ for
which no Hankel determinant $H_n$ vanishes, and those for which exactly one vanishes. We prove the nonvanishing by means of explicit laws for a $p$-adic
valuation, most often of the form $\nu_p(H_n)=tn-h+\varepsilon(n)$ with $\varepsilon$ periodic. Each theorem applies to a whole class of polynomials, usually
defined by congruences on the coefficients. The proofs combine the reduction modulo~$p$, the Hankel continued fraction, the grafting technique, and the lifting method,
which determines the Hankel determinants modulo~$p^2$ at the indices where they vanish modulo~$p$. For $p=b=3$, and in part for $p=b=5$, the reduced series is quadratic, its continued fraction is periodic, and the law is decided by a
finite automaton; for $p=b=5$ the reduced series may also be of degree~$4$, and a finite transducer then produces its continued fraction. For some laws at a prime $p\ne b$, we guess a finite automaton which produces the coefficients of the continued fraction, and then prove by a finite computation that the
guess is correct. A computer search over about one million polynomials~$\rho$, for each base and each series, found $196596$ sequences of determinants which
seem to follow a law of this or of a similar type; our theorems settle $175585$ of them, and the others are left open. As an application, we obtain the nonvanishing of the Hankel determinants of several classical sequences, among them Gould's sequence.
\end{abstract}

\maketitle

\setcounter{tocdepth}{1}
\tableofcontents

\clearpage
\part*{Introduction}

\section{Mahler products and their Hankel determinants}\label{intro:mahler}

Let $b\ge2$ be an integer and let $\rho(x)=1+c_1x+\cdots+c_dx^d\in\Z[x]$ be a polynomial with constant term~$1$. The \emph{Mahler product} of~$\rho$ in base~$b$ is
the power series
\begin{equation}\label{intro:eq:G}
G(x)=\prod_{k\ge0}\rho\bigl(x^{b^k}\bigr)=\sum_{n\ge0}g_nx^n\in\Z[[x]].
\end{equation}
It is the unique power series with $G(0)=1$ which satisfies the functional equation
$$
G(x)=\rho(x)\,G(x^b);
$$
see~\cite{Mahler29} for the origin of such equations, and~\cite{Nish96} for the theory of Mahler functions. The sequence $(g_n)_{n\ge0}$ is $b$-regular in the sense of
Allouche and Shallit~\cite{AS92,AS03}, and several
classical sequences are of this form. For $b=2$ and $\rho=1-x$, $G$ is the generating function of the Thue--Morse sequence with values~$\pm1$. For $b=2$ and
$\rho=1+x+x^2$, we have $xG(x)=\sum_{n\ge0}s(n)x^n$, where $(s(n))_{n\ge0}=(0,1,1,2,1,3,2,3,1,4,\dots)$ is Stern's diatomic sequence~\cite{Stern1858,North10}.
More generally, for $\rho=1+x+\cdots+x^m$, the integer $g_n$ is the number of ways to write~$n$ as a sum of powers of~$b$, each power being used at most~$m$ times
(see~\cite{Rez90} for $b=2$, and~\cite{Carl64} for $b=m=2$). Among the many works on Stern's sequence, we mention those of Lehmer~\cite{Lehmer29}, and, for its generating function, the
transcendence~\cite{Coons10}, the algebraic independence with the generating function of the twisted Stern sequence~\cite{BV13} (see~\cite{Bac10} for the twist), and the related
continued fractions~\cite{Adam10}.

For a power series $F(x)=\sum_{n\ge0}f_nx^n$, the \emph{Hankel determinants} of~$F$ are
$$
H_n(F)=\det\bigl(f_{i+j}\bigr)_{0\le i,j\le n-1}\qquad(n\ge1),\qquad H_0(F)=1 .
$$
They are closely related to continued fractions: $F$ has an expansion as a Jacobi continued fraction if and only if $H_n(F)\ne0$ for every $n\ge1$, and the
Hankel determinants are then products of the coefficients of this continued fraction. This goes back to Heilermann~\cite{Heil46} and Stieltjes~\cite{Stie94}; see
also~\cite{GX06,JT80,Kratt99,Wall48}. Flajolet~\cite{Flaj80} interpreted the Jacobi continued fractions by weighted Motzkin paths; with the lemma of Lindstr\"om, Gessel and Viennot
on nonintersecting lattice paths~\cite{GV85,Lind73}, this gives a combinatorial proof of the product formula~\cite{Vien83}. The Hankel determinants of many sequences of
enumerative combinatorics have a closed form, and the two surveys of Krattenthaler~\cite{Kratt99,Kratt05} contain a long list of them. For Mahler products, on the contrary, the Hankel determinants usually have no
closed form. Nevertheless, their nonvanishing has strong arithmetic consequences. Allouche, Peyri\`ere, Wen and Wen~\cite{APWW} proved that the Hankel determinants of
the $\pm1$ Thue--Morse sequence are nonzero (see~\cite{BH14} for a combinatorial proof, and~\cite{p84} for a short one), and Bugeaud~\cite{Bu11} deduced that the
Thue--Morse--Mahler numbers have irrationality exponent equal to~$2$. Similar results were obtained for the sum of the reciprocals of the Fermat
numbers~\cite{Coons13}, for the regular paperfolding numbers~\cite{GWW}, and for large classes of Mahler numbers~\cite{BHWY,Bad}. The passage from the determinants to the rational approximations uses Pad\'e approximants~\cite{Bre80,BHWY}. For
other results on the rational approximation of automatic numbers and of Mahler numbers see~\cite{AC06,AR09,Bad19,BZ20,CV12}. On the side of the determinants, Fu and
the author~\cite{p93} introduced the \emph{apwenian} sequences, and Guo, Wu and the author~\cite{p113} gave a criterion for them; these sequences are related to the binary sequences with a perfect
linear complexity profile~\cite{AHN20,Nied88}. The Hankel determinants of other automatic sequences are studied in~\cite{ANL21,FKS17,FH15,HW15,HuH19,WW14}, and those of the binary sum of digits in~\cite{SU26}.
Shallit and Shallit~\cite{SS26} constructed a $2$-automatic sequence $(a_n)$ with eight values for which all the shifted determinants $\det(a_{i+j+m})_{0\le i,j\le n-1}$, $m\ge0$, $n\ge1$, are nonzero. Badziahin~\cite{Bad}
studied the continued fractions of the Mahler products, and proved in particular that, for $b=2$ and $\rho=1+cx$, no Hankel determinant of~$G$ vanishes when $c\ne0,1$.
For $b=3$ and $\rho=1+ux+vx^2$, Badziahin and Eggins~\cite{BE22} gave congruences on $u$ and $v$ which imply that no Hankel determinant of~$G$ vanishes (see Remark~\ref{G:rem:Pknown} of Part~G).

The present work started from Stern's sequence. In~\cite{HanStern} the author proved that, for every $n\ge2$,
\begin{equation}\label{intro:eq:stern}
\nu_2\Bigl(\det\bigl(s(i+j)\bigr)_{0\le i,j\le n-1}\Bigr)=n-2+[\,n\equiv1\pmod4\,],
\end{equation}
so that these determinants are nonzero. Here and below $\nu_p$ is the $p$-adic valuation, and $[\,P\,]$ is equal to $1$ if the statement $P$ is true and to~$0$ otherwise. The
reduction modulo~$2$ is not sufficient for this proof, which needs the determinants modulo~$4$, after division by $2^{n-2}$. The shift of the indices also matters:
$\det(s(i+j+1))_{0\le i,j\le n-1}$ vanishes for $n=4$, and it is only conjectured that it does not vanish for the other values of~$n$~\cite{HanStern}. It is
natural to ask whether these two situations, no zero and exactly one zero, are exceptional.

\medskip
\noindent\textbf{Problem.} \emph{For which polynomials $\rho$ are all the Hankel determinants $H_n(f)$ nonzero, and for which $\rho$ is exactly one of them equal to zero, when $f$ is one of the
three series}
$$
f=G,\qquad f=\frac{G-1}x,\qquad f=xG\,?
$$

\medskip
The three series differ by a shift of the indices: $H_n(f)$ is respectively $\det(g_{i+j})$, $\det(g_{i+j+1})$ and $\det(g_{i+j-1})$, where $0\le i,j\le n-1$ and $g_{-1}=0$. For $f=xG$ we have
$H_1(f)=0$ for every~$\rho$. This trivial zero is never counted, and the question is about $n\ge2$. For an arbitrary power series~$F$, Yang and the author~\cite{HY26} express the Hankel determinants of
$(F-F(0))/x$ and of~$xF$ by means of the Hankel continued fraction of~$F$ (see Section~\ref{intro:methods}). Shifted Hankel determinants are also studied for the Catalan numbers and similar
sequences~\cite{Cig23,MW17}, and for the $q$-metallic numbers~\cite{HP25,HP26,OP25}, which are $q$-deformed real numbers in the sense of Morier-Genoud and Ovsienko~\cite{MGO22}.

We do not know a complete answer, even for a fixed base. We treat the problem for the bases $b=2$, $3$ and~$5$, by a computer search followed by proofs. We look for
the polynomials~$\rho$ for which the nonvanishing is visible in one valuation $\nu_p(H_n(f))$ that follows a simple pattern. We call \emph{law} an explicit formula for such a valuation; the most frequent form is
\begin{equation}\label{intro:eq:law}
\nu_p\bigl(H_n(f)\bigr)=tn-h+\varepsilon(n),
\end{equation}
where $t\ge0$ and $h$ are integers and $\varepsilon\ge0$ is a periodic function, as in~\eqref{intro:eq:stern}. A law shows that $H_n(f)\ne0$, although the
determinants themselves have no known formula. Our theorems prove such laws, each one for a whole class of polynomials.

\section{Main results}\label{intro:results}

This work contains many theorems. They are named by a letter and a number (A1, A2, \dots, P1), where the letter indicates the base, the series~$f$ and the number of zeros, as explained in
Section~\ref{intro:search}. In this section we state some of them, in a simplified form. We begin with the base $b=2$. The first theorem gives laws which are exactly linear in~$n$.

\begin{ITheorem}[Theorems~\ref{A:th:A3} and~\ref{A:th:A20a}]\label{intro:th:linear}
Let $b=2$.
\begin{enumerate}
\item[(i)] If $\rho=1+cx$ with $c\in\Z\setminus\{0,1\}$, then $\nu_2\bigl(H_n(G)\bigr)=(n-1)\,\nu_2\bigl(c(c-1)\bigr)$ for every $n\ge1$.
\item[(ii)] Let $p$ be a prime, and suppose that $\rho\equiv1+p\,(\alpha x+\beta x^2+\gamma x^4)\pmod{p^2}$ with $\alpha,\beta,\gamma\in\Z$. Then
$$
\nu_p\bigl(H_n(G)\bigr)=n-1\ \text{ for every }n\ge1\iff p\nmid(\alpha+\beta)(\alpha+\beta+\gamma).
$$
\end{enumerate}
In both cases, when the law holds, $H_n(G)\ne0$ for every $n\ge1$.
\end{ITheorem}

For $c=-1$, (i) is the theorem of Allouche, Peyri\`ere, Wen and Wen~\cite{APWW}; for the other values of~$c$ the nonvanishing is due to Badziahin~\cite{Bad}. The valuation is not stated in~\cite{Bad}, but it follows easily from the recurrence given there for the continued fraction.
For the shifted series there is a law of the same kind, with a necessary and sufficient condition.

\begin{ITheorem}[Theorem~\ref{C:th:C1}]\label{intro:th:shift}
Let $b=2$, $f=(G-1)/x$ and $\rho=1+2^t\sigma$, where $t\ge1$ and $\sigma=\sum_{i\ge1}\sigma_ix^i\in\Z[x]$. Then $\nu_2(H_n(f))\ge tn$ for every $n\ge1$, and equality holds for
every $n\ge1$ if and only if $\sigma_1$ is odd and $\sigma_{2k}\equiv\sigma_{2k+1}\pmod2$ for every $k\ge1$. In this case $H_n(f)\ne0$ for every $n\ge1$.
\end{ITheorem}

The next theorem shows that Stern's sequence is not isolated: it belongs to an infinite family with the same law. The condition is stated here for the degrees at most~$8$; Theorem~\ref{E:E1:th} gives it
in every degree. For Stern's sequence, $c_2+c_3+c_7=1$.

\begin{ITheorem}[Theorem~\ref{E:E1:th}, and Corollary~\ref{E:E1:cor} of Part~E]\label{intro:th:stern}
Let $b=2$ and $\rho=1+\sum_{i\ge1}c_ix^i\equiv1+x+x^2\pmod4$. For every $n\ge2$, $\nu_2(H_n(xG))=n-2$ if $n\not\equiv1\pmod4$, and $\nu_2(H_n(xG))\ge n-1$ if $n\equiv1\pmod4$. If
moreover $\deg\rho\le8$, then
$$
\nu_2\bigl(H_n(xG)\bigr)=n-2+[\,n\equiv1\pmod4\,]\ \text{ for every }n\ge2\iff c_2+c_3+c_7\equiv1\pmod8 ,
$$
and in this case $H_n(xG)\ne0$ for every $n\ge2$.
\end{ITheorem}

For other polynomials the determinants are prime to an odd prime~$p$.

\begin{ITheorem}[Theorems~\ref{A:th:A4} and~\ref{E:E4:th}]\label{intro:th:prime}
Let $b=2$, let $p$ be an odd prime, and let $c\in\Z$.
\begin{enumerate}
\item[(i)] If $c^2\equiv-1\pmod p$ and $\rho\equiv1+cx\pmod p$, then $H_n(G)$ is prime to~$p$ for every $n\ge1$.
\item[(ii)] If $p\ge5$, $c^2\equiv3\pmod p$ and $\rho\equiv1+cx+x^2\pmod p$, then $H_n(xG)$ is prime to~$p$ for every $n\ge2$.
\end{enumerate}
\end{ITheorem}

For the bases $3$ and~$5$ there are laws at the prime~$2$ with an arbitrary slope~$t$.

\begin{ITheorem}[Theorems~\ref{G:th:F} and~\ref{M:th:M2}]\label{intro:th:slope}
Let $b\in\{3,5\}$ and $\rho=1+\sum_{i\ge1}c_ix^i$, where $c_1$ and $c_2$ are odd and $c_2\ne c_1^2$. Put $t=\nu_2(c_2-c_1^2)$, and suppose that $t\le\nu_2(c_1^{b-1}-1)$ and
$$
c_i\equiv c_1^i\pmod{2^{t+1}}\quad(3\le i\le b-1),\qquad c_i\equiv0\pmod{2^{t+1}}\quad(i\ge b).
$$
Then $\nu_2(H_n(G))=t(n-1)$ for every $n\ge1$, and in particular $H_n(G)\ne0$.
\end{ITheorem}

When $c_1=\pm1$, the condition $t\le\nu_2(c_1^{b-1}-1)=\infty$ always holds. For example, for $b=3$ and $\rho=1+x+(1+2^t)x^2$ the law has slope~$t$, for every $t\ge1$. The polynomials
$1+x-x^2$ for $b=3$ and $1+x-x^2+x^3+x^4$ for $b=5$ have $t=1$; they give apwenian sequences~\cite{p93}.

The main tool for the base~$3$ is the prime $p=3$ itself. A bar is the reduction modulo~$3$. For $f=\sum_mf_mx^m$, consider the continued fraction of
$\sum_m\bar f_mz^{-m-1}$ over $\F_3(z)$, and call \emph{gap} an integer $n\ge1$ which is not the degree of the denominator of a convergent.

\begin{ITheorem}[Theorems~\ref{G:th:G4} and~\ref{K:th:K2}, and Corollary~\ref{K:cor:L} of Part~K]\label{intro:th:automaton}
Let $b=3$, let $\bar\rho$ be not a square in $\F_3[x]$, and let $f=G$ or $f=xG$. Put $n_0=1$ if $f=G$ and $n_0=2$ if $f=xG$.
\begin{enumerate}
\item[(i)] For $n\ge1$, $3$ divides $H_n(f)$ if and only if $n$ is a gap.
\item[(ii)] For a given~$\rho$, the law
$$
\nu_3\bigl(H_n(f)\bigr)=[\,n\text{ is a gap}\,]\qquad(n\ge n_0)
$$
is decided by a finite computation: it holds if and only if every partial quotient has degree at most~$3$ and certain elements of $\Z/9\Z$, finite in number and produced by a finite automaton, are all nonzero. When it holds, $H_n(f)\ne0$ for every $n\ge n_0$.
\item[(iii)] Suppose that $c_1\equiv0$, $c_2\equiv1$, $c_3\not\equiv0\pmod3$ and $c_i\equiv0\pmod9$ for every $i\ge4$. Then
$$
\nu_3\bigl(H_n(xG)\bigr)=[\,n\equiv1\pmod3\,]\ \text{ for every }n\ge2\iff c_3\equiv1,4,5,8\pmod9 .
$$
\end{enumerate}
\end{ITheorem}

Since the law~(ii) depends only on $\rho$ modulo~$9$, the automaton can be run on all the classes of small degree: for $f=G$, the law with gaps needs a polynomial of degree at
least~$5$ modulo~$9$, and $612$ classes of degree~$5$ modulo~$9$ have it (Theorem~\ref{G:th:small} of Part~G). In~(iii), the values modulo~$9$ at the gaps have a closed form for
$\rho\equiv1+x^2+x^3\pmod9$ (Proposition~\ref{K:prop:delta} of Part~K). Theorems~\ref{I:th:I2} and~\ref{J:th:J1} are the analogues of (i) and~(ii) for $f=(G-1)/x$. Theorems~\ref{O:th:O2} and~\ref{P:th:P1} are their analogues for $b=p=5$, when $\rho$ is modulo~$5$ the square of a
polynomial which is not itself a square.

Finally, exactly one zero is much rarer in our results. Here are two infinite families.

\begin{ITheorem}[Theorems~\ref{D:th:D1} and~\ref{H:th:H2}]\label{intro:th:onezero}\leavevmode
\begin{enumerate}
\item[(i)] Let $b=2$ and $\rho=1+x^2\pm2^t(x^4-x^5)$ with $t\ge2$. Then, for $f=(G-1)/x$, we have $H_1(f)=0$ and $H_n(f)\ne0$ for every $n\ge2$.
\item[(ii)] Let $b=3$ and $\rho=1+c_3x^3+c_4x^4+c_5x^5+c_6x^6$ with
$$
c_3\equiv\pm3\pmod9,\qquad c_4\equiv1\pmod3,\qquad c_5\equiv0\pmod3,\qquad c_6\equiv1,4,5,8\pmod9 .
$$
Then $H_2(G)=0$ and $H_n(G)\ne0$ for every $n\ne2$.
\end{enumerate}
\end{ITheorem}

In both cases the valuations of the nonzero determinants are explicit. For the shifted Stern sequence, whose only zero seems to be $H_4=0$, the methods of this work do not apply.

\medskip
\noindent\emph{Named sequences.} The last part applies the theorems to nine sequences of the On-Line Encyclopedia of Integer Sequences~\cite{OEIS}. Besides the sequences of Stern and
of Thue--Morse, these are Gould's sequence $2^{s_2(n)}$, where $s_2(n)$ is the number of digits~$1$ of~$n$ in base~$2$ (Corollary~\ref{oeis:gould}), the numbers of odd entries in the
first rows of Pascal's triangle (Corollary~\ref{oeis:pascal2}), the number of entries of a row of Pascal's triangle which are not divisible by~$3$ (Corollary~\ref{oeis:pascal3}), the
number of integers up to~$n$ with no digit~$2$ in base~$3$ (Corollary~\ref{oeis:no2}), the antidiagonal sums of the Sierpi\'nski carpet (Corollary~\ref{oeis:carpet}), the P-positions of Nim with
four piles (Corollary~\ref{oeis:nim}), and a sequence related to a cellular automaton (Corollary~\ref{oeis:ca}).

\section{The methods}\label{intro:methods}

\emph{Reduction modulo~$p$.} Over a field, every power series has a unique \emph{Hankel continued fraction}, or H-fraction~\cite{p94}. It gives all the Hankel determinants of the series,
including those which vanish; the indices $n$ with $H_n\ne0$ are read from its exponents. The formula for the nonzero determinants is implicit in the work of Magnus on
P-fractions~\cite{Mag62}; it was obtained by Roblet~\cite{Rob94}, by Buslaev~\cite{Bus10} and, for rational functions, by Holtz and Tyaglov~\cite{HT12} (see the discussion in~\cite{HY26}).
The H-fractions were used, for instance, for the Euler numbers~\cite{Han20} and for the $q$-metallic numbers~\cite{HP25}. For $f\in\Z[[x]]$, the H-fraction of the reduction~$\bar f$ modulo~$p$ therefore gives the~$n$
for which $p$ does not divide $H_n(f)$. If $\bar f$ is quadratic over $\F_p(x)$, its H-fraction is ultimately periodic, under mild conditions~\cite{p94} (see also~\cite{Artin}), and these~$n$ are
known. The other indices are the gaps.

\emph{The prime $p=b$.} In characteristic~$p$ we have $\bar G(x^p)=\bar G(x)^p$, so that for $b=p$ the functional equation becomes algebraic:
$$
\bar\rho\,\bar G^{\,p-1}=1 .
$$
This explains the differences between the three bases. For $b=p=2$, $\bar G=1/\bar\rho$ is rational, and the determinants $H_n(f)$ are divisible by powers of~$2$ which grow with~$n$. We first remove these powers by the \emph{grafting
technique} of~\cite{p84,p94}, which replaces $f$ by the tail of a finite continued fraction; this step gives the slope~$t$ of the law~\eqref{intro:eq:law}. It rests on a reduction
formula \cite[Lem.~2.2]{p94}, which has equivalent forms in~\cite{AW02,Cig13,HT12,SX08}. In most cases the reduction of the tail modulo~$2$ is quadratic. For $b=p=3$,
$\bar G=\bar\rho^{-1/2}$ is itself quadratic if $\bar\rho$ is not a square, and no grafting is needed. For $b=p=5$, $\bar G=\bar\rho^{-1/4}$ is quadratic only when $\bar\rho$ is the square of a nonsquare. When $\bar\rho$ is not a
square, the equation $\bar G=\bar\rho\,\bar G^{\,5}$ shows that $\bar G$ is a \emph{hyperquadratic} series. The continued fractions of such series
have been studied since the examples of Baum and Sweet~\cite{BS76} and of Mills and Robbins~\cite{MR86}; in odd characteristic, Lasjaunias and Yao~\cite{LY15} describe families
whose partial quotients all have degree~$1$, and in~\cite{LY16} they study the automaticity of the leading coefficients of the partial quotients. In Part~M the
continued fraction of~$\bar G$ is produced from itself by a finite transducer, read off the equation $\bar G=\bar\rho\,\bar G^{\,5}$, and a finite computation shows
that all its partial quotients have degree~$1$ (Theorem~\ref{M:th:M3}); this sequence of partial quotients is then $5$-automatic. These series are counterexamples to a
conjecture of Lasjaunias and Yao~\cite{LY15}, according to which every hyperquadratic series in odd characteristic with all its partial quotients of degree~$1$ would come from their
families (Theorem~\ref{M:th:LY}). For the continued fractions of formal power series in general see the survey~\cite{Poor98}.
We recall also that a power series over~$\F_p$ is algebraic over $\F_p(x)$ if and only if its coefficients form a $p$-automatic sequence, by the theorem of Christol, Kamae, Mend\`es France and
Rauzy~\cite{CKMR80} (see~\cite{AS03}).

\emph{The gaps.} When the series which remains has no gap, its reduction modulo~$p$ is sufficient, and the law is exactly linear, that is, $\varepsilon$ is constant in~\eqref{intro:eq:law}. For $p=2$ the condition is then often given by the criterion
of~\cite{p113} for the sequences whose Hankel determinants are all odd. For $b=p=3$ there is no gap when all the partial quotients of the periodic continued
fraction have degree~$1$; then every $H_n(f)$ is prime to~$3$ (Theorems~\ref{G:th:P} and~\ref{I:th:P}). This simple case already gives $106274$ of the $128898$ polynomials proved for the base~$3$. When there are gaps, we must know the determinants modulo~$p^2$ at the gaps, and $\Z/p^2\Z$ is not a field. This is the purpose of the \emph{lifting
method} introduced in~\cite{HanStern} for $p=2$. We extend it here in three directions.
\begin{enumerate}
\item For $b=p=2$ and a fixed class of~$\rho$ modulo~$4$, we determine how the determinants modulo~$4$ change when a multiple of~$4$ is added to~$\rho$. Under
a hypothesis on the class, the law is then equivalent to finitely many linear conditions over~$\F_2$ on the coefficients of~$\rho$, as soon as it is proved for one polynomial of the class (Theorem~\ref{A:th:A51}). For a given polynomial, the law is itself decided by a finite computation: it holds for all~$n$ if and only if it holds
for $n$ up to an explicit bound, given by a finite automaton (Theorems~\ref{A:th:A52a} and~\ref{A:th:A52b}). The same principle gives
Theorem~\ref{E:E1:th}.
\item For the series $(G-1)/x$ with $b=2$, the determinants modulo~$4$ at the gaps are expressed by the convergents of an ordinary continued fraction over $\F_2[z]$, and the law is decided by a finite computation
(Theorem~\ref{C:th:C2}). In some cases we also need the determinants modulo~$8$ (Theorems~\ref{C:C8:th} and~\ref{C:C9:th}).
\item For $b=p=3$, the determinants modulo~$9$ at the two ends of a gap are given by a linear form in the coefficients of~$G$. The gaps repeat periodically, and the Frobenius map $x\mapsto x^3$ and the functional
equation of~$G$ show that the values of this linear form are produced by a finite automaton, which reads in base~$3$ the number of the period (Theorem~\ref{G:th:G4}). The same holds modulo~$25$ for $b=p=5$ (Theorem~\ref{O:th:O2}). Part~X proves these results once, for every odd prime $p=b$ and the three series: if $\bar G$ is a
quadratic irrationality over $\F_p(x)$, which happens exactly when $\bar\rho=T^{(p-1)/2}$ with $T$ not a square, the law $\nu_p(H_n)=[\,n\text{ is a gap}\,]$ is decided by a finite
automaton over $\Z/p^2\Z$ (Theorems~\ref{X:th:X1} and~\ref{X:th:X2}).
For comparison, a theorem of Denef and Lipshitz \cite[Thm.~3.1]{DL87} implies that the coefficients modulo~$p^s$ of a power series with coefficients in~$\Z_p$ which is algebraic over $\Z_p[x]$ are produced by a finite automaton.
The powers of the period matrix of the continued fraction play here the role of the powers of the fundamental unit in Pell's equation.
\end{enumerate}

\emph{The primes $p\ne b$.} Here $\bar G$ is in general not algebraic of small degree, and we have only isolated results. For $b=2$ and $\rho\equiv1+cx+x^2\pmod p$ with $c^2\equiv3\pmod p$, we find the
H-fraction of $x\prod_{k\ge0}(1+\sqrt3\,x^{2^k}+x^{2^{k+1}})$ over the field $\Q(\sqrt3)$: its coefficients take finitely many values and are produced by a finite transducer, that is, a finite automaton with output (Theorem~\ref{E:E4:thK}). The method is to
\emph{guess and prove}. The functional equation gives a process which writes the coefficients of the continued fraction one after the other, and reads again those that it has already written. We run this process, and
guess from the output a finite set of coefficients and of words of length~$3$. A finite exact computation then shows that the process, if it reads only these words, has finitely many states, writes only these words, and
never stops; by induction, the guess is correct. The reduction modulo~$p$ gives the result for~$\rho$. The same process, over $\F_3$ and without any guess, proves a law at $p=3$ (Theorem~\ref{E:E6:th}).
The continued fraction of an infinite product was already studied by Allouche, Mend\`es France and van der Poorten~\cite{AMP91}; for the converse problem, which starts from a continued fraction whose
coefficients form an automatic sequence, see~\cite{BH22,HuH20}.
For $b=3$ and $b=5$ the laws at the prime~$2$ are proved by a computation on the digits of~$n$ (Theorem~\ref{intro:th:slope}).

\section{The search and what is proved}\label{intro:search}

For each base there are six cases: each of the three series~$f$, with no zero or with exactly one zero among the Hankel determinants $H_n=H_n(f)$. The cases are named by the letters A to~R:
\begin{center}
\renewcommand{\arraystretch}{1.2}
\begin{tabular}{c|c|c|c|c|l}
\multicolumn{3}{c|}{case} & & & \\
$b=2$ & $b=3$ & $b=5$ & $f$ & $H_n$ & condition on the zeros\\ \hline
A & G & M & $G$ & $\det(g_{i+j})$ & $H_n\ne0$ for all $n\ge1$\\
B & H & N & $G$ & $\det(g_{i+j})$ & $H_m=0$ for exactly one $m\ge1$\\
C & I & O & $(G-1)/x$ & $\det(g_{i+j+1})$ & $H_n\ne0$ for all $n\ge1$\\
D & J & P & $(G-1)/x$ & $\det(g_{i+j+1})$ & $H_m=0$ for exactly one $m\ge1$\\
E & K & Q & $xG$ & $\det(f_{i+j})$ & $H_n\ne0$ for all $n\ge2$\\
F & L & R & $xG$ & $\det(f_{i+j})$ & $H_m=0$ for exactly one $m\ge2$
\end{tabular}
\end{center}

\emph{The search.} The same $1064052$ polynomials $\rho$ were tried in each of the eighteen cases: all $\rho$ of degree $d\le10$ with $\max|c_i|=C\le10$ and $(2C+1)^d\le400000$.
In particular every $\rho$ of degree~$d$ with $|c_i|\le C(d)$ is tried, where
\begin{center}
\begin{tabular}{c|cccccccccc}
$d$ & 1 & 2 & 3 & 4 & 5 & 6 & 7 & 8 & 9 & 10\\ \hline
$C(d)$ & 10 & 10 & 10 & 10 & 6 & 3 & 2 & 2 & 1 & 1
\end{tabular}
\end{center}
The polynomials $\rho(x)=\sigma(x^m)$ with $m\ge2$ are not tried. A $\rho$ is \emph{found} when the zeros of $H_n$ for $n\le130$ are as required by the case,
a \emph{law} is observed for $12\le n\le500$, and $H_n$ has no other zero for $n\le2000$. A law is one of:
$\nu_p(H_{n+T})=\nu_p(H_n)+c$ (periodic), $\nu_p(H_n)-(a/q)n$ bounded, $H_n$ prime to a prime~$p$ (odd if $b=2$; observed only for $n\le\max(300,30p)$),
a cover of the classes of $n$ by several primes, or a law on the real size of~$H_n$ (observed only for $n\le300$). A found $\rho$ is \emph{proved} when it satisfies the hypotheses of a theorem of the corresponding part; otherwise it is \emph{open}.
In all, the three tables below contain $196596$ found polynomials, counted case by case; $175585$ of them are proved and $21011$ are open. The tables also show the limits of this approach: most of the
polynomials whose zeros are as required for $n\le130$ follow no law that the search can see, and nothing is claimed about them. The search only suggested the theorems; it is not used in their proofs.
\begin{center}
\renewcommand{\arraystretch}{1.2}
\begin{tabular}{c|r|r|r|r|r}
\multicolumn{6}{c}{$b=2$}\\[2pt]
case & tried & zeros as required, $n\le130$ & found & proved & open\\ \hline
A & $1064052$ & $930933$ & $19608$ & $17453$ & $2155$\\
B & $1064052$ & $106624$ & $2$ & $0$ & $2$\\
C & $1064052$ & $872662$ & $17508$ & $13631$ & $3877$\\
D & $1064052$ & $144796$ & $36$ & $2$ & $34$\\
E & $1064052$ & $987418$ & $1411$ & $903$ & $508$\\
F & $1064052$ & $59976$ & $1$ & $0$ & $1$\\ \hline
total & & & $38566$ & $31989$ & $6577$
\end{tabular}
\end{center}
In case~B the two laws are on the real size of~$H_n$, and both fail beyond $n=300$ (Part~B); so in fact no $\rho$ with a law was found in case~B.
\begin{center}
\renewcommand{\arraystretch}{1.2}
\begin{tabular}{c|r|r|r|r|r}
\multicolumn{6}{c}{$b=3$}\\[2pt]
case & tried & zeros as required, $n\le130$ & found & proved & open\\ \hline
G & $1064052$ & $946270$ & $95888$ & $94276$ & $1612$\\
H & $1064052$ & $86794$ & $24$ & $24$ & $0$\\
I & $1064052$ & $840800$ & $20632$ & $20232$ & $400$\\
J & $1064052$ & $169754$ & $378$ & $374$ & $4$\\
K & $1064052$ & $977352$ & $14478$ & $13992$ & $486$\\
L & $1064052$ & $69088$ & $0$ & $0$ & $0$\\ \hline
total & & & $131400$ & $128898$ & $2502$
\end{tabular}
\end{center}
In case~L no $\rho$ was found, so there is no Part~L. In case~K, $24$ of the open $\rho$ have a law ``$H_n$ prime to~$p$'' which is false beyond the
tested range: $p=7$ for $16$ of them ($7\mid H_{301}$) and $p=17$ for $8$ of them ($17\mid H_{19683}$) (Part~K). We then tested all the laws ``$H_n$ prime to~$p$'' with $p\ne b$ of the search for
$n\le20000$: apart from these, only the laws $13\nmid H_n$ of some polynomials of cases G, I and~O are false (Section~\ref{conj:open} of \emph{Conjectures}).
\begin{center}
\renewcommand{\arraystretch}{1.2}
\begin{tabular}{c|r|r|r|r|r}
\multicolumn{6}{c}{$b=5$}\\[2pt]
case & tried & zeros as required, $n\le130$ & found & proved & open\\ \hline
M & $1064052$ & $926580$ & $22408$ & $11238$ & $11170$\\
N & $1064052$ & $71964$ & $0$ & $0$ & $0$\\
O & $1064052$ & $806988$ & $4222$ & $3460$ & $762$\\
P & $1064052$ & $151824$ & $0$ & $0$ & $0$\\
Q & $1064052$ & $951130$ & $0$ & $0$ & $0$\\
R & $1064052$ & $12652$ & $0$ & $0$ & $0$\\ \hline
total & & & $26630$ & $14698$ & $11932$
\end{tabular}
\end{center}
In cases N, Q and~R nothing was found, and there is no part. In case~P nothing was found either; Part~P contains Theorem~P1, which applies to none of the
polynomials tried. In case~O, $256$ of the open $\rho$ have a law $\nu_5(H_n)=[\,n\text{ odd}\,]$ observed for $n\le500$, which is false: $\nu_5(H_n)\ge2$ at
$n=521$ or $n=781$ (Part~O). In case~M, the laws ``$H_n$ prime to~$p$'' of the open $\rho$ hold for $n\le20000$; the conjecture of Part~M
($3\nmid H_n$) is about $7476$ of the $11170$ open~$\rho$.

\section{Organization of the paper}\label{intro:org}

Each case has its own part, which carries the letter of the case and can be read independently: the setting, the known results and the tools are recalled there, and the sections, lemmas and equations are numbered inside the
part. Parts~A--F are devoted to the base~$2$, Parts~G--K to the base~$3$, and Parts~M, O and~P to the base~$5$. Part~X, which is not a case, gives the common form, for
every odd prime base~$p$, of the methods at the prime $p=b$ of Parts G--P. The cases L, N, Q and~R have no part, since nothing was found there. Theorems 1--\ref{intro:th:onezero} of this introduction are
special cases or simplified forms of the theorems of the parts, where the proofs are given. After the parts, \emph{Conjectures} discusses the polynomials which are not proved, states conjectures of several kinds for every part, and two conjectures outside the eighteen cases, and
\emph{Concluding Remarks} contains the applications to nine named sequences of the OEIS.

A reader who wants to see the methods on a typical case may begin with Theorem~\ref{C:th:C2} for the prime~$2$, and with Part~G for the prime~$3$.

Some proofs contain a finite exact computation made by a program, which is then named in the text. The programs are written in SageMath, and each part has its own programs: a name such as
\texttt{autoG.sage} always refers to the program of the part in which it appears. The programs, with their outputs, are available at
\url{https://github.com/GuoniuHan/mahlerhankel}: those of Part~X are in the folder \texttt{partX}, and the script \texttt{run\_all.sh} runs all of them again.
The programs named \texttt{m2certificate.sage}, \texttt{m4certificate.sage} and \texttt{m5check.sage} are those of the short papers \cite{HanM2,HanM4,HanM5}, in their own repositories.
The statements which are not proved, in particular the conjectures, are
printed in \redtext{red}.

\startcase{A}
\part{Base two, no shift: the methods that prove $H_n\neq0$ for all $n$}

\section{Setting}

Let $\rho(x)=1+c_1x+c_2x^2+\cdots+c_rx^r\in\Z[x]$, with the convention $c_i=0$ for $i>r$, and let
\begin{equation}\label{A:eq:G}
G(x)=\prod_{k\ge0}\rho\bigl(x^{2^k}\bigr),\qquad\text{so that}\qquad G(x)=\rho(x)\,G(x^2),\quad G(0)=1 .
\end{equation}
For a power series $F=\sum_{i\ge0}f_ix^i$ let $H_n(F)=\det(f_{i+j})_{0\le i,j\le n-1}$, with $H_0(F)=1$. We
write $\nu_2$ for the $2$-adic valuation and a bar for the reduction modulo~$2$.

This part is devoted to one case: the base is $b=2$, the series is $G$ itself (no shift, $s=0$), and
\emph{no} Hankel determinant vanishes ($z=0$):
$$
H_n(G)\ne0\qquad\text{for every }n\ge1 .
$$
We prove this by computing a valuation. A \emph{law} for~$\rho$ is an explicit formula for $\nu_2(H_n(G))$, valid for every $n\ge1$ (or for every $n\ge n_0$, the
finitely many remaining determinants being checked directly); it shows in particular that $H_n(G)\ne0$. Apart from~A4, where the law is $\nu_p(H_n(G))=0$ for an
odd prime~$p$, all the laws of this part have the following form, with $\nu_p$ in place of $\nu_2$ in A19a, A19b and~A20a:
\begin{equation}\label{A:eq:lawform}
\nu_2(H_n(G))=tn-h+\varepsilon(n),
\end{equation}
where $t\ge1$ and $h$ are integers and $\varepsilon$ is a periodic function with values in $\{0,1,2,\dots\}$ and minimum~$0$. The integer~$t$ is the \emph{slope} of
the law, the period of~$\varepsilon$ is the \emph{period} of the law, and the largest value of~$\varepsilon$ is its \emph{excess}. A law of excess~$0$ is exactly
linear in~$n$. For instance, $\nu_2(H_n)=n-2+[\,n\equiv0,1\pmod4\,]$ has slope~$1$, period~$4$ and excess~$1$; here and below $[\,P\,]$ is $1$ if $P$ holds and $0$
otherwise.

This part contains all the methods that we have for proving such laws. For each method there are a statement, a proof and at
least two examples. The classes named A5a--A13a are all treated by one theorem, A51; for them only one polynomial per class
needs a proof, which is a finite computation by the Theorems A52a and~A52b (another proof is given in Section~\ref{A:A51:sec:base}).

To see how far these methods reach, a computer search (Section~\ref{intro:search} of the introduction) went through $1064052$ polynomials~$\rho$ with small degree and coefficients. It selected $19608$ of
them: those for which $H_n\ne0$ for $n\le2000$ and a law is observed numerically. The theorems below prove $H_n\ne0$ for every $n\ge1$ for $17453$ of the
selected ones; the remaining $2155$ are open (Section~\ref{A:sec:open}, where the range of the search is described).

\medskip
\begin{center}
\footnotesize\renewcommand{\arraystretch}{1.12}\setlength{\tabcolsep}{2.8pt}
\begin{tabular}{c|l|l|l}
 & hypothesis on $\rho$ & law, every $n\ge1$ & method\\ \hline
A1 & $c_i$ even $(i\ge2)$, & $\nu_2(H_n)=n-1$ & grafting, factor $2$, criterion\\[-2pt]
   & $c_1+c_2-c_1^{\,2}\equiv2\pmod4$ & & \\ \hline
A2 & $c_i$ even $(i\ge2)$, & $\nu_2(H_n)=t(n-1)$, $t\ge2$ & grafting, factor $2^t$, criterion\\[-2pt]
   & $c_1+c_2-c_1^{\,2}\equiv2^t\pmod{2^{t+1}}$ & & \\ \hline
A3 & $\rho=1+cx$, $c\ne0,1$ & $\nu_2(H_n)=(n-1)\nu_2(c(c-1))$ & $J$-fraction recurrence (Badziahin \cite{Bad})\\ \hline
A4 & $\rho\equiv1+cx\ (p)$, $c^2\equiv-1\ (p)$ & $p\nmid H_n$ & same recurrence (Badziahin), mod $p$\\ \hline
A14a & $\rho\equiv1-x-x^2-x^3+2x^4\ (4)$ & $\nu_2(H_n)=n-3+[\,n\not\equiv3,4\ (6)\,]$ & three grafts, lifting\\[-2pt]
   & & \hphantom{$\nu_2(H_n)=n-3$}${}+[\,n\equiv0,1\ (6)\,]$ & modulo~$4$ and~$8$, trace\\
A14b & $\rho\equiv1+x+x^2-x^3+2x^4\ (4)$ & the same as A14a & the same as A14a\\ \hline
A18a & $\rho\equiv1+2x+x^2\ (4)$, & $\nu_2(H_n)=2n-4+[\,n\equiv0,1\ (4)\,]$ & two grafts, lifting\\[-2pt]
   & $c(t)=1+x^2$ & ($n\ge2$) & modulo~$4$, trace\\
A18b & $\rho\equiv1-x+2x^3+4x^4$ or & $\nu_2(H_n)=2n-3+[\,n\equiv0,1\ (4)\,]$ & two grafts, lifting\\[-2pt]
   & $\rho\equiv1+3x-2x^3+4x^4\ (8)$ & & modulo~$4$, trace\\ \hline
A19a & $\rho\equiv1+p\kappa x^4\ (p^2)$, $p\nmid\kappa$, & $\nu_p(H_n)=n-1+[\,n\equiv2,3\ (4)\,]$ & reduction modulo~$p$, split\\[-2pt]
   & and a condition modulo~$p^3$ & & of the indices, next digit\\
A19b & $\rho\equiv1+p\kappa x^3\ (p^2)$, $p\nmid\kappa$, & $\nu_p(H_n)=n-1+[\,n\equiv2\ (3)\,]$ & the same as A19a\\[-2pt]
   & and a condition modulo~$p^3$ & & \\ \hline
A20a & $\rho\equiv1+p(ax+bx^2+cx^4)\ (p^2)$, & $\nu_p(H_n)=n-1$ & reduction modulo~$p$, parity\\[-2pt]
   & $p\nmid(a+b+c)(a+b)$ & & split of the indices\\ \hline
A51 & $\deg\bar\rho\le2$, hypothesis (H) & $\nu_2(H_n)=n-h+[\,n-h\text{ is a gap}\,]$ & general lifting modulo~$4$, Frobenius\\[-2pt]
   & of Section~\ref{A:sec:A51} & & relation; see the second table\\
A52a & the same as A51 & the law of A51 is decided by & rational values of a quadratic\\[-2pt]
A52b & & a finite computation & series; finite automaton
\end{tabular}
\end{center}

\medskip\noindent
In words, ordered by the excess and the slope of the law:

\begin{itemize}
\item \textbf{Excess $0$}, the laws that are exactly linear in~$n$.
  \begin{itemize}
  \item[A1.] If $c_i$ is even for every $i\ge2$ and $c_1+c_2-c_1^{\,2}\equiv2\pmod4$, then $\nu_2(H_n)=n-1$ (slope~$1$). Method: grafting with the factor~$2$,
  then a criterion.
  \item[A2.] If $c_i$ is even for every $i\ge2$ and $c_1+c_2-c_1^{\,2}\equiv2^t\pmod{2^{t+1}}$ with $t\ge2$, then $\nu_2(H_n)=t(n-1)$ (slope~$t$). Method:
  grafting with the factor~$2^t$, then a criterion.
  \item[A3.] If $\rho=1+cx$ with $c\ne0,1$, then $\nu_2(H_n)=(n-1)\,\nu_2(c(c-1))$ (slope $\nu_2(c(c-1))$). Method: the recurrence of the $J$-fraction
  (Badziahin~\cite{Bad}).
  \item[A4.] If $\rho\equiv1+cx\pmod p$ with $c^2\equiv-1\pmod p$, then $p\nmid H_n$, that is $\nu_p(H_n)=0$ (slope~$0$, at the prime~$p$). Method: the same
  recurrence, modulo~$p$.
  \item[A20a.] If $\rho\equiv1+p\,(ax+bx^2+cx^4)\pmod{p^2}$ and $p\nmid(a+b+c)(a+b)$, then $\nu_p(H_n)=n-1$ (slope~$1$, at the prime~$p$). Method: reduction to
  the series $\sum_kx^{2^k}$, whose Hankel determinants are computed by separating the even and the odd indices.
  \end{itemize}
\item \textbf{Excess~$1$ and slope~$1$.}
  \begin{itemize}
  \item[A51.] If $\deg\bar\rho\le2$ and $\rho$ satisfies hypothesis~(H) of Section~\ref{A:sec:A51}, then $\nu_2(H_n)=n-h+[\,n-h\text{ is a gap}\,]$, where
  $h\in\{1,2\}$, under the condition~\eqref{A:A51:eq:condii} on $\rho$ modulo~$8$; without it, the equality still holds when $n-h$ is not a gap. (When there is no
  gap, the excess is~$0$.) Method: general lifting modulo~$4$ and a Frobenius relation. The special cases are in the second table.
  \item[A52a, b.] For a given $\rho$ which satisfies~(H), the law of A51 is decided by a finite computation; it holds for every~$n$ if and only if it holds for $n$ up to an explicit bound.
  \item[A19a.] If $\rho\equiv1+p\kappa x^4+p^2(\tau_1x+\tau_2x^2+\tau_3x^3)\pmod{p^3}$ and $p$ divides none of $\kappa$, $\tau_1+\tau_2$, $\tau_1+\tau_2-2\tau_3$, then
  $\nu_p(H_n)=n-1+[\,n\equiv2,3\pmod4\,]$, at the prime~$p$. Method: as A20a, with the indices separated modulo~$4$; then the next $p$-adic digit, by orthogonal polynomials.
  \item[A19b.] If $\rho\equiv1+p\kappa x^3+p^2(\tau_1x+\tau_2x^2+\tau_4x^4)\pmod{p^3}$, $p\nmid\kappa$, $p\nmid\tau_4$ and $p\mid\tau_1+\tau_2+\tau_4$, then
  $\nu_p(H_n)=n-1+[\,n\equiv2\pmod3\,]$, at the prime~$p$. Method: the same, with the indices modulo~$3$.
  \end{itemize}
\item \textbf{Excess~$1$ and slope~$2$.} Method: two grafts, lifting modulo~$4$, trace.
  \begin{itemize}
  \item[A18a.] For suitable $\rho\equiv1+2x+x^2\pmod4$ with $c(t)=1+x^2$: $\nu_2(H_n)=2n-4+[\,n\equiv0,1\pmod4\,]$ $(n\ge2)$.
  \item[A18b.] For suitable $\rho\equiv1-x+2x^3+4x^4$ or $1+3x-2x^3+4x^4\pmod8$: $\nu_2(H_n)=2n-3+[\,n\equiv0,1\pmod4\,]$.
  \end{itemize}
\item \textbf{Excess~$2$ and slope~$1$.} Method: three grafts, lifting modulo~$4$ and~$8$, trace.
  \begin{itemize}
  \item[A14a.] For suitable $\rho\equiv1-x-x^2-x^3+2x^4\pmod4$:
  $\nu_2(H_n)=n-3+[\,n\not\equiv3,4\pmod6\,]+[\,n\equiv0,1\pmod6\,]$.
  \item[A14b.] For suitable $\rho\equiv1+x+x^2-x^3+2x^4\pmod4$: the same law.
  \end{itemize}
\end{itemize}

\noindent
For the full conditions, see Theorems~\ref{A:th:A1}, \ref{A:th:A2}, \ref{A:th:A3}, \ref{A:th:A4}, \ref{A:th:A14a}, \ref{A:th:A14b}, \ref{A:th:A18a}, \ref{A:th:A18b}, \ref{A:th:A19a}, \ref{A:th:A19b},
\ref{A:th:A20a}, \ref{A:th:A51}, \ref{A:th:A52a} and~\ref{A:th:A52b}. For A1, A2, A14a, A14b,
A18a, A18b, A19a and A19b the table gives only a part of the conditions. Theorems~\ref{A:th:A1} and~\ref{A:th:A2} together contain~A3, but not~A4 (Section~\ref{A:sec:rel}).

The second table lists special cases of A51: the $28$ classes of $\rho$ modulo~$4$ named A5a--A13a, and the classes A7f, A7g, A7h, A8d, N1 and~N2. They are not separate theorems.
Theorem~\ref{A:th:A51} (Section~\ref{A:sec:A51}) gives the law in all of them, up to the choice of $\rho$ modulo~$8$, which is described by the
condition~\eqref{A:A51:eq:condiii} (Corollaries~\ref{A:A51:cor:old} and~\ref{A:U:cor:four}). All the classes of degree at most~$6$ are examined in Section~\ref{A:U:sec:class}.

\begin{table}[tp]
\centering
\footnotesize\renewcommand{\arraystretch}{1.12}\setlength{\tabcolsep}{2.8pt}
\begin{tabular}{c|l|l}
case of A51 & $\rho$ modulo~$4$ & law, every $n\ge1$, under \eqref{A:A51:eq:condiii}\\ \hline
A5a & $\rho\equiv1-x^2-2x^3\ (4)$ & $\nu_2(H_n)=n-2+[\,n\equiv0,1\ (4)\,]$\\
A5b & $\rho\equiv1+2x+x^2+2x^4\ (4)$ & the same as A5a\\
A5c & $\rho\equiv1+2x-x^2+2x^3\ (4)$ & the same as A5a\\
A5d & $\rho\equiv1+x^2+2x^4\ (4)$ & the same as A5a\\ \hline
A6a & $\rho\equiv1-x-2x^2\ (4)$ & $\nu_2(H_n)=n-1+[\,n\equiv2\ (3)\,]$\\
A6b & $\rho\equiv1+2x^3\ (4)$ & the same as A6a\\
A6c & $\rho\equiv1+2x+2x^2+2x^3\ (4)$ & the same as A6a\\ \hline
A7a & $\rho\equiv1+2x+x^2+2x^3\ (4)$ & $\nu_2(H_n)=n-1-[\,n\equiv2\ (3)\,]$\\
A7b & $\rho\equiv1-x^2+2x^4\ (4)$ & the same as A7a\\
A7c & $\rho\equiv1+x^2+2x^3\ (4)$ & the same as A7a\\
A7d & $\rho\equiv1+2x-x^2+2x^4\ (4)$ & the same as A7a\\
A7e & $\rho\equiv1+2x+x^2+2x^6\ (4)$ & the same as A7a\\
A7f & $\rho\equiv1-x^2+2x^3+2x^4+2x^6\ (4)$ & the same as A7a\\
A7g & $\rho\equiv1+x^2+2x^6\ (4)$ & the same as A7a\\
A7h & $\rho\equiv1+2x-x^2+2x^3+2x^4+2x^6\ (4)$ & the same as A7a\\ \hline
A8a & $\rho\equiv1+2x^4\ (4)$ & $\nu_2(H_n)=n-1+[\,n\equiv2,3\ (4)\,]$\\
A8b & $\rho\equiv1+2x+2x^2+2x^4\ (4)$ & the same as A8a\\
A8c & $\rho\equiv1-x+2x^2+2x^3\ (4)$ & the same as A8a\\
A8d & $\rho\equiv1+x+2x^4\ (4)$ & the same as A8a\\ \hline
A9a & $\rho\equiv1+2x-x^2\ (4)$ & $\nu_2(H_n)=n-2+[\,n\equiv0,1\ (6)\,]$\\
A9b & $\rho\equiv1+x^2+2x^3+2x^4\ (4)$ & the same as A9a\\
A9c & $\rho\equiv1-x^2\ (4)$ & the same as A9a\\
A9d & $\rho\equiv1+2x+x^2+2x^3+2x^4\ (4)$ & the same as A9a\\ \hline
A10a & $\rho\equiv1+x^2+2x^4+2x^5\ (4)$ & $\nu_2(H_n)=n-2+[\,n\equiv0,1\ (8)\,]$\\
A10b & $\rho\equiv1+2x-x^2+2x^3+2x^5\ (4)$ & the same as A10a\\
A10c & $\rho\equiv1-x^2+2x^3+2x^5\ (4)$ & the same as A10a\\
A10d & $\rho\equiv1+2x+x^2+2x^4+2x^5\ (4)$ & the same as A10a\\ \hline
A11a & $\rho\equiv1+x+2x^2+2x^3\ (4)$ & $\nu_2(H_n)=n-1+[\,n\equiv3,4\ (6)\,]$\\
A11b & $\rho\equiv1+x+2x^2+2x^4+2x^5\ (4)$ & the same as A11a\\ \hline
A12a & $\rho\equiv1+2x+2x^3\ (4)$ & $\nu_2(H_n)=n-1+[\,n\equiv3\ (5)\,]$\\
A12b & $\rho\equiv1+2x^2+2x^3\ (4)$ & the same as A12a\\ \hline
A13a & $\rho\equiv1-x-x^2+2x^3+2x^4\ (4)$ & $\nu_2(H_n)=n-2+[\,n\equiv0,1,3\ (5)\,]$\\ \hline
N1 & $\rho\equiv1-x^2+2x^5\ (4)$ & $\nu_2(H_n)=n-2+[\,n\equiv0,1,4,7\ (10)\,]$\\
N2 & $\rho\equiv1+2x+2x^2+2x^4+2x^6+2x^8\ (4)$ & $\nu_2(H_n)=n-1+[\,n\equiv2,3,10,11\ (12)\,]$
\end{tabular}
\end{table}
Section~\ref{A:sec:known} quotes the known results, with references; what is not quoted is proved. Section~\ref{A:sec:open} describes what is still
open.

\section{Known results}\label{A:sec:known}

The results of this section are quoted, with references and without proof.

\begin{Lemma}[grafting, {\cite[Lem.~2.2, case $k=0$]{p94}}]\label{A:lem:graft}
If $F=1/(1+ux-x^2F_1)$, where $u$ is a constant and $F_1$ a power series, then $H_n(F)=H_{n-1}(F_1)$ for every
$n\ge1$.
\end{Lemma}

The \emph{$J$-fraction} with coefficients $(u_j)_{j\ge1}$ and $(v_j)_{j\ge0}$, $v_j\ne0$, is
\begin{equation}\label{A:eq:J}
J(x)=\cfrac{v_0}{1+u_1x-\cfrac{v_1x^2}{1+u_2x-\cfrac{v_2x^2}{1+u_3x-\cdots}}} .
\end{equation}

\begin{Lemma}[Heilermann; see {\cite[\S2]{p94}}]\label{A:lem:heil}
A power series over a field has a $J$-fraction~\eqref{A:eq:J} if and only if all its Hankel determinants are
nonzero, and then
\begin{equation}\label{A:eq:heil}
H_n(J)=\prod_{j=0}^{n-1}v_j^{\,n-j}\qquad(n\ge1).
\end{equation}
\end{Lemma}

\begin{Lemma}[Thue--Morse, {\cite{APWW}}]\label{A:lem:TM}
$\nu_2\bigl(H_n\bigl(\prod_{k\ge0}(1-x^{2^k})\bigr)\bigr)=n-1$ for every $n\ge1$.
\end{Lemma}

For $S\in\F_2[[x]]$ let $S\ev$ and $S\od$ be its even and odd parts, and put
\begin{equation}\label{A:eq:T}
T(S)=S\ev+x\,S\od .
\end{equation}

\begin{Lemma}[$0$-$1$ criterion, {\cite[Thm.~1.5 and Lem.~3.1]{p113}}]\label{A:lem:crit}
Let $D=\sum_{i\ge0}d_ix^i\in\F_2[[x]]$. Then $H_m(D)=1$ for every $m\ge1$ if and only if $d_0=1$ and
$d_i=d_{2i+1}+d_{2i+2}$ for every $i\ge0$, that is, if and only if
\begin{equation}\label{A:eq:crit}
T(D)=1+x^2D(x^2).
\end{equation}
\end{Lemma}

We use the H-fraction of a power series, its exponents $k_j$, its indices $s_j=k_0+\cdots+k_{j-1}+j$, its convergent denominators~$Q_j$,
and the lifts to~$\Z$ of an H-fraction over~$\F_2$, as recalled in~\cite[Sect.~2]{HanStern}. For $F\in\Z[[x]]$, $H_m(F)$ is odd if and only if $m$
is one of the indices $s_j$ of~$\bar F$. The second lemma is the general form of Lemma~\ref{A:lem:resL}; in it, $\operatorname{val}$ is the
valuation of $\F_2((y))$ with $\operatorname{val}(y)=1$, extended to an algebraic closure.

\begin{Lemma}[{\cite[Thm.~2.4]{HanStern}}]\label{A:lem:mod4}
Let $F\in\Z[[x]]$, let $\Gamma$ be a lift to $\Z$ of the H-fraction of $\bar F$ over $\F_2$, and write $F=\Gamma+2\Delta$. If $k_j\ge1$, then
$H_{s_j+1}(F)\equiv H_{s_j+k_j}(F)\equiv2\,[x^{s_j}]\bigl(Q_j\,\bar\Delta^{[0]}\bigr)\pmod4$, and $H_{s_j+t}(F)\equiv0\pmod4$ for $2\le t\le k_j-1$.
\end{Lemma}

\begin{Lemma}[{\cite[Lem.~3.9]{HanStern}}]\label{A:lem:resgen}
Let $\eta\in\F_2[[y]]$ with $\eta(0)\ne0$, let $W\in\F_2[[y]][x]$ have degree less than $d$ in~$x$, and suppose that $V=\eta(y)x^d+yW(x)$
has $d$ distinct roots $x_1,\dots,x_d$. Then $\operatorname{val}(x_i)\ge1/d$, and for every $f\in\F_2[[x]]$, in $\F_2((x))[[y]]$,
$$
[x^{-1}]\,\frac{f(x)}{V(x)}=\sum_{i=1}^d\frac{f(x_i)}{V'(x_i)} .
$$
\end{Lemma}
\section{Tools}\label{A:sec:tools}

\subsection{The collapse of the criterion on a Mahler equation}

\begin{Lemma}[rules for $T$]\label{A:lem:T}
The map $T$ is additive, and $T(A(x^2)S)=A(x^2)\,T(S)$ for $A,S\in\F_2[[x]]$. For
$A=\sum_{j\ge0}a_jx^j\in\F_2[[x]]$,
\begin{equation}\label{A:eq:Trules}
T(A)=a_0+\sum_{i\ge1}(a_{2i-1}+a_{2i})x^{2i},\qquad\qquad
T\Bigl(\frac{A}{1+x}\Bigr)=A\ev .
\end{equation}
\end{Lemma}

\begin{proof}
The first sentence and the first formula are clear from~\eqref{A:eq:T}, since $T(x^{2i})=x^{2i}$ and
$T(x^{2i-1})=x^{2i}$. Next, $A/(1+x)=(1+x)A/(1+x^2)$, and
$T((1+x)A)=T(A\ev)+T(xA\ev)+T(A\od)+T(xA\od)=A\ev+x^2A\ev+xA\od+xA\od=(1+x^2)A\ev$. Divide by $1+x^2$.
\end{proof}

\begin{Lemma}[collapse]\label{A:lem:collapse}
Let $\alpha,\beta,D\in\F_2[[x]]$ with $D=\alpha+\beta\,D(x^2)$ and $T(\beta)=x^2$. Then
$$
H_m(D)=1\ \text{ for every }m\ge1\iff T(\alpha)=1 .
$$
The hypothesis $T(\beta)=x^2$ holds for $\beta=x^2$ and $\beta=x^2/(1+x)$.
\end{Lemma}

\begin{proof}
By Lemma~\ref{A:lem:T}, $T(D)=T(\alpha)+D(x^2)T(\beta)=T(\alpha)+x^2D(x^2)$, so~\eqref{A:eq:crit} is equivalent to
$T(\alpha)=1$. The two values of $T(\beta)$ are given by~\eqref{A:eq:Trules}.
\end{proof}

This lemma is used in methods A1 and~A2.

\subsection{Notation for the lifting method, and a quadratic residue}

$R\subset\Q$ is the ring of rational numbers with odd denominator. For $S=\sum_is_ix^i$ over $\F_2$ put $S^{[0]}=\sum_is_{2i}x^i$ and $S^{[1]}=\sum_is_{2i+1}x^i$,
so that $S=(S^{[0]})^2+x(S^{[1]})^2$, and these two series are unique with this property.

\begin{Lemma}[{\cite[Lem.~3.9]{HanStern}}]\label{A:lem:resL}
Let $V=(1+y)^2x^2+y(1+x)$ and let $x_1,x_2$ be its roots in an algebraic closure of $\F_2((y))$. They are distinct and of
positive valuation, and for every $f\in\F_2[[x]]$ we have, in $\F_2((x))[[y]]$,
$$
[x^{-1}]\,\frac{f(x)}{V(x)}=\frac{f(x_1)+f(x_2)}y .
$$
\end{Lemma}

\subsection{Two grafts when \texorpdfstring{$\bar\rho=1+x^2$}{rho = 1+x2 mod 2}}

Let $\rho\in\Z[x]$ with $\rho(0)=1$ and $\bar\rho=1+x^2$, and let $c_1$ be the coefficient of~$x$, an even integer. Then $\bar G=1/(1+x^2)$, and two grafts can be made:
\begin{equation}\label{A:eq:twografts}
\frac1G=1-c_1x-x^2f_1,\qquad \frac p{f_1}=1+ux-2x^2\widetilde\Psi,\qquad p=f_1(0),
\end{equation}
with $f_1\in\Z[[x]]$, $\bar f_1=1$, so that $p$ is odd, $u\in R$ is even and $\widetilde\Psi\in R[[x]]$. By Lemma~\ref{A:lem:graft}, used twice,
\begin{equation}\label{A:eq:HLgen}
H_n(G)=p^{\,n-1}\,2^{\,n-2}\,H_{n-2}(\widetilde\Psi)\qquad(n\ge2).
\end{equation}

\begin{Lemma}[comparison of two polynomials]\label{A:lem:twistPsi}
Let $\rho$ and $\rho'$ be two polynomials as above, with
\begin{equation}\label{A:eq:twist}
(1-2x)\,\rho'(x)\equiv(1-2x^2)\,\rho(x)\pmod8 .
\end{equation}
Then, with a prime for what belongs to~$\rho'$, $u+2$ is even and
\begin{equation}\label{A:eq:twistPsi}
\widetilde\Psi'\equiv\widetilde\Psi+2x\widetilde\Psi-(u+2)\pmod4 .
\end{equation}
\end{Lemma}

\begin{proof}
In the product over all $x^{2^k}$ the factors $(1-2x^2)/(1-2x)$ telescope, so
$G'\equiv G/(1-2x)\pmod8$, and by~\eqref{A:eq:twografts}
$$
\frac1{G'}\equiv(1-2x)(1-c_1x-x^2f_1)=1-(c_1+2)x+2c_1x^2-x^2(1-2x)f_1\pmod8 .
$$
Hence $c_1'\equiv c_1+2$ and $f_1'\equiv(1-2x)f_1-2c_1\pmod8$. As $c_1$ is even, we write $2c_1=4c$. Since $4\equiv-4\pmod8$ and $\bar f_1=1$,
$$
p'\equiv p+4c,\qquad \frac1{f_1'}\equiv\frac1{(1-2x)f_1}+4c,\qquad
\frac{p'}{f_1'}\equiv\frac p{(1-2x)f_1}+4c+4c\equiv\frac{1+ux-2x^2\widetilde\Psi}{1-2x}\pmod8 .
$$
Now $1/(1-2x)\equiv1+2x+4x^2\pmod8$ and $4u\equiv0\pmod8$. The terms of degree at least~$2$ give
$$
-2x^2\widetilde\Psi'\equiv(2u+4)x^2-2x^2(1+2x)\widetilde\Psi\pmod8,
$$
that is,
$$
\widetilde\Psi'\equiv\widetilde\Psi+2x\widetilde\Psi-(u+2)\pmod4 .
$$
\end{proof}

Next let $\tau\in x\Z[x]$, and for $j\ge1$ put, in~$\F_2$,
\begin{equation}\label{A:eq:ell}
\ell_j(\tau)=
\begin{cases}
\bar\tau_{2j+1}+\bar\tau_{4j-2}+\bar\tau_{4j+2}&\text{if $j$ is odd},\\
\bar\tau_{2j+1}+\bar\tau_{4j-2}+\bar\tau_{4j+2}+\bar\tau_{j+1}+\bar\tau_{2j}+\bar\tau_{2j+2}&\text{if $j$ is even}.
\end{cases}
\end{equation}

\begin{Lemma}[the effect of $4\tau$]\label{A:lem:tau2}
Let $\bar\rho_*=1+x^2$, let $\rho=\rho_*+4\tau$ with $\tau\in x\Z[x]$, and mark with a star what belongs to~$\rho_*$. Let $r=\bar\tau/(1+x^2)$ and
\begin{equation}\label{A:eq:lam}
\lambda=\sum_{k\ge0}r\bigl(x^{2^k}\bigr)=\sum_i\lambda_ix^i,\qquad\text{so that}\qquad\lambda+\lambda^2=r,\ \ \lambda(0)=0 .
\end{equation}
\begin{enumerate}
\item[(a)] $u\equiv u_*\pmod4$ and
\begin{equation}\label{A:eq:nu}
\widetilde\Psi\equiv\widetilde\Psi_*+2\nu\pmod4,\qquad\nu=\sum_{k\ge0}(\lambda_{k+4}+\lambda_{k+2})\,x^k .
\end{equation}
\item[(b)] For every $r\in x\F_2[[x]]$, with $\lambda$ as in~\eqref{A:eq:lam},
\begin{equation}\label{A:eq:fL}
\sum_{j\ge1}(\lambda_{4j+2}+\lambda_{4j})\,x^j=\lambda+Q+Q(0),\qquad Q=r^{[1]}+r^{[0]}+(r^{[0]})^{[1]}+(r^{[0]})^{[0]} .
\end{equation}
\item[(c)] For $r=\bar\tau/(1+x^2)$ put $B=\bar\tau^{[1]}$, $a=\bar\tau^{[0]}$, $A=a^{[0]}$, $C=a^{[1]}$ and
\begin{equation}\label{A:eq:M}
M=A^2+B^2+C^2+B+(1+x)\,C\in\F_2[x].
\end{equation}
Then $M(0)=0$, the coefficient of $x^j$ in $M$ is $\ell_j(\tau)$ for every $j\ge1$, and the series $f$ of the left-hand side of~\eqref{A:eq:fL} satisfies
$f+f^2=M/(1+x)$. It is $f=\sum_{k\ge0}\nu_{4k+2}x^{k+1}$.
\end{enumerate}
\end{Lemma}

\begin{proof}
(a) As $\bar\rho_*=1+x^2$, we have $\rho\equiv\rho_*(1+4r)\pmod8$; hence $G\equiv G_*(1+4\lambda)$ and, since $1/\bar G_*=1+x^2$,
$1/G\equiv1/G_*+4(1+x^2)\lambda\pmod8$. The terms of degree at least~$2$ in~\eqref{A:eq:twografts} give
$$
f_1\equiv f_{1*}+4m\pmod8,\qquad m=\frac{(1+x^2)\lambda+\lambda_1x}{x^2}=\sum_{k\ge0}m_kx^k .
$$
As $\bar f_{1*}=1$ and $p\equiv p_*+4m_0$ is odd, $p/f_1\equiv p_*/f_{1*}+4(m+m_0)\pmod8$. The terms of degree~$1$ give $u\equiv u_*\pmod4$, and those of degree at
least~$2$ give $\widetilde\Psi\equiv\widetilde\Psi_*+2\sum_km_{k+2}x^k\pmod4$.

(b) Write $r=\sum_kr_kx^k$. By~\eqref{A:eq:lam}, $\lambda_{2i}=\lambda_i+r_{2i}$ and $\lambda_{2i+1}=r_{2i+1}$. Therefore
$\lambda_{4j+2}=r_{2j+1}+r_{4j+2}$ and $\lambda_{4j}=\lambda_j+r_{2j}+r_{4j}$; this is~\eqref{A:eq:fL}.

(c) As $r=\bar\tau/(1+x)^2$, we have
$r^{[0]}=a/(1+x)$ and $r^{[1]}=B/(1+x)$. Next, $r^{[0]}=(1+x)a/(1+x)^2$ and
$(1+x)a=(1+x)(A^2+xC^2)=(A+xC)^2+x(A+C)^2$, so
$$
(r^{[0]})^{[0]}+(r^{[0]})^{[1]}=\frac{(A+xC)+(A+C)}{1+x}=C,\qquad Q=\frac{a+B}{1+x}+C .
$$

Let $N=Q+Q^2+r\in\F_2(x)$. By~\eqref{A:eq:lam} and~\eqref{A:eq:fL}, $f+f^2=N$. As $r=(a^2+xB^2)/(1+x)^2$,
$$
N=\frac{a+B}{1+x}+C+\frac{a^2+B^2}{(1+x)^2}+C^2+\frac{a^2+xB^2}{(1+x)^2}=\frac{a+B+B^2}{1+x}+C+C^2 .
$$
With $a=A^2+xC^2$, we get $N=M/(1+x)$, where
$$
M=A^2+B^2+C^2+B+(1+x)\,C .
$$
Finally $M(0)=A(0)=\bar\tau_0=0$, and the coefficients of $x^j$ in $B$, $C$ and $A$ are $\bar\tau_{2j+1}$, $\bar\tau_{4j+2}$ and $\bar\tau_{4j}$. Hence the
coefficient of $x^j$ in $B+(1+x)C$ is $\bar\tau_{2j+1}+\bar\tau_{4j+2}+\bar\tau_{4j-2}$, and the squares contribute only for $j=2k$, by
$\bar\tau_{4k}+\bar\tau_{2k+1}+\bar\tau_{4k+2}=\bar\tau_{2j}+\bar\tau_{j+1}+\bar\tau_{2j+2}$. This is~\eqref{A:eq:ell}. The last statement follows
from~\eqref{A:eq:nu}.
\end{proof}

\subsection{The cubic trace}

Define $p_m\in\F_2[\mu,\mu^{-1}]$ for $m\in\Z$ by
\begin{equation}\label{A:A6:eq:p}
p_{-2}=p_{-1}=0,\qquad p_0=1,\qquad p_{m+3}=\mu\,(p_{m+2}+p_m)\quad(m\in\Z),
\end{equation}
and let $V=(1+y)^2x^3+y\,(1+x^2)$. In characteristic~$2$, $V'(x)=(1+y)^2x^2$, and $V(0)=y\ne0$; so $V$ has three distinct nonzero roots $x_1,x_2,x_3$. Put
$\mu=y/(1+y)^2$, $\lambda=1/\mu$, $z=1/x$, $e=y/(1+y)$, and for $S\in\F_2((x))$
$$
\Tr(S)=S(x_1)+S(x_2)+S(x_3),
$$
which makes sense because $\operatorname{val}(x_i)\ge1/3$ (Lemma~\ref{A:lem:resgen}). The $x_i$ are the roots of $x^3=\mu(1+x^2)$, and
\begin{equation}\label{A:A6:eq:z}
z^3+z=\lambda,\qquad z(1+z)^2=\lambda\qquad\text{at }x=x_1,x_2,x_3 .
\end{equation}
The elementary symmetric functions of the $1/x_i$ are $0,1,\lambda$. Hence $\Tr(x^0)=1$, $\Tr(x^{-1})=0$ and $\Tr(x^{-2})=0$, and
$x^{m+3}=\mu(x^{m+2}+x^m)$ at the $x_i$; so $\Tr(x^m)=p_m$ for every $m\in\Z$. In particular $p_{-1}=p_{-2}=p_{-4}=0$, $p_{-3}=\lambda$, $p_{-6}=\lambda^2$, and
$\Tr\bigl(1/(1+x)\bigr)=1$: indeed $1/(1+x)=1+1/(1+z)$, and the three values of $1+z$ are the roots of $X^3+X^2+\lambda$. As $p_m$ is a polynomial divisible by
$\mu^{\lceil m/3\rceil}$ for $m\ge0$,
\begin{equation}\label{A:A6:eq:int}
S\in\F_2[[x]]\ \Longrightarrow\ \Tr(S)\in\F_2[[\mu]] .
\end{equation}
Moreover $\Tr$ is additive, $\Tr(S^2)=\Tr(S)^2$, and $\Tr(\lambda S)=\lambda\Tr(S)$. If $S\in x\,\F_2[[x]]$, then $(z+z^2)S$ is the sum of a series of $\F_2[[x]]$
and of a multiple of~$z$; as $\Tr(z)=0$,
\begin{equation}\label{A:A7:eq:int}
S\in x\,\F_2[[x]]\ \Longrightarrow\ \Tr\bigl((z+z^2)S\bigr)\in\F_2[[\mu]] .
\end{equation}

Let $\Gamma\in\Z[[x]]$ be the series defined by
\begin{equation}\label{A:A6:eq:Gamma}
\Gamma=\frac{x}{1+x+x^2\Gamma},\qquad\text{that is,}\qquad x^2\Gamma^2+(1+x)\Gamma-x=0 ,
\end{equation}
and let
\begin{equation}\label{A:A7:eq:h}
h=\frac{x^2\,\bar\Gamma}{1+x}\in x^3\F_2[[x]],\qquad\text{so that}\qquad h+h^2=\frac{x^3}{(1+x)^2}
\end{equation}
by~\eqref{A:A6:eq:Gamma}. Hence $h=\sum_{k\ge0}\bigl(x^3/(1+x)^2\bigr)^{2^k}$. At $x=x_1,x_2,x_3$ we have $x^3/(1+x)^2=\mu$, so $h$ takes there the same value
$\sum_{k\ge0}\mu^{2^k}$, which is the solution $e\in y\,\F_2[[y]]$ of $e+e^2=\mu$:
\begin{equation}\label{A:A7:eq:e}
h(x_1)=h(x_2)=h(x_3)=e=\frac y{1+y},\qquad 1+y=\lambda e,\qquad \Tr\Bigl(\frac h{x^3}\Bigr)=e\,p_{-3}=1+y .
\end{equation}

Finally, put
$$
\Pi(w)=w+\mu w^2+\mu^2w^4 .
$$
This map is additive, and it is injective on $\F_2[[\mu]]$: if $w\ne0$, then the orders in~$\mu$ of $\mu w^2$ and $\mu^2w^4$ are larger than that of~$w$.

\begin{Lemma}\label{A:lem:A7P}
Let $S\in x\,\F_2[[x]]$ and $\kappa=S+S^2$.
\begin{enumerate}
\item[(a)] $\Pi\bigl(\Tr((z+z^2)S)\bigr)=\Tr\bigl((z+z^2)\kappa+z^2\kappa^2\bigr)$.
\item[(b)] If $\kappa=N/(1+x)^2$ with $N=\sum_{j\ge1}n_jx^j\in\F_2[x]$, then the right-hand side of~\textup{(a)} is $\sum_{j\ge1}n_jL_j$, where
\begin{equation}\label{A:A7:eq:L}
L_j=\mu\,(p_{j-4}+p_{j-5})+\mu^2\,p_{2j-8} .
\end{equation}
We have $L_1=L_3=0$, $L_2=1$ and $L_4=\mu+\mu^2$, and $L_2,L_4,L_5,L_6,\dots$ are linearly independent over~$\F_2$.
\end{enumerate}
\end{Lemma}

\begin{proof}
(a) Let $w_1=\Tr(zS)$, $w_2=\Tr(z^2S)$ and $w=w_1+w_2$. From $S^2=S+\kappa$ we get $w_1^2=\Tr(z^2S^2)=w_2+\Tr(z^2\kappa)$, hence $w=w_1+w_1^2+\Tr(z^2\kappa)$. As
$z^2+z^4=z^2(1+z)^2=\lambda z$ at the~$x_i$,
$$
w^2=\Tr\bigl((z^2+z^4)S^2\bigr)=\lambda\Tr(zS^2)=\lambda\bigl(w_1+\Tr(z\kappa)\bigr),\qquad\text{that is,}\qquad w_1=\mu w^2+\Tr(z\kappa) .
$$
We insert this value of~$w_1$ in the formula for~$w$; this gives~(a), since $\Tr(z\kappa)^2=\Tr(z^2\kappa^2)$.

(b) At the~$x_i$ we have $1/(1+x)^2=z^2/(1+z)^2=\mu z^3$, so $(z+z^2)\kappa+z^2\kappa^2=\mu(z^4+z^5)N+\mu^2z^8N^2$. This is additive in~$N$, and for $N=x^j$ its trace is~$L_j$. The
values of $L_1,\dots,L_4$ follow from $p_{-1}=p_{-2}=p_{-4}=0$, $p_0=1$, $p_{-3}=\lambda$ and $p_{-6}=\lambda^2$. By~\eqref{A:A6:eq:p}, for $m\ge0$, $p_m$ is a polynomial in~$\mu$ of
degree exactly~$m$. So for $j\ge4$ the term $\mu^2p_{2j-8}$ has degree $2j-6$, and the other one has the smaller degree $j-3$. Hence $L_j$ is a polynomial of degree $2j-6$
for $j\ge4$, and $L_2=1$; the degrees are distinct.
\end{proof}

\subsection{The fixed-point recurrence over any field}

For $c$ in a field $K$ let
\begin{equation}\label{A:eq:P2}
P_2(x;c)=\prod_{k\ge0}\bigl(1+cx^{2^k}\bigr)=\sum_{n\ge0}c^{\,s(n)}x^n,
\end{equation}
where $s(n)$ is the number of digits~$1$ in the binary expansion of~$n$; it is the series $G$ of $\rho=1+cx$.
When all its Hankel determinants are nonzero, the $J$-fraction of $P_2(x;c)$ satisfies a recurrence: this is
\cite[Thm.~1.1]{Bad}, valid over any field. Badziahin works with the series $x^{-1}P_2(x^{-1};c)$; replacing $x$ by $1/x$
in~\eqref{A:eq:J} shows that its continued fraction is $\beta_1/(x+\alpha_1+\beta_2/(x+\alpha_2+\cdots))$ with
$\alpha_j=u_j$, $\beta_1=v_0$ and $\beta_{j+1}=-v_j$ $(j\ge1)$. For methods A3 and A4 we need the converse:
the recurrence itself proves the nonvanishing. For $K\subset\mathbb{C}$ this is also due to Badziahin \cite[Thm.~1.3]{Bad}. The recurrence for $c=-1$ was found before by Badziahin and
Zorin \cite[Prop.~3.3]{BZ}. His proof of the converse uses a continuity argument in~$\mathbb{C}$. Method~A4 needs a field of
characteristic~$p$, so we give an algebraic proof, valid over any field.

\begin{Proposition}[Badziahin {\cite[Thm.~1.1 and~1.3]{Bad}} for $K\subset\mathbb{C}$]\label{A:prop:fix}
Let $K$ be a field of any characteristic, let $c\in K$, and let $(v_j)_{j\ge0}$ be a sequence of \emph{nonzero}
elements of $K$ with $v_0=1$, $v_1=-c(c-1)$ and, for every $k\ge0$,
\begin{equation}\label{A:eq:R}
\mathrm{(R1)}\quad v_{2k+1}v_{2k+2}=v_{k+1},\qquad\qquad
\mathrm{(R2)}\quad v_{2k+2}+v_{2k+3}=-c\bigl(c+(-1)^k\bigr).
\end{equation}
Then $H_n(P_2(x;c))=\prod_{j=0}^{n-1}v_j^{\,n-j}\neq0$ for every $n\ge1$.
\end{Proposition}

\begin{proof}
\emph{The generic case.} Let $b$ be an indeterminate. The determinant $H_n(P_2(x;b))$ belongs to $\Z[b]$, and it
is not the zero polynomial, because its value at $b=-1$ is nonzero by Lemma~\ref{A:lem:TM}. By
Lemma~\ref{A:lem:heil}, $P_2(x;b)$ has a $J$-fraction over $\Q(b)$; let $V_j\in\Q(b)$ be its $v$-coefficients.
So all the partial quotients of $x^{-1}P_2(x^{-1};b)$ over $\Q(b)$ are linear, and \cite[Thm.~1.1]{Bad}, applied with the
field $\Q(b)$ and $u=b$, gives $\alpha_{2k+1}=-b$, $\alpha_{2k+2}=b$, $\beta_1=1$, $\beta_2=b^2-b$, $\beta_{2k+3}=-\beta_{k+2}/\beta_{2k+2}$ and
$\beta_{2k+4}=\alpha_{k+2}+b^2-\beta_{2k+3}$ $(k\ge0)$. With $\beta_1=V_0$, $\beta_{j+1}=-V_j$ and $\alpha_{k+2}=(-1)^kb$ this is $V_0=1$,
$V_1=-b(b-1)$ and the relations~\eqref{A:eq:R} with $V_j$ and $b$ in place of $v_j$ and~$c$.

\emph{Specialization.} Let $\varphi:\Z[b]\to K$ be the ring homomorphism with $\varphi(b)=c$. Its kernel is a
prime ideal; let $\mathcal O\subset\Q(b)$ be the localization of $\Z[b]$ at this ideal, i.e. the ring of the
fractions $f/g$ with $f,g\in\Z[b]$, $\varphi(g)\ne0$. Then $\varphi$ extends to $\mathcal O$, and an element of
$\mathcal O$ whose image is nonzero is invertible in $\mathcal O$. We show by induction that $V_j\in\mathcal O$ and
$\varphi(V_j)=v_j$. This is clear for $j=0,1$. Let $k\ge0$ and suppose it is true for all indices $\le2k+1$. As
$\varphi(V_{2k+1})=v_{2k+1}\ne0$, the element $V_{2k+1}$ is invertible in $\mathcal O$, so
$V_{2k+2}=V_{k+1}/V_{2k+1}\in\mathcal O$ and $\varphi(V_{2k+2})=v_{k+1}/v_{2k+1}=v_{2k+2}$. Then
$V_{2k+3}=-b(b+(-1)^k)-V_{2k+2}\in\mathcal O$ and $\varphi(V_{2k+3})=v_{2k+3}$ by (R2).

Applying $\varphi$ to $H_n(P_2(x;b))=\prod_{j=0}^{n-1}V_j^{\,n-j}$, which is~\eqref{A:eq:heil}, gives the result.
\end{proof}

\section{Methods A1 and A2: grafting first, criterion second}

These methods give one law for each integer $t\ge1$, the slope. A1 is the case $t=1$, the simplest and the most frequent one;
A2 is the extension to $t\ge2$. The proof is the same.

\begin{MTheorem}[slope $1$]\label{A:th:A1}
Let $c_2,\dots,c_r$ be even, and suppose that
\begin{equation}\label{A:eq:slope1}
c_1+c_2-c_1^{\,2}\equiv2\pmod4\qquad\text{and}\qquad c_{2k+1}\equiv c_{2k+2}\pmod4\quad(k\ge1).
\end{equation}
Then $\nu_2(H_n(G))=n-1$ for every $n\ge1$. In particular $H_n(G)\ne0$ for every $n\ge1$.
\end{MTheorem}

The first condition is $c_1+c_2\equiv3\pmod4$ if $c_1$ is odd, and $c_1+c_2\equiv2\pmod4$ if $c_1$ is even.

\begin{MTheorem}[slope $t\ge2$]\label{A:th:A2}
Let $c_2,\dots,c_r$ be even, and let $t\ge2$ be an integer such that
\begin{enumerate}
\item[(1)] $c_1+c_2-c_1^{\,2}\equiv2^t\pmod{2^{t+1}}$;
\item[(2)] $c_{j+1}\equiv c_1c_j\pmod{2^t}$ for every $j\ge2$;
\item[(3)] for every $k\ge1$,
$$
\begin{cases}
c_{2k+2}\equiv c_1c_{2k+1}\pmod{2^{t+1}}&\text{if $c_1$ is odd},\\
c_{2k+2}-c_1c_{2k+1}\equiv c_{2k+1}-c_1c_{2k}\pmod{2^{t+1}}&\text{if $c_1$ is even}.
\end{cases}
$$
\end{enumerate}
Then $\nu_2(H_n(G))=t(n-1)$ for every $n\ge1$. In particular $H_n(G)\ne0$ for every $n\ge1$.
\end{MTheorem}

\subsection{The common proof}

Both theorems follow from the next proposition, which also shows that their conditions are necessary.

\begin{Proposition}\label{A:prop:F}
Let $c_2,\dots,c_r$ be even, $\rho\ne1$ and $\rho\ne1+x$. Put
\begin{equation}\label{A:eq:P}
P=\sum_{j\ge0}p_jx^j,\qquad p_0=c_1+c_2-c_1^{\,2},\qquad p_j=c_{j+2}-c_1c_{j+1}\quad(j\ge1).
\end{equation}
Then $P\ne0$ and all the $p_j$ are even. Let $t=\min_j\nu_2(p_j)\ge1$, and let $Q=\sum_jq_jx^j\in\F_2[x]$ be the reduction of
$P/2^t$ modulo~$2$. Then $\nu_2(H_n(G))\ge t(n-1)$ for every $n\ge1$, and
\begin{equation}\label{A:eq:congF}
\nu_2\bigl(H_n(G)\bigr)=t(n-1)\ \text{ for every }n\ge1
\iff
q_0=1\ \text{ and }
\begin{cases}
q_{2j}=q_{2j-1}\ (j\ge1)&\text{if $c_1$ is even},\\
q_{2j}=0\ (j\ge1)&\text{if $c_1$ is odd}.
\end{cases}
\end{equation}
\end{Proposition}

\begin{proof}
\emph{The polynomial $P$.} The $p_j$ are even, since $c_1-c_1^{\,2}$ and $c_2,\dots,c_r$ are. If $P=0$, then
$c_{j+2}=c_1^{\,j}c_2$ for $j\ge1$; as $\rho$ is a polynomial, $c_1=0$ or $c_2=0$, and $p_0=0$ gives $\rho=1$ or $\rho=1+x$,
which are excluded.

\emph{Grafting.} Since $1/G=1-c_1x+\cdots$, we can write
$$
\frac1G=U-x^2f_1,\qquad U=1-c_1x,\qquad f_1\in\Z[[x]],
$$
and Lemma~\ref{A:lem:graft} gives
\begin{equation}\label{A:eq:graftH}
H_n(G)=H_{n-1}(f_1)\qquad(n\ge1).
\end{equation}

\emph{A Mahler equation for $f_1$.} Since $\rho(x)/G(x)=1/G(x^2)$, we have
$$
\rho(x)\bigl(U(x)-x^2f_1(x)\bigr)=U(x^2)-x^4f_1(x^2),
$$
that is
$$
f_1=\frac{U(x)\rho(x)-U(x^2)}{x^2\rho(x)}+\frac{x^2}{\rho(x)}f_1(x^2).
$$
In $U(x)\rho(x)-U(x^2)=(1-c_1x)\rho(x)-1+c_1x^2$ the terms of degree $0$ and~$1$ vanish, the coefficient of $x^2$
is $c_2-c_1^{\,2}+c_1=p_0$, and that of $x^{j+2}$, $j\ge1$, is $c_{j+2}-c_1c_{j+1}=p_j$. Hence
\begin{equation}\label{A:eq:f1}
f_1=\frac P\rho+\frac{x^2}\rho\,f_1(x^2),\qquad \frac1\rho\in\Z[[x]].
\end{equation}

\emph{The factor $2^t$.} We claim that $2^t$ divides~$f_1$. Otherwise let $m$ be the least index of a coefficient of
$f_1$ not divisible by~$2^t$. As $2^t$ divides $P/\rho$, \eqref{A:eq:f1} gives
$f_1\equiv(x^2/\rho)f_1(x^2)\pmod{2^t}$, and modulo~$2^t$ the right-hand side has only terms of degree
$\ge2m+2>m$, a contradiction. So $f_1=2^tg$ with $g\in\Z[[x]]$, and~\eqref{A:eq:graftH} becomes
\begin{equation}\label{A:eq:contentF}
H_n(G)=2^{\,t(n-1)}H_{n-1}(g)\qquad(n\ge1).
\end{equation}
This gives the inequality, and equality holds for every $n\ge1$ if and only if $H_m(\bar g)=1$ for every
$m\ge1$. Dividing~\eqref{A:eq:f1} by $2^t$ and reducing modulo~$2$,
\begin{equation}\label{A:eq:gF}
\bar g=\frac Q{\bar\rho}+\frac{x^2}{\bar\rho}\,\bar g(x^2).
\end{equation}

\emph{The criterion.} By hypothesis $\bar\rho=1$ if $c_1$ is even and $\bar\rho=1+x$ if $c_1$ is odd. In both
cases Lemma~\ref{A:lem:collapse} applies with $\beta=x^2/\bar\rho$, and the condition is $T(Q/\bar\rho)=1$.
By~\eqref{A:eq:Trules},
$$
T(Q)=q_0+\sum_{j\ge1}(q_{2j-1}+q_{2j})x^{2j},\qquad
T\Bigl(\frac Q{1+x}\Bigr)=Q\ev=\sum_{j\ge0}q_{2j}x^{2j},
$$
and the condition is~\eqref{A:eq:congF}.
\end{proof}

\begin{proof}[Proof of Theorems~\ref{A:th:A1} and~\ref{A:th:A2}]
The conditions of both theorems exclude $\rho=1$ and $\rho=1+x$, for which $p_0=0$. We show that, for a given $t\ge1$, the
conditions (1), (2), (3) of Theorem~\ref{A:th:A2} mean that $t$ is the integer of Proposition~\ref{A:prop:F} and that the right-hand
side of~\eqref{A:eq:congF} holds. Condition~(1) says that $\nu_2(p_0)=t$. Condition~(2), with $j+1$ in place of~$j$, says that
$2^t$ divides $p_j$ for every $j\ge1$. Together they say that $t=\min_j\nu_2(p_j)$ and $q_0=1$. Then~(3) says that
$p_{2k}\equiv0\pmod{2^{t+1}}$ if $c_1$ is odd, and $p_{2k}\equiv p_{2k-1}\pmod{2^{t+1}}$ if $c_1$ is even, that is $q_{2k}=0$ and
$q_{2k}=q_{2k-1}$ respectively. This proves Theorem~\ref{A:th:A2}.

Let $t=1$. Then (1) is the first condition of~\eqref{A:eq:slope1}, and (2) holds because $c_2,\dots,c_r$ are even. If $c_1$ is
even, then $c_1c_i\equiv0\pmod4$ for $i\ge2$, and (3) reads $c_{2k+2}\equiv c_{2k+1}\pmod4$. If $c_1$ is odd, then
$c_1c_{2k+1}\equiv c_{2k+1}\pmod4$, since $c_1-1$ and $c_{2k+1}$ are even, and (3) reads again
$c_{2k+2}\equiv c_{2k+1}\pmod4$. This proves Theorem~\ref{A:th:A1}.
\end{proof}

\begin{Remark}
The conditions are necessary: if $c_2,\dots,c_r$ are even and $\nu_2(H_n(G))=t'(n-1)$ for every $n\ge1$, with an integer~$t'$,
then $t'=t$, and the conditions hold. Indeed $\rho\ne1,1+x$, since $H_2(G)\ne0$, and $t'\ge t$ by Proposition~\ref{A:prop:F}. If
$t'>t$, then by~\eqref{A:eq:contentF} all the $H_m(\bar g)$ with $m\ge1$ vanish. But $\bar g\ne0$ by~\eqref{A:eq:gF}, since $Q\ne0$, and
$H_{m+1}(\bar g)=1$ if $m$ is the order of~$\bar g$. So $t'=t$, and~\eqref{A:eq:congF} applies.
\end{Remark}

\subsection{Examples for slope \texorpdfstring{$1$}{1}}

In the examples, $P$, $Q$ and $\bar g$ are those of Proposition~\ref{A:prop:F} and its proof.

\begin{Example}[$c_1$ odd: Thue--Morse]
$\rho=1-x$, $G=\sum_n(-1)^{s(n)}x^n$. Here $c_1+c_2=-1\equiv3\pmod4$ and the other coefficients are~$0$, so
$\nu_2(H_n(G))=n-1$ for every $n\ge1$; this is the known Lemma~\ref{A:lem:TM}. We have $P=-2$, $Q=1$, and
$$
\bar g=\frac1{1+x}+\frac{x^2}{1+x}\,\bar g(x^2)=1+x+x^4+x^5+x^6+x^7+x^8+x^9+x^{12}+\cdots .
$$
The determinants $H_1,\dots,H_8$ are $1,\,-2,\,4,\,8,\,-16,\,-32,\,-64,\,128$.
\end{Example}

\begin{Example}[$c_1$ even]
$\rho=1+2x+2x^3+2x^4$, $G=1+2x+2x^2+6x^3+4x^4+8x^5+\cdots$. Here $c_1+c_2=2$ and $c_3=c_4=2$, so
$\nu_2(H_n(G))=n-1$ for every $n\ge1$. We have $P=-2+2x-2x^2-4x^3$, $Q=1+x+x^2$, and
$$
\bar g=1+x+x^2+x^2\,\bar g(x^2)=1+x+x^4+x^{10}+x^{22}+\cdots .
$$
The determinants $H_1,\dots,H_5$ are $1$, $-2$, $-4$, $264=2^3\cdot33$, $-2576=-2^4\cdot161$.
\end{Example}

\begin{Remark}
Neither condition of~\eqref{A:eq:slope1} can be dropped. For $\rho=1+4x$ the first one fails, and $H_2(G)=-12$. For
$\rho=1+x+2x^2+2x^3$ the first one holds, but $c_3\not\equiv c_4\pmod4$, and $H_3(G)=-8$.
\end{Remark}

\subsection{Examples for slope \texorpdfstring{$t\ge2$}{t >= 2}}

\begin{Example}[$c_1$ odd, every slope]
$\rho=1+x+2^tx^2$ with $t\ge2$. Here $c_1+c_2-c_1^{\,2}=2^t$, and (2) and (3) hold, since $c_1c_2=2^t$ and $c_j=0$ for $j\ge3$. Hence
$\nu_2(H_n(G))=t(n-1)$ for every $n\ge1$. We have $P=2^t(1-x)$ and $Q=1+x$. For $t=2$, $\rho=1+x+4x^2$ and
$$
G=1+x+5x^2+x^3+9x^4+5x^5+\cdots,\qquad f_1=4-8x-4x^2+36x^3-28x^4-\cdots,
$$
and $H_1,\dots,H_5$ are $1$, $4$, $-80=-2^4\cdot5$, $-576=-2^6\cdot9$, $28928=2^8\cdot113$. For $t=3$,
$\rho=1+x+8x^2$, and $H_1,\dots,H_4$ are $1$, $8$, $-576=-2^6\cdot9$, $-25088=-2^9\cdot49$.
\end{Example}

\begin{Example}[$c_1$ even]
$\rho=1+4x+4x^3+4x^4$, $t=2$. Condition (1) is $4-16=-12\equiv4\pmod8$. All the $c_i$ are divisible by~$4$, so (2) holds. In (3),
$c_1c_i\equiv0\pmod8$, and the condition is $c_{2k+2}\equiv c_{2k+1}\pmod8$, which holds since $c_3=c_4$. Hence
$\nu_2(H_n(G))=2(n-1)$ for every $n\ge1$. We have $P=-12+4x-12x^2-16x^3$, $Q=1+x+x^2$, and
$$
G=1+4x+4x^2+20x^3+8x^4+32x^5+\cdots,\qquad \bar g=1+x+x^2+x^2\,\bar g(x^2)=1+x+x^4+x^{10}+\cdots .
$$
The determinants $H_1,\dots,H_5$ are $1$, $-12=-2^2\cdot3$, $80=2^4\cdot5$, $67648=2^6\cdot1057$,
$-3462912=-2^8\cdot13527$.
\end{Example}

\section{Method A3: the recurrence of the \texorpdfstring{$J$}{J}-fraction, read \texorpdfstring{$2$}{2}-adically}

\begin{MTheorem}\label{A:th:A3}
Let $\rho=1+cx$ with $c\in\Z\setminus\{0,1\}$, so that $G=P_2(x;c)$. Then, for every $n\ge1$,
\begin{equation}\label{A:eq:C}
\nu_2\bigl(H_n(G)\bigr)=(n-1)\,\nu_2\bigl(c(c-1)\bigr),
\end{equation}
and in particular $H_n(G)\ne0$.
\end{MTheorem}

\begin{proof}
We construct over $K=\Q$ a sequence $(v_j)$ satisfying the hypotheses of Proposition~\ref{A:prop:fix}. The only
arithmetic used is that, for every integer~$c$,
\begin{equation}\label{A:eq:parity}
c(c+1)\ \text{and}\ c(c-1)\ \text{are even},\qquad 1+c+c^2\ \text{is odd}.
\end{equation}
Put $v_0=1$ and $v_1=-c(c-1)$, which is nonzero. Rule (R1) with $k=0$ gives $v_2=v_1/v_1=1$, and (R2) with $k=0$
gives $v_3=-c(c+1)-1=-(1+c+c^2)$, which is odd.

Let $k\ge1$ and suppose that $v_2,\dots,v_{2k+1}$ have been constructed and are $2$-adic units (rational numbers
of $2$-adic valuation~$0$). Since $2\le k+1\le2k+1$, rule (R1) defines $v_{2k+2}=v_{k+1}/v_{2k+1}$, a quotient of
two units, hence a unit. Rule (R2) defines $v_{2k+3}=-c(c+(-1)^k)-v_{2k+2}$, the sum of an even integer and a
unit, hence a unit. By induction the sequence $(v_j)$ is defined for all $j$, satisfies~\eqref{A:eq:R}, and
$$
\nu_2(v_0)=0,\qquad \nu_2(v_1)=\nu_2(c(c-1)),\qquad \nu_2(v_j)=0\quad(j\ge2).
$$
In particular no $v_j$ is zero. By Proposition~\ref{A:prop:fix}, $H_n(G)=\prod_{j=0}^{n-1}v_j^{\,n-j}\ne0$, and
in this product only $v_1$, with exponent $n-1$, contributes to the $2$-adic valuation.
\end{proof}

\begin{Remark}\label{A:rem:C}
The nonvanishing $H_n(G)\ne0$ is due to Badziahin, for every rational $c\ne0,1$ \cite[Thm.~1.6]{Bad}; what
Theorem~\ref{A:th:A3} adds is the $2$-adic valuation, which follows easily from his recurrence.
The case $c=-1$ is known: it is Lemma~\ref{A:lem:TM}, and the oddness of the $v_j$ $(j\ge2)$ is then
\cite[Thm.~2.7]{p91}.
The slope is $\nu_2(c)$ for $c$ even and $\nu_2(c-1)$ for $c$ odd. The two excluded values are degenerate: $G=1$ for
$c=0$ and $G=1/(1-x)$ for $c=1$, and $H_n(G)=0$ for $n\ge2$.
\end{Remark}

\begin{Example}
$c=2$, $G=\sum_n2^{s(n)}x^n=1+2x+2x^2+4x^3+2x^4+4x^5+4x^6+8x^7+\cdots$, and $\nu_2(H_n(G))=n-1$ for every
$n\ge1$. The recurrence~\eqref{A:eq:R} gives
$$
(v_j)_{j\ge0}=1,\ -2,\ 1,\ -7,\ -\tfrac17,\ -\tfrac{13}7,\ \tfrac{49}{13},\ -\tfrac{127}{13},\ \dots
$$
and, for instance, $H_4(G)=v_1^3v_2^2v_3=(-8)(-7)=56$. The determinants $H_1,\dots,H_6$ are
$1$, $-2$, $4$, $56=2^3\cdot7$, $-112=-2^4\cdot7$, $-416=-2^5\cdot13$.
\end{Example}

\begin{Example}
$c=5$, $G=\sum_n5^{s(n)}x^n$. Here $c(c-1)=20$, so $\nu_2(H_n(G))=2(n-1)$ for every $n\ge1$. The recurrence gives
$$
(v_j)_{j\ge0}=1,\ -20,\ 1,\ -31,\ -\tfrac1{31},\ -\tfrac{619}{31},\ \tfrac{961}{619},\ \dots
$$
and $H_1,\dots,H_5$ are $1$, $-20=-2^2\cdot5$, $400=2^4\cdot25$, $248000=2^6\cdot3875$,
$-4960000=-2^8\cdot19375$.
\end{Example}

\section{Method A4: the recurrence of the \texorpdfstring{$J$}{J}-fraction, read modulo an odd prime}

\begin{MTheorem}\label{A:th:A4}
Let $p$ be an odd prime, and suppose that
\begin{equation}\label{A:eq:condA4}
c_1^{\,2}\equiv-1\pmod p\qquad\text{and}\qquad c_i\equiv0\pmod p\quad(i\ge2),
\end{equation}
that is, $\rho\equiv1+cx\pmod p$ with $c^2\equiv-1\pmod p$. Then $H_n(G)$ is prime to~$p$ for every $n\ge1$; in particular
$H_n(G)\neq0$.
\end{MTheorem}

Such a $c_1$ exists if and only if $p\equiv1\pmod4$. The degree of $\rho$ is arbitrary, and there is no condition modulo~$2$.

\begin{proof}
The class of $H_n(G)$ modulo $p$ is the Hankel determinant of order $n$ of the reduction of $G$ modulo~$p$. As
$G=\prod_{k\ge0}\rho(x^{2^k})$, this reduction depends only on $\rho$ modulo~$p$; by~\eqref{A:eq:condA4} it is
$P_2(x;c)\in\F_p[[x]]$, where $c\in\F_p$ is the class of~$c_1$, and $c^2=-1$. We show more generally that
$H_n(P_2(x;c))\ne0$ whenever $c$ is an element of a field $K$ of characteristic $\ne2$ with $c^2=-1$; the theorem
is the case $K=\F_p$. We have $c^{-1}=-c$, $c\ne0$, and $c\ne\pm1$, because $c=\pm1$ would
give $1=-1$. By Proposition~\ref{A:prop:fix} it suffices to construct a sequence of nonzero $v_j\in K$ with
$v_0=1$, $v_1=-c(c-1)$, satisfying~\eqref{A:eq:R}. The right-hand side of (R2) is
$$
C\ev:=-c(c+1)=1-c\quad(k\text{ even}),\qquad C\od:=-c(c-1)=1+c\quad(k\text{ odd}),
$$
and
\begin{equation}\label{A:eq:Cs}
c\,C\ev=c-c^2=1+c=C\od .
\end{equation}

We construct $v_{2k+2}$ and $v_{2k+3}$ successively for $k=0,1,2,\dots$ by (R1) and (R2), and prove by induction
on $k\ge0$ that $v_0,\dots,v_{2k+1}$ are nonzero and that
\begin{equation}\label{A:eq:inv}
v_{2k+1}=\begin{cases}
v_{k+1}&\text{if }k\equiv0\pmod4,\\
-c&\text{if }k\equiv1\pmod4,\\
c\,v_{k+1}&\text{if }k\equiv2\pmod4,\\
1&\text{if }k\equiv3\pmod4.
\end{cases}
\end{equation}
For $k=0$: $v_0=1$, $v_1=C\od=1+c\ne0$, and~\eqref{A:eq:inv} reads $v_1=v_1$.

Assume the assertion for all indices up to~$k$. As $v_{2k+1}\ne0$, rule (R1) defines
$v_{2k+2}=v_{k+1}/v_{2k+1}$; it is nonzero since $k+1\le2k+1$. Rule (R2) then defines $v_{2k+3}$. We verify
\eqref{A:eq:inv} for $k+1$.

\smallskip
\emph{Case $k\equiv0\pmod4$.} Here $v_{2k+1}=v_{k+1}$, so $v_{2k+2}=1$ and $v_{2k+3}=C\ev-1=-c$.

\smallskip
\emph{Case $k\equiv1\pmod4$.} Here $v_{2k+1}=-c$, so $v_{2k+2}=v_{k+1}/(-c)=c\,v_{k+1}$ and
$v_{2k+3}=C\od-c\,v_{k+1}$. Put $m=(k-1)/2$, which is even and smaller than~$k$. Rule (R2) for $m$ reads
$v_{k+1}+v_{k+2}=C\ev$. Hence, by~\eqref{A:eq:Cs}, $v_{2k+3}=c\,(C\ev-v_{k+1})=c\,v_{k+2}$.

\smallskip
\emph{Case $k\equiv2\pmod4$.} Here $v_{2k+1}=c\,v_{k+1}$, so $v_{2k+2}=c^{-1}=-c$ and $v_{2k+3}=C\ev+c=1$.

\smallskip
\emph{Case $k\equiv3\pmod4$.} Here $v_{2k+1}=1$, so $v_{2k+2}=v_{k+1}$ and $v_{2k+3}=C\od-v_{k+1}$. Now
$m=(k-1)/2$ is odd and smaller than~$k$, and rule (R2) for $m$ reads $v_{k+1}+v_{k+2}=C\od$. Hence
$v_{2k+3}=v_{k+2}$.

\smallskip
This is~\eqref{A:eq:inv} for $k+1$ in each case. Moreover $v_{2k+3}$ is one of $-c$, $1$, $c\,v_{k+2}$, $v_{k+2}$,
and $v_{k+2}\ne0$ because $k+2\le2k+2$; so $v_{2k+3}\ne0$. The induction is complete, and
Proposition~\ref{A:prop:fix} gives $H_n(P_2(x;c))\ne0$.
\end{proof}

\begin{Proposition}\label{A:prop:units}
Let $K$ be a field of characteristic $\ne2$ and let $c\in K$ with $c^2=-1$. The sequence $(v_j)$
constructed in the proof of Theorem~\ref{A:th:A4} satisfies $v_0=1$, $v_1=1+c$ and $v_j\in\{1,c,-c\}$ for every
$j\ge2$. Consequently, for every $n\ge1$,
$$
H_n(P_2(x;c))=\varepsilon_n\,(1+c)^{n-1}\qquad\text{with }\varepsilon_n\in\{1,-1,c,-c\}.
$$
\end{Proposition}

\begin{proof}
We have seen that $v_1=1+c$ and $v_2=1$. For $j\ge3$, the preceding proof gives, besides
\eqref{A:eq:inv}, $v_{2k+2}=1$, $c\,v_{k+1}$, $-c$, $v_{k+1}$ for $k\equiv0,1,2,3\pmod4$ respectively. By
induction it suffices to look at the products $c\,v_{k+1}$, which occur for $k\equiv1$ and $k\equiv2$. If
$k\equiv1$, then $k+1=2m+2$ with $m$ even, so $v_{k+1}\in\{1,-c\}$; if $k\equiv2$, then $k+1=2m+1$ with $m$ odd,
so $v_{k+1}\in\{-c,1\}$ by~\eqref{A:eq:inv}. In both cases $c\,v_{k+1}\in\{c,1\}$. The last assertion follows from
Proposition~\ref{A:prop:fix}, since $\{1,-1,c,-c\}$ is a group.
\end{proof}

\begin{Remark}\label{A:rem:bacher}
For $K=\Q(i)$, $c=i$, this concerns the series $\prod_{k\ge0}(1+ix^{2^k})$, for whose Hankel determinants an
iterative formula was proved by Bacher \cite{B06a,B06b} (quoted from \cite[\S2]{p91}). Theorem~\ref{A:th:A4} is the
reduction of the case $c=i$ under the ring homomorphisms $\Z[i]\to\F_p$: the determinant is a unit times
$(1+i)^{n-1}$, and $1+i$ divides~$2$, hence is invertible modulo every odd prime.
\end{Remark}

\begin{Example}
$p=5$, $c=2$: indeed $2^2=4\equiv-1\pmod5$. So the Hankel determinants of $\sum_n2^{s(n)}x^n$ are never
divisible by~$5$. Modulo~$5$,
$$
(v_j)_{j\ge0}=1,3,1,3,2,1,3,1,2,1,1,3,1,2,3,1,\dots
$$
and $(H_n)_{n\ge1}=1,3,4,1,3,4,1,4,2,1,\dots$; compare the exact values $1,-2,4,56,-112,-416$ of method~A3. The
same series thus has two proofs that $H_n\neq0$, at $p=2$ and at $p=5$.
\end{Example}

\begin{Example}
$p=13$, $c=5$: indeed $5^2=25\equiv-1\pmod{13}$. So the Hankel determinants of $\sum_n5^{s(n)}x^n$ are never
divisible by~$13$. Modulo~$13$,
$$
(v_j)_{j\ge0}=1,6,1,8,5,1,8,1,5,1,1,8,1,5,8,1,\dots
$$
and $(H_n)_{n\ge1}=1,6,10,12,7,3,1,9,2,12,\dots$ (for instance $H_2=-20\equiv6$).
\end{Example}

\begin{Example}[degree $2$]\label{A:ex:A4deg2}
$\rho=1+2x+5x^2$, $p=5$: here $c_1=2$ and $c_2=5\equiv0\pmod5$, so the Hankel determinants of
$G=1+2x+7x^2+4x^3+17x^4+14x^5+\cdots$ are never divisible by~$5$. The determinants $H_1,\dots,H_6$ are
$$
1,\quad 3,\quad -196=-2^2\cdot7^2,\quad 16=2^4,\quad 251968=2^6\cdot31\cdot127,\quad -60143616=-2^{11}\cdot3^2\cdot13\cdot251 .
$$
Modulo~$5$ they are $1,3,4,1,3,4$, as for $\rho=1+2x$. None of the other theorems applies to this~$\rho$.
\end{Example}

\section{Methods A14a and A14b: three grafts, and a law with excess \texorpdfstring{$2$}{2}}\label{A:sec:A14}

Here $\bar\rho=1+x+x^2+x^3=(1+x)^3$, which is new. Three grafts are needed, the H-fraction modulo~$2$ has gaps of length~$4$, and in the middle of a gap the determinants must be known
modulo~$8$: this is the new step (Lemma~\ref{A:lem:A14mod8}). One computation, with a parameter~$\varepsilon$, treats the two classes. The symbols of this section have new meanings, except the
following ones: $p_m$, $V=(1+y)^2x^3+y(1+x^2)$, its roots $x_1,x_2,x_3$, $\Tr$, $\mu=y/(1+y)^2$, $\lambda=1/\mu$, $z=1/x$, $e=y/(1+y)$ and
$\Pi(w)=w+\mu w^2+\mu^2w^4$, and the ring $R$, are those of Section~\ref{A:sec:tools}. For $S=\sum_ks_kx^k\in\F_2((x))$ we use $S^{[0]}=\sum_ks_{2k}x^k$,
$S^{[1]}=\sum_ks_{2k+1}x^k$ and
$$
S_{(r)}=\sum_ks_{4k+r}x^k\qquad(0\le r\le3),
$$
so that $S_{(0)}=(S^{[0]})^{[0]}$, $S_{(1)}=(S^{[1]})^{[0]}$, $S_{(2)}=(S^{[0]})^{[1]}$ and $S_{(3)}=(S^{[1]})^{[1]}$.

\subsection{The two theorems}

Put $v_m=\mu\,(p_{m-2}+p_{m-3})$ for $m\in\Z$. For $i\ge1$ write $i=4j+r$ with $0\le r\le3$, and define $T_i,A_i,B_i\in\F_2[\mu,\mu^{-1}]$ by
\begin{equation}\label{A:A14:eq:AB}
\renewcommand{\arraystretch}{1.2}
\begin{array}{c|l|l}
r&T_i&B_i\\ \hline
0&v_{2j-2}+p_{j-2}&v_{2j-2}\\
1&v_{2j-1}&v_{2j-2}+p_{j-2}\\
2&v_{2j-1}+p_{j-1}&v_{2j-1}+p_{j-1}+p_{j-2}\\
3&v_{2j}&v_{2j-1}+p_{j-1}
\end{array}
\qquad\qquad A_i=\mu\,p_{i-5}+\mu^4\,(p_{i-6}+p_{i-7})^2+\Pi(T_i).
\end{equation}
The first values are
\begin{equation}\label{A:A14:eq:values}
\renewcommand{\arraystretch}{1.2}
\begin{array}{c|cccccccc}
i&1&2&3&4&5&6&7&8\\ \hline
A_i&\mu&\mu&1+\mu&1+\mu&\mu&1+\mu+\mu^4&\mu+\mu^4&1+\mu^3+\mu^4+\mu^8\\
B_i&1&1&1&1&1&1&1&\mu
\end{array}
\end{equation}

\renewcommand{\theMTheorem}{A14a}
\begin{MTheorem}\label{A:th:A14a}
Let $\rho=1-x-x^2-x^3+2x^4+4\tau$, with $\tau=\sum_{i\ge1}\tau_ix^i\in\Z[x]$.
\begin{enumerate}
\item[(i)] For every $n\ge1$, $\nu_2(H_n(G))=n-3$ if $n\equiv3,4\pmod6$, $\nu_2(H_n(G))\ge n-2$ if $n\equiv2,5\pmod6$, and $\nu_2(H_n(G))\ge n-1$ if $n\equiv0,1\pmod6$.
\item[(ii)] The law
\begin{equation}\label{A:eq:lawA14}
\nu_2\bigl(H_n(G)\bigr)=\begin{cases}n-1&\text{if }n\equiv0,1\pmod6,\\ n-2&\text{if }n\equiv2,5\pmod6,\\ n-3&\text{if }n\equiv3,4\pmod6\end{cases}
\end{equation}
holds for every $n\ge1$ if and only if
\begin{equation}\label{A:A14:eq:conda}
\sum_{i\ge1}\bar\tau_i\,A_i=1+\mu\qquad\text{and}\qquad\sum_{i\ge1}\bar\tau_i\,B_i=1\qquad\text{in }\F_2[\mu,\mu^{-1}] .
\end{equation}
\end{enumerate}
\end{MTheorem}

\renewcommand{\theMTheorem}{A14b}
\begin{MTheorem}\label{A:th:A14b}
Let $\rho=1+x+x^2-x^3+2x^4+4\tau$, with $\tau=\sum_{i\ge1}\tau_ix^i\in\Z[x]$. Then \textup{(i)} of Theorem~\textup{\ref{A:th:A14a}} holds, and the law~\eqref{A:eq:lawA14} holds for every $n\ge1$
if and only if
\begin{equation}\label{A:A14:eq:condb}
\sum_{i\ge1}\bar\tau_i\,A_i=\mu\qquad\text{and}\qquad\sum_{i\ge1}\bar\tau_i\,B_i=1\qquad\text{in }\F_2[\mu,\mu^{-1}] .
\end{equation}
\end{MTheorem}

When the law holds, $H_n(G)\ne0$ for every $n\ge1$. Each of the conditions is a system of linear equations over $\F_2$ on the~$\bar\tau_i$, one for each power of~$\mu$; so in these classes the law
depends only on $\rho$ modulo~$8$. By~\eqref{A:A14:eq:values},
$$
A_4=1+\mu,\qquad B_4=1,\qquad A_1+A_2+A_5=\mu,\qquad B_1+B_2+B_5=1 .
$$
So the conditions of the two theorems have a common form: if
\begin{equation}\label{A:A14:eq:theta}
\theta=\sum_{i\ge1}\theta_ix^i=\begin{cases}\bar\tau+x^4&\text{for A14a},\\ \bar\tau+x+x^2+x^5&\text{for A14b},\end{cases}
\end{equation}
then \eqref{A:A14:eq:conda}, respectively~\eqref{A:A14:eq:condb}, means that
\begin{equation}\label{A:A14:eq:cond}
\sum_{i\ge1}\theta_i\,A_i=0\qquad\text{and}\qquad\sum_{i\ge1}\theta_i\,B_i=0 .
\end{equation}

\begin{Corollary}\label{A:cor:A14deg7}
Let $\rho=1+c_1x+\cdots+c_7x^7\in\Z[x]$ belong to one of the two classes modulo~$4$ of the next table. Then the law~\eqref{A:eq:lawA14} holds for every $n\ge1$ if and only if the congruences of
the last column hold modulo~$8$.
$$
\renewcommand{\arraystretch}{1.15}
\begin{array}{c|c|l}
&\rho\text{ modulo }4&\text{conditions modulo }8\\ \hline
\text{A14a}&1-x-x^2-x^3+2x^4&c_1+c_2+c_5+c_7\equiv6,\quad c_3+c_4+c_7\equiv5,\quad c_6+c_7\equiv0\\
\text{A14b}&1+x+x^2-x^3+2x^4&c_1+c_2+c_5+c_7\equiv6,\quad c_3+c_4+c_7\equiv1,\quad c_6+c_7\equiv0
\end{array}
$$
\end{Corollary}

\begin{proof}
Here $\theta_i=0$ for $i\ge8$. By~\eqref{A:A14:eq:values}, the second equation of~\eqref{A:A14:eq:cond} is $\theta_1+\cdots+\theta_7=0$, and the coefficients of $\mu^0$, $\mu^1$ and $\mu^4$ in the first
one are $\theta_3+\theta_4+\theta_6$, $\theta_1+\cdots+\theta_7$ and $\theta_6+\theta_7$. So~\eqref{A:A14:eq:cond} is equivalent to
$$
\theta_6+\theta_7=0,\qquad\theta_3+\theta_4+\theta_7=0,\qquad\theta_1+\theta_2+\theta_5+\theta_7=0 .
$$
By~\eqref{A:A14:eq:theta}, $\tau_6+\tau_7$ is even in both cases; $\tau_3+\tau_4+\tau_7$ is odd for A14a and even for A14b; $\tau_1+\tau_2+\tau_5+\tau_7$ is even for A14a and odd for A14b. Finally
$c_6+c_7=4(\tau_6+\tau_7)$ and $c_3+c_4+c_7=1+4(\tau_3+\tau_4+\tau_7)$ in both cases, and $c_1+c_2+c_5+c_7=\mp2+4(\tau_1+\tau_2+\tau_5+\tau_7)$, with the sign $-$ for A14a and $+$ for A14b.
\end{proof}

\subsection{Hankel determinants modulo \texorpdfstring{$8$}{8} inside a gap}

\begin{Lemma}\label{A:lem:A14mod8}
Let $F\in\Z[[x]]$, let $\Gamma$ be a lift to $\Z$ of the H-fraction of $\bar F$ over $\F_2$, write $F=\Gamma+2\Delta$, let $j$ be such that $k_j\ge3$, put $s=s_j$, and let $t\in\{2,k_j-1\}$. Then
$$
H_{s+t}(F)\equiv4\,(\alpha\gamma+\beta)\pmod8,\qquad
\alpha=[x^s]\bigl(Q_j\bar\Delta^{[0]}\bigr),\quad\beta=[x^s]\bigl(Q_j\bar\Delta^{[1]}\bigr),\quad\gamma=[x^{s+1}]\bigl(Q_j\bar\Delta^{[0]}\bigr).
$$
\end{Lemma}

\begin{proof}
Let $m=s+t$, and let $M$ and $N$ be the Hankel matrices of order $m$ of $\Gamma$ and~$\Delta$. We write $\det(M+X N)=\sum_kd_kX^k$ in $\Z[X]$; then
$H_m(F)=\det(M+2N)=\sum_k2^kd_k$.

\emph{Over $\Q$.} Let $\widetilde Q_j=\sum_lb_lx^l$ and $\widetilde P_j$ be the denominator and the numerator of the convergent of index~$j$ of the lift~$\Gamma$. By~\cite[Lem.~2.3]{HanStern},
$\deg\widetilde Q_j\le s$, $\widetilde Q_j(0)=1$, $\deg\widetilde P_j<s$ and $\widetilde Q_j\Gamma-\widetilde P_j\in x^{2s+k_j}\Q[[x]]$. For $a=0,1$ let $w^{(a)}\in\Q^m$ be the vector with the entries
$w^{(a)}_l=b_{s+a-l}$, $0\le l\le m-1$. As $s+1\le m-1$, the entry of index $i$ of $Mw^{(a)}$ is $[x^{s+a+i}]\bigl(\widetilde Q_j\Gamma\bigr)=[x^{s+a+i}]\bigl(\widetilde Q_j\Gamma-\widetilde P_j\bigr)$. It is zero, since
$s+a+i\le s+1+(s+t-1)<2s+k_j$. The vectors $w^{(0)}$ and $w^{(1)}$ are independent, because $w^{(a)}_{s+a}=1$ and $w^{(a)}_l=0$ for $l>s+a$. So $M$ has rank at most $m-2$. Hence
$d_0=\det M=0$ and $d_1=\operatorname{tr}(\operatorname{adj}(M)N)=0$, and $H_m(F)\equiv4d_2\pmod8$.

\emph{Over $\F_2$.} The number $\bar d_2$ is the coefficient of $X^2$ in $\det(\bar M+X\bar N)$. The reductions $\bar w^{(0)},\bar w^{(1)}$ are independent vectors of the kernel
of~$\bar M$, for the same reason as above. The rank of $\bar M$ is at least $m-2$: if $t=2$, its leading minor of order $s$ is $H_s(\bar F)\ne0$; if $t=k_j-1$, we obtain $\bar M$ when we delete two rows and two columns
of the invertible Hankel matrix of order $s_{j+1}=m+2$. So $\bar w^{(0)},\bar w^{(1)}$ is a basis of the kernel. Let $U$ be an invertible matrix over $\F_2$ with $\bar w^{(0)},\bar w^{(1)}$ as its first
two columns. Then $U^{\mathsf T}\bar MU=\bigl(\begin{smallmatrix}0&0\\0&M'\end{smallmatrix}\bigr)$, with $M'$ invertible of order $m-2$. As $\det U=1$ and $\det M'=1$, and as the first two rows of
$U^{\mathsf T}(\bar M+X\bar N)U$ are divisible by~$X$, we get $\bar d_2=\det K$, where $K$ is the $2\times2$ matrix with the entries $\bar w^{(a)\mathsf T}\bar N\bar w^{(b)}$. Since $\bar N$ is symmetric,
$\bar w^{\mathsf T}\bar N\bar w=\sum_l\bar w_l\bar N_{ll}$ over~$\F_2$, and $\bar N_{ll}=[x^l]\bar\Delta^{[0]}$. So the diagonal entries of $K$ are $\alpha$ and~$\gamma$. The other entry is
$$
\sum_{l,l'}\bar b_{s-l}\,\bar b_{s+1-l'}\,[x^{l+l'}]\bar\Delta=[x^{2s+1}]\bigl(Q_j(x)^2\bar\Delta\bigr)=[x^{2s+1}]\bigl(Q_j(x^2)\bar\Delta\bigr)=\beta .
$$
Hence $\bar d_2=\alpha\gamma+\beta^2=\alpha\gamma+\beta$.
\end{proof}

\subsection{Three grafts, and the criterion}

\begin{Lemma}[three grafts]\label{A:lem:A14graft}
Let $\rho\in\Z[x]$ with $\rho(0)=1$ and $\bar\rho=(1+x)^3$. There are $u_1\in\Z$, $u_2,u_3\in R$, odd $q_1,q_2\in R$ and $f_1,f_2,g\in R[[x]]$ with
\begin{equation}\label{A:A14:eq:grafts}
\frac1G=1+u_1x-x^2f_1,\qquad\frac{q_1}{f_1}=1+u_2x-x^2f_2,\qquad\frac{q_2}{f_2}=1+u_3x-2x^2g,
\end{equation}
$\bar f_1=1+x$ and $\bar f_2=1/(1+x)$. Moreover $H_1(G)=1$, $H_2(G)=q_1$ and
\begin{equation}\label{A:A14:eq:HG}
H_n(G)=q_1^{\,n-1}\,q_2^{\,n-2}\,2^{\,n-3}\,H_{n-3}(g)\qquad(n\ge3).
\end{equation}
\end{Lemma}

\begin{proof}
From $G(x)=\rho(x)G(x^2)$ we get $\bar G=\bar\rho\,\bar G^2$, so $1/\bar G=(1+x)^3=1+x+x^2(1+x)$. This gives $f_1$, with $\bar f_1=1+x$ and $q_1=f_1(0)$ odd. Then
$q_1/f_1\equiv1/(1+x)=1+x+x^2/(1+x)\pmod2$, which gives $f_2$, with $\bar f_2=1/(1+x)$ and $q_2=f_2(0)$ odd. Finally $q_2/f_2\equiv1+x\pmod2$, so the terms of degree at least~$2$ are even, which gives~$g$. By
Lemma~\ref{A:lem:graft}, $H_n(G)=H_{n-1}(f_1)$, $H_m(f_1)=q_1^mH_m(f_1/q_1)=q_1^mH_{m-1}(f_2)$ and $H_m(f_2)=q_2^mH_{m-1}(2g)=q_2^m2^{m-1}H_{m-1}(g)$ for $m\ge1$.
\end{proof}

Let $\Gamma\in\Z[[x]]$ be the unique solution of
\begin{equation}\label{A:A14:eq:Gamma}
(1+x)^3\,\Gamma=(1+x)^2+x^6\,\Gamma^2 ,
\end{equation}
whose coefficients are determined one after the other. Then
\begin{equation}\label{A:A14:eq:cf}
\Gamma=\cfrac1{1+x-\cfrac{x^6}{(1+x)^3-x^6\,\Gamma}} ,
\end{equation}
because $\Gamma\bigl((1+x)\bigl((1+x)^3-x^6\Gamma\bigr)-x^6\bigr)-\bigl((1+x)^3-x^6\Gamma\bigr)=(1+x)\bigl((1+x)^3\Gamma-x^6\Gamma^2-(1+x)^2\bigr)=0$. The series $\bar\Gamma$ is the only solution of
the reduction of~\eqref{A:A14:eq:Gamma} in $\F_2[[x]]$, since another one would differ from it by $(1+x)^3/x^6$.

For $W\in\F_2((x))$ put
\begin{equation}\label{A:A14:eq:L}
\mathcal L_1(W)=\Tr\bigl((z+z^2)\,W_{(0)}+(1+z)\,W_{(3)}\bigr),\qquad\mathcal L_2(W)=\Tr\bigl((z+z^2)\,W_{(2)}+(1+z)\,W_{(3)}\bigr).
\end{equation}

\begin{Lemma}[criterion]\label{A:lem:A14crit}
Let $\rho$ be as in Lemma~\textup{\ref{A:lem:A14graft}}, suppose that $\bar g=\bar\Gamma$, and write $g=\Gamma+2\Delta$ with $\Delta\in R[[x]]$. Let $W\in\F_2((x))$ be such that
$(1+x)^3W-x^6\bar\Delta$ is a polynomial of degree at most~$5$. Then \textup{(i)} of Theorem~\textup{\ref{A:th:A14a}} holds for~$\rho$, and the law~\eqref{A:eq:lawA14} holds for every $n\ge1$ if and only if
\begin{equation}\label{A:A14:eq:crit}
\mathcal L_1(W)=1+y\qquad\text{and}\qquad\mathcal L_2(W)=0 .
\end{equation}
\end{Lemma}

\begin{proof}
Modulo~$8$ we may replace $g$ by a series of $\Z[[x]]$. We iterate~\eqref{A:A14:eq:cf}. Modulo~$2$ we obtain the H-fraction of~$\bar g$, periodic of period~$2$, with
$$
(k_j)_{j\ge0}=(0,4)^*,\qquad U_{2i+1}=1+x,\quad U_{2i+2}=(1+x)^3,\qquad k_{j-1}+k_j+2=6\quad(j\ge1),
$$
and over~$\Z$ a lift of it. So $s_{2i}=6i$ and $s_{2i+1}=6i+1$, and $H_m(g)$ is a $2$-adic unit if and only if $m\equiv0,1\pmod6$. The other $m$ are $6i+2,\dots,6i+5$; they form the gap of
$j=2i+1$, with $k_j=4$. Let $\alpha_i,\beta_i,\gamma_i$ be the numbers $\alpha,\beta,\gamma$ of Lemma~\ref{A:lem:A14mod8} for $j=2i+1$. By this lemma and Lemma~\ref{A:lem:mod4},
$$
H_{6i+2}(g)\equiv H_{6i+5}(g)\equiv2\alpha_i\pmod4,\qquad H_{6i+3}(g)\equiv H_{6i+4}(g)\equiv4(\alpha_i\gamma_i+\beta_i)\pmod8 .
$$
With $m=n-3$ in~\eqref{A:A14:eq:HG}, and with $H_1(G)=1$ and $H_2(G)=q_1$, this proves~(i). It also shows that the law holds for every $n\ge1$ if and only if, for every $i\ge0$, $\alpha_i=1$ and
$\alpha_i\gamma_i+\beta_i=1$, that is, $\alpha_i=1$ and $\beta_i+\gamma_i=1$.

\emph{Generating functions.} Let $\kappa_i$ be the polynomials denoted by $Q_i$ in the proof of Lemma~\ref{A:lem:A7crit}: $\kappa_{-1}=0$, $\kappa_0=1$ and $\kappa_{i+1}=(1+x^2)\kappa_i+x^6\kappa_{i-1}$. Then
$\deg\kappa_i\le3i$, and the computation made there gives
\begin{equation}\label{A:A14:eq:res}
\sum_{i\ge0}\bigl([x^{3i}]\,\kappa_iS\bigr)\,y^i=\frac{\Tr(S)}{(1+y)^2}\qquad(S\in\F_2[[x]]).
\end{equation}
Here $Q_{2i+3}=(1+x)Q_{2i+2}+x^6Q_{2i+1}$, $Q_{2i+2}=(1+x)^3Q_{2i+1}+x^6Q_{2i}$ and $(1+x)Q_{2i}=Q_{2i+1}+x^6Q_{2i-1}$, with $Q_{-1}=0$. Hence $Q_{2i+3}=(1+x)^4Q_{2i+1}+x^{12}Q_{2i-1}$, and
$Q_{2i+1}=(1+x)\,\kappa_i^{\,2}$, since the two sides have the same recurrence and the same first values. So $Q_{2i+1}(x^2)=(1+x^2)\,\kappa_i(x^4)$. For $j=2i+1$ we have $2s_j=12i+2$, and
$$
\begin{aligned}
\alpha_i&=[x^{12i+2}]\bigl((1+x^2)\kappa_i(x^4)\bar\Delta\bigr)=[x^{3i}]\bigl(\kappa_i\,(\bar\Delta_{(0)}+\bar\Delta_{(2)})\bigr),\\
\beta_i&=[x^{12i+3}]\bigl((1+x^2)\kappa_i(x^4)\bar\Delta\bigr)=[x^{3i}]\bigl(\kappa_i\,(\bar\Delta_{(1)}+\bar\Delta_{(3)})\bigr),\\
\gamma_i&=[x^{12i+4}]\bigl((1+x^2)\kappa_i(x^4)\bar\Delta\bigr)=[x^{3i+1}]\bigl(\kappa_i\,(\bar\Delta_{(0)}+x\bar\Delta_{(2)})\bigr).
\end{aligned}
$$
As $\deg\kappa_i\le3i$, we may subtract from $\bar\Delta_{(0)}$ its constant term in the last formula, and then divide by~$x$. Since $\Tr(z)=p_{-1}=0$, \eqref{A:A14:eq:res} gives
$$
(1+y)^2\sum_{i\ge0}\alpha_iy^i=\Tr\bigl(\bar\Delta_{(0)}+\bar\Delta_{(2)}\bigr),\qquad
(1+y)^2\sum_{i\ge0}(\beta_i+\gamma_i)y^i=\Tr\bigl(z\bar\Delta_{(0)}+\bar\Delta_{(1)}+\bar\Delta_{(2)}+\bar\Delta_{(3)}\bigr).
$$
All the $\alpha_i$ and all the $\beta_i+\gamma_i$ are equal to~$1$ if and only if both right-hand sides are $(1+y)^2/(1+y)=1+y$.

\emph{The series $W$.} The two right-hand sides are defined for every series of $\F_2((x))$ in the place of~$\bar\Delta$. They are $0$ for $z,z^2,\dots,z^6$, since these monomials give only the
traces $\Tr(z)=\Tr(z^2)=0$. So we may replace $\bar\Delta$ by $S=z^6(1+x)^3W=z^8(x^2+x^3+x^4+x^5)\,W$. Collecting the exponents modulo~$4$, we find
$$
\begin{aligned}
S_{(0)}&=z\,(W_{(0)}+W_{(1)}+W_{(2)})+W_{(3)},&S_{(1)}&=z\,(W_{(0)}+W_{(1)}+W_{(2)}+W_{(3)}),\\
S_{(2)}&=z^2\,W_{(0)}+z\,(W_{(1)}+W_{(2)}+W_{(3)}),&S_{(3)}&=z^2\,(W_{(0)}+W_{(1)})+z\,(W_{(2)}+W_{(3)}).
\end{aligned}
$$
Hence $S_{(0)}+S_{(2)}=(z+z^2)W_{(0)}+(1+z)W_{(3)}$ and $zS_{(0)}+S_{(1)}+S_{(2)}+S_{(3)}=(z+z^2)(W_{(0)}+W_{(2)})$. The traces are $\mathcal L_1(W)$ and $\mathcal L_1(W)+\mathcal L_2(W)$. Both are
$1+y$ if and only if~\eqref{A:A14:eq:crit} holds.
\end{proof}

\begin{Lemma}[the effect of $4\tau$]\label{A:lem:A14tau}
Let $\rho_*$ satisfy the hypotheses of Lemma~\textup{\ref{A:lem:A14crit}}, with the series~$W_*$, and let $\rho=\rho_*+4\tau$ with $\tau\in x\Z[x]$. Then $\rho$ also satisfies them, with
the series $W=W_*+\ell_\tau$, where
\begin{equation}\label{A:A14:eq:ell}
\ell_\tau=\sum_{k\ge0}\Bigl(\frac{\bar\tau}{(1+x)^3}\Bigr)^{2^k}\in x\,\F_2[[x]],\qquad\text{so that}\qquad\ell_\tau+\ell_\tau^{\,2}=\frac{\bar\tau}{(1+x)^3} .
\end{equation}
The map $\tau\mapsto\ell_\tau$ is additive and depends only on~$\bar\tau$.
\end{Lemma}

\begin{proof}
We mark with a star what belongs to~$\rho_*$. An element of $\F_2[[x]]$ multiplied by~$4$ is well defined modulo~$8$, and for it signs do not matter. As $\bar\rho_*=(1+x)^3$, we have
$\rho\equiv\rho_*\bigl(1+4\bar\tau/(1+x)^3\bigr)$, $G\equiv G_*(1+4\ell_\tau)$ and $1/G\equiv1/G_*+4E\pmod8$ with $E=(1+x)^3\ell_\tau$. In~\eqref{A:A14:eq:grafts} this gives $f_1\equiv f_{1*}+4e_1\pmod8$ with
$e_1\in\F_2[[x]]$ and $x^2e_1=E+\pi_1$; here and below, $\pi_1,\pi_2,\pi_3$ are polynomials of degree at most~$1$. As $q_{1*}$ is odd and $\bar f_{1*}=1+x$,
$$
\frac{q_1}{f_1}\equiv\frac{q_{1*}}{f_{1*}}+4E_2\pmod8,\qquad E_2=\frac{e_1(0)}{1+x}+\frac{e_1}{(1+x)^2},
$$
so $f_2\equiv f_{2*}+4e_2$ with $x^2e_2=E_2+\pi_2$. In the same way, as $\bar f_{2*}=1/(1+x)$, $q_2/f_2\equiv q_{2*}/f_{2*}+4E_3$ with $E_3=e_2(0)(1+x)+(1+x)^2e_2$, so $2g\equiv2g_*+4e_3\pmod8$ with
$x^2e_3=E_3+\pi_3$. Thus $g\equiv g_*+2e_3\pmod4$; this proves the first statement, and $\bar\Delta=\bar\Delta_*+e_3$. Moreover
$$
\begin{aligned}
x^6e_3&=x^4(1+x)^2e_2+x^4\bigl(e_2(0)(1+x)+\pi_3\bigr),\\
x^4(1+x)^2e_2&=x^2e_1+x^2\bigl(e_1(0)(1+x)+(1+x)^2\pi_2\bigr),\qquad x^2e_1=E+\pi_1 .
\end{aligned}
$$
So $x^6e_3-(1+x)^3\ell_\tau$ is a polynomial of degree at most~$5$, and $W=W_*+\ell_\tau$ is a series for~$\rho$.
\end{proof}

\subsection{The two base polynomials}\label{A:A14:sec:base}

Let
$$
\rho_1=(1+x)(1+2x)(1+x^2)=1+3x+3x^2+3x^3+2x^4,\qquad\rho_0=1+x+x^2+3x^3+2x^4-4x^5 .
$$
The first one is in the class of Theorem~\ref{A:th:A14a}, with $\tau=x+x^2+x^3$; the second one is in the class of Theorem~\ref{A:th:A14b}, with $\tau=x^3-x^5$. We treat them together: $\varepsilon\in\{0,1\}$, and
$G$, $g$, $\Delta$ belong to~$\rho_\varepsilon$.

\subsection*{Step 1. The functional equation of \texorpdfstring{$g$}{g}}

The constants of~\eqref{A:A14:eq:grafts} are
$$
(u_1,q_1,u_2,q_2,u_3)=(-3,-3,1,\tfrac73,1)\ \text{ for }\varepsilon=1,\qquad(-1,1,-1,-3,-1)\ \text{ for }\varepsilon=0 .
$$
When we compose the three equations~\eqref{A:A14:eq:grafts} (and multiply by~$3$ if $\varepsilon=1$), we obtain
$$
G=\frac{\mathsf a+2\mathsf b\,g}{\mathsf c+2\mathsf d\,g},\qquad
\renewcommand{\arraystretch}{1.15}
\begin{array}{c|c|c|c|c}
\varepsilon&\mathsf a&\mathsf b&\mathsf c&\mathsf d\\ \hline
1&3+6x-4x^2&-3x^2(1+x)&3-3x-13x^2+21x^3&-3x^2(1-2x)\\
0&1-2x+4x^2&-x^2(1-x)&(1-x)(1-2x+3x^2)&-x^2(1-2x)
\end{array}
$$
We insert this in $G(x)=\rho_\varepsilon(x)G(x^2)$, that is, with $g_2=g(x^2)$,
$$
(\mathsf a+2\mathsf b\,g)\bigl(\mathsf c(x^2)+2\mathsf d(x^2)\,g_2\bigr)-\rho_\varepsilon\,(\mathsf c+2\mathsf d\,g)\bigl(\mathsf a(x^2)+2\mathsf b(x^2)\,g_2\bigr)=0 .
$$
The left-hand side is divisible by~$2x^6$. After this division we get, modulo~$4$,
\begin{equation}\label{A:A14:eq:fe}
\begin{aligned}
(1+x)^3g-x^6g_2\equiv(1+x)^2+2\Bigl(&\varepsilon(1+x)^2+\varepsilon(x+x^2)\,g\\
&+x^3+x^4+(x^4+x^7)\,g_2+(x^4+x^5)\,g\,g_2\Bigr)\pmod4 .
\end{aligned}
\end{equation}
Modulo~$2$, $g_2\equiv g^2$, so $\bar g$ satisfies the reduction of~\eqref{A:A14:eq:Gamma}, and $\bar g=\bar\Gamma$. We write $g=\Gamma+2\Delta$.

\subsection*{Step 2. The equation of \texorpdfstring{$\bar\Delta$}{Delta}}

Let $\Gamma(x^2)=\Gamma^2-2\beta$. We square~\eqref{A:A14:eq:Gamma} and subtract~\eqref{A:A14:eq:Gamma} at~$x^2$, in which $\Gamma(x^2)^2\equiv\Gamma^4\pmod4$. As $(1+x)^6-(1+x^2)^3\equiv2(x+x^5)$ and
$(1+x)^4\equiv(1+x^2)^2\pmod4$, this gives
$$
2(x+x^5)\,\Gamma^2+2(1+x^2)^3\beta\equiv2x^6(1+x)^2\,\Gamma^2\pmod4,\qquad\text{that is,}\qquad\bar\beta=\frac{x+x^5+x^6+x^8}{(1+x)^6}\,\bar\Gamma^2 .
$$
Now we put $g=\Gamma+2\Delta$ and $g_2=\Gamma^2-2\beta+2\Delta(x^2)$ in~\eqref{A:A14:eq:fe}. By~\eqref{A:A14:eq:Gamma} the terms without a factor~$2$ cancel, and we obtain
\begin{equation}\label{A:A14:eq:Delta}
(1+x)^3\bar\Delta+x^6\bar\Delta^2=x^6\bar\beta+\varepsilon(1+x)^2+\varepsilon(x+x^2)\,\bar\Gamma+x^3+x^4+(x^4+x^7)\,\bar\Gamma^2+(x^4+x^5)\,\bar\Gamma^3 .
\end{equation}

Let $\xi=x^3/(1+x)^2\in\F_2[[x]]$, and let $k=\sum_{j\ge0}\xi^{2^j}$ be the series $h$ of~\eqref{A:A7:eq:h}. Thus $k+k^2=\xi$, and $\xi=\mu$, $k=e$ at $x=x_1,x_2,x_3$. By~\eqref{A:A14:eq:Gamma}, the series
$x^6\bar\Gamma/(1+x)^3$ satisfies $w+w^2=\xi^2$; it is in $x\F_2[[x]]$, as $k^2$ is, so
$$
\frac{x^6\,\bar\Gamma}{(1+x)^3}=k^2 .
$$
Let $W=x^6\bar\Delta/(1+x)^3$. We multiply~\eqref{A:A14:eq:Delta} by $x^6/(1+x)^6$. The left-hand side becomes $W+W^2$. On the right-hand side we use $k^4=k^2+\xi^2$ and $k^6=(1+\xi^2)k^2+\xi^2$, and
the formulas $(1+x)^4z^8\xi^2=z^2$ and $x+(x+x^5+x^6+x^8)/(1+x)^6=\xi+\xi^2$. The result is
\begin{equation}\label{A:A14:eq:W}
\begin{aligned}
W+W^2={}&(z^4+z^8+\xi+\xi^2)\,k^2+z^2+\xi^3+\xi^4+\frac{x^4}{(1+x)^4}+\frac{x^9}{(1+x)^5}\\
&+\varepsilon\Bigl(\xi^2+\frac{x\,k^2}{(1+x)^2}\Bigr).
\end{aligned}
\end{equation}

\subsection*{Step 3. The solution}

Put
$$
\Xi=\frac z{(1+x)^4}+(z^4+\xi)\,k,\qquad\Xi'=\frac{k^2}{1+x}+\frac{x^4}{(1+x)^3}\qquad\text{in }\F_2((x)).
$$
As $k=k^2+\xi$ and $k^4=k^2+\xi^2$,
$$
\Xi+\Xi^2=(z^4+z^8+\xi+\xi^2)\,k^2+\xi z^4+\xi^2+\frac z{(1+x)^4}+\frac{z^2}{(1+x)^8},\qquad
\Xi'+\Xi'^{\,2}=\frac{x\,k^2}{(1+x)^2}+\xi^2+\frac{x^4}{(1+x)^3} .
$$
In the second formula we used $\xi^2/(1+x)^2+x^8/(1+x)^6=\xi^2$. Moreover
$$
z^2+\xi^3+\xi^4+\frac{x^4}{(1+x)^4}+\frac{x^9}{(1+x)^5}=\xi z^4+\xi^2+\frac z{(1+x)^4}+\frac{z^2}{(1+x)^8}+\frac{x+x^2+x^3}{(1+x)^3} :
$$
if we multiply by $x^2(1+x)^8$, both sides become $1+x^6+x^8+x^{10}+x^{12}$. So, with the notation~\eqref{A:A14:eq:ell}, the series $W$ and $\Xi+\varepsilon\,\Xi'+\ell_\omega$ with
$\omega=x+x^2+x^3+\varepsilon x^4$ have the same image under $w\mapsto w+w^2$. Hence
\begin{equation}\label{A:A14:eq:Wsol}
W=\Xi+\varepsilon\,\Xi'+\ell_\omega+\delta,\qquad\omega=x+x^2+x^3+\varepsilon x^4,\quad\delta\in\F_2 .
\end{equation}

\subsection*{Step 4. The values of \texorpdfstring{$\mathcal L_1$ and $\mathcal L_2$}{L1 and L2}}

We have $\Tr(x^m)=p_m$, and $\Tr(fk)=e\Tr(f)$ for $f\in\F_2(x)$. At $x=x_1,x_2,x_3$, $x^3=\mu(1+x)^2$, so $1/(1+x)=\mu(z^2+z^3)$ and
\begin{equation}\label{A:A14:eq:Trv}
\Tr\Bigl(\frac{x^m}{1+x}\Bigr)=v_m\qquad(m\in\Z).
\end{equation}
In particular $v_1=\mu(p_{-1}+p_{-2})=0$. As $\xi=x^3/(1+x^2)$, we have $\xi^{[0]}=0$ and $\xi^{[1]}=x/(1+x)$. From $k=k^2+\xi$ we get $k^{[0]}=k$ and $k^{[1]}=x/(1+x)$, hence
$$
k_{(0)}=k,\qquad k_{(1)}=k_{(2)}=\frac x{1+x},\qquad k_{(3)}=\frac1{1+x},\qquad(k^2)_{(0)}=k,\qquad(k^2)_{(2)}=\frac x{1+x},
$$
and $(k^2)_{(1)}=(k^2)_{(3)}=0$.

\emph{The series $\Xi$.} We have $(z^4k)_{(r)}=z\,k_{(r)}$, and from $\xi k=(x^3+x^5)k/(1+x^4)$ we get
$$
(\xi k)_{(0)}=\frac{x\,k_{(1)}+x^2k_{(3)}}{1+x}=0,\qquad(\xi k)_{(2)}=\frac{x\,k_{(3)}+x\,k_{(1)}}{1+x}=\frac x{1+x},\qquad(\xi k)_{(3)}=\frac{k_{(0)}+x\,k_{(2)}}{1+x} .
$$
The series $z/(1+x)^4=z/(1+x^4)$ has the only nonzero part $z/(1+x)$, for $r=3$; it cancels $z\,k_{(3)}$. So
$$
\Xi_{(0)}=z\,k,\qquad\Xi_{(2)}=\frac1{1+x}+\frac x{1+x}=1,\qquad\Xi_{(3)}=\frac k{1+x}+\frac{x^2}{(1+x)^2} .
$$
As $1+z=z(1+x)$ and $1+y=\lambda e$,
$$
\begin{aligned}
\mathcal L_1(\Xi)&=\Tr\Bigl((z+z^2+z^3)\,k+\frac x{1+x}\Bigr)=e\,(p_{-1}+p_{-2}+p_{-3})+v_1=\lambda e=1+y,\\
\mathcal L_2(\Xi)&=\Tr\Bigl(z+z^2+z\,k+\frac x{1+x}\Bigr)=p_{-1}+p_{-2}+e\,p_{-1}+v_1=0 .
\end{aligned}
$$

\emph{The series $\Xi'$.} We have $\Xi'=\bigl((1+x+x^2+x^3)k^2+x^4+x^5\bigr)/(1+x^4)$, and
$$
\Xi'_{(0)}=\Xi'_{(2)}=\Xi'_{(3)}=\frac k{1+x}+\frac x{(1+x)^2}=:N .
$$
So $\mathcal L_1(\Xi')=\mathcal L_2(\Xi')=\Tr\bigl((1+z^2)N\bigr)=\Tr\bigl(z^2(1+x)k+z\bigr)=e\,(p_{-2}+p_{-1})+p_{-1}=0$.

\emph{The constant $\delta$.} $\mathcal L_1(1)=\Tr(z+z^2)=0$ and $\mathcal L_2(1)=0$.

\subsection{Proof of Theorems \texorpdfstring{\ref{A:th:A14a} and~\ref{A:th:A14b}}{A14a and A14b}}

Let $\varepsilon=1$ for Theorem~\ref{A:th:A14a} and $\varepsilon=0$ for Theorem~\ref{A:th:A14b}, and write $\rho=\rho_\varepsilon+4\tau'$. Then $\tau'=\tau-x-x^2-x^3$ if $\varepsilon=1$, and
$\tau'=\tau-x^3+x^5$ if $\varepsilon=0$. By Section~\ref{A:A14:sec:base} and Lemma~\ref{A:lem:A14tau}, $\rho$ satisfies the hypotheses of Lemma~\ref{A:lem:A14crit} with the series
$$
\Xi+\varepsilon\,\Xi'+\delta+\ell_\omega+\ell_{\tau'}=\Xi+\varepsilon\,\Xi'+\delta+\ell_\theta,
$$
because $\bar\tau'+\omega$ is the polynomial $\theta$ of~\eqref{A:A14:eq:theta} in both cases. This proves~(i). By Lemma~\ref{A:lem:A14crit} and Step~4 of Section~\ref{A:A14:sec:base}, the law holds for every $n\ge1$
if and only if
\begin{equation}\label{A:A14:eq:LL}
\mathcal L_1(\ell_\theta)=\mathcal L_2(\ell_\theta)=0 .
\end{equation}

Let $\ell=\ell_\theta$ and $\sigma=\theta/(1+x)^3$. From $\ell=\ell^2+\sigma$ we get $\ell^{[0]}=\ell+\sigma^{[0]}$ and $\ell^{[1]}=\sigma^{[1]}$, hence
$$
\ell_{(0)}=\ell+\sigma^{[0]}+\sigma_{(0)},\qquad\ell_{(2)}=\sigma^{[1]}+\sigma_{(2)},\qquad\ell_{(3)}=\sigma_{(3)} .
$$
So $\mathcal L_1(\ell)=\Tr\bigl((z+z^2)\ell\bigr)+T(\theta)$ and $\mathcal L_2(\ell)=B(\theta)$, with
$$
\begin{aligned}
T(\theta)&=\Tr\bigl((z+z^2)(\sigma^{[0]}+\sigma_{(0)})+(1+z)\,\sigma_{(3)}\bigr),\\
B(\theta)&=\Tr\bigl((z+z^2)(\sigma^{[1]}+\sigma_{(2)})+(1+z)\,\sigma_{(3)}\bigr).
\end{aligned}
$$
The map $\Pi$ is additive. It is injective on $\F_2((\mu))$: if $w\ne0$ has the order $m$ in~$\mu$, then the three terms of $\Pi(w)$ have the orders $m$, $2m+1$, $4m+2$, and the smallest one occurs only
once ($m$ if $m\ge0$, and $4m+2$ if $m<0$). So, by Lemma~\ref{A:lem:A7P}(a) with $S=\ell$ and $\kappa=\sigma$, \eqref{A:A14:eq:LL} is equivalent to
$$
A(\theta):=\Tr\bigl((z+z^2)\sigma+z^2\sigma^2\bigr)+\Pi\bigl(T(\theta)\bigr)=0\qquad\text{and}\qquad B(\theta)=0 .
$$
The maps $A$, $B$, $T$ are additive. It remains to prove that $A(x^i)=A_i$ and $B(x^i)=B_i$; we also show that $T(x^i)=T_i$.

Let $\theta=x^i$ and $i=4j+r$, $0\le r\le3$. Then $\sigma=(x^i+x^{i+1})/(1+x^4)$, and we get the table
$$
\renewcommand{\arraystretch}{1.25}
\begin{array}{c|c|c|c|c|c}
r&(1+x^2)\,\sigma^{[0]}&(1+x^2)\,\sigma^{[1]}&(1+x)\,\sigma_{(0)}&(1+x)\,\sigma_{(2)}&(1+x)\,\sigma_{(3)}\\ \hline
0&x^{2j}&x^{2j}&x^j&0&0\\
1&x^{2j+1}&x^{2j}&0&x^j&0\\
2&x^{2j+1}&x^{2j+1}&0&x^j&x^j\\
3&x^{2j+2}&x^{2j+1}&x^{j+1}&0&x^j
\end{array}
$$
As $z+z^2=z^2(1+x)$ and $1+z=z(1+x)$, for every $m\in\Z$, by~\eqref{A:A14:eq:Trv},
$$
\Tr\Bigl((z+z^2)\frac{x^m}{1+x^2}\Bigr)=v_{m-2},\qquad\Tr\Bigl((z+z^2)\frac{x^m}{1+x}\Bigr)=p_{m-2},\qquad\Tr\Bigl((1+z)\frac{x^m}{1+x}\Bigr)=p_{m-1} .
$$
So $T(x^i)$ is $v_{2j-2}+p_{j-2}$, $v_{2j-1}$, $v_{2j-1}+p_{j-1}$, $v_{2j}+p_{j-1}+p_{j-1}$ for $r=0,1,2,3$, and $B(x^i)$ is $v_{2j-2}$, $v_{2j-2}+p_{j-2}$, $v_{2j-1}+p_{j-2}+p_{j-1}$, $v_{2j-1}+p_{j-1}$. These are the
$T_i$ and the $B_i$ of~\eqref{A:A14:eq:AB}. Finally, at $x=x_1,x_2,x_3$, $1/(1+x)^2=\mu z^3$, so
$$
(z+z^2)\,\sigma=\frac{z^2x^i}{(1+x)^2}=\mu\,x^{i-5},\qquad z\,\sigma=\frac{x^{i-1}}{(1+x)^2}\cdot\frac1{1+x}=\mu^2\,(x^{i-6}+x^{i-7}) .
$$
Hence $\Tr\bigl((z+z^2)\sigma+z^2\sigma^2\bigr)=\mu\,p_{i-5}+\mu^4(p_{i-6}+p_{i-7})^2$ and $A(x^i)=A_i$. The two conditions are~\eqref{A:A14:eq:cond}. If the law holds, then $\nu_2(H_n(G))$ is finite, so $H_n(G)\ne0$, for every $n\ge1$. \qed

\subsection{Examples}

\begin{Example}[A14a]
$\rho=1-x-x^2-x^3-2x^4$ $(\tau=-x^4)$. Here $c_1+c_2+c_5+c_7=-2$, $c_3+c_4+c_7=-3$ and $c_6+c_7=0$, so Corollary~\ref{A:cor:A14deg7} applies. The determinants $H_1,\dots,H_8$ are
$$
1,\quad -3,\quad 17,\quad 2\cdot97,\quad -2^3\cdot177,\quad -2^5\cdot1359,\quad -2^6\cdot10125,\quad 2^6\cdot338175 .
$$
\end{Example}

\begin{Example}[A14a]
$\rho=1-x-x^2+3x^3+2x^4$ $(\tau=x^3)$. Here $c_1+c_2+c_5+c_7=-2$ and $c_3+c_4+c_7=5$. The determinants $H_1,\dots,H_8$ are
$$
1,\quad -3,\quad 5,\quad 2\cdot151,\quad 2^3\cdot177,\quad 2^5\cdot363,\quad -2^6\cdot6001,\quad -2^6\cdot105609 .
$$
\end{Example}

\begin{Example}[A14b]
$\rho=1-3x+x^2-x^3+2x^4$ $(\tau=-x)$. Here $c_1+c_2+c_5+c_7=-2$, $c_3+c_4+c_7=1$ and $c_6+c_7=0$, so Corollary~\ref{A:cor:A14deg7} applies. The determinants $H_1,\dots,H_8$ are
$$
1,\quad -11,\quad 73,\quad 2\cdot3695,\quad -2^3\cdot7659,\quad -2^5\cdot137079,\quad 2^6\cdot189733,\quad 2^6\cdot3229113099 .
$$
\end{Example}

\begin{Example}[A14b]
$\rho=1+x-3x^2-x^3+2x^4$ $(\tau=-x^2)$. Here $c_1+c_2+c_5+c_7=-2$ and $c_3+c_4+c_7=1$. The determinants $H_1,\dots,H_8$ are
$$
1,\quad -3,\quad 17,\quad 2\cdot131,\quad -2^3\cdot501,\quad -2^5\cdot2261,\quad -2^6\cdot11017,\quad 2^6\cdot901485 .
$$
\end{Example}

\begin{Remark}
The conditions cannot be dropped. For $\rho=1-x-x^2-x^3+2x^4$ $(\tau=0)$ the law fails first at $n=5$, and even $H_5=0$. For $\rho=1+x+x^2-x^3+2x^4$ $(\tau=0)$ it fails first at $n=6$, where
$H_6=-2^7\cdot19$.
\end{Remark}

\section{Methods A18a and A18b: slope \texorpdfstring{$2$}{2}, two grafts, and a law of period \texorpdfstring{$4$}{4}}\label{A:sec:A18}

Here the slope is~$2$: $\nu_2(H_n)=2n+O(1)$. Two grafts remove the powers of~$2$ (in A18a, $\bar\rho=(1+x)^2$ and the second graft gives the factor $4$; in A18b, $\bar\rho=1+x$ and each graft
gives a factor~$2$), and the series modulo~$2$ which remains has the exponents $(0,2)^*$, like the grafted series in the classes A5a--A5d: it is their law one $2$-adic level higher. The bits of the
gaps are traces over $\F_2(\mu)$ with $\mu=x^2/(1+x)$ at the roots, as in Lemma~\ref{A:lem:resL}. Part~(i) is an exact criterion through the H-fraction of a quadratic series, which
holds in more classes than the ones found by the search (Remarks~\ref{A:A18a:rem:false} and~\ref{A:A18b:rem:conv}). The two theorems are proved independently; the symbols of the two
proofs are local to each of them, except the following common ones.

For $S=\sum_ks_kx^k\in\F_2((x))$: $S^{[0]}$, $S^{[1]}$ and $S_{(r)}=\sum_ks_{4k+r}x^k$ $(0\le r\le3)$ are as in Section~\ref{A:sec:A14}, so that
$S=(S^{[0]})^2+x(S^{[1]})^2=\sum_rx^rS_{(r)}^{\,4}$ and $(\varphi^4S)_{(r)}=\varphi S_{(r)}$; $[S]_+$ is the part of $S$ formed by the powers $x^k$ with $k\ge0$; $z=1/x$; $R$ is the ring
of Section~\ref{A:sec:tools}. Lemma~\ref{A:lem:mod4} holds for $F\in R[[x]]$ with the same proof. If $F=v/(1+ux-x^2F_1)$ with a constant $v\ne0$, Lemma~\ref{A:lem:graft} applied to $F/v$ gives
\begin{equation}\label{A:A18:eq:step}
H_n(F)=v^nH_{n-1}(F_1)\qquad(n\ge1).
\end{equation}

\emph{The quadratic trace.} Let $V=(1+y)^2x^2+y(1+x)$, with roots $x_1,x_2$ (Lemma~\ref{A:lem:resL}), $\mu=y/(1+y)^2$, $\lambda=1/\mu$, $e=y/(1+y)$, and $\Tr(S)=S(x_1)+S(x_2)$ for
$S\in\F_2((x))$. At the roots, $x^2=\mu(1+x)$, so that
\begin{equation}\label{A:A18:eq:roots}
\frac1{1+x}=\mu z^2 ;
\end{equation}
$\Tr$ is additive, $\Tr(S^2)=\Tr(S)^2$, $\Tr(\mu S)=\mu\Tr(S)$, $\Tr(1)=0$, and $\Tr(x^m)=q_m$ $(m\in\Z)$ with
\begin{equation}\label{A:A18:eq:q}
q_{-1}=1,\quad q_0=0,\quad q_{m+2}=\mu\,(q_{m+1}+q_m)\qquad(m\in\Z),
\end{equation}
since $x_1+x_2=x_1x_2=\mu$. Thus $q_1=\mu$, $q_2=\mu^2$, $q_{-2}=1$, $q_m$ has degree $m$ in $\mu$ for $m\ge1$, and $\Tr(S)\in\mu\F_2[[\mu]]$ for $S\in x\F_2[[x]]$. Also $e+e^2=\mu$,
and $w\mapsto w+w^2$ is injective on $\mu\F_2[[\mu]]$.

\subsection{Theorem A18a}\label{A:A18a:sub:th}

Every $\rho\equiv1+2x+x^2\pmod4$ can be written $\rho=(1+x)^2+4\tau$ with $\tau=\sum_{i\ge1}\tau_ix^i\in\Z[x]$. Put $t=\bar\tau\in\F_2[x]$ and
\begin{equation}\label{A:A18a:eq:c}
c(t)=t_2+t_3x^2+(1+x^2)\sum_{i\ge4}t_ix^{i-4}\in\F_2[x].
\end{equation}
For $c\in\F_2[x]$ let $F_c\in\F_2[[x]]$ be the unique power series with
\begin{equation}\label{A:A18a:eq:Fc}
x^4F_c^{\,2}+(1+x^2)F_c=c ;
\end{equation}
it exists and is unique since $F_c=\bigl(c+x^4F_c^{\,2}\bigr)/(1+x^2)$ determines the coefficients one after the other. We use the forms $\ell_j$ of~\eqref{A:eq:ell}, applied to $\sigma=\sum_i\sigma_ix^i\in\Z[x]$.
Finally let
\begin{equation}\label{A:A18a:eq:bases}
\begin{gathered}
\rho_{00}=1+2x+x^2+8x^3+4x^4,\qquad\rho_{11}=1-2x+5x^2+4x^3,\\
\rho_{01}=1+2x-3x^2+4x^3+8x^{10},\qquad\rho_{10}=1-2x+9x^2+8x^3-4x^4+8x^{10}.
\end{gathered}
\end{equation}

\renewcommand{\theMTheorem}{A18a}%
\begin{MTheorem}\label{A:th:A18a}
Let $\rho\equiv1+2x+x^2\pmod4$, with $t$ and $c(t)$ as above.
\begin{enumerate}
\item[(i)] $H_1(G)=1$ and $\nu_2(H_n(G))\ge2n-4$ for $n\ge2$. The statement
\begin{equation}\label{A:A18a:eq:S}
\nu_2\bigl(H_n(G)\bigr)=2n-4\ \ (n\equiv2,3\ (4)),\qquad\nu_2\bigl(H_n(G)\bigr)\ge2n-3\ \ (n\equiv0,1\ (4)),\qquad n\ge2
\end{equation}
holds if and only if the H-fraction of $F_{c(t)}$ over $\F_2$ has the exponents $(k_j)_{j\ge0}=(0,2)^*$. This is the case if $c(t)=1+x^2$, $c(t)=1+x^2+x^6$ or $c(t)=1+x+x^5+x^6$.
\item[(ii)] Suppose that $c(t)=1+x^2$. Then $\rho\equiv\rho_{ab}\pmod8$ for exactly one pair $(a,b)\in\{0,1\}^2$, and, writing $\rho=\rho_{ab}+8\sigma$ with $\sigma\in\Z[x]$, the law
\begin{equation}\label{A:A18a:eq:law}
\nu_2\bigl(H_n(G)\bigr)=\begin{cases}2n-3&\text{if }n\equiv0,1\pmod4,\\ 2n-4&\text{if }n\equiv2,3\pmod4\end{cases}\qquad(n\ge2)
\end{equation}
holds for every $n\ge2$ if and only if $\ell_j(\sigma)=0$ for every $j\ne2$. In particular the four polynomials $\rho_{ab}$ satisfy the law.
\end{enumerate}
When the law holds, $H_n(G)\ne0$ for every $n\ge1$.
\end{MTheorem}

The condition $c(t)=1+x^2$ means $t_2=t_3=1+t_4$ and $t_i=0$ for $i\ge5$, that is, modulo~$8$: $c_2\equiv1+4t_2$, $c_3\equiv4t_2$, $c_4\equiv4+4t_2$ and $c_i\equiv0$ $(i\ge5)$; then
$a=t_1$ and $b=t_2$. The law depends only on $\rho$ modulo~$16$.

\begin{Corollary}\label{A:A18a:cor}
Let $\rho=1+c_1x+\cdots+c_4x^4$ with $c_1\equiv2$, $c_2\equiv1$, $c_3\equiv c_4\equiv0\pmod4$. The law~\eqref{A:A18a:eq:law} holds for every $n\ge2$ if and only if
$$
c_2\equiv c_1-1\pmod8,\qquad c_2+c_3\equiv9\pmod{16},\qquad c_4\equiv c_1+2\pmod8 .
$$
\end{Corollary}

\begin{Remark}[on the conditions found numerically]\label{A:A18a:rem:false}
The conditions found numerically, in the search, for~\eqref{A:A18a:eq:S} ($c_5\equiv c_7\equiv0$, $c_4\equiv c_2+3$, $c_6\equiv c_8\equiv c_2+c_3-1\pmod8$, $c_i\equiv0$ for $i\ge9$) say exactly
$c(t)\in\{1+x^2,1+x^2+x^6\}$; so they are sufficient. They are not necessary: $\rho=1+2x+5x^2+4x^3+4x^5+4x^6+4x^7+4x^8$ has $t=x^2+x^3+x^5+x^6+x^7+x^8$ and $c(t)=1+x+x^5+x^6$,
so it satisfies~\eqref{A:A18a:eq:S}, but $c_5\equiv4\pmod 8$. Among the $c\in\F_2[x]$ of degree at most~$16$ of the form~\eqref{A:A18a:eq:c}, a computer search (exact, with
cycle detection) finds five with the exponents $(0,2)^*$: $1+x^2$, $1+x^2+x^6$, $1+x+x^5+x^6$, $1+x^2+x^6+x^{14}$, $1+x^2+x^9+x^{10}+x^{13}+x^{14}$. A description of all of them is open.
The law in the classes with $c(t)\ne1+x^2$ is not studied here. Contrary to what the search suggested, the law exists in all four classes modulo~$8$ with $c(t)=1+x^2$.
\end{Remark}

\subsection{Proof of Theorem~\ref{A:th:A18a}}\label{A:A18a:sub:proof}

\emph{The map $\nu$} (Lemma~\ref{A:lem:tau2}). For $s\in\F_2[x]$ put $r=s/(1+x)^2$,
$\lambda=\sum_{k\ge0}r(x^{2^k})$ (so $\lambda+\lambda^2=r$, $\lambda(0)=0$) and $\nu(s)=\bigl[(1+x^2)\lambda/x^4\bigr]_+$; this is the series $\nu$ of~\eqref{A:eq:nu} (with
$\bar\tau=s$).

\begin{Lemma}[Lemma~\ref{A:lem:tau2}\textup{(c)}]\label{A:A18a:lem:A5}
Let $s\in\F_2[x]$ with $s(0)=0$, and $f=x\,\nu(s)_{(2)}$. Then $f+f^2=M/(1+x)$ with $M\in\F_2[x]$, $M(0)=0$, and the coefficient of $x^j$ in $M$ is $\ell_j(s)$ for every $j\ge1$.
\end{Lemma}

\subsubsection{The grafts modulo \texorpdfstring{$16$}{16}}

\begin{Lemma}\label{A:A18a:lem:grafts}
Let $\rho=(1+x)^2+4\tau$ with $\tau\in x\Z[x]$, and put $w=\tau/(1+x)^2\in\Z[[x]]$ and $\Lambda=\sum_{k\ge0}w(x^{2^k})\in\Z[[x]]$. There are $c_1\in\Z$, an odd $p\in\Z$, $u\in R$,
$f_1\in\Z[[x]]$ and $\Psi\in R[[x]]$ with
\begin{equation}\label{A:A18a:eq:grafts}
\frac1G=1-c_1x-x^2f_1,\quad\frac p{f_1}=1+ux-4x^2\Psi,\quad p=f_1(0),\quad H_n(G)=p^{\,n-1}4^{\,n-2}H_{n-2}(\Psi)\ (n\ge2),
\end{equation}
and
\begin{equation}\label{A:A18a:eq:Psi}
\Psi\equiv-\Bigl[\frac{(1-x)^2\Lambda}{x^4}\Bigr]_+\pmod4 .
\end{equation}
In particular $\bar\Psi=\nu(t)=F_{c(t)}$, and if $\rho'=\rho+8\sigma$ with $\sigma\in x\Z[x]$, then $\Psi'\equiv\Psi+2\nu(\bar\sigma)\pmod4$.
\end{Lemma}

\begin{proof}
As $\prod_k(1+x^{2^k})=1/(1-x)$ and $\rho=(1+x)^2(1+4w)$, we have $G=(1-x)^{-2}\prod_k(1+4w(x^{2^k}))$. Modulo~$16$, $(1+4a)(1+4b)\equiv1+4(a+b)$, so $G\equiv(1-x)^{-2}(1+4\Lambda)$ and
$1/G\equiv(1-x)^2-4(1-x)^2\Lambda\pmod{16}$. The coefficient of $x$ in $1/G$ is $-c_1$, and $\Lambda(0)=0$; so $x^2f_1\equiv-x^2+4[(1-x)^2\Lambda]_{\ge2}$, that is,
$f_1\equiv-1+4\Phi\pmod{16}$ with $\Phi=[(1-x)^2\Lambda]_{\ge2}/x^2$. Then $p\equiv-1+4\Phi_0$ is odd, $(-1+4\Phi)^{-1}\equiv-1-4\Phi$, and $p/f_1\equiv1+4(\Phi-\Phi_0)\pmod{16}$. So
the series $F_2$ with $p/f_1=1+ux-x^2F_2$ satisfies $F_2\equiv-4(\Phi-\Phi_0-\Phi_1x)/x^2\pmod{16}$; hence $F_2=4\Psi$ with $\Psi\in R[[x]]$ and~\eqref{A:A18a:eq:Psi}. Grafting twice gives
$H_n(G)=H_{n-1}(f_1)=p^{n-1}H_{n-2}(F_2)=p^{n-1}4^{n-2}H_{n-2}(\Psi)$.

Modulo~$2$, $\bar\Lambda=\lambda$ for $s=t$, and $(1-x)^2\equiv1+x^2$, so $\bar\Psi=\nu(t)$. Write $x^4\nu=(1+x^2)\lambda+P$ with $P=[(1+x^2)\lambda]_{<4}$; then
$x^8\nu^2=(1+x^2)^2(\lambda+r)+P^2$, and $x^4\bigl(x^4\nu^2+(1+x^2)\nu\bigr)=(1+x^2)t+(1+x^2)P+P^2$. With $\lambda_1=t_1$, $\lambda_2=t_1+t_2$, $\lambda_3=t_1+t_3$ we get
$P=t_1x+(t_1+t_2)x^2+t_3x^3$, and the right-hand side is $x^4c(t)$. So $\nu(t)=F_{c(t)}$. Finally $\tau\mapsto\Lambda$ is additive, and $\Lambda(2\sigma)=2\Lambda(\sigma)$ with
$\overline{\Lambda(\sigma)}$ the series $\lambda$ of~$\bar\sigma$; by~\eqref{A:A18a:eq:Psi}, $\Psi'-\Psi\equiv2\nu(\bar\sigma)\pmod 4$.
\end{proof}

\subsubsection{Part (i)}\label{A:A18a:sub:part1}

By~\eqref{A:A18a:eq:grafts}, $H_1(G)=1$ and $\nu_2(H_n(G))=2n-4+\nu_2(H_{n-2}(\Psi))\ge2n-4$. So~\eqref{A:A18a:eq:S} holds if and only if $H_m(\Psi)$ is odd exactly for $m\equiv0,1\pmod4$, that
is, if and only if the indices of the H-fraction of $\bar\Psi=F_{c(t)}$ are the integers $m\equiv0,1\pmod 4$, that is, its exponents are $(0,2)^*$.

\begin{Lemma}\label{A:A18a:lem:periodic}
For the three polynomials $c$ below, $F_c$ has the purely periodic H-fraction $F_c=1/(U_1+x^4/(U_2+x^4/(U_3+\cdots)))$ with the period $(U_1,\dots,U_P)$:
$$
\renewcommand{\arraystretch}{1.15}
\begin{array}{c|l}
c&(U_1,\dots,U_P)\\ \hline
1+x^2&(1,\ 1+x^2)\\
1+x^2+x^6&(1,\ 1,\ 1,\ 1+x^2)\\
1+x+x^5+x^6&(1+x,\ 1+x+x^2+x^3,\ 1,\ 1+x+x^2+x^3,\ 1+x,\ 1+x^2)
\end{array}
$$
In particular its exponents are $(0,2)^*$.
\end{Lemma}

\begin{proof}
Let $P_j/Q_j$ be the convergents ($P_0=0$, $Q_0=1$, $P_1=1$, $Q_1=U_1$, $P_j=U_jP_{j-1}+x^4P_{j-2}$, same for $Q_j$). The periodic continued fraction $\Phi$ satisfies
$\Phi=(P_P+x^4\Phi P_{P-1})/(Q_P+x^4\Phi Q_{P-1})$, that is, $x^4Q_{P-1}\Phi^2+(Q_P+x^4P_{P-1})\Phi+P_P=0$. In the three cases $Q_{P-1}=1$, and
\begin{gather*}
(Q_P,P_{P-1},P_P)=(1+x^2+x^4,\ 1,\ 1+x^2),\qquad(1+x^2+x^4+x^8,\ 1+x^4,\ 1+x^2+x^6),\\
(1+x^2+x^4+x^5+x^6+x^7+x^{12},\ 1+x+x^2+x^3+x^8,\ 1+x+x^5+x^6),
\end{gather*}
so $Q_P+x^4P_{P-1}=1+x^2$ and $P_P=c$: $\Phi$ satisfies~\eqref{A:A18a:eq:Fc}, and $\Phi=F_c$. The degrees of $U_j$ are at most $1$ ($j$ odd) and $3$ ($j$ even), and the numerators are
$x^4=x^{k_{j-1}+k_j+2}$; this is an H-fraction with $(k_j)=(0,2)^*$.
\end{proof}

This proves~(i). For the conditions found numerically: if $t_5=t_7=0$, $t_4=1+t_2$, $t_6=t_8=t_2+t_3$ and $t_i=0$ $(i\ge9)$, then~\eqref{A:A18a:eq:c} gives $c(t)=1+x^2+(t_2+t_3)x^6$.

\subsubsection{The criterion for \texorpdfstring{$c(t)=1+x^2$}{c = 1+x^2}}

Let $\Gamma\in\Z[[x]]$ be defined by $\Gamma=1/(1+x^4/(1+x^2+x^4\Gamma))$, that is, $x^4\Gamma^2+(1+x^2)\Gamma=1+x^2$. By Lemma~\ref{A:A18a:lem:periodic}, $\bar\Gamma=F_{1+x^2}$, and $\Gamma$ is a lift
of its H-fraction: $v_j=-1$ for $j\ge1$, $U_j=1$ ($j$ odd), $U_j=1+x^2$ ($j$ even). Its indices are $s_{2i}=4i$, $s_{2i+1}=4i+1$, with $k_{2i+1}=2$. The odd-indexed denominators satisfy
$T_{i+1}=(1+x^2)T_i+x^8T_{i-1}$ (trace and determinant of the product of the two matrices of a period), $T_0=Q_1=1$, $T_{-1}=0$, so
\begin{equation}\label{A:A18a:eq:Q}
\sum_{i\ge0}Q_{2i+1}t^i=\frac1{1+(1+x^2)t+x^8t^2},\qquad 1+(1+x^2)\frac{y^2}{x^4}+y^4=\Bigl(\frac V{x^2}\Bigr)^2 .
\end{equation}
Put $h=x^4\bar\Gamma/(1+x^2)$ and $\eta=x^4/(1+x^2)$. Then $h+h^2=\eta$, $h\in x^4\F_2[[x]]$, and $h(x_1)=h(x_2)=e^2$, because $\eta=\mu^2$ at the roots and $e^2+e^4=\mu^2$.

\begin{Lemma}[criterion]\label{A:A18a:lem:crit}
Suppose $c(t)=1+x^2$, and write $\Psi=\Gamma+2\Delta$ with $\Delta\in R[[x]]$. Then the law~\eqref{A:A18a:eq:law} holds for every $n\ge2$ if and only if $\Tr\bigl(x\bar\Delta_{(2)}\bigr)=e$.
\end{Lemma}

\begin{proof}
By Lemma~\ref{A:A18a:lem:grafts}, $\bar\Psi=\bar\Gamma$, and modulo~$4$ we may take $\Psi\in\Z[[x]]$. By~\eqref{A:A18a:eq:grafts} and Lemma~\ref{A:A18a:lem:periodic}, $H_m(\Psi)$ is odd for $m\equiv0,1\pmod4$, and the law says $H_m(\Psi)\equiv2\pmod 4$ for $m\equiv2,3\pmod4$. By
Lemma~\ref{A:lem:mod4} with $j=2i+1$, $H_{4i+2}(\Psi)\equiv H_{4i+3}(\Psi)\equiv2D_i$, $D_i=[x^{4i+1}](Q_{2i+1}Z)$, $Z=\bar\Delta^{[0]}$. By~\eqref{A:A18a:eq:Q} with $t=y^2/x^4$,
$\sum_iD_iy^{2i}=[x^1](x^4Z/V^2)=[x^{-1}](x^2Z/V^2)$. As $x^2Z=(xZ^{[0]})^2+x(xZ^{[1]})^2$, and in $\F_2((x))[[y]]$ a square has no term in $x^{-1}$ while
$[x^{-1}](xW^2)=\varphi(y^2)$ for $\varphi=[x^{-1}]W$, we get $\sum_iD_iy^i=[x^{-1}](xZ^{[1]}/V)=\Tr(xZ^{[1]})/y$ by Lemma~\ref{A:lem:resL}. Here $Z^{[1]}=\bar\Delta_{(2)}$. All $D_i$ are
$1$ if and only if this is $1/(1+y)$, that is, $\Tr(x\bar\Delta_{(2)})=y/(1+y)=e$.
\end{proof}

\begin{Corollary}\label{A:A18a:cor:shift}
Let $\rho$ be as in Lemma~\ref{A:A18a:lem:crit}, $W=\Tr(x\bar\Delta_{(2)})$ and $\Theta=\mu+W+W^2$. For $\sigma\in x\Z[x]$, the law holds for $\rho+8\sigma$ and every $n\ge2$ if and only if
\begin{equation}\label{A:A18a:eq:shift}
\sum_{j\ge1,\ j\ne2}\ell_j(\sigma)\,\mu\,q_{j-2}=\Theta .
\end{equation}
The elements $\mu q_{j-2}$ $(j\ge1$, $j\ne2)$ have the distinct degrees $1$ $(j=1)$ and $j-1$ $(j\ge3)$ in~$\mu$.
\end{Corollary}

\begin{proof}
By Lemma~\ref{A:A18a:lem:grafts}, $\rho+8\sigma$ has $\bar\Delta+\nu(\bar\sigma)$ in place of $\bar\Delta$. By Lemma~\ref{A:A18a:lem:crit} the law holds if and only if $W+\Tr(f)=e$ with
$f=x\nu(\bar\sigma)_{(2)}\in x\F_2[[x]]$. All three terms lie in $\mu\F_2[[\mu]]$, so this is equivalent to $W+W^2+\Tr(f+f^2)=\mu$. By Lemma~\ref{A:A18a:lem:A5}, $\Tr(f+f^2)=\Tr(M/(1+x))=\sum_j\ell_j(\bar\sigma)\mu\,\Tr(z^2x^j)=\sum_j\ell_j(\sigma)\mu q_{j-2}$, and $q_0=0$. The degrees follow from~\eqref{A:A18:eq:q}.
\end{proof}

\subsubsection{The four classes modulo \texorpdfstring{$8$}{8}}

The polynomials $\rho$ with $c(t)=1+x^2$ are those with $t\equiv x^4+ax+b(x^2+x^3+x^4)$, $a,b\in\F_2$ (the kernel of $t\mapsto c(t)$ is spanned by $x$ and $x^2+x^3+x^4$). For each class we take a
representative $\varrho_{ab}$ with integral constants in~\eqref{A:A18a:eq:grafts}:
$$
\renewcommand{\arraystretch}{1.15}
\begin{array}{c|l|c|l}
(a,b)&\varrho_{ab}&(c_1,p,u)&E_0\\ \hline
00&1+2x+x^2-4x^4&(2,-1,0)&1-2x+x^2\\
01&1+2x-3x^2+4x^3&(2,-5,4)&-3+8x-17x^2+12x^3\\
10&1-2x+x^2+8x^3-4x^4&(-2,-5,0)&-3-8x+5x^2\\
11&1-2x+5x^2-4x^3&(-2,-1,4)&-5+10x-21x^2+36x^3
\end{array}
$$
By~\eqref{A:A18a:eq:grafts}, $1/G=\bigl((1-c_1x)T-px^2\bigr)/T$ with $T=1+ux-4x^2\Psi$. Inserting this in $1/G(x^2)=\varrho(x)/G(x)$, i.e.
$\bigl((1-c_1x^2)T(x^2)-px^4\bigr)T=\varrho\bigl((1-c_1x)T-px^2\bigr)T(x^2)$, and dividing by $4x^4$, we get the exact equation
\begin{equation}\label{A:A18a:eq:fe}
E_0+E_1\Psi+E_2\Psi(x^2)+E_3\Psi\Psi(x^2)=0,
\end{equation}
with $E_0$ as in the table and
\begin{align*}
00&:\ E_1=8x^3-5x^2-2x-1,\ E_2=-4x^6+8x^5-3x^4,\ E_3=4x^4(1+2x+4x^2-8x^3),\\
01&:\ E_1=-32x^4+40x^3-33x^2+10x-5,\ E_2=-12x^5+17x^4,\ E_3=4x^4(5-10x+8x^2),\\
10&:\ E_1=-8x^3+7x^2+10x-5,\ E_2=-20x^6+32x^5+17x^4,\ E_3=4x^4(5-10x-12x^2+8x^3),\\
11&:\ E_1=-32x^4+24x^3-13x^2+6x-1,\ E_2=-36x^5+21x^4,\ E_3=4x^4(1-6x+8x^2).
\end{align*}
In all four cases $E_1\equiv-(1+x)^2$, $E_2\equiv x^4$, $E_3\equiv0\pmod4$, and $1+x^2+E_0\equiv2C$ with
$$
C=1+x+x^2\ (00),\qquad C=1\ (01),\qquad C=1+x^2\ (10),\qquad C=x\ (11)\qquad\text{in }\F_2[x].
$$

\begin{Lemma}\label{A:A18a:lem:AS}
For $\varrho=\varrho_{ab}$, the series $D=x^4\bar\Delta/(1+x^2)\in x^4\F_2[[x]]$ satisfies $D+D^2=k$, where
$$
k=\frac{x^4}{(1+x)^8}+\frac{x^4C}{(1+x)^4}+k_1h,\qquad k_1=\frac{x(1+x+x^2+x^3+x^5)}{(1+x)^4} .
$$
Moreover $x\bar\Delta_{(2)}=D_{(0)}+D_{(2)}$.
\end{Lemma}

\begin{proof}
Write $\Psi=\Gamma+2\Delta$ and $\beta=(\Gamma^2-\Gamma(x^2))/2$, so that $\Psi(x^2)=\Gamma^2-2\beta+2\Delta(x^2)$. Modulo~$4$, \eqref{A:A18a:eq:fe} becomes
$E_0-(1+x)^2\Gamma+x^4\Gamma^2+2\bigl((1+x)^2\Delta+x^4\beta+x^4\Delta(x^2)\bigr)\equiv0$. With $x^4\Gamma^2=(1+x^2)(1-\Gamma)$, the first part is
$1+x^2+E_0-(2+2x+2x^2)\Gamma$, so after division by~$2$
$$
(1+x^2)\bar\Delta+x^4\bar\Delta^2=x^4\bar\beta+C+(1+x+x^2)\bar\Gamma .
$$
Replacing $x$ by $x^2$ in the equation of~$\Gamma$ and using $\Gamma(x^2)=\Gamma^2-2\beta$, $\Gamma(x^2)^2\equiv\Gamma^4$, $x^8\Gamma^4=(1+x^2)^2(1-\Gamma)^2$, one finds
$(1+x)^4\bar\beta=x^2+(1+x)^4\bar\Gamma+(1+x+x^2)^2\bar\Gamma^2$, hence, with $\bar\Gamma=(1+x^2)h/x^4$, $\bar\beta=x^{-4}(1+x)^{-4}+x^{-8}(1+x+x^3)^2h$. Multiplying the equation by
$x^4/(1+x^2)^2$ gives $D+D^2=k$; the coefficient of $h$ is $\bigl((1+x+x^3)^2+(1+x+x^2)(1+x^2)\bigr)/(1+x)^4=k_1$. Finally
$\bar\Delta=((1+x)/x^2)^2D$, so $\bar\Delta^{[0]}=(1+x)z^2D^{[0]}$ and $\bar\Delta_{(2)}=z\bigl((1+x)D^{[0]}\bigr)^{[1]}=z(D_{(0)}+D_{(2)})$.
\end{proof}

\begin{Lemma}\label{A:A18a:lem:Theta}
For $\varrho_{ab}$, with $C=\gamma_0+\gamma_1x+\gamma_2x^2$, we have $\Theta=\mu+\mu^2+\mu^3+\gamma_0\mu+\gamma_1(\mu^2+\mu^3)+\gamma_2\mu$. So $\Theta=\mu$ for $00$ and $11$,
$\Theta=\mu^2+\mu^3$ for $01$, and $\Theta=\mu+\mu^2+\mu^3$ for $10$.
\end{Lemma}

\begin{proof}
As $D=D^4+k+k^2$, $D_{(0)}+D_{(2)}=D+k'_{(0)}+k'_{(2)}$ with $k'=k+k^2$. Hence $W=\Tr(D)+R$ with $R=\Tr(k'_{(0)}+k'_{(2)})$, and $W+W^2=\Tr(k)+R+R^2$, since
$\Tr(D)+\Tr(D)^2=\Tr(k)$. So $\Theta=\mu+\Tr(k)+R+R^2$, which is additive in~$k$. We use $h=h^4+\zeta$, $\zeta=\eta+\eta^2$, so that $(\varphi h)_{(r)}=\varphi_{(r)}h+(\varphi\zeta)_{(r)}$, and
$\Tr(\varphi h)=e^2\Tr(\varphi)$.

\emph{The part $\kappa=x^4C/(1+x)^4=Cx^4/(1+x^4)$.} Here $\kappa_{(r)}=\frac x{1+x}C_{(r)}$ and $(\kappa^2)_{(r)}=\frac{x^2}{1+x^2}(C^2)_{(r)}$, with $C_{(0)}=\gamma_0$, $C_{(2)}=\gamma_2$,
$(C^2)_{(0)}=\gamma_0+\gamma_2x$, $(C^2)_{(2)}=\gamma_1$. With $1/(1+x)=\mu z^2$: $\Tr(x/(1+x))=\mu$, $\Tr(x^2/(1+x^2))=\Tr(x^3/(1+x^2))=\mu^2$, so
$R(\kappa)=(\gamma_0+\gamma_2)(\mu+\mu^2)+\gamma_1\mu^2$; and $\Tr(\kappa)=\mu^4\Tr(z^4C)=\mu^4(\gamma_0q_{-4}+\gamma_1q_{-3}+\gamma_2q_{-2})=\gamma_0\mu^4+\gamma_1(\mu^3+\mu^4)+\gamma_2\mu^4$, as
$q_{-3}=\mu^{-1}+1$ and $q_{-4}=1$. Adding $R(\kappa)^2$ gives the contribution $\gamma_0\mu+\gamma_1(\mu^2+\mu^3)+\gamma_2\mu$.

\emph{The common part $k_0+k_1h$, $k_0=x^4/(1+x)^8$.} One computes $\varphi:=k_1+k_1^2=x(1+x+x^2)(1+x^3+x^4)(1+x+x^2+x^3+x^5)/(1+x)^8$, and
$$
\begin{gathered}
\varphi_{(0)}+\varphi_{(2)}=\frac{x(1+x+x^2)}{(1+x)^2},\qquad(\varphi\zeta)_{(0)}+(\varphi\zeta)_{(2)}=\frac{x^2(1+x+x^3)}{(1+x)^3},\\
\bigl(k_0+k_0^2+k_1^2\eta\bigr)_{(0)}+\bigl(k_0+k_0^2+k_1^2\eta\bigr)_{(2)}=\frac{x^4}{(1+x)^4},
\end{gathered}
$$
with $\zeta_{(0)}=x$, $\zeta_{(2)}=x/(1+x)$, $\zeta_{(1)}=\zeta_{(3)}=0$. Taking traces with $1/(1+x)=\mu z^2$ and~\eqref{A:A18:eq:q}: $R=(\mu^2+\mu^3+\mu^4)+(\mu+\mu^2)e^2$ and
$\Tr(k_0+k_1h)=(\mu^4+\mu^8)+(\mu+\mu^4)e^2$. With $e^4=e^2+\mu^2$, $R+R^2=(\mu^2+\mu^3+\mu^4+\mu^8)+(\mu+\mu^4)e^2$, so the common part contributes
$\mu+(\mu^4+\mu^8)+(\mu^2+\mu^3+\mu^4+\mu^8)=\mu+\mu^2+\mu^3$, the terms in $e^2$ cancelling.
\end{proof}

\subsubsection{End of the proof of Theorem~\ref{A:th:A18a}}

Part (i) is proved in Subsection~\ref{A:A18a:sub:part1}. For~(ii), let $c(t)=1+x^2$, and let $(a,b)$ be the class of $t$; then $\rho\equiv\varrho_{ab}\pmod 8$, and we write $\rho=\varrho_{ab}+8\sigma'$. By
Corollary~\ref{A:A18a:cor:shift} and Lemma~\ref{A:A18a:lem:Theta}, the law holds if and only if $\sum_{j\ne2}\ell_j(\sigma')\mu q_{j-2}=\Theta_{ab}$. As $\mu q_{-1}=\mu$, $\mu q_1=\mu^2$,
$\mu q_2=\mu^3$, and the $\mu q_{j-2}$ are independent, this means: $\ell_j(\sigma')=\theta_j$ for every $j\ne2$, where $\theta_1=1$ and the other $\theta_j=0$ for $00$ and~$11$; $\theta_3=\theta_4=1$, others
$0$, for $01$; $\theta_1=\theta_3=\theta_4=1$, others $0$, for $10$. Now $\rho_{ab}=\varrho_{ab}+8\sigma_{ab}$ with $\sigma_{00}=x^3+x^4$, $\sigma_{11}=x^3$, $\sigma_{01}=x^{10}$,
$\sigma_{10}=x^2+x^{10}$, and one reads off the definition that $\ell_j(\sigma_{ab})=\theta_j$ for every $j\ne2$ (for instance $x^{10}$ occurs only in $\ell_2,\ell_3,\ell_4$, and $x^3$ only in
$\ell_1,\ell_2$). Since the $\ell_j$ are additive, with $\rho=\rho_{ab}+8\sigma$ the condition is $\ell_j(\sigma)=0$ for every $j\ne2$. The law makes every $\nu_2(H_n(G))$ finite. \qed

\begin{proof}[Proof of Corollary~\ref{A:A18a:cor}]
If the law holds, then~\eqref{A:A18a:eq:S} holds, so $F_{c(t)}$ has the exponents $(0,2)^*$. Here $c(t)=t_2+t_4+(t_3+t_4)x^2$, and $F_0=0$, $F_{x^2}$ (order $2$) and
$F_1=1+x^2+O(x^6)$ (for which $H_2=1$) do not have them; so $c(t)=1+x^2$, that is, $t_2=t_3=1+t_4$, and $(a,b)=(t_1,t_2)$. If $a\ne b$, then $\rho=\rho_{ab}+8\sigma$ with
$\bar\sigma_{10}=1$ and $\bar\sigma_i=0$ for $i=7,14$, so $\ell_3(\sigma)=1$ and the law fails. If $a=b$, then $\sigma$ has degree at most~$4$, all $\ell_j(\sigma)$ with $j\ge3$ vanish, and the law
holds if and only if $\ell_1(\sigma)=\bar\sigma_2+\bar\sigma_3=0$, i.e. $c_2+c_3\equiv9\pmod{16}$ (as $(\rho_{ab})_2+(\rho_{ab})_3=9$ in both classes). Finally $a=b$ means $c_2\equiv c_1-1\pmod 8$, then
$t_4=1+t_1$ means $c_4\equiv c_1+2\pmod 8$, and $t_3=t_2$ follows from $c_2+c_3\equiv9\pmod8$. Conversely these congruences give $c(t)=1+x^2$, $a=b$ and $\ell_1(\sigma)=0$.
\end{proof}

\subsection{Theorem A18b}\label{A:A18b:sub:th}

Let $q_m$ be as in~\eqref{A:A18:eq:q}, and for $i\ge1$ put
\begin{equation}\label{A:A18b:eq:r}
r_i=\mu\,q_{i-2}+q_\nu+q_\nu^{\,2},\qquad\nu=\begin{cases}\lfloor i/4\rfloor&\text{if $i$ is even},\\ (i-1)/2&\text{if $i$ is odd}.\end{cases}
\end{equation}
These are polynomials in $\mu$: $r_1=r_3=\mu$, $r_2=0$, $r_4=\mu+\mu^2+\mu^3$, $r_5=\mu^2+\mu^3$, $r_6=\mu+\mu^2+\mu^5$, $r_7=\mu^2+\mu^3+\mu^5$,
$r_8=\mu^2+\mu^4+\mu^5+\mu^7$.

\emph{The series $F_M$.} Every $\rho\equiv1-x+2x^3\pmod4$ is $\rho_*+4t$ with $\rho_*=1-x+2x^3+4x^4$ and $t\in x\Z[x]$. Put
\begin{equation}\label{A:A18b:eq:Mt}
M_t=\bar t_2+(\bar t_1+\bar t_3)\,x^2+(1+x)\sum_{i\ge4}\bar t_ix^{i-4}\in\F_2[x],
\end{equation}
and, for $M\in\F_2[x]$, let $F_M\in\F_2[[x]]$ be the solution of $x^4F_M^{\,2}+(1+x)F_M=1+M$ (it is unique: the equation determines the coefficients one after the other).

For $\rho$ as below and $k\ge1$ let $D_k(\rho)\in\F_2$ be the bit $[\,\nu_2(H_{4k}(G))=8k-2\,]$.

\renewcommand{\theMTheorem}{A18b}%
\begin{MTheorem}\label{A:th:A18b}
Let $\rho=1+\sum_{i\ge1}c_ix^i\in\Z[x]$ with $\rho\equiv1-x+2x^3\pmod4$.
\begin{enumerate}
\item[(i)] $H_1(G)=1$ and $\nu_2(H_n(G))\ge2n-3$ for $n\ge2$. The statement, for every $n\ge2$,
\begin{equation}\label{A:A18b:eq:part1}
\nu_2(H_n(G))=2n-3\quad\text{if }n\equiv2,3\pmod4,\qquad\nu_2(H_n(G))\ge2n-2\quad\text{if }n\equiv0,1\pmod4,
\end{equation}
holds if and only if the H-fraction of $F_{M_t}$ over $\F_2$ has the exponents $(k_j)_{j\ge0}=(0,2)^*$. This is the case if
$M_t\in\{0,\ x,\ x+x^5,\ x^6+x^{10},\ x^6+x^9+x^{10},\ x+x^5+x^{13}\}$. Moreover $M_t\in\{0,x\}$ if and only if
\begin{equation}\label{A:A18b:eq:cond8}
c_4\equiv c_2+4,\qquad c_5\equiv c_1+c_3-1\pmod8,\qquad c_i\equiv0\pmod8\quad(i\ge6),
\end{equation}
so~\eqref{A:A18b:eq:cond8} implies~\eqref{A:A18b:eq:part1}; if $\deg\rho\le5$, \eqref{A:A18b:eq:part1} implies~\eqref{A:A18b:eq:cond8}.
\item[(ii)] Suppose~\eqref{A:A18b:eq:cond8} and $c_1+c_2+c_3\equiv1\pmod8$. Then for every $k\ge1$, $\nu_2(H_{4k}(G))=8k-2$ if and only if
$\nu_2(H_{4k+1}(G))=8k$. For every $\sigma=\sum_i\sigma_ix^i\in\Z[x]$, the series $L(\sigma)=\sum_kD_k(\rho+8\sigma)y^k-\sum_kD_k(\rho)y^k\in\F_2[[y]]$
satisfies, with $\mu=y/(1+y)^2$,
$$
L(\sigma)\in y\F_2[[y]],\qquad L(\sigma)+L(\sigma)^2=\sum_i\bar\sigma_i\,r_i .
$$
In particular, if $\rho$ satisfies the law
\begin{equation}\label{A:A18b:eq:law}
\nu_2\bigl(H_n(G)\bigr)=\begin{cases}2n-2&\text{if }n\equiv0,1\pmod4,\\ 2n-3&\text{if }n\equiv2,3\pmod4\end{cases}\qquad(n\ge1),
\end{equation}
then $\rho+8\sigma$ satisfies it if and only if $\sum_i\bar\sigma_ir_i=0$ in $\F_2[\mu]$.
\item[(iii)] The polynomials $\rho_*=1-x+2x^3+4x^4$ and $\rho_\star=1+3x-2x^3+4x^4$ satisfy the law~\eqref{A:A18b:eq:law}. Hence, if $\rho\equiv\rho_*$ or
$\rho\equiv\rho_\star\pmod8$, then~\eqref{A:A18b:eq:law} holds if and only if $\sum_i\bar\sigma_ir_i=0$, where $\sigma=(\rho-\rho_*)/8$ or $(\rho-\rho_\star)/8$.
\item[(iv)] Whether~\eqref{A:A18b:eq:law} holds depends only on $\rho$ modulo~$16$. When it holds, $H_n(G)\ne0$ for every $n\ge1$.
\end{enumerate}
\end{MTheorem}

\begin{Corollary}\label{A:A18b:cor}
Let $\rho=1+c_1x+\cdots+c_4x^4$ with $c_1\equiv3$, $c_2\equiv0$, $c_3\equiv2$, $c_4\equiv0\pmod4$. The law~\eqref{A:A18b:eq:law} holds for every $n\ge1$ if and only if
$$
c_1+c_3\equiv1\pmod{16},\qquad c_2\equiv0\pmod8,\qquad c_4\equiv4\pmod{16}.
$$
\end{Corollary}

The proof of the Corollary is in Section~\ref{A:A18b:sec:cor}.

\subsection{Proof of Theorem~\ref{A:th:A18b}}\label{A:A18b:sub:proof}

Here $\mu(x)=x^2/(1+x)\in\F_2[[x]]$ and $k=\sum_{j\ge0}\mu(x)^{2^j}$, so that $k+k^2=\mu(x)$, $k(x_1)=k(x_2)=e$, and $\Tr(Wk)=e\Tr(W)$ for $W\in\F_2(x)$ without
pole at the roots. Since the $x_i$ have valuation $\tfrac12$ in~$y$, $\Tr(S)\in y\F_2[[y]]$ for $S\in x\F_2[[x]]$, and $w\mapsto w+w^2$ is injective on $y\F_2[[y]]$.

\subsubsection{Two grafts}\label{A:A18b:sec:graft}

\begin{Lemma}\label{A:A18b:lem:graft}
Let $\rho\equiv1-x+2x^3\pmod4$. Then
$$
\frac1G=1-c_1x-2x^2g,\qquad g=\frac v{1+ux-2x^2g_2},
$$
with $g\in\Z[[x]]$, $\bar g=1$, $v=g(0)$ odd, $u\in R$ and $g_2\in R[[x]]$. Moreover $H_1(G)=1$ and
$H_n(G)=v^{n-1}\,2^{2n-3}\,H_{n-2}(g_2)$ for $n\ge2$.
\end{Lemma}

\begin{proof}
As $\bar G=\bar\rho\bar G^2$, $1/\bar G=\bar\rho=1+x$; so $1/G=1-c_1x-2x^2g$ with $g\in\Z[[x]]$. Insert this in $1/G(x^2)=\rho/G$ and reduce modulo~$4$, with
$c_1\equiv-1$: $1+x^2-2x^4g(x^2)\equiv(1-x+2x^3)(1+x-2x^2g)$. Since $2x^3\cdot2x^2g\equiv0$, this gives $2x^2\equiv2x^3+2x^4-2x^2(1+x)g+2x^4g^2$, that
is $x^2\bar g^2+(1+x)\bar g+1+x+x^2=0$. Its only solution in $\F_2[[x]]$ is $\bar g=1$. So $v=g(0)$ is odd, $v/g\equiv1\pmod2$, and $v/g=1+ux-2x^2g_2$ with $u$ even and
$g_2\in R[[x]]$. \eqref{A:A18:eq:step} twice gives $H_n(G)=H_{n-1}(2g)=2^{n-1}v^{n-1}H_{n-2}(2g_2)$.
\end{proof}

\begin{Lemma}[a change of $\rho$]\label{A:A18b:lem:shift}
Let $\rho$ be as in Lemma~\textup{\ref{A:A18b:lem:graft}}, $a\in\{1,2,3\}$, $\tau\in x\Z[x]$, and $\rho'=\rho+2^{a+1}\tau$. Let $\lambda_\tau\in x\F_2[[x]]$ be the solution of
$\lambda_\tau+\lambda_\tau^2=\bar\tau/(1+x)$, and put $S_\tau=(1+x)\lambda_\tau$ and $w(\tau)=x^{-4}\bigl(S_\tau-\pi_\tau\bigr)$, where $\pi_\tau$ is the part of degree at most~$3$ of $S_\tau$.
Then $g_2'\equiv g_2+2^{a-1}w(\tau)\pmod{2^a}$. In particular $g_2'\equiv g_2\pmod4$ if $a=3$.
\end{Lemma}

\begin{proof}
An element of $\F_2[[x]]$ times $2^{a+1}$ is well defined modulo $2^{a+2}$. As $\bar\rho=1+x$, $\rho'\equiv\rho\bigl(1+2^{a+1}\bar\tau/(1+x)\bigr)$, so
$G'\equiv G(1+2^{a+1}\lambda_\tau)$ and $1/G'\equiv1/G+2^{a+1}(1+x)\lambda_\tau\pmod{2^{a+2}}$. The terms of degree at least~$2$ give
$g'\equiv g+2^a\psi\pmod{2^{a+1}}$ with $\bar\psi=(S_\tau-S_{\tau,1}x)/x^2$ ($S_\tau(0)=0$). As $\bar g=1$ and $v$ is odd, $v'=g'(0)\equiv v+2^a\psi_0$ and
$v'/g'\equiv v/g+2^a(\psi+\psi_0)\pmod{2^{a+1}}$. The terms of degree at least~$2$ of $v/g=1+ux-2x^2g_2$ give $2x^2g_2'\equiv2x^2g_2+2^a(\psi+\psi_0+\psi_1x)$, that is
$g_2'\equiv g_2+2^{a-1}w(\tau)\pmod{2^a}$, since $(\psi+\psi_0+\psi_1x)/x^2=w(\tau)$ modulo~$2$.
\end{proof}

\subsubsection{Part (i): the series \texorpdfstring{$\bar g_2$}{g2 mod 2}}\label{A:A18b:sec:part1}

With $\rho=\rho_*+4t$ as in Subsection~\ref{A:A18b:sub:th} we have $c_i=(\rho_*)_i+4t_i$. In terms of~$t$, \eqref{A:A18b:eq:cond8} reads
\begin{equation}\label{A:A18b:eq:A}
\bar t_4=\bar t_2,\qquad\bar t_5=\bar t_1+\bar t_3,\qquad\bar t_i=0\quad(i\ge6),
\end{equation}
and $c_1+c_2+c_3\equiv1+4(t_1+t_2+t_3)\pmod8$.

\begin{Lemma}\label{A:A18b:lem:M}
\begin{enumerate}
\item[(a)] $\bar g_2$ for $\rho_*$ is the series $P\in\F_2[[x]]$ with $x^4P^2+(1+x)P+1=0$.
\item[(b)] For $\rho=\rho_*+4t$, $\bar g_2=F_{M_t}$, that is, $F=\bar g_2$ is the only solution in $\F_2[[x]]$ of
\begin{equation}\label{A:A18b:eq:FM}
x^4F^2+(1+x)F+1+M_t=0,
\end{equation}
with $M_t$ as in~\eqref{A:A18b:eq:Mt}.
\item[(c)] $M_t\in\{0,x\}$ if and only if~\eqref{A:A18b:eq:A} holds, and then $M_t=(\bar t_1+\bar t_2+\bar t_3)\,x$.
\end{enumerate}
\end{Lemma}

\begin{proof}
(a) is Step~1 of Section~\ref{A:A18b:sec:base} below. (b) By Lemma~\ref{A:A18b:lem:shift} with $a=1$, $F=P+w$ with $w=w(t)=(S-\pi)/x^4$, $S=S_t$, $\pi=\pi_t$. As
$S+S^2/(1+x)=\bar t$ and $x^4P^2+(1+x)P+1=0$,
\begin{align*}
x^4F^2+(1+x)F+1&=x^4w^2+(1+x)w=\frac{S^2+(1+x)S+\pi^2+(1+x)\pi}{x^4}\\
&=\frac{(1+x)\bar t+(1+x)\pi+\pi^2}{x^4}=:M_t ,
\end{align*}
a polynomial, since the left-hand side is a power series. It is additive in $\bar t$. For $t=x^i$, $i\ge4$, we have $S=x^i+(1+x)\sum_{k\ge1}x^{i2^k}/(1+x^{2^k})$, so $\pi=0$ and
$M=(1+x)x^{i-4}$. For $i=1,2,3$: $S\equiv x+x^2+x^3$, $x^2$, $x^3\pmod{x^4}$ respectively, and $M=x^6/x^4$, $x^4/x^4$, $x^6/x^4$, that is $x^2$, $1$, $x^2$. The
solution is unique, since the equation determines the coefficients one after the other. (c) Write $B=\sum_{i\ge4}\bar t_ix^{i-4}$. If $M_t\in\{0,x\}$ then $(1+x)B$ has degree at
most~$2$, so $B=b_0+b_1x$, and comparing coefficients, $b_0=\bar t_2$ and $b_1=\bar t_1+\bar t_3$; this is~\eqref{A:A18b:eq:A}. Conversely, under~\eqref{A:A18b:eq:A},
$M_t=\bar t_2+(\bar t_1+\bar t_3)x^2+(1+x)(\bar t_2+(\bar t_1+\bar t_3)x)=(\bar t_1+\bar t_2+\bar t_3)x$.
\end{proof}

Let $P'$ be the solution of~\eqref{A:A18b:eq:FM} with $M=x$: $x^4P'^2+(1+x)P'+1+x=0$.

\begin{Lemma}\label{A:A18b:lem:Hfrac}
$P$ and $P'$ have the periodic H-fractions
$$
P=\cfrac1{1+x+\cfrac{x^4}{1+x+\cfrac{x^4}{1+x+\cdots}}},\qquad P'=\cfrac1{1+\cfrac{x^4}{1+x+\cfrac{x^4}{1+\cfrac{x^4}{1+x+\cdots}}}},
$$
with $(k_j)_{j\ge0}=(0,2)^*$; so $s_{2i}=4i$, $s_{2i+1}=4i+1$, and for $F\in\{P,P'\}$, $H_m(F)=1$ if and only if $m\equiv0,1\pmod4$. Their denominators satisfy
$\bar Q_{2i+1}=(1+x)\kappa_i^{\,2}$ for $P$ and $\bar Q_{2i+1}=\kappa_i'$ for $P'$, where
$$
\sum_i\kappa_it^i=\frac1{1+(1+x)t+x^4t^2},\qquad\sum_i\kappa_i't^i=\frac1{1+(1+x)t+x^8t^2} .
$$
\end{Lemma}

\begin{proof}
$x^4P^2+(1+x)P+1=0$ is $P=1/(1+x+x^4P)$, and $x^4P'^2+(1+x)P'+1+x=0$ is $P'=1/\bigl(1+x^4P'/(1+x)\bigr)$ with $P'/(1+x)=1/(1+x+x^4P')$. Iterating gives the
continued fractions. The partial numerators are $x^4=x^{k_{j-1}+k_j+2}$ with $k_0=0$, and the partial denominators ($1+x$, or $1$ and $1+x$) have degree at most $k_j+1$; so these are
H-fractions. For $P$, $\bar Q_1=1+x$, $\bar Q_3=(1+x)^3$, and the matrix of one period has trace $(1+x)^2$ and determinant $x^8$; so $\bar Q_{2i+5}=(1+x)^2\bar Q_{2i+3}+x^8\bar Q_{2i+1}$, the
recurrence of $(1+x)\kappa_i^2$. For $P'$, $\bar Q_1=1$, $\bar Q_3=1+x$, and the matrix of one period has trace $1+x$ and determinant~$x^8$.
\end{proof}

\begin{Lemma}\label{A:A18b:lem:exotic}
For the four polynomials $M$ below, $F_M$ has the purely periodic H-fraction $F_M=1/(U_1+x^4/(U_2+x^4/(U_3+\cdots)))$ with the period $(U_1,\dots,U_P)$:
$$
\renewcommand{\arraystretch}{1.15}
\begin{array}{c|l|l}
M&(U_1,\dots,U_P)&(Q_{P-1},\ Q_P+x^4P_{P-1},\ P_P)\\ \hline
x+x^5&(1,1,1,1+x)&(1,\ 1+x,\ 1+x+x^5)\\
x^6+x^{10}&(1+x,\ V,\ 1+x,\ V,\ 1+x,\ 1+x)&(1+x)\cdot(1,\ 1+x,\ 1+x^6+x^{10})\\
x^6+x^9+x^{10}&(1+x,\ V,\ 1,\ V,\ 1+x,\ 1+x)&(1,\ 1+x,\ 1+x^6+x^9+x^{10})\\
x+x^5+x^{13}&(1,1,1,1,1,1,1,1+x)&(1,\ 1+x,\ 1+x+x^5+x^{13})
\end{array}
$$
where $V=1+x+x^2+x^3$. In particular their exponents are $(0,2)^*$.
\end{Lemma}

\begin{proof}
Let $P_j/Q_j$ be the convergents ($P_0=0$, $Q_0=1$, $P_1=1$, $Q_1=U_1$, $P_j=U_jP_{j-1}+x^4P_{j-2}$, the same for $Q_j$); the last column gives their values, computed from the
recurrence. The periodic continued fraction $\Phi$ satisfies $\Phi=(P_P+x^4\Phi P_{P-1})/(Q_P+x^4\Phi Q_{P-1})$, that is,
$x^4Q_{P-1}\Phi^2+(Q_P+x^4P_{P-1})\Phi+P_P=0$; by the table this is, up to the factor $1+x$ in the second line, $x^4\Phi^2+(1+x)\Phi+1+M=0$, so $\Phi=F_M$. The degrees of the $U_j$ are
at most $1$ ($j$ odd) and $3$ ($j$ even), and the partial numerators are $x^4=x^{k_{j-1}+k_j+2}$; this is an H-fraction with $(k_j)=(0,2)^*$.
\end{proof}

\begin{proof}[Proof of Theorem~\ref{A:th:A18b}\textup{(i)}]
By Lemma~\ref{A:A18b:lem:graft}, $H_1(G)=1$ and $\nu_2(H_n(G))=2n-3+\nu_2(H_{n-2}(g_2))$ for $n\ge2$. So~\eqref{A:A18b:eq:part1} holds if and only if $H_m(g_2)$ is a $2$-adic unit exactly for
$m\equiv0,1\pmod4$, that is, if and only if the indices of the H-fraction of $\bar g_2=F_{M_t}$ (Lemma~\ref{A:A18b:lem:M}(b)) are the integers $m\equiv0,1\pmod4$, that is, if and only if its
exponents are $(0,2)^*$. For $M_t\in\{0,x\}$ this holds by Lemma~\ref{A:A18b:lem:Hfrac} ($F_0=P$, $F_x=P'$), and for the four other polynomials by Lemma~\ref{A:A18b:lem:exotic}. By
Lemma~\ref{A:A18b:lem:M}(c), $M_t\in\{0,x\}$ if and only if~\eqref{A:A18b:eq:cond8}.

Conversely, let $\deg\rho\le5$, so that $\bar t_i=0$ for $i\ge6$, and suppose~\eqref{A:A18b:eq:A} fails. Write $\bar t=a+b$ with $a$ satisfying~\eqref{A:A18b:eq:A} and $b=b_4x^4+b_5x^5\ne0$.
By Lemma~\ref{A:A18b:lem:M}, $M_t=M_a+(1+x)(b_4+b_5x)$ with $M_a\in\{0,x\}$. If $b_4=1$, then $M_t(0)=1$, $\bar g_2(0)=0$, $H_1(g_2)$ is even and~\eqref{A:A18b:eq:part1} fails at $n=3$. If $b_4=0$, then
$M_t\in\{x^2,x+x^2\}$, and $\bar g_2\equiv(1+M_t)/(1+x)\pmod{x^3}$ is $1+x$ or $1+x^2$; in both cases $H_2(\bar g_2)=1$, and~\eqref{A:A18b:eq:part1} fails at $n=4$.
\end{proof}

\begin{Remark}[on the conditions found numerically]\label{A:A18b:rem:conv}
The conditions found numerically, in the search, for~\eqref{A:A18b:eq:part1} are~\eqref{A:A18b:eq:cond8}, that is $M_t\in\{0,x\}$: they are sufficient, but not necessary. Since every polynomial
$M\in\F_2[x]$ is an $M_t$ (take $\bar t_2=M(1)$, $\bar t_1=\bar t_3=0$ and $(1+x)\sum_{i\ge4}\bar t_ix^{i-4}=M+M(1)$), each $M$ of Lemma~\ref{A:A18b:lem:exotic} gives classes modulo~$8$ which
satisfy~\eqref{A:A18b:eq:part1} and not~\eqref{A:A18b:eq:cond8}. For example $M_t=x+x^5$ for
$$
\rho=1-x+2x^3+4x^4+4x^5+4x^6+4x^7+4x^8\qquad(t=x^5+x^6+x^7+x^8,\ c_6\equiv4\pmod8),
$$
and $M_t=x^6+x^{10}$ for $\rho=1-x+2x^3+4x^4+4x^{10}+4x^{11}+4x^{12}+4x^{13}$. An exact search (the H-fraction is computed step by step on the quadratic equation, and a repeated state
proves periodicity) over all $M$ of degree at most~$16$ finds exactly the six polynomials of~(i) with the exponents $(0,2)^*$; the others fail after finitely many steps. A description
of all of them is open. The law~\eqref{A:A18b:eq:law} in the four new families of classes is not studied here (for the two polynomials $\rho$ above it fails first at $n=12$ and $n=16$).
\end{Remark}

\subsubsection{Part (ii): the bits \texorpdfstring{$D_k$}{Dk}}\label{A:A18b:sec:part2}

Suppose~\eqref{A:A18b:eq:cond8} and $c_1+c_2+c_3\equiv1\pmod8$, that is, $\bar g_2=P$. Let $\Gamma$ be a lift of the H-fraction of~$P$, and write $g_2=\Gamma+2\Delta$.

\begin{Lemma}\label{A:A18b:lem:D}
For $k\ge1$ put $D_k=[x^{4k-3}]\bigl(\bar Q_{2k-1}\bar\Delta^{[0]}\bigr)\in\F_2$. Then $\nu_2(H_{4k}(G))=8k-2$ if and only if $D_k=1$, if and only if $\nu_2(H_{4k+1}(G))=8k$;
otherwise both valuations are larger. So $D_k(\rho)=D_k$, and
$$
\sum_{k\ge1}D_k(\rho)\,y^k=\cL(x^4\bar\Delta),\qquad\cL(S):=\Tr\bigl(S_{(0)}+S_{(2)}\bigr).
$$
\end{Lemma}

\begin{proof}
For $n=4k$ and $n=4k+1$ we have $n-2=s+1$ and $s+2$ with $s=4k-3=s_{2k-1}$ and $k_{2k-1}=2$. By Lemma~\ref{A:lem:mod4} both $H_{n-2}(g_2)$ are $\equiv2D_k\pmod4$ with
$D_k=[x^{s}](\bar Q_{2k-1}\bar\Delta^{[0]})$, and Lemma~\ref{A:A18b:lem:graft} gives the valuations. With $i=k-1$ and $\bar Q_{2i+1}=(1+x)\kappa_i^2$ (Lemma~\ref{A:A18b:lem:Hfrac}),
$D_{i+1}=[x^{4i+1}]((1+x)\kappa_i^2Z)=[x^{2i}](\kappa_i(Z^{[0]}+Z^{[1]}))$, $Z=\bar\Delta^{[0]}$, and $Z^{[0]}+Z^{[1]}=\bar\Delta_{(0)}+\bar\Delta_{(2)}$. Put $t=y/x^2$ in the generating
function of the~$\kappa_i$: for $W\in\F_2[[x]]$, $\sum_i\bigl([x^{2i}]\kappa_iW\bigr)y^i=[x^0]\,x^2W/V=[x^{-1}]\,xW/V=\Tr(xW)/y$ by Lemma~\ref{A:lem:resL}. So
$\sum_kD_ky^k=\Tr\bigl(x(\bar\Delta_{(0)}+\bar\Delta_{(2)})\bigr)$. With $S=x^4\bar\Delta$, which has no term of degree less than~$4$, $x\bar\Delta_{(0)}=S_{(0)}$ and $x\bar\Delta_{(2)}=S_{(2)}$.
\end{proof}

\begin{Lemma}\label{A:A18b:lem:Lform}
\begin{enumerate}
\item[(a)] $\cL(\pi)=0$ for every polynomial $\pi$ of degree at most~$3$ with $\pi(0)=0$.
\item[(b)] If $Y\in\F_2((x))$ and $Y+Y^2=\sigma$, then $\cL\bigl((1+x)Y\bigr)=\Tr(Y)+\Tr\bigl(R(\sigma)\bigr)$, where
$$
R(\sigma)=\sigma^{[0]}+\sigma^{[1]}+\sigma_{(0)}+\sigma_{(1)}+\sigma_{(2)}+x\,\sigma_{(3)} .
$$
\item[(c)] $R\bigl(x^i/(1+x)\bigr)=x^{\lfloor i/4\rfloor}$ if $i$ is even, $x^{(i-1)/2}$ if $i$ is odd; and $\Tr\bigl(x^i/(1+x)\bigr)=\mu\,q_{i-2}$.
\end{enumerate}
\end{Lemma}

\begin{proof}
(a) $\pi_{(0)}=0$ and $\pi_{(2)}=\pi_2$, and $\Tr(1)=0$. (b) For $S=(1+x)Y$, $S_{(0)}=Y_{(0)}+xY_{(3)}$ and $S_{(2)}=Y_{(2)}+Y_{(1)}$. Applying $S\mapsto S^{[0]},S^{[1]}$ to
$Y=Y^2+\sigma$ gives $Y^{[0]}=Y+\sigma^{[0]}$, $Y^{[1]}=\sigma^{[1]}$, then $Y_{(0)}=Y+\sigma^{[0]}+\sigma_{(0)}$, $Y_{(2)}=\sigma^{[1]}+\sigma_{(2)}$, $Y_{(1)}=\sigma_{(1)}$, $Y_{(3)}=\sigma_{(3)}$.
(c) $x^i/(1+x)=(x^i+x^{i+1})/(1+x^2)$: for $i$ even $\sigma^{[0]}=\sigma^{[1]}=x^{i/2}/(1+x)$, for $i$ odd $\sigma^{[0]}+\sigma^{[1]}=(x^{(i+1)/2}+x^{(i-1)/2})/(1+x)=x^{(i-1)/2}$. Next
$x^i/(1+x)=(x^i+x^{i+1}+x^{i+2}+x^{i+3})/(1+x^4)$, whose four terms lie in the four classes modulo~$4$; with $i=4q+c$ one finds
$\sigma_{(0)}+\sigma_{(1)}+\sigma_{(2)}+x\sigma_{(3)}=x^q$ for $c=0,2$ and $0$ for $c=1,3$. The trace follows from~\eqref{A:A18:eq:roots}.
\end{proof}

\begin{proof}[Proof of Theorem~\ref{A:th:A18b}\textup{(ii)}]
The first sentence is Lemma~\ref{A:A18b:lem:D}. Let $\rho'=\rho+8\sigma$. By Lemma~\ref{A:A18b:lem:shift} with $a=2$, $\bar\Delta'=\bar\Delta+w(\sigma)$ for the same lift, so
$x^4\bar\Delta'=x^4\bar\Delta+(1+x)\lambda_\sigma+\pi_\sigma$. By Lemmas~\ref{A:A18b:lem:D} and~\ref{A:A18b:lem:Lform}(a), (b), with $Y=\lambda_\sigma$,
$$
L(\sigma)=\cL\bigl((1+x)\lambda_\sigma\bigr)=\Tr(\lambda_\sigma)+\Tr\bigl(R(\bar\sigma/(1+x))\bigr).
$$
Here $\Tr(\lambda_\sigma)\in y\F_2[[y]]$ and $\Tr(\lambda_\sigma)+\Tr(\lambda_\sigma)^2=\Tr(\bar\sigma/(1+x))$. By Lemma~\ref{A:A18b:lem:Lform}(c), $\Tr(R)$ is a sum of $q_\nu$ with $\nu\ge0$,
which lie in $y\F_2[[y]]$ ($q_0=0$). Hence $L(\sigma)\in y\F_2[[y]]$, and $L(\sigma)+L(\sigma)^2=\sum_i\bar\sigma_i\bigl(\mu q_{i-2}+q_\nu+q_\nu^2\bigr)=\sum_i\bar\sigma_ir_i$. If $\rho$
satisfies the law, all $D_k(\rho)=1$, and $\rho+8\sigma$ (which satisfies~\eqref{A:A18b:eq:part1}, by~(i)) satisfies it if and only if $L(\sigma)=0$, that is, since $w\mapsto w+w^2$ is injective on
$y\F_2[[y]]$, if and only if $\sum_i\bar\sigma_ir_i=0$.
\end{proof}

\begin{Remark}[the classes with $\bar g_2=P'$]\label{A:A18b:rem:Pprime}
If~\eqref{A:A18b:eq:cond8} holds and $c_1+c_2+c_3\equiv5\pmod8$, then $\bar g_2=P'$, and the same proof, with $\bar Q_{2i+1}=\kappa'_i$ and the quartic polynomial
$V_4=(1+y)^2x^4+y(1+x)$ in Lemma~\ref{A:lem:resgen}, gives $\sum_kD_k(\rho)y^k=\Tr_4\bigl(x^2\bar\Delta^{[0]}\bigr)$, the sum over the four roots of~$V_4$. So $D_k(\rho+8\sigma)-D_k(\rho)$ is given by
$\Tr_4(x^2w(\sigma)^{[0]})$, which is not $L(\sigma)$: for $\sigma=x^2$, $L(\sigma)=0$, while $D_1$ changes (Section~\ref{A:A18b:sec:cor}). Statement~(ii) therefore needs the hypothesis
$c_1+c_2+c_3\equiv1\pmod8$. No polynomial of these four classes with the law is known.
\end{Remark}

\subsubsection{Part (iii)}\label{A:A18b:sec:base}

We show that $\sum_kD_k(\rho_*)y^k=e$, and that $\sum_kD_k(\rho_\star')y^k=0$ for $\rho_\star'=1+3x+6x^3+4x^4=\rho_\star+8x^3$. Since $e=y/(1+y)$, the first says that all
$D_k(\rho_*)=1$. For the second, $r_3=\mu$ gives $L(x^3)=e$ (the solution in $y\F_2[[y]]$ of $w+w^2=\mu$), so $\sum_kD_k(\rho_\star)y^k=0+e$ by~(ii) with $\sigma=-x^3$. Together with~(i)
this proves that $\rho_*$ and $\rho_\star$ satisfy the law, and~(iii) follows from~(ii). Both polynomials satisfy~\eqref{A:A18b:eq:cond8} and $c_1+c_2+c_3\equiv1\pmod8$.

\emph{Step 1: the equation of $g_2$ for $\rho_*$.} Here $G_*=1-x-x^2+3x^3+\cdots$, $1/G_*=1+x+2x^2-4x^4-\cdots$, $g=-1+2x^2+\cdots$, $v=-1$ and $u=0$:
$$
\frac1{G_*}=1+x+\frac{2x^2}{1-2x^2g_2} .
$$
We insert this in $1/G_*(x^2)=\rho_*(x)/G_*(x)$, with $a=g_2$, $b=g_2(x^2)$, and multiply by the denominators. The difference of the two sides is $-4x^4$ times
$$
4x^7ab+6x^6ab-4x^6b+2x^5ab-4x^5b-2x^4ab-3x^4b-2x^3a-2x^2a+2x^2-xa+2x+a+1,
$$
so that
\begin{equation}\label{A:A18b:eq:g4}
2(x^4+x^5+x^6)ab+x^4b+(1-x+2x^2+2x^3)a+1+2x+2x^2\equiv0\pmod4 .
\end{equation}
Modulo~$2$: $x^4\bar g_2^2+(1+x)\bar g_2+1=0$, so $\bar g_2=P$ (Lemma~\ref{A:A18b:lem:M}(a)).

\emph{Step 2: the equation of $\bar\Delta$.} Let $\Gamma\in\Z[[x]]$ be the solution of $x^4\Gamma^2+(1-x)\Gamma+1=0$, that is $\Gamma=-1/(1-x+x^4\Gamma)$, a lift of the H-fraction of~$P$ (all
$v_j=\pm1$). Let $\beta=(\Gamma^2-\Gamma(x^2))/2$. Squaring the equation of $\Gamma$ and subtracting its value at $x^2$ (with $\Gamma(x^2)^2\equiv\Gamma^4$) gives, as
$(1-x)^2+(1-x^2)=2-2x$, $\bar\beta=(1+x+x^4)P^2/(1+x)^2$. Inserting $a=\Gamma+2\Delta$, $b=\Gamma^2-2\beta+2\Delta(x^2)$ in~\eqref{A:A18b:eq:g4}:
$$
(1+x)\bar\Delta+x^4\bar\Delta^2=(x^4+x^5+x^6)P^3+x^4\bar\beta+(x^2+x^3)P+x+x^2 .
$$

\emph{Step 3: the series $Y$.} Put $Y=x^4\bar\Delta/(1+x)\in x^4\F_2[[x]]$, so that $x^4\bar\Delta=(1+x)Y$ and $Y+Y^2=\sigma_Y:=x^4/(1+x)^2$ times the right-hand side. With $h=x^4P/(1+x)$,
we have $h+h^2=\mu(x)^2$ and $k=h+\mu(x)$; write $P=(1+x)(k+\mu)/x^4$ (here $\mu=\mu(x)$) and use $k^2=k+\mu$. A direct computation gives $\sigma_Y=A+Bk$ with
$$
A=\frac{1+x+x^5+x^7+x^9}{x^2(1+x)^4},\qquad B=\frac{1+x^2+x^3+x^6+x^7}{x^4(1+x)^2}.
$$
Put $c_B=1/(x^2(1+x))$, $c_A=x/(1+x)^2$, $\Xi=c_A+c_Bk$ and $r_A=x(1+x+x^2)(1+x+x^3)/(1+x)^3$. Then
$$
\sigma_Y=\Xi+\Xi^2+\mu k+r_A,
$$
because $c_B+c_B^2+\mu=B$ (numerators over $x^4(1+x)^2$: $1+x^2+x^3$ and $x^6+x^7$), and $c_A+c_A^2+c_B^2\mu+r_A=A$ (numerators over $x^2(1+x)^4$: $x^3+x^4+x^5$,
$1+x$ and $x^3+x^4+x^7+x^9$).

\emph{Step 4: the bits.} By Lemma~\ref{A:A18b:lem:Lform}(b) and additivity of $R$, with $\tau_1=\Tr(Y)+\Tr(\Xi)$,
$$
\sum_kD_k(\rho_*)y^k=\cL\bigl((1+x)Y\bigr)=\tau_1+\cL\bigl((1+x)\Xi\bigr)+\Tr R(\mu k)+\Tr R(r_A),
$$
where we used $R(\Xi+\Xi^2)=\Xi+\Xi_{(0)}+\Xi_{(1)}+\Xi_{(2)}+x\Xi_{(3)}$ and $\cL((1+x)\Xi)=\Tr(\Xi_{(0)}+\Xi_{(1)}+\Xi_{(2)}+x\Xi_{(3)})$. From $k=k^2+\mu$ and
$\mu=(x^2+x^3)/(1+x^2)$: $k^{[0]}=k+x/(1+x)$, $k^{[1]}=x/(1+x)$, hence $k_{(0)}=k$, $k_{(1)}=x/(1+x)$, $k_{(2)}=1$, $k_{(3)}=1/(1+x)$. With these rules one finds
$$
\Xi_{(0)}=\Xi_{(1)}=\frac{1+k}{1+x},\quad\Xi_{(2)}=\Xi_{(3)}=\frac k{x(1+x)},\qquad R(\mu k)=\frac x{1+x}+k,\qquad R(r_A)=1 .
$$
Hence, by~\eqref{A:A18:eq:roots} and $\Tr(k)=2e=0$: $\cL((1+x)\Xi)=\Tr(k/x)=e\,q_{-1}=e$, $\Tr R(\mu k)=\Tr(x/(1+x))=\mu q_{-1}=\mu$, $\Tr R(r_A)=0$. Finally
$\tau_1+\tau_1^2=\Tr(\sigma_Y)+\Tr(\Xi)+\Tr(\Xi)^2=\Tr(\mu k)+\Tr(r_A)=\Tr(r_A)=\mu+\mu^2$, and $\tau_1$ has no constant term, since $\Tr(Y)\in y\F_2[[y]]$ and
$\Tr(\Xi)=\mu+\mu^2+\mu e$. So $\tau_1=\mu$, and $\sum_kD_k(\rho_*)y^k=\mu+e+\mu+0=e$.

\emph{Step 5: $\rho_\star'=1+3x+6x^3+4x^4$.} Here $G=1+3x+3x^2+15x^3+\cdots$, $1/G=1-3x+6x^2-\cdots$, $g=-3+12x-\cdots$, $v=-3$, $u=4$:
$1/G=1-3x+6x^2/(1+4x-2x^2g_2)$. The same computation gives the difference $4x^4$ times
\begin{multline*}
12x^7ab+14x^6ab-12x^6b-6x^5ab-24x^5a-16x^5b+6x^4ab-28x^4a+5x^4b\\
+24x^4+6x^3a+32x^3-22x^2a-4x^2+3xa+14x-3a-1,
\end{multline*}
which is, modulo~$4$, $2(x^4+x^5+x^6)ab+x^4b+(1-x+2x^2+2x^3)a-1+2x$. We take the lift $\Gamma''$ with $x^4\Gamma''^2+(1-x)\Gamma''-1=0$, that is $\Gamma''=1/(1-x+x^4\Gamma'')$. Then
$\bar\beta''=(1+(1+x+x^4)P^2)/(1+x)^2$ and $(1+x)\bar\Delta+x^4\bar\Delta^2=(x^4+x^5+x^6)P^3+x^4\bar\beta''+(x^2+x^3)P+x$. As in Step~3, $\sigma_Y=A+Bk$ with
$$
A=\frac{1+x+x^5+x^7+x^8+x^9}{x^2(1+x)^4},\qquad B\text{ as before},
$$
and $\sigma_Y=\Xi+\Xi^2+\mu k+r_A$ with the same $c_B$, $c_A=(1+x+x^2)/(1+x)$, $r_A=x^2(1+x+x^2+x^3+x^4)/(1+x)^3$ (numerators of $c_A+c_A^2$, $c_B^2\mu$, $r_A$ over
$x^2(1+x)^4$: $x^4+x^5+x^7+x^8$, $1+x$, $x^4+x^9$). Now
$$
\Xi_{(0)}=\frac k{1+x},\quad\Xi_{(1)}=\frac{x+k}{1+x},\quad\Xi_{(2)}=\frac1{1+x}+\frac k{x(1+x)},\quad\Xi_{(3)}=\frac k{x(1+x)},
$$
$R(\mu k)$ and $R(r_A)=1$ are as before, $\Tr(r_A)=\mu^2$ and $\Tr(\Xi)=\mu e$. So $\cL((1+x)\Xi)=\Tr(1)+\Tr(k/x)=e$, $\tau_1+\tau_1^2=\mu^2$ with $\tau_1$ without constant term, so
$\tau_1=e+\mu$, and $\sum_kD_k(\rho_\star')y^k=(e+\mu)+e+\mu+0=0$. \qed

\subsubsection{Part (iv), and the Corollary}\label{A:A18b:sec:cor}

\begin{proof}[Proof of Theorem~\ref{A:th:A18b}\textup{(iv)}]
The law~\eqref{A:A18b:eq:law} implies~\eqref{A:A18b:eq:part1}, which depends only on $\bar g_2$, and then it is the condition $D_k=1$ for every $k$ (Lemma~\ref{A:A18b:lem:D} and its analogue for
$P'$, Remark~\ref{A:A18b:rem:Pprime}), which depends only on $g_2$ modulo~$4$. By Lemma~\ref{A:A18b:lem:shift} with $a=3$, $g_2$ modulo~$4$, hence both, depend only on $\rho$ modulo~$16$.
When the law holds, $\nu_2(H_n(G))$ is finite for every $n$.
\end{proof}

\begin{proof}[Proof of Corollary~\ref{A:A18b:cor}]
Here $\bar t_i=0$ for $i\ge5$, and~\eqref{A:A18b:eq:A} reads $\bar t_4=\bar t_2$, $\bar t_1=\bar t_3$, that is $c_4\equiv c_2+4$ and $c_1+c_3\equiv1\pmod8$; then
$\bar t_1+\bar t_2+\bar t_3=\bar t_2$, and $\bar g_2=P$ if and only if $c_2\equiv0\pmod8$.

\emph{The classes with $c_2\equiv0\pmod8$.} Then $\rho\equiv\rho_*+8\sigma$ (if $c_1\equiv7\pmod8$) or $\rho\equiv\rho_\star+8\sigma\pmod{16}$ (if $c_1\equiv3\pmod8$), with $\deg\sigma\le4$, and
$c_1+c_3\equiv1+8(\sigma_1+\sigma_3)$, $c_4\equiv4+8\sigma_4\pmod{16}$. By~(iii) and~(iv), the law holds if and only if
$\sum_i\bar\sigma_ir_i=(\bar\sigma_1+\bar\sigma_3)\mu+\bar\sigma_4(\mu+\mu^2+\mu^3)=0$ ($r_2=0$), that is $c_1+c_3\equiv1$ and $c_4\equiv4\pmod{16}$.

\emph{The classes with $c_2\equiv4\pmod8$.} Then $\bar g_2=P'$ and the law fails. Indeed, by Lemma~\ref{A:lem:mod4} and Lemma~\ref{A:A18b:lem:Hfrac} ($\bar Q_1=1$, $\bar Q_3=1+x$),
$D_1=\bar\Delta_2$ and $D_2=\bar\Delta_8+\bar\Delta_{10}$. Let $\rho\equiv\rho_1+8\sigma\pmod{16}$ with $\rho_1=1-x+4x^2+2x^3$ (if $c_1\equiv7$) or $\rho_1=1+3x+4x^2-2x^3$ (if
$c_1\equiv3\pmod8$) and $\deg\sigma\le4$. By Lemma~\ref{A:A18b:lem:shift}, $\bar\Delta$ changes by $w(\sigma)$, whose coefficient of $x^j$ is that of $x^{j+4}$ in $S_\sigma$. For $\sigma=x,x^2,x^3,x^4$,
$$
S_x=x+x^2+x^3+x^6+\cdots,\quad S_{x^2}=x^2+x^4+x^5+x^6+\cdots,\quad S_{x^3}=x^3+x^6+\cdots,\quad S_{x^4}=x^4+x^8+\cdots,
$$
and the pairs $\bigl([x^6]S,\,[x^{12}]S+[x^{14}]S\bigr)$ are $(1,1)$, $(1,1)$, $(1,1)$, $(0,0)$ (from $S_\sigma=(1+x)\sum_{k\ge0}(\sigma/(1+x))(x^{2^k})$, with $15$ terms). For both $\rho_1$,
$(D_1,D_2)=(0,1)$: the determinants are
$$
\begin{gathered}
\rho_1=1-x+4x^2+2x^3:\quad H_4=-2^{10},\quad H_8=-2^{14}\cdot3299509,\\
\rho_1=1+3x+4x^2-2x^3:\quad H_4=2^7\cdot19,\quad H_8=2^{14}\cdot83764769 .
\end{gathered}
$$
Hence $D_1+D_2=1$ for every such $\rho$, and $D_1D_2=0$: the law fails at $n=4$ or at $n=8$.

\emph{The other classes.} If $c_4\not\equiv c_2+4$ or $c_1+c_3\not\equiv1\pmod8$, then~\eqref{A:A18b:eq:part1}, hence the law, fails, by the converse in~(i) for $\deg\rho\le5$.
\end{proof}

\subsection{Examples}

For Theorem~\ref{A:th:A18a}.
\begin{Example}
$\rho=1-2x-3x^2-4x^3$ (class $11$, $\sigma=-x^2-x^3$, $\ell_1(\sigma)=0$). $H_1,\dots,H_8$ are
$$
1,\ -9,\ 2^2\cdot29,\ 2^5\cdot135,\ 2^7\cdot1175,\ -2^8\cdot7875,\ -2^{10}\cdot1740625,\ 2^{13}\cdot52903125 .
$$
\end{Example}

\begin{Example}
$\rho=1-2x+5x^2+4x^3=\rho_{11}$. $H_1,\dots,H_8$ are
$$
1,\ -1,\ -2^2\cdot45,\ 2^5\cdot17,\ 2^7\cdot1659,\ 2^8\cdot833469,\ -2^{10}\cdot92499247,\ 2^{13}\cdot339770689 .
$$
\end{Example}

\begin{Example}[class $01$]
$\rho_{01}=1+2x-3x^2+4x^3+8x^{10}$ satisfies the law; without the term $8x^{10}$ it does not ($\ell_3=\ell_4=1$ fail). $H_1,\dots,H_8$ of $\rho_{01}$ are
$$
1,\ -5,\ -2^2\cdot15,\ 2^5\cdot61,\ 2^7\cdot1623,\ -2^8\cdot59795,\ -2^{10}\cdot1323731,\ 2^{13}\cdot68585 .
$$
\end{Example}

\begin{Example}[\eqref{A:A18a:eq:S} holds, not the law]
$\rho=1+2x+x^2+4x^4$ (class $00$, $\sigma=-x^3$, $\ell_1(\sigma)=1$): $\nu_2(H_4)=6$ instead of~$5$. $H_1,\dots,H_8$ are
$$
1,\ -1,\ -2^2,\ 2^6,\ 2^8\cdot17,\ -2^8\cdot191,\ -2^{10}\cdot4281,\ 2^{16}\cdot2505 .
$$
\end{Example}

For Theorem~\ref{A:th:A18b}.
\begin{Example}
$\rho=1-x+2x^3+4x^4=\rho_*$. The determinants $H_1,\dots,H_8$ are
$1,\ -2,\ -2^3,\ 2^6,\ 2^8\cdot5,\ 2^9\cdot17,\ 2^{11}\cdot17,\ -2^{14}\cdot73$.
\end{Example}

\begin{Example}
$\rho=1+3x-2x^3+4x^4=\rho_\star$. The determinants $H_1,\dots,H_8$ are
$1,\ -2\cdot3,\ 2^3,\ 2^6\cdot17,\ 2^8\cdot121,\ -2^9\cdot3485,\ -2^{11}\cdot209597,\ 2^{14}\cdot3547585$.
\end{Example}

\begin{Remark}
Part~(i) holds but not the law for $\rho=1+3x-2x^3+12x^4$ ($c_4\equiv12\pmod{16}$, $\sigma=x^4$, $r_4\ne0$): $\nu_2(H_4)=9$ instead of~$6$. The determinants $H_1,\dots,H_8$ are
$1,\ -2\cdot3,\ -2^3\cdot5,\ 2^9\cdot3,\ 2^{11}\cdot81,\ -2^9\cdot75573,\ -2^{11}\cdot7683579,\ 2^{14}\cdot536644845$.
\end{Remark}

\section{Method A20a: a law of excess \texorpdfstring{$0$}{0} at an odd prime, by a parity split}\label{A:sec:A20}

Here $\rho\equiv1$ modulo a prime~$p$, and the law is $\nu_p(H_n)=n-1$. As $G\equiv1\pmod p$, the H-fraction of~$G$ modulo~$p$ gives nothing. After one reduction step there remains the series
$\sum_k\sigma(x^{2^k})$ with $\rho\equiv1+p\,\sigma\pmod{p^2}$; its Hankel determinants are computed directly, over~$\Z$, by separating the even and the odd indices. For $p=2$ the theorem is contained in Theorem~\ref{A:th:A1} (Remark~\ref{A:A20:rem:two}). The symbols of this section have new meanings.

\subsection{The theorem}

\renewcommand{\theMTheorem}{A20a}%
\begin{MTheorem}\label{A:th:A20a}
Let $p$ be a prime, let $a,b,c$ be integers, and let $\rho\in\Z[x]$, of any degree, with $\rho(0)=1$ and
\begin{equation}\label{A:A20:eq:rho}
\rho\equiv1+p\,(ax+bx^2+cx^4)\pmod{p^2}.
\end{equation}
Then
\begin{equation}\label{A:A20:eq:law}
\nu_p\bigl(H_n(G)\bigr)=n-1\quad\text{for every }n\ge1
\end{equation}
if and only if $p$ does not divide $(a+b+c)(a+b)$. In this case $H_n(G)\ne0$ for every $n\ge1$.
\end{MTheorem}

The proof has three steps. Section~\ref{A:A20:sec:red} reduces the theorem to certain determinants $d_m(S)$ of a series $S$ over~$\Z$. Section~\ref{A:A20:sec:T}
computes the determinants of the series
\begin{equation}\label{A:A20:eq:T}
T=\sum_{k\ge0}x^{2^k}=\sum_{i\ge1}t_ix^i,\qquad t_i=[\,i\text{ is a power of }2\,]
\end{equation}
(the powers of~$2$ are $1,2,4,\dots$). Section~\ref{A:A20:sec:proof} expresses $d_m(S)$ by them and concludes.

\subsection{Reduction to the determinants \texorpdfstring{$d_m$}{d\_m}}\label{A:A20:sec:red}

For $F=\sum_{i\ge0}f_ix^i$ and $m\ge0$ put
$$
d_m(F)=\det(f_{i+j+2})_{0\le i,j\le m-1},\qquad d_0(F)=1 .
$$

\begin{Lemma}\label{A:A20:lem:red}
Let $\rho\equiv1+p\,\sigma\pmod{p^2}$ with $\rho(0)=1$ and $\sigma\in x\Z[x]$, and let $S=\sum_{k\ge0}\sigma(x^{2^k})$. Then, for every $n\ge1$,
\begin{equation}\label{A:A20:eq:red}
H_n(G)\equiv p^{\,n-1}\,d_{n-1}(S)\pmod{p^n}.
\end{equation}
Hence $\nu_p(H_n(G))\ge n-1$, with equality if and only if $p\nmid d_{n-1}(S)$.
\end{Lemma}

\begin{proof}
Modulo $p^2$ the product of the factors $1+p\,\sigma(x^{2^k})$ is $1+p\sum_k\sigma(x^{2^k})$, so $G\equiv1+pS\pmod{p^2}$. As $G(0)=1$, we can write $G=1+pT_0$ with
$T_0=\sum_{i\ge1}\theta_ix^i\in\Z[[x]]$ and $\theta_0=0$, and then $T_0\equiv S\pmod p$. The Hankel matrix of order~$n$ of~$G$ is the matrix $p\,(\theta_{i+j})_{0\le i,j\le n-1}$ with $1$ added
to the entry $(0,0)$. The determinant is linear in the row~$0$, so
$$
H_n(G)=p^{\,n}H_n(T_0)+p^{\,n-1}\det(\theta_{i+j})_{1\le i,j\le n-1}=p^{\,n-1}\bigl(d_{n-1}(T_0)+p\,H_n(T_0)\bigr).
$$
Finally $d_{n-1}(T_0)\equiv d_{n-1}(S)\pmod p$.
\end{proof}

\subsection{The determinants of \texorpdfstring{$T=\sum x^{2^k}$}{T}}\label{A:A20:sec:T}

For $n\ge0$ let $h_n$, $e_n$, $g_n$ be the determinants of order~$n$
$$
h_n=\det(t_{i+j+1}),\qquad e_n=\det(t_{i+j+2}),\qquad g_n=\det(t_{i+j+3})\qquad(0\le i,j\le n-1),
$$
and for $m\ge1$ let $f_m=\det(t_{i+j+4})_{0\le i,j\le m-2}$, a determinant of order $m-1$. Thus $h_0=e_0=g_0=f_1=1$, and $e_m=d_m(T)$.

We shall split the indices by parity, with two facts. First, $t_{2k}=t_k$ for $k\ge1$, and $t_{2k+1}=0$ for $k\ge1$, while $t_1=1$. Second:

\begin{Lemma}\label{A:A20:lem:block}
Let $M=(M_{ij})_{i,j\in I}$ be a symmetric matrix, where $I$ is a finite set of integers, and let $I_0$ and $I_1$ be the sets of the even and of the odd elements of~$I$.
\begin{enumerate}
\item[(a)] If $M_{ij}=0$ whenever $i\not\equiv j\pmod2$, then $\det M$ is the product of the determinants of the restrictions of $M$ to $I_0\times I_0$ and to $I_1\times I_1$.
\item[(b)] If $M_{ij}=0$ whenever $i\equiv j\pmod2$, then $\det M=0$ if $|I_0|\ne|I_1|$, and $\det M=(-1)^s\det(B)^2$ if $|I_0|=|I_1|=s$, where $B$ is the restriction of $M$ to
$I_0\times I_1$.
\end{enumerate}
\end{Lemma}

\begin{proof}
Put the elements of $I_0$ first and those of $I_1$ next, in the rows and in the columns; the determinant does not change. Now~(a) is clear. In~(b) the matrix becomes
$\begin{pmatrix}0&B\\B^{\mathsf T}&0\end{pmatrix}$. If, say, $|I_0|>|I_1|$, the rows of $I_0$ have at most $|I_1|$ nonzero columns, so they are linearly dependent; the other case is the same.
If $|I_0|=|I_1|=s$, then $s$ exchanges of columns give the matrix $\begin{pmatrix}B&0\\0&B^{\mathsf T}\end{pmatrix}$.
\end{proof}

\begin{Lemma}\label{A:A20:lem:rec}
\begin{enumerate}
\item[(a)] $h_{2s}=(-1)^sh_s^2$ and $h_{2s+1}=(-1)^se_s^2$ for $s\ge0$.
\item[(b)] $e_m=h_{\lceil m/2\rceil}\,e_{\lfloor m/2\rfloor}$ for $m\ge0$.
\item[(c)] $g_{2s}=(-1)^se_s^2$ and $g_{2s+1}=0$ for $s\ge0$.
\item[(d)] $f_m=e_{\lceil(m-1)/2\rceil}\,g_{\lfloor(m-1)/2\rfloor}$ for $m\ge1$.
\end{enumerate}
\end{Lemma}

\begin{proof}
In a determinant of order~$n$ the even indices are $2u$ with $0\le u<\lceil n/2\rceil$, and the odd ones are $2u+1$ with $0\le u<\lfloor n/2\rfloor$.

(b) If $t_{i+j+2}\ne0$, then $i+j+2\ge2$ is a power of~$2$, hence even, and $i\equiv j\pmod 2$. The two blocks of Lemma~\ref{A:A20:lem:block}(a) have the entries
$t_{2u+2v+2}=t_{u+v+1}$ and $t_{(2u+1)+(2v+1)+2}=t_{2(u+v+2)}=t_{u+v+2}$, with determinants $h_{\lceil m/2\rceil}$ and $e_{\lfloor m/2\rfloor}$.

(a) For $n=0$ the formula is $h_0=h_0^2=1$; let $n\ge1$. If $i\equiv j\pmod 2$, then $i+j+1$ is odd, and $t_{i+j+1}\ne0$ only for $i=j=0$. So the matrix of $h_n$ is a matrix $N$, with $N_{ij}=0$ for
$i\equiv j\pmod 2$, plus $1$ at the entry $(0,0)$. Let $N'$ be $N$ without the row~$0$ and the column~$0$; then $h_n=\det N+\det N'$. Both $N$ and $N'$ are as in
Lemma~\ref{A:A20:lem:block}(b), and a determinant of this kind vanishes when its order is odd.

If $n=2s$, then $\det N'=0$. The block $B$ of $N$ has the entries $t_{2u+(2v+1)+1}=t_{u+v+1}$, $0\le u,v<s$, so $\det N=(-1)^sh_s^2$. If $n=2s+1$, then $\det N=0$. The indices of $N'$ are
$1,\dots,2s$; the even ones are $2u+2$ and the odd ones $2v+1$, $0\le u,v<s$. The block $B$ of $N'$ has the entries $t_{(2u+2)+(2v+1)+1}=t_{u+v+2}$, so $\det N'=(-1)^se_s^2$.

(c) If $t_{i+j+3}\ne0$, then $i+j+3\ge3$ is a power of~$2$, hence even, and $i\not\equiv j\pmod2$. The block $B$ of Lemma~\ref{A:A20:lem:block}(b) has the entries $t_{2u+(2v+1)+3}=t_{u+v+2}$.

(d) If $t_{i+j+4}\ne0$, then $i+j+4$ is even and $i\equiv j\pmod2$. The two blocks have the entries $t_{2u+2v+4}=t_{u+v+2}$ and $t_{(2u+1)+(2v+1)+4}=t_{u+v+3}$, and the order is $m-1$.
\end{proof}

\begin{Proposition}\label{A:A20:prop:AB}
\begin{enumerate}
\item[(A)] All $h_n$ and $e_n$, $n\ge0$, are $1$ or $-1$. More precisely, for $n\ge0$,
\begin{equation}\label{A:A20:eq:signs}
h_n=(-1)^{\lfloor n/2\rfloor},\qquad e_n=(-1)^{\lfloor(n+1)/4\rfloor}\,e_{\lfloor n/2\rfloor}.
\end{equation}
\item[(B)] For $m\ge1$, $f_m=e_m$ if $m\equiv1,2\pmod4$, and $f_m=0$ if $m\equiv0,3\pmod4$.
\end{enumerate}
\end{Proposition}

\begin{proof}
(A) We have $h_0=e_0=1$. Let $n\ge1$, and suppose that $h_l,e_l\in\{1,-1\}$ for $l<n$. As $\lfloor n/2\rfloor<n$, Lemma~\ref{A:A20:lem:rec}(a) gives $h_n=(-1)^{\lfloor n/2\rfloor}$. As
$\lceil n/2\rceil\le n$, Lemma~\ref{A:A20:lem:rec}(b) then gives $e_n=h_{\lceil n/2\rceil}e_{\lfloor n/2\rfloor}\in\{1,-1\}$. Moreover
$\bigl\lfloor\lceil n/2\rceil/2\bigr\rfloor=\bigl\lfloor\lfloor(n+1)/2\rfloor/2\bigr\rfloor=\lfloor(n+1)/4\rfloor$, which is the second formula.

(B) By~(A) the squares in Lemma~\ref{A:A20:lem:rec} are equal to~$1$, so $g_{2s}=h_{2s+1}=(-1)^s$. For $s\ge0$, Lemma~\ref{A:A20:lem:rec}(d) and~(b) give
\begin{align*}
f_{4s+1}&=e_{2s}\,g_{2s}=(-1)^se_{2s},&e_{4s+1}&=h_{2s+1}\,e_{2s}=(-1)^se_{2s},\\
f_{4s+2}&=e_{2s+1}\,g_{2s}=(-1)^se_{2s+1},&e_{4s+2}&=h_{2s+1}\,e_{2s+1}=(-1)^se_{2s+1},
\end{align*}
and $f_{4s+3}=e_{2s+1}\,g_{2s+1}=0$, $f_{4s+4}=e_{2s+2}\,g_{2s+1}=0$.
\end{proof}

The first values are
$$
\begin{array}{c|rrrrrrrrrrrr}
m&1&2&3&4&5&6&7&8&9&10&11&12\\ \hline
e_m&1&1&-1&-1&-1&1&-1&-1&-1&-1&1&-1\\
f_m&1&1&0&0&-1&1&0&0&-1&-1&0&0
\end{array}
$$

\begin{Remark}\label{A:A20:rem:lit}
Part~(A) is known. The value of $h_n$ is \cite[Thm.~1.1]{Cig}, and it also follows from the factorization of the Hankel matrix in \cite[Thm.~1.2]{Bac04}; $e_n=\pm1$ is in \cite[Sect.~2]{Cig} and follows
from \cite[Thm.~10.1]{Bac04}. We gave a proof because it gives $g_n$ and~$f_m$ at the same time. We did not look for part~(B) in the literature, and we do not claim that it is new.
\end{Remark}

\subsection{Proof of Theorem~\ref{A:th:A20a}}\label{A:A20:sec:proof}

\begin{Proposition}\label{A:A20:prop:dm}
Let $a,b,c\in\Z$, $\sigma=ax+bx^2+cx^4$, $S=\sum_{k\ge0}\sigma(x^{2^k})$ and $K=a+b+c$. Then, over~$\Z$ and for every $m\ge1$,
\begin{equation}\label{A:A20:eq:dm}
d_m(S)=K^{m-1}\bigl(K\,e_m-c\,f_m\bigr)=
\begin{cases}
e_m\,K^m&\text{if }m\equiv0,3\pmod4,\\
e_m\,K^{m-1}(a+b)&\text{if }m\equiv1,2\pmod4,
\end{cases}
\end{equation}
where $e_m\in\{1,-1\}$, and $K^0=1$ also when $K=0$.
\end{Proposition}

\begin{proof}
We have $\sum_kx^{2\cdot2^k}=T-x$ and $\sum_kx^{4\cdot2^k}=T-x-x^2$. Hence
\begin{equation}\label{A:A20:eq:S}
S=aT+b(T-x)+c(T-x-x^2)=KT-(b+c)x-cx^2 .
\end{equation}
The coefficient of $x$ does not occur in $d_m(S)$, and that of $x^2$ occurs only in the entry $(0,0)$. So the matrix of $d_m(S)$ is $K\,(t_{i+j+2})_{0\le i,j\le m-1}$ with $-c$ added to the entry
$(0,0)$. The determinant is linear in the row~$0$, and the matrix $(t_{i+j+2})$ without the row~$0$ and the column~$0$ is $(t_{i+j+4})_{0\le i,j\le m-2}$, with determinant~$f_m$. Therefore
$d_m(S)=K^me_m-c\,K^{m-1}f_m$. Now use Proposition~\ref{A:A20:prop:AB}(B): if $m\equiv0,3\pmod4$, then $f_m=0$; if $m\equiv1,2\pmod4$, then $f_m=e_m$ and $K-c=a+b$.
\end{proof}

\begin{proof}[Proof of Theorem~\ref{A:th:A20a}]
By Lemma~\ref{A:A20:lem:red}, the law~\eqref{A:A20:eq:law} holds if and only if $p\nmid d_m(S)$ for every $m\ge1$ (for $m=0$, $d_0(S)=1$). If $p\nmid K(a+b)$, this is true
by~\eqref{A:A20:eq:dm}. Conversely, $d_1(S)=a+b$ and $d_3(S)=e_3K^3=-K^3$, so if $p$ divides $a+b$ or~$K$, then $p$ divides $d_1(S)$ or $d_3(S)$, and the law fails for $n=2$ or $n=4$. When the law holds,
every $\nu_p(H_n(G))$ is finite, so $H_n(G)\ne0$.
\end{proof}

When the condition of the theorem is not satisfied, \eqref{A:A20:eq:red} and~\eqref{A:A20:eq:dm} still tell for which $n$ the lower bound is reached.

\begin{Corollary}\label{A:A20:cor:other}
Let $\rho$ be as in~\eqref{A:A20:eq:rho}, $K=a+b+c$, and suppose that $p$ divides $K(a+b)$. Then $\nu_p(H_n(G))\ge n-1$ for every $n\ge1$, with equality exactly for the following~$n$:
\begin{enumerate}
\item[(a)] $n\equiv0,1\pmod4$, if $p\mid a+b$ and $p\nmid K$;
\item[(b)] $n=1$ and $n=2$, if $p\mid K$ and $p\nmid a+b$;
\item[(c)] $n=1$, if $p\mid K$ and $p\mid a+b$.
\end{enumerate}
\end{Corollary}

\begin{proof}
By Lemma~\ref{A:A20:lem:red} the equality holds if and only if $p\nmid d_{n-1}(S)$. It holds for $n=1$. For $m=n-1\ge1$ use~\eqref{A:A20:eq:dm}. In case~(a), $p\nmid d_m(S)$ if and only if
$m\equiv0,3\pmod4$. In cases~(b) and~(c), $p$ divides $d_m(S)$ for every $m\ge2$, and $d_1(S)=a+b$.
\end{proof}

\begin{Remark}[the case $\sigma=x^4$]\label{A:A20:rem:A19}
For $\rho\equiv1+px^4\pmod{p^2}$ we have $a+b=0$ and $K=1$, so $\rho$ is outside the theorem. Here $d_m(S)=e_m[\,m\equiv0,3\pmod4\,]$, and Corollary~\ref{A:A20:cor:other}(a) gives, for every prime~$p$,
$$
\nu_p(H_n(G))=n-1\quad(n\equiv0,1\pmod4),\qquad\nu_p(H_n(G))\ge n\quad(n\equiv2,3\pmod4).
$$
For $\rho=1+9x^2+9x^3+3x^4$ and $p=3$ the law $\nu_3(H_n)=n-1+[\,n\equiv2,3\pmod4\,]$ holds; it is proved in Section~\ref{A:sec:A19}. It does not follow from $\rho$ modulo~$9$: for $\rho=1+3x^4$ we have
$H_2(G)=H_3(G)=0$.
\end{Remark}

\begin{Remark}[the prime $2$]\label{A:A20:rem:two}
For $p=2$ the condition says that $a+b$ is odd and $c$ even, that is, $\rho\equiv1+2x$ or $\rho\equiv1+2x^2\pmod4$. These $\rho$ satisfy the hypotheses of Theorem~\ref{A:th:A1}, which gives the same law.
So Theorem~\ref{A:th:A20a} is of interest for odd~$p$.
\end{Remark}

\subsection{The sequences of the search, and examples}\label{A:A20:sec:search}

Theorem~\ref{A:th:A20a} proves $H_n\ne0$ for every~$n$ for the following $12$ sequences of the search, to which no other theorem of this part applies; $a,b,c$ are given modulo~$p$. For the two marked~$*$ the law
recorded by the search is another one, at $p=2$, with excess~$3$ and period~$16$; that law is not proved.
\begin{center}
\footnotesize\renewcommand{\arraystretch}{1.12}
\begin{tabular}{c|l|c|c|c}
$p$ & $\rho$ & $(a,b,c)$ & $a+b+c$ & $a+b$\\ \hline
$3$ & $1-6x-6x^2$ & $(1,1,0)$ & $2$ & $2$\\
$3$ & $1+3x+3x^2+9x^4$ & $(1,1,0)$ & $2$ & $2$\\
$3$ & $1-6x^2+9x^3+3x^4$ & $(0,1,1)$ & $2$ & $1$\\
$3$ & $1-6x+9x^3-6x^4$ & $(1,0,1)$ & $2$ & $1$\\
$3$ & $1-9x+6x^2+9x^4$ & $(0,2,0)$ & $2$ & $2$\\
$3$ & $1+6x^2+9x^3+9x^4$ & $(0,2,0)$ & $2$ & $2$\\
$3$ & $1+9x-6x^2+9x^4$ & $(0,1,0)$ & $1$ & $1$\\
$3$ & $1+6x+6x^2-9x^3+9x^4$ & $(2,2,0)$ & $1$ & $1$\\
$3$ & $1+6x+9x^2-9x^3+6x^4$ & $(2,0,2)$ & $1$ & $2$\\
$3$ & $1-6x-6x^2+6x^4\ \ *$ & $(1,1,2)$ & $1$ & $2$\\ \hline
$5$ & $1+5x+5x^2+5x^4$ & $(1,1,1)$ & $3$ & $2$\\
$5$ & $1+10x+10x^2-10x^4\ \ *$ & $(2,2,3)$ & $2$ & $4$
\end{tabular}
\end{center}

\begin{Example}
$p=5$, $\rho=1+5x+5x^2+5x^4$, with $a+b+c=3$ and $a+b=2$. The law is $\nu_5(H_n)=n-1$, and $H_1,\dots,H_8$ are
$$
1,\ -5\cdot3,\ 5^2\cdot11,\ 5^3\cdot313,\ 5^4\cdot7824,\ -5^5\cdot460932,\ -5^6\cdot7436584,\ 5^7\cdot6133229568 .
$$
\end{Example}

\begin{Example}
$p=3$, $\rho=1-6x^2+9x^3+3x^4$, with $a+b+c\equiv2$ and $a+b\equiv1\pmod3$. The law is $\nu_3(H_n)=n-1$, and $H_1,\dots,H_8$ are
$$
1,\ -3\cdot2,\ 3^2\cdot17,\ 3^3\cdot349,\ -3^4\cdot7666,\ -3^5\cdot1387888,\ -3^6\cdot246649816,\ 3^7\cdot44738467696 .
$$
\end{Example}

\begin{Example}[outside the theorem]\label{A:A20:ex:out}
$p=3$, $\rho=1+9x^2+9x^3+3x^4\equiv1+3x^4\pmod9$, with $a+b\equiv0\pmod3$. $H_1,\dots,H_8$ are
$$
1,\ 3^2,\ -3^3\cdot26,\ -3^3\cdot2701,\ 3^4\cdot18134,\ -3^6\cdot841556,\ -3^7\cdot17422314472,\ -3^7\cdot16490015056144 .
$$
The valuation is $n-1$ exactly for $n=1,4,5,8$, as Corollary~\ref{A:A20:cor:other}(a) says.
\end{Example}

\section{Methods A19a and A19b: laws of excess \texorpdfstring{$1$}{1} at an odd prime}\label{A:sec:A19}

Here again $\rho\equiv1$ modulo a prime~$p$, but now $\rho\equiv1+p\kappa x^a\pmod{p^2}$ with $a=4$ or $a=3$. For $a=4$ this is the case $\sigma=\kappa x^4$ of Section~\ref{A:sec:A20}, where the bound $n-1$ is reached only for some~$n$
(Corollary~\ref{A:A20:cor:other}(a)). For the other~$n$ we compute the next $p$-adic digit of~$H_n$. We use the determinants of Section~\ref{A:sec:A20}; the other symbols of this section have new meanings.

\subsection{The theorems}

\renewcommand{\theMTheorem}{A19a}%
\begin{MTheorem}\label{A:th:A19a}
Let $p$ be a prime, let $\kappa,\tau_1,\tau_2,\tau_3$ be integers with $p\nmid\kappa$, and let $\rho\in\Z[x]$ with $\rho(0)=1$ and
\begin{equation}\label{A:A19:eq:rhoa}
\rho\equiv1+p\,\kappa x^4+p^2(\tau_1x+\tau_2x^2+\tau_3x^3)\pmod{p^3}.
\end{equation}
Then
\begin{equation}\label{A:A19:eq:lawa}
\nu_p\bigl(H_n(G)\bigr)=n-1+[\,n\equiv2,3\pmod4\,]\quad\text{for every }n\ge1
\end{equation}
if and only if $p\nmid\tau_1+\tau_2$ and $p\nmid\tau_1+\tau_2-2\tau_3$. In this case $H_n(G)\ne0$ for every $n\ge1$.
\end{MTheorem}

\renewcommand{\theMTheorem}{A19b}
\begin{MTheorem}\label{A:th:A19b}
Let $p$ be a prime, let $\kappa,\tau_1,\tau_2,\tau_4$ be integers with $p\nmid\kappa$, and let $\rho\in\Z[x]$ with $\rho(0)=1$ and
\begin{equation}\label{A:A19:eq:rhob}
\rho\equiv1+p\,\kappa x^3+p^2(\tau_1x+\tau_2x^2+\tau_4x^4)\pmod{p^3}.
\end{equation}
If $p\mid\tau_1+\tau_2+\tau_4$ and $p\nmid\tau_4$, then
\begin{equation}\label{A:A19:eq:lawb}
\nu_p\bigl(H_n(G)\bigr)=n-1+[\,n\equiv2\pmod3\,]\quad\text{for every }n\ge1,
\end{equation}
and $H_n(G)\ne0$ for every $n\ge1$. If $p=2$ or $p=3$, this condition is also necessary for~\eqref{A:A19:eq:lawb}.
\end{MTheorem}

A multiple of $p^2$ in the coefficient of $x^4$ in~\eqref{A:A19:eq:rhoa}, or of $x^3$ in~\eqref{A:A19:eq:rhob}, is included in~$p\kappa$. So for $\deg\rho\le4$ the
hypotheses~\eqref{A:A19:eq:rhoa} and~\eqref{A:A19:eq:rhob} only say that $\rho\equiv1+p\kappa x^a\pmod{p^2}$ with $p\nmid\kappa$, where $a=4$ and $a=3$ respectively.

\begin{Corollary}\label{A:A19:cor:three}
For every $n\ge1$,
\begin{enumerate}
\item[(a)] $\nu_3(H_n(G))=n-1+[\,n\equiv2,3\pmod4\,]$ for $\rho=1+9x^2+9x^3+3x^4$ and for $\rho=1-9x-9x^2+9x^3-6x^4$;
\item[(b)] $\nu_3(H_n(G))=n-1+[\,n\equiv2\pmod3\,]$ for $\rho=1-9x^2+3x^3+9x^4$.
\end{enumerate}
\end{Corollary}

\begin{proof}
Take $p=3$. In~(a), $\kappa$ is $1$ and $-2$, and $(\tau_1,\tau_2,\tau_3)$ is $(0,1,1)$ and $(-1,-1,1)$; the two numbers of Theorem~\ref{A:th:A19a} are $1,-1$ and $-2,-4$. In~(b),
$\kappa=1$ and $(\tau_1,\tau_2,\tau_4)=(0,-1,1)$, with $\tau_1+\tau_2+\tau_4=0$ and $\tau_4=1$.
\end{proof}

Both theorems follow from a criterion for $\rho$ of any degree (Proposition~\ref{A:A19:prop:crit}). The idea is as follows. Modulo~$p$, the series $(G-1)/p$ is $\kappa\sum_kx^{a2^k}$, whose exponents are all
divisible by~$a$. So its Hankel matrices split into blocks according to the residues of the indices modulo~$a$, and for $a=3,4$ each of them is either invertible or has a kernel of dimension~$1$. In the second case the
next $p$-adic digit of the determinant is a quadratic form evaluated at the vector which spans the kernel, and this vector can be controlled.

\subsection{Orthogonal polynomials of the series \texorpdfstring{$\sum x^{2^k}$}{sum x**(2**k)}}\label{A:A19:sec:t}

Let $t_i$, $h_n$, $e_n$ and $g_n$ be as in Section~\ref{A:sec:A20}: $t_i=[\,i\text{ is a power of }2\,]$, $h_n=\det(t_{i+j+1})$, $e_n=\det(t_{i+j+2})$, $g_n=\det(t_{i+j+3})$ $(0\le i,j\le n-1)$. By
Proposition~\ref{A:A20:prop:AB}(A) and Lemma~\ref{A:A20:lem:rec}(c), for $n,k\ge0$,
\begin{equation}\label{A:A19:eq:heg}
h_n=(-1)^{\lfloor n/2\rfloor},\qquad e_n\in\{1,-1\},\qquad g_{2k}=(-1)^k,\qquad g_{2k+1}=0 .
\end{equation}
We shall often use the following fact, as in the proof of Lemma~\ref{A:A20:lem:block}. If $B$ is an $M\times N$ matrix, then
\begin{equation}\label{A:A19:eq:block}
\det\begin{pmatrix}0&B\\B^{\mathsf T}&0\end{pmatrix}=
\begin{cases}(-1)^N\det(B)^2&\text{if }M=N,\\0&\text{if }M\ne N.\end{cases}
\end{equation}

For $s\ge0$ let
$$
P_s(y)=\sum_{j=0}^s\pi_jy^j,\qquad\pi_s=1,\qquad\text{with}\qquad\sum_{j=0}^s\pi_j\,t_{i+j+1}=0\quad(0\le i\le s-1).
$$
This monic polynomial exists, is unique, and has integer coefficients, because the linear system for $\pi_0,\dots,\pi_{s-1}$ has the determinant $h_s=\pm1$. It is the $s$-th orthogonal polynomial of
the moments $t_1,t_2,t_3,\dots$. We write
$$
P_s(y)^2=\sum_{l\ge0}q_{s,l}\,y^l .
$$
For instance,
\begin{equation}\label{A:A19:eq:P}
P_0=1,\qquad P_1=y-1,\qquad P_2=y^2+y-1,\qquad P_3=y^3+y^2-1 .
\end{equation}

\begin{Lemma}\label{A:A19:lem:q}
For every $s\ge0$, $q_{s,0}=1$ and $q_{s,1}=-2\,[\,s\equiv1,2\pmod4\,]$.
\end{Lemma}

\begin{proof}
For $s=0$ this is clear. Let $s\ge1$. The columns $j=1,\dots,s$ of the system have the entries $t_{i+j+1}$, $0\le i\le s-1$, with determinant~$e_s$. So, by Cramer's rule, $\pi_0=(-1)^se_s/h_s=\pm1$. Hence $q_{s,0}=\pi_0^2=1$.

Let $N=\lceil s/2\rceil$. Consider the equations with $i=2u$, $0\le u\le N-1$. The index $2u+j+1$ is odd if $j$ is even, and then $t_{2u+j+1}\ne0$ only for $u=j=0$. If $j=2v+1$, then $0\le v\le N-1$ and
$t_{2u+2v+2}=t_{u+v+1}$. So these equations are
$$
\sum_{v=0}^{N-1}t_{u+v+1}\,\pi_{2v+1}=-\pi_0\,[\,u=0\,]\qquad(0\le u\le N-1).
$$
The determinant of this system is $h_N$, and its matrix without the row~$0$ and the column~$0$ is $(t_{u+v+3})_{0\le u,v\le N-2}$. By Cramer's rule, $\pi_1=-\pi_0\,g_{N-1}/h_N$. If $N$ is even, then $g_{N-1}=0$ and $\pi_1=0$. If $N=2k+1$, then
$g_{2k}=(-1)^k=h_{2k+1}$ and $\pi_1=-\pi_0$. Now $q_{s,1}=2\pi_0\pi_1$, and $N$ is odd if and only if $s\equiv1,2\pmod4$.
\end{proof}

\subsection{The determinants modulo \texorpdfstring{$p$}{p}}\label{A:A19:sec:modp}

As in Section~\ref{A:sec:A20}, $d_m(F)=\det(f_{i+j+2})_{0\le i,j\le m-1}$ for $F=\sum_{i\ge0}f_ix^i$ and $m\ge0$. For $a\ge1$ let
\begin{equation}\label{A:A19:eq:Sa}
S_a=\sum_{k\ge0}x^{a2^k},
\end{equation}
so that the coefficient of $x^{ai}$ in $S_a$ is $t_i$ for $i\ge1$, and the coefficients of the other powers of~$x$ are~$0$.

\begin{Proposition}\label{A:A19:prop:Sa}
Let $a\ge1$. If $m\equiv0$ or $-1\pmod a$, then $d_m(S_a)=\pm1$; otherwise $d_m(S_a)=0$.
\end{Proposition}

\begin{proof}
Let $m=as+r_0$ with $0\le r_0\le a-1$. Let $I_r$ be the set of the indices $i\equiv r\pmod a$, $0\le i\le m-1$; then $|I_r|=s+[\,r<r_0\,]$. The entry $(i,j)$ of the matrix is~$0$ unless $a$ divides $i+j+2$. So the rows
of~$I_r$ have nonzero entries only in the columns of~$I_{r'}$, where $r'=a-2-r$ for $0\le r\le a-2$, and $r'=r$ for $r=a-1$. The entries are
\begin{equation}\label{A:A19:eq:entries}
\begin{aligned}
&t_{u+v+1}&&\text{for }i=au+r,\ j=av+r',\ 0\le r\le a-2;\\
&t_{u+v+2}&&\text{for }i=au+r,\ j=av+r,\ r=a-1.
\end{aligned}
\end{equation}
Hence, up to the same permutation of the rows and of the columns, the matrix is a direct sum of blocks: one block for each pair $\{r,r'\}$ with $r\ne r'$, of the form~\eqref{A:A19:eq:block}, and one block for each $r$ with $r=r'$.

If $1\le r_0\le a-2$, then $|I_0|=s+1$ and $|I_{a-2}|=s$ (here $a\ge3$, so $0\ne a-2$). The block of the pair $\{0,a-2\}$ has determinant~$0$ by~\eqref{A:A19:eq:block}, and $d_m(S_a)=0$.

If $r_0=0$, all $|I_r|$ are equal to~$s$; if $r_0=a-1$, then $|I_r|=s+1$ for $r\le a-2$ and $|I_{a-1}|=s$. In both cases $|I_r|=|I_{r'}|$ for every~$r$. A block with $r\ne r'$ has the determinant $\pm h_N^2$ with
$N=|I_r|$, a block with $r=r'\le a-2$ has the determinant $h_N$, and the block with $r=a-1$ has the determinant~$e_s$. By~\eqref{A:A19:eq:heg} all of them are $\pm1$.
\end{proof}

Now we return to~$G$. Suppose that $\rho\equiv1\pmod p$ and write $G=1+pT$; then $T\in x\Z[[x]]$. In the proof of Lemma~\ref{A:A20:lem:red} we found that, for every $n\ge1$,
\begin{equation}\label{A:A19:eq:red}
H_n(G)=p^{\,n-1}\bigl(d_{n-1}(T)+p\,H_n(T)\bigr).
\end{equation}

\begin{Corollary}\label{A:A19:cor:i}
Let $a\ge1$, $p\nmid\kappa$, and $\rho\equiv1+p\kappa x^a\pmod{p^2}$ with $\rho(0)=1$. Then $\nu_p(H_n(G))=n-1$ if $n\equiv0$ or $1\pmod a$, and $\nu_p(H_n(G))\ge n$ otherwise.
\end{Corollary}

\begin{proof}
Modulo~$p^2$, $G\equiv1+p\kappa\sum_kx^{a2^k}$, so $T\equiv\kappa S_a\pmod p$ and $d_{n-1}(T)\equiv\kappa^{n-1}d_{n-1}(S_a)\pmod p$. Use \eqref{A:A19:eq:red} and Proposition~\ref{A:A19:prop:Sa} with $m=n-1$.
\end{proof}

\subsection{The next digit, and the criterion}\label{A:A19:sec:crit}

From now on $a=3$ or $a=4$.

\begin{Proposition}[criterion]\label{A:A19:prop:crit}
Let $p$ be a prime, $a\in\{3,4\}$, $\kappa\in\Z$ with $p\nmid\kappa$, $\tau=\sum_{c\ge1}\tau_cx^c\in\Z[x]$ of any degree, and let $\rho\in\Z[x]$ with $\rho(0)=1$ and
\begin{equation}\label{A:A19:eq:rho}
\rho\equiv1+p\,\kappa x^a+p^2\tau(x)\pmod{p^3}.
\end{equation}
For $s\ge0$ put
\begin{equation}\label{A:A19:eq:Q}
\Lambda_s=\sum_{c\ge1}\tau_c\sum_{\substack{k\ge0\\ c\,2^k\equiv2\ (\mathrm{mod}\ a)}}q_{s,\,(c2^k-2)/a}\ \in\Z .
\end{equation}
Then, for $n\ge1$ and $s=\lfloor(n-1)/a\rfloor$,
\begin{enumerate}
\item[(i)] if $n\equiv0$ or $1\pmod a$, then $\nu_p(H_n(G))=n-1$;
\item[(ii)] if $n\not\equiv0,1\pmod a$, then $\nu_p(H_n(G))\ge n$, with equality if and only if $p\nmid\Lambda_s$.
\end{enumerate}
\end{Proposition}

The sum over $k$ in~\eqref{A:A19:eq:Q} is finite, since $q_{s,l}=0$ for $l>2s$. A condition $c2^k\equiv2\pmod a$ implies $c2^k\ge2$, so the indices are nonnegative.

\begin{proof}
Part~(i) and the inequality in~(ii) are Corollary~\ref{A:A19:cor:i}. Let $n\not\equiv0,1\pmod a$ and $m=n-1$. Then $m=as+r_0$ with $1\le r_0\le a-2$: that is, $r_0=1$ if $a=3$, and $r_0\in\{1,2\}$ if $a=4$.

\medskip\noindent
\emph{Step 1: the series $T$ modulo~$p^2$.} Write $\rho=1+p\sigma$, so that $\sigma\equiv\kappa x^a+p\tau\pmod{p^2}$. Expanding the product $G=\prod_k(1+p\,\sigma(x^{2^k}))$ gives
$$
T\equiv\sum_{k\ge0}\sigma(x^{2^k})+p\sum_{0\le j<k}\sigma(x^{2^j})\sigma(x^{2^k})\equiv\kappa S_a+p\Delta\pmod{p^2},
$$
\begin{equation}\label{A:A19:eq:Delta}
\Delta=\sum_{i\ge0}\delta_ix^i=\sum_{k\ge0}\tau(x^{2^k})+\kappa^2\sum_{0\le j<k}x^{a(2^j+2^k)} .
\end{equation}
All the exponents in the last sum are divisible by~$a$. As $a\nmid2$, the last sum does not contribute to $\delta_i$ if $i\equiv2\pmod a$, and
\begin{equation}\label{A:A19:eq:delta}
\delta_{al+2}=\sum_{c\ge1}\tau_c\cdot\#\{k\ge0:\ c\,2^k=al+2\}\qquad(l\ge0).
\end{equation}

\medskip\noindent
\emph{Step 2: $H_n(T)\equiv0\pmod p$.} We have $H_n(T)\equiv\kappa^nH_n(S_a)\pmod p$. The entry $(i,j)$ of the Hankel matrix of $S_a$ is~$0$ unless $i+j\equiv0\pmod a$. So the rows $i\equiv1$ have nonzero entries only in the
columns $j\equiv a-1$, modulo~$a$. The indices run from $0$ to $n-1=as+r_0$ with $1\le r_0\le a-2$, so there are $s+1$ such rows and $s$ such columns. These rows are linearly dependent, and $H_n(S_a)=0$.

\medskip\noindent
\emph{Step 3: the matrix of $d_m(\kappa S_a)$.} Let $M$ be the matrix of $d_m(\kappa S_a)$, and let $I_r$ be as in the proof of Proposition~\ref{A:A19:prop:Sa}: $|I_r|=s+[\,r<r_0\,]$. In particular $|I_0|=s+1$ and $|I_{a-2}|=s$. With the indices of $I_0$ first, then
those of $I_{a-2}$, then the others,
$$
M=\begin{pmatrix}A&0\\0&C\end{pmatrix},\qquad A=\begin{pmatrix}0&B\\B^{\mathsf T}&0\end{pmatrix},\qquad B=\kappa\,(t_{u+v+1})_{0\le u\le s,\ 0\le v\le s-1}.
$$
If $a=3$, then $C$ is the block of $I_2$, and $\det C=\kappa^se_s$. If $a=4$, then $C$ is the direct sum of the blocks of $I_1$ and $I_3$, and by~\eqref{A:A19:eq:entries} $\det C=\kappa^{N+s}h_Ne_s$ with $N=|I_1|$. So $p\nmid\det C$ in both cases.

\medskip\noindent
\emph{Step 4: the adjugate of $A$.} The first $s$ rows of $B$ have the determinant $\kappa^sh_s\ne0$, so $B$ has rank~$s$. If $A\binom{\xi}{\eta}=0$, then $B\eta=0$ and $B^{\mathsf T}\xi=0$. So $\eta=0$, and $\xi$ is a multiple of the vector
$\pi=(\pi_0,\dots,\pi_s)^{\mathsf T}$ of the coefficients of~$P_s$. Hence $\det A=0$, and the kernel of~$A$ is spanned by $w=\binom{\pi}{0}$. As $A\operatorname{adj}(A)=0$ and $\operatorname{adj}(A)$ is symmetric, $\operatorname{adj}(A)=\lambda\,ww^{\mathsf T}$ for a number~$\lambda$. Since $\pi_s=1$, $\lambda$ is the entry of
$\operatorname{adj}(A)$ at the place $(s,s)$, that is, the determinant of~$A$ without the last row and the last column of~$I_0$. By~\eqref{A:A19:eq:block},
$\lambda=(-1)^s(\kappa^sh_s)^2=(-1)^s\kappa^{2s}$, so $p\nmid\lambda$.

\medskip\noindent
\emph{Step 5: conclusion.} By Step~1, the matrix of $d_m(T)$ is congruent to $M+pD$ modulo~$p^2$, where $D=(\delta_{i+j+2})_{0\le i,j\le m-1}$. For integer matrices, $\det(M+pD)\equiv\det M+p\operatorname{tr}(\operatorname{adj}(M)D)\pmod{p^2}$. Here $\det M=\det A\det C=0$, and
$\operatorname{adj}(M)$ is the direct sum of $\det(C)\operatorname{adj}(A)$ and $\det(A)\operatorname{adj}(C)=0$. The indices in $I_0$ are $au$, $0\le u\le s$. So, modulo~$p^2$,
$$
d_m(T)\equiv p\,\lambda\det(C)\sum_{u,v=0}^s\pi_u\pi_v\,\delta_{a(u+v)+2}=p\,\lambda\det(C)\sum_{l\ge0}q_{s,l}\,\delta_{al+2}=p\,\lambda\det(C)\,\Lambda_s ,
$$
the last equality by~\eqref{A:A19:eq:delta}. With~\eqref{A:A19:eq:red} and Step~2 we get
\begin{equation}\label{A:A19:eq:final}
H_n(G)\equiv p^{\,n}\,\lambda\det(C)\,\Lambda_s\pmod{p^{\,n+1}},\qquad p\nmid\lambda\det(C),
\end{equation}
which proves~(ii).
\end{proof}

\subsection{Proof of Theorems \texorpdfstring{\ref{A:th:A19a} and~\ref{A:th:A19b}}{A19a and A19b}}\label{A:A19:sec:proof}

By Proposition~\ref{A:A19:prop:crit}, each of the two laws holds if and only if $p\nmid\Lambda_s$ for every $s\ge0$: for every~$s$ there is an $n\not\equiv0,1\pmod a$ with $\lfloor(n-1)/a\rfloor=s$, namely $n=as+2$. When a law holds, all the valuations are finite, so $H_n(G)\ne0$.

\begin{proof}[Proof of Theorem~\ref{A:th:A19a}]
Here $a=4$. The numbers $c2^k\equiv2\pmod4$ are: for $c=1$, only $2$; for $c=2$, only $2$; for $c=3$, only~$6$. The indices $(c2^k-2)/4$ are $0,0,1$. By~\eqref{A:A19:eq:Q} and Lemma~\ref{A:A19:lem:q},
$$
\Lambda_s=(\tau_1+\tau_2)\,q_{s,0}+\tau_3\,q_{s,1}=
\begin{cases}
\tau_1+\tau_2&\text{if }s\equiv0,3\pmod4,\\
\tau_1+\tau_2-2\tau_3&\text{if }s\equiv1,2\pmod4.
\end{cases}
$$
Both cases occur, and the theorem follows.
\end{proof}

\begin{proof}[Proof of Theorem~\ref{A:th:A19b}]
Here $a=3$. As $2^k\equiv2\pmod3$ if and only if $k$ is odd, the numbers $c2^k\equiv2\pmod3$ are: for $c=1$ and for $c=2$, the numbers $2\cdot4^i$ with $i\ge0$; for $c=4$, the numbers $2\cdot4^i$ with $i\ge1$. Put
$$
W_s=\sum_{i\ge0}q_{s,\,(2\cdot4^i-2)/3}=q_{s,0}+q_{s,2}+q_{s,10}+q_{s,42}+\cdots .
$$
The term $i=0$ is $q_{s,0}=1$ by Lemma~\ref{A:A19:lem:q}. Hence $\Lambda_s=(\tau_1+\tau_2)W_s+\tau_4(W_s-1)$, that is,
\begin{equation}\label{A:A19:eq:LW}
\Lambda_s=(\tau_1+\tau_2+\tau_4)\,W_s-\tau_4 .
\end{equation}
If $p\mid\tau_1+\tau_2+\tau_4$ and $p\nmid\tau_4$, then $\Lambda_s\equiv-\tau_4\not\equiv0\pmod p$ for every~$s$, and the law holds.

Conversely, suppose that the law holds. By~\eqref{A:A19:eq:P}, $P_1^2=y^2-2y+1$ and $P_2^2=y^4+2y^3-y^2-2y+1$. So $W_0=1$, $W_1=2$, $W_2=0$, and $p$ does not divide
$$
\Lambda_0=\tau_1+\tau_2,\qquad\Lambda_1=2(\tau_1+\tau_2)+\tau_4,\qquad\Lambda_2=-\tau_4 .
$$
If $p=2$, then $\tau_1+\tau_2$ and $\tau_4$ are odd, and their sum is even. If $p=3$, then $\Lambda_1\equiv\tau_4-(\tau_1+\tau_2)$, so $\tau_1+\tau_2$ and $\tau_4$ are nonzero and different modulo~$3$. They are $1$ and $2$ in some order, and their sum is divisible by~$3$.
\end{proof}

\subsection{Remarks and examples}

\begin{Remark}[number of classes for $p=3$]\label{A:A19:rem:count}
Let $p=3$, $\deg\rho\le4$ and fix $\rho\equiv1+3x^a\pmod9$. There are $81$ classes modulo~$27$. For $a=4$ the law holds for $36$ of them: $6$ choices of $(\tau_1,\tau_2)$ with $3\nmid\tau_1+\tau_2$, then $2$
of~$\tau_3$, and $3$ choices for the coefficient of~$x^4$. For $a=3$ it holds for $18$: again $6$ choices of $(\tau_1,\tau_2)$, then $\tau_4\equiv-(\tau_1+\tau_2)$, and $3$ choices for the coefficient of~$x^3$.
\end{Remark}

\begin{Remark}[the prime $2$]\label{A:A19:rem:two}
For $p=2$ the two laws are those of the classes A8a ($\rho\equiv1+2x^4\pmod4$) and A6b ($\rho\equiv1+2x^3\pmod4$). For $\deg\rho\le4$ the conditions are: $\tau_1+\tau_2$ odd for~A8a; $\tau_1+\tau_2$ and
$\tau_4$ odd for~A6b. Proposition~\ref{A:A19:prop:crit} with $p=2$ treats these two classes in any degree, without H-fractions and without a base polynomial.
\end{Remark}

For $p=3$ and $\rho=1+9x^2+9x^3+3x^4$ we have $a=4$ and $\Lambda_s=1$ or~$-1$; the determinants $H_1,\dots,H_8$ are in Example~\ref{A:A20:ex:out}.

\begin{Example}
$p=3$, $\rho=1-9x-9x^2+9x^3-6x^4$: $a=4$, $\kappa=-2$, $\Lambda_s=-2$ or $-4$. The law is $\nu_3(H_n)=n-1+[\,n\equiv2,3\pmod4\,]$, and $H_1,\dots,H_8$ are
$$
\begin{gathered}
1,\ -3^2\cdot11,\ 3^3\cdot787,\ 3^3\cdot4043204,\ 3^4\cdot1263087560,\ 3^6\cdot382208933320,\\
-3^7\cdot10927647974442688,\ 3^7\cdot1097013128443715934848 .
\end{gathered}
$$
\end{Example}

\begin{Example}
$p=3$, $\rho=1-9x^2+3x^3+9x^4$: $a=3$, $\Lambda_s=-1$ for every~$s$. The law is $\nu_3(H_n)=n-1+[\,n\equiv2\pmod3\,]$, and $H_1,\dots,H_8$ are
$$
1,\ -3^2,\ 3^2\cdot80,\ 3^3\cdot2243,\ -3^5\cdot4940,\ -3^5\cdot3360212,\ -3^6\cdot25519351520,\ 3^8\cdot2193670128944 .
$$
\end{Example}

\begin{Example}[another prime]
$p=5$, $\rho=1+25x+5x^3-25x^4$: $a=3$, $\tau_1+\tau_2+\tau_4=0$, $\tau_4=-1$. Theorem~\ref{A:th:A19b} gives $\nu_5(H_n)=n-1+[\,n\equiv2\pmod3\,]$, and $H_1,\dots,H_8$ are
$$
\begin{gathered}
1,\ -5^2\cdot24,\ 5^2\cdot14999,\ 5^3\cdot1148606879,\ 5^5\cdot12364673814,\ -5^5\cdot17197139099770064,\\
-5^6\cdot293982702681390694744,\ 5^8\cdot8171994726051607406588741616 .
\end{gathered}
$$
\end{Example}

\section{Method A51: one theorem for the laws of excess at most one}\label{A:sec:A51}

The classes A5a--A13a can be treated one by one, and the proofs then have the same five parts: one or two grafts; a periodic H-fraction modulo~$2$ and Lemma~\ref{A:lem:mod4}; a trace over the
roots of a polynomial~$V$; the effect of a change $\rho\mapsto\rho+4\tau$; and a finite form of the condition, by an additive polynomial chosen by hand. Only one part depends on
the class: the law for one polynomial of the class. Theorem~\ref{A:th:A51} does the four other parts once, for every class modulo~$4$ with $\deg\bar\rho\le2$ in which the
H-fraction of the grafted series modulo~$2$ is purely periodic with exponents $k_j\le2$. The additive polynomial is not guessed: it is the relation between the Frobenius
powers of one element of a finite algebra over $\F_2(y)$. Corollary~\ref{A:A51:cor:old} states the result for the classes A5a--A13a; the law for one polynomial of each class is proved by the Theorems \ref{A:th:A52a} and~\ref{A:th:A52b}, which decide the law of every given polynomial by a finite computation, and a second time, class by class, in
Section~\ref{A:A51:sec:base}. The program
\texttt{gmethod.sage} computes all the data of Theorem~\ref{A:th:A51} for a class. The symbols of this section have new meanings.

\subsection{Notation}
For a power series (or Laurent series) $S=\sum_ks_kx^k$ over $\F_2$ put $S^{[0]}=\sum_ks_{2k}x^k$ and $S^{[1]}=\sum_ks_{2k+1}x^k$, so that $S=(S^{[0]})^2+x(S^{[1]})^2$. These maps
are additive, and $(AS^2)^{[b]}=A^{[b]}S$. For a rational function $f=N/D$ we have $f^{[b]}=(ND)^{[b]}/D$. For $m=2^E$ and $0\le\varepsilon<m$ put
$S\dg{\varepsilon}=\sum_ks_{mk+\varepsilon}x^k$; if $\varepsilon=\sum_{i<E}b_i2^i$, then $S\dg{\varepsilon}$ is obtained by applying $[b_0]$, then $[b_1]$, \dots, then $[b_{E-1}]$.
The maps $[b]$ and $\dg{\varepsilon}$ act on $\F_2[y]((x))$ coefficientwise in~$y$. As before, $R\subset\Q$ is the ring of rational numbers with odd denominator.

\subsection{The grafted series}
Let $\rho\in\Z[x]$ with $\rho(0)=1$, and let $r=\bar\rho$. We suppose that $\deg r\le2$, that is
$$
r\in\{1,\ 1+x,\ 1+x^2,\ 1+x+x^2\},
$$
and we put $h=1$ if $\deg r\le1$ and $h=2$ if $\deg r=2$. Let $c_1$ be the coefficient of $x$ in~$\rho$.

\begin{Lemma}[grafts]\label{A:A51:lem:graft2}
There is a series $\Phi=\Phi_\rho\in R[[x]]$ with
$$
H_n(G)=u_n\,2^{\,n-h}\,H_{n-h}(\Phi)\qquad(n\ge h),\qquad u_n\in R^\times .
$$
If $h=1$, then $1/G=1-c_1x-2x^2\Phi$ and $u_n=1$. If $h=2$, then $1/G=1-c_1x-x^2f_1$ with $f_1\in\Z[[x]]$, $\bar f_1=1$, $p=f_1(0)$ is odd, $p/f_1=1+ux-2x^2\Phi$ with
$u\in R$, and $u_n=p^{\,n-1}$.
\end{Lemma}

\subsection{The hypothesis}
We use the H-fractions of~\cite{p94} over $\F_2$: exponents $k_j$, indices $s_j=k_0+\cdots+k_{j-1}+j$, partial denominators $U_{j+1}$ with $U_{j+1}(0)=1$ and
$\deg U_{j+1}\le k_j+1$, numerators $x^{e_j}$ with $e_j=k_{j-1}+k_j+2$, and convergent denominators
\begin{equation}\label{A:A51:eq:Q}
Q_{-1}=0,\qquad Q_0=1,\qquad Q_{j+1}=U_{j+1}Q_j+x^{e_j}Q_{j-1}\quad(j\ge0)
\end{equation}
(signs do not matter over~$\F_2$). The \emph{gaps} are the integers $m$ with $s_j<m<s_{j+1}$ for some $j$; they exist only when $k_j\ge1$.

\medskip\noindent\emph{Hypothesis \textup{(H)}.} We say that $\rho$ satisfies \textup{(H)} if the H-fraction of $\bar\Phi_\rho$ over $\F_2$ is \emph{purely periodic}, with a period $p$ (so $k_{j+p}=k_j$ and
$U_{j+1+p}=U_{j+1}$ for $j\ge0$), and $k_j\le2$ for every~$j$; and if the polynomial $\mathcal V$ below is separable.

\medskip

For $j=0$ we put $e_0=k_{p-1}+k_0+2$; since $Q_{-1}=0$, \eqref{A:A51:eq:Q} does not change. Let
$$
T=\sum_{j=0}^{p-1}(k_j+1),\qquad s_{j+p}=s_j+T,\qquad \mathcal C=\{c:\ 0\le c<p,\ k_c\ge1\}\quad\text{(the gap classes)},
$$
and let $a(x)\in\F_2[x]$ be the trace of the matrix $\mathcal M=F_{p-1}\cdots F_1F_0$, where $F_j=\begin{pmatrix}U_{j+1}&x^{e_j}\\1&0\end{pmatrix}$. Its determinant is
$\prod_jx^{e_j}=x^{2T}$. Let $E\ge0$ be the largest integer such that $a\in\F_2[x^{2^E}]$ and $2^E$ divides~$T$; put $m=2^E$, $T'=T/m$ and $a(x)=a_1(x^m)$. Finally
\begin{equation}\label{A:A51:eq:V}
\mathcal V(x)=(1+y)^2x^{T'}+y\,a_1(x)\in\F_2[y][x] .
\end{equation}
In (H) we ask that $\mathcal V$ be separable over $\F_2(y)$, and that $\deg a_1<T'$. (Both hold in all the classes of Section~\ref{A:A51:sec:classes}.) Then $\mathcal V$ has $T'$
distinct roots $\xi$ in an algebraic closure of $\F_2((y))$, all of valuation at least $1/T'$ (Lemma~\ref{A:lem:resgen}). For $S\in\F_2(y)\otimes\F_2((x))$ put
$$
\Tr(S)=\sum_{\xi}S(\xi)\in\F_2((y)) .
$$
On $\F_2(y)(x)$ this is the trace of the algebra $K=\F_2(y)[x]/(\mathcal V)$. We have $\Tr(S^2)=\Tr(S)^2$ and $\Tr(fS)=f\Tr(S)$ for $f\in\F_2((y))$.

The law of the class is
\begin{equation}\label{A:A51:eq:law}
\nu_2\bigl(H_n(G)\bigr)=\begin{cases}n-h&\text{if $n-h$ is one of the $s_j$},\\ n-h+1&\text{if $n-h$ is a gap},\end{cases}\qquad(n\ge h).
\end{equation}
By Lemma~\ref{A:A51:lem:delta} below, (H) and the law~\eqref{A:A51:eq:law} depend only on $\rho$ modulo~$4$, resp.\ only on~$\rho$.

\subsection{The data of a gap class}
Let $c\in\mathcal C$. Write $s_c=m\,s'_c+\varepsilon_c$ with $0\le\varepsilon_c<m$, put $R_c=Q_{c+p}+a\,Q_c$ and
$$
g_c(x)=x^TQ_c(x)+y\,R_c(x)=\sum_ng_{c,n}x^n\in\F_2[y][x] .
$$
For $0\le\varepsilon'<m$ put
\begin{equation}\label{A:A51:eq:w}
w_{c,\varepsilon'}=\frac1{x^{s'_c+1}\,\mathcal V'(x)}\sum_{n\equiv\varepsilon_c-\varepsilon'\ (m)}g_{c,n}\,x^{(n+\varepsilon'-\varepsilon_c)/m}\ \in\F_2(y)(x) .
\end{equation}
Next, for $t\in x\F_2[x]$ put $\kappa_t=t/r$, and define $A_{\varepsilon'}\in\F_2(x)$ and $B_{\varepsilon'}(t)\in\F_2(x)$ by the following recursion on the binary digits $b_0,b_1,\dots$
of~$\varepsilon'$: start with
$$
A=x^{-h}r^{[0]},\qquad B(t)=x^{-h}\bigl(t^{[0]}+(h-1)(t_1+t_2)\,x\bigr),
$$
where $t_i$ is the coefficient of $x^i$ in~$t$, and apply successively, for $b=b_0,\dots,b_{E-1}$,
$$
(A,\ B(t))\longmapsto\bigl(A^{[b]},\ (A\kappa_t)^{[b]}+B(t)^{[b]}\bigr) .
$$
Finally
\begin{equation}\label{A:A51:eq:mN}
m_c=\sum_{\varepsilon'=0}^{m-1}w_{c,\varepsilon'}A_{\varepsilon'}\in K,\qquad N_c(t)=\Tr\Bigl(\sum_{\varepsilon'=0}^{m-1}w_{c,\varepsilon'}B_{\varepsilon'}(t)\Bigr)\in\F_2(y).
\end{equation}
The elements $m_c,m_c^2,m_c^4,\dots,m_c^{2^{T'}}$ of the $T'$-dimensional $\F_2(y)$-vector space $K$ are linearly dependent. Let $K_c$ be the least integer with
$m_c^{2^{K_c}}$ in the span of the preceding ones, and write the relation
\begin{equation}\label{A:A51:eq:rel}
\sum_{k=0}^{K_c}\alpha_{c,k}\,m_c^{2^k}=0\quad\text{in }K,\qquad\alpha_{c,k}\in\F_2(y),\quad\alpha_{c,K_c}=1;\qquad P_c(w)=\sum_{k=0}^{K_c}\alpha_{c,k}\,w^{2^k}.
\end{equation}
For $i\ge1$ put
\begin{equation}\label{A:A51:eq:M}
M_{c,i}=\sum_{k=0}^{K_c}\alpha_{c,k}\Bigl(\sum_{l=0}^{k-1}\Tr\bigl(m_c^{2^k}\,\kappa_{x^i}^{2^l}\bigr)+N_c(x^i)^{2^k}\Bigr)\in\F_2(y).
\end{equation}
All these objects are computed in the field $\F_2(y)$ and in the algebra $K$.

\subsection{The theorem}

\renewcommand{\theMTheorem}{A51}%
\begin{MTheorem}\label{A:th:A51}
Let $\rho_0\in\Z[x]$ with $\rho_0(0)=1$ and $\deg\bar\rho_0\le2$ satisfy \textup{(H)}, and let $\rho=\rho_0+4\tau$ with $\tau\in x\Z[x]$. Write $\bar\tau=\sum_i\bar\tau_ix^i$.
\begin{enumerate}
\item[(i)] For every $n\ge h$, $\nu_2(H_n(G))=n-h$ if $n-h$ is one of the $s_j$, and $\nu_2(H_n(G))\ge n-h+1$ if $n-h$ is a gap.
\item[(ii)] There are $\theta_c\in\F_2[[y]]$ $(c\in\mathcal C)$, which depend only on~$\rho_0$, such that the law~\eqref{A:A51:eq:law} holds for $\rho$ if and only if
\begin{equation}\label{A:A51:eq:condii}
\Tr(m_c\lambda)+N_c(\bar\tau)=\theta_c\quad\text{for every }c\in\mathcal C,\qquad\text{where}\quad\lambda=\sum_{k\ge0}\Bigl(\frac{\bar\tau}r\Bigr)(x^{2^k}) .
\end{equation}
\item[(iii)] Suppose that every $P_c$ is injective on $\F_2[[y]]$ (Lemma~\ref{A:A51:lem:inj} gives a test), and that the law holds for $\rho_0+4\tau^*$. Then the law holds for
$\rho_0+4\tau$ if and only if
\begin{equation}\label{A:A51:eq:condiii}
\sum_{i\ge1}\bigl(\bar\tau_i+\bar\tau^*_i\bigr)\,M_{c,i}=0\quad\text{in }\F_2(y),\qquad\text{for every }c\in\mathcal C .
\end{equation}
\end{enumerate}
When the law holds, $H_n(G)\ne0$ for every $n\ge0$.
\end{MTheorem}

\begin{Remark}\label{A:A51:rem:finite}
Each equation~\eqref{A:A51:eq:condiii}, read as an identity in $\F_2((y))$, is a system of linear equations modulo~$2$ on the $\tau_i$, one for each power of~$y$, and each one
involves only finitely many~$\tau_i$. Indeed $M_{c,i}=P_c(L_c(x^i))$ with $L_c$ as in~\eqref{A:A51:eq:Lc}, $L_c(x^i)\in\F_2[[y]]$, and the order of $L_c(x^i)$ in $y$ tends to infinity with~$i$,
since $x^i$ changes $\Phi$ modulo~$4$ only from the coefficient of $x^{i-2h}$ on; the order of $P_c(w)$ is at least $\min_k(\operatorname{ord}\alpha_{c,k}+2^k\operatorname{ord} w)$.
\end{Remark}

\subsection{What is quoted}
We use Lemma~\ref{A:lem:graft} (grafting), Lemma~\ref{A:lem:mod4} (Theorem~2.4 of~\cite{HanStern}) and Lemma~\ref{A:lem:resgen} (residues). We also use, from~\cite[\S2.1 and Lem.~2.3]{HanStern},
that $\deg Q_j\le s_j$, that $H_m(F)$ is odd if and only if $m$ is one of the indices $s_j$ of the H-fraction of $\bar F$, and that every lift $\Gamma$ of this H-fraction satisfies
$\Gamma\equiv F\pmod2$. In Lemma~\ref{A:lem:mod4}, the indices $s_j+1$ and $s_j+k_j$ are the gaps of $j$ when $k_j\in\{1,2\}$. By linearity, the formula of Lemma~\ref{A:lem:resgen}
also holds for $f\in\F_2[y][[x]]$: apply it to each coefficient of a power of~$y$.

\subsection{Proof of Theorem~\ref{A:th:A51}}\label{A:A51:sec:proof}

\subsubsection*{The grafts}

\begin{proof}[Proof of Lemma~\ref{A:A51:lem:graft2}]
From $G(x)=\rho(x)G(x^2)$ we get $\bar G=r\bar G^2$, so $1/\bar G=r$. If $h=1$, then $\deg r\le1$, so the coefficients of $x^k$, $k\ge2$, in $1/G$ are even; this defines $\Phi\in\Z[[x]]$,
and Lemma~\ref{A:lem:graft} gives $H_n(G)=H_{n-1}(2\Phi)=2^{n-1}H_{n-1}(\Phi)$. If $h=2$, then $r=1+\varepsilon x+x^2$, so $1/G=1-c_1x-x^2f_1$ with $f_1\in\Z[[x]]$ and
$\bar f_1=1$. Hence $p$ is odd, $p/f_1\in R[[x]]$ and $p/f_1\equiv1\pmod2$, which defines $u$ and~$\Phi$. Lemma~\ref{A:lem:graft}, used twice, gives
$H_n(G)=H_{n-1}(f_1)=p^{n-1}H_{n-1}(f_1/p)=p^{n-1}H_{n-2}(2\Phi)$ for $n\ge2$.
\end{proof}

Modulo~$4$ we may replace $\Phi$ by a series of $\Z[[x]]$; so Lemma~\ref{A:lem:mod4} applies to~$\Phi$.

\subsubsection*{The effect of \texorpdfstring{$4\tau$}{4 tau}}

\begin{Lemma}\label{A:A51:lem:delta}
Let $\rho'=\rho+4\tau$ with $\tau\in x\Z[x]$. Let $\lambda$ be as in~\eqref{A:A51:eq:condii}, so that $\lambda+\lambda^2=\bar\tau/r$ and $\lambda(0)=0$, and let $c=r\lambda=\sum_{i\ge1}c_ix^i$.
\begin{enumerate}
\item[(a)] $\Phi_{\rho'}\equiv\Phi_\rho+2\delta\pmod4$, where $\delta=\sum_{k\ge0}c_{k+2h}\,x^k\in\F_2[[x]]$. In particular $\bar\Phi_{\rho'}=\bar\Phi_\rho$.
\item[(b)] $\delta^{[0]}=x^{-h}\bigl(r^{[0]}\lambda+\bar\tau^{[0]}+(h-1)(\bar\tau_1+\bar\tau_2)\,x\bigr)$.
\item[(c)] For $0\le\varepsilon'<m$, ${\delta^{[0]}}\dg{\varepsilon'}=A_{\varepsilon'}\lambda+B_{\varepsilon'}(\bar\tau)$.
\end{enumerate}
\end{Lemma}

\begin{proof}
(a) As $\rho\equiv r\pmod2$, we have $\rho'=\rho(1+4\tau/\rho)\equiv\rho(1+4\bar\tau/r)\pmod8$. The product over all $x^{2^k}$ gives $G'\equiv G(1+4\lambda)$, and, as $1/G\equiv r\pmod2$,
$1/G'\equiv1/G-4\lambda/G\equiv1/G+4c\pmod8$. If $h=1$, the terms of degree at least~$2$ give $-2x^2\Phi_{\rho'}\equiv-2x^2\Phi_\rho+4x^2\delta\pmod8$. If $h=2$, they give
$f_1'\equiv f_1+4S\pmod8$ with $S=\sum_kc_{k+2}x^k$. Then $p'=p+4c_2$, and since $\bar f_1=1$ and $p$ is odd,
$p'/f_1'\equiv(p+4c_2)(1/f_1+4S)\equiv p/f_1+4c_2+4S\pmod8$. The terms of degree at least~$2$ of $4(c_2+S)$ are $4x^2\delta$, so $-2x^2\Phi_{\rho'}\equiv-2x^2\Phi_\rho+4x^2\delta$.

(b) As $c_0=0$, $\delta^{[0]}=\sum_kc_{2k+2h}x^k=x^{-h}\bigl(c^{[0]}+(h-1)c_2x\bigr)$. From $c=r\lambda=r\lambda^2+\bar\tau$ we get $c^{[0]}=r^{[0]}\lambda+\bar\tau^{[0]}$. Finally, as
$r(0)=1$, $\lambda_1=\bar\tau_1$, $\lambda_2=\bar\tau_2+r_1\bar\tau_1+\bar\tau_1$ and $c_2=\lambda_2+r_1\lambda_1=\bar\tau_1+\bar\tau_2$, where $r_1$ is the coefficient of $x$ in~$r$.

(c) For $A\in\F_2(x)$, $A\lambda=A\lambda^2+A\kappa$ with $\kappa=\bar\tau/r$, so $(A\lambda)^{[b]}=A^{[b]}\lambda+(A\kappa)^{[b]}$. Apply this to~(b), digit by digit.
\end{proof}

\subsubsection*{The generating function of a gap class}

Extend the sequence $(Q_j)$ to all $j\in\Z$ by~\eqref{A:A51:eq:Q} with periodic coefficients ($U_{j+1}=U_{j+1+p}$, $e_j=e_{j+p}$), read backwards: $Q_{j-1}=x^{-e_j}(Q_{j+1}+U_{j+1}Q_j)$
for $j\le-1$. These $Q_j$ are Laurent polynomials. For every $c\in\Z$ the matrix that maps $(Q_c,Q_{c-1})$ to $(Q_{c+p},Q_{c+p-1})$ is a product of $p$ consecutive matrices $F_j$, a
conjugate of~$\mathcal M$; it has the trace $a$ and the determinant $x^{2T}$. By the theorem of Cayley and Hamilton, over~$\F_2$,
\begin{equation}\label{A:A51:eq:CH}
Q_{c+p}+a\,Q_c+x^{2T}Q_{c-p}=0\qquad(c\in\Z).
\end{equation}

\begin{Lemma}\label{A:A51:lem:Rc}
For $0\le c<p$, $R_c=x^{2T}Q_{c-p}$, and $R_c=0$ or $\operatorname{ord} R_c\ge2s_c+k_c+k_{p-1}+2\ge s_c+1$. Moreover
\begin{equation}\label{A:A51:eq:genQ}
\sum_{i\ge0}Q_{pi+c}\,t^i=\frac{Q_c+t\,R_c}{1+a\,t+x^{2T}t^2}\in\F_2[x][[t]] .
\end{equation}
\end{Lemma}

\begin{proof}
The first formula is~\eqref{A:A51:eq:CH}. By induction, $\operatorname{ord} Q_{-n-1}\ge-(e_{-1}+e_{-2}+\cdots+e_{-n})$ for $n\ge0$: this holds for $Q_{-1}=0$ and $Q_0=1$, and
$Q_{-n-2}=x^{-e_{-n-1}}(Q_{-n}+U_{-n}Q_{-n-1})$. With $n=p-c-1$ and $e_{-l}=e_{p-l}$,
$$
\operatorname{ord} R_c\ge2T-\sum_{l=c+1}^{p-1}e_l=2T-\sum_{l=c}^{p-2}k_l-\sum_{l=c+1}^{p-1}k_l-2(p-1-c)=2s_c+k_c+k_{p-1}+2 .
$$
Finally \eqref{A:A51:eq:CH} gives $Q_{p(i+2)+c}=aQ_{p(i+1)+c}+x^{2T}Q_{pi+c}$ for $i\ge0$, hence~\eqref{A:A51:eq:genQ}.
\end{proof}

\begin{Lemma}[criterion]\label{A:A51:lem:crit}
Let $\rho$ satisfy \textup{(H)}, let $\Gamma$ be a lift of the H-fraction of $\bar\Phi_\rho$, write $\Phi_\rho=\Gamma+2\Delta$, and put $Z=\bar\Delta^{[0]}$. Then \textup{(i)} of
Theorem~\ref{A:th:A51} holds for~$\rho$. For $c\in\mathcal C$ and $i\ge0$ let $D^{(c)}_i=[x^{s_c+Ti}](Q_{pi+c}Z)\in\F_2$. Then
\begin{equation}\label{A:A51:eq:gen}
\sum_{i\ge0}D^{(c)}_i\,y^i=\Tr\Bigl(\sum_{\varepsilon'=0}^{m-1}w_{c,\varepsilon'}\,Z\dg{\varepsilon'}\Bigr),
\end{equation}
and the law~\eqref{A:A51:eq:law} holds for $\rho$ if and only if all these series are equal to $1/(1+y)$.
\end{Lemma}

\begin{proof}
By Lemma~\ref{A:lem:mod4}, $H_m(\Phi)$ is odd if and only if $m$ is one of the $s_j$; with Lemma~\ref{A:A51:lem:graft2} and $m=n-h$ this gives the first half of~(i). The gaps are the $m$ with
$s_j<m<s_{j+1}$, $k_j\in\{1,2\}$; they are $m=s_j+1$, and also $m=s_j+2=s_{j+1}-1$ if $k_j=2$. Write $j=pi+c$ with $c\in\mathcal C$. By Lemma~\ref{A:lem:mod4}, $H_m(\Phi)\equiv2D^{(c)}_i\pmod4$ at these
gaps. This gives the second half of~(i), and the law holds if and only if $D^{(c)}_i=1$ for all $c\in\mathcal C$ and $i\ge0$.

Fix $c$. By~\eqref{A:A51:eq:genQ} with $t=y/x^T$, in $\F_2((x))[[y]]$,
$$
\sum_{i\ge0}D^{(c)}_iy^i=[x^{s_c}]\Bigl(Z\sum_iQ_{pi+c}\,(y/x^T)^i\Bigr)=[x^{s_c}]\,\frac{f}{V},\qquad f=g_c\,Z,\quad V=(1+y)^2x^T+y\,a(x),
$$
since $1+y^2=(1+y)^2$. Here $V(x)=\mathcal V(x^m)$, and the expansion of $1/V$ in $\F_2((x))[[y]]$ contains only powers of $x^m$. Hence
$[x^{s_c}](f/V)=[x^{s'_c}](f\dg{\varepsilon_c}/\mathcal V)$. Write $f=\sum_nf_nx^n$; then $f_{mk+\varepsilon_c}=\sum_ng_{c,n}z_{mk+\varepsilon_c-n}$, where $z_l$ is the coefficient of $x^l$ in $Z$.
Grouping the $n$ by $\varepsilon'\equiv\varepsilon_c-n\pmod m$ gives
$$
f\dg{\varepsilon_c}=\sum_{\varepsilon'=0}^{m-1}\Bigl(\sum_{n\equiv\varepsilon_c-\varepsilon'}g_{c,n}\,x^{(n+\varepsilon'-\varepsilon_c)/m}\Bigr)Z\dg{\varepsilon'} ,
$$
and the exponents $(n+\varepsilon'-\varepsilon_c)/m$ are $\ge0$. Now $\operatorname{ord} f\ge s_c+1$: indeed $s_c<s_p=T$, so $\operatorname{ord}(x^TQ_cZ)>s_c$, and $\operatorname{ord} R_c\ge s_c+1$ by Lemma~\ref{A:A51:lem:Rc}. If
$f_{mk+\varepsilon_c}\ne0$ then $mk+\varepsilon_c\ge ms'_c+\varepsilon_c+1$, so $k\ge s'_c+1$. Hence $x^{-s'_c-1}f\dg{\varepsilon_c}\in\F_2[y][[x]]$, and Lemma~\ref{A:lem:resgen} (with
$\eta=(1+y)^2$, $W=a_1$, $d=T'$) gives
$$
[x^{s'_c}]\,\frac{f\dg{\varepsilon_c}}{\mathcal V}=[x^{-1}]\,\frac{x^{-s'_c-1}f\dg{\varepsilon_c}}{\mathcal V}=\sum_\xi\frac{\xi^{-s'_c-1}f\dg{\varepsilon_c}(\xi)}{\mathcal V'(\xi)} ,
$$
which is~\eqref{A:A51:eq:gen} by~\eqref{A:A51:eq:w}. Finally the $D^{(c)}_i$ are all equal to~$1$ if and only if the series is $1/(1+y)$.
\end{proof}

The value of $D^{(c)}_i$ does not depend on the lift~$\Gamma$, by Lemma~\ref{A:lem:mod4}.

\subsubsection*{An additive polynomial}

\begin{Lemma}\label{A:A51:lem:frob}
Let $n\in K$, let $\kappa\in\F_2(x)$ have no pole at the roots of~$\mathcal V$, and let $\ell\in\F_2[[x]]$ with $\ell+\ell^2=\kappa$. If $\sum_{k=0}^K\alpha_kn^{2^k}=0$ in $K$ with
$\alpha_k\in\F_2(y)$, then
$$
\sum_{k=0}^K\alpha_k\,\Tr(n\ell)^{2^k}=\sum_{k=0}^K\alpha_k\sum_{l=0}^{k-1}\Tr\bigl(n^{2^k}\kappa^{2^l}\bigr).
$$
\end{Lemma}

\begin{proof}
In characteristic~$2$, $\Tr(n\ell)^{2^k}=\sum_\xi n(\xi)^{2^k}\ell(\xi)^{2^k}$, and $n(\xi)^{2^k}$ is the value at $\xi$ of the element $n^{2^k}$ of~$K$. From $\ell=\ell^2+\kappa$ we get
$\ell^{2^k}=\ell+\sum_{l<k}\kappa^{2^l}$. So
$\sum_k\alpha_k\Tr(n\ell)^{2^k}=\Tr\bigl((\sum_k\alpha_kn^{2^k})\ell\bigr)+\sum_k\alpha_k\sum_{l<k}\Tr(n^{2^k}\kappa^{2^l})$, and the first term is~$0$.
\end{proof}

\begin{Lemma}\label{A:A51:lem:inj}
Let $P(w)=\sum_k\alpha_kw^{2^k}$ with $\alpha_k\in\F_2((y))$. Suppose that, for every integer $d\ge0$, the minimum of $\operatorname{ord}\alpha_k+2^kd$ over the $k$ with $\alpha_k\ne0$ is attained
only once. Then $P$ is injective on $\F_2[[y]]$.
\end{Lemma}

\begin{proof}
$P$ is additive. If $w\in\F_2[[y]]$ is not zero, of order $d\ge0$, then the term of $P(w)$ of least order is not cancelled.
\end{proof}

The condition of Lemma~\ref{A:A51:lem:inj} has to be checked only for the finitely many $d$ at which two of the lines $d\mapsto\operatorname{ord}\alpha_k+2^kd$ meet.

\subsubsection*{End of the proof}

Let $\rho=\rho_0+4\tau$. By Lemma~\ref{A:A51:lem:delta}(a), $\bar\Phi_\rho=\bar\Phi_{\rho_0}$, so $\rho$ satisfies~(H), and Lemma~\ref{A:A51:lem:crit} gives~(i). We use the same lift $\Gamma$ for $\rho_0$
and~$\rho$, and mark with a $0$ what belongs to~$\rho_0$. By Lemma~\ref{A:A51:lem:delta}(a), $\bar\Delta=\bar\Delta_0+\delta$, so $Z=Z_0+\delta^{[0]}$, and by Lemma~\ref{A:A51:lem:delta}(c) and~\eqref{A:A51:eq:gen},
\begin{equation}\label{A:A51:eq:Lc}
\sum_iD^{(c)}_i(\rho)\,y^i=\sum_iD^{(c)}_i(\rho_0)\,y^i+L_c(\bar\tau),\qquad L_c(\bar\tau)=\Tr(m_c\lambda)+N_c(\bar\tau).
\end{equation}
With $\theta_c=1/(1+y)+\sum_iD^{(c)}_i(\rho_0)y^i\in\F_2[[y]]$, Lemma~\ref{A:A51:lem:crit} gives~(ii).

(iii) The map $\bar\tau\mapsto L_c(\bar\tau)$ is additive, and by~\eqref{A:A51:eq:Lc} its values are in $\F_2[[y]]$. By Lemma~\ref{A:A51:lem:frob} with $n=m_c$, $\ell=\lambda$ and the relation~\eqref{A:A51:eq:rel},
and by the additivity of~$P_c$,
$$
P_c\bigl(L_c(\bar\tau)\bigr)=\sum_k\alpha_{c,k}\Bigl(\sum_{l<k}\Tr\bigl(m_c^{2^k}(\bar\tau/r)^{2^l}\bigr)+N_c(\bar\tau)^{2^k}\Bigr)=\sum_i\bar\tau_i\,M_{c,i} ,
$$
the last equality because the middle expression is additive in~$\bar\tau$ and equal to $M_{c,i}$ for $\bar\tau=x^i$. As the law holds for $\rho_0+4\tau^*$, $L_c(\bar\tau^*)=\theta_c$ for every~$c$.
So the law holds for $\rho$ if and only if $L_c(\bar\tau+\bar\tau^*)=0$ for every~$c$. As $P_c$ is injective on $\F_2[[y]]$, this is $P_c(L_c(\bar\tau+\bar\tau^*))=0$,
that is~\eqref{A:A51:eq:condiii}.

When the law holds, $\nu_2(H_n(G))$ is finite for every $n\ge h$, and $H_n(G)=1$ for $n<h$. \qed

\subsection{The uniform base step}\label{A:U:sec:th}
Theorem~\ref{A:th:A51} reduces the law in a class to the law for one polynomial of the class. We now prove that, for every given polynomial which satisfies~(H), the law is decided by a
finite computation, so that no base polynomial has to be treated by hand. Section~\ref{A:A51:sec:base} contains other proofs, one for each of the classes A5a--A13a; they were found before the theorems of this
section and do not use them, and we keep them as an independent check.

For $\rho$ which satisfies~(H) let $D^{(c)}_i$ be as in Lemma~\ref{A:A51:lem:crit}, and put
$$
W_c=\frac1{1+y}+\sum_{i\ge0}D^{(c)}_i\,y^i\in\F_2[[y]]\qquad(c\in\mathcal C).
$$
By Lemma~\ref{A:A51:lem:crit} the law~\eqref{A:A51:eq:law} holds for $\rho$ if and only if $W_c=0$ for every~$c$. ($W_c$ is the series $\theta_c$ of Theorem~\ref{A:th:A51}(ii) for $\rho_0=\rho$.)

\renewcommand{\theMTheorem}{A52a}
\begin{MTheorem}\label{A:th:A52a}
Let $\rho$ satisfy \textup{(H)}. For $c\in\mathcal C$ let $P_c$ be the additive polynomial~\eqref{A:A51:eq:rel}, and let $\Theta_c(\rho)\in\F_2(y)$ be defined by~\eqref{A:U:eq:Theta} below.
\begin{enumerate}
\item[(i)] $P_c(W_c)=\Theta_c(\rho)$ for every $c\in\mathcal C$.
\item[(ii)] If the law~\eqref{A:A51:eq:law} holds for~$\rho$, then $\Theta_c(\rho)=0$ for every $c\in\mathcal C$. The converse is true if every $P_c$ is injective on~$\F_2[[y]]$.
\item[(iii)] For $\tau\in x\Z[x]$, $\Theta_c(\rho+4\tau)=\Theta_c(\rho)+\sum_{i\ge1}\bar\tau_i\,M_{c,i}$, with the $M_{c,i}$ of~\eqref{A:A51:eq:M}.
\end{enumerate}
\end{MTheorem}

\renewcommand{\theMTheorem}{A52b}
\begin{MTheorem}\label{A:th:A52b}
Let $\rho$ satisfy \textup{(H)}. There is an integer $k_0\ge0$, computed from a finite automaton attached to~$\rho$, such that the law~\eqref{A:A51:eq:law} holds for every $n\ge h$ if and
only if it holds for $h\le n\le h+2^{k_0}\,T$.
\end{MTheorem}

The integer $k_0$ is small: $k_0=1$ for the Stern-like series ($\rho=1-x^2-2x^3$, $T=4$), whose law is therefore true for all $n$ because it is true for $n\le10$; and $k_0\le8$ in all the cases where
we have computed it. The main point of the proof is that the quadratic series $\bar\Gamma$, which occurs in the lifting modulo~$4$, takes rational values at the roots of~$\mathcal V$ (Proposition~\ref{A:U:prop:value}).

\subsubsection*{The equation of the grafted series}
\begin{Lemma}\label{A:U:lem:mahler}
There are $A_0,A_1,A_2,A_3\in R[x]$, given by~\eqref{A:U:eq:A1} and~\eqref{A:U:eq:A2} below, such that $\Phi=\Phi_\rho$ satisfies
\begin{equation}\label{A:U:eq:mahler}
A_0+A_1\Phi+A_2\,\Phi(x^2)+2A_3\,\Phi\,\Phi(x^2)=0,\qquad\bar A_1=r,\quad\bar A_2=x^{2h} .
\end{equation}
Consequently, with $C=\bar A_0\in\F_2[x]$, $\bar\Phi$ is the unique solution in $\F_2[[x]]$ of
\begin{equation}\label{A:U:eq:quad}
x^{2h}\,\bar\Phi^2+r\,\bar\Phi+C=0 .
\end{equation}
\end{Lemma}

\begin{proof}
Put $B=\bigl(1-c_1x^2-\rho\,(1-c_1x)\bigr)/x^2$. It is a polynomial of $\Z[x]$, since the terms of degree $0$ and $1$ of the numerator vanish. We use $1/G(x^2)=\rho(x)/G(x)$.

If $h=1$, then $1-c_1x^2-2x^4\Phi(x^2)=\rho\,(1-c_1x-2x^2\Phi)$, which is~\eqref{A:U:eq:mahler} with
\begin{equation}\label{A:U:eq:A1}
A_0=B/2,\qquad A_1=\rho,\qquad A_2=-x^2,\qquad A_3=0 ;
\end{equation}
as the other terms belong to $\Z[[x]]$, so does~$A_0$.

If $h=2$, let $f_1$, $p=f_1(0)$ and $u$ be as in Lemma~\ref{A:A51:lem:graft2} (in this proof $p$ is not the period). Then $1-c_1x^2-x^4f_1(x^2)=\rho\,(1-c_1x-x^2f_1)$, that is $x^2f_1(x^2)=\rho f_1+B$. Put $\ell=1+ux$ and $\ell_2=1+ux^2$, so that $f_1=p/(\ell-2x^2\Phi)$ and $f_1(x^2)=p/(\ell_2-2x^4\Phi(x^2))$. We multiply by the two denominators:
$$
x^2p\,(\ell-2x^2\Phi)=\bigl(\ell_2-2x^4\Phi(x^2)\bigr)\bigl(\rho p+B\ell-2x^2B\Phi\bigr) .
$$
We expand this and divide by $2x^2$; the result is~\eqref{A:U:eq:mahler} with
\begin{equation}\label{A:U:eq:A2}
A_0=\frac{x^2p\ell-\ell_2(\rho p+B\ell)}{2x^2},\quad A_1=\ell_2B-x^2p,\quad A_2=x^2(\rho p+B\ell),\quad A_3=-x^4B .
\end{equation}
Again $A_0\in R[x]$, because the other terms belong to $R[[x]]$. Modulo~$2$ we have $p\equiv\ell\equiv\ell_2\equiv1$ and
$x^2\bar B=1+r_1x^2+(1+r_1x+x^2)(1+r_1x)=x^2+r_1x^3$, so $\bar B=1+r_1x$. Hence $\bar A_1=1+r_1x+x^2=r$ and $\bar A_2=x^2(r+1+r_1x)=x^4$.

Finally, \eqref{A:U:eq:mahler} modulo~$2$ is~\eqref{A:U:eq:quad}, as $\bar\Phi(x^2)=\bar\Phi^2$. Since $r(0)=1$, \eqref{A:U:eq:quad} determines the coefficients of $\bar\Phi$ one after the other.
\end{proof}

\subsubsection*{The choice of the lift}
Suppose that $\rho$ satisfies~(H). We put $k_{-1}=k_{p-1}$, and we choose the lift $\Gamma$ of the H-fraction of~$\bar\Phi$ as follows: the $U_{j+1}$ are lifted to polynomials $\widehat U_{j+1}\in\Z[x]$ with coefficients $0$ and~$1$, $v_0=1$ and $v_j=-1$ for $j\ge1$. Define $\widehat{\mathcal P}_j,\widehat Q_j\in\Z[x]$ by
$$
\begin{gathered}
\widehat{\mathcal P}_0=0,\quad\widehat Q_0=1,\quad\widehat{\mathcal P}_1=x^{k_0},\quad\widehat Q_1=\widehat U_1,\\
\widehat{\mathcal P}_{j+1}=\widehat U_{j+1}\widehat{\mathcal P}_j+x^{e_j}\widehat{\mathcal P}_{j-1},\quad\widehat Q_{j+1}=\widehat U_{j+1}\widehat Q_j+x^{e_j}\widehat Q_{j-1}\quad(j\ge1),
\end{gathered}
$$
so that $Q_j$ is the reduction of $\widehat Q_j$; let $\mathcal P_j$ be that of~$\widehat{\mathcal P}_j$. By periodicity $\Gamma$ is obtained by replacing $\widehat U_p$ by $\widehat U_p+x^{k_{p-1}+2}\Gamma$ in the $p$-th convergent. This gives
\begin{equation}\label{A:U:eq:Gammaquad}
q_2\Gamma^2+q_1\Gamma+q_0=0,\qquad q_2=x^{k_{p-1}+2}\widehat Q_{p-1},\quad q_1=\widehat Q_p-x^{k_{p-1}+2}\widehat{\mathcal P}_{p-1},\quad q_0=-\widehat{\mathcal P}_p .
\end{equation}
In these formulas $\widehat{\mathcal P}_0=0$ also when $p=1$. The matrix $\mathcal M$ of the period is
$$
\mathcal M=\begin{pmatrix}Q_p&x^{k_{p-1}+2}\mathcal P_p\\Q_{p-1}&x^{k_{p-1}+2}\mathcal P_{p-1}\end{pmatrix};
$$
indeed the sequence $x^{k_{p-1}+2}\mathcal P_j$ satisfies the recurrence~\eqref{A:A51:eq:Q} for $j\ge0$ if we put $\mathcal P_{-1}=x^{-k_{p-1}-2}$, and its values at $j=0,-1$ are $0,1$. So its trace is
$a=Q_p+x^{k_{p-1}+2}\mathcal P_{p-1}=\bar q_1$, and $a(0)=1$.

\begin{Lemma}\label{A:U:lem:a}
\begin{enumerate}
\item[(a)] Let $k_0,\dots,k_{p-1}$ and $U_1,\dots,U_p$ be given, with $\deg U_{j+1}\le k_j+1$ and $U_{j+1}(0)=1$. Then the H-fraction of~$\bar\Phi$ is the periodic H-fraction defined by them if and only if
\begin{equation}\label{A:U:eq:check}
k_{p-1}=2h-2,\qquad a=r\,Q_{p-1},\qquad \mathcal P_p=C\,Q_{p-1} .
\end{equation}
\item[(b)] $\bar\Gamma=\bar\Phi$ is not a rational function. So every element of $L=\F_2(x,\bar\Gamma)$ is $u+v\bar\Gamma$ with unique $u,v\in\F_2(x)$.
\item[(c)] $\vartheta=Q_p+x^{2h}Q_{p-1}\bar\Gamma$ is the unique solution in $\F_2[[x]]$ of
\begin{equation}\label{A:U:eq:theta}
\vartheta^2+a\,\vartheta+x^{2T}=0,\qquad\vartheta(0)=1 .
\end{equation}
\end{enumerate}
\end{Lemma}

\begin{proof}
An infinite H-fraction is not a rational function; this gives~(b). Let $\bar\Gamma$ be the value of the periodic H-fraction in~(a). It satisfies $\bar q_2\bar\Gamma^2+a\bar\Gamma+\mathcal P_p=0$ with $\bar q_2=x^{k_{p-1}+2}Q_{p-1}$. If $\bar\Gamma=\bar\Phi$, this
equation is proportional to~\eqref{A:U:eq:quad} by~(b). So $a=r\,x^{k_{p-1}+2-2h}Q_{p-1}$ and $\mathcal P_p=C\,x^{k_{p-1}+2-2h}Q_{p-1}$, and the first equality at $x=0$ gives $k_{p-1}+2-2h=0$. Conversely, if~\eqref{A:U:eq:check} holds, then the equation of $\bar\Gamma$ is $Q_{p-1}$ times~\eqref{A:U:eq:quad}, and
$\bar\Gamma=\bar\Phi$ by the uniqueness in Lemma~\ref{A:U:lem:mahler}. For~(c), let $\omega=x^{2h}Q_{p-1}\bar\Gamma=\bar q_2\bar\Gamma$. Then $\omega^2+a\omega=\bar q_2\mathcal P_p$, and
$$
\vartheta^2+a\vartheta=\omega^2+a\omega+Q_p(Q_p+a)=x^{2h}\bigl(Q_{p-1}\mathcal P_p+Q_p\mathcal P_{p-1}\bigr) .
$$
From the recurrences, $Q_{j}\mathcal P_{j+1}+Q_{j+1}\mathcal P_{j}=x^{e_j}(Q_{j-1}\mathcal P_j+Q_j\mathcal P_{j-1})$ for $j\ge1$, and $Q_0\mathcal P_1+Q_1\mathcal P_0=x^{k_0}$. So $Q_{p-1}\mathcal P_p+Q_p\mathcal P_{p-1}=x^{k_0+e_1+\cdots+e_{p-1}}$, and the exponent is
$2(k_0+\cdots+k_{p-1})-k_{p-1}+2(p-1)=2T-k_{p-1}-2=2T-2h$. Finally $\vartheta(0)=Q_p(0)=1$, and the other solution $\vartheta+a$ of~\eqref{A:U:eq:theta} vanishes at $x=0$.
\end{proof}

By Lemma~\ref{A:U:lem:a}(a), the hypothesis (H) is verified, for given data $(k_j,U_{j+1})_{0\le j<p}$, by a finite computation, and the period, which is guessed, is thereby proved.

\subsubsection*{The value of \texorpdfstring{$\bar\Gamma$}{Gamma} at the roots}
Let $\xi$ be one of the $T'$ roots of~$\mathcal V$. We have $\xi\ne0$, since $\mathcal V(0)=y$, and $\val(\xi)>0$. So every Laurent series $S\in\F_2((x))$ has a value $S(\xi)$, and $S\mapsto S(\xi)$ is a
homomorphism. No $\xi$ is algebraic over~$\F_2$: otherwise the coefficients of $1,y,y^2$ in $\mathcal V(\xi)=0$ would vanish, and $\xi=0$. So $f(\xi)$ is the value of the rational function $f$ if
$f\in\F_2(x)$. An element of $\F_2(y)(x)$ without pole at the $\xi$ has an image in~$K$, which is a product of finite separable extensions of~$\F_2(y)$.

\begin{Proposition}\label{A:U:prop:value}
Suppose that $\rho$ satisfies~\textup{(H)}, and let $\xi$ be a root of~$\mathcal V$. Then
\begin{equation}\label{A:U:eq:value}
\vartheta(\xi)=\frac{\xi^T}{y^m},\qquad
\bar\Gamma(\xi)=\frac{\xi^Ty^{-m}+Q_p(\xi)}{\xi^{2h}\,Q_{p-1}(\xi)} .
\end{equation}
So for every $f=u+v\bar\Gamma\in L$ the values $f(\xi)$ are the values at $\xi$ of one element of~$K$, and $\Tr(gf)\in\F_2(y)$ for every $g\in K$.
\end{Proposition}

\begin{proof}
Consider the equation $X^2+a_1X+x^{2T'}=0$. As $a_1(0)=a(0)=1$, it has exactly one solution $\vartheta_1\in\F_2[[x]]$ with $\vartheta_1(0)=1$, by Hensel's lemma. Then $\vartheta_1(x^m)$ is a solution of~\eqref{A:U:eq:theta}, because $a_1(x^m)=a$ and $mT'=T$. By uniqueness
$\vartheta(x)=\vartheta_1(x^m)$, and since $m$ is a power of~$2$ and the coefficients are in~$\F_2$,
$$
\vartheta(x)=\vartheta_1(x)^m .
$$
Now $\mathcal V(\xi)=0$ means that $a_1(\xi)=\xi^{T'}(1+y)^2/y=\xi^{T'}(y+y^{-1})$. Hence
$$
X^2+a_1(\xi)X+\xi^{2T'}=\bigl(X+\xi^{T'}y\bigr)\bigl(X+\xi^{T'}y^{-1}\bigr),
$$
and $\vartheta_1(\xi)$ is one of the two roots. We have $\val(a_1(\xi))=0$, so $T'\val(\xi)=1$. The roots $\xi^{T'}y$ and $\xi^{T'}y^{-1}$ have the valuations $2$ and~$0$, and $\vartheta_1(\xi)$ has the valuation~$0$. So $\vartheta_1(\xi)=\xi^{T'}/y$ and
$\vartheta(\xi)=\vartheta_1(\xi)^m=\xi^T/y^m$. The formula for $\bar\Gamma(\xi)$ follows from the definition of $\vartheta$ in Lemma~\ref{A:U:lem:a}(c); the polynomial $Q_{p-1}$ does not vanish at~$\xi$, since $\xi$ is not algebraic over~$\F_2$. The other statements are clear.
\end{proof}

The polynomial $X^2+aX+x^{2T}$ is the characteristic polynomial of~$\mathcal M$. When $E=0$, the roots $\xi$ of $\mathcal V$ are the points where $\mathcal M$ has the eigenvalue $\xi^Ty$, and the proposition says which
eigenvalue belongs to the eigenvector given by~$\bar\Gamma$. When $E\ge1$, the residues are taken in the variable~$x^m$, but $\bar\Gamma$ is needed as a function of~$x$; the identity
$\vartheta=\vartheta_1^m$ removes this difficulty.

\subsubsection*{\texorpdfstring{The equation of $\bar\Delta$}{The equation of Delta}}
As in Lemma~\ref{A:A51:lem:crit}, write $\Phi=\Gamma+2\Delta$ and $Z=\bar\Delta^{[0]}$.

\begin{Lemma}\label{A:U:lem:S}
Write $\Gamma(x^2)=\Gamma^2+2\Omega$ with $\Omega\in\Z[[x]]$. Then
\begin{align}
\bar\Omega&=\frac1{a^2}\cdot\overline{\tfrac12\bigl(q_0(x^2)+q_1(x^2)\Gamma^2+q_2(x^2)\Gamma^4\bigr)}\ \in L,\label{A:U:eq:Omega}\\
r\,\bar\Delta+x^{2h}\bar\Delta^2&=S,\qquad S=\overline{\tfrac12\bigl(A_0+A_1\Gamma+A_2\Gamma^2\bigr)}+x^{2h}\,\bar\Omega+\bar A_3\,\bar\Gamma^3\ \in L .\label{A:U:eq:S}
\end{align}
\end{Lemma}

\begin{proof}
By~\eqref{A:U:eq:Gammaquad}, $q_2(x^2)\Gamma(x^2)^2+q_1(x^2)\Gamma(x^2)+q_0(x^2)=0$. Modulo~$4$ we have $\Gamma(x^2)^2\equiv\Gamma^4$ and $2q_1(x^2)\Omega\equiv2a^2\Omega$. This gives the formula~\eqref{A:U:eq:Omega}. Next, we insert $\Phi=\Gamma+2\Delta$ and
$\Phi(x^2)\equiv\Gamma^2+2\Omega+2\Delta^2\pmod4$ in~\eqref{A:U:eq:mahler}. Modulo~$4$ we get
$$
A_0+A_1\Gamma+A_2\Gamma^2+2r\Delta+2x^{2h}(\Omega+\Delta^2)+2A_3\Gamma^3\equiv0,
$$
and half of this is the equation in~\eqref{A:U:eq:S}. The two series $\frac12(\dots)$ belong to $R[[x]]$.

It remains to see that their reductions belong to~$L$. Let $\mathcal O\subset\Q(x)$ be the ring of the fractions $f/(x^ig)$ with $f,g\in R[x]$, $i\ge0$ and $g(0)$ odd. We have $\mathcal O\subset R((x))$, the reduction modulo~$2$ maps $\mathcal O$ onto $\F_2(x)$, and its kernel is
$2\mathcal O$. In~\eqref{A:U:eq:Gammaquad}, $q_2=x^{2h}\widehat Q_{p-1}$ is invertible in~$\mathcal O$. So $\mathcal O+\mathcal O\Gamma$ is a ring, and it contains the two expressions in parentheses. If $u+v\Gamma\in2R[[x]]$ with $u,v\in\mathcal O$, then $\bar u+\bar v\bar\Gamma=0$, so $\bar u=\bar v=0$ by Lemma~\ref{A:U:lem:a}(b),
and $\frac12(u+v\Gamma)=\frac u2+\frac v2\Gamma$ with $\frac u2,\frac v2\in\mathcal O$. Its reduction is in~$L$.
\end{proof}

The proof shows how to compute $S$: reduce the polynomials in~$\Gamma$ with~\eqref{A:U:eq:Gammaquad} to the form $u+v\Gamma$, $u,v\in\Q(x)$, divide by~$2$, and reduce modulo~$2$. Now put
\begin{equation}\label{A:U:eq:Lambda}
\Lambda=\frac{x^{2h}}r\,\bar\Delta\in\F_2[[x]],\qquad\kappa=\frac{x^{2h}}{r^2}\,S\in L,\qquad\text{so that}\qquad\Lambda+\Lambda^2=\kappa .
\end{equation}

\subsubsection*{Decimations}
The operators $[b]$, $b\in\{0,1\}$, map $L$ into itself: by~\eqref{A:U:eq:quad}, $\bar\Gamma=(C+x^{2h}\bar\Gamma^2)/r$, so
\begin{equation}\label{A:U:eq:halfL}
(u+v\bar\Gamma)^{[b]}=\Bigl(u+\frac{vC}r\Bigr)^{[b]}+\Bigl(\frac{x^{2h}v}r\Bigr)^{[b]}\,\bar\Gamma\qquad(u,v\in\F_2(x)).
\end{equation}
For $A\in\F_2(x)$ and $B\in L$ we have $A\Lambda+B=A\Lambda^2+(A\kappa+B)$, hence
\begin{equation}\label{A:U:eq:decim}
(A\Lambda+B)^{[b]}=A^{[b]}\Lambda+(A\kappa+B)^{[b]} .
\end{equation}
For $0\le\varepsilon<m$ with the binary digits $b_0,\dots,b_{E-1}$, start with the pair $(x^{-2h}r,0)$ and apply successively, for $b=0,b_0,b_1,\dots,b_{E-1}$, the map
$$
(A,B)\longmapsto\bigl(A^{[b]},\,(A\kappa+B)^{[b]}\bigr) .
$$
Let $(A_\varepsilon,B^*_\varepsilon)\in\F_2(x)\times L$ be the result. As $\bar\Delta=x^{-2h}r\Lambda$ and $Z=\bar\Delta^{[0]}$, \eqref{A:U:eq:decim} gives
\begin{equation}\label{A:U:eq:Zeps}
Z\dg\varepsilon=A_\varepsilon\,\Lambda+B^*_\varepsilon\qquad(0\le\varepsilon<m).
\end{equation}

The first step gives $(x^{-2h}r)^{[0]}=x^{-h}r^{[0]}$; so the $A_\varepsilon$ are those of~\eqref{A:A51:eq:mN}.

\subsubsection*{Proof of Theorem~\ref{A:th:A52a}}
Let $c\in\mathcal C$, and let $m_c=\sum_\varepsilon w_{c,\varepsilon}A_\varepsilon\in K$ be as in~\eqref{A:A51:eq:mN}. By Proposition~\ref{A:U:prop:value} the following are also elements of $K$, respectively of~$\F_2(y)$, where the elements
of $L$ are replaced by their values:
\begin{equation}\label{A:U:eq:mn}
n_c=\sum_{0\le\varepsilon<m}w_{c,\varepsilon}B^*_\varepsilon,\qquad\nu_c=\Tr(n_c)+\frac1{1+y} .
\end{equation}
With the coefficients $\alpha_{c,k}$ of~\eqref{A:A51:eq:rel} and the value of $\kappa$ in~$K$, put
\begin{equation}\label{A:U:eq:Theta}
\Theta_c(\rho)=\sum_{k=0}^{K_c}\alpha_{c,k}\Bigl(\sum_{l=0}^{k-1}\Tr\bigl(m_c^{2^k}\kappa^{2^l}\bigr)+\nu_c^{\,2^k}\Bigr)\in\F_2(y) .
\end{equation}

(i) By~\eqref{A:A51:eq:gen} and~\eqref{A:U:eq:Zeps},
\begin{equation}\label{A:U:eq:Wc}
W_c=\Tr(m_c\Lambda)+\nu_c .
\end{equation}
From~\eqref{A:U:eq:Lambda} we get $\Lambda^{2^k}=\Lambda+\sum_{l<k}\kappa^{2^l}$ for $k\ge0$. As the Frobenius map commutes with the sum over the roots,
$$
\sum_k\alpha_{c,k}\Tr(m_c\Lambda)^{2^k}=\sum_k\alpha_{c,k}\Tr\bigl(m_c^{2^k}\Lambda^{2^k}\bigr)
=\Tr\Bigl(\sum_k\alpha_{c,k}m_c^{2^k}\,\Lambda\Bigr)+\sum_k\alpha_{c,k}\sum_{l<k}\Tr\bigl(m_c^{2^k}\kappa^{2^l}\bigr),
$$
and the first term on the right-hand side is~$0$ by~\eqref{A:A51:eq:rel}. Since $P_c$ is additive, (i) follows.

(ii) If the law holds, then $W_c=0$ and $\Theta_c(\rho)=P_c(0)=0$ for every~$c$. Conversely, if $\Theta_c(\rho)=0$ and $P_c$ is injective on $\F_2[[y]]$, then $W_c=0$ by~(i).

(iii) By Lemma~\ref{A:A51:lem:delta}(a), $\rho+4\tau$ satisfies (H) with the same H-fraction, and by~\eqref{A:A51:eq:Lc} its series is $W_c+L_c(\bar\tau)$. We apply (i) to $\rho$ and to $\rho+4\tau$ and use
$P_c(L_c(\bar\tau))=\sum_i\bar\tau_iM_{c,i}$, which is shown in the proof of Theorem~\ref{A:th:A51}(iii). \qed

\subsubsection*{A finite automaton, and proof of Theorem~\ref{A:th:A52b}}
From here on $S^{[b]}$ is also used for series and rational functions in the variable~$y$:
$S=(S^{[0]})^2+y\,(S^{[1]})^2$. As $\mathcal V$ is separable, $K$ is generated by $x^2$ over $\F_2(y)$, so $1,x^2,\dots,x^{2(T'-1)}$ is a basis of~$K$. Write $u\in K$ as $u=\sum_ic_ix^{2i}$ with $c_i\in\F_2(y)$. Then
\begin{equation}\label{A:U:eq:u01}
u=u_0^2+y\,u_1^2\qquad\text{with}\quad u_b=\sum_{0\le i<T'}c_i^{[b]}x^i\in K .
\end{equation}

\begin{Lemma}\label{A:U:lem:cartier}
Let $u\in K$, $v\in\F_2(y)$ and $b\in\{0,1\}$. Then
$$
\bigl(\Tr(u\Lambda)+v\bigr)^{[b]}=\Tr(u_b\Lambda)+\bigl(v+\Tr(u\kappa)\bigr)^{[b]} .
$$
\end{Lemma}

\begin{proof}
By~\eqref{A:U:eq:Lambda} and~\eqref{A:U:eq:u01}, $\Tr(u\Lambda)=\Tr(u\Lambda^2)+\Tr(u\kappa)$ and $\Tr(u\Lambda^2)=\Tr(u_0\Lambda)^2+y\Tr(u_1\Lambda)^2$, where the two traces on the right-hand side belong to $\F_2((y))$.
\end{proof}

So the operators $[0]$ and $[1]$ act on the pairs $(u,v)\in K\times\F_2(y)$ by
$$
(u,v)\longmapsto\bigl(u_b,\ (v+\Tr(u\kappa))^{[b]}\bigr) .
$$
For $c\in\mathcal C$ let $\mathcal A_c$ be the set of the pairs which are obtained from $(m_c,\nu_c)$ by applying these two maps any number of times.

\begin{Lemma}\label{A:U:lem:autofinite}
The set $\mathcal A_c$ is finite.
\end{Lemma}

\begin{proof}
We write the elements of $K$ in the basis $1,x,\dots,x^{T'-1}$. Let $q\in\F_2[y]$, $q\ne0$, be a common denominator of the coordinates of $m_c$, of~$\nu_c$, of the entries of the matrix that expresses the $x^j$ in the basis~$(x^{2i})$, and of the elements $\Tr(x^j\kappa)$. Let $(u,v)$ be a pair such that $q$ is a common
denominator of $v$ and of the coordinates of~$u$. Then the $c_i$ in~\eqref{A:U:eq:u01} and $v+\Tr(u\kappa)$ have the denominator~$q^2$. As $(N/q^2)^{[b]}=N^{[b]}/q$, the images of $(u,v)$ have the same property. Moreover the degrees $d$ of the numerators over $q$ are replaced by at most
$(d+d_0)/2$, where $d_0$ does not depend on $(u,v)$. So the degrees remain bounded.
\end{proof}

\begin{proof}[Proof of Theorem~\textup{\ref{A:th:A52b}}]
Let $k_0$ be such that, for every $c\in\mathcal C$, all the elements of $\mathcal A_c$ are obtained from $(m_c,\nu_c)$ by at most $k_0$ applications of the two maps. Write $W_c=\sum_jW_{c,j}y^j$; so $W_{c,j}=1+D^{(c)}_j$. By~\eqref{A:U:eq:Wc} and Lemma~\ref{A:U:lem:cartier}, if we apply the maps for the digits $b_0,\dots,b_{k-1}$
to $(m_c,\nu_c)$ and obtain $(u,v)$, then $\Tr(u\Lambda)+v=\sum_iW_{c,2^ki+j}\,y^i$ with $j=\sum_lb_l2^l$. In particular the constant term of this series is~$W_{c,j}$.

Suppose that the law holds for $h\le n\le h+2^{k_0}T$. The gaps $s_c+Tj+1$ with $0\le j<2^{k_0}$ are less than $2^{k_0}T$, so $W_{c,j}=0$ for these~$j$. Hence the series given by every element of $\mathcal A_c$ has the constant term~$0$, since the element is obtained by at most $k_0$ steps. Let now $j\ge0$ be arbitrary, and choose $k$ with $j<2^k$. Then $W_{c,j}$ is the
constant term of the series given by an element of~$\mathcal A_c$, and so it is~$0$. This gives $W_c=0$ for every~$c$, and the law holds by Lemma~\ref{A:A51:lem:crit}. The converse is clear.
\end{proof}

\subsection{Two examples by hand}\label{A:U:sec:hand}

\subsubsection{The Stern-like series}
We illustrate the case where $\bar\Gamma$ occurs in the equation of $\bar\Delta$ and $E\ge1$. Let $\rho=1-x^2-2x^3$. We prove again its law $\nu_2(H_n(G))=n-2+[\,n\equiv0,1\pmod4\,]$, $n\ge2$, which is~\cite[Thm.~1.2]{HanStern}.

Here $r=1+x^2$ and $h=2$. By~\eqref{A:U:eq:A2}, with $c_1=0$, $1/G=1+x^2+2x^3+\cdots$, so $f_1(0)=-1$, $u=-2$, $B=1+2x$, and
$$
A_0=1-3x^2+2x^3,\quad A_1=1+2x-x^2-4x^3,\quad A_2=-3x^4+2x^5,\quad A_3=-x^4-2x^5 .
$$
So $C=1+x^2$. The data $p=2$, $(k_0,k_1)=(0,2)$, $U_1=1$, $U_2=1+x^2$ satisfy~\eqref{A:U:eq:check}: we have $e_0=e_1=4$, $Q_0=Q_1=1$, $Q_2=1+x^2+x^4$, $Q_3=1+x^2$, $\mathcal P_1=1$, $\mathcal P_2=1+x^2$ and $a=Q_2+x^4\mathcal P_1=1+x^2=r\,Q_1$. Hence $T=4$, $s_0=0$, $s_1=1$,
the only gap class is $c=1$, and the gaps are the integers $\equiv2,3\pmod4$; so~\eqref{A:A51:eq:law} is this law. Next, $E=1$, $m=2$, $T'=2$, $a_1=1+x$, and
$$
\mathcal V=(1+y)^2x^2+y\,(1+x),\qquad\mathcal V'=y .
$$
By Proposition~\ref{A:U:prop:value}, $\bar\Gamma(\xi)=y^{-2}+(1+\xi^2+\xi^4)\xi^{-4}$. As $(1+y)^4\xi^4=y^2(1+\xi)^2$, this is simply
\begin{equation}\label{A:U:eq:ex:G}
\bar\Gamma(\xi)=1+y^2 .
\end{equation}

\emph{The generating function.} We have $R_1=Q_3+aQ_1=0$, so $g_1=x^4$, $s_1=1$, $s'_1=0$, $\varepsilon_1=1$. In~\eqref{A:A51:eq:w} only $n=4$ occurs, with $\varepsilon=1$; so $w_{1,0}=0$ and $w_{1,1}=x/y$.

\emph{The equation of $\bar\Delta$.} The lift is given by $x^4\Gamma^2+(1+x^2)\Gamma-(1+x^2)=0$. Lemma~\ref{A:U:lem:S} gives, after a short computation,
\begin{align*}
\kappa={}&\frac{(1+x+x^2)(1+x+x^3+x^4+x^5+x^6+x^8)}{(1+x)^8}
+\frac{(1+x+x^2)(1+x+x^3)(1+x^2+x^5)}{(1+x)^6}\,\bar\Gamma .
\end{align*}
Then the digits $0$ and $1$ give, for $\varepsilon=1$, $A_1=1/x$ (as $x^{-4}r=x^{-4}+x^{-2}$ has the even part $x^{-2}+x^{-1}$, whose odd part is $x^{-1}$) and
$$
B^*_1=\frac{1+x^2+x^3+x^4+x^5}{(1+x)^4}+\frac{x\,(1+x+x^2+x^3+x^5)}{(1+x)^4}\,\bar\Gamma .
$$

\emph{Conclusion.} We get $m_1=w_{1,1}A_1=1/y$, so $m_1^2=m_1/y$ and $P_1(w)=w^2+w/y$, which passes the test of Lemma~\ref{A:A51:lem:inj}: the orders $d-1$ and $2d$ are equal only for $d=-1$. The formula~\eqref{A:U:eq:Theta} is
$$
\Theta_1(\rho)=\frac{\nu_1}y+\nu_1^2+\frac{\Tr(\kappa)}{y^2},\qquad\nu_1=\frac{\Tr(xB^*_1)}y+\frac1{1+y} .
$$
With~\eqref{A:U:eq:ex:G}, the traces of rational functions over the two roots of $\mathcal V$ give
$$
\begin{gathered}
\Tr(xB^*_1)=\frac{y\,(1+y+y^6)}{(1+y)^8},\qquad\nu_1=\frac{y^2\,(1+y+y^2+y^3+y^5)}{(1+y)^8},\\
\Tr(\kappa)=\frac{y^3\,(1+y+y^2)(1+y+y^4)(1+y+y^2+y^3+y^5)}{(1+y)^{16}} .
\end{gathered}
$$
With $q=1+y+y^2+y^3+y^5$, the sum $\Theta_1(\rho)$ is $yq\,(1+y)^{-16}$ times $(1+y)^8+y^3q+(1+y+y^2)(1+y+y^4)$. The last two terms are $y^3+y^4+y^5+y^6+y^8$ and $1+y^3+y^4+y^5+y^6$, with the sum $1+y^8=(1+y)^8$. So $\Theta_1(\rho)=0$, and the law holds.

Here the set $\mathcal A_1$ of Theorem~\ref{A:th:A52b} has two elements: $\Theta_1(\rho)=0$ says that $\nu_1+\Tr(\kappa)/y=y\,\nu_1^2$, so the image of $(1/y,\nu_1)$ is $(0,0)$ for $b=0$ and $(1/y,\nu_1)$ for $b=1$. Hence $k_0=1$.

\subsubsection{\texorpdfstring{The polynomials $1+2x^N+4\tau$}{The polynomials 1+2x**N+4tau}}
Here everything is explicit, for every degree of~$\tau$. The cases $N=3$ and $N=4$ contain the classes A6b and~A8a.

\begin{Theorem}\label{A:U:th:N}
Let $N\ge3$, let $\rho=1+2x^N+4\tau$ with $\tau=\sum_{i\ge1}\tau_ix^i\in x\Z[x]$, and put $\kappa_1=0$, $\kappa_2=\bar\tau_1+\bar\tau_2$ and $\kappa_i=\bar\tau_i$ for $i\ge3$, in~$\F_2$. For $n\ge1$ let
\begin{equation}\label{A:U:eq:lamN}
\lambda_n=\sum_{j\ge0,\ 2^j\mid n}\kappa_{n/2^j}\in\F_2 .
\end{equation}
\begin{enumerate}
\item[(a)] If $n\equiv0,1\pmod N$, then $\vv(H_n(G))=n-1$ for every $n\ge1$; for the other $n\ge1$, $\vv(H_n(G))\ge n$.
\item[(b)] We have $\vv(H_n(G))=n$ for all $n\ge1$ with $n\equiv2$ or $n\equiv N-1\pmod N$ if and only if
\begin{equation}\label{A:U:eq:condN}
\lambda_2=1\qquad\text{and}\qquad\lambda_{2Nj+2}=0\quad\text{for every }j\ge1 .
\end{equation}
\end{enumerate}
In particular, for $N=3$ the law $\vv(H_n(G))=n-1+[\,n\equiv2\pmod3\,]$ holds for every $n\ge1$ if and only if~\eqref{A:U:eq:condN} holds, and the same is true for $N=4$ and the law
$\vv(H_n(G))=n-1+[\,n\equiv2,3\pmod4\,]$.
\end{Theorem}

The condition~\eqref{A:U:eq:condN} is finite, since $\lambda_{n}=\kappa_n$ for odd~$n$ and $\kappa_n=0$ for $n>\deg\tau$, $n\ne2$. For example, for $N=3$ and $\deg\tau\le8$ it reads: $\tau_1+\tau_2$ and $\tau_4+\tau_8$ are odd, $\tau_5$ and $\tau_7$ are even (these are the conditions for
$2Nj+2=2,8,14,20$ and~$32$; the other ones are consequences or empty). For $N=4$ and $\deg\tau\le8$: $\tau_1+\tau_2$ is odd and $\tau_5$ is even.

\begin{proof}
The coefficient of $x$ in $\rho$ is $c_1=4\tau_1$.

\emph{Step 1. The graft.} As $\bar\rho=1$, we have $\bar G=1$, and there is a series $\Phi\in\Z[[x]]$ with $1/G=1-c_1x-2x^2\Phi$. By Lemma~\ref{A:lem:graft},
\begin{equation}\label{A:U:eq:N:H}
H_n(G)=H_{n-1}(2\Phi)=2^{n-1}H_{n-1}(\Phi)\qquad(n\ge1).
\end{equation}
Since $1/G(x^2)=\rho(x)/G(x)$, we get $1-c_1x^2-2x^4\Phi(x^2)=\rho\,(1-c_1x-2x^2\Phi)$, that is
$$
x^2\Phi(x^2)=\rho\,\Phi+\frac{1-c_1x^2-\rho\,(1-c_1x)}{2x^2} .
$$
We compute the last term modulo~$4$ and obtain
\begin{equation}\label{A:U:eq:N:Phi}
x^2\Phi(x^2)\equiv(1+2x^N)\,\Phi-x^{N-2}+2x^{-2}\kappa(x)\pmod4,\qquad\kappa(x)=\sum_{i\ge2}\kappa_ix^i=\bar\tau+\bar\tau_1(x+x^2) .
\end{equation}

\emph{Step 2. The lift.} Let $\Gamma\in\Z[[x]]$ be the solution of
\begin{equation}\label{A:U:eq:N:Gamma}
x^2\Gamma^2+\Gamma=x^{N-2} .
\end{equation}
Then $\Gamma=x^{N-2}/(1+x^2\Gamma)$ and $1+x^2\Gamma=1+x^N/(1+x^2\Gamma)$, hence
$$
\Gamma=\cfrac{x^{N-2}}{1+\cfrac{x^N}{1+x^2\Gamma}} .
$$
So $\Gamma$ is an H-fraction, purely periodic with $k_{2i}=N-2$, $k_{2i+1}=0$, and with $U_j=1$, $v_0=1$, $v_j=-1$ for $j\ge1$. By~\eqref{A:U:eq:N:Phi}, $\bar\Phi$ is a solution of $x^2\bar\Phi^2+\bar\Phi=x^{N-2}$, and this equation has only one solution
in $\F_2[[x]]$; so $\bar\Phi=\bar\Gamma$, and $\Gamma$ is a lift of the H-fraction of~$\bar\Phi$. We have $s_{2i}=Ni$ and $s_{2i+1}=Ni+N-1$. By~\eqref{A:U:eq:N:H}, $\vv(H_n(G))=n-1$ if and only if $n-1$ is one of these numbers, that is, if and only if $n\equiv0,1\pmod N$. This proves~(a).

\emph{Step 3. The series $\Delta$.} Write $\Phi=\Gamma+2\Delta$. We claim that
\begin{equation}\label{A:U:eq:N:claim}
x^2\Gamma(x^2)\equiv(1+2x^N)\,\Gamma-x^{N-2}\pmod4 .
\end{equation}
Indeed $\Gamma(x^2)=\Gamma^2+2\Omega$ with $\Omega\in\Z[[x]]$. We insert this in the equation $x^4\Gamma(x^2)^2+\Gamma(x^2)=x^{2N-4}$. Modulo~$4$ we have $x^4\Gamma(x^2)^2\equiv x^4\Gamma^4=(x^{N-2}-\Gamma)^2$. So $2\Gamma^2-2x^{N-2}\Gamma+2\Omega\equiv0$, that is
$\Omega\equiv\Gamma^2+x^{N-2}\Gamma\pmod2$. Therefore $\Gamma(x^2)\equiv-\Gamma^2+2x^{N-2}\Gamma\pmod4$. We multiply by $x^2$ and use~\eqref{A:U:eq:N:Gamma}; this gives~\eqref{A:U:eq:N:claim}.

The difference of \eqref{A:U:eq:N:Phi} and~\eqref{A:U:eq:N:claim}, divided by~$2$, is $x^2\bar\Delta(x)^2=\bar\Delta+x^{-2}\kappa$. So the series $\Lambda=x^2\bar\Delta$ satisfies
\begin{equation}\label{A:U:eq:N:Lambda}
\Lambda+\Lambda^2=\kappa,\qquad\Lambda(0)=0,\qquad\text{hence}\qquad\Lambda=\sum_{j\ge0}\kappa\bigl(x^{2^j}\bigr)=\sum_{n\ge1}\lambda_nx^n .
\end{equation}

\emph{Step 4. The determinants modulo~$4$.} Here $e_j=N$ for $j\ge1$, so $Q_{j+1}=Q_j+x^NQ_{j-1}$. This implies $Q_{j+4}=Q_{j+2}+x^{2N}Q_j$ over~$\F_2$, and with $Q_0=1$, $Q_2=1+x^N$ we get
\begin{equation}\label{A:U:eq:N:gen}
\sum_{i\ge0}Q_{2i}\,t^i=\frac{1+x^Nt}{1+t+x^{2N}t^2} .
\end{equation}
By Lemma~\ref{A:lem:mod4} with $j=2i$, $H_{Ni+1}(\Phi)\equiv H_{Ni+N-2}(\Phi)\equiv2D_i\pmod4$ with $D_i=[x^{Ni}]\bigl(Q_{2i}\bar\Delta^{[0]}\bigr)$, and the determinants strictly between them are $\equiv0$ modulo~$4$. We put $t=y/x^N$ in~\eqref{A:U:eq:N:gen}, and
$\mu=y/(1+y)^2$:
$$
\sum_{i\ge0}D_iy^i=[x^0]\,\frac{(1+y)\,\bar\Delta^{[0]}}{(1+y)^2+yx^{-N}}=\frac1{1+y}\,[x^0]\,\frac{\bar\Delta^{[0]}}{1+\mu x^{-N}}
=\frac1{1+y}\sum_{j\ge0}\mu^j\,[x^{Nj}]\bar\Delta^{[0]} .
$$
As $[x^{Nj}]\bar\Delta^{[0]}=[x^{2Nj}]\bar\Delta=\lambda_{2Nj+2}$, all the $D_i$ are equal to~$1$ if and only if $\sum_j\lambda_{2Nj+2}\,\mu^j=1$, that is, if and only if~\eqref{A:U:eq:condN} holds. By~\eqref{A:U:eq:N:H}, $D_i=1$ means that $\vv(H_n(G))=n$ for
$n=Ni+2$ and $n=Ni+N-1$. This proves~(b). For $N=3$ and $N=4$ these are all the $n\ge1$ with $n\not\equiv0,1\pmod N$.
\end{proof}

\subsection{The classes}\label{A:A51:sec:classes}

\subsubsection*{The data}
The table gives, for each of the $28$ classes modulo~$4$ named A5a--A13a and for two new classes N1 and~N2, the data of Theorem~\ref{A:th:A51} ($r=\bar\rho_0$ is read from $\rho_0$): the period $p$ and the exponents
$(k_0,\dots,k_{p-1})$ of the H-fraction of~$\bar\Phi$, the number $T$ (a period of the law; the smallest one, except for A7e, where it is~$3$), the trace~$a$, the integer~$E$, the gap classes, and the degrees $K_c$ of the additive
polynomials~$P_c$. A polynomial $\rho_*=\rho_0+4\tau^*$ of the class for which the law holds (the ``base polynomial'') is given by $\tau^*$ modulo~$2$, in the last table; the law for these $30$ polynomials is proved in Corollary~\ref{A:A51:cor:old}. All the $P_c$ pass the test of Lemma~\ref{A:A51:lem:inj}, $\mathcal V$ is separable and $\deg a_1<T'$ in all cases; these are finite computations
in $\F_2(y)$, done by \texttt{gmethod.sage}.
\begin{center}\footnotesize
\renewcommand{\arraystretch}{1.12}\setlength{\arraycolsep}{2.1pt}
$\begin{array}{l|l|c|c|c|c|c|c|c}
\text{class}&\rho_0\ (\text{mod }4)&h&p&(k_j)&T&a&E&\mathcal C;\ K_c\\ \hline
\text{A5a--d}&1-x^2-2x^3,\dots&2&2&(0,2)&4&1+x^2&1&\{1\};\ 1\\
\text{A6a}&1-x-2x^2&1&2&(1,0)&3&1+x^2&0&\{0\};\ 2\\
\text{A6b, c}&1+2x^3,\ 1+2x+2x^2+2x^3&1&2&(1,0)&3&1&0&\{0\};\ 2\\
\text{A7a--d}&1+2x+x^2+2x^3,\ \dots&2&1&(2)&3&1+x^2&0&\{0\};\ 2\\
\text{A7e}&1+2x+x^2+2x^6&2&2&(2,2)&6&1+x^2&1&\{0,1\};\ 2,2\\
\text{A8a, b}&1+2x^4,\ 1+2x+2x^2+2x^4&1&2&(2,0)&4&1&2&\{0\};\ 0\\
\text{A8c}&1-x+2x^2+2x^3&1&2&(2,0)&4&1+x^2&1&\{0\};\ 0\\
\text{A9a--d}&1+2x-x^2,\ \dots&2&4&(0,0,0,2)&6&1+x^2&1&\{3\};\ 2\\
\text{A10a--d}&1+x^2+2x^4+2x^5,\ \dots&2&6&(0^5,2)&8&1+x^2&1&\{5\};\ 1\\
\text{A11a}&1+x+2x^2+2x^3&1&4&(0,2,0,0)&6&1+x^4&1&\{1\};\ 2\\
\text{A11b}&1+x+2x^2+2x^4+2x^5&1&4&(0,2,0,0)&6&1+x^2&1&\{1\};\ 2\\
\text{A12a, b}&1+2x+2x^3,\ 1+2x^2+2x^3&1&4&(0,1,0,0)&5&1+x^2&0&\{1\};\ 4\\
\text{A13a}&1-x-x^2+2x^3+2x^4&2&2&(1,2)&5&1+x^2+x^4&0&\{0,1\};\ 4,4\\ \hline
\text{N1}&1-x^2+2x^5&2&6&(0,1,0,1,0,2)&10&1+x^2&1&\{1,3,5\};\ 4,4,4\\
\text{N2}&1+2(x+x^2+x^4+x^6+x^8)&1&8&(2,0^5,2,0)&12&1&2&\{0,6\};\ 0,0
\end{array}$
\end{center}
The classes A5a--A5d (and likewise A7a--A7d, A9a--A9d, A10a--A10d, A6b--A6c, A8a--A8b, A12a--A12b) have the same H-fraction modulo~$2$, hence the same data $m_c$, $P_c$, $M_{c,i}$; only
$\rho_0$ and $\tau^*$ change. The $\rho_0$, in each line in the order a, b, c, d, are:
\begin{center}\footnotesize
\renewcommand{\arraystretch}{1.12}
$\begin{array}{c|l|l|l|l}
&\text{a}&\text{b}&\text{c}&\text{d}\\ \hline
\text{A5}&1-x^2-2x^3&1+2x+x^2+2x^4&1+2x-x^2+2x^3&1+x^2+2x^4\\
\text{A6}&1-x-2x^2&1+2x^3&1+2x+2x^2+2x^3&\\
\text{A7}&1+2x+x^2+2x^3&1-x^2+2x^4&1+x^2+2x^3&1+2x-x^2+2x^4\\
\text{A7e}&1+2x+x^2+2x^6&&&\\
\text{A8}&1+2x^4&1+2x+2x^2+2x^4&1-x+2x^2+2x^3&\\
\text{A9}&1+2x-x^2&1+x^2+2x^3+2x^4&1-x^2&1+2x+x^2+2x^3+2x^4\\
\text{A10}&1+x^2+2x^4+2x^5&1+2x-x^2+2x^3+2x^5&1-x^2+2x^3+2x^5&1+2x+x^2+2x^4+2x^5\\
\text{A11}&1+x+2x^2+2x^3&1+x+2x^2+2x^4+2x^5&&\\
\text{A12}&1+2x+2x^3&1+2x^2+2x^3&&\\
\text{A13}&1-x-x^2+2x^3+2x^4&&&
\end{array}$
\end{center}
and the $\tau^*$ are:
\begin{center}\footnotesize
\renewcommand{\arraystretch}{1.12}
$\begin{array}{c|l|l|l|l}
&\text{a}&\text{b}&\text{c}&\text{d}\\ \hline
\text{A5}&0&0&x^2+x^4+x^5+x^6&x^3+x^5\\
\text{A6}&0&x^2+x^4&x^2+x^5&\\
\text{A7}&0&x^2&x^6&x^2+x^4+x^6\\
\text{A7e}&x^3+x^4&&&\\
\text{A8}&x&x^2+x^5&x^2+x^4&\\
\text{A9}&0&x+x^2+x^3+x^4+x^5&x^4+x^7&x^5+x^7\\
\text{A10}&0&x^2+x^3+x^4+x^7&x^5+x^{11}&x^3+x^5+x^6+x^7+x^{11}\\
\text{A11}&0&0&&\\
\text{A12}&x^4&x^5&&\\
\text{A13}&x^2+x^3&&&\\ \hline
\text{N1, N2}&0&x&&
\end{array}$
\end{center}

\begin{Corollary}[the classes A5a--A13a, N1 and N2]\label{A:A51:cor:old}
Let $\rho\equiv\rho_0\pmod4$, where $\rho_0$ belongs to one of the $28$ classes A5a--A13a or to N1 or~N2, and write $\rho=\rho_0+4\tau$ with $\tau\in x\Z[x]$. Let $\tau^*$ be
that of the class in the table.
\begin{enumerate}
\item[(a)] For every $n\ge h$, $\nu_2(H_n(G))=n-h$ if $n-h$ is one of the $s_j$, and $\nu_2(H_n(G))\ge n-h+1$ if $n-h$ is a gap.
\item[(b)] The law~\eqref{A:A51:eq:law} holds if and only if \eqref{A:A51:eq:condiii} holds. When it does, $H_n(G)\ne0$ for every $n\ge0$.
\end{enumerate}
\end{Corollary}

\begin{proof}
The class satisfies \textup{(H)}, $\mathcal V$ is separable, and every $P_c$ passes the test of Lemma~\ref{A:A51:lem:inj}: this is a finite computation of the data of
the table (\texttt{gmethod.sage}). For the $30$ polynomials $\rho_*=\rho_0+4\tau^*$, the relations~\eqref{A:U:eq:check}, which prove the period, and $\Theta_c(\rho_*)=0$ for every $c\in\mathcal C$ are verified in exact arithmetic by the program
\texttt{verify.sage}. So the law holds for~$\rho_*$ by Theorem~\ref{A:th:A52a}(ii). The same program verifies it a second time with Theorem~\ref{A:th:A52b}; here $k_0\le5$. For the classes A5a--A13a, Section~\ref{A:A51:sec:base} contains another proof. So (a) and~(b) are Theorem~\ref{A:th:A51}(i)
and~(iii).
\end{proof}

When all $k_j$ are $0$ there is no gap, and Theorem~\ref{A:th:A51}(i) gives $\nu_2(H_n(G))=n-h$ for $n\ge h$; for $h=1$ this is the law of Theorem~\ref{A:th:A1}, which
needs no periodicity there. Theorem~\ref{A:th:A51} does not cover Theorems~\ref{A:th:A1}--\ref{A:th:A4}, nor Theorems~\ref{A:th:A14a} and~\ref{A:th:A14b}, whose law has the
excess~$2$ and where $\bar\rho=(1+x)^3$ has degree~$3$.

\subsection{The base polynomials}\label{A:A51:sec:base}

In this section we prove again, without the Theorems \ref{A:th:A52a} and~\ref{A:th:A52b}, the law~\eqref{A:A51:eq:law} for one polynomial $\rho_*=\rho_0+4\tau^*$ of each of the $28$ classes. By Theorem~\ref{A:th:A51}(ii) the law depends only on
$\tau$ modulo~$2$. For $h=2$ the series $\Phi_\rho$ of Lemma~\ref{A:A51:lem:graft2} is the series $\widetilde\Psi$ of~\eqref{A:eq:twografts}, or of the analogous
formula for $\bar\rho=1+x+x^2$; for $h=1$ we write $g=\Phi_\rho$, so that, with $\gamma=-c_1$,
\begin{equation}\label{A:A6:eq:g}
\frac1G=1+\gamma x-2x^2g,\qquad H_n(G)=2^{n-1}H_{n-1}(g)\quad(n\ge1).
\end{equation}
In each case we give a criterion for the law in terms of the H-fraction of $\Phi_\rho$ modulo~$2$ and check it for~$\rho_*$, directly or by comparison with another
class. The symbols of each paragraph are local to it, apart from those of Section~\ref{A:sec:tools}. In the paragraph A$m$, ``the law'' is the law of the classes
A$m$a, A$m$b, \dots

\subsubsection{A5: the law \texorpdfstring{$n-2+[\,n\equiv0,1\ (4)\,]$}{n-2+[n = 0,1 mod 4]}}
Let $G_*=\prod_{k\ge0}(1-x^{2^{k+1}}-2x^{3\cdot2^k})$ be the Stern-like series. The next lemma collects what we need
from~\cite{HanStern}: Theorem~2.4, Propositions 4.1, 4.2, 4.5 and~4.8, Corollary~4.6 and equation~(4.3).

\begin{Lemma}[{\cite[Thm.~2.4 and~\S4]{HanStern}}]\label{A:lem:SL}
\begin{enumerate}
\item[(a)] There is $\Psi\in\Z[[x]]$ with $1/G_*=1+x^2/T$, where $T=1-2x-2x^2\Psi$. Moreover, in $\F_2[[x]]$,
\begin{equation}\label{A:eq:quadPsi}
x^4\bar\Psi^2+(1+x^2)\bar\Psi+1+x^2=0 .
\end{equation}
\item[(b)] Let $\Phi\in\Z[[x]]$ with $\Phi\equiv\Psi\pmod2$. Then $H_m(\Phi)$ is odd if and only if
$m\equiv0,1\pmod4$.
\item[(c)] There is a series $\Gamma\in\Z[[x]]$, $\Gamma\equiv\Psi\pmod 2$, with the following property. Let $\Phi$ be as
in \textup{(b)}, write $\Phi=\Gamma+2\sum_k\delta_kx^k$ with $\delta_k\in\Z$, and put
$E_\Phi=\sum_{k\ge0}\bar\delta_{4k+2}\,x^k\in\F_2[[x]]$. Then, for every $i\ge0$,
$$
H_{4i+2}(\Phi)\equiv H_{4i+3}(\Phi)\equiv2D_i(\Phi)\pmod4,\qquad D_i(\Phi)=[x^{2i}]\bigl(\kappa_i\,E_\Phi\bigr)\in\F_2,
$$
where $\kappa_i\in\F_2[x]$ is given by $\sum_{i\ge0}\kappa_i(x)\,z^i=1/\bigl(1+(1+x)z+x^4z^2\bigr)$.
\item[(d)] $D_i(\Psi)=1$ for every $i\ge0$.
\end{enumerate}
\end{Lemma}

In~\cite{HanStern}, (b) and~(c) are stated for $\Phi=\Psi$. Their proofs use only the H-fraction of
$\bar\Phi=\bar\Psi$, one lift $\Gamma$ of it, and Theorem~2.4 of~\cite{HanStern}, which is stated for an arbitrary
series of $\Z[[x]]$; so they hold for every $\Phi\equiv\Psi\pmod2$. In (d) the series $\Psi$ itself matters.

The series $\bar\Psi$ has only even powers of~$x$: by~\eqref{A:eq:quadPsi}, $\bar\Psi(x)=1+\frac{x^4}{1+x^2}\,\bar\Psi(x^2)$.

\begin{Lemma}\label{A:lem:step4}
Let $\bar\rho=1+x^2$, suppose that $\widetilde\Psi\equiv\Psi\pmod2$, and let $\Phi\in\Z[[x]]$ with $\Phi\equiv\widetilde\Psi\pmod4$. Then the law holds for every
$n\ge1$ if and only if $D_i(\Phi)=1$ for every $i\ge0$, with $D_i$ as in Lemma~\ref{A:lem:SL}\textup{(c)}.
\end{Lemma}

\begin{proof}
This follows from~\eqref{A:eq:HLgen} with $m=n-2$ and Lemma~\ref{A:lem:SL}(b),~(c); for $n=1$ the law holds, since $H_1(G)=1$.
\end{proof}

\subsection{An invariance criterion}

Let $\iota$ be the substitution $x\mapsto x/(1+x)$. It is an involution of $\F_2[[x]]$ and of $\F_2(x)$, and
$1+\iota(x)=1/(1+x)$.

\begin{Lemma}\label{A:lem:iota}
Let $\varepsilon\in\F_2[[x]]$. Then $[x^{2i}](\kappa_i\,\varepsilon)=0$ for every $i\ge0$ if and only if the
series $f=x\varepsilon$ satisfies $\iota(f)=f$.
\end{Lemma}

\begin{proof}
Put $z=y/x^2$ in the generating function of the $\kappa_i$. In $\F_2((x))[[y]]$,
$$
\sum_{i\ge0}y^i\,[x^{2i}](\kappa_i\varepsilon)=[x^0]\,\frac{\varepsilon}{1+(1+x)x^{-2}y+y^2}
=[x^0]\,\frac{x^2\varepsilon}{V}=[x^{-1}]\,\frac fV=\frac{f(x_1)+f(x_2)}y ,
$$
by Lemma~\ref{A:lem:resL}. From $V$ we read $x_1+x_2=x_1x_2$, so $x_2(1+x_1)=x_1$ and $x_2=x_1/(1+x_1)$. Hence the sum
vanishes if and only if $(f+\iota(f))(x_1)=0$. As $x_1$ is nonzero, of positive valuation $\mu$, a nonzero series of
$\F_2[[x]]$ of order $m$ takes at $x_1$ a value of valuation $m\mu$, which is not~$0$. So the condition is
$f+\iota(f)=0$.
\end{proof}

\emph{A5a.} $\rho_*=1-x^2-2x^3$ is the Stern-like sequence, and the law is \cite[Thm.~1.2]{HanStern}. Here $\widetilde\Psi=\Psi$, and $D_i(\Psi)=1$ by
Lemma~\ref{A:lem:SL}(d).

\emph{A5b.} $\rho_*=\rho'=1+2x+x^2+2x^4$. We have $(1-2x)\rho'=(1-2x^2)(1-x^2-2x^3)-8x^5$, so~\eqref{A:eq:twist} holds with $\rho=1-x^2-2x^3$.
By~\eqref{A:eq:twistPsi}, $\widetilde\Psi'\equiv\Psi+2x\Psi-(u+2)\pmod4$. So $\widetilde\Psi'\equiv\Psi\pmod2$, and in the notation of
Lemma~\ref{A:lem:SL}(c) the series $\sum_k\bar\delta_kx^k$ of $\widetilde\Psi'$ and of $\Psi$ differ by $x\bar\Psi$ plus a constant. As $x\bar\Psi$ has only odd
powers of~$x$, the coefficients of index $4k+2$ are the same, so $D_i$ is the same, and Lemma~\ref{A:lem:step4} gives the law.

\emph{A5d.} $\rho_*=\rho=1+x^2+2x^4+4(x^3+x^5)$.

\begin{Lemma}\label{A:lem:P}
We have $\bar\Psi=P(x^2)$ for a series $P\in\F_2[[x]]$, and every coefficient of odd index of $P/(1+x)$ is equal to~$1$.
\end{Lemma}

\begin{proof}
$\bar\Psi$ has only even powers of~$x$; so $\bar\Psi=P(x^2)=P^2$. Equation~\eqref{A:eq:quadPsi} becomes
$x^4P^4=(1+x)^2(P+1)^2$, hence $x^2P^2=(1+x)(P+1)$. Divide by $(1+x)^2$: the series $E=P/(1+x)$ satisfies $x^2E^2=E+1/(1+x)$. As
$x^2E^2=x^2E(x^2)$ has only even powers of~$x$, the coefficients of odd index of $E$ are those of $1/(1+x)$.
\end{proof}

\emph{Step 1: $G$ modulo~$8$.} Put $W=x^2/(1+x)=x^2-x^3+x^4-\cdots\in\Z[[x]]$. Since $(1+x^2)W(x^2)=x^4$ and
$(1-x^2)W=x^2-x^3$, we have the exact identities
$$
\begin{aligned}
(1+x^2+2x^4)\bigl(1+2W(x^2)\bigr)&=1+x^2+4x^4+\frac{4x^8}{1+x^2},\\
(1-x^2-2x^3)\bigl(1+2W(x)\bigr)&=1+x^2-4x^3-\frac{4x^5}{1+x}.
\end{aligned}
$$
Modulo~$8$ their difference is $4$ times
$$
x^3+x^4+\frac{x^5}{1+x}+\frac{x^8}{(1+x)^2}=\frac{x^3+x^4+x^8}{(1+x)^2}\in\F_2(x).
$$
Both left-hand sides are $\equiv1+x^2\pmod2$. Hence
\begin{equation}\label{A:A5d:eq:s}
1+x^2+2x^4\equiv(1-x^2-2x^3)\,\frac{1+2W(x)}{1+2W(x^2)}\,(1+4s)\pmod8,\qquad s=\frac{x^3+x^4+x^8}{(1+x)^4}\in\F_2(x).
\end{equation}
Moreover $\rho\equiv(1+x^2+2x^4)\bigl(1+4x^3\bigr)\pmod8$, since $\bar\tau=x^3+x^5=x^3(1+x^2)$. Put
\begin{equation}\label{A:A5d:eq:lam}
r=s+x^3\in\F_2[[x]],\qquad \lambda=\sum_{k\ge0}r\bigl(x^{2^k}\bigr),
\qquad\text{so that}\quad \lambda+\lambda^2=r,\ \ \lambda(0)=0 .
\end{equation}
In the product over all $x^{2^k}$ the factors with~$W$ telescope, because $W(x^{2^k})\to0$. This gives
\begin{equation}\label{A:A5d:eq:G}
G\equiv G_*\,(1+2W)(1+4\lambda)\pmod8 .
\end{equation}

\emph{Step 2: first graft.} Put $\omega=x+x^2\Psi$, so that $T=1-2\omega$ and $1/T\equiv1+2\omega\pmod4$. As
$(1+2W)^{-1}\equiv1-2W+4W^2\pmod8$ and $1/G_*=1+x^2/T\equiv1+x^2\pmod2$, \eqref{A:A5d:eq:G} gives
$$
\frac1G\equiv1+\frac{x^2}T-2(1+x^2)W-4x^2\omega W+4(1+x^2)(W^2+\lambda)\pmod8 .
$$
Define $f_1\in\Z[[x]]$ by $1/G=1-c_1x-x^2f_1$, where $c_1=0$ is the coefficient of $x$ in~$\rho$. Since
$(1+x^2)W^2\equiv x^4\pmod2$, we get
\begin{equation}\label{A:A5d:eq:f1}
f_1\equiv-\frac1T+2\delta+4\mu\pmod8,\qquad
\mu=\bar\omega\bar W+x^2+\frac{(1+x^2)\lambda}{x^2}\in\F_2[[x]],
\end{equation}
\begin{equation}\label{A:A5d:eq:delta}
\delta=\frac{(1+x^2)W}{x^2}=\frac{1+x^2}{1+x}=1-x+\frac{2x^2}{1+x}\in\Z[[x]];
\end{equation}
indeed $r$, hence $\lambda$, begins with~$x^3$ at the earliest.

\emph{Step 3: second graft.} Write $\mu=\sum_k\mu_kx^k$ and let $p=f_1(0)$. As $T(0)=\delta(0)=1$, we have
$p\equiv1+4\mu_0\pmod8$; in particular $p$ is odd. Next, $f_1\equiv-T^{-1}(1-2T\delta-4\mu)\pmod8$, since $T\equiv1\pmod2$, and
$T^2\equiv1\pmod4$. Therefore
$$
\frac1{f_1}\equiv-T\bigl(1+2T\delta+4\mu+4\delta^2\bigr)\equiv-T-2\delta+4(\mu+\delta^2)\pmod8,
$$
\begin{equation}\label{A:A5d:eq:pf}
\frac p{f_1}\equiv-T-2\delta+4(\mu+\mu_0+\delta^2)\pmod8 .
\end{equation}
The series $p/f_1\in R[[x]]$ has constant term~$1$. Write $p/f_1=1+ux-x^2F_2$ with $u\in R$ and $F_2\in R[[x]]$, and compare the
terms of degree at least~$2$ in~\eqref{A:A5d:eq:pf}. In $-T$ they are $2x^2\Psi$; in $-2\delta$ they are
$-4x^2/(1+x)$, by~\eqref{A:A5d:eq:delta}; and $\bar\delta^2=1+x^2$. Hence
$$
F_2\equiv-2\Psi+4\Bigl(\frac1{1+x}+1+\frac{\mu+\mu_0+\mu_1x}{x^2}\Bigr)\pmod8 .
$$
Since $-\Psi\equiv\Psi+2\Psi\pmod4$, this means that $F_2=2\widetilde\Psi$ with $\widetilde\Psi\in R[[x]]$ and
\begin{equation}\label{A:A5d:eq:nu}
\widetilde\Psi\equiv\Psi+2\nu\pmod4,\qquad \nu=\bar\Psi+\frac1{1+x}+1+\frac{\mu+\mu_0+\mu_1x}{x^2}\in\F_2[[x]].
\end{equation}

\emph{Step 4: the criterion.} By~\eqref{A:A5d:eq:nu}, $\widetilde\Psi\equiv\Psi\pmod2$, so by Lemma~\ref{A:lem:step4} the law holds for
every $n\ge1$ if and only if $D_i(\Phi)=1$ for every $i\ge0$, where $\Phi\equiv\widetilde\Psi\pmod4$. Moreover $E_\Phi=E_\Psi+\varepsilon$ with
$\varepsilon=\sum_{k\ge0}\nu_{4k+2}x^k$, where $\nu=\sum_k\nu_kx^k$. By Lemma~\ref{A:lem:SL}(d) and
Lemma~\ref{A:lem:iota}, the law holds for every $n\ge1$ if and only if
\begin{equation}\label{A:A5d:eq:inv}
\iota(f)=f,\qquad f=x\varepsilon=\sum_{j\ge1}\nu_{4j-2}\,x^j .
\end{equation}

\emph{Step 5: the series $f$.} Let $j\ge1$, and write $\lambda=\sum_k\lambda_kx^k$. By~\eqref{A:A5d:eq:nu},
$\nu_{4j-2}=[x^{4j-2}]\bar\Psi+1+\mu_{4j}$, and by~\eqref{A:A5d:eq:f1},
$\mu_{4j}=[x^{4j}](\bar\omega\bar W)+\lambda_{4j+2}+\lambda_{4j}$. Here
$$
\bar\omega\bar W=\frac{x^3+x^4\bar\Psi}{1+x},\qquad\text{so that}\qquad
[x^{4j}](\bar\omega\bar W)=1+\sum_{i=0}^{4j-4}[x^i]\bar\Psi .
$$
With the series $P=\sum_iP_ix^i$ of Lemma~\ref{A:lem:P}, $[x^{2i}]\bar\Psi=P_i$ and $[x^{2i+1}]\bar\Psi=0$. Thus
$$
\nu_{4j-2}=P_{2j-1}+\sum_{i=0}^{2j-2}P_i+\lambda_{4j+2}+\lambda_{4j}
=[x^{2j-1}]\,\frac P{1+x}+\lambda_{4j+2}+\lambda_{4j}=1+\lambda_{4j+2}+\lambda_{4j},
$$
where the last equality is Lemma~\ref{A:lem:P}. The series $\bar\Psi$ has disappeared, and
\begin{equation}\label{A:A5d:eq:fsum}
f=\frac x{1+x}+\sum_{j\ge1}(\lambda_{4j+2}+\lambda_{4j})\,x^j .
\end{equation}

By~\eqref{A:eq:fL} the last sum is $\lambda+Q+Q(0)$, so
$$
f=\frac x{1+x}+\lambda+Q+Q(0),\qquad Q=r^{[1]}+r^{[0]}+(r^{[0]})^{[1]}+(r^{[0]})^{[0]} .
$$

\emph{Step 6: conclusion.} The map $r\mapsto Q$ is additive. For the term $x^3$ of~$r$ it gives $x$. For $s=\bigl(x^4(1+x)^4+x\cdot x^2\bigr)/(1+x)^4$ we have
$s^{[0]}=x^2$ and $s^{[1]}=x/(1+x)^2$, then $(s^{[0]})^{[0]}=x$ and $(s^{[0]})^{[1]}=0$. Hence
$$
Q=\frac x{(1+x)^2}+x^2 ,
$$
and
$$
f+f^2=\frac x{1+x}+\frac{x^2}{(1+x)^2}+Q+Q^2+r=\Bigl(\frac{x^2}{1+x}\Bigr)^{3}=:N .
$$
The function $x^2/(1+x)$ is invariant under~$\iota$: its image is $\bigl(x/(1+x)\bigr)^2(1+x)$. So $\iota(N)=N$, and $w=f+\iota(f)\in x\F_2[[x]]$ satisfies
$w+w^2=0$; hence $w=0$, and~\eqref{A:A5d:eq:inv} holds.

\emph{A5c.} $\rho_*=\rho'=1+2x-x^2+2x^3+4(x^2+x^4+x^5+x^6)$. Put $\sigma=x^2+x^3+x^4+x^6$. We have the identity
$$
(1-2x)(1+2x-x^2+2x^3)=(1-2x^2)(1+x^2+2x^4)+4(-x^2+x^3-x^4+x^6),
$$
and the last term is $\equiv4(1-2x^2)\sigma\pmod8$. As $(x^2+x^4+x^5+x^6)+\sigma\equiv x^3+x^5\pmod2$, the relation~\eqref{A:eq:twist} holds with $\rho$ the
polynomial of~A5d. By~\eqref{A:A5d:eq:nu}, $\widetilde\Psi\equiv\Psi\pmod2$ for~$\rho$. As in~A5b, $\widetilde\Psi$ and $\widetilde\Psi'$ give the same $D_i$,
and the law follows from that of~A5d.

\subsubsection{A6, and a lemma for A8 and A12: the law \texorpdfstring{$n-1+[\,n\equiv2\ (3)\,]$}{n-1+[n = 2 mod 3]}}

\begin{Lemma}\label{A:lem:A6graft}
Let $\bar\rho\in\{1,1+x\}$, suppose that the H-fraction of $\bar g$ over $\F_2$ has the exponents $(k_j)_{j\ge0}=(1,0)^*$, let $\Gamma$ be a lift of it to~$\Z$,
and write $g=\Gamma+2\Delta$. Then the law holds for every $n\ge1$ if and only if $H_{3i+1}(g)\equiv2\pmod4$ for every $i\ge0$, and
\begin{equation}\label{A:A6:eq:Di}
H_{3i+1}(g)\equiv2D_i\pmod4,\qquad D_i=[x^{3i}]\bigl(Q_{2i}\,\bar\Delta^{[0]}\bigr)\in\F_2\qquad(i\ge0).
\end{equation}
\end{Lemma}

\begin{proof}
The indices of the H-fraction of~$\bar g$ are $s_{2i}=3i$ and $s_{2i+1}=3i+2$, so $H_m(g)$ is odd if and only if $m\equiv0,2\pmod3$. With $m=n-1$
in~\eqref{A:A6:eq:g}, the law remains to be proved for $n=3i+2$ only. Finally \eqref{A:A6:eq:Di} is Lemma~\ref{A:lem:mod4} with $j=2i$, $s_j=3i$ and $k_j=1$.
\end{proof}

\emph{A6a.} $\rho_*=\rho_a=1-x-2x^2$, with the series $G_a$, $g_a$.

\emph{Step 1: the series $g_a$.} As $1/G_a=1+x+4x^2+\cdots$, we have $1/G_a=1+x-2x^2g_a$. Inserting this in
$1/G_a(x^2)=\rho_a(x)/G_a(x)$ and using $(1+x)\rho_a=1-3x^2-2x^3$, we get, after division by~$2x^2$, the linear equation
\begin{equation}\label{A:A6:eq:ga}
\rho_a(x)\,g_a(x)=x^2g_a(x^2)-2-x .
\end{equation}
\emph{Step 2: the H-fraction modulo~$2$.} By~\eqref{A:A6:eq:ga},
$x^2\bar g_a^2+(1+x)\bar g_a+x=0$, that is, $\bar g=x/(1+x+x^2\bar g)$. For $h=\bar g_a/x$ we have $x^2\bar g_a=x^3h$, so
$$
\bar g_a=\cfrac{x}{1+x+x^3h},\qquad h=\cfrac1{1+x+x^3h} .
$$
This is the H-fraction of $\bar g_a$ over~$\F_2$: all $U_j=1+x$, all $v_j=1$, and $(k_j)_{j\ge0}=(1,0)^*$. By Lemma~\ref{A:lem:A6graft} the law holds for every $n\ge1$ if and only if $D_i=1$ for every $i\ge0$.

\emph{Step 3: the generating function of the $D_i$.} The series $\Gamma$ of~\eqref{A:A6:eq:Gamma}, that is,
$\Gamma=x/(1+x+x^3/(1+x+x^3/\cdots))$, is a lift of the H-fraction of $\bar g_a$ to~$\Z$; it satisfies
$x^2\Gamma^2+(1+x)\Gamma-x=0$.
Write $g_a=\Gamma+2\Delta_a$ and $Z=\bar\Delta_a^{[0]}$.
The denominators satisfy $Q_0=1$, $Q_1=1+x$ and $Q_j=(1+x)Q_{j-1}+x^3Q_{j-2}$. The roots of $X^2+(1+x)X+x^3$ have squares with sum $1+x^2$ and
product $x^6$, so $Q_{2i+4}=(1+x^2)Q_{2i+2}+x^6Q_{2i}$; as $Q_2=1+x^2+x^3$,
$$
\sum_{i\ge0}Q_{2i}(x)\,t^i=\frac{1+x^3t}{1+(1+x^2)t+x^6t^2} .
$$
We put $t=y/x^3$ and obtain from~\eqref{A:A6:eq:Di}, in $\F_2((x))[[y]]$,
\begin{equation}\label{A:A6:eq:diag}
\sum_{i\ge0}D_i\,y^i=[x^0]\,\frac{(1+y)\,x^3Z(x)}{V(x)}=[x^{-1}]\,\frac{(1+y)\,x^2Z(x)}{V(x)},\qquad V(x)=(1+y)^2x^3+y\,(1+x^2) .
\end{equation}

The roots of $V$ are those of the cubic trace, $V'(x)=(1+y)^2x^2$, and Lemma~\ref{A:lem:resgen} gives $\sum_iD_iy^i=\Tr(Z)/(1+y)$. So
the law holds for every $n\ge1$ if and only if $\Tr(Z)=1$.

\emph{Step 4: $\Tr(Z)=1$.} Put
$$
P(w)=w^4+w^2+\lambda w .
$$
This map is additive, and it is injective on $\F_2[[\mu]]$: if $P(w)=0$, then $w=\mu w^2(1+w^2)$, which is impossible for $w\ne0$, because the
right-hand side has a larger order in~$\mu$ than~$w$.

\begin{Lemma}\label{A:lem:A6P}
Let $S\in x\,\F_2[[x]]$ and $\kappa=S+S^2$. Then $w=\Tr(zS)$ belongs to $\F_2[[\mu]]$ and
$$
P(w)=\Tr\bigl(z^2\kappa+z^4\kappa+z^4\kappa^2\bigr) .
$$
\end{Lemma}

\begin{proof}
The first statement is~\eqref{A:A6:eq:int}, since $zS\in\F_2[[x]]$. Let $w_2=\Tr(z^2S)$. From $S^2=S+\kappa$ we get $w^2=\Tr(z^2S^2)=w_2+\Tr(z^2\kappa)$.
By~\eqref{A:A6:eq:z}, $z^4=z^2+\lambda z$, so $w_2^2=\Tr(z^4S)+\Tr(z^4\kappa)=w_2+\lambda w+\Tr(z^4\kappa)$. Hence
\[
w^4=w_2^2+\Tr(z^2\kappa)^2=w^2+\Tr(z^2\kappa)+\lambda w+\Tr(z^4\kappa)+\Tr(z^4\kappa^2). \qedhere
\]
\end{proof}

First we compute $Z=Z_a$. Put $\beta=\bigl(\Gamma(x)^2-\Gamma(x^2)\bigr)/2\in\Z[[x]]$. We insert
$g_a=\Gamma+2\Delta_a$ in~\eqref{A:A6:eq:ga} and replace $\Gamma(x^2)$ by $\Gamma^2-2\beta$, then $x^2\Gamma^2$ by $x-(1+x)\Gamma$. This gives
$$
2(1-x^2)\Gamma+2x^2\beta+2+2\rho_a\Delta_a-2x^2\Delta_a(x^2)=0 ,
$$
and, after division by $2$ and reduction modulo~$2$,
\begin{equation}\label{A:A6:eq:D1}
(1+x)\bar\Delta_a+x^2\bar\Delta_a^2=(1+x^2)\bar\Gamma+x^2\bar\beta+1 .
\end{equation}
To find $\bar\beta$, replace $x$ by $x^2$ in~\eqref{A:A6:eq:Gamma} and $\Gamma(x^2)$ by $\Gamma^2-2\beta$. Modulo~$4$ we get
$x^4\Gamma^4+(1+x^2)\Gamma^2-2(1+x^2)\beta-x^2\equiv0$. As $x^4\Gamma^4=\bigl(x-(1+x)\Gamma\bigr)^2$, this becomes
$$
2(1+x+x^2)\Gamma^2-2x(1+x)\Gamma-2(1+x^2)\beta\equiv0\pmod4 .
$$
We divide by~$2$, multiply by~$x^2$, and use $x^2\bar\Gamma^2=(1+x)\bar\Gamma+x$:
\begin{equation}\label{A:A6:eq:beta}
(1+x^2)\,x^2\bar\beta=(1+x)(1+x+x^2+x^3)\bar\Gamma+x(1+x+x^2)=(1+x)^4\bar\Gamma+x(1+x+x^2) .
\end{equation}
So $\bar\Gamma$ disappears from~\eqref{A:A6:eq:D1}:
\begin{equation}\label{A:A6:eq:D2}
(1+x)\bar\Delta_a+x^2\bar\Delta_a^2=1+\frac{x+x^2+x^3}{1+x^2}=\frac1{(1+x)^2}+x .
\end{equation}
Write $\bar\Delta_a=Z_a^2+xY^2$, and apply the operators $S\mapsto S^{[1]}$ and $S\mapsto S^{[0]}$ to~\eqref{A:A6:eq:D2}. They give $Z_a+Y=1$ and
$Z_a+xY+x\bar\Delta_a=1/(1+x)$. With $Y=Z_a+1$ the latter is $(1+x)(Z_a+x+xZ_a^2)=1/(1+x)$. Hence $u=xZ_a$ satisfies
$$
u+u^2=x^2+\frac{x}{(1+x)^2},\qquad u(0)=0 .
$$
Let $\theta=\sum_{k\ge0}x^{2^k}\in\F_2[[x]]$, so that $\theta+\theta^2=x$. The series $x/(1+x)+x+\theta$ satisfies the same two conditions, which have only
one solution. Therefore
\begin{equation}\label{A:A6:eq:Za}
Z_a=1+\frac1{1+x}+z\,\theta .
\end{equation}

We take the trace. We have $\Tr(1)=1$ and $\Tr(1/(1+x))=1$. Last, let $w=\Tr(z\theta)$. By Lemma~\ref{A:lem:A6P} with $S=\theta$ and $\kappa=x$,
$$
P(w)=\Tr(z+z^3+z^2)=\Tr(z^3)=\Tr(z+\lambda)=\lambda=P(1),
$$
so $w=1$, since $P$ is injective on $\F_2[[\mu]]$. Altogether $\Tr(Z_a)=1+1+1=1$. So the law holds for~$\rho_a$.

\emph{A criterion for A6b, A6c (and A8).} Let $\Gamma_1\in\Z[[x]]$ be the series defined by $\Gamma_1=x/(1+x^2\Gamma_1)$.

\begin{Lemma}\label{A:lem:A6bc}
Let $\rho\in\Z[x]$ with $\rho(0)=1$ and $\bar\rho=1$, and suppose that the series $g$ of~\eqref{A:A6:eq:g} satisfies $g\equiv\Gamma_1\pmod2$. Then
the law of A6 holds for every $n\ge1$ if and only if, for every $m\equiv2\pmod6$,
\begin{equation}\label{A:A6:eq:critbc}
[x^m]\,\frac1G\equiv\begin{cases}4\pmod8&\text{if }m=2,\\0\pmod8&\text{if }m\ge8 .\end{cases}
\end{equation}
\end{Lemma}

\begin{proof}
The series $h=\Gamma_1/x$ satisfies $h=1/(1+x^3h)$, and $\Gamma_1=x/(1+x^3h)$. Modulo~$2$ this is the H-fraction of $\bar g=\bar\Gamma_1$: all $U_j=1$, all $v_j=1$,
$(k_j)_{j\ge0}=(1,0)^*$; and $\Gamma_1$ is a lift of it. So Lemma~\ref{A:lem:A6graft} applies, and the law holds for every $n\ge1$ if and only if
$D_i=1$ for every $i\ge0$.

The denominators satisfy $Q_0=Q_1=1$ and $Q_j=Q_{j-1}+x^3Q_{j-2}$. So $Q_j(x)=q_j(x^3)$, where $q_0=q_1=1$ and $q_j(X)=q_{j-1}(X)+Xq_{j-2}(X)$. By
induction, $q_j(0)=1$, $\deg q_j\le j/2$, and the coefficient of $X^i$ in $q_{2i}$ is~$1$: indeed $\deg q_{2i-1}\le i-1$, so this coefficient is equal to
the coefficient of $X^{i-1}$ in $q_{2i-2}$. Write $g=\Gamma_1+2\sum_k\delta_kx^k$ and $a_i=[x^{3i}]\bar\Delta^{[0]}=\bar\delta_{6i}$. Then~\eqref{A:A6:eq:Di} reads
$$
D_i=\sum_{l=0}^i\bigl([X^l]\,q_{2i}\bigr)\,a_{i-l}=a_i+\sum_{l=1}^i\bigl([X^l]\,q_{2i}\bigr)\,a_{i-l} .
$$
This system is triangular with ones on the diagonal, so the sequence $(D_i)_{i\ge0}$ determines $(a_i)_{i\ge0}$. If $a_0=1$ and $a_i=0$ for $i\ge1$, then
$D_i=[X^i]\,q_{2i}=1$ for every~$i$. Therefore $D_i=1$ for every $i\ge0$ if and only if $a_0=1$ and $a_i=0$ for every $i\ge1$.

Finally, $h$ is a power series in~$x^3$, so only the powers $x^k$ with $k\equiv1\pmod3$ occur in~$\Gamma_1$. Hence $[x^{6i}]\,g=2\delta_{6i}$ and,
by~\eqref{A:A6:eq:g}, $[x^{6i+2}]\,(1/G)=-4\delta_{6i}\equiv4a_i\pmod8$. With $m=6i+2$ this is~\eqref{A:A6:eq:critbc}.
\end{proof}

\emph{A6b.} $\rho_*=\rho=1+2x^3+4(x^2+x^4)$. Let $\rho_b=1+2x^3$, with the series $G_b$, $g_b$.
Since $1/G_b=1+O(x^3)$, we have $1/G_b=1-2x^2g_b$. Inserting this in $1/G_b(x^2)=\rho_b(x)/G_b(x)$ we get, after
division by~$2x^2$, $(1+2x^3)\,g_b(x)=x^2g_b(x^2)+x$. Modulo~$2$, $\bar g_b=x+x^2\bar g_b^2$. This equation has only one solution in $\F_2[[x]]$, and
$\bar\Gamma_1$ is a solution; so
\begin{equation}\label{A:A6:eq:gb}
g_b\equiv\Gamma_1\pmod2 .
\end{equation}
As $\rho\equiv\rho_b(1+4(x^2+x^4))\pmod8$ and $\sum_{k\ge0}(x^{2^{k+1}}+x^{2^{k+2}})\equiv x^2\pmod2$, we get $G\equiv G_b(1+4x^2)$ and
$1/G\equiv1/G_b+4x^2\pmod8$. So $g\equiv g_b\equiv\Gamma_1\pmod2$. The series $1/G_b$ is a power series in~$x^3$; hence for $m\equiv2\pmod6$ the coefficient
$[x^m](1/G)$ is $4$ modulo~$8$ for $m=2$ and $0$ for $m\ge8$. This is~\eqref{A:A6:eq:critbc}.

\emph{A6c.} $\rho_*=\rho=1+2x+2x^2+2x^3+4(x^2+x^5)$. Let $\rho_c=1+2x+2x^2+2x^3$; $\rho_b$, $G_b$, $g_b$ are as before. We have
$(1+2x^2)\rho_c-(1+2x)(1+2x^3)=4x^2+4x^3+4x^5$. Since $\rho_b$, $\rho_c$, $1+2x$ and $1+2x^2$ are congruent to $1$ modulo~$2$, this gives
$$
\rho\equiv\rho_b\;\frac{1+2x}{1+2x^2}\;\bigl(1+4(x^2+x^3+x^5)\bigr)\bigl(1+4(x^2+x^5)\bigr)\equiv\rho_b\;\frac{1+2x}{1+2x^2}\;(1+4x^3)\pmod8 .
$$
We take the product over $x\mapsto x^{2^k}$, $k\ge0$. The second factor telescopes to $1+2x$. With $\Theta=\sum_{k\ge0}x^{3\cdot2^k}$ we get
$G\equiv G_b(1+2x)(1+4\Theta)\pmod8$ and, as $1/(1+2x)\equiv1-2x+4x^2\pmod8$ and $\bar G_b=1$,
$$
\frac1G\equiv\frac{1-2x+4x^2}{G_b}+4\,\Theta\pmod8 .
$$
Modulo~$4$ this is $1/G\equiv1/G_b-2x$; so $g\equiv g_b\equiv\Gamma_1\pmod2$. Let $m\equiv2\pmod6$. The series $1/G_b$ is a power series in~$x^3$, $\Theta$ has only
exponents divisible by~$3$, and $m\equiv2\pmod3$. So $[x^m](1/G)\equiv4\,[x^{m-2}](1/G_b)\pmod8$, which is $4$ for $m=2$ and $0$ for $m\ge8$. This
is~\eqref{A:A6:eq:critbc}.

\subsubsection{A7: the law \texorpdfstring{$n-1-[\,n\equiv2\ (3)\,]$}{n-1-[n = 2 mod 3]}}

Here $\bar\rho=1+x^2$, and we use~\eqref{A:eq:twografts}, \eqref{A:eq:HLgen} and the cubic trace. Let $\Gamma=\Gamma(x)$ be the series of~\eqref{A:A6:eq:Gamma}. The
hypothesis will be
\begin{equation}\label{A:A7:eq:hyp}
\widetilde\Psi(x)\equiv\Gamma(x^2)\pmod2 .
\end{equation}

\begin{Lemma}[criterion]\label{A:lem:A7crit}
Suppose that~\eqref{A:A7:eq:hyp} holds, write $\widetilde\Psi=\Gamma(x^2)+2\Delta$ with $\Delta\in R[[x]]$, and put $Z=\bar\Delta^{[0]}$. Then the law~\eqref{A:A51:eq:law} holds for every $n\ge1$ if and only if $\Tr(Z)=1+y$.
\end{Lemma}

\begin{proof}
Modulo~$4$ we may replace $\widetilde\Psi$ by a series of $\Z[[x]]$. By~\eqref{A:A6:eq:Gamma}, $\Gamma(x^2)=x^2/\bigl(1+x^2+x^4\Gamma(x^2)\bigr)$. Iterating, we get
$$
\Gamma(x^2)=\cfrac{x^2}{1+x^2+\cfrac{x^6}{1+x^2+\cfrac{x^6}{1+x^2+\cdots}}} .
$$
Modulo~$2$ this is the H-fraction of~$\widetilde\Psi$: all $v_j=1$, all $U_j=1+x^2$, all $k_j=2$, since $k_{j-1}+k_j+2=6$, and $s_j=3j$; over~$\Z$ it is a lift of it. Hence
$H_m(\widetilde\Psi)$ is a $2$-adic unit if and only if $m\equiv0\pmod3$. With $m=n-2$ in~\eqref{A:eq:HLgen}, and $H_1(G)=1$, this gives the law for $n=1$ and for the $n$ with $H_{n-2}(\widetilde\Psi)$ a unit. By Lemma~\ref{A:lem:mod4},
$$
H_{3i+1}(\widetilde\Psi)\equiv H_{3i+2}(\widetilde\Psi)\equiv2D_i\pmod4,\qquad D_i=[x^{3i}]\bigl(Q_iZ\bigr)\in\F_2\qquad(i\ge0),
$$
so the law holds for every $n\ge1$ if and only if $D_i=1$ for every $i\ge0$. The denominators satisfy $Q_0=1$, $Q_1=1+x^2$ and $Q_j=(1+x^2)Q_{j-1}+x^6Q_{j-2}$, so
$\sum_iQ_it^i=1/\bigl(1+(1+x^2)t+x^6t^2\bigr)$. We put $t=y/x^3$ and obtain, in $\F_2((x))[[y]]$,
$$
\sum_{i\ge0}D_i\,y^i=[x^0]\,\frac{x^3Z(x)}{V(x)}=[x^{-1}]\,\frac{x^2Z(x)}{V(x)}=\frac{\Tr(Z)}{(1+y)^2},
$$
by Lemma~\ref{A:lem:resgen}, since $V'(x)=(1+y)^2x^2$. All the $D_i$ are equal to~$1$ if and only if this is $1/(1+y)$.
\end{proof}

\begin{Lemma}[the effect of $4\tau$]\label{A:lem:A7tau}
Let $\rho_*$ satisfy~\eqref{A:A7:eq:hyp} and let $\rho=\rho_*+4\tau$. Then $\rho$ satisfies~\eqref{A:A7:eq:hyp}, and
$$
Z=Z_*+(z+z^2)A+\lambda_2z,\qquad A\in x\,\F_2[[x]],\quad A+A^2=\frac{N_\tau}{(1+x)^2},\quad N_\tau=(1+x)\,\bar\tau^{[0]}+x\bigl(\bar\tau^{[1]}\bigr)^2 ,
$$
with $\lambda_2\in\F_2$.
\end{Lemma}

\begin{proof}
By Lemma~\ref{A:lem:tau2}(a), $\rho$ satisfies~\eqref{A:A7:eq:hyp}, and $Z=Z_*+\nu^{[0]}$. Put $A=\lambda^{[0]}$, so that $A(0)=0$. The coefficient of $x^k$ in
$\nu^{[0]}$ is $\lambda_{2k+4}+\lambda_{2k+2}$; hence
$$
\nu^{[0]}=\frac{A+\lambda_2x}{x^2}+\frac Ax=(z+z^2)A+\lambda_2z .
$$
The operator $S\mapsto S^{[0]}$ applied to $\lambda=\lambda^2+r$ gives $A=\lambda+r^{[0]}$. So $A+A^2=r+r^{[0]}+(r^{[0]})^2=r^{[0]}+x(r^{[1]})^2$. Since
$r=\bar\tau/(1+x)^2$, we have $r^{[0]}=\bar\tau^{[0]}/(1+x)$ and $r^{[1]}=\bar\tau^{[1]}/(1+x)$.
\end{proof}

By Lemma~\ref{A:lem:A7P} and~\eqref{A:A7:eq:int}, since $\Tr(z)=0$, in this situation
\begin{equation}\label{A:A7:eq:eff}
\Tr(Z)=\Tr(Z_*)+v,\qquad v\in\F_2[[\mu]],\qquad\Pi(v)=\sum_{j\ge1}n_jL_j,\qquad N_\tau=\sum_{j\ge1}n_jx^j .
\end{equation}

\begin{Lemma}[comparison]\label{A:lem:A7twist}
Let $\rho,\rho'$ with $\bar\rho=\bar\rho'=1+x^2$ satisfy~\eqref{A:eq:twist}, and suppose that~\eqref{A:A7:eq:hyp} holds for~$\rho$. Then it holds for~$\rho'$, and
$Z'=Z$ if $u\equiv2\pmod4$, $Z'=Z+1$ if $u\equiv0\pmod4$.
\end{Lemma}

\begin{proof}
By~\eqref{A:eq:twistPsi}, \eqref{A:A7:eq:hyp} holds for~$\rho'$, and $\bar\Delta'=\bar\Delta+x\bar\Gamma(x^2)+c$, where $c\in\F_2$ is the reduction of $(u+2)/2$. The
series $x\bar\Gamma(x^2)$ has only odd powers of~$x$, so $Z'=Z+c$.
\end{proof}

\emph{A7b.} $\rho_*=1-x^2+2x^4+4x^2$. Let $\rho_0=1-x^2+2x^4$, and let $G_0$ and $Z_0$ be its series $G$ and~$Z$.
As $G_0$ is a series in~$x^2$ which begins with $1-x^2$, we have $c_1=0$, $p=-1$ and $u=0$
in~\eqref{A:eq:twografts}, and $\widetilde\Psi=q(x^2)$ for a series $q\in\Z[[x]]$:
\begin{equation}\label{A:A7b:eq:G0}
\frac1{G_0}=1+\frac{x^2}{T_0},\qquad T_0=1-2x^2q(x^2).
\end{equation}

\emph{Step 1: the equation of~$q$.} We insert~\eqref{A:A7b:eq:G0} in $1/G_0(x^2)=\rho_0(x)/G_0(x)$ and multiply by $T_0(x)T_0(x^2)$:
$$
(1-\rho_0)\,T_0(x)T_0(x^2)+x^4\,T_0(x)-x^2\rho_0\,T_0(x^2)=0 .
$$
We expand, divide by $-2x^4$ and write $x$ for~$x^2$. The result is
\begin{equation}\label{A:A7b:eq:q}
(1-x)\,q(x)=-x+(x^2+2x^3)\,q(x^2)+(2x^2-4x^3)\,q(x)\,q(x^2) .
\end{equation}
Modulo~$2$ it gives $x^2\bar q^2+(1+x)\bar q+x=0$. This equation has only one solution in $\F_2[[x]]$, since the difference of two solutions is $0$ or
$(1+x)/x^2$. So $\bar q=\bar\Gamma$ by~\eqref{A:A6:eq:Gamma}, and $\rho_0$ satisfies~\eqref{A:A7:eq:hyp}. We write $q=\Gamma+2\delta$. Then $\Delta=\delta(x^2)$, and $Z_0=\bar\delta$.

\emph{Step 2: the equation of~$Z_0$.} Let $\beta=\bigl(\Gamma(x)^2-\Gamma(x^2)\bigr)/2\in\Z[[x]]$,  We insert $q=\Gamma+2\delta$ and
$\Gamma(x^2)=\Gamma^2-2\beta$ in~\eqref{A:A7b:eq:q}. Modulo~$4$,
$$
(1-x)(\Gamma+2\delta)\equiv-x+x^2(\Gamma^2-2\beta+2\delta^2)+2x^3\Gamma^2+2x^2\Gamma^3 .
$$
By~\eqref{A:A6:eq:Gamma}, $(1-x)\Gamma+x-x^2\Gamma^2=2\Gamma$. After division by~$2$ we get
$$
(1+x)Z_0+x^2Z_0^2=\bar\Gamma+x^2\bar\beta+x^3\bar\Gamma^2+x^2\bar\Gamma^3=(1+x^2)\bar\Gamma+(1+x)\bar\Gamma^2+x^2+x^2\bar\beta,
$$
where we have used $x^3\bar\Gamma^2=x^2+(x+x^2)\bar\Gamma$ and $x^2\bar\Gamma^3=x\bar\Gamma+(1+x)\bar\Gamma^2$. By~\eqref{A:A6:eq:beta},
$x^2\bar\beta=(1+x)^2\,\bar\Gamma+x(1+x+x^2)/(1+x)^2$. The terms in $\bar\Gamma$ of degree~$1$ cancel, and $x^2+x(1+x+x^2)/(1+x)^2=x+x^4/(1+x)^2$. Hence
\begin{equation}\label{A:A7b:eq:Z0}
(1+x)\,Z_0+x^2Z_0^2=(1+x)\,\bar\Gamma^2+x+\frac{x^4}{(1+x)^2} .
\end{equation}

\emph{Step 3: the trace of~$Z_0$.} We multiply~\eqref{A:A7b:eq:Z0} by $x^2/(1+x)^2$. With $S=x^2Z_0/(1+x)$, $S'=S+x^3/(1+x)^2$ and the series $h$ of~\eqref{A:A7:eq:h} we get
$$
S+S^2=\frac{1+x}{x^2}\,h^2+\frac{x^3}{(1+x)^2}+\frac{x^6}{(1+x)^4},\qquad\text{that is,}\qquad
S'+S'^2=\frac{1+x}{x^2}\,h^2=(z+z^2)\,h^2 .
$$
Now $Z_0=(z+z^2)S$. At the $x_i$, $S=S'+\mu$, and $\Tr(z+z^2)=0$; so $\Tr(Z_0)=\Tr((z+z^2)S')$. We apply Lemma~\ref{A:lem:A7P}(a) to~$S'$, with
$\kappa=(z+z^2)h^2$. By~\eqref{A:A7:eq:e}, and since $\Tr\bigl((z+z^2)^2\bigr)=0$,
$$
\Pi(\Tr(Z_0))=e^2\,\Tr\bigl((z+z^2)^2\bigr)+e^4\,\Tr\bigl(z^2(z+z^2)^2\bigr)=e^4\,\Tr(z^2+z^3)^2=\lambda^2e^4 .
$$
On the other hand, $\mu(1+y)^2=y$ gives $\Pi(1+y)=1+y+y+y^2=(1+y)^2=\lambda^2e^2$. As $e^2+e^4=\mu^2$, we have proved
\begin{equation}\label{A:A7b:eq:one}
\Pi(1+y)+\Pi(\Tr(Z_0))=1 .
\end{equation}
By Step~4 of~A6a, Equation~\eqref{A:A6:eq:beta}, which is used here, holds for the series $\Gamma$ of~\eqref{A:A6:eq:Gamma}.

\emph{Step 4: conclusion.} Take $\tau=x^2$. Then $N_\tau=(1+x)x=x+x^2$, and in~\eqref{A:A7:eq:eff} $\Pi(v)=L_1+L_2=1$. So
$\Pi(\Tr(Z))=\Pi(\Tr(Z_0))+1=\Pi(1+y)$ by~\eqref{A:A7b:eq:one}. Both $\Tr(Z)$ and $1+y$ are in $\F_2[[\mu]]$, where $\Pi$ is injective; so $\Tr(Z)=1+y$,
and Lemma~\ref{A:lem:A7crit} gives the law.

\emph{A7a.} $\rho_*=\rho'=1+2x+x^2+2x^3$. We have the identity
$$
(1-2x)(1+2x+x^2+2x^3)=(1-2x^2)(1-x^2+2x^4)+4x^6-8x^4 .
$$
So~\eqref{A:eq:twist} holds with $\rho=1-x^2+2x^4+4x^6$. Here $N_\tau=(1+x)x^3=x^3+x^4$, and in~\eqref{A:A7:eq:eff} $\Pi(v)=L_3+L_4=\mu+\mu^2=1+\Pi(1)$. By
Lemma~\ref{A:lem:tau2}(a), $u\equiv0\pmod4$. So by~\eqref{A:A7b:eq:one} $\Pi(\Tr(Z))=\Pi(\Tr(Z_0))+1+\Pi(1)=\Pi(y)$, that is, $\Tr(Z)=y$. By
Lemma~\ref{A:lem:A7twist}, $Z'=Z+1$, so $\Tr(Z')=1+y$, and Lemma~\ref{A:lem:A7crit} gives the law.

\emph{A7c.} $\rho_*=1+x^2+2x^3+4x^6$. Let $\rho_c=1+x^2+2x^3$; in Steps 1 to~4 a star marks what belongs to~$\rho_c$.

\emph{Step 1: the two grafts.} Here $c_1=0$. Inserting $1/G_*=1-x^2f_{1*}$ in $1/G_*(x^2)=\rho_c(x)/G_*(x)$ we get $\rho_c(x)f_{1*}(x)=1+2x+x^2f_{1*}(x^2)$. So $f_{1*}=1+2x+\cdots$, $p_*=1$,
and $T_*:=1/f_{1*}\in\Z[[x]]$ is
\begin{equation}\label{A:A7c:eq:T}
T_*=1-2x-2x^2\Phi,\qquad\Phi=\widetilde\Psi_*\in\Z[[x]],\qquad u_*=-2 .
\end{equation}
The equation for $f_{1*}$ becomes $T_*(x)\bigl((1+2x)T_*(x^2)+x^2\bigr)=\rho_c(x)T_*(x^2)$. We insert~\eqref{A:A7c:eq:T}. Since $(1-2x)(1+2x)-\rho_c=-5x^2-2x^3$, a division by $x^2$, and
then by~$2$, gives the exact equation
\begin{equation}\label{A:A7c:eq:Phi}
\Phi(x)\,\bigl((1+2x)T_*(x^2)+x^2\bigr)=-2-2x+(5+2x)\bigl(x^2+x^4\Phi(x^2)\bigr).
\end{equation}
Modulo~$2$ it is $x^4\bar\Phi^2+(1+x^2)\bar\Phi+x^2=0$, the equation of $\bar\Gamma(x^2)$. It has only one solution in $\F_2[[x]]$, so $\rho_c$ satisfies~\eqref{A:A7:eq:hyp}.

\emph{Step 2: the equation of~$\bar\Delta_*$.} We write $\Gamma_2=\Gamma(x^2)$ and $\beta_2=\beta(x^2)=\bigl(\Gamma_2^2-\Gamma_2(x^2)\bigr)/2$. By~\eqref{A:A7c:eq:T}, the second factor on the left
of~\eqref{A:A7c:eq:Phi} is $\equiv1+2x-x^2+2x^4\Phi(x^2)\pmod4$. We insert $\Phi=\Gamma_2+2\Delta_*$ in~\eqref{A:A7c:eq:Phi}, taken modulo~$4$, and replace $\Gamma_2(x^2)$ by $\Gamma_2^2-2\beta_2$, then
$x^4\Gamma_2^2$ by $x^2-(1+x^2)\Gamma_2$ and $x^4\Gamma_2^3$ by $x^2\Gamma_2-(1+x^2)\Gamma_2^2$. This gives
\begin{multline*}
(1+2x-x^2)\Gamma_2+2x^2\Gamma_2-2(1+x^2)\Gamma_2^2+2(1+x^2)\Delta_*\\
\equiv2+2x+(1+2x)\bigl(2x^2-(1+x^2)\Gamma_2\bigr)-2x^4\beta_2+2x^4\Delta_*(x^2)\pmod4 .
\end{multline*}
The terms in $\Gamma_2$, brought to the left, have the sum $(2+4x+2x^2+2x^3)\Gamma_2$. After division by~$2$ and reduction modulo~$2$,
\begin{equation}\label{A:A7c:eq:D1}
(1+x^2)\bar\Delta_*+x^4\bar\Delta_*^2=(1+x^2+x^3)\bar\Gamma_2+(1+x^2)\bar\Gamma_2^2+1+x+x^2+x^4\bar\beta_2 .
\end{equation}
By~\eqref{A:A6:eq:beta} with $x^2$ in place of~$x$, $x^4\bar\beta_2=(1+x^4)\bar\Gamma_2+(x^2+x^4+x^6)/(1+x)^4$. So
\begin{equation}\label{A:A7c:eq:D2}
(1+x^2)\bar\Delta_*+x^4\bar\Delta_*^2=(x^2+x^3+x^4)\bar\Gamma_2+(1+x^2)\bar\Gamma_2^2+1+x+x^2+\frac{x^2+x^4+x^6}{(1+x)^4} .
\end{equation}

\emph{Step 3: the equation of~$Z_*$.} We have $\bar\Gamma_2=\bar\Gamma^2$. Write $\bar\Delta_*=Z_*^2+xY^2$, and apply the operators $S\mapsto S^{[1]}$ and $S\mapsto S^{[0]}$ to~\eqref{A:A7c:eq:D2}. They give
$(1+x)Y=1+x\bar\Gamma$ and
$$
(1+x)Z_*+x^2Z_*^2+x^3Y^2=x(1+x)\bar\Gamma+(1+x)\bar\Gamma^2+1+x+\frac{x+x^2+x^3}{(1+x)^2} .
$$
Put $X=x^2Z_*/(1+x)$, a series with $X(0)=0$. We multiply the last equation by $x^2/(1+x)^2$, insert $Y^2=(1+x^2\bar\Gamma^2)/(1+x)^2$, and
replace $x^2\bar\Gamma^2$ by $(1+x)\bar\Gamma+x$. The coefficient of $\bar\Gamma$ on the right is
$$
\frac{x^3}{1+x}+1+\frac{x^5}{(1+x)^3}=\frac{1+x+x^2}{(1+x)^3},
$$
the terms without $\bar\Gamma$ which come from $(1+x)\bar\Gamma^2$ and $1+x$ are $x/(1+x)+x^2/(1+x)=x$, and the others are
$(x^3+x^4+x^5)/(1+x)^4+x^5/(1+x)^4+x^6/(1+x)^4$. Hence
\begin{equation}\label{A:A7c:eq:X}
X+X^2=\frac{1+x+x^2}{(1+x)^3}\,\bar\Gamma+x+\frac{x^3+x^4+x^6}{(1+x)^4} .
\end{equation}

\emph{Step 4: its solution.} Let
\begin{equation}\label{A:A7c:eq:UB}
U=\frac{h}{x(1+x)}=\frac{x\bar\Gamma}{(1+x)^2},\qquad B\in x\,\F_2[[x]]\ \text{ with }\ B+B^2=\frac{x^3}{1+x}=\frac{x^3+x^4}{(1+x)^2} .
\end{equation}
By~\eqref{A:A6:eq:Gamma},
$$
U+U^2=\frac{x\bar\Gamma}{(1+x)^2}+\frac{(1+x)\bar\Gamma+x}{(1+x)^4}=\frac{1+x+x^2}{(1+x)^3}\,\bar\Gamma+\frac x{(1+x)^4} .
$$
The difference of the right-hand sides of~\eqref{A:A7c:eq:X} and of this equation is
$$
x+\frac{x+x^3+x^4+x^6}{(1+x)^4}=x+\frac{x(1+x)^3(1+x+x^2)}{(1+x)^4}=\frac{x^3}{1+x} .
$$
So $X$ and $U+B$ have the same value of $S+S^2$, and both vanish at $x=0$. Hence $X=U+B$, that is,
\begin{equation}\label{A:A7c:eq:Zstar}
Z_*=\frac{1+x}{x^2}\,(U+B)=\frac h{x^3}+(z+z^2)B .
\end{equation}

\emph{Step 5: conclusion.} Take $\tau=x^6$. Then $N_\tau=x^3+x^4$, and $N_\tau/(1+x)^2=x^3/(1+x)$; so the series $A$ of Lemma~\ref{A:lem:A7tau} is~$B$. Hence
$Z=Z_*+(z+z^2)B+\lambda_2z=h/x^3+\lambda_2z$, and $\Tr(Z)=1+y$ by~\eqref{A:A7:eq:e}. Lemma~\ref{A:lem:A7crit} gives the law.

\emph{A7d.} $\rho_*=\rho'=1+2x-x^2+2x^4+4(x^2+x^4+x^6)$. We have the identity
$$
(1-2x)(1+2x-x^2+2x^4)=(1-2x^2)(1+x^2+2x^3)-4x^2+4x^4 .
$$
So~\eqref{A:eq:twist} holds with $\rho=1+x^2+2x^3+4x^6$, the polynomial of~A7c. By Lemma~\ref{A:lem:tau2}(a) and Step~1 of~A7c, $u\equiv-2\pmod4$. By
Lemma~\ref{A:lem:A7twist}, $Z'=Z$, and Lemma~\ref{A:lem:A7crit} gives the law.

\subsubsection{A7e: the same law with another H-fraction}\label{A:A7e:sec}

The class $\rho\equiv1+2x+x^2+2x^6\pmod4$ has the law of A7a--A7d, but the H-fraction of $\bar\Phi$ is another one, so the criterion is different.

\begin{Proposition}\label{A:A7e:th}
Let $\rho=1+2x+x^2+2x^6+4\tau$ with $\tau\in x\Z[x]$.
\begin{enumerate}
\item[(i)] The law
\begin{equation}\label{A:A7e:eq:law}
\nu_2\bigl(H_n(G)\bigr)=n-1-[\,n\equiv2\pmod3\,]\qquad(n\ge1)
\end{equation}
holds for $\bar\tau=\bar\tau^*:=x^3+x^4$, in particular for $\rho_*=1+2x+x^2+4x^3+4x^4+2x^6$.
\item[(ii)] It holds for $1+2x-3x^2+2x^6$, $1-2x-3x^2+2x^6$, $1+2x-3x^2-2x^6$ and $1-2x-3x^2-2x^6$.
\item[(iii)] The hypotheses of Theorem~\ref{A:th:A51}\textup{(iii)} hold. So the law holds if and only if $\sum_i(\bar\tau_i+\bar\tau^*_i)\,M_{c,i}=0$ for $c=0,1$. Up to a factor which does not depend on~$i$, the
$M_{c,i}$ are the following elements of $\F_2[\mu,\mu^{-1}]$, $\mu=y/(1+y)^2$. Define $t_m$, $m\in\Z$, by
\begin{equation}\label{A:A7e:eq:tm}
t_0=t_1=t_2=1,\qquad t_{m+3}=t_{m+2}+\mu^{-1}t_m .
\end{equation}
Then
\begin{equation}\label{A:A7e:eq:M}
\begin{aligned}
M_{0,i}&=b+\mu b^2+\mu b^4+\mu^3(t_{8-i}+t_{10-i})+\mu^5(t_{12-2i}+t_{16-2i}),&&b=b_{0,i},\\
M_{1,i}&=b+\mu b^2+\mu^2b^4+\mu^3(t_{8-i}+t_{10-i})+\mu^4(t_{10-i}+t_{14-i})+\mu^6(t_{16-2i}+t_{20-2i}),&&b=b_{1,i},
\end{aligned}
\end{equation}
where, with $j=\lfloor i/2\rfloor$ and $l=\lfloor i/4\rfloor$,
\begin{equation}\label{A:A7e:eq:b}
\begin{aligned}
b_{0,i}&=\begin{cases}t_{-j}&\text{if $i$ is odd},\\t_{1-j}+[\,4\mid i\,]\,(t_{1-l}+t_{-l})&\text{if $i$ is even},\end{cases}\\
b_{1,i}&=t_{2-j}+[\,i\equiv2\ (4),\ i\ge6\,]\,(t_{2-l}+t_{1-l}).
\end{aligned}
\end{equation}
\end{enumerate}
\end{Proposition}

For $i\le7$ the only relations between the pairs $(M_{0,i},M_{1,i})$ are $M_{c,1}=M_{c,6}=0$ and $M_{c,2}+M_{c,3}+M_{c,4}=0$. So for $\deg\rho\le7$ the law holds if and only if
$c_1\equiv c_6\equiv2\pmod4$, $c_5\equiv c_7\equiv0\pmod8$ and $(c_2,c_3,c_4)\equiv(5,0,0)$ or $(1,4,4)\pmod8$.

The proof does not use a computer. Its symbols $H$, $h$, $r$, $\Gamma$, $V$ and the roots $x_i$ have a new meaning.

\medskip
\emph{The series $H$.} Let $r=x^3/(1+x)\in\Z[[x]]$, and let $H\in x^3\Z[[x]]$ be the solution with $H(0)=0$ of
\begin{equation}\label{A:A7e:eq:H}
H-H^2=r=\frac{x^3}{1+x}.
\end{equation}
We write $h=\bar H$, and $r$ also for $\bar r$. Thus $h+h^2=r$, $h=\sum_{k\ge0}r^{2^k}$, and
\begin{equation}\label{A:A7e:eq:h}
h^2=h^4+r^2 .
\end{equation}

\begin{Lemma}\label{A:A7e:lem:beta}
Let $b=\bigl(H(x)^2-H(x^2)\bigr)/2\in\Z[[x]]$. Then
$$
\bar b=r\,h+\frac{x^6(1+x+x^2)}{(1+x)^4}.
$$
\end{Lemma}

\begin{proof}
Insert $H(x^2)=H^2-2b$ in $H(x^2)-H(x^2)^2=r(x^2)$: modulo~$4$, $H^2-2b-H^4\equiv r(x^2)$. By~\eqref{A:A7e:eq:H}, $H^4=(H-r)^2=H^2-2rH+r^2$. So
$2b\equiv2rH-r^2-r(x^2)\pmod4$. Finally
$$
r^2+r(x^2)=\frac{x^6}{(1+x)^2}+\frac{x^6}{1+x^2}=\frac{2x^6(1+x+x^2)}{(1+x)^2(1+x^2)} .
$$
\end{proof}

\emph{The series $\Gamma$.} Let $\Gamma=(1+x^2)H(x^2)/x^4\in x^2\Z[[x]]$. Equation~\eqref{A:A7e:eq:H} at $x^2$, multiplied by $(1+x^2)^2/x^4$, is
$(1+x^2)\Gamma-x^4\Gamma^2=x^2(1+x^2)$, that is $\Gamma=x^2(1+x^2)/(1+x^2-x^4\Gamma)$. Hence
\begin{equation}\label{A:A7e:eq:Gamma}
\Gamma=\cfrac{x^2}{1-\cfrac{x^6}{1+x^2-x^4\Gamma}} ,\qquad\bar\Gamma=\frac{(1+x)^2h^2}{x^4} .
\end{equation}
Iterating, we see that $\Gamma$ is an H-fraction, and a lift to $\Z$ of its reduction modulo~$2$. All the exponents are $k_j=2$ (as $k_{j-1}+k_j+2=6$), so $s_j=3j$; the partial denominators are
$U_1=1$, $U_2=1+x^2$, with period~$2$. Over $\F_2$ the denominators are given by $Q_{-1}=0$, $Q_0=1$ and
$$
Q_{2i+1}=Q_{2i}+x^6Q_{2i-1},\qquad Q_{2i+2}=(1+x^2)Q_{2i+1}+x^6Q_{2i}\qquad(i\ge0).
$$
For the generating functions $\mathcal A=\sum_iQ_{2i}t^i$ and $\mathcal B=\sum_iQ_{2i+1}t^i$ this gives $\mathcal A=(1+x^6t)\mathcal B$ and $(1+x^6t)\mathcal A=1+(1+x^2)t\mathcal B$, hence
\begin{equation}\label{A:A7e:eq:Q}
\mathcal B=\frac1{1+(1+x^2)t+x^{12}t^2},\qquad\mathcal A=\frac{1+x^6t}{1+(1+x^2)t+x^{12}t^2} .
\end{equation}

\emph{The trace.} Let $V=(1+y)^2x^3+y(1+x)$ and $\mu=y/(1+y)^2$. The roots of $V$ are those of
\begin{equation}\label{A:A7e:eq:roots}
x^3=\mu(1+x),\qquad\text{or, with $z=1/x$, of}\qquad z^3+z^2=1/\mu .
\end{equation}
The derivative of $z^3+z^2+1/\mu$ is $z^2$, and $0$ is not a root; so there are three distinct roots $x_1,x_2,x_3$. By~\eqref{A:A7e:eq:roots} their valuation is~$1/3$. For a series $S$ which converges at the
$x_i$ let $\Tr(S)=S(x_1)+S(x_2)+S(x_3)$. We read from~\eqref{A:A7e:eq:roots}
\begin{equation}\label{A:A7e:eq:tr}
\Tr(1)=\Tr(z)=\Tr(z^2)=1,\qquad\Tr(x)=0,\qquad\Tr(z^2+z^3)=\frac1\mu .
\end{equation}
At the $x_i$ we have $r=x^3/(1+x)=\mu$. So $h=\sum_kr^{2^k}$ takes the same value at the three roots, the solution $e$ of positive valuation of $e+e^2=\mu$:
\begin{equation}\label{A:A7e:eq:e}
h(x_1)=h(x_2)=h(x_3)=e=\frac y{1+y},\qquad\frac e\mu=1+y .
\end{equation}

\begin{Lemma}[criterion]\label{A:A7e:lem:crit}
Let $\bar\rho=1+x^2$, and let $\Phi\in R[[x]]$ be the series of the two grafts of~$G$, so that $H_n(G)=u_n2^{n-2}H_{n-2}(\Phi)$ for $n\ge2$, with $u_n\in R^\times$
\textup{(Lemma~\ref{A:A51:lem:graft2})}. Suppose that $\Phi\equiv\Gamma\pmod2$, write $\Phi=\Gamma+2\Delta$, and put
$Z=\bar\Delta^{[0]}$, $Z_0=Z^{[0]}$, $Z_1=Z^{[1]}$. Then the law~\eqref{A:A7e:eq:law} holds if and only if
$$
\Tr\bigl((1+x)Z_0\bigr)=1\qquad\text{and}\qquad\Tr\bigl((1+z)Z_1\bigr)=1+y .
$$
\end{Lemma}

\begin{proof}
Modulo~$4$ we may replace $\Phi$ by a series of $\Z[[x]]$. By Lemma~\ref{A:lem:mod4}, $H_m(\Phi)$ is odd if and only if $3\mid m$, and
$H_{3j+1}(\Phi)\equiv H_{3j+2}(\Phi)\equiv2D_j\pmod4$ with $D_j=[x^{3j}](Q_jZ)$. With $m=n-2$ and $H_1(G)=1$, the law holds if and only if $D_j=1$ for every $j\ge0$.

In~\eqref{A:A7e:eq:Q} we put $t=y/x^6$. Then $1+(1+x^2)t+x^{12}t^2=V(x^2)/x^6$ and $1+x^6t=1+y$. As $V(x^2)$ is even in~$x$, in $\F_2((x))[[y]]$
\begin{align*}
\sum_iD_{2i}\,y^i&=[x^0]\,\frac{(1+y)\,x^6Z}{V(x^2)}=(1+y)\,[x^0]\,\frac{x^3Z_0}{V}=(1+y)\,[x^{-1}]\,\frac{x^2Z_0}V,\\
\sum_iD_{2i+1}\,y^i&=[x^3]\,\frac{x^6Z}{V(x^2)}=[x^1]\,\frac{x^3Z_1}V=[x^{-1}]\,\frac{x\,Z_1}V .
\end{align*}
At the roots, by~\eqref{A:A7e:eq:roots}, $V'=(1+y)^2(x^2+\mu)=(1+y)^2\bigl(x^2+\frac{x^3}{1+x}\bigr)=(1+y)^2\frac{x^2}{1+x}$. So Lemma~\ref{A:lem:resgen} gives
$$
\sum_iD_{2i}\,y^i=\frac{\Tr((1+x)Z_0)}{1+y},\qquad\sum_iD_{2i+1}\,y^i=\frac{\Tr((1+z)Z_1)}{(1+y)^2} .
$$
All the $D_j$ are equal to~$1$ if and only if both series are $1/(1+y)$.
\end{proof}

\emph{Proof of~\textup{(i)}.}
By Theorem~\ref{A:th:A51}(ii) the law depends only on $\tau$ modulo~$2$, so we may take $\rho=\rho_*$. We write
$$
\rho_*=1+x^2+2a,\qquad a=x+2x^3+2x^4+x^6,\qquad\frac1G=1+x^2+2E .
$$
Here $E\in\Z[[x]]$, since $\bar G=(1+x^2)\bar G^2$ gives $1/\bar G=1+x^2$, and $E(0)=0$.

\medskip
\emph{Step 1: the series $E$ modulo~$4$.} We prove that
\begin{equation}\label{A:A7e:eq:E}
E\equiv x+x^4\Gamma+2M\pmod4,\qquad\bar M=(1+x+x^2)\,h^4+x+x^3+x^4 .
\end{equation}
The equation $1/G(x^2)=\rho_*(x)/G(x)$ is, exactly,
\begin{equation}\label{A:A7e:eq:Eeq}
E(x^2)=x^2+(1+x^2)a+(1+x^2)E+2aE .
\end{equation}

\emph{Modulo~$2$.} $\bar E^2+(1+x^2)\bar E=x^2+(1+x^2)(x+x^6)$. An equation $S^2+(1+x^2)S=C$ has at most one solution $S\in\F_2[[x]]$ with $S(0)=0$, since the difference of two solutions is $0$
or $1+x^2$. The series $x+(1+x^2)h^2$ is a solution, because, by~\eqref{A:A7e:eq:h},
$$
x^2+(1+x^2)^2h^4+(1+x^2)x+(1+x^2)^2h^2=x^2+(1+x^2)x+(1+x^2)^2r^2,\qquad(1+x^2)^2r^2=(1+x^2)x^6 .
$$
So $\bar E=x+(1+x^2)h^2$. Put $K=H(x^2)$ and $L=x+(1+x^2)K=x+x^4\Gamma$. Then $\bar E=\bar L$, and $E=L+2M$ with $M\in\Z[[x]]$, $M(0)=0$.

\emph{Modulo~$4$.} We insert $E=L+2M$ in~\eqref{A:A7e:eq:Eeq}. This gives $\bar M^2+(1+x^2)\bar M=\bar S$ with
$$
2S=x^2+(1+x^2)a+(1+x^2)L+2aL-L(x^2),\qquad L(x^2)=x^2+(1+x^4)H(x^4).
$$
By the definition of~$b$ and~\eqref{A:A7e:eq:H}, $H(x^4)=K^2-2b(x^2)=K-\frac{x^6}{1+x^2}-2b(x^2)$. The terms with $K$ in $(1+x^2)L-L(x^2)$ are $(1+x^2)^2K-(1+x^4)K=2x^2K$, and
$$
x^6(1+x^2)+(1+x^4)\frac{x^6}{1+x^2}=\frac{2x^6(1+x^2+x^4)}{1+x^2} .
$$
Hence
$$
S=x(1+x^2)+(1+x^2)(x^3+x^4)+\frac{x^6(1+x^2+x^4)}{1+x^2}+x^2K+aL+(1+x^4)\,b(x^2) .
$$
Now we reduce modulo~$2$. We have $\bar K=h^2$, $\bar a\bar L=(x+x^6)\bigl(x+(1+x^2)h^2\bigr)$ and, by Lemma~\ref{A:A7e:lem:beta},
$$
(1+x)^4\,\bar b(x^2)=(1+x)^4\,\bar b^2=(1+x)^2x^6h^2+(1+x^2+x^4)\,r^4 .
$$
The coefficient of $h^2$ in $\bar S$ is $x^2+(x+x^6)(1+x^2)+(1+x^2)x^6=x+x^2+x^3$. We replace $h^2$ by $h^4+r^2$; as
$$
(x+x^2+x^3)\,r^2+\frac{x^6(1+x^2+x^4)}{1+x^2}=\frac{x^6(1+x+x^3+x^4)}{(1+x)^2}=x^6(1+x+x^2),
$$
and $x(1+x^2)+(1+x^2)(x^3+x^4)+x(x+x^6)+x^6(1+x+x^2)=x+x^2+x^4+x^5+x^8$, we get
$$
\bar S=(x+x^2+x^3)\,h^4+(1+x^2+x^4)\,r^4+x+x^2+x^4+x^5+x^8 .
$$
On the other hand let $M_1=(1+x+x^2)h^4+x+x^3+x^4$. By~\eqref{A:A7e:eq:h}, $h^8=h^4+r^4$, so
\begin{align*}
M_1^2+(1+x^2)M_1&=\bigl[(1+x^2+x^4)+(1+x^2)(1+x+x^2)\bigr]h^4+(1+x^2+x^4)\,r^4\\
&\qquad+x^2+x^6+x^8+(1+x^2)(x+x^3+x^4)\\
&=(x+x^2+x^3)\,h^4+(1+x^2+x^4)\,r^4+x+x^2+x^4+x^5+x^8=\bar S .
\end{align*}
As $M_1(0)=0$, the uniqueness gives $\bar M=M_1$, and~\eqref{A:A7e:eq:E} is proved.

\medskip
\emph{Step 2: the two grafts.} The coefficient of $x$ in~\eqref{A:A7e:eq:Eeq} shows that $E=-x+\cdots$. So
$$
\frac1G=1-2x-x^2f_1,\qquad f_1=-1-2F,\qquad F=\frac{E+x}{x^2}\in\Z[[x]] .
$$
By~\eqref{A:A7e:eq:E},
\begin{equation}\label{A:A7e:eq:F}
F\equiv x^2\Gamma+2\Bigl(\frac{(1+x+x^2)h^4}{x^2}+x+x^2\Bigr)\pmod4 .
\end{equation}
In particular $F(0)\equiv0\pmod4$, and $p=f_1(0)=-1-2F(0)$ is odd. Modulo~$8$,
$$
\frac p{f_1}=\frac{1+2F(0)}{1+2F}\equiv1-2F+4F^2 .
$$
We write $p/f_1=1+ux-2x^2\Phi$, and compare the terms of degree at least~$2$. By~\eqref{A:A7e:eq:F}, $\bar F=x^2\bar\Gamma$, so
$$
x^2\Phi\equiv x^2\Gamma+2\Bigl(\frac{(1+x+x^2)h^4}{x^2}+x^2+x^4\bar\Gamma^2\Bigr)\pmod4 .
$$
Two graftings give $H_n(G)=H_{n-1}(f_1)=p^{n-1}H_{n-1}(f_1/p)=p^{n-1}2^{n-2}H_{n-2}(\Phi)$. So $\Phi\equiv\Gamma\pmod2$, as required in Lemma~\ref{A:A7e:lem:crit}, and
with~\eqref{A:A7e:eq:Gamma},
\begin{equation}\label{A:A7e:eq:Delta}
\bar\Delta=1+\frac{(1+x+x^2)h^4}{x^4}+\frac{(1+x)^4h^4}{x^6}=1+\frac{(1+x^2+x^3)\,h^4}{x^6} .
\end{equation}

\medskip
\emph{Step 3: conclusion.} As $h^4=(h^2)^2$ and $h^2$ is a square, \eqref{A:A7e:eq:Delta} gives successively
\begin{equation}\label{A:A7e:eq:Z}
Z=1+\frac{(1+x)\,h^2}{x^3},\qquad Z_0=1+\frac hx,\qquad Z_1=\frac h{x^2} .
\end{equation}
By~\eqref{A:A7e:eq:tr} and~\eqref{A:A7e:eq:e},
\begin{align*}
\Tr\bigl((1+x)Z_0\bigr)&=\Tr(1+x)+e\,\Tr(1+z)=1+0=1,\\
\Tr\bigl((1+z)Z_1\bigr)&=e\,\Tr(z^2+z^3)=\frac e\mu=1+y .
\end{align*}
By Lemma~\ref{A:A7e:lem:crit} the law holds for~$\rho_*$. \qed

\emph{Proof of~\textup{(ii)}.}
Let $\rho=\rho_*+4\sigma$ with $\sigma\in x\Z[x]$. By Lemma~\ref{A:A51:lem:delta}(a),~(b), with $1+x^2$ for the polynomial $r$ of that lemma, $\Phi_\rho\equiv\Phi_{\rho_*}+2\delta\pmod4$, where
\begin{equation}\label{A:A7e:eq:delta}
\delta^{[0]}=x^{-2}\bigl((1+x)\lambda+\bar\sigma^{[0]}+(\bar\sigma_1+\bar\sigma_2)\,x\bigr),\qquad\lambda+\lambda^2=\kappa:=\frac{\bar\sigma}{(1+x)^2},\quad\lambda(0)=0 .
\end{equation}
Put $\delta_0=(\delta^{[0]})^{[0]}$ and $\delta_1=(\delta^{[0]})^{[1]}$. By Lemma~\ref{A:A7e:lem:crit} and~(i), the law holds for $\rho$ if and only if
\begin{equation}\label{A:A7e:eq:cond}
\Tr\bigl((1+x)\,\delta_0\bigr)=0\qquad\text{and}\qquad\Tr\bigl((1+z)\,\delta_1\bigr)=0 .
\end{equation}
These conditions are additive in~$\bar\sigma$. Note that $\lambda=\lambda^2+\kappa$ gives $\lambda^{[0]}=\lambda+\kappa^{[0]}$ and $\lambda^{[1]}=\kappa^{[1]}$, so that
\begin{equation}\label{A:A7e:eq:halves}
\Bigl(\frac{(1+x)\lambda}{x^2}\Bigr)^{[0]}=z\bigl(\lambda+\kappa^{[0]}\bigr)+\kappa^{[1]},\qquad
\Bigl(\frac{(1+x)\lambda}{x^2}\Bigr)^{[1]}=z\bigl(\lambda+\kappa^{[0]}+\kappa^{[1]}\bigr).
\end{equation}

\emph{The case $\bar\sigma=x$.} Here $\lambda=x/(1+x)$, and $\delta^{[0]}=x^{-2}(x+0+x)=0$. So~\eqref{A:A7e:eq:cond} holds.

\emph{The case $\bar\sigma=x^6$.} Here $\kappa=r^2$, so $\lambda=h^2$ and $\delta^{[0]}=x^{-2}(1+x)h^2+x$. Hence $\delta_0=zh$, $\delta_1=zh+1$, and
$$
\Tr((1+x)\delta_0)=e\Tr(z+1)=0,\qquad\Tr((1+z)\delta_1)=e\Tr(z+z^2)+\Tr(1+z)=0 .
$$

\emph{The case $\bar\sigma=x^2+x^3+x^4$.} Here $\kappa^{[0]}=(x+x^2)/(1+x)=x$, $\kappa^{[1]}=x/(1+x)$ and $\bar\sigma^{[0]}+\bar\sigma_2x=x^2$. By~\eqref{A:A7e:eq:delta} and~\eqref{A:A7e:eq:halves},
$$
\delta_0=z\lambda+1+\frac x{1+x}+1=z\lambda+\frac x{1+x},\qquad\delta_1=z\lambda+1+\frac1{1+x}=z\lambda+\frac x{1+x} .
$$
We need $\lambda$ at the roots. By~\eqref{A:A7e:eq:roots}, $\mu z=1/\bigl(z(1+z)\bigr)$ there, so
$$
\mu z+(\mu z)^2=\frac{1+z+z^2}{z^2(1+z)^2}=\frac{x^2(1+x+x^2)}{(1+x)^2}=\kappa .
$$
So $\lambda(x_i)$ and $\mu/x_i$ are both solutions of $w+w^2=\kappa(x_i)$; the two solutions of this equation differ by~$1$. As $\lambda(0)=0$, $\lambda(x_i)$ has positive valuation, and $\mu/x_i$ has the valuation
$1-\frac13>0$. Therefore $\lambda=\mu z$ at the roots. Since $x/(1+x)=1/(1+z)$,
\begin{align*}
\Tr\bigl((1+x)\delta_0\bigr)&=\Tr\bigl((1+z)\mu z\bigr)+\Tr(x)=\mu\Tr(z+z^2)=0,\\
\Tr\bigl((1+z)\delta_1\bigr)&=\Tr\bigl((z+z^2)\mu z\bigr)+\Tr(1)=\mu\Tr(z^2+z^3)+1=1+1=0 .
\end{align*}

\emph{Conclusion.} The four polynomials of~(ii) are $1+2x+x^2+2x^6+4\tau$ with, modulo~$2$ and in this order, $\bar\tau=x^2$, $x+x^2$, $x^2+x^6$, $x+x^2+x^6$. As $x^2=\bar\tau^*+(x^2+x^3+x^4)$, the difference
$\bar\sigma=\bar\tau+\bar\tau^*$ is a sum of some of the three cases above, so~\eqref{A:A7e:eq:cond} holds. \qed

\emph{Proof of~\textup{(iii)}.}
By Step~2 and Lemma~\ref{A:A51:lem:delta}, $\bar\Phi_\rho=\bar\Gamma$ for every $\rho$ of the class. By~\eqref{A:A7e:eq:Gamma} its H-fraction is purely periodic, with $p=2$, $k_j=2$, $T=6$; the trace of the
matrix $\mathcal M$ is $1+x^2$ (see~\eqref{A:A7e:eq:Q}), so $m=2$, $T'=3$, $a_1=1+x$, and $\mathcal V=V$ is separable. So (H) holds, with the two gap classes $c=0,1$. It remains to see that the additive polynomials $P_0$
and $P_1$ are injective on $\F_2[[y]]$.

By~\eqref{A:A7e:eq:halves}, $\delta_0$ and $\delta_1$ are the sum of $z\lambda$ and of rational functions that do not contain~$\lambda$. So, by the last display in the proof of Lemma~\ref{A:A7e:lem:crit}, the elements $m_c$ of Theorem~\ref{A:th:A51} are
$$
m_0=\frac{n_0}{1+y},\quad n_0=1+z,\qquad\qquad m_1=\frac{n_1}{(1+y)^2},\quad n_1=z+z^2 .
$$
From $z^3=z^2+1/\mu$ we get $z^4=z^2+(1+z)/\mu$. Hence $n_0^2+n_0^4=z^2+z^4=n_0/\mu$. Moreover $n_1^2=z^2+z^4=(1+z)/\mu$ and $n_1^4=(1+z^2)/\mu^2$, so $\mu n_1^2+\mu^2n_1^4=z+z^2=n_1$. That is,
$$
n_0+\mu n_0^2+\mu n_0^4=0,\qquad n_1+\mu n_1^2+\mu^2n_1^4=0 ,
$$
and there is no shorter relation, since $1,z,z^2$ are linearly independent over $\F_2(y)$. Therefore, up to a factor in $\F_2(y)^\times$,
\begin{align*}
P_0(w)&=\Pi_0\bigl((1+y)w\bigr),&\Pi_0(w)&=w+\mu w^2+\mu w^4,\\
P_1(w)&=\Pi_1\bigl((1+y)^2w\bigr),&\Pi_1(w)&=w+\mu w^2+\mu^2w^4 .
\end{align*}
If $w\in\F_2[[y]]$ has the order $d\ge0$, the orders of the terms are $d,\ 1+2d,\ 1+4d$ for $\Pi_0$ and $d,\ 1+2d,\ 2+4d$ for~$\Pi_1$. The first one is smaller than the others, so $\Pi_0(w)\ne0$ and
$\Pi_1(w)\neq0$ for $w\ne0$. Both polynomials are injective, and Theorem~\ref{A:th:A51}(iii), with $\tau^*=x^3+x^4$, gives the first statement.

It remains to compute $M_{c,i}$, up to a factor of $\F_2(y)^\times$ which does not depend on~$i$. Let $\bar\sigma=x^i$. The $M_{0,i}$ and $M_{1,i}$ of~\eqref{A:A7e:eq:M} are
$\Pi_0\bigl(\Tr((1+x)\delta_0)\bigr)$ and $\Pi_1\bigl(\Tr((1+z)\delta_1)\bigr)$. Indeed, at the roots $1/(1+x)=\mu z^3$, so $\kappa=\mu^2z^{6-i}$. By Lemma~\ref{A:A51:lem:frob} the part $z\lambda$ of $\delta_0$ and of~$\delta_1$ contributes
$$
\mu\Tr\bigl(n_0^2\kappa+n_0^4(\kappa+\kappa^2)\bigr)\qquad\text{and}\qquad\mu\Tr(n_1^2\kappa)+\mu^2\Tr\bigl(n_1^4(\kappa+\kappa^2)\bigr),
$$
with $n_0^2=1+z^2$, $n_0^4=1+z^4$, $n_1^2=z^2+z^4$, $n_1^4=z^4+z^8$; these are the terms with $t_m$ in~\eqref{A:A7e:eq:M}. The part of $\delta_0$, $\delta_1$ without~$\lambda$ contributes $\Pi_0(b_{0,i})$ and $\Pi_1(b_{1,i})$, where, by~\eqref{A:A7e:eq:delta},
\eqref{A:A7e:eq:halves}, $(1+x)\kappa^{[b]}=\bar\sigma^{[b]}$ and $(1+z)/(1+x)=z$, with $\beta=x^{-2}(\bar\sigma^{[0]}+(\bar\sigma_1+\bar\sigma_2)x)$,
$$
b_{0,i}=\Tr\bigl(z\bar\sigma^{[0]}+\bar\sigma^{[1]}+(1+x)\beta^{[0]}\bigr),\qquad b_{1,i}=\Tr\bigl(z^2(\bar\sigma^{[0]}+\bar\sigma^{[1]})+(1+z)\beta^{[1]}\bigr) .
$$
Here $\beta=x^{-1}$ if $i=1$, $\beta=x^{i/2-2}$ if $i\ge4$ is even, and $\beta=0$ otherwise. For $i=1$ the term $(1+z)\beta^{[1]}=z+z^2$ has the trace~$0$. This gives~\eqref{A:A7e:eq:b}. \qed

\subsubsection{A8: the law \texorpdfstring{$n-1+[\,n\equiv2,3\ (4)\,]$}{n-1+[n = 2,3 mod 4]}}

\begin{Lemma}\label{A:lem:A8graft}
Let $\rho\in\Z[x]$ with $\rho(0)=1$ and $\bar\rho\in\{1,1+x\}$. Suppose that the H-fraction of $\bar g$ over $\F_2$ has the exponents $(k_j)_{j\ge0}=(2,0)^*$, let $\Gamma$ be a
lift of it to~$\Z$, and write $g=\Gamma+2\Delta$. Then the law holds for every $n\ge1$ if and only if $D_i=1$ for
every $i\ge0$, where
\begin{equation}\label{A:A8:eq:Di}
D_i=[x^{4i}]\bigl(Q_{2i}\,\bar\Delta^{[0]}\bigr)\in\F_2 .
\end{equation}
\end{Lemma}

\begin{proof}
The indices of the H-fraction are $s_{2i}=4i$ and $s_{2i+1}=4i+3$, so $H_m(g)$ is odd if and only if $m\equiv0,3\pmod4$. With $m=n-1$ in~\eqref{A:A6:eq:g},
the law remains to be proved for $n=4i+2$ and $n=4i+3$ only, where it says that $H_{4i+1}(g)$ and $H_{4i+2}(g)$ are $\equiv2\pmod4$. By Lemma~\ref{A:lem:mod4} with $j=2i$, $s_j=4i$ and
$k_j=2$, both are $\equiv2D_i\pmod4$.
\end{proof}

Let $\Gamma_2\in\Z[[x]]$ be the series defined by $\Gamma_2=x^2/(1+x^2\Gamma_2)$.

\begin{Lemma}\label{A:lem:A8ab}
Let $\rho\in\Z[x]$ with $\rho(0)=1$ and $\bar\rho=1$, and suppose that the series $g$ of~\eqref{A:A6:eq:g} satisfies $g\equiv\Gamma_2\pmod2$. Then
the law holds for every $n\ge1$ if and only if, for every $m\ge1$ with $m\equiv1\pmod4$,
\begin{equation}\label{A:A8:eq:critab}
[x^{2m}]\,\frac1G\equiv\begin{cases}4\pmod8&\text{if }m=1,\\0\pmod8&\text{if }m\ge5 .\end{cases}
\end{equation}
\end{Lemma}

\begin{proof}
The series $h=\Gamma_2/x^2$ satisfies $h=1/(1+x^4h)$, and $\Gamma_2=x^2/(1+x^4h)$. Modulo~$2$ this is the H-fraction of $\bar g=\bar\Gamma_2$: all $U_j=1$, all $v_j=1$ and
$(k_j)_{j\ge0}=(2,0)^*$, since $k_{j-1}+k_j+2=4$; and $\Gamma_2$ is a lift of it. So Lemma~\ref{A:lem:A8graft} applies.

The denominators satisfy $Q_0=Q_1=1$ and $Q_j=Q_{j-1}+x^4Q_{j-2}$. So $Q_j(x)=q_j(x^4)$ with the polynomials $q_j$ of the proof of Lemma~\ref{A:lem:A6bc}. Write
$g=\Gamma_2+2\sum_k\delta_kx^k$ and $a_i=[x^{4i}]\bar\Delta^{[0]}=\bar\delta_{8i}$. Then~\eqref{A:A8:eq:Di} reads $D_i=\sum_{l=0}^i\bigl([X^l]\,q_{2i}\bigr)\,a_{i-l}$. This is the system of the proof of
Lemma~\ref{A:lem:A6bc}, where we have seen that $D_i=1$ for every $i\ge0$ if and only if $a_0=1$ and $a_i=0$ for every $i\ge1$.

Finally, $h$ is a power series in~$x^4$, so only the powers $x^k$ with $k\equiv2\pmod4$ occur in~$\Gamma_2$. Hence $[x^{8i}]\,g=2\delta_{8i}$ and, by~\eqref{A:A6:eq:g},
$[x^{8i+2}]\,(1/G)=-4\delta_{8i}\equiv4a_i\pmod8$. With $m=4i+1$ this is~\eqref{A:A8:eq:critab}.
\end{proof}

\emph{A8a.} $\rho_*=\rho=1+2x^4+4x$. Let $\rho_a=1+2x^4$, with the series $G_a$, $g_a$.
As $\rho_a$ is a polynomial in~$x^4$, $1/G_a$ is a power series in~$x^4$, and $1/G_a=1-2x^2g_a$. Inserting this in
$1/G_a(x^2)=\rho_a(x)/G_a(x)$ we get, after division by~$2x^2$, $(1+2x^4)\,g_a(x)=x^2g_a(x^2)+x^2$. Modulo~$2$, $\bar g_a=x^2+x^2\bar g_a^2$. This equation has only one solution in
$\F_2[[x]]$, and $\bar\Gamma_2$ is a solution; so
\begin{equation}\label{A:A8:eq:ga}
g_a\equiv\Gamma_2\pmod2 .
\end{equation}
Put $\Theta=\sum_{k\ge0}x^{2^k}$. As $\rho\equiv\rho_a(1+4x)\pmod8$, we get $G\equiv G_a(1+4\Theta)$ and $1/G\equiv1/G_a+4\Theta\pmod8$; so
$g\equiv g_a\equiv\Gamma_2\pmod2$. Let $m\equiv1\pmod4$. As $2m$ is not divisible by~$4$, $[x^{2m}](1/G_a)=0$, and $[x^{2m}](1/G)$ is $4$ modulo~$8$ for $m=1$
and $0$ for $m\ge5$. This is~\eqref{A:A8:eq:critab}.

\emph{A8b.} $\rho_*=\rho=1+2x+2x^2+2x^4+4(x^2+x^5)$. Let $\rho_b=1+2x+2x^2+2x^4$; $\rho_a$, $G_a$, $g_a$ are as before. We have
$(1-2x)\rho_b=(1-2x^2)(1+2x^4)-4x^3-4x^5+4x^6$. Since $\rho_a$, $\rho_b$, $1-2x$ and $1-2x^2$ are congruent to $1$ modulo~$2$, this gives
$$
\rho\equiv\rho_a\;\frac{1-2x^2}{1-2x}\;\bigl(1+4(x^3+x^5+x^6)\bigr)\bigl(1+4(x^2+x^5)\bigr)\equiv\rho_a\;\frac{1-2x^2}{1-2x}\;\bigl(1+4(x^2+x^3+x^6)\bigr)\pmod8 .
$$
The product over $x\mapsto x^{2^k}$ of the second factor telescopes to $1/(1-2x)$, and
$\sum_{k\ge0}(x^{2^{k+1}}+x^{3\cdot2^k}+x^{3\cdot2^{k+1}})\equiv x^3+\sum_{k\ge1}x^{2^k}=:\Theta\pmod2$. With $\bar G_a=1$ we get
$$
\frac1G\equiv\frac{1-2x}{G_a}+4\,\Theta\pmod8 .
$$
Modulo~$4$ this is $1/G\equiv1/G_a-2x$; so $g\equiv g_a\equiv\Gamma_2\pmod2$. Let $m\equiv1\pmod4$. Only the powers $x^k$ with $k\equiv0,1\pmod4$ occur in
$(1-2x)/G_a$. Hence $[x^{2m}](1/G)\equiv4\,[x^{2m}]\,\Theta\pmod8$, which is $4$ for $m=1$ and $0$ for $m\ge5$. This is~\eqref{A:A8:eq:critab}.

\emph{A8c.} $\rho_*=\rho=1-x+2x^2+2x^3+4(x^2+x^4)$. Let $\rho_c=1-x+2x^2+2x^3$, with the series $G_c$, $g_c$.

\emph{Step 1: the series $g_c$.} As $G_c=1-x+\cdots$, we have $1/G_c=1+x-2x^2g_c$. Inserting this in $1/G_c(x^2)=\rho_c(x)/G_c(x)$ and using
$(1+x)\rho_c=1+x^2+4x^3+2x^4$, we get, after division by~$2x^2$, the linear equation
\begin{equation}\label{A:A8:eq:gc}
\rho_c(x)\,g_c(x)=2x+x^2+x^2g_c(x^2) .
\end{equation}
\emph{Step 2: the H-fraction modulo~$2$.} By~\eqref{A:A8:eq:gc} $(1+x)\bar g_c=x^2+x^2\bar g_c^2$. So for every $g\equiv g_c\pmod2$
$\bar g=x^2/(1+x+x^2\bar g)$. For $h=\bar g/x^2$ we have $x^2\bar g=x^4h$, so
$$
\bar g=\cfrac{x^2}{1+x+x^4h},\qquad h=\cfrac1{1+x+x^4h} .
$$
This is the H-fraction of $\bar g$ over~$\F_2$: all $U_j=1+x$, all $v_j=1$, and $(k_j)_{j\ge0}=(2,0)^*$. By Lemma~\ref{A:lem:A8graft} the law holds for every
$n\ge1$ if and only if $D_i=1$ for every $i\ge0$.

\emph{Step 3: the generating function of the $D_i$.} The continued fraction $\Gamma=x^2/(1+x+x^2\Gamma)$, that is, $\Gamma=x^2/(1+x+x^4/(1+x+x^4/\cdots))$, is a lift of the
H-fraction of $\bar g$ to~$\Z$; it satisfies
\begin{equation}\label{A:A8:eq:Gamma}
x^2\Gamma^2+(1+x)\Gamma-x^2=0 .
\end{equation}
Write $g_c=\Gamma+2\Delta_c$ and $g=\Gamma+2\Delta$. The denominators satisfy $Q_0=1$, $Q_1=1+x$ and $Q_j=(1+x)Q_{j-1}+x^4Q_{j-2}$. The roots of
$X^2+(1+x)X+x^4$ have squares with sum $1+x^2$ and product $x^8$, so $Q_{2i+4}=(1+x^2)Q_{2i+2}+x^8Q_{2i}$; moreover $Q_2=1+x^2+x^4$. Hence $Q_{2i}(x)=q_i(x^2)=q_i(x)^2$, where the polynomials
$q_i\in\F_2[x]$ are given by
$$
\sum_{i\ge0}q_i(x)\,t^i=\frac{1+x^2t}{1+(1+x)t+x^4t^2} .
$$
As $Q_{2i}$ is a square, only the even part of $\bar\Delta^{[0]}$ contributes to~$D_i$: by~\eqref{A:A8:eq:Di},
\begin{equation}\label{A:A8:eq:E}
D_i=[x^{4i}]\,(q_iE)^2=[x^{2i}](q_iE),\qquad E=(\bar\Delta^{[0]})^{[0]} .
\end{equation}
We put $t=y/x^2$ and obtain, in $\F_2((x))[[y]]$,
$$
\sum_{i\ge0}D_i\,y^i=[x^0]\,\frac{(1+y)\,x^2E(x)}{V(x)}=[x^{-1}]\,\frac{(1+y)\,xE(x)}{V(x)},\qquad V(x)=(1+y)^2x^2+y\,(1+x) .
$$
In characteristic~$2$, $V'(x)=y\ne0$, and $V(0)=y\ne0$; so $V$ has two distinct nonzero roots $x_1,x_2$, and $\operatorname{val}(x_i)\ge1/2$ by Lemma~\ref{A:lem:resgen}. For a rational
function or a power series~$S$ defined at $x_1$ and $x_2$ put $\Tr(S)=S(x_1)+S(x_2)$. Lemma~\ref{A:lem:resgen} gives $\sum_iD_iy^i=(1+y)\Tr(xE)/y$. All the $D_i$ are equal to~$1$ if and only
if this is $1/(1+y)$. So we have proved:
\begin{equation}\label{A:A8:eq:critc}
\text{the law \eqref{A:A51:eq:law} holds for every $n\ge1$}\iff\Tr(xE)=\mu .
\end{equation}

\emph{Step 4: $E_c=(\bar\Delta_c^{[0]})^{[0]}=x/(1+x)^2$.} Put $\beta=\bigl(\Gamma(x)^2-\Gamma(x^2)\bigr)/2\in\Z[[x]]$. We insert $g_c=\Gamma+2\Delta_c$ in~\eqref{A:A8:eq:gc} and replace
$\Gamma(x^2)$ by $\Gamma^2-2\beta$, then $x^2\Gamma^2$ by $x^2-(1+x)\Gamma$. This gives
$$
2(1+x^2+x^3)\Gamma+2\rho_c\Delta_c=2x+2x^2-2x^2\beta+2x^2\Delta_c(x^2),
$$
and, after division by $2$ and reduction modulo~$2$,
\begin{equation}\label{A:A8:eq:D1}
(1+x)\bar\Delta_c+x^2\bar\Delta_c^2=(1+x^2+x^3)\bar\Gamma+x+x^2+x^2\bar\beta .
\end{equation}
To find $\bar\beta$, replace $x$ by $x^2$ in~\eqref{A:A8:eq:Gamma} and $\Gamma(x^2)$ by $\Gamma^2-2\beta$. Modulo~$4$ we get
$x^4\Gamma^4+(1+x^2)\Gamma^2-2(1+x^2)\beta-x^4\equiv0$. As $x^4\Gamma^4=\bigl(x^2-(1+x)\Gamma\bigr)^2$, this becomes
$$
2(1+x+x^2)\Gamma^2-2x^2(1+x)\Gamma-2(1+x^2)\beta\equiv0\pmod4 .
$$
We divide by~$2$, multiply by~$x^2$, and use $x^2\bar\Gamma^2=(1+x)\bar\Gamma+x^2$:
$$
(1+x^2)\,x^2\bar\beta=(1+x)(1+x+x^2+x^4)\,\bar\Gamma+x^2(1+x+x^2) .
$$
Since $1+x+x^2+x^4=(1+x)(1+x^2+x^3)$, we get $x^2\bar\beta=(1+x^2+x^3)\bar\Gamma+x^2(1+x+x^2)/(1+x)^2$. So $\bar\Gamma$ disappears from~\eqref{A:A8:eq:D1}:
\begin{equation}\label{A:A8:eq:D2}
(1+x)\bar\Delta_c+x^2\bar\Delta_c^2=x+x^2+\frac{x^2(1+x+x^2)}{(1+x)^2}=\frac x{(1+x)^2} .
\end{equation}
Write $\bar\Delta_c=Z^2+xY^2$, so that $Z=\bar\Delta_c^{[0]}$ and $E_c=Z^{[0]}$. The operators $S\mapsto S^{[1]}$ and $S\mapsto S^{[0]}$, applied to~\eqref{A:A8:eq:D2}, give $Z+Y=1/(1+x)$ and
$Z+xY+x\bar\Delta_c=0$, that is, $Z+xY+xZ^2+x^2Y^2=0$. We insert $Y=Z+1/(1+x)$ in the latter:
$$
(1+x)Z+x(1+x)Z^2=\frac x{1+x}+\frac{x^2}{(1+x)^2}=\frac x{(1+x)^2},\qquad\text{so}\qquad
Z+xZ^2=\frac x{(1+x)^3}=\frac{x+x^2}{(1+x)^4} .
$$
We apply $S\mapsto S^{[0]}$ once more. It sends $xZ^2$ to~$0$ and the right-hand side to $x/(1+x)^2$. Hence
\begin{equation}\label{A:A8:eq:Ec}
E_c=\frac x{(1+x)^2} .
\end{equation}

\emph{Step 5: conclusion.} We have $\rho\equiv\rho_c\bigl(1+4(x^2+x^4)/(1+x)\bigr)\pmod8$, and $(x^2+x^4)/(1+x)\equiv x^2+x^3=:\sigma$. So, with
$\Lambda=\sum_{k\ge0}\sigma^{2^k}$, $G\equiv G_c(1+4\Lambda)$ and $1/G\equiv1/G_c+4(1+x)\Lambda\pmod8$. As $\Lambda$ begins with~$x^2$, the terms of degree at
least~$2$ give $g\equiv g_c+2\nu\pmod4$ with $\nu=(1+x)\Lambda/x^2$; so $g\equiv g_c\pmod2$, and $\bar\Delta=\bar\Delta_c+\nu$. Here
$\nu^{[0]}=x^{-1}\Lambda^{[0]}+\Lambda^{[1]}$, with $\Lambda^{[0]}=\Lambda+\sigma^{[0]}$ and $\Lambda^{[1]}=\sigma^{[1]}=x$, $\sigma^{[0]}=x$. Hence
$$
(\nu^{[0]})^{[0]}=(\Lambda^{[0]})^{[1]}+(\Lambda^{[1]})^{[0]}=\sigma^{[1]}+(\sigma^{[0]})^{[1]}+x^{[0]}=x+1,\qquad E=E_c+1+x .
$$
The $x_i$ are the roots of $x^2=\mu(1+x)$, so $x_1+x_2=x_1x_2=\mu$; and $x/(1+x)=\mu/x$ at them. Therefore
$\Tr(xE_c)=\Tr\bigl(x/(1+x)\bigr)^2=\mu^2$, $\Tr(x+x^2)=\mu+\mu^2$, and $\Tr(xE)=\mu$. So~\eqref{A:A8:eq:critc} holds.

\subsubsection{A9: the law \texorpdfstring{$n-2+[\,n\equiv0,1\ (6)\,]$}{n-2+[n = 0,1 mod 6]}}

Define $q_m\in\F_2[\mu,\mu^{-1}]$ for $m\in\Z$ by
\begin{equation}\label{A:A9:eq:q}
q_0=1,\qquad q_1=q_2=0,\qquad q_{m+3}=\mu\,(q_{m+1}+q_m)\quad(m\in\Z),
\end{equation}
and put $w_j=q_{2j-2}+q_{j-2}$ $(j\ge1)$. Then $q_{-1}=1$, $q_m$ is divisible by $\mu^{\lceil m/3\rceil}$ for $m\ge0$, $w_1=w_3=0$, $w_2=1$ and $w_6=\mu^4$.
Here $\bar\rho=1+x^2$, and we use~\eqref{A:eq:twografts} and~\eqref{A:eq:HLgen}.

Let $L=L(x)\in\Z[[x]]$ be the solution of
\begin{equation}\label{A:A9:eq:L}
(1+x)\,L=1+x^2L^2 .
\end{equation}
It satisfies
\begin{equation}\label{A:A9:eq:lift}
L=\cfrac1{1+\cfrac x{1+\cfrac x{1-\cfrac{x^2}{1+x-x^2L}}}} .
\end{equation}
Indeed, with $N=1+x-x^2L$ the right-hand side is
$$
\frac{(1+x)N-x^2}{(1+2x)N-x^2-x^3}=\frac{1+2x-x^2(1+x)L}{(1+x)(1+2x)-x^2-x^3-x^2(1+2x)L} ,
$$
and it is equal to $L$ if and only if $(1+2x)\bigl((1+x)L-x^2L^2-1\bigr)=0$.

The hypothesis will be
\begin{equation}\label{A:A9:eq:hyp}
\widetilde\Psi(x)\equiv L(x^2)\pmod2 .
\end{equation}
When it holds, we write
\begin{equation}\label{A:A9:eq:Y}
\widetilde\Psi=L(x^2)+2\Delta\quad(\Delta\in R[[x]]),\qquad Z=\bar\Delta^{[0]},\qquad Y=x\,Z^{[1]}\in x\,\F_2[[x]] .
\end{equation}
So the coefficient of $x^{k+1}$ in~$Y$ is that of $x^{4k+2}$ in~$\bar\Delta$.

\emph{The trace.} Let $V=(1+y)^2x^3+y(1+x)$. Its roots are those of
\begin{equation}\label{A:A9:eq:roots}
x^3=\mu\,(1+x) .
\end{equation}
They are not zero, and at a root $V'(x)=(1+y)^2x^2+y=y(1+x)/x+y=y/x\ne0$; so $V$ has three distinct roots $x_1,x_2,x_3$. For $S\in\F_2((x))$ put $\Tr(S)=S(x_1)+S(x_2)+S(x_3)$, which makes
sense because $\operatorname{val}(x_i)\ge1/3$ by Lemma~\ref{A:lem:resgen}. The map $\Tr$ is additive, $\Tr(S^2)=\Tr(S)^2$ and $\Tr(\mu S)=\mu\Tr(S)$. The elementary symmetric functions of the $x_i$
are $0,\mu,\mu$. So $\Tr(1)=1$, $\Tr(x)=\Tr(x^2)=0$, and, by~\eqref{A:A9:eq:roots} and~\eqref{A:A9:eq:q}, $\Tr(x^m)=q_m$ for every $m\in\Z$; in particular $q_{2m}=q_m^2$. As $q_m$ is divisible by
$\mu^{\lceil m/3\rceil}$ for $m\ge0$,
\begin{equation}\label{A:A9:eq:int}
S\in\F_2[[x]]\ \Longrightarrow\ \Tr(S)\in\F_2[[\mu]] .
\end{equation}

\begin{Lemma}[criterion]\label{A:lem:A9crit}
Suppose that~\eqref{A:A9:eq:hyp} holds. Then the law~\eqref{A:A51:eq:law} holds for every $n\ge1$ if and only if $\Tr(xY)=e$.
\end{Lemma}

\begin{proof}
Modulo~$4$ we may replace $\widetilde\Psi$ by a series of $\Z[[x]]$. We write $x^2$ for $x$ in~\eqref{A:A9:eq:lift} and iterate. Modulo~$2$ this gives the H-fraction of~$\widetilde\Psi$: all
$v_j=1$, and
$$
(k_j)_{j\ge0}=(0,0,0,2)^*,\qquad (U_j)_{j\ge1}=(1,1,1,1+x^2)^*,\qquad (k_{j-1}+k_j+2)_{j\ge1}=(2,2,4,4)^* .
$$
Over~$\Z$ it is a lift of it. So $s_{4i+r}=6i+r$ for $0\le r\le3$, and $H_m(\widetilde\Psi)$ is a $2$-adic unit if and only if $m\equiv0,1,2,3\pmod6$. With $m=n-2$ in~\eqref{A:eq:HLgen}, and
$H_1(G)=1$, this gives the law for $n=1$ and for the $n$ with $H_{n-2}(\widetilde\Psi)$ a unit. By Lemma~\ref{A:lem:mod4} for the index $4i+3$, where $s_{4i+3}=6i+3$ and $k_{4i+3}=2$,
$$
H_{6i+4}(\widetilde\Psi)\equiv H_{6i+5}(\widetilde\Psi)\equiv2D_i\pmod4,\qquad D_i=[x^{6i+3}]\bigl(Q_{4i+3}Z\bigr)\in\F_2\qquad(i\ge0),
$$
so the law holds for every $n\ge1$ if and only if $D_i=1$ for every $i\ge0$.

The denominators are polynomials in $x^2$; write $Q_{4i+3}=K_i(x^2)$ and $Q_{4i+2}=K'_i(x^2)$. We have $Q_0=Q_1=1$, $Q_2=1+x^2$ and $Q_3=Q_2+x^2Q_1=1$, so $K_0=1$ and $K'_0=1+x$. Over one period, with $x$
for~$x^2$, the recurrence of the $Q_j$ gives successively $A=(1+x)K_i+x^2K'_i$, $A'=A+x^2K_i$, $K'_{i+1}=A'+xA$ and $K_{i+1}=K'_{i+1}+xA'$, that is,
$$
K_{i+1}=(1+x)^3K_i+x^2K'_i,\qquad K'_{i+1}=K_i+x^2(1+x)\,K'_i .
$$
The matrix of this system has the trace $(1+x)^3+x^2(1+x)=1+x$ and the determinant $x^2(1+x)^4+x^2=x^6$. So $K_{i+2}=(1+x)K_{i+1}+x^6K_i$; as $K_1=(1+x)^3+x^2(1+x)=1+x$,
$$
\sum_{i\ge0}K_i(x)\,t^i=\frac1{1+(1+x)t+x^6t^2} .
$$
Since $6i+3$ is odd, only the odd part of~$Z$ counts in~$D_i$, and $D_i=[x^{3i+1}]\bigl(K_i\,Z^{[1]}\bigr)=[x^{3i+2}](K_iY)$. We put $t=y/x^3$ and obtain, in $\F_2((x))[[y]]$,
$$
\sum_{i\ge0}D_i\,y^i=[x^2]\,\frac{x^3\,Y(x)}{V(x)}=[x^{-1}]\,\frac{Y(x)}{V(x)}=\frac{\Tr(xY)}y,
$$
by Lemma~\ref{A:lem:resgen}, since $V'(x_i)=y/x_i$. All the $D_i$ are equal to~$1$ if and only if this is $1/(1+y)$.
\end{proof}

The value $e$ is also a trace. By~\eqref{A:A9:eq:L}, the series $h=(x^2+x^2\bar L)/(1+x)$, which has no constant term, satisfies
$$
h+h^2=\frac{x^2(1+x)(1+\bar L)+x^4+x^2\bigl(1+(1+x)\bar L\bigr)}{(1+x)^2}=\frac{x^3+x^4}{(1+x)^2}=\frac{x^3}{1+x} .
$$
Hence $h=\sum_{k\ge0}\bigl(x^3/(1+x)\bigr)^{2^k}$, and by~\eqref{A:A9:eq:roots} it takes at $x_1,x_2,x_3$ the same value $\sum_{k\ge0}\mu^{2^k}=e$. So $x^2\bar L=x^2+(1+x)e$ at the~$x_i$, and
\begin{equation}\label{A:A9:eq:TrL}
\Tr(x^2\bar L)=q_2+e\,(q_0+q_1)=e .
\end{equation}

Finally, put
$$
P(w)=w^4+\mu w^2+\mu w .
$$
This map is additive, and it is injective on $\F_2[[\mu]]$: if $w\ne0$ has the order $d$ in~$\mu$, then the three terms have the orders $4d$, $2d+1$ and $d+1$; for $d=0$ only the first one is~$0$, and for
$d\ge1$ the last one is smaller than the two others.

\begin{Lemma}\label{A:lem:A9P}
Let $S\in\F_2[[x]]$ and $\kappa=S+S^2$. Then $P(\Tr(xS))=a^2+\mu a+b$ with $a=\Tr(x^2\kappa)$ and $b=\Tr(x^4\kappa)$. In particular, if $\kappa=N/(1+x)$ with
$N=\sum_{j\ge1}n_jx^j\in\F_2[x]$, then $P(\Tr(xS))=\mu^2\sum_{j\ge1}n_jw_j$.
\end{Lemma}

\begin{proof}
Let $w=\Tr(xS)$ and $w'=\Tr(x^2S)$. From $S^2=S+\kappa$ we get $w^2=\Tr(x^2S^2)=w'+a$. By~\eqref{A:A9:eq:roots}, $x^4=\mu(x+x^2)$ at the~$x_i$, so $w'^2=\Tr(x^4S)+b=\mu(w+w')+b$. Hence
$w^4=w'^2+a^2=\mu w+\mu(w^2+a)+b+a^2$, which is the first formula. It is additive in~$\kappa$. For $\kappa=x^j/(1+x)$, which is $\mu x^{j-3}$ at the~$x_i$, we have $a=\mu q_{j-1}$ and
$b=\mu q_{j+1}=\mu^2(q_{j-1}+q_{j-2})$, so $a^2+\mu a+b=\mu^2(q_{j-1}^{\,2}+q_{j-2})=\mu^2w_j$.
\end{proof}

\emph{A9a and A9c.} Let $\varepsilon\in\{0,1\}$ and $\rho_*=1+2\varepsilon x-x^2$, which is $\rho_0$ of A9a for $\varepsilon=1$, and of A9c for $\varepsilon=0$. In Steps 1 to~3
the series $G$, $f_1$, $\widetilde\Psi$, $\Delta$, $Z$, $Y$ and the constants $p$, $u$ belong to~$\rho_*$.

\emph{Step 1: the equation of~$\widetilde\Psi$.} As $\varepsilon^2=\varepsilon$, we have $\rho_*(1-2\varepsilon x)=1-(1+4\varepsilon)x^2+2\varepsilon x^3$. We insert $1/G=1-2\varepsilon x-x^2f_1$ in
$1/G(x^2)=\rho_*(x)/G(x)$ and get, after division by~$x^2$,
$$
\rho_*(x)\,f_1(x)=-(1+2\varepsilon)+2\varepsilon x+x^2f_1(x^2) .
$$
So $p=-(1+2\varepsilon)$. Put $\varphi=p/f_1$, and multiply by $\varphi(x)\varphi(x^2)/p$:
$$
\rho_*(x)\,\varphi(x^2)=\varphi(x)\Bigl(\Bigl(1+\frac{2\varepsilon x}p\Bigr)\varphi(x^2)+x^2\Bigr) .
$$
The terms of degree~$1$ give $u=2\varepsilon(1-1/p)$, which is $0$ for $\varepsilon=0$ and $8/3$ for $\varepsilon=1$. So $u\equiv0$ and $\varphi\equiv1-2x^2\widetilde\Psi\pmod8$; also
$2\varepsilon/p\equiv2\varepsilon\pmod8$. We insert this. Since $\rho_*-(1+2\varepsilon x)=-x^2$, we get
$$
-2x^2+2x^6\,\widetilde\Psi(x^2)+2x^2\,\widetilde\Psi(x)\bigl((1+2\varepsilon x)(1-2x^4\widetilde\Psi(x^2))+x^2\bigr)\equiv0\pmod8,
$$
and, after division by~$2x^2$,
\begin{equation}\label{A:A9:eq:Psi}
(1+2\varepsilon x+x^2)\,\widetilde\Psi(x)+x^4\,\widetilde\Psi(x^2)-2x^4\,\widetilde\Psi(x)\,\widetilde\Psi(x^2)\equiv1\pmod4 .
\end{equation}
Modulo~$2$ this is $(1+x^2)X+x^4X^2=1$, the equation~\eqref{A:A9:eq:L} of $\bar L(x^2)$. It has only one solution in $\F_2[[x]]$, since the difference $d$ of two solutions satisfies
$(1+x^2)d=x^4d^2$. So $\rho_*$ satisfies~\eqref{A:A9:eq:hyp}.

\emph{Step 2: the equation of~$\bar\Delta$.} Put $\beta=\bigl(L(x)^2-L(x^2)\bigr)/2\in\Z[[x]]$. We write $x^2$ for~$x$ in~\eqref{A:A9:eq:L} and replace $L(x^2)$ by $L^2-2\beta$; modulo~$4$ we get
$(1+x^2)(L^2-2\beta)\equiv1+x^4L^4$. As $x^4L^4=\bigl((1+x)L-1\bigr)^2$, this gives $(1+x)^2\bar\beta=1+x\bar L^2+(1+x)\bar L=(x+x^2)\bar L^2$, and, by~\eqref{A:A9:eq:L} again,
\begin{equation}\label{A:A9:eq:beta}
x^2\bar\beta=\frac{x^3\bar L^2}{1+x}=x\bar L+\frac x{1+x} .
\end{equation}
Let $\Lambda=L(x^2)$. We insert $\widetilde\Psi=\Lambda+2\Delta$ and $\Lambda(x^2)=\Lambda^2-2\beta(x^2)$ in~\eqref{A:A9:eq:Psi}, and use $x^4\Lambda^2=(1+x^2)\Lambda-1$. After division by~$2$, in $\F_2[[x]]$,
$$
(1+x^2)\bar\Delta+x^4\bar\Delta^2=1+(1+\varepsilon x+x^2)\bar\Lambda+x^4\bar\beta(x^2)+x^4\bar\Lambda^3 .
$$
Here $x^4\bar\beta(x^2)=x^2\bar\Lambda+x^2/(1+x^2)$ by~\eqref{A:A9:eq:beta}, and $x^4\bar\Lambda^3=(1+x^2)\bar\Lambda^2+\bar\Lambda$. Hence
\begin{equation}\label{A:A9:eq:Delta}
(1+x^2)\bar\Delta+x^4\bar\Delta^2=\varepsilon x\,\bar\Lambda+(1+x^2)\,\bar\Lambda^2+\frac1{1+x^2},\qquad\bar\Lambda=\bar L^2 .
\end{equation}

\emph{Step 3: the series~$Y$.} We take the odd and the even part of~\eqref{A:A9:eq:Delta}, with $\bar\Delta=Z^2+x(\bar\Delta^{[1]})^2$. Put $v=1/(1+x)$, so that $xv=1+v$. The odd part is
$(1+x)\bar\Delta^{[1]}=\varepsilon\bar L$, and the even part is $(1+x)Z+x^2\bar\Delta=(1+x)\bar L^2+v$. Therefore
$$
(1+x)Z+x^2Z^2=(1+x)\bar L^2+v+\varepsilon\,x\,(xv\bar L)^2 .
$$
We take the odd and the even part again, with $Z=a^2+xb^2$, $a=Z^{[0]}$ and $b=Z^{[1]}$. Both parts of $(1+x)\bar L^2$ are equal to~$\bar L$, and both parts of $v=(1+x)v^2$ are equal to~$v$. With
$E=\bar L+v$ and $c=\varepsilon xv\bar L$ we get
$$
a+b=E+c,\qquad a+xb+xZ=E .
$$
We insert $a=b+E+c$ and $Z=(1+x)b^2+E^2+c^2$ in the second equation. This gives $(1+x)(b+xb^2)=c+xE^2+xc^2$, and we multiply by~$xv$; as $Y=xb$,
$$
Y+Y^2=x^2v\,E^2+\bigl(xv\,c+x^2v\,c^2\bigr) .
$$
By~\eqref{A:A9:eq:L}, $x^2v\bar L^2=v+\bar L$, and $x^2v^3=v(1+v)^2=v+v^3$. So the first term is $\bar L+v^3$, and the second one is
$\varepsilon\bigl(x^2v^2\bar L+x^2v^2(v+\bar L)\bigr)=\varepsilon x^2v^3=\varepsilon(v+v^3)$. Thus
$$
Y+Y^2=\bar L+v^3+\varepsilon\,(v+v^3) .
$$
By~\eqref{A:A9:eq:L}, $x\bar L+(x\bar L)^2=\bar L+1$. Hence
\begin{equation}\label{A:A9:eq:YB}
Y=x\bar L+B,\qquad B\in x\,\F_2[[x]],\qquad B+B^2=\begin{cases}1+v=x/(1+x)&\text{if }\varepsilon=1,\\ 1+v^3&\text{if }\varepsilon=0 .\end{cases}
\end{equation}

\emph{Step 4: the value of $P(\Tr(xB))$.} If $\varepsilon=1$, Lemma~\ref{A:lem:A9P} with $N=x$ gives $P(\Tr(xB))=\mu^2w_1=0$. Let $\varepsilon=0$. At the~$x_i$ we have $v=\mu x^{-3}$, so
$\kappa=1+v^3$ is $1+\mu^3x^{-9}$. By~\eqref{A:A9:eq:q},
$$
q_{-1}=q_{-2}=q_{-4}=1,\quad q_{-3}=q_{-5}=1+\mu^{-1},\quad q_{-6}=1+\mu^{-2},\quad q_{-7}=1+\mu^{-1}+\mu^{-2},\quad q_4=0 .
$$
So $a=q_2+\mu^3q_{-7}=\mu+\mu^2+\mu^3$ and $b=q_4+\mu^3q_{-5}=\mu^2+\mu^3$ in Lemma~\ref{A:lem:A9P}, and $P(\Tr(xB))=a^2+\mu a+b=\mu^2+\mu^6$.

\emph{Step 5: conclusion.} For A9a $(\varepsilon=1,\ \tau^*=0)$: $\Tr(xB)\in\F_2[[\mu]]$ and $P(\Tr(xB))=0$, so $\Tr(xB)=0$, and by~\eqref{A:A9:eq:TrL}
$\Tr(xY)=\Tr(x^2\bar L)+\Tr(xB)=e$. Lemma~\ref{A:lem:A9crit} gives the law.

For A9c $(\varepsilon=0,\ \tau^*=x^4+x^7)$: let $\rho=\rho_*+4(x^4+x^7)$. By Lemma~\ref{A:lem:tau2}, $\rho$ satisfies~\eqref{A:A9:eq:hyp}, and its series is
$Y+f$, where $Y$ is that of~$\rho_*$ and $f+f^2=M/(1+x)$. Here $B_\tau=x^3$, $a=x^2$, $A=x$ and $C=0$ in Lemma~\ref{A:lem:tau2}(c) (we write $B_\tau$ for its~$B$),
so $M=x^2+x^3+x^6$. By Lemma~\ref{A:lem:A9P}, $P(\Tr(xf))=\mu^2(w_2+w_3+w_6)=\mu^2+\mu^6=P(\Tr(xB))$. So $\Tr(x(B+f))=0$, and the trace of $x(Y+f)$ is
$\Tr(x^2\bar L)=e$. Lemma~\ref{A:lem:A9crit} gives the law.

\begin{Lemma}[comparison]\label{A:lem:A9twist}
Let $\rho,\rho'\in\Z[x]$ with $\rho(0)=\rho'(0)=1$ and $\bar\rho=\bar\rho'=1+x^2$ satisfy~\eqref{A:eq:twist}, and suppose that~\eqref{A:A9:eq:hyp} holds for~$\rho$. Then it holds for~$\rho'$, and
the law~\eqref{A:A51:eq:law} holds for~$\rho'$ and every $n\ge1$ if and only if it does for~$\rho$.
\end{Lemma}

\begin{proof}
By~\eqref{A:eq:twistPsi}, $\widetilde\Psi'\equiv\widetilde\Psi+2x\widetilde\Psi-(u+2)\pmod4$, where $u+2$ is even. This gives~\eqref{A:A9:eq:hyp} for~$\rho'$, and the series $\bar\Delta$ of $\rho$ and of~$\rho'$
differ by $x\bar L(x^2)$, which has only odd powers of~$x$, and by a constant. So the coefficients of index $4k+2$ are the same, that is, the series $Y$ of $\rho$ and of $\rho'$ are equal, and
Lemma~\ref{A:lem:A9crit} gives the result.
\end{proof}

\emph{A9b and A9d.} Modulo~$8$ we have
$$
\begin{aligned}
(1-2x)(1+x^2+2x^3+2x^4)&\equiv(1-2x^2)(1+2x-x^2)+4(x+x^2+x^3+x^4+x^5),\\
(1-2x)(1+2x+x^2+2x^3+2x^4)&\equiv(1-2x^2)(1-x^2)+4(x^4+x^5),
\end{aligned}
$$
So~\eqref{A:eq:twist} holds with $\rho'=1+x^2+2x^3+2x^4+4(x+x^2+x^3+x^4+x^5)$ and $\rho=1+2x-x^2$ (A9a), and with
$\rho'=1+2x+x^2+2x^3+2x^4+4(x^5+x^7)$ and $\rho=1-x^2+4(x^4+x^7)$ (A9c). By Lemma~\ref{A:lem:A9twist} the law for~$\rho'$ follows from that for~$\rho$.

\subsubsection{A10: the law \texorpdfstring{$n-2+[\,n\equiv0,1\ (8)\,]$}{n-2+[n = 0,1 mod 8]}}

Put $\omega(S)=\bigl(S^{[0]}\bigr)^{[1]}=\sum_kS_{4k+2}\,x^k$ for $S=\sum_kS_kx^k\in\F_2((x))$. The maps $S\mapsto S^{[i]}$ are additive, $(T^2S)^{[i]}=T\,S^{[i]}$,
$(xS)^{[0]}=xS^{[1]}$ and $(xS)^{[1]}=S^{[0]}$. Define $q_m\in\F_2[\mu,\mu^{-1}]$ for $m\in\Z$ by
\begin{equation}\label{A:A10:eq:q}
q_0=q_1=q_2=0,\qquad q_3=\mu,\qquad q_{m+4}=\mu\,(q_{m+1}+q_m)\quad(m\in\Z).
\end{equation}
Thus $q_{-1}=q_{-2}=q_{-3}=q_{-4}=1$, and for $m\ge1$, $q_m$ is a polynomial in~$\mu$ divisible by $\mu^{\lceil m/4\rceil}$; $q_4=q_5=0$ and $q_6=\mu^2$.
Here $\bar\rho=1+x^2$, and we use~\eqref{A:eq:twografts} and~\eqref{A:eq:HLgen}.

Let $P\in\F_2[[x]]$ be the solution of
\begin{equation}\label{A:A10:eq:P}
x^4P^2=(1+x)^2\,(P+1+x) .
\end{equation}
It is unique, since the difference of two solutions is $0$ or $(1+x)^2/x^4\notin\F_2[[x]]$, and $P=1+x+x^4+x^{12}+x^{14}+\cdots$. We write~\eqref{A:A10:eq:P} as $(1+x)^2P=(1+x)^3+(x^2P)^2$ and apply
$S\mapsto S^{[1]}$: as $(1+x)^3=1+x+x^2+x^3$, we get $(1+x)P^{[1]}=1+x$. So $P^{[1]}=1$: the only odd power of $x$ in $P$ is~$x$. Put
\begin{equation}\label{A:A10:eq:w}
w=\frac{x^4P}{(1+x)^2}\in x^4\F_2[[x]],\qquad\text{so that}\qquad w+w^2=\frac{x^4}{1+x},\qquad w=\sum_{k\ge0}\Bigl(\frac{x^4}{1+x}\Bigr)^{2^k}.
\end{equation}

Let $\Gamma,\Gamma_1\in\Z[[x]]$ be the solutions of
\begin{equation}\label{A:A10:eq:Gamma}
x^4\Gamma^2+(1-x^2)\,\Gamma=1+x-x^2-x^3,\qquad x^4\Gamma_1^2+(1+x^2-2x^4+2x^5)\,\Gamma_1=1-x+x^2-x^3+2x^5 ,
\end{equation}
which determine their coefficients one after the other. Modulo~$2$ both equations are~\eqref{A:A10:eq:P}, so $\bar\Gamma=\bar\Gamma_1=P$. We claim that
\begin{equation}\label{A:A10:eq:cf}
\Gamma_1=\cfrac1{1+x+\cfrac{x^2}{1-x+\cfrac{x^2}{1-\cfrac{x^2}{1-x+\cfrac{x^2}{1+x-\cfrac{x^4}{1+x^2+x^4\Gamma_1}}}}}} .
\end{equation}
Let $D=1+x^2+x^4\Gamma_1$. We clear the denominators from the bottom to the top. The successive numerators are
$$
\begin{gathered}
(1+x)D-x^4,\qquad D-x^4+x^5,\qquad (1-x^2-x^3)D-x^4+x^5+x^6,\\
A=(1-x+x^4)D-x^4+2x^5-x^6,\qquad B=D-x^4+x^5+x^8,
\end{gathered}
$$
and the right-hand side of~\eqref{A:A10:eq:cf} is $A/B$. The equation $\Gamma_1B=A$ is the second equation of~\eqref{A:A10:eq:Gamma}.

\emph{The trace.} Let $V=(1+y)^2x^4+y(1+x)$. As $V'=y\ne0$, $V$ has four distinct roots $x_1,\dots,x_4$. They are the roots of
\begin{equation}\label{A:A10:eq:roots}
x^4=\mu\,(1+x),
\end{equation}
so they are not zero, and $\operatorname{val}(x_i)\ge1/4$ by Lemma~\ref{A:lem:resgen}. For $S\in\F_2((x))$ put $\Tr(S)=\sum_iS(x_i)$. The map $\Tr$ is additive, $\Tr(S^2)=\Tr(S)^2$ and
$\Tr(\mu S)=\mu\Tr(S)$. The elementary symmetric functions of the $x_i$ are $0,0,\mu,\mu$, so by Newton's formulas $\Tr(x^m)=q_m$ for $0\le m\le3$, hence for every $m\in\Z$ by~\eqref{A:A10:eq:roots}
and~\eqref{A:A10:eq:q}; in particular $q_{2m}=q_m^2$. As $1/(1+x)=\mu x^{-4}$ at the~$x_i$,
\begin{equation}\label{A:A10:eq:Trq}
\Tr\Bigl(\frac{x^m}{1+x}\Bigr)=\mu\,q_{m-4}\qquad(m\in\Z),\qquad\text{and}\qquad S\in\F_2[[x]]\ \Longrightarrow\ \Tr(S)\in\mu\,\F_2[[\mu]] .
\end{equation}
By~\eqref{A:A10:eq:w} and~\eqref{A:A10:eq:roots}, $w(x_i)=\sum_k\mu^{2^k}=e$ for $i=1,\dots,4$, because $e+e^2=\mu$ and this equation has only one solution in $y\F_2[[y]]$. Hence
\begin{equation}\label{A:A10:eq:Trw}
\Tr(w)=4e=0,\qquad\Tr\Bigl(\frac wx\Bigr)=e\,q_{-1}=e .
\end{equation}
Finally, the map $\pi(v)=v+v^2$ is additive, and it is injective on $\mu\,\F_2[[\mu]]$, since $v+v^2=0$ implies $v\in\{0,1\}$.

\emph{The hypothesis.} The hypothesis will be
\begin{equation}\label{A:A10:eq:hyp}
\widetilde\Psi\equiv\Gamma\pmod2 .
\end{equation}
When it holds, we write
\begin{equation}\label{A:A10:eq:Y}
\widetilde\Psi=\Gamma+2\Delta=\Gamma_1+2\Delta_1\quad(\Delta,\Delta_1\in R[[x]]),\qquad Y=x\,\omega(\bar\Delta),\qquad Y_1=x\,\omega(\bar\Delta_1) .
\end{equation}
So the coefficient of $x^{k+1}$ in~$Y$ is that of $x^{4k+2}$ in~$\bar\Delta$.

\begin{Lemma}[criterion]\label{A:lem:A10crit}
Suppose that~\eqref{A:A10:eq:hyp} holds. Then $\Tr(Y_1)=\Tr(Y)$, the law~\eqref{A:A51:eq:law} holds for every $n\ge1$ if and only if $\Tr(Y)=e$.
\end{Lemma}

\begin{proof}
\emph{The two series.} Write $\Gamma_1=\Gamma+2\Xi$, so that $\Delta=\Delta_1+\Xi$. We subtract the two equations~\eqref{A:A10:eq:Gamma}. As $\Gamma_1^2\equiv\Gamma^2\pmod4$, a division by~$2$ gives
$(1+x^2)\bar\Xi=x+x^2+x^5+(x^2+x^4+x^5)P$, that is, by~\eqref{A:A10:eq:w},
$$
\bar\Xi=\frac{x+x^2+x^5}{(1+x)^2}+\Bigl(\frac1{x^2}+1+x\Bigr)w .
$$
From $w=w^2+(x^4+x^5)/(1+x)^2$ we get $w^{[0]}=w+x^2/(1+x)$ and $w^{[1]}=x^2/(1+x)$. Hence
$$
\bar\Xi^{[0]}=\frac x{1+x}+\Bigl(\frac1x+1\Bigr)w^{[0]}+x\,w^{[1]}=\frac x{1+x}+\Bigl(\frac1x+1\Bigr)w+x+\frac{x^3}{1+x} .
$$
Here $x/(1+x)=(x+x^2)/(1+x)^2$ and $x^3/(1+x)=(x^3+x^4)/(1+x)^2$, and $(\frac1x+1)w=\frac1{x^2}(x+x^2)w$. So
$$
\omega(\bar\Xi)=\frac1{1+x}+\frac x{1+x}+1+\frac1x\bigl(w^{[0]}+xw^{[1]}\bigr)=1+1+\frac1x\Bigl(w+\frac{x^2+x^3}{1+x}\Bigr)=x+\frac wx ,
$$
and $Y=Y_1+x^2+w$. By~\eqref{A:A10:eq:Trw}, $\Tr(Y)=\Tr(Y_1)+q_2=\Tr(Y_1)$.

\emph{The H-fraction.} Modulo~$4$ we may replace $\widetilde\Psi$ by a series of $\Z[[x]]$. We iterate~\eqref{A:A10:eq:cf}. Modulo~$2$ this gives the H-fraction of $\widetilde\Psi$: all $v_j=1$, and
$$
\begin{gathered}
(k_j)_{j\ge0}=(0,0,0,0,0,2)^*,\qquad(k_{j-1}+k_j+2)_{j\ge1}=(2,2,2,2,4,4)^*,\\
(U_j)_{j\ge1}=(1+x,1+x,1,1+x,1+x,1+x^2)^* .
\end{gathered}
$$
Over~$\Z$ it is a lift of it. So $s_{6i+r}=8i+r$ for $0\le r\le5$, and $H_m(\widetilde\Psi)$ is a $2$-adic unit if and only if $m\equiv0,1,\dots,5\pmod8$. With $m=n-2$ in~\eqref{A:eq:HLgen}, and
$H_1(G)=1$, this gives the law for $n=1$ and for the $n$ with $H_{n-2}(\widetilde\Psi)$ a unit. By Lemma~\ref{A:lem:mod4} for the index $6i+5$, where $s_{6i+5}=8i+5$ and $k_{6i+5}=2$,
$$
H_{8i+6}(\widetilde\Psi)\equiv H_{8i+7}(\widetilde\Psi)\equiv2D_i\pmod4,\qquad D_i=[x^{8i+5}]\bigl(Q_{6i+5}\,\bar\Delta_1^{[0]}\bigr)\in\F_2\qquad(i\ge0),
$$
so the law holds for every $n\ge1$ if and only if $D_i=1$ for every $i\ge0$.

\emph{The denominators.} We have $Q_0=1$, $Q_1=1+x$, $Q_2=1$, $Q_3=1+x^2+x^3$, $Q_4=1+x+x^4$ and $Q_5=1$. Put $K=Q_{6i+5}$, $L=Q_{6i+4}$ and $M=Q_{6i+6}=(1+x^2)K+x^4L$. The recurrence gives successively
$$
\begin{aligned}
Q_{6i+7}&=(1+x)M+x^4K,&Q_{6i+8}&=M+(x^4+x^5)K,\\
Q_{6i+9}&=(1+x^2+x^3)M+(x^4+x^5+x^6)K,&Q_{6i+10}&=(1+x+x^4)M+(x^4+x^6)K,\\
Q_{6i+11}&=M+(x^4+x^5+x^8)K .
\end{aligned}
$$
Hence
$$
Q_{6i+11}=(1+x^2+x^4+x^5+x^8)K+x^4L,\qquad Q_{6i+10}=(1+x+x^2+x^3)K+(x^4+x^5+x^8)L .
$$
The matrix of this system has the trace $1+x^2$ and the determinant $x^{16}$. So $Q_{6i+5}=K_i(x^2)$, where $K_{i+2}=(1+x)K_{i+1}+x^8K_i$, $K_0=1$, and $K_1=1+x$ since
$Q_{11}=(1+x^2+x^4+x^5+x^8)+x^4(1+x+x^4)=1+x^2$. Therefore
$$
\sum_{i\ge0}K_i(x)\,t^i=\frac1{1+(1+x)t+x^8t^2} .
$$

\emph{The generating function.} Since $8i+5$ is odd and $\bar\Delta_1^{[0]}=(\cdots)^2+x\,\omega(\bar\Delta_1)(x^2)$, we have $D_i=[x^{4i+2}]\bigl(K_i\,\omega(\bar\Delta_1)\bigr)=[x^{4i+3}](K_iY_1)$. We put
$t=y/x^4$ and obtain, in $\F_2((x))[[y]]$,
$$
\sum_{i\ge0}D_i\,y^i=[x^3]\,\frac{x^4\,Y_1(x)}{V(x)}=[x^{-1}]\,\frac{Y_1(x)}{V(x)}=\frac{\Tr(Y_1)}y,
$$
by Lemma~\ref{A:lem:resgen}, since $V'=y$. All the $D_i$ are equal to~$1$ if and only if this is $1/(1+y)$, that is, $\Tr(Y_1)=e$; and $\Tr(Y_1)=\Tr(Y)$.
\end{proof}

\begin{Lemma}[comparison]\label{A:lem:A10twist}
Let $\rho,\rho'\in\Z[x]$ with $\rho(0)=\rho'(0)=1$ and $\bar\rho=\bar\rho'=1+x^2$ satisfy~\eqref{A:eq:twist}, and suppose that~\eqref{A:A10:eq:hyp} holds for~$\rho$. Then it holds for~$\rho'$, and
the law~\eqref{A:A51:eq:law} holds for~$\rho'$ and every $n\ge1$ if and only if it does for~$\rho$.
\end{Lemma}

\begin{proof}
By~\eqref{A:eq:twistPsi}, $\widetilde\Psi'\equiv\widetilde\Psi+2x\widetilde\Psi-(u+2)\pmod4$, where $u+2$ is even. This gives~\eqref{A:A10:eq:hyp} for~$\rho'$, and $\bar\Delta'=\bar\Delta+xP+c$ with a
constant $c\in\F_2$. The constant does not contribute to~$Y'$. The coefficient of $x^{4k+2}$ in $xP$ is that of $x^{4k+1}$ in~$P$; as the only odd power of~$x$ in~$P$ is~$x$, it is $1$ for $k=0$
and $0$ for $k\ge1$. Hence $Y'=Y+x$, and $\Tr(Y')=\Tr(Y)+q_1=\Tr(Y)$. Lemma~\ref{A:lem:A10crit} gives the result.
\end{proof}

\emph{A10a.} $\rho_*=\rho_0=1+x^2+2x^4+2x^5$. In Steps 1 to~4 the series $G$, $f_1$, $\widetilde\Psi$, $\Delta$, $Y$ and the constants $p$, $u$ belong to~$\rho_0$.

\emph{Step 1: the two grafts.} Here $c_1=0$ and $1/G=1-x^2f_1$. Inserting this in $1/G(x^2)=\rho_0(x)/G(x)$ we get
$$
\rho_0(x)\,f_1(x)=1+2x^2+2x^3+x^2f_1(x^2).
$$
So $f_1$ has no term in~$x$, $p=1$, $u=0$, and $T:=1/f_1=1-2x^2\Phi$ with $\Phi=\widetilde\Psi\in\Z[[x]]$. We multiply the equation by $T(x)T(x^2)$:
$$
T(x)\bigl((1+2x^2+2x^3)\,T(x^2)+x^2\bigr)=\rho_0(x)\,T(x^2).
$$
We insert $T=1-2x^2\Phi$ in the first factor. Since $(1+2x^2+2x^3)-\rho_0=x^2(1+2x-2x^2-2x^3)$, a division by~$x^2$ gives
$2\Phi(x)\bigl((1+2x^2+2x^3)T(x^2)+x^2\bigr)=1+(1+2x-2x^2-2x^3)\,T(x^2)$. With $T(x^2)=1-2x^4\Phi(x^2)$ on the right and a division by~$2$, we obtain the exact equation
\begin{equation}\label{A:A10a:eq:Phi}
\Phi(x)\bigl((1+2x^2+2x^3)\,T(x^2)+x^2\bigr)=1+x-x^2-x^3-(1+2x-2x^2-2x^3)\,x^4\,\Phi(x^2).
\end{equation}
Modulo~$2$ it is $(1+x^2)\bar\Phi+x^4\bar\Phi^2=(1+x)^3$, that is~\eqref{A:A10:eq:P}. So $\bar\Phi=P$, and $\rho_0$ satisfies~\eqref{A:A10:eq:hyp}. We write $\Phi=\Gamma+2\Delta$.

\emph{Step 2: the series $\beta$.} Let $\beta=\bigl(\Gamma(x)^2-\Gamma(x^2)\bigr)/2\in\Z[[x]]$, $b=1-x^2$ and $c=1+x-x^2-x^3$. We square $b\Gamma=c-x^4\Gamma^2$, and subtract the equation
$b(x^2)\Gamma(x^2)=c(x^2)-x^8\Gamma(x^2)^2$. As $\Gamma^4\equiv\Gamma(x^2)^2\pmod4$, this gives
$$
2b^2\beta+\bigl(b^2-b(x^2)\bigr)\Gamma(x^2)\equiv c^2-c(x^2)-2x^4c\,\Gamma^2+2x^8\Gamma^4\pmod4 .
$$
Here $b^2-b(x^2)=-2x^2+2x^4$ and $c^2-c(x^2)=2(x-x^2-2x^3+x^5+x^6)$. We divide by~$2$ and reduce modulo~$2$:
$$
(1+x)^4\bar\beta=x(1+x)^5+x^2(1+x)^2P^2+x^4(1+x)^3P^2+x^8P^4 .
$$
By~\eqref{A:A10:eq:P}, $x^8P^4=(1+x)^4P^2+(1+x)^6$. We divide by $(1+x)^4$, multiply by~$x^4$, and replace $x^4P^2$ by $(1+x)^2A$, where $A=P+1+x$.
As $x(1+x)+(1+x)^2=1+x$, the result is
\begin{equation}\label{A:A10a:eq:beta}
x^4\bar\beta=x^4(1+x)+x^2A+x^4(1+x)\,A+(1+x)^2A .
\end{equation}

\emph{Step 3: the equation of~$\bar\Delta$.} We insert $\Phi=\Gamma+2\Delta$ and $\Phi(x^2)=\Gamma^2-2\beta+2\Delta(x^2)$ in~\eqref{A:A10a:eq:Phi}, taken modulo~$4$. On the left, the factor of $\Phi$ is
$\equiv1-x^2+2x^3-2x^4\Phi(x^2)$. So
\begin{multline*}
(1-x^2)\Gamma+2x^3\Gamma-2x^4\Gamma^3+2(1+x^2)\Delta\\
\equiv c-x^4\Gamma^2+2x^4\beta-2x^4\Delta^2-2(x+x^2+x^3)\,x^4\Gamma^2\pmod4 .
\end{multline*}
By~\eqref{A:A10:eq:Gamma} the terms without a factor~$2$ cancel. We divide by~$2$ and reduce modulo~$2$; by~\eqref{A:A10:eq:P} this gives
$$
(1+x)^2\bar\Delta+x^4\bar\Delta^2=x^3P+(1+x)^2PA+x^4\bar\beta+(x+x^2+x^3)(1+x)^2A .
$$
We insert $P=A+1+x$ and~\eqref{A:A10a:eq:beta}. The coefficient of $A$ on the right-hand side is
$$
x^3+(1+x)^3+x^2+x^4(1+x)+(1+x)^2+(x+x^2+x^3)(1+x^2)=0 ,
$$
since the sum of the first five terms is $x+x^2+x^4+x^5$, and this is the last term. The terms without~$A$ are $x^3(1+x)+x^4(1+x)=x^3(1+x)^2$. What remains is
$(1+x)^2A^2+x^3(1+x)^2$, and after division by $(1+x)^2$
\begin{equation}\label{A:A10a:eq:Delta}
\bar\Delta+\Bigl(\frac{x^2\bar\Delta}{1+x}\Bigr)^2=A^2+x^3 .
\end{equation}

\emph{Step 4: the series $Y$.} The two squares in~\eqref{A:A10a:eq:Delta} have only even powers of~$x$. The maps $S\mapsto S^{[1]}$ and $S\mapsto S^{[0]}$ give
$$
\bar\Delta^{[1]}=x,\qquad\bar\Delta^{[0]}=\frac{x^2\bar\Delta}{1+x}+A .
$$
As the only odd power of $x$ in $P$ is~$x$, $A$ has only even powers of~$x$, so $A^{[1]}=0$. Next, $x^2\bar\Delta/(1+x)=x^2(1+x)\bar\Delta/(1+x)^2$ and
$\bigl((1+x)\bar\Delta\bigr)^{[1]}=\bar\Delta^{[1]}+\bar\Delta^{[0]}$. Hence
$$
Y=x\,\omega(\bar\Delta)=\frac{x^2}{1+x}\bigl(\bar\Delta^{[1]}+\bar\Delta^{[0]}\bigr)=\frac{x^3+x^2A}{1+x}+E,\qquad E=\frac{x^4\bar\Delta}{(1+x)^2} .
$$
We multiply~\eqref{A:A10a:eq:Delta} by $x^4/(1+x)^2$ and get $E+E^2=(x^4A^2+x^7)/(1+x)^2$. In $Y+Y^2$ the terms in $A^2$ cancel, and
$$
Y+Y^2=\frac{x^2A}{1+x}+\frac{x^3}{1+x}+\frac{x^6+x^7}{(1+x)^2}=\frac{x^2A}{1+x}+\frac{x^3(1+x^3)}{1+x}=\frac{x^2P}{1+x}+x^2+x^3+x^4+x^5 .
$$
On the other hand, \eqref{A:A10:eq:w} gives
$$
\frac wx+\Bigl(\frac wx\Bigr)^2=\Bigl(\frac1x+\frac1{x^2}\Bigr)w+\frac1{x^2}\cdot\frac{x^4}{1+x}=\frac{x^2P}{1+x}+\frac{x^2}{1+x} .
$$
So the series $B=Y+w/x\in x\F_2[[x]]$ satisfies
$$
B+B^2=x^2+x^3+x^4+x^5+\frac{x^2}{1+x} .
$$
By~\eqref{A:A10:eq:Trq}, $\pi(\Tr(B))=q_2+q_3+q_4+q_5+\mu\,q_{-2}=\mu+\mu=0$, so $\Tr(B)=0$. With~\eqref{A:A10:eq:Trw},
\begin{equation}\label{A:A10a:eq:base}
\Tr(Y)=\Tr\Bigl(\frac wx\Bigr)+\Tr(B)=e\qquad\text{for }\rho_0=1+x^2+2x^4+2x^5 .
\end{equation}
So $\Tr(Y)=e$, and Lemma~\ref{A:lem:A10crit} gives the law.

\emph{A10c.} $\rho_*=1-x^2+2x^3+2x^5+4(x^5+x^{11})$. Let $\rho_c=(1-x^2)(1+2x^3)=1-x^2+2x^3-2x^5$; in Steps 1 to~6 a star marks what belongs to~$\rho_c$.

\emph{Step 1: the factor $1-x^2$.} We have $1/\prod_{k\ge0}(1-x^{2^k})=1+x/T(x)$ with $T(0)=1$. The equation $1+x^2/T(x^2)=(1-x)\bigl(1+x/T(x)\bigr)$, multiplied by $T(x)T(x^2)/x$, is
$xT(x)+T(x)T(x^2)=(1-x)T(x^2)$. Modulo~$2$ its solution is $\bar T=1$, so $T=1-2x\varphi$ with $\varphi\in\Z[[x]]$. We insert this and divide by~$2x$:
\begin{equation}\label{A:A10c:eq:phi}
(1+x)\,\varphi(x)=1-x^2\varphi(x^2)+2x^2\varphi(x)\varphi(x^2) .
\end{equation}
Let $F=\bar\varphi$. Then $x^2F^2=1+(1+x)F$, so there is $\chi\in\Z[[x]]$ with
\begin{equation}\label{A:A10c:eq:chi}
x^2\varphi^2=1-(1+x)\varphi+2\chi .
\end{equation}
We claim that
\begin{equation}\label{A:A10c:eq:chibar}
(1+x)^2\,\bar\chi+x^2\bar\chi^2=(1+x)^3F^2+1+x+x^2 .
\end{equation}
By~\eqref{A:A10c:eq:phi} and~\eqref{A:A10c:eq:chi}, $x^2\varphi(x^2)\,(1-2\varphi)=x^2\varphi^2-2\chi$, hence $x^2\varphi(x^2)\equiv x^2\varphi^2+2x^2\varphi^3-2\chi\pmod4$. By~\eqref{A:A10c:eq:chi} at~$x^2$,
$x^4\varphi(x^2)^2\equiv1-(1+x^2)\varphi(x^2)+2\chi^2\pmod4$; and the left-hand side is $\equiv(x^2\varphi^2)^2\equiv\bigl(1-(1+x)\varphi\bigr)^2\pmod4$. We multiply by~$x^2$ and replace $x^2\varphi(x^2)$ by its value:
$$
x^2\bigl(1-(1+x)\varphi\bigr)^2\equiv x^2-(1+x^2)(x^2\varphi^2+2x^2\varphi^3-2\chi)+2x^2\chi^2\pmod4 .
$$
We collect the terms and divide by~$2$:
$(1+x)^2\bar\chi+x^2\bar\chi^2=(1+x+x^2)\,x^2F^2+x^2(1+x)F+(1+x^2)\,x^2F^3$. With $x^2F^2=1+(1+x)F$ and $x^2F^3=F+(1+x)F^2$, the coefficient of $F$ on the right is
$(1+x+x^2)(1+x)+x^2(1+x)+(1+x^2)=0$, and~\eqref{A:A10c:eq:chibar} follows.

\emph{Step 2: the factor $1+2x^3$.} Put $\Theta=\sum_{k\ge0}x^{3\cdot2^k}$ and $\varepsilon=\sum_{0\le i<j}x^{3\cdot2^i+3\cdot2^j}$. Then $\Theta^2=\Theta-x^3+2\varepsilon$, and
$\prod_{k\ge0}(1+2x^{3\cdot2^k})\equiv1+2\Theta+4\varepsilon\pmod8$. Its inverse is $\equiv1-2\Theta-4\varepsilon+4\Theta^2\equiv1+2\Theta+4x^3+4\varepsilon$. Write $\varphi_2=\varphi(x^2)$; by Step~1,
$1/\prod_{k\ge1}(1-x^{2^k})=1+x^2/(1-2x^2\varphi_2)$. So
$$
\frac1{G_*}\equiv(1+x^2+2x^4\varphi_2+4x^6\varphi_2^2)(1+2\Theta+4x^3+4\varepsilon)\pmod8 .
$$

\emph{Step 3: the two grafts.} By~\eqref{A:eq:twografts}, $c_1=0$ and $f_{1*}\equiv-(1+2\alpha+4g)\pmod8$, where
$$
\alpha=x^2\varphi_2+\frac{(1+x^2)\Theta}{x^2},\qquad g=x^4\varphi_2^2+x^2\varphi_2\Theta+\frac{(1+x^2)(x^3+\varepsilon)}{x^2} .
$$
Both are $x+O(x^2)$. So $p_*\equiv-1$ and $p_*/f_{1*}\equiv1-2\alpha+4(g+\alpha^2)\pmod8$. The terms of degree at least~$2$ give
\begin{equation}\label{A:A10c:eq:Psi}
\widetilde\Psi_*\equiv\mathcal N+2\,\frac{g+x+\alpha^2}{x^2}\pmod4,\qquad\mathcal N=\frac{\alpha-x}{x^2}=\varphi_2+\frac{(1+x^2)\Theta-x^3}{x^4}\in\Z[[x]] .
\end{equation}

\emph{Step 4: comparison of $\mathcal N$ and $\Gamma_1$.} Let $\Pi(X)=x^4X^2+(1+x^2-2x^4+2x^5)X-1+x-x^2+x^3-2x^5$, so that $\Pi(\Gamma_1)=0$. We compute $\Pi(\mathcal N)$ modulo~$4$, with
$x^4\varphi_2^2=1-(1+x^2)\varphi_2+2\chi(x^2)$, from~\eqref{A:A10c:eq:chi}, and $\Theta^2=\Theta-x^3+2\varepsilon$. The result is $\Pi(\mathcal N)\equiv2r$, where, with $\vartheta=\bar\Theta$ and $\bar\varphi_2=F^2$,
\begin{multline*}
r=(x^3+x^4+x^5)F^2+(1+x^2)F^2\vartheta+\bar\chi^2+\frac{(1+x^2)(1+x^2+x^3+x^4+x^5)}{x^4}\,\vartheta\\
+\frac{(1+x^4)\bar\varepsilon}{x^4}+\frac1x+x+x^3+x^4+x^5 .
\end{multline*}
Indeed the terms in $\varphi_2$ alone have the sum $(-2x^4+2x^5)\varphi_2-2x^3\varphi_2$; those in $\Theta$ alone have the coefficient $\frac{1+x^2}{x^4}\bigl((1+x^2)-2x^3+(1+x^2-2x^4+2x^5)\bigr)$; and those without
$\varphi_2,\Theta,\chi,\varepsilon$ are
$$
x-x^2+x^3-2x^5+\frac{x^6-x^3(1+x^2)^2-x^3(1+x^2-2x^4+2x^5)}{x^4}\equiv2\Bigl(\frac1x+x+x^3+x^4+x^5\Bigr)\pmod4 .
$$
In particular $\bar{\mathcal N}$ is a root of $\bar\Pi$ in $\F_2[[x]]$, so $\bar{\mathcal N}=P$ by the uniqueness in~\eqref{A:A10:eq:P}; by~\eqref{A:A10c:eq:Psi}, $\rho_c$ satisfies~\eqref{A:A10:eq:hyp}.
Write $\mathcal N=\Gamma_1+2\xi$. Then $\Pi(\mathcal N)-\Pi(\Gamma_1)\equiv2(1+x^2)\xi\pmod4$, so $\bar\xi=r/(1+x^2)$, and $\bar\Delta_{1*}=\bar\xi+(\bar g+x+\bar\alpha^2)/x^2$. As $\vartheta^2=\vartheta+x^3$,
$$
\frac{\bar g+x+\bar\alpha^2}{x^2}=F^2\vartheta+\frac{(1+x^2)\bar\varepsilon}{x^4}+x+\frac{(1+x^4)(\vartheta+x^3)}{x^6} .
$$
In the sum $F^2\vartheta$ and $\bar\varepsilon$ disappear:
\begin{equation}\label{A:A10c:eq:Delta}
\bar\Delta_{1*}=\frac{1+x^2+x^5+x^6+x^7}{x^6}\,\vartheta+\frac{(x^3+x^4+x^5)F^2+\bar\chi^2}{1+x^2}+\frac{x^{-1}+x+x^3+x^4+x^5}{1+x^2}+x+\frac{1+x^4}{x^3} .
\end{equation}

\emph{Step 5: the series $Y_{1*}=x\,\omega(\bar\Delta_{1*})$.} We apply $S\mapsto S^{[0]}$, then $S\mapsto S^{[1]}$, to each term of~\eqref{A:A10c:eq:Delta}.
\begin{itemize}
\item From $\vartheta=\vartheta^2+x^3$ we get $\vartheta^{[0]}=\vartheta$ and $\vartheta^{[1]}=x$. So the first map gives $(1+x+x^3)\vartheta/x^3+(x+x^2)$, and the second one gives $\vartheta/x^2+(1+x)+1=\vartheta/x^2+x$.
\item The term in $F^2$ gives $x^2F/(1+x)=x^2(1+x)F/(1+x)^2$, then $0$, because $(1+x)F=1+x^2F^2$ has only even powers of~$x$.
\item The term $\bar\chi^2/(1+x^2)$ gives $\bar\chi/(1+x)=(1+x)\bar\chi/(1+x)^2$, then $(\bar\chi^{[0]}+\bar\chi^{[1]})/(1+x)$. The two maps applied to~\eqref{A:A10c:eq:chibar} give
$(1+x)\bar\chi^{[0]}+x\bar\chi=(1+x)F+1+x$ and $(1+x)\bar\chi^{[1]}=(1+x)F+1$, since $(1+x)^3F^2=(1+x)\bigl((1+x)F\bigr)^2$. The sum is $(1+x)(\bar\chi^{[0]}+\bar\chi^{[1]})=x+x\bar\chi$. So this term gives $x(1+\bar\chi)/(1+x)^2$.
\item In the rational terms only $x^4/(1+x^2)$ has even powers of~$x$. It gives $x^2/(1+x)=(x^2+x^3)/(1+x)^2$, then $x/(1+x)$.
\end{itemize}
Therefore
\begin{equation}\label{A:A10c:eq:Y}
Y_{1*}=\frac\vartheta x+x^2+\frac{x^2}{1+x}+\frac{x^2(1+\bar\chi)}{(1+x)^2} .
\end{equation}

\emph{Step 6: the trace.} Let $h\in x\F_2[[x]]$ be the series with $h+h^2=x^3/(1+x)$. As $\vartheta+\vartheta^2=x^3$ is the sum of $x^3/(1+x)$ and $x^4/(1+x)$, we have $\vartheta=h+w$, by~\eqref{A:A10:eq:w}.
Next, $x^2F=x^2+(1+x)h$: the series $h'=(x^2F+x^2)/(1+x)$ satisfies $h'+h'^2=x^3/(1+x)$ by $x^2F^2=1+(1+x)F$, and $h'(0)=0$. Put $C=Y_{1*}+w/x$. By~\eqref{A:A10:eq:Trw},
\begin{equation}\label{A:A10c:eq:TrC}
\Tr(Y_{1*})=e+\Tr(C),\qquad C=\frac hx+\frac{x^2\bar\chi}{(1+x)^2}+x^2+\frac{x^2}{1+x}+\frac{x^2}{(1+x)^2} .
\end{equation}
We compute $C+C^2$. First, $\dfrac hx+\dfrac{h^2}{x^2}=\dfrac{1+x}{x^2}\,h+\dfrac x{1+x}$. Next, by~\eqref{A:A10c:eq:chibar},
$$
\frac{x^2\bar\chi}{(1+x)^2}+\frac{x^4\bar\chi^2}{(1+x)^4}=\frac{x^2F^2}{1+x}+\frac{x^2(1+x+x^2)}{(1+x)^4},\qquad
\frac{x^2F^2}{1+x}=\frac1{1+x}+F=\frac1{1+x}+1+\frac{1+x}{x^2}\,h .
$$
So $h$ disappears, and
$$
C+C^2=\Bigl(\frac x{1+x}+\frac1{1+x}+1\Bigr)+\frac{x^2}{(1+x)^3}+\frac{x^4}{(1+x)^4}+\zeta+\zeta^2,\qquad\zeta=x^2+\frac{x^2}{1+x}+\frac{x^2}{(1+x)^2} .
$$
The first parenthesis is~$0$. As $1/(1+x)=\mu x^{-4}$ at the~$x_i$, the trace of the rest is
$$
\mu^3q_{-10}+\mu^4q_{-12}+(q_2+\mu q_{-2}+\mu^2q_{-6})+(q_4+\mu^2q_{-4}+\mu^4q_{-12}) .
$$
From~\eqref{A:A10:eq:q}, $q_2=q_4=0$, $q_{-5}=1+\mu^{-1}$, $q_{-6}=q_{-3}^2=1$, $q_{-10}=q_{-5}^2=1+\mu^{-2}$ and $q_{-12}=q_{-6}^2=1$. The sum is
$\mu^3+\mu+\mu^4+\mu+\mu^2+\mu^2+\mu^4=\mu^3$. Hence, with Lemma~\ref{A:lem:A10crit},
\begin{equation}\label{A:A10c:eq:star}
v_*=\Tr(Y_*)+e=\Tr(Y_{1*})+e=\Tr(C)\quad\text{satisfies}\quad\pi(v_*)=\mu^3 .
\end{equation}

\emph{Step 7: conclusion.} We have $\rho_*\equiv\rho_c+4x^{11}\pmod8$. By Lemma~\ref{A:lem:tau2}, $\rho_*$ satisfies~\eqref{A:A10:eq:hyp}, and its series is
$Y=Y_*+f$ with $f\in x\F_2[[x]]$ and $f+f^2=M/(1+x)$, where $M=x^{10}+x^5$ by~\eqref{A:eq:M}. So by~\eqref{A:A10:eq:Trq} $\Tr(f)\in\mu\F_2[[\mu]]$ and
$\pi(\Tr(f))=\mu\,(q_6+q_1)=\mu^3=\pi(v_*)$. As $\pi$ is injective on $\mu\F_2[[\mu]]$, $\Tr(f)=v_*$ and $\Tr(Y)=e$. Lemma~\ref{A:lem:A10crit} gives the law.

\emph{A10b and A10d.} Modulo~$8$ we have
$$
\begin{aligned}
(1-2x)(1+2x-x^2+2x^3+2x^5)&\equiv(1-2x^2)(1+x^2+2x^4+2x^5)+4(x^2+x^3+x^4+x^7),\\
(1-2x)(1+2x+x^2+2x^4+2x^5)&\equiv(1-2x^2)(1-x^2+2x^3+2x^5)+4(x^3+x^6+x^7);
\end{aligned}
$$
indeed the differences are $4(-x^2+x^3-x^4+x^7)$ and $4(-x^3-x^6+x^7)$. So~\eqref{A:eq:twist} holds with
$\rho'=1+2x-x^2+2x^3+2x^5+4(x^2+x^3+x^4+x^7)$ and $\rho=1+x^2+2x^4+2x^5$ (A10a), and with
$\rho'=1+2x+x^2+2x^4+2x^5+4(x^3+x^5+x^6+x^7+x^{11})$ and $\rho=1-x^2+2x^3+2x^5+4(x^5+x^{11})$ (A10c). By Lemma~\ref{A:lem:A10twist} the law for~$\rho'$ follows from
that for~$\rho$.

\subsubsection{A11: the law \texorpdfstring{$n-1+[\,n\equiv3,4\ (6)\,]$}{n-1+[n = 3,4 mod 6]}}

Here $\bar\rho=1+x$ and $\tau^*=0$.

\begin{Lemma}\label{A:lem:A11graft}
Let $\rho\in\Z[x]$ with $\rho(0)=1$ and $\bar\rho=1+x$, and suppose that the H-fraction of $\bar g$ over $\F_2$ has the
exponents $(k_j)_{j\ge0}=(0,2,0,0)^*$. If $\Gamma$ is a lift of this H-fraction to~$\Z$ and $g=\Gamma+2\Delta$, then the
law~\eqref{A:A51:eq:law} holds for every $n\ge1$ if and only if
\begin{equation}\label{A:A11:eq:Di}
D_i=[x^{6i+1}]\bigl(Q_{4i+1}\,\bar\Delta^{[0]}\bigr)=1\qquad\text{for every }i\ge0 .
\end{equation}
\end{Lemma}

\begin{proof}
The indices are $s_{4i}=6i$, $s_{4i+1}=6i+1$, $s_{4i+2}=6i+4$ and $s_{4i+3}=6i+5$. So $H_m(g)$ is odd if and only if $m\equiv0,1,4,5\pmod6$; with $m=n-1$ we see that the law
remains to be proved for $n=6i+3$ and $n=6i+4$, that is $m=s_{4i+1}+1$ and $m=s_{4i+1}+2$. As $k_{4i+1}=2$, Lemma~\ref{A:lem:mod4} gives
$H_{6i+2}(g)\equiv H_{6i+3}(g)\equiv2D_i\pmod4$.
\end{proof}

\emph{A11a.} $\rho_*=\rho_0=1+x+2x^2+2x^3$, with the series $g$ of~\eqref{A:A6:eq:g}. We use the cubic trace; since $V'=(1+y)^2x^2$, Lemma~\ref{A:lem:resgen} gives
\begin{equation}\label{A:A11a:eq:res}
[x^{-1}]\,\frac{x^2S(x)}{V(x)}=\frac{\Tr(S)}{(1+y)^2}\qquad(S\in\F_2[[x]]).
\end{equation}

\emph{The criterion.} Let $\Gamma\in\Z[[x]]$ be the series defined by
\begin{equation}\label{A:A11a:eq:Gamma}
\Gamma=\cfrac1{1+x+\cfrac{x^4}{1+x+\cfrac{x^4}{1+x+\cfrac{x^2}{1+x+x^2\,\Gamma}}}} .
\end{equation}

\begin{Lemma}[criterion]\label{A:lem:A11acrit}
Let $\rho\in\Z[x]$ with $\rho(0)=1$ and $\bar\rho=1+x$, and suppose that $g\equiv\Gamma\pmod2$. Write
$$
g=\Gamma+2\Delta\quad(\Delta\in\Z[[x]]),\qquad S=\bar\Delta^{[0]},\qquad B=S^{[0]}+S^{[1]}\in\F_2[[x]].
$$
The law~\eqref{A:A51:eq:law} holds for every $n\ge1$ if and only if $\Tr(B)=1$.
\end{Lemma}

\begin{proof}
Iterating~\eqref{A:A11a:eq:Gamma} we get a continued fraction whose reduction modulo~$2$ is the H-fraction of $\bar g=\bar\Gamma$, with all $v_j=1$, all $U_j=1+x$ and
$(k_j)_{j\ge0}=(0,2,0,0)^*$; indeed the numbers $k_{j-1}+k_j+2$, $j\ge1$, are $4,4,2,2$ periodically. So $\Gamma$ is a lift of this H-fraction, and Lemma~\ref{A:lem:A11graft} applies.

\emph{The denominators.} Put $a=1+x$. We have $Q_0=1$, $Q_1=a$ and, for $i\ge0$,
$$
\begin{aligned}Q_{4i+2}&=aQ_{4i+1}+x^4Q_{4i},&Q_{4i+3}&=aQ_{4i+2}+x^4Q_{4i+1},\\
Q_{4i+4}&=aQ_{4i+3}+x^2Q_{4i+2},&Q_{4i+5}&=aQ_{4i+4}+x^2Q_{4i+3},\end{aligned}
$$
hence
$$
\begin{pmatrix}Q_{4i+5}\\ Q_{4i+4}\end{pmatrix}=\mathcal M\begin{pmatrix}Q_{4i+1}\\ Q_{4i}\end{pmatrix},\qquad
\mathcal M=\begin{pmatrix}a^4+a^2x^4+x^6&a^3x^4\\ a^3+ax^2+ax^4&a^2x^4+x^6\end{pmatrix}.
$$
The trace of $\mathcal M$ is $a^4$ and its determinant is~$x^{12}$. By the theorem of Cayley and Hamilton, $Q_{4i+9}=a^4Q_{4i+5}+x^{12}Q_{4i+1}$ for $i\ge0$. As $Q_1=a$ and
$Q_5=a^5+ax^6$, we get
$$
\sum_{i\ge0}Q_{4i+1}\,t^i=\frac{a\,(1+x^6t)}{1+a^4t+x^{12}t^2} .
$$

\emph{The residue.} We put $t=y/x^6$ in~\eqref{A:A11:eq:Di}. As $a^4=(1+x^2)^2=1+x^4$, the denominator becomes $x^{-6}\,V(x^2)$, and
$$
\sum_{i\ge0}D_i\,y^i=[x^1]\,\frac{(1+y)\,x^6\,(1+x)S}{V(x^2)}=(1+y)\,[x^0]\,\frac{x^3\,\bigl((1+x)S\bigr)^{[1]}}{V(x)} ,
$$
because $x^6/V(x^2)$ contains only even powers of~$x$. The odd part of $(1+x)S$ is $S^{[0]}+S^{[1]}=B$. By~\eqref{A:A11a:eq:res},
$$
\sum_{i\ge0}D_i\,y^i=(1+y)\,[x^{-1}]\,\frac{x^2B}{V}=\frac{\Tr(B)}{1+y} .
$$
All the $D_i$ are equal to~$1$ if and only if this is $1/(1+y)$.
\end{proof}

As before $a=1+x$. We prove that $g\equiv\Gamma\pmod2$ and $\Tr(B)=1$.

\emph{Step 1: the equation of $g$.} As $1/G=1-x+\cdots$, we have $1/G=1-x-2x^2g$. We insert this in $1/G(x^2)=\rho_0(x)/G(x)$. Since $\rho_0(1-x)=1+x^2-2x^4$, we get, after division by~$2x^2$,
\begin{equation}\label{A:A11a:eq:func}
(1+x+2x^2+2x^3)\,g(x)=1-x^2+x^2g(x^2) .
\end{equation}

\emph{Step 2: the series $\Gamma$.} With $D=a+x^2\Gamma$, \eqref{A:A11a:eq:Gamma} is
$$
\Gamma=\frac{(a^2+x^4)D+ax^2}{(a^3+2ax^4)D+a^2x^2+x^6} .
$$
We multiply by the denominator, insert~$D$ and divide by~$a$:
$$
(a^2+2x^4)\bigl(x^2\Gamma^2+a\Gamma\bigr)=a^2+x^2+x^4 .
$$
Put
\begin{equation}\label{A:A11a:eq:omega}
\omega=\frac{x^3+x^4+x^6}{(1+x)^2}=\frac{x^3}{1+x}+\frac{x^6}{(1+x)^2}\in\F_2[[x]].
\end{equation}
Then $(a^2+2x^4)(1+x^2+2\omega)\equiv a^2(1+x^2)+2x^4+2x^6+2(x^3+x^4+x^6)\equiv1+2x+2x^2+x^4=a^2+x^2+x^4\pmod4$. Therefore
\begin{equation}\label{A:A11a:eq:gam}
x^2\Gamma^2+a\Gamma\equiv1+x^2+2\omega\pmod4 .
\end{equation}
By~\eqref{A:A11a:eq:func} and~\eqref{A:A11a:eq:gam}, the reductions of $g$ and $\Gamma$ modulo~$2$ are both solutions of $aX=1+x^2+x^2X^2$ in $\F_2[[x]]$. The difference $d$ of two solutions
satisfies $(1+x)d=x^2d^2$, so $d=0$. Hence $g\equiv\Gamma\pmod2$.

We also need $\Gamma(x^2)$ modulo~$4$. Write $\Gamma(x^2)\equiv\Gamma^2-2E\pmod4$ with $E\in\F_2[[x]]$. By~\eqref{A:A11a:eq:gam}, $x^2\Gamma^2\equiv(1+x^2+2\omega)-a\Gamma$; squaring,
$x^4\Gamma^4\equiv(1+x^2)^2-2(1+x^2)a\Gamma+a^2\Gamma^2\pmod4$. We insert these in~\eqref{A:A11a:eq:gam} for $x^2$ in place of~$x$, where $\Gamma(x^2)^2\equiv\Gamma^4\pmod4$:
$$
(1+x^2)^2-2(1+x^2)a\Gamma+a^2\Gamma^2+(1+x^2)\Gamma^2-2(1+x^2)E\equiv1+x^4+2\omega^2\pmod4 .
$$
As $a^2+(1+x^2)=2(1+x+x^2)$, we may divide by~$2$. In $\F_2[[x]]$, where we write $\Gamma$ for~$\bar\Gamma$, this is $a^2E=x^2+\omega^2+a^3\Gamma+(1+x+x^2)\Gamma^2$. We multiply by $x^2$ and use
\begin{equation}\label{A:A11a:eq:quad}
x^2\Gamma^2=a^2+a\Gamma .
\end{equation}
As $x^2a^2+1+x+x^2=1+x+x^4$, this gives
\begin{equation}\label{A:A11a:eq:E}
x^2E=1+x+x^2+\frac{x^4+x^2\omega^2}{a^2}+\frac{1+x+x^4}a\,\Gamma .
\end{equation}

\emph{Step 3: the series $g$ modulo $4$.} Write $g\equiv\Gamma+2\Delta\pmod4$ with $\Delta\in\F_2[[x]]$. We insert this in~\eqref{A:A11a:eq:func}, with $\Gamma(x^2)\equiv\Gamma^2-2E$ and with $a\Gamma\equiv1+x^2+2\omega-x^2\Gamma^2$
from~\eqref{A:A11a:eq:gam}, and we divide by~$2$. In $\F_2[[x]]$,
$$
a\Delta+x^2\Delta^2=x^2+\omega+x^2E+x^2\Gamma^2+x^2a\Gamma=1+\omega+x^2E+a^3\Gamma,
$$
where the second equality is~\eqref{A:A11a:eq:quad}. We insert~\eqref{A:A11a:eq:E}. Since $a^4+1+x+x^4=x$, we obtain
\begin{equation}\label{A:A11a:eq:Delta}
a\Delta+x^2\Delta^2=x+x^2+\omega+\frac{x^4+x^2\omega^2}{a^2}+\frac xa\,\Gamma .
\end{equation}
This equation has only one solution in $\F_2[[x]]$, by the same argument as in Step~2. We claim that it is
\begin{equation}\label{A:A11a:eq:sol}
\Delta=\frac{x+\omega+x\,\Gamma}{1+x} .
\end{equation}
Indeed, for this series, \eqref{A:A11a:eq:quad} gives
$$
a\Delta+x^2\Delta^2=x+\omega+x\Gamma+\frac{x^4+x^2\omega^2}{a^2}+\frac{x^2(a^2+a\Gamma)}{a^2}
=x+x^2+\omega+\frac{x^4+x^2\omega^2}{a^2}+\Bigl(x+\frac{x^2}a\Bigr)\Gamma,
$$
and $x+x^2/a=x/a$.

\emph{Step 4: the series $B$ and its trace.} The series $X=x^2\Gamma/(1+x)$ satisfies $X+X^2=x^2$ by~\eqref{A:A11a:eq:quad}, and $X(0)=0$. So $X=\sum_{k\ge1}x^{2^k}$, and $x\Gamma/(1+x)=X/x$ contains only odd powers of~$x$. Hence it gives nothing in
$S=\Delta^{[0]}$. By~\eqref{A:A11a:eq:omega}, the other terms of~\eqref{A:A11a:eq:sol} are
$$
\frac{x+\omega}{1+x}=\frac x{1+x}+\frac{x^3}{(1+x)^2}+\frac{x^6}{(1+x)^3}=\frac{x+x^2}{1+x^2}+\frac{x^3}{1+x^2}+\frac{x^6+x^7}{(1+x^2)^2} .
$$
Therefore
$$
S=\Delta^{[0]}=\frac x{1+x}+\frac{x^3}{(1+x)^2}=\frac{x+x^2+x^3}{(1+x)^2},\qquad S^{[0]}=\frac x{1+x},\qquad S^{[1]}=\frac{1+x}{1+x}=1,
$$
and $B=S^{[0]}+S^{[1]}=1/(1+x)$. So $\Tr(B)=1$, and Lemma~\ref{A:lem:A11acrit} gives the law.

\emph{A11b.} $\rho_*=\rho_0=1+x+2x^2+2x^4+2x^5$. We use the map
$$
\Pi_1(w)=w+\mu w^2+\mu w^4 ,
$$
which is additive and injective on $\F_2[[\mu]]$: if $w\ne0$ has the order $d\ge0$ in~$\mu$, then $\mu w^2$ and $\mu w^4$ have larger orders. By~\eqref{A:A6:eq:g},
$1/G=1-c_1x-2x^2g$ with $c_1=1$. Insert this in $1/G(x^2)=\rho_0(x)/G(x)$. After division by $2x^2$ we get the linear equation
\begin{equation}\label{A:A11b:eq:geq}
\rho_0\,g=N_0+x^2g(x^2),\qquad N_0=\frac{\rho_0\,(1-x)-1+x^2}{2x^2}=1-x+x^2-x^4 .
\end{equation}
Modulo~$2$ it reads
\begin{equation}\label{A:A11b:eq:gbar}
x^2\bar g^2+(1+x)\,\bar g=1+x+x^2+x^4 .
\end{equation}
This equation has only one solution in $\F_2[[x]]$, since the difference of two solutions is $0$ or $(1+x)/x^2$.

\emph{The lift.} Let $H\in\Z[[x]]$ be the solution of
\begin{equation}\label{A:A11b:eq:H}
x^2H^2+(1-x)H=x^4,\qquad\text{that is,}\qquad H=\frac{x^4}{1-x+x^2H},
\end{equation}
and put $\Gamma=1+H$ and $\Gamma'=1+H/x^2$. With~\eqref{A:A11b:eq:H} one checks $(1+H)(1-x+x^2H)=1-x+x^4+x^2H$ and $(1+H/x^2)(1-x+x^2H)=1-x+x^2+x^2H$, that is,
$$
\Gamma=\cfrac1{1-\cfrac{x^4}{1-x+x^4\Gamma'}},\qquad \Gamma'=\cfrac1{1-\cfrac{x^2}{1-x+x^2\Gamma}} .
$$
Iterating, we get
\begin{equation}\label{A:A11b:eq:lift}
\Gamma=\cfrac1{1-\cfrac{x^4}{1-x+\cfrac{x^4}{1-\cfrac{x^2}{1-x+\cfrac{x^2}{1-\cfrac{x^4}{1-x+\cdots}}}}}} .
\end{equation}
By~\eqref{A:A11b:eq:H}, $\bar\Gamma$ satisfies~\eqref{A:A11b:eq:gbar}. So, modulo~$2$, \eqref{A:A11b:eq:lift} is the H-fraction of $\bar g_0$, of period~$4$:
$(k_j)_{j\ge0}=(0,2,0,0)^*$, the polynomials $U_{j+1}$ are $1,1+x,1,1+x$, and the exponents $k_{j-1}+k_j+2$ are $4,4,2,2$. Over~$\Z$ it is a lift of it. Hence $\bar g=\bar\Gamma$. Write
$$
g=\Gamma+2\Delta,\qquad\Delta\in\Z[[x]],\qquad Y=(\bar\Delta^{[0]})^{[1]}\in\F_2[[x]] .
$$

\emph{The denominators.} Over $\F_2$, $Q_{4k+2}=(1+x)Q_{4k+1}+x^4Q_{4k}$, $Q_{4k+3}=Q_{4k+2}+x^4Q_{4k+1}$, $Q_{4k+4}=(1+x)Q_{4k+3}+x^2Q_{4k+2}$ and $Q_{4k+5}=Q_{4k+4}+x^2Q_{4k+3}$. Eliminating,
$$
\begin{aligned}
Q_{4k+5}&=(1+x^2+x^4+x^5+x^6)\,Q_{4k+1}+x^4(1+x)\,Q_{4k},\\
Q_{4k+4}&=(1+x)(1+x+x^2+x^4)\,Q_{4k+1}+x^4(1+x+x^2)\,Q_{4k} .
\end{aligned}
$$
This matrix has trace $1+x^2$ and determinant $x^{12}$. Hence $Q_{4k+9}=(1+x^2)Q_{4k+5}+x^{12}Q_{4k+1}$. As $Q_1=1$ and $Q_5=1+x^2+x^6$, all the $Q_{4k+1}$ are
polynomials in~$x^2$: $Q_{4k+1}=R_k(x^2)$, with
$$
\sum_{k\ge0}R_k(x)\,t^k=\frac{1+x^3t}{1+(1+x)t+x^6t^2} .
$$

\emph{The trace and the criterion.} In~\eqref{A:A11:eq:Di} only the odd part of $\bar\Delta^{[0]}$ counts: $D_k=[x^{3k}](R_kY)$. We put $t=y/x^3$ and obtain, in $\F_2((x))[[y]]$,
$$
\sum_{k\ge0}D_k\,y^k=[x^0]\,\frac{(1+y)\,x^3Y(x)}{V(x)}=[x^{-1}]\,\frac{(1+y)\,x^2Y(x)}{V(x)},\qquad V(x)=(1+y)^2x^3+y\,(1+x) .
$$
This is the polynomial $V$ of the paragraph~A9; we use its roots $x_1,x_2,x_3$, the roots of $x^3=\mu(1+x)$, and its trace $\Tr$, with $\Tr(x^m)=q_m$ for $m\in\Z$ and $\Tr(S)\in\F_2[[\mu]]$ for
$S\in\F_2[[x]]$, by~\eqref{A:A9:eq:int}; also for $S\in x^{-2}\F_2[[x]]$, as $q_{-1}=q_{-2}=1$. At a root, $V'(x)=y/x$, so Lemma~\ref{A:lem:resgen} gives
$\sum_kD_ky^k=(1+y)\Tr(x^3Y)/y=\Tr\bigl((1+x)Y\bigr)/(1+y)$, since $x^3=\mu(1+x)$. With Lemma~\ref{A:lem:A11graft} we have proved:

\begin{Proposition}\label{A:prop:A11bcrit}
If $\bar g=\bar\Gamma$, then the law~\eqref{A:A51:eq:law} holds for every $n\ge1$ if and only if
$\Tr\bigl((1+x)Y\bigr)=1$.
\end{Proposition}

We write $z=1/x$, $\zeta=1/\mu$ and $v=1/(1+x)$. At the $x_i$ we have $x^3v=\mu$ and $z^3=z^2+\zeta$, and
\begin{equation}\label{A:A11b:eq:xv}
\Tr(x^av)=\mu\,q_{a-3}\quad(a\in\Z),\qquad xv=1+v,\qquad zv=z+v .
\end{equation}

\begin{Lemma}\label{A:lem:A11bP}
Let $S\in\F_2[[x]]$ and $R=(1+x)S+x^2S^2$. Put
$$
K=xv\bigl(R^{[0]}+R^{[1]}+x(R^{[1]})^2\bigr),\qquad X=(1+z)K^{[0]}+(1+x)(R^{[1]})^{[1]} .
$$
Then $\Tr\bigl((1+x)(S^{[0]})^{[1]}\bigr)$ belongs to $\F_2[[\mu]]$, and
$$
\Pi_1\Bigl(\Tr\bigl((1+x)(S^{[0]})^{[1]}\bigr)\Bigr)=\Tr\bigl(\Phi(R)\bigr),\qquad\Phi(R)=\mu(1+z^4)K^2+\mu(z^2+z^4)K+X+\mu X^2+\mu X^4 .
$$
The map $R\mapsto\Phi(R)$ is additive.
\end{Lemma}

\begin{proof}
Write $a=S^{[0]}$, $b=S^{[1]}$. Then $(1+x)S+x^2S^2=(a+xb+xa^2+x^2b^2)^2+x(a+b)^2$, so $R^{[0]}=a+xb+xa^2+x^2b^2$ and $R^{[1]}=a+b$. Inserting $a=b+R^{[1]}$ in the first
equation, we get $(1+x)(b+xb^2)=R^{[0]}+R^{[1]}+x(R^{[1]})^2$. So $m=xb\in x\,\F_2[[x]]$ satisfies $m+m^2=K$. The even part of $m=m^2+K$ is $m^{[0]}=m+K^{[0]}$, and the coefficients of
$b^{[1]}$ are those of $m^{[0]}$ shifted: $b^{[1]}=m^{[0]}/x$. Hence $a^{[1]}=b^{[1]}+(R^{[1]})^{[1]}=(m+K^{[0]})/x+(R^{[1]})^{[1]}$, and
$$
(1+x)\,a^{[1]}=(1+z)\,m+X .
$$
Let $\alpha=\Tr(m)$, $\beta=\Tr(zm)$, $\gamma=\Tr(z^2m)$, all in $\F_2[[\mu]]$, and $A_k=\Tr(z^kK)$. From $m^2=m+K$ and $z^4=z^2+\zeta z+\zeta$ we get
$$
\alpha^2=\alpha+A_0,\qquad\beta^2=\gamma+A_2,\qquad\gamma^2=\gamma+\zeta(\alpha+\beta)+A_4 .
$$
Let $w=\alpha+\beta=\Tr((1+z)m)$. The first two equations give $\gamma=w^2+\alpha+A_0+A_2$. Squaring and using the first and the third equations,
$w^4+w^2+\zeta w=A_0^2+A_2^2+A_2+A_4$, that is, $\Pi_1(w)=\Tr\bigl(\mu(1+z^4)K^2+\mu(z^2+z^4)K\bigr)$. As $\Tr((1+x)a^{[1]})=w+\Tr(X)$ and $\Pi_1(\Tr(X))=\Tr(X+\mu X^2+\mu X^4)$,
the formula follows. Both $\Tr((1+x)a^{[1]})$ and $w$ are traces of series of $\F_2[[x]]$; so they are in $\F_2[[\mu]]$. The last statement is clear.
\end{proof}

\emph{The series $\bar\Delta$.} Write $g=\Gamma+2\Delta=1+H+2\Delta$ and $\beta=\bigl(H^2-H(x^2)\bigr)/2\in\Z[[x]]$. Equation~\eqref{A:A11b:eq:geq} for $\rho_0$, with $N_0+x^2-\rho_0=-2x-3x^4-2x^5$, becomes
$$
\rho_0\,(H+2\Delta)=-2x-3x^4-2x^5+x^2\bigl(H^2-2\beta+2\Delta(x^2)\bigr) .
$$
By~\eqref{A:A11b:eq:H}, $x^2H^2-\rho_0H-3x^4=-2x^4-2(1+x^2+x^4+x^5)H$. After division by~$2$, modulo~$2$,
$$
(1+x)\bar\Delta+x^2\bar\Delta^2=x+x^4+x^5+(1+x^2+x^4+x^5)\bar H+x^2\bar\beta .
$$
To find $\bar\beta$, write $x^2$ for $x$ in~\eqref{A:A11b:eq:H} and $H(x^2)=H^2-2\beta$. Modulo~$4$, $x^4H^4+(1-x^2)H^2-x^8\equiv2(1-x^2)\beta$. As
$x^4H^4=\bigl(x^4-(1-x)H\bigr)^2$, the left-hand side is $-2x^4(1-x)H+2(1-x)H^2$. So $(1+x)\bar\beta=x^4\bar H+\bar H^2$, and, by~\eqref{A:A11b:eq:H},
$x^2\bar\beta=x^4v+\bar H+x^6v\bar H$. Altogether
\begin{equation}\label{A:A11b:eq:D0}
(1+x)\bar\Delta+x^2\bar\Delta^2=x(1+x+x^5)\,v+x^2(1+x+x^2)\,v\,\bar H .
\end{equation}
Now let $\eta\in x\F_2[[x]]$ be the solution of $\eta+\eta^2=x^3v$. Then $\theta=x^2v\bar H$ satisfies $\theta+\theta^2=x^6v^2$ by~\eqref{A:A11b:eq:H}, so $\theta=\eta^2=\eta+x^3v$. With
$c=1+x+x^2$, the right-hand side of~\eqref{A:A11b:eq:D0} is $x(1+x+x^5)v+cx^3v+c\eta$, and as $x(1+x+x^5)+x^3c=x(1+x)c^2$,
\begin{equation}\label{A:A11b:eq:R0}
(1+x)\bar\Delta+x^2\bar\Delta^2=R_0,\qquad R_0=x\,c^2+c\,\eta .
\end{equation}

\emph{The trace.} We apply Lemma~\ref{A:lem:A11bP} to $S=\bar\Delta$. The even and odd parts of $\eta=\eta^2+x^3v$ are $\eta^{[0]}=\eta+x^2v$ and $\eta^{[1]}=xv$; those of $c$ are $1+x$ and~$1$. So
$(c\eta)^{[0]}=(1+x)(\eta+x^2v)+x^2v$ and $(c\eta)^{[1]}=(1+x)xv+\eta+x^2v$. With $x^2v=1+x+v$ we get
$$
R_0^{[0]}=(1+x)\eta+1+x+x^2+v,\qquad R_0^{[1]}=x+x^2+\eta+v .
$$
Hence $R_0^{[0]}+R_0^{[1]}=1+x\eta$ and $x(R_0^{[1]})^2=x^3+x^5+x\eta+x^4v+xv^2$, because $\eta^2=\eta+x^3v$. The terms in $\eta$ cancel. With $x^4v=1+x+x^2+x^3+v$, $xv=1+v$ and $x^2v+x^3v=x^2$,
$$
K=xv\,(x+x^2+x^5+v^2)=x^2+x^6v+v^2+v^3 .
$$
Its even part is $K^{[0]}=x+x^3v+v+v^2$, and $(R_0^{[1]})^{[1]}=1+xv+v=0$. With $zv=z+v$ we get $(1+z)v^2=z+v$, so
$$
X=(1+z)K^{[0]}=1+x+x^2+v,\qquad\Tr(X)=\mu .
$$
Next, $(1+z^2)v^3=z^2v$ and $(1+z^2)v^2=\bigl((1+z)v\bigr)^2=z^2$. By~\eqref{A:A11b:eq:xv},
$$
\begin{aligned}
\Tr\bigl((1+z^2)K\bigr)&=\Tr\bigl(x^2+1+x^6v+x^4v+z^2+z^2v\bigr)=0+1+\mu^2+0+1+\mu q_{-5}=1+\mu+\mu^2,\\
\Tr\bigl((z^2+z^4)K\bigr)&=\Tr\bigl(1+z^2+x^4v+x^2v+z^4+z^4v\bigr)=1+1+0+\mu+1+\mu q_{-7}=\zeta,
\end{aligned}
$$
since $q_{-4}=1$ and $q_{-7}=1+\zeta+\zeta^2$. Hence
$$
\Tr\bigl(\Phi(R_0)\bigr)=\mu(1+\mu+\mu^2)^2+\mu\zeta+\Pi_1(\mu)=(\mu+\mu^3+\mu^5)+1+(\mu+\mu^3+\mu^5)=1 .
$$
By Lemma~\ref{A:lem:A11bP}, $\Pi_1\bigl(\Tr((1+x)Y)\bigr)=1=\Pi_1(1)$, where $Y=(\bar\Delta^{[0]})^{[1]}$; so $\Tr((1+x)Y)=1$. Proposition~\ref{A:prop:A11bcrit} gives the law.

\subsubsection{A12: the law \texorpdfstring{$n-1+[\,n\equiv3\ (5)\,]$}{n-1+[n = 3 mod 5]}}

Here $\bar\rho=1$. Define $p_m\in\F_2[\mu,\mu^{-1}]$ for $m\in\Z$ by
\begin{equation}\label{A:A12:eq:p}
p_0=1,\qquad p_1=p_2=p_4=0,\qquad p_3=\mu,\qquad p_{m+5}=\mu\,(p_{m+2}+p_m)\quad(m\in\Z).
\end{equation}
Then $p_{-1}=p_{-2}=p_{-3}=p_{-4}=0$. For $j\ge1$ put
\begin{equation}\label{A:A12:eq:M}
M_j=p_{j-2}+R_j+R_j^2,\qquad R_j=p_{j-1}+p_{2j-1}+p_{2j+1}+p_{4j-1}+p_{4j+1} .
\end{equation}
so that $M_1=M_4=M_6=\mu+\mu^2$ and $M_2=1+\mu^3+\mu^6$. (These $p_m$ and $M_j$ are local to A12.)

Let $\Gamma\in\Z[[x]]$ be the solution of
\begin{equation}\label{A:A12:eq:Gamma}
\Gamma=1+x+x^2\Gamma^2,
\end{equation}
which determines its coefficients one after the other, and let $P=\bar\Gamma=1+x+x^2+x^4+x^6+x^{10}+\cdots$. It is the only solution of $P=1+x+x^2P^2$ in $\F_2[[x]]$.

\begin{Lemma}\label{A:lem:A12Gamma}
We have the exact identity
\begin{equation}\label{A:A12:eq:cf}
\Gamma=\cfrac1{1-x-\cfrac{x^3}{1-2x^2-\cfrac{x^3}{1-x-\cfrac{x^2}{1-x^2\,\Gamma}}}} .
\end{equation}
Modulo~$2$ it gives the H-fraction of~$P$, which is periodic, with exponents $(k_j)_{j\ge0}=(0,1,0,0)^*$; and $\Gamma$ is a lift of it to~$\Z$.
\end{Lemma}

\begin{proof}
Put $h_1=1-x^2\Gamma$, $h_2=1-x-x^2/h_1$ and $h_3=1-2x^2-x^3/h_2$. By~\eqref{A:A12:eq:Gamma}, $\Gamma h_1=1+x$, so $x^2/h_1=x^2\Gamma/(1+x)$ and
$$
(1+x)\,h_2=1-x^2-x^2\Gamma .
$$
Again by~\eqref{A:A12:eq:Gamma}, $(\Gamma-1)(1-x^2-x^2\Gamma)=\Gamma-x^2\Gamma^2-1+x^2=x(1+x)$. Hence $h_2=x/(\Gamma-1)$, $x^3/h_2=x^2(\Gamma-1)$, and
$h_3=1-x^2-x^2\Gamma=x(1+x)/(\Gamma-1)$. So $x^3/h_3=x^2(\Gamma-1)/(1+x)$ and
$$
1-x-\frac{x^3}{h_3}=\frac{1-x^2-x^2\Gamma+x^2}{1+x}=\frac{h_1}{1+x}=\frac1\Gamma .
$$
This is~\eqref{A:A12:eq:cf}. We iterate it. The exponents $k_{j-1}+k_j+2$ of the partial numerators are $3,3,2,2$, periodically, which gives $(k_j)=(0,1,0,0)^*$. The partial denominators
$1-x$, $1-2x^2$, $1-x$, $1$ have constant term~$1$ and degree at most $k_j+1$, and the partial numerators have odd coefficients. So~\eqref{A:A12:eq:cf} is a lift of its reduction modulo~$2$, which is the
H-fraction of~$P$.
\end{proof}

\emph{The trace.} Let $V=(1+y)^2x^5+y(1+x)^2$. In characteristic~$2$, $V'(x)=(1+y)^2x^4$, and $V(0)=y\ne0$. So $V$ has five distinct nonzero roots $x_1,\dots,x_5$, with $\operatorname{val}(x_i)\ge1/5$ by
Lemma~\ref{A:lem:resgen}. For $S\in\F_2((x))$ put $\Tr(S)=S(x_1)+\cdots+S(x_5)$, and let $\lambda=1/\mu$ and $z=1/x$. At the $x_i$ we have $x^5=\mu(1+x)^2$, that is,
\begin{equation}\label{A:A12:eq:z}
z^5=z^3+\lambda,\qquad z^3(1+z)^2=\lambda .
\end{equation}
The map $\Tr$ is additive, $\Tr(\mu S)=\mu\Tr(S)$ and $\Tr(S^2)=\Tr(S)^2$. The $x_i$ are the roots of $x^5+\mu x^2+\mu$, whose elementary symmetric functions are $0,0,\mu,0,\mu$; by Newton's formulas
$\Tr(1)=1$, $\Tr(x)=\Tr(x^2)=\Tr(x^4)=0$ and $\Tr(x^3)=\mu$, and $x^{m+5}=\mu(x^{m+2}+x^m)$ at the~$x_i$. So $\Tr(x^m)=p_m$ for every $m\in\Z$; in particular $\Tr(z)=0$. Hence
\begin{equation}\label{A:A12:eq:int}
S\in\F_2[[x]]\ \Longrightarrow\ \Tr(S)\in\F_2[[\mu]],\qquad S\in x\F_2[[x]]\ \Longrightarrow\ \ell(S):=\Tr\bigl((z+z^2)S\bigr)\in\F_2[[\mu]],
\end{equation}
since $(z+z^2)S$ is the sum of a series of $\F_2[[x]]$ and of a multiple of~$z$.

\begin{Lemma}[criterion]\label{A:lem:A12crit}
Let $\rho\in\Z[x]$ with $\rho(0)=1$ and $\bar\rho=1$, suppose that the series $g$ of~\eqref{A:A6:eq:g} satisfies $\bar g=P$, and write $g=\Gamma+2\Delta$ and $Z=\bar\Delta^{[0]}$. Then the law~\eqref{A:A51:eq:law} holds for every $n\ge1$ if and only if $\Tr\bigl((1+z)Z\bigr)=1$.
\end{Lemma}

\begin{proof}
By Lemma~\ref{A:lem:A12Gamma} the indices are $s_{4i}=5i$, $s_{4i+1}=5i+1$, $s_{4i+2}=5i+3$ and $s_{4i+3}=5i+4$. So $H_m(g)$ is odd if and only if $m\equiv0,1,3,4\pmod5$. With $m=n-1$
in~\eqref{A:A6:eq:g} the law remains to be proved for $n=5i+3$ only. By Lemma~\ref{A:lem:mod4} with $j=4i+1$, $s_j=5i+1$, $k_j=1$,
$$
H_{5i+2}(g)\equiv2D_i\pmod4,\qquad D_i=[x^{5i+1}]\bigl(Q_{4i+1}Z\bigr)\in\F_2\qquad(i\ge0),
$$
and the law holds for every $n\ge1$ if and only if $D_i=1$ for every $i\ge0$.

\emph{The denominators.} Over~$\F_2$ the partial denominators are $1+x,1,1+x,1$ and the partial numerators are $x^3,x^3,x^2,x^2$, periodically. The first convergents $N_j/Q_j$ are given by
$N_1=N_2=1$, $N_3=1+x+x^3$ and
$$
Q_1=1+x,\quad Q_2=1+x+x^3,\quad Q_3=(1+x)^2,\quad Q_4=1+x^3+x^5,\quad Q_5=(1+x)(1+x^2+x^5).
$$
The product of the four matrices $\left(\begin{smallmatrix}0&1\\ x^a&U\end{smallmatrix}\right)$ of a period, where $U$ is a partial denominator and $x^a$ the next partial numerator, is
$\left(\begin{smallmatrix}x^2N_3&N_4\\ x^2Q_3&Q_4\end{smallmatrix}\right)$. Its determinant is $x^{3+3+2+2}=x^{10}$ and its trace is $x^2N_3+Q_4=1+x^2$. By the theorem of Cayley and Hamilton,
$Q_{j+8}=(1+x)^2Q_{j+4}+x^{10}Q_j$ for $j\ge0$. As $Q_5+(1+x)^2Q_1=(1+x)x^5$,
$$
\sum_{i\ge0}Q_{4i+1}\,t^i=\frac{(1+x)(1+x^5t)}{1+(1+x)^2t+x^{10}t^2} .
$$

\emph{Residues.} We put $t=y/x^5$; the denominator becomes $V/x^5$, and, in $\F_2((x))[[y]]$,
$$
\sum_{i\ge0}D_i\,y^i=[x]\,\frac{(1+x)(1+y)\,x^5Z}{V}=(1+y)\,[x^{-1}]\,\frac{(1+x)x^3Z}V=\frac{\Tr\bigl((1+z)Z\bigr)}{1+y},
$$
by Lemma~\ref{A:lem:resgen}, since $V'(x)=(1+y)^2x^4$. All the $D_i$ are equal to~$1$ if and only if this is $1/(1+y)$.
\end{proof}

\emph{The elimination.} Put
$$
\Pi(v)=v+\mu v^2+\mu^2v^4+\mu^3v^8+\mu^6v^{16} .
$$
This map is additive, and it is injective on $\F_2[[\mu]]$: if $v\ne0$, then the orders in~$\mu$ of the last four terms are larger than that of~$v$.

\begin{Lemma}\label{A:lem:A12P}
Let $S\in x\,\F_2[[x]]$, $\kappa=S+S^2$ and $v=\ell(S)$. Then
\begin{equation}\label{A:A12:eq:P}
\Pi(v)=\Tr(z^2\kappa)+R+R^2,\qquad R=\Tr\bigl(z(\kappa+\kappa^2+\kappa^4)+x(\kappa^2+\kappa^4)\bigr).
\end{equation}
If $\kappa=\sum_{j\ge1}n_jx^j\in\F_2[x]$, then $\Pi(v)=\sum_{j\ge1}n_jM_j$.
\end{Lemma}

\begin{proof}
Let $w=\Tr(zS)$. We have $w^2=\Tr(z^2S^2)=\Tr(z^2S)+\Tr(z^2\kappa)$, so
\begin{equation}\label{A:A12:eq:vw}
v=w+w^2+\Tr(z^2\kappa) .
\end{equation}
By~\eqref{A:A12:eq:z}, $z^4+z^6=\lambda z$ and $z^6+z^8=\lambda z^3$. Hence $z^4+z^8=\lambda(z+z^3)$, and
$$
z^8+z^{16}=\lambda^2(z^2+z^6)=\lambda^2(z^2+z^4+\lambda z),\qquad \mu(z^2+z^4)=\frac{z^2(1+z)^2}{z^3(1+z)^2}=x .
$$
Moreover $S^8=S+\kappa+\kappa^2+\kappa^4$. Therefore
$$
\mu^3v^8=\mu^3\,\Tr\bigl((z^8+z^{16})S^8\bigr)=\Tr\bigl((\mu(z^2+z^4)+z)(S+\kappa+\kappa^2+\kappa^4)\bigr),
$$
while $\mu v^2=\mu\Tr\bigl((z^2+z^4)(S+\kappa)\bigr)$. The sum of these two equations is $\mu v^2+\mu^3v^8=w+R$. We insert $w=\mu v^2+\mu^3v^8+R$ in~\eqref{A:A12:eq:vw} and get~\eqref{A:A12:eq:P}. The right-hand side
of~\eqref{A:A12:eq:P} is additive in~$\kappa$, and it is $p_{j-2}+R_j+R_j^2=M_j$ for $\kappa=x^j$.
\end{proof}

\begin{Lemma}[the effect of $4\tau$]\label{A:lem:A12tau}
Let $\rho_*$ satisfy the hypotheses of Lemma~\textup{\ref{A:lem:A12crit}}, with the series $Z_*$, and let $\rho=\rho_*+4\tau$ with $\tau\in x\Z[x]$. Then $\rho$ also
satisfies them, and its series is $Z=Z_*+S_\tau/x$, where $S_\tau\in x\,\F_2[[x]]$ and
$$
S_\tau+S_\tau^2=\sum_{j\ge1}n_j\,x^j,\qquad n_j=\begin{cases}\bar\tau_j+\bar\tau_{2j}&\text{if $j$ is odd},\\ \bar\tau_{2j}&\text{if $j$ is even}.\end{cases}
$$
So $\Tr\bigl((1+z)Z\bigr)=\Tr\bigl((1+z)Z_*\bigr)+\ell(S_\tau)$, and $\Pi(\ell(S_\tau))=\sum_jn_jM_j$.
\end{Lemma}

\begin{proof}
An element of $\F_2[[x]]$ multiplied by $4$ (by~$2$) is a well-defined element modulo~$8$ (modulo~$4$). Let $c=\sum_{k\ge0}\bar\tau(x^{2^k})=\sum_{i\ge1}c_ix^i\in\F_2[[x]]$, so that $c+c^2=\bar\tau$. As
$\bar\rho_*=1$, the product over $x\mapsto x^{2^k}$ gives $G\equiv G_*(1+4c)$, and as $\bar G_*=1$, $1/G\equiv1/G_*+4c\pmod8$. We compare the terms of degree at least~$2$ in~\eqref{A:A6:eq:g}:
$g\equiv g_*+2\sum_{i\ge2}c_ix^{i-2}\pmod4$. So $\bar g=P$ and $\bar\Delta=\bar\Delta_*+\sum_{i\ge2}c_ix^{i-2}$. Taking the even powers, $Z=Z_*+\sum_{k\ge0}c_{2k+2}x^k=Z_*+S_\tau/x$ with $S_\tau=c^{[0]}$.
The operator $S\mapsto S^{[0]}$ applied to $c=c^2+\bar\tau$ gives $S_\tau=c+\bar\tau^{[0]}$. Hence
$S_\tau+S_\tau^2=\bar\tau+\bar\tau^{[0]}+(\bar\tau^{[0]})^2=\bar\tau^{[0]}+x(\bar\tau^{[1]})^2=\sum_j\bar\tau_{2j}x^j+\sum_{j\text{ odd}}\bar\tau_jx^j$, which is $\sum_jn_jx^j$. The last statement is
Lemma~\ref{A:lem:A12P}.
Lemma~\ref{A:lem:A12P}.
\end{proof}

\begin{Lemma}[comparison]\label{A:lem:A12twist}
Let $\rho,\rho'\in\Z[x]$ with $\rho(0)=\rho'(0)=1$ and $\bar\rho=\bar\rho'=1$, such that the coefficient of $x$ in $\rho'$ is divisible by~$4$ and $(1-2x)\rho(x)\equiv(1-2x^2)\rho'(x)\pmod8$. If $\rho'$ satisfies the
hypotheses of Lemma~\ref{A:lem:A12crit}, with the series~$Z'$, then so does $\rho$, and its series $Z$ satisfies $\Tr\bigl((1+z)Z\bigr)=\Tr\bigl((1+z)Z'\bigr)+1$.
\end{Lemma}

\begin{proof}
Modulo~$8$, $\rho(x^{2^k})\equiv\rho'(x^{2^k})(1-2x^{2^{k+1}})/(1-2x^{2^k})$, and the product telescopes: $G\equiv G'/(1-2x)$. Write $1/G'=1+\gamma'x-2x^2g'$, where $\gamma'$ is minus the coefficient of $x$ in~$\rho'$,
so $\gamma'\equiv0\pmod4$. Then
$$
\frac1G\equiv\frac{1-2x}{G'}=1+(\gamma'-2)x-2\gamma'x^2-2x^2g'+4x^3g'\pmod8 ,
$$
and the terms of degree at least~$2$ give $g\equiv g'+\gamma'-2xg'\equiv g'+2x\bar g'\pmod4$. So $\bar g=P$ and $\bar\Delta=\bar\Delta'+xP$. As $xP=x+x^2+x^3P^2$, we have $(xP)^{[0]}=x$, so $Z=Z'+x$, and
$\Tr\bigl((1+z)x\bigr)=p_1+p_0=1$.
\end{proof}

\emph{A12b.} $\rho_*=1+2x^2+2x^3+4x^5$. Let $\rho_b=1+2x^2+2x^3$, and let $G_b$, $g_b$, $\Delta_b$ be its series $G$, $g$, $\Delta$.

\emph{Step 1: the equation of $g_b$.} The coefficient of $x$ in $G_b$ is~$0$, so $1/G_b=1-2x^2g_b$. We insert this in $1/G_b(x^2)=\rho_b(x)/G_b(x)$ and divide by~$2x^2$:
\begin{equation}\label{A:A12b:eq:gb}
(1+2x^2+2x^3)\,g_b(x)=1+x+x^2g_b(x^2) .
\end{equation}
Modulo~$2$ this is $\bar g_b=1+x+x^2\bar g_b^2$, so $\bar g_b=P$. We write $g_b=\Gamma+2\Delta_b$.

\emph{Step 2: the equation of $\bar\Delta_b$.} Let $\beta=\bigl(\Gamma(x)^2-\Gamma(x^2)\bigr)/2\in\Z[[x]]$. We square~\eqref{A:A12:eq:Gamma} and subtract $\Gamma(x^2)=1+x^2+x^4\Gamma(x^2)^2$. As
$\Gamma^4\equiv\Gamma(x^2)^2\pmod4$, this gives $2\beta\equiv2x+2(1+x)x^2\Gamma^2\pmod4$, that is,
\begin{equation}\label{A:A12b:eq:beta}
\bar\beta=x+(1+x)(P+1+x).
\end{equation}
Now we insert $g_b=\Gamma+2\Delta_b$ and $g_b(x^2)=\Gamma^2-2\beta+2\Delta_b(x^2)$ in~\eqref{A:A12b:eq:gb}, modulo~$4$. By~\eqref{A:A12:eq:Gamma} the terms without a factor~$2$ cancel. We divide by~$2$:
$$
\bar\Delta_b+x^2\bar\Delta_b^2=(x^2+x^3)P+x^2\bar\beta=(x^2+x^3)P+x^3+(x^2+x^3)P+x^2(1+x)^2 .
$$
The series $P$ disappears, and
\begin{equation}\label{A:A12b:eq:Delta}
\bar\Delta_b+x^2\bar\Delta_b^2=x^2+x^3+x^4 .
\end{equation}

\emph{Step 3: the trace of $\bar\Delta_b$.} The operator $S\mapsto S^{[0]}$ applied to~\eqref{A:A12b:eq:Delta} gives $\bar\Delta_b^{[0]}=x\bar\Delta_b+x+x^2$. Put
$$
E=x^2\bar\Delta_b\in x\,\F_2[[x]],\qquad\text{so that}\qquad E+E^2=x^4+x^5+x^6
$$
by~\eqref{A:A12b:eq:Delta}. As $(1+x)\bar\Delta_b=(z+z^2)E$, we get
\begin{equation}\label{A:A12b:eq:base}
(1+z)\,\bar\Delta_b^{[0]}=(1+x)\bar\Delta_b+(1+x)^2=(z+z^2)E+1+x^2,\qquad\Tr\bigl((1+z)\bar\Delta_b^{[0]}\bigr)=\ell(E)+1,
\end{equation}
because $p_0=1$ and $p_2=0$.

\emph{Step 4: conclusion.} Let $\rho=\rho_b+4\tau$. By Lemma~\ref{A:lem:A12tau}, $\rho$ satisfies the hypotheses of Lemma~\ref{A:lem:A12crit}, and by~\eqref{A:A12b:eq:base}
\begin{equation}\label{A:A12b:eq:trace}
\Tr\bigl((1+z)Z\bigr)=1+\ell(E)+\ell(S_\tau)=1+\ell(E+S_\tau) .
\end{equation}
For $\tau=x^5$ we have $S_\tau+S_\tau^2=x^5$, so $(E+S_\tau)+(E+S_\tau)^2=x^4+x^6$, and $\Pi(\ell(E+S_\tau))=M_4+M_6=0$. Hence $\Tr((1+z)Z)=1$, and
Lemma~\ref{A:lem:A12crit} gives the law.

\emph{A12a.} $\rho_*=\rho=1+2x+2x^3+4x^4$. We have $(1-2x)(1+2x+2x^3)=(1-2x^2)(1+2x^2+2x^3)+4(x^5-x^2)$. So $(1-2x)\rho\equiv(1-2x^2)\rho'\pmod8$ with
$\rho'=1+2x^2+2x^3+4(x^2+x^4+x^5)$, whose coefficient of~$x$ is~$0$. For $\tau=x^2+x^4+x^5$ we have $S_\tau+S_\tau^2=x+x^2+x^5$, so
$(E+S_\tau)+(E+S_\tau)^2=x+x^2+x^4+x^6$ and $\Pi(\ell(E+S_\tau))=M_1+M_2+M_4+M_6=M_1+M_2=1+\mu+\mu^2+\mu^3+\mu^6=\Pi(1)$. So $\ell(E+S_\tau)=1$, and
by~\eqref{A:A12b:eq:trace} the series $Z'$ of $\rho'$ satisfies $\Tr((1+z)Z')=0$. By Lemma~\ref{A:lem:A12twist}, $\Tr((1+z)Z)=1$, and Lemma~\ref{A:lem:A12crit} gives the law.

\subsubsection{A13: the law \texorpdfstring{$n-2+[\,n\equiv0,1,3\ (5)\,]$}{n-2+[n = 0,1,3 mod 5]}}

Here $\bar\rho=r=1+x+x^2$. Let $x_1,\dots,x_5$ be the roots of
\begin{equation}\label{A:A13:eq:root}
x^5=\mu\,r^2=\mu\,(1+x^2+x^4)
\end{equation}
in an algebraic closure of $\F_2((y))$; put $\Tr(S)=S(x_1)+\cdots+S(x_5)$, and define $q_m,g_m\in\F_2[\mu,\mu^{-1}]$ for $m\in\Z$ by
\begin{equation}\label{A:A13:eq:q}
\begin{gathered}
q_0=1,\quad q_{-1}=q_{-2}=q_{-3}=q_{-4}=0,\quad q_{m+5}=\mu\,(q_{m+4}+q_{m+2}+q_m)\quad(m\in\Z),\\
g_m=\mu\,(q_{m-3}+q_{m-4}+q_{m-5}).
\end{gathered}
\end{equation}

\begin{Lemma}[two grafts]\label{A:lem:A13graft}
Let $\rho\in\Z[x]$ with $\rho(0)=1$ and $\bar\rho=r$, and let $c_1$ be the coefficient of $x$ in~$\rho$. Then $1/\bar G=r$, and
\begin{equation}\label{A:A13:eq:twografts}
\frac1G=1-c_1x-x^2f_1,\qquad\frac p{f_1}=1+ux-2x^2\widetilde\Psi,\qquad p=f_1(0),
\end{equation}
with $f_1\in\Z[[x]]$, $\bar f_1=1$, $p$ odd, $u\in R$ and $\widetilde\Psi\in R[[x]]$. Moreover $H_n(G)=p^{\,n-1}2^{\,n-2}H_{n-2}(\widetilde\Psi)$ for $n\ge2$.
\end{Lemma}

\begin{proof}
From $G(x)=\rho(x)G(x^2)$ we get $\bar G=r\,\bar G^2$, so $1/\bar G=r$. The coefficient of $x$ in $G$ is~$c_1$, an odd integer. This gives $f_1\in\Z[[x]]$, and $r=1+x+x^2\bar f_1$, so $\bar f_1=1$ and $p$ is odd. Then $p/f_1\in R[[x]]$ has
the constant term~$1$ and is $\equiv1\pmod2$, which gives $\widetilde\Psi\in R[[x]]$. By Lemma~\ref{A:lem:graft}, used twice, $H_n(G)=H_{n-1}(f_1)=p^{n-1}H_{n-1}(f_1/p)=p^{n-1}H_{n-2}(2\widetilde\Psi)$.
\end{proof}

Let $\Gamma\in\Z[[x]]$ be the unique solution of
\begin{equation}\label{A:A13:eq:Gamma}
r\,\Gamma+x^4\,\Gamma^2=x .
\end{equation}
Then
\begin{equation}\label{A:A13:eq:cf}
\Gamma=\cfrac x{r+\cfrac{x^5}{r+x^4\Gamma}} ,
\end{equation}
because $\Gamma\bigl(r(r+x^4\Gamma)+x^5\bigr)-x(r+x^4\Gamma)=r\bigl(r\Gamma+x^4\Gamma^2-x\bigr)=0$.

In the rest of this subsection $\rho$ is any polynomial with $\rho(0)=1$, $\bar\rho=r$ and
\begin{equation}\label{A:A13:eq:hyp}
\widetilde\Psi\equiv\Gamma\pmod2 .
\end{equation}
We write $\widetilde\Psi=\Gamma+2\Delta$ with $\Delta\in R[[x]]$, and we put $F=\bar\Delta^{[0]}\in\F_2[[x]]$.

\emph{The trace.} Let
$$
V=(1+y)^2x^5+y\,r^2=(1+y)^2x^5+y\,(1+x^2+x^4) .
$$
Its roots are $x_1,\dots,x_5$, by~\eqref{A:A13:eq:root}. They are not zero, since $V(0)=y$, and they are distinct, since $V'=(1+y)^2x^4$ has only the root~$0$. By Lemma~\ref{A:lem:resgen}, $\operatorname{val}(x_i)\ge1/5$. The map
$\Tr$ is additive, $\Tr(S^2)=\Tr(S)^2$, and $\Tr(tS)=t\Tr(S)$ for $t\in\F_2((\mu))=\F_2((y))$. We have
\begin{equation}\label{A:A13:eq:Trq}
\Tr(x^m)=q_m,\qquad\Tr\Bigl(\frac{x^m}r\Bigr)=g_m\qquad(m\in\Z).
\end{equation}
Indeed the $1/x_i$ are the roots of $z^5+z^3+z+\mu^{-1}$, whose first elementary symmetric functions are $0,1,0,1$; so by Newton's formulas $\Tr(x^{-1})=\Tr(x^{-3})=0$, and then $\Tr(x^{-2})=\Tr(x^{-4})=0$. Also
$\Tr(1)=1$, and \eqref{A:A13:eq:root} gives the recurrence in~\eqref{A:A13:eq:q}. The second formula follows from $1/r=\mu r/x^5$ at the~$x_i$. We shall use the values
\begin{equation}\label{A:A13:eq:qvalues}
\begin{gathered}
q_{-5}=q_{-7}=\mu^{-1},\quad q_{-6}=q_{-8}=q_{-9}=0,\quad q_{-10}=\mu^{-2},\quad q_1=\mu,\quad q_2=\mu^2,\\
g_{-5}=\mu^{-1},\quad g_{-3}=g_{-1}=g_0=1,\quad g_{-2}=g_1=g_2=0,\\
g_3=\mu,\quad g_4=\mu+\mu^2,\quad g_5=\mu+\mu^2+\mu^3 .
\end{gathered}
\end{equation}
Recall that $e+e^2=\mu$ and $1+y=e/\mu$.

\begin{Lemma}[criterion]\label{A:lem:A13crit}
Under the hypothesis~\eqref{A:A13:eq:hyp}, the law holds for every $n\ge1$ if and only if
\begin{equation}\label{A:A13:eq:crit}
\Tr(F)=1\qquad\text{and}\qquad\Tr\Bigl(\frac r{x^2}\,F\Bigr)=\frac e\mu .
\end{equation}
\end{Lemma}

\begin{proof}
Modulo~$4$ we may replace $\widetilde\Psi$ by a series of $\Z[[x]]$. We iterate~\eqref{A:A13:eq:cf}. Modulo~$2$ we obtain the H-fraction of~$\widetilde\Psi$, periodic of period~$2$, with
$$
(k_j)_{j\ge0}=(1,2)^*,\qquad U_j=r,\qquad k_{j-1}+k_j+2=5\qquad(j\ge1),
$$
and over~$\Z$ a lift of it. So $s_{2i}=5i$ and $s_{2i+1}=5i+2$, and $H_m(\widetilde\Psi)$ is a $2$-adic unit if and only if $m\equiv0,2\pmod5$. By
Lemma~\ref{A:lem:mod4}, for $i\ge0$,
$$
\begin{aligned}
H_{5i+1}(\widetilde\Psi)&\equiv2D'_i\pmod4,& D'_i&=[x^{5i}]\bigl(Q_{2i}F\bigr),\\
H_{5i+3}(\widetilde\Psi)\equiv H_{5i+4}(\widetilde\Psi)&\equiv2D_i\pmod4,& D_i&=[x^{5i+2}]\bigl(Q_{2i+1}F\bigr).
\end{aligned}
$$
These are the indices $n=5i+3$ and $n=5i+5,\,5i+6$. As $H_1(G)=1$, the law holds for every $n\ge1$ if and only if $D_i=D'_i=1$ for every $i\ge0$.

We have $Q_0=1$, $Q_1=r$ and $Q_j=rQ_{j-1}+x^5Q_{j-2}$, so
$$
\sum_{j\ge0}Q_j\,t^j=\frac1{1+rt+x^5t^2}=\frac{1+x^5t^2+rt}{(1+x^5t^2)^2+r^2t^2} .
$$
We separate the even and the odd powers of~$t$ and write $T=t^2$:
$$
\sum_{i\ge0}Q_{2i}\,T^i=\frac{1+x^5T}{(1+x^5T)^2+r^2T},\qquad\sum_{i\ge0}Q_{2i+1}\,T^i=\frac r{(1+x^5T)^2+r^2T} .
$$
We put $T=y/x^5$. The denominator becomes $V/x^5$, and, in $\F_2((x))[[y]]$,
$$
\sum_{i\ge0}D'_i\,y^i=[x^0]\,\frac{(1+y)\,x^5F}V=[x^{-1}]\,\frac{(1+y)\,x^4F}V,\qquad
\sum_{i\ge0}D_i\,y^i=[x^2]\,\frac{r\,x^5F}V=[x^{-1}]\,\frac{r\,x^2F}V .
$$
By Lemma~\ref{A:lem:resgen} and $V'=(1+y)^2x^4$ these series are
$$
\sum_{i\ge0}D'_i\,y^i=\frac{\Tr(F)}{1+y},\qquad\sum_{i\ge0}D_i\,y^i=\frac1{(1+y)^2}\Tr\Bigl(\frac r{x^2}F\Bigr).
$$
All the $D'_i$ and all the $D_i$ are equal to~$1$ if and only if both series are $1/(1+y)$, that is, $\Tr(F)=1$ and $\Tr(rF/x^2)=1+y=e/\mu$.
\end{proof}

\emph{The polynomial $\rho_*=(1-x+x^2)(1+2x^2)$,} with $\tau^*\equiv x^2+x^3$.

Let
$$
\rho_*=(1-x+x^2)(1+2x^2)=1-x+3x^2-2x^3+2x^4 .
$$
It belongs to the class A13a. We mark with a star what belongs to~$\rho_*$. We prove that $\rho_*$ satisfies~\eqref{A:A13:eq:hyp} and the law.

\emph{Step 1: the product.} As $1-x+x^2=(1+x^3)/(1+x)$ and $\prod_{k\ge0}(1+x^{2^k})=1/(1-x)$, we have
$$
\prod_{k\ge0}\bigl(1-x^{2^k}+x^{2^{k+1}}\bigr)=\frac{1-x}{1-x^3}=\frac1r .
$$
Put $\theta=\sum_{k\ge1}x^{2^k}$ and $\eta=\sum_{1\le i<j}x^{2^i+2^j}$. Then
\begin{equation}\label{A:A13:eq:theta}
\theta^2=\theta-x^2+2\eta,
\end{equation}
and $\prod_{k\ge1}(1+2x^{2^k})\equiv1+2\theta+4\eta\pmod8$. Its inverse is $\equiv1-2\theta-4\eta+4\theta^2\equiv1+2\theta+4x^2+4\eta$. So
$$
\frac1{G_*}\equiv r\,(1+2\theta+4x^2+4\eta)\pmod8 .
$$

\emph{Step 2: the two grafts.} In~\eqref{A:A13:eq:twografts} we have $c_1=-1$, and therefore
$$
f_{1*}\equiv-(1+2\alpha+4g)\pmod8,\qquad\alpha=\frac{r\,\theta}{x^2},\qquad g=\frac{r\,(x^2+\eta)}{x^2} .
$$
Both $\alpha$ and $g$ are $1+x+O(x^2)$. So $p_*\equiv-7\equiv1$ and $p_*/f_{1*}\equiv-1+2\alpha+4(g+\alpha^2)\pmod8$. Modulo~$2$, $g+\alpha^2=x+O(x^2)$. The terms of degree at least~$2$ give
\begin{equation}\label{A:A13:eq:Psi}
\widetilde\Psi_*\equiv\Psi_0+2\,\frac{g+\alpha^2+x}{x^2}\pmod4,\qquad\Psi_0=\frac{1+x-\alpha}{x^2}=\frac{x^2+x^3-r\theta}{x^4}\in\Z[[x]] .
\end{equation}

\emph{Step 3: comparison of $\Psi_0$ and $\Gamma$.} We multiply~\eqref{A:A13:eq:theta} by $r^2$ and insert $r\theta=x^2(1+x)-x^4\Psi_0$:
$$
\bigl(x^2(1+x)-x^4\Psi_0\bigr)^2=r\bigl(x^2(1+x)-x^4\Psi_0\bigr)-r^2x^2+2r^2\eta .
$$
As $r(1+x)-r^2=-rx^2$ and $r+(1+x)^2=2+3x+2x^2$, division by~$x^4$ gives
\begin{equation}\label{A:A13:eq:Psi0}
r\,\Psi_0+x^4\Psi_0^2=2x^2(1+x)\,\Psi_0-2-3x-2x^2+\frac{2r^2\eta}{x^4} .
\end{equation}
Modulo~$2$, $\bar\Psi_0$ and $\bar\Gamma$ are both roots in $\F_2[[x]]$ of $x^4X^2+rX+x$. The two roots of this polynomial have the sum $r/x^4\notin\F_2[[x]]$, so $\bar\Psi_0=\bar\Gamma$, and by~\eqref{A:A13:eq:Psi}, $\rho_*$
satisfies~\eqref{A:A13:eq:hyp}. Put $X=\bar\Gamma$, so that
\begin{equation}\label{A:A13:eq:X}
r\,X=x+x^4X^2,\qquad r\,\bar\theta=x^2+x^3+x^4X .
\end{equation}
Write $\Psi_0=\Gamma+2\xi$. We subtract~\eqref{A:A13:eq:Gamma} from~\eqref{A:A13:eq:Psi0}. Since $\Psi_0^2\equiv\Gamma^2\pmod4$, division by~$2$ gives
$$
r\,\bar\xi=(x^2+x^3)\,X+1+x^2+\frac{r^2\bar\eta}{x^4} .
$$
On the other hand, by $\bar\theta^2=\bar\theta+x^2$ and~\eqref{A:A13:eq:X},
$$
\frac{\bar g+\bar\alpha^2+x}{x^2}=\frac r{x^2}+\frac{r\,\bar\eta}{x^4}+\frac{r^2\bar\theta}{x^6}+\frac{r^2}{x^4}+\frac1x,\qquad
\frac{r^2\bar\theta}{x^6}=\frac{r\,(1+x)}{x^4}+\frac{r\,X}{x^2} .
$$
The sum of $\bar\xi$ and of this series is~$\bar\Delta_*$. In it $\bar\eta$ disappears, and $\dfrac r{x^2}+\dfrac{r(1+x)}{x^4}+\dfrac{r^2}{x^4}=0$. As $x^2(x^2+x^3)+r^2=1+x^2+x^5$, we obtain
\begin{equation}\label{A:A13:eq:Delta}
\bar\Delta_*=\frac{1+x^2+x^5}{x^2\,r}\,X+\frac{1+x^2}r+\frac1x .
\end{equation}

\emph{Step 4: the series $F_*=\bar\Delta_*^{[0]}$.} By~\eqref{A:A13:eq:X},
$$
r^2\Bigl(\bar\Delta_*+\frac1x\Bigr)=\frac{(1+x^2+x^5)(x+x^4X^2)}{x^2}+(1+x^2)\,r .
$$
The first term is $x^{-1}+x+x^4+(x^2+x^4+x^7)X^2$, and the second one is $(1+x^2)^2+x(1+x^2)$. The terms of even degree are $x^4+(x^2+x^4)X^2+(1+x^2)^2$. Hence
$$
r\,F_*=x^2+(x+x^2)X+(1+x)^2=1+(x+x^2)\,X .
$$
By~\eqref{A:A13:eq:X}, $(x+x^2)X=\dfrac{(1+x)\,r\,\bar\theta}{x^3}+\dfrac{(1+x)^2}x$. As $1+\dfrac{(1+x)^2}x=\dfrac rx$, we get
\begin{equation}\label{A:A13:eq:F}
F_*=\frac{1+x}{x^3}\,\bar\theta+\frac1x .
\end{equation}

\emph{Step 5: the traces.} We claim that
\begin{equation}\label{A:A13:eq:thetaroot}
\bar\theta=e+\frac{x^2(1+x)}r\qquad\text{at }x=x_1,\dots,x_5 .
\end{equation}
We have $\bar\theta+\bar\theta^2=x^2$. For $S=x^2(1+x)/r$, as $(1+x)\,r=1+x^3$,
$$
S+S^2=\frac{x^2(1+x^3)+x^4(1+x^2)}{r^2}=\frac{x^2(1+x^2+x^4)+x^5}{r^2}=x^2+\frac{x^5}{r^2} ,
$$
which is $x^2+\mu$ at the~$x_i$. So, as $e+e^2=\mu$, both sides of~\eqref{A:A13:eq:thetaroot} have the same value of $w+w^2$, and their difference is $0$ or~$1$. As both have a positive valuation, they are equal.

We insert this in~\eqref{A:A13:eq:F} and use~\eqref{A:A13:eq:Trq} and~\eqref{A:A13:eq:qvalues}. First, $\dfrac{(1+x)^2}{x\,r}=\dfrac1x+\dfrac1r$, so
$$
\Tr(F_*)=e\,(q_{-3}+q_{-2})+(q_{-1}+g_0)+q_{-1}=1 .
$$
Next, $\dfrac r{x^2}F_*=\dfrac{1+x^3}{x^5}\,\bar\theta+\dfrac r{x^3}$ and $\dfrac{1+x^3}{x^5}\cdot\dfrac{x^2(1+x)}r=\dfrac{(1+x)^2}{x^3}$, so
$$
\Tr\Bigl(\frac r{x^2}F_*\Bigr)=e\,(q_{-5}+q_{-2})+(q_{-3}+q_{-1})+(q_{-3}+q_{-2}+q_{-1})=\frac e\mu .
$$
By Lemma~\ref{A:lem:A13crit}, $\rho_*$ satisfies the law for every $n\ge1$.

\subsection{Examples}\label{A:A51:sec:ex}

Two examples in each of the $28$ classes. In each one, $\rho=\rho_0+4\tau$ with $\rho_0$ that of the class, and we give $\sigma=\bar\tau+\bar\tau^*$ modulo~$2$.
By Corollary~\ref{A:A51:cor:old} the law holds if and only if $\sum_i\sigma_iM_{c,i}=0$ for every $c\in\mathcal C$. This is clear when $\sigma=0$. Otherwise it is a
finite computation in $\F_2(y)$, which has been done for each example with \texttt{gexamples.sage} (for A7e, see the proof of Proposition~\ref{A:A7e:th}(ii)). So the law holds for every $n\ge1$ in all of them.
Then $H_1,\dots,H_8$ are given.

\begin{Example}[A5a]
$\rho=1-x^2-2x^3$, $\sigma=0$:
$$
1,\quad -1,\quad -2,\quad 8=2^3,\quad -16=-2^4,\quad -432=-2^4\cdot27,\quad 160=2^5\cdot5,\quad 5248=2^7\cdot41 .
$$
\end{Example}

\begin{Example}[A5a]
$\rho=1+3x^2+2x^3$, $\sigma=x^2+x^3$:
$$
\begin{gathered}
1,\quad 3,\quad -22=-2\cdot11,\quad -280=-2^3\cdot35,\quad -48=-2^4\cdot3,\quad 5008=2^4\cdot313,\\
-8842400=-2^5\cdot276325,\quad -318403200=-2^7\cdot2487525 .
\end{gathered}
$$
\end{Example}

\begin{Example}[A5b]
$\rho=1+2x+x^2+2x^4$, $\sigma=0$:
$$
\begin{gathered}
1,\quad -1,\quad -2,\quad 24=2^3\cdot3,\quad 336=2^4\cdot21,\quad -2288=-2^4\cdot143,\\
-76128=-2^5\cdot2379,\quad 1550976=2^7\cdot12117 .
\end{gathered}
$$
\end{Example}

\begin{Example}[A5b]
$\rho=1-2x+x^2+2x^4$, $\sigma=x$:
$$
\begin{gathered}
1,\quad -5,\quad 6=2\cdot3,\quad 344=2^3\cdot43,\quad -944=-2^4\cdot59,\quad -816=-2^4\cdot51,\\
267936=2^5\cdot8373,\quad 27078016=2^7\cdot211547 .
\end{gathered}
$$
\end{Example}

\begin{Example}[A5c]
$\rho=1+2x-x^2+2x^3+4x^5$, $\sigma=x^2+x^4+x^6$:
$$
\begin{gathered}
1,\quad -3,\quad -10=-2\cdot5,\quad 280=2^3\cdot35,\quad 11504=2^4\cdot719,\quad -945936=-2^4\cdot59121,\\
-105897632=-2^5\cdot3309301,\quad 10700975232=2^7\cdot83601369 .
\end{gathered}
$$
\end{Example}

\begin{Example}[A5c]
$\rho=1+2x+3x^2-2x^3+4x^5$, $\sigma=x^3+x^4+x^6$:
$$
\begin{gathered}
1,\quad 1,\quad -78=-2\cdot39,\quad -328=-2^3\cdot41,\quad 86736=2^4\cdot5421,\quad -4111056=-2^4\cdot256941,\\
-314058720=-2^5\cdot9814335,\quad 19150933376=2^7\cdot149616667 .
\end{gathered}
$$
\end{Example}

\begin{Example}[A5d]
$\rho=1-3x^2+2x^4+4x^5$, $\sigma=x^2+x^3$:
$$
\begin{gathered}
1,\quad -3,\quad 30=2\cdot15,\quad 328=2^3\cdot41,\quad 272=2^4\cdot17,\quad -36816=-2^4\cdot2301,\\
-9248160=-2^5\cdot289005,\quad 493640576=2^7\cdot3856567 .
\end{gathered}
$$
\end{Example}

\begin{Example}[A5d]
$\rho=1+x^2+4x^3+2x^4+4x^5$, $\sigma=0$:
$$
\begin{gathered}
1,\quad 1,\quad -14=-2\cdot7,\quad 136=2^3\cdot17,\quad 624=2^4\cdot39,\quad -16464=-2^4\cdot1029,\\
176032=2^5\cdot5501,\quad 5645440=2^7\cdot44105 .
\end{gathered}
$$
\end{Example}

\begin{Example}[A6a]
$\rho=1-x-2x^2$, $\sigma=0$:
$$
1,\quad -2^2,\quad 2^2\cdot9,\quad 2^3\cdot45,\quad -2^5\cdot27,\quad -2^5\cdot1863,\quad -2^6\cdot33291,\quad 2^8\cdot220887 .
$$
\end{Example}

\begin{Example}[A6a]
$\rho=1+3x+2x^2$, $\sigma=x+x^2$:
$$
1,\quad -2^2,\quad 2^2\cdot5,\quad 2^3\cdot23,\quad -2^5\cdot43,\quad 2^5\cdot3,\quad 2^6\cdot489,\quad 2^8\cdot16429 .
$$
\end{Example}

\begin{Example}[A6b]
$\rho=1+4x+2x^3+4x^4$, $\sigma=x+x^2$:
$$
\begin{gathered}
1,\quad -2^2\cdot3,\quad 2^2\cdot23,\quad 2^3\cdot5753,\quad -2^5\cdot51785,\quad -2^5\cdot3658593,\\
-2^6\cdot779609471,\quad 2^8\cdot628030535303 .
\end{gathered}
$$
\end{Example}

\begin{Example}[A6b]
$\rho=1+4x^2+2x^3+4x^4$, $\sigma=0$:
$$
1,\quad 2^2,\quad -2^2\cdot9,\quad -2^3\cdot63,\quad 2^5\cdot289,\quad -2^5\cdot11057,\quad -2^6\cdot256103,\quad -2^8\cdot5595099 .
$$
\end{Example}

\begin{Example}[A6c]
$\rho=1+2x-2x^2+2x^3+4x^5$, $\sigma=0$:
$$
\begin{gathered}
1,\quad -2^2,\quad -2^2\cdot5,\quad 2^3\cdot43,\quad 2^5\cdot2019,\quad -2^5\cdot100719,\\
-2^6\cdot7208295,\quad 2^8\cdot164402573 .
\end{gathered}
$$
\end{Example}

\begin{Example}[A6c]
$\rho=1-2x+2x^2+2x^3+4x^5$, $\sigma=x+x^2$:
$$
1,\quad -2^2,\quad -2^2\cdot5,\quad 2^3\cdot107,\quad 2^5\cdot25,\quad 2^5\cdot497,\quad -2^6\cdot203487,\quad -2^8\cdot7822873 .
$$
\end{Example}

\begin{Example}[A7a]
$\rho=1+2x+x^2+2x^3$, $\sigma=0$:
$$
1,\quad -1,\quad 2^2,\quad 2^3\cdot19,\quad -2^3\cdot95,\quad -2^5\cdot495,\quad -2^6\cdot2277,\quad 2^6\cdot93587 .
$$
\end{Example}

\begin{Example}[A7a]
$\rho=1+2x-3x^2+2x^3+4x^4$, $\sigma=x^2+x^4$:
$$
1,\quad -5,\quad -2^2\cdot11,\quad 2^3\cdot17,\quad 2^3\cdot13543,\quad -2^5\cdot410701,\quad 2^6\cdot6953131,\quad 2^6\cdot302828867 .
$$
\end{Example}

\begin{Example}[A7b]
$\rho=1+3x^2+2x^4$, $\sigma=0$:
$$
1,\quad 3,\quad -2^2\cdot3,\quad -2^3,\quad 2^3\cdot5,\quad -2^5\cdot45,\quad -2^6\cdot207,\quad -2^6\cdot437 .
$$
\end{Example}

\begin{Example}[A7b]
$\rho=1-x^2-2x^4$, $\sigma=x^2+x^4$:
$$
1,\quad -1,\quad 2^2,\quad 2^3\cdot5,\quad -2^3\cdot45,\quad -2^5\cdot27,\quad -2^6\cdot135,\quad 2^6\cdot4455 .
$$
\end{Example}

\begin{Example}[A7c]
$\rho=1+x^2+2x^3+4x^6$, $\sigma=0$:
$$
1,\quad 1,\quad -2^2,\quad -2^3\cdot3,\quad -2^3\cdot15,\quad 2^5\cdot97,\quad -2^6\cdot4305,\quad -2^6\cdot30821 .
$$
\end{Example}

\begin{Example}[A7c]
$\rho=1+x^2+2x^3+4x^5+4x^8$, $\sigma=x^5+x^6+x^8$:
$$
1,\quad 1,\quad -2^2,\quad 2^3,\quad 2^3\cdot7,\quad -2^5\cdot29,\quad 2^6\cdot99,\quad -2^6\cdot513 .
$$
\end{Example}

\begin{Example}[A7d]
$\rho=1+2x-x^2+2x^4+4x^6$, $\sigma=x^2+x^4$:
$$
1,\quad -3,\quad -2^2,\quad 2^3\cdot11,\quad 2^3\cdot699,\quad -2^5\cdot383,\quad -2^6\cdot283951,\quad 2^6\cdot10321191 .
$$
\end{Example}

\begin{Example}[A7d]
$\rho=1-2x-x^2+2x^4+4x^6$, $\sigma=x+x^2+x^4$:
$$
\begin{gathered}
1,\quad -7,\quad 2^2\cdot13,\quad 2^3\cdot225,\quad -2^3\cdot1521,\quad -2^5\cdot32549,\\
2^6\cdot281927,\quad 2^6\cdot126885259 .
\end{gathered}
$$
\end{Example}

\begin{Example}[A7e]
$\rho=1+2x+x^2+4x^3+4x^4+2x^6$, $\sigma=0$:
$$
1,\quad -1,\quad -2^2,\quad 2^3\cdot69,\quad -2^3\cdot589,\quad -2^5\cdot417,\quad 2^6\cdot6171,\quad 2^6\cdot343435 .
$$
\end{Example}

\begin{Example}[A7e]
$\rho=1+2x-3x^2+2x^6$, $\sigma=x^2+x^3+x^4$:
$$
1,\quad -5,\quad 2^2,\quad 2^3\cdot179,\quad 2^3\cdot87,\quad -2^5\cdot3083,\quad -2^6\cdot64971,\quad 2^6\cdot23704471 .
$$
\end{Example}

\begin{Example}[A8a]
$\rho=1+4x+2x^4$, $\sigma=0$:
$$
\begin{gathered}
1,\quad -2^2\cdot3,\quad 2^3\cdot15,\quad 2^3\cdot4181,\quad -2^4\cdot35175,\quad -2^6\cdot288283,\\
-2^7\cdot63456789,\quad 2^7\cdot494981329649 .
\end{gathered}
$$
\end{Example}

\begin{Example}[A8a]
$\rho=1+4x^2+2x^4$, $\sigma=x+x^2$:
$$
1,\quad 2^2,\quad -2^3\cdot5,\quad -2^3\cdot35,\quad 2^4\cdot273,\quad -2^6\cdot3705,\quad -2^7\cdot162355,\quad -2^7\cdot3908483 .
$$
\end{Example}

\begin{Example}[A8b]
$\rho=1+6x+2x^2+2x^4+4x^5$, $\sigma=x+x^2$:
$$
\begin{gathered}
1,\quad-2^2\cdot7,\quad2^3\cdot129,\quad2^3\cdot96245,\quad-2^4\cdot5908503,\quad-2^6\cdot217248109,\\
2^7\cdot241228341075,\quad2^7\cdot7997118221091425 .
\end{gathered}
$$
\end{Example}

\begin{Example}[A8b]
$\rho=1+2x+6x^2+2x^4+4x^5$, $\sigma=0$:
$$
\begin{gathered}
1,\quad2^2,\quad-2^3\cdot39,\quad-2^3\cdot99,\quad2^4\cdot79209,\quad-2^6\cdot7149315,\\
-2^7\cdot1659442963,\quad2^7\cdot102590702125 .
\end{gathered}
$$
\end{Example}

\begin{Example}[A8c]
$\rho=1+3x+2x^2+2x^3+4x^4$, $\sigma=x+x^2$:
$$
1,\quad -2^2,\quad 2^3\cdot3,\quad 2^3\cdot107,\quad -2^4\cdot129,\quad -2^6\cdot3157,\quad -2^7\cdot25845,\quad 2^7\cdot3862061 .
$$
\end{Example}

\begin{Example}[A8c]
$\rho=1+3x+2x^2+2x^3+4x^6+4x^7$, $\sigma=x+x^2+x^4+x^6+x^7$:
$$
1,\quad -2^2,\quad 2^3\cdot5,\quad 2^3\cdot197,\quad -2^4\cdot1211,\quad -2^6\cdot12483,\quad -2^7\cdot246167,\quad 2^7\cdot24510895 .
$$
\end{Example}

\begin{Example}[A9a]
$\rho=1+2x-x^2$, $\sigma=0$:
$$
1,\quad -3,\quad 2,\quad 2^2\cdot55,\quad 2^3\cdot215,\quad -2^5\cdot441,\quad -2^6\cdot9873,\quad 2^6\cdot609055 .
$$
\end{Example}

\begin{Example}[A9a]
$\rho=1-2x+3x^2$, $\sigma=x+x^2$:
$$
1,\quad -3,\quad -2\cdot9,\quad 2^2\cdot27,\quad 2^3\cdot81,\quad 2^5\cdot243,\quad -2^6\cdot16767,\quad 2^6\cdot282123 .
$$
\end{Example}

\begin{Example}[A9b]
$\rho=1+x^2+2x^3+2x^4+4x^5$, $\sigma=x+x^2+x^3+x^4$:
$$
1,\quad 1,\quad -2,\quad 2^2,\quad 2^3\cdot7,\quad 2^5\cdot31,\quad 2^6\cdot11,\quad -2^6\cdot677 .
$$
\end{Example}

\begin{Example}[A9b]
$\rho=1+x^2-2x^3-2x^4+4x^5$, $\sigma=x+x^2$:
$$
1,\quad 1,\quad -2\cdot3,\quad 2^2\cdot5,\quad -2^3\cdot7,\quad -2^5\cdot7,\quad 2^6\cdot15,\quad 2^6\cdot4899 .
$$
\end{Example}

\begin{Example}[A9c]
$\rho=1-x^2+4x^3+4x^7$, $\sigma=x^3+x^4$:
$$
1,\quad -1,\quad -2\cdot7,\quad 2^2\cdot35,\quad -2^3\cdot97,\quad -2^5\cdot353,\quad 2^6\cdot2643,\quad -2^6\cdot23249 .
$$
\end{Example}

\begin{Example}[A9c]
$\rho=1-x^2+4x^3+4x^{12}$, $\sigma=x^3+x^4+x^7+x^{12}$:
$$
1,\quad -1,\quad -2\cdot7,\quad 2^2\cdot35,\quad -2^3\cdot125,\quad -2^5\cdot1125,\quad 2^6\cdot3445,\quad 2^6\cdot687333 .
$$
\end{Example}

\begin{Example}[A9d]
$\rho=1+2x+x^2+2x^3+2x^4+4x^5+4x^7$, $\sigma=0$:
$$
1,\quad -1,\quad 2,\quad 2^2\cdot5,\quad 2^3,\quad -2^5\cdot189,\quad -2^6\cdot10143,\quad 2^6\cdot5276943 .
$$
\end{Example}

\begin{Example}[A9d]
$\rho=1+2x+x^2-2x^3+2x^4+4x^7+4x^8$, $\sigma=x^3+x^5+x^8$:
$$
1,\quad -1,\quad -2\cdot7,\quad 2^2\cdot15,\quad 2^3\cdot243,\quad 2^5\cdot141,\quad -2^6\cdot863,\quad -2^6\cdot2901657 .
$$
\end{Example}

\begin{Example}[A10a]
$\rho=1+x^2+2x^4+2x^5$, $\sigma=0$:
$$
1,\quad 1,\quad 2,\quad -2^2\cdot5,\quad 2^3\cdot21,\quad 2^4\cdot111,\quad 2^5\cdot101,\quad -2^7\cdot541 .
$$
\end{Example}

\begin{Example}[A10a]
$\rho=1-3x^2+2x^4-2x^5$, $\sigma=x^2+x^5$:
$$
1,\quad -3,\quad 2\cdot15,\quad 2^2\cdot73,\quad -2^3\cdot113,\quad -2^4\cdot1785,\quad -2^5\cdot79707,\quad 2^7\cdot639535 .
$$
\end{Example}

\begin{Example}[A10b]
$\rho=1+2x+3x^2+2x^3+2x^5$, $\sigma=x^3+x^4+x^7$:
$$
1,\quad 1,\quad -2\cdot15,\quad 2^2\cdot39,\quad 2^3\cdot161,\quad -2^4\cdot5429,\quad -2^5\cdot30725,\quad 2^7\cdot243327 .
$$
\end{Example}

\begin{Example}[A10b]
$\rho=1+2x-x^2+2x^3+4x^4+2x^5$, $\sigma=x^2+x^3+x^7$:
$$
1,\quad -3,\quad -2\cdot11,\quad 2^2\cdot53,\quad -2^3\cdot407,\quad -2^4\cdot46061,\quad 2^5\cdot1647645,\quad 2^7\cdot20465605 .
$$
\end{Example}

\begin{Example}[A10c]
$\rho=1+3x^2+2x^3+2x^5+4x^{11}$, $\sigma=x^2+x^5$:
$$
1,\quad 3,\quad -2\cdot11,\quad -2^2\cdot49,\quad 2^3\cdot49,\quad -2^4\cdot441,\quad -2^5\cdot112113,\quad -2^7\cdot600273 .
$$
\end{Example}

\begin{Example}[A10c]
$\rho=1-x^2+2x^3-2x^5+4x^{11}$, $\sigma=0$:
$$
1,\quad -1,\quad -2,\quad 2^2,\quad -2^3,\quad -2^4,\quad 2^5\cdot3,\quad -2^7 .
$$
\end{Example}

\begin{Example}[A10d]
$\rho=1+2x+5x^2+2x^4+2x^5+4x^{11}$, $\sigma=x^2+x^3+x^5+x^6+x^7$:
$$
1,\quad 3,\quad -2\cdot95,\quad 2^2\cdot177,\quad 2^3\cdot48089,\quad -2^4\cdot5365525,\quad -2^5\cdot645029329,\quad 2^7\cdot12979011297 .
$$
\end{Example}

\begin{Example}[A10d]
$\rho=1+2x+x^2-2x^4+2x^5+4x^{11}$, $\sigma=x^3+x^4+x^5+x^6+x^7$:
$$
1,\quad -1,\quad 2,\quad 2^2\cdot15,\quad -2^3\cdot55,\quad -2^4\cdot537,\quad 2^5\cdot12849,\quad 2^7\cdot161671 .
$$
\end{Example}

\begin{Example}[A11a]
$\rho=1+x+2x^2+2x^3$, $\sigma=0$:
$$
1,\quad 2,\quad -2^3,\quad -2^4,\quad 2^4\cdot5,\quad -2^5\cdot15,\quad -2^6\cdot69,\quad -2^7\cdot161 .
$$
\end{Example}

\begin{Example}[A11a]
$\rho=1+x-2x^2-2x^3$, $\sigma=x^2+x^3$:
$$
1,\quad -2,\quad 2^3,\quad 2^4\cdot3,\quad -2^4\cdot27,\quad -2^5\cdot81,\quad -2^6\cdot405,\quad 2^7\cdot3645 .
$$
\end{Example}

\begin{Example}[A11b]
$\rho=1+x+2x^2+2x^4+2x^5$, $\sigma=0$:
$$
1,\quad 2,\quad -2^3,\quad -2^4\cdot3,\quad 2^4\cdot299,\quad -2^5\cdot539,\quad -2^6\cdot931,\quad 2^7\cdot19115 .
$$
\end{Example}

\begin{Example}[A11b]
$\rho=1+x-2x^2-2x^4-2x^5$, $\sigma=x^2+x^4+x^5$:
$$
1,\quad -2,\quad 2^3,\quad 2^4\cdot17,\quad -2^4\cdot461,\quad -2^5\cdot1069,\quad -2^6\cdot10299,\quad 2^7\cdot1147717 .
$$
\end{Example}

\begin{Example}[A12a]
$\rho=1-2x-2x^3+4x^4$, $\sigma=x+x^3$:
$$
1,\quad -2\cdot3,\quad 2^3,\quad 2^3\cdot71,\quad 2^4\cdot771,\quad -2^5\cdot8685,\quad 2^6\cdot162891,\quad 2^8\cdot4290975 .
$$
\end{Example}

\begin{Example}[A12a]
$\rho=1+2x+2x^3-4x^4$, $\sigma=0$:
$$
1,\quad -2,\quad 2^3,\quad 2^3\cdot141,\quad 2^4\cdot463,\quad -2^5\cdot14631,\quad -2^6\cdot243861,\quad 2^8\cdot3972043 .
$$
\end{Example}

\begin{Example}[A12b]
$\rho=1-2x^2-2x^3+4x^5$, $\sigma=x^2+x^3$:
$$
1,\quad -2,\quad 2^3,\quad 2^3,\quad -2^4\cdot17,\quad -2^5\cdot489,\quad 2^6\cdot5229,\quad 2^8\cdot81135 .
$$
\end{Example}

\begin{Example}[A12b]
$\rho=1+2x^2+2x^3-4x^5$, $\sigma=0$:
$$
1,\quad 2,\quad -2^3,\quad -2^3\cdot25,\quad 2^4\cdot23,\quad 2^5\cdot2693,\quad -2^6\cdot66471,\quad -2^8\cdot546919 .
$$
\end{Example}

\begin{Example}[A13a]
$\rho=1-x+3x^2-2x^3+2x^4$, $\sigma=0$:
$$
1,\quad 1,\quad -2^2,\quad -2^2\cdot3,\quad 2^4,\quad 2^5\cdot3,\quad -2^5\cdot21,\quad -2^7\cdot31 .
$$
\end{Example}

\begin{Example}[A13a]
$\rho=1-x-x^2+2x^3-2x^4$, $\sigma=x^2+x^3+x^4$:
$$
1,\quad -3,\quad 2^2\cdot5,\quad 2^2\cdot17,\quad -2^4\cdot39,\quad -2^5\cdot171,\quad -2^5\cdot3483,\quad 2^7\cdot9315 .
$$
\end{Example}
\subsection{The classes N1 and N2}
N1 is $\rho\equiv1-x^2+2x^5\pmod4$; its law is $\nu_2(H_n(G))=n-2+[\,n\equiv0,1,4,7\pmod{10}\,]$. N2 is $\rho\equiv1+2x+2x^2+2x^4+2x^6+2x^8\pmod4$; its law is
$\nu_2(H_n(G))=n-1+[\,n\equiv2,3,10,11\pmod{12}\,]$. These classes have no separate proof: the law for $\rho_*=1-x^2+2x^5$, resp.\ $\rho_*=1+6x+2x^2+2x^4+2x^6+2x^8$, is given by Theorem~\ref{A:th:A52a} (Corollary~\ref{A:A51:cor:old}).
For $\deg\tau\le16$ and $\sigma=\bar\tau+\bar\tau^*$, the condition~\eqref{A:A51:eq:condiii} is, for N1,
$$
\begin{gathered}
\sigma_2+\sigma_4+\sigma_5+\sigma_8+\sigma_{12}+\sigma_{14}+\sigma_{16}=\sigma_3+\sigma_4+\sigma_8+\sigma_{14}+\sigma_{16}=\sigma_6+\sigma_8+\sigma_{14}+\sigma_{16}=0,\\
\sigma_7+\sigma_{12}+\sigma_{14}=\sigma_9+\sigma_{16}=\sigma_{11}=\sigma_{13}=\sigma_{15}=0,
\end{gathered}
$$
and for N2
$$
\sigma_1+\sigma_2=\sigma_7+\sigma_9+\sigma_{14}=\sigma_{13}=0 .
$$
All the $90$, resp.\ $16$, sequences of these classes found by the search satisfy it. In particular, the law of N1 holds for every $\rho\equiv1-x^2+2x^5\pmod8$, and the law of N2 for every $\rho\equiv1+6x+2x^2+2x^4+2x^6+2x^8\pmod8$, in all degrees.

\begin{Example}[N1]
$\rho=1-x^2+2x^5$, $\sigma=0$:
$$
1,\quad -1,\quad 2,\quad 2^3,\quad 2^3,\quad -2^4,\quad -2^6\cdot5,\quad 2^6\cdot15 .
$$
\end{Example}

\begin{Example}[N2]
$\rho=1+2x-2x^2-2x^4-2x^6-2x^8$, that is $\rho_*+4(-x-x^2-x^4-x^6-x^8)$, so $\sigma=x+x^2+x^4+x^6+x^8$:
$$
1,\quad -2^2,\quad 2^3,\quad 2^3\cdot129,\quad -2^4\cdot1265,\quad -2^5\cdot12949,\quad -2^6\cdot385739,\quad 2^7\cdot150311935 .
$$
\end{Example}

\subsection{Four more classes}
For four classes modulo~$4$ the law~\eqref{A:A51:eq:law} was only a numerical observation, for polynomials outside the range of the search. They are now proved.

\begin{Corollary}[the classes A7f, A7g, A7h and A8d]\label{A:U:cor:four}
Let $\rho=\rho_0+4\tau$ with $\tau\in x\Z[x]$, $\deg\tau\le16$, and let $\sigma=\bar\tau+\bar\tau^*$, where $\rho_0$ and $\tau^*$ are given by
\begin{center}\footnotesize\renewcommand{\arraystretch}{1.12}
$\begin{array}{l|l|l|l}
\text{class}&\rho_0&\tau^*&\text{law}\\ \hline
\text{A7f}&1-x^2+2x^3+2x^4+2x^6&x^3+x^7&n-2+[\,n\equiv0,1\ (3)\,]\\
\text{A7g}&1+x^2+2x^6&x^2+x^5+x^7&\text{the same}\\
\text{A7h}&1+2x-x^2+2x^3+2x^4+2x^6&x^2+x^5&\text{the same}\\
\text{A8d}&1+x+2x^4&x^2+x^8+x^{10}&n-1+[\,n\equiv2,3\ (4)\,]
\end{array}$
\end{center}
The law of the table holds for $\nu_2(H_n(G))$ and every $n\ge1$ if and only if, for A7f, A7g and~A7h,
$$
\begin{gathered}
\sigma_2+\sigma_4=\sigma_3+\sigma_4+\sigma_8+\sigma_{14}+\sigma_{16}=\sigma_5+\sigma_8+\sigma_{10}+\sigma_{14}+\sigma_{16}=0,\\
\sigma_7+\sigma_{12}+\sigma_{14}=\sigma_9+\sigma_{16}=\sigma_{11}=\sigma_{13}=\sigma_{15}=0,
\end{gathered}
$$
and, for A8d,
$$
\begin{gathered}
\sigma_1+\sigma_5+\sigma_9+\sigma_{11}=\sigma_2+\sigma_5+\sigma_9+\sigma_{11}=\sigma_3+\sigma_7+\sigma_{13}=\sigma_6+\sigma_7+\sigma_{11}=0,\\
\sigma_8+\sigma_9=\sigma_{10}+\sigma_{11}=\sigma_{12}+\sigma_{13}=\sigma_{14}=\sigma_{15}=\sigma_{16}=0 .
\end{gathered}
$$
\end{Corollary}

\begin{proof}
For A7f, A7g and A7h the H-fraction of $\bar\Phi$ is that of the class A7e: $h=2$, $p=2$, $(k_0,k_1)=(2,2)$, $U_1=1$, $U_2=1+x^2$, $T=6$. For A8d, $h=1$, $p=2$, $(k_0,k_1)=(2,0)$, $U_1=1$, $U_2=1+x$, $T=4$, $a=1+x$ and $E=0$. As for
Corollary~\ref{A:A51:cor:old}, a finite exact computation (\texttt{four.sage}) verifies the relations~\eqref{A:U:eq:check}, the hypothesis (H), the test of Lemma~\ref{A:A51:lem:inj} and $\Theta_c(\rho_0+4\tau^*)=0$ for every $c\in\mathcal C$, and gives the equations~\eqref{A:A51:eq:condiii}. Apply Theorem~\ref{A:th:A52a}(ii) and
Theorem~\ref{A:th:A51}(iii). The case $n=1<h$ is clear, since $H_1(G)=1$.
\end{proof}

\subsection{The classes of degree at most six}\label{A:U:sec:class}
A class modulo~$4$ is given by a polynomial $\rho_0$ with $\rho_0(0)=1$, whose other coefficients are taken in $\{0,1,2,3\}$. There are $256$ classes with $\deg\rho_0\le6$ and $\deg\bar\rho_0\le2$.

\begin{Theorem}\label{A:U:th:class}
The $256$ classes modulo~$4$ with $\deg\rho_0\le6$ and $\deg\bar\rho_0\le2$ are of the following four types.
\begin{enumerate}
\item[(a)] There are gaps, and the law~\eqref{A:A51:eq:law} holds for at least one $\rho\equiv\rho_0\pmod4$.
\item[(b)] There is no gap, and $\vv(H_n(G))=n-h$ for every $\rho\equiv\rho_0\pmod4$ and every $n\ge h$.
\item[(c)] The law~\eqref{A:A51:eq:law} is false for every $\rho\equiv\rho_0\pmod4$.
\item[(d)] The law~\eqref{A:A51:eq:law} is false for every $\rho=\rho_0+4\tau$ with $\tau\in x\Z[x]$ and $\deg\tau\le40$.
\end{enumerate}
The numbers of classes of each type are, according to $r=\bar\rho_0$:
\begin{center}\renewcommand{\arraystretch}{1.1}
\begin{tabular}{l|cccc|c}
 & $r=1$ & $r=1+x$ & $r=1+x^2$ & $r=1+x+x^2$ & total\\ \hline
\textup{(a)} & $32$ & $30$ & $48$ & $4$ & $114$\\
\textup{(b)} & $8$ & $8$ & $0$ & $0$ & $16$\\
\textup{(c)} & $24$ & $23$ & $16$ & $28$ & $91$\\
\textup{(d)} & $0$ & $3$ & $0$ & $32$ & $35$
\end{tabular}
\end{center}
\end{Theorem}

The file \texttt{classification.txt} gives a polynomial with the law for each class of type~(a). We do not know whether the restriction $\deg\tau\le40$ can be removed in~(d). \begin{proof}
Let $\rho_0$ represent one of the classes. By Lemma~\ref{A:U:lem:mahler}, the substitution $z=x^{2h}\bar\Phi$ transforms~\eqref{A:U:eq:quad} into $z^2+rz+x^{2h}C=0$. So $\bar\Phi$ is a rational function if and only if this equation has a solution in~$\F_2[x]$. This is the case for $24$ classes. Then the Hankel matrices of $\bar\Phi$ have
bounded rank, say at most~$b$. An $l\times l$ matrix over~$R$ whose reduction modulo~$2$ has rank at most~$b$ has a determinant divisible by~$2^{l-b}$ (use the Smith normal form over the local ring~$R$). So $H_l(\Phi)\equiv0\pmod4$ for $l\ge b+2$, and the law~\eqref{A:A51:eq:law} is false. In $67$ other classes one finds an exponent $k_j\ge3$; then $H_{s_j+2}(\Phi)\equiv0\pmod4$ by Lemma~\ref{A:lem:mod4}, and the law is false again. Both properties depend only on $\rho$ modulo~$4$. This gives~(c).

In the other $165$ classes the H-fraction is purely periodic with $k_j\le2$; the period is proved with Lemma~\ref{A:U:lem:a}(a). In $16$ classes all the $k_j$ are~$0$, so every $H_l(\Phi)$ is odd, and (b) follows from Lemma~\ref{A:A51:lem:graft2}. For the remaining $149$ classes consider the equations
$D^{(c)}_i(\rho_0+4\tau)=1$ for the gap classes~$c$ and all~$i$ with $s_c+Ti\le200$. By Lemma~\ref{A:A51:lem:delta}, they are linear equations over~$\F_2$ in the~$\bar\tau_i$. In $35$ classes they have no solution with $\deg\tau\le40$; this is~(d). In the other $114$ classes we take a solution~$\tau^*$ of least degree, which is at most~$40$. We verify~(H) and
compute the sets $\mathcal A_c$ of the proof of Theorem~\ref{A:th:A52b} for $\rho_*=\rho_0+4\tau^*$ and the numbers $D^{(c)}_j(\rho_*)$ for $j<2^{k_0}$. They are all equal to~$1$, so the law holds for~$\rho_*$ by Theorem~\ref{A:th:A52b}. This gives~(a). In all cases $k_0\le8$. The computation is done by the program
\texttt{classify.sage}, and its output \texttt{classification.txt} contains for each class its type, the data of the H-fraction, and~$\tau^*$ in the case~(a).
\end{proof}

The $28$ classes A5a--A13a, the class N1 and the four classes of Corollary~\ref{A:U:cor:four} are among the $114$ classes in~(a); the class N2 has degree~$8$. For the other $81$ classes in~(a) the search found no polynomial with the law, since its range contains only small coefficients.

\subsection{\texorpdfstring{The class of $1+x+x^2$ modulo $4$}{The class of 1+x+x**2 modulo 4}}
Let $\rho\equiv1+x+x^2\pmod4$; this is one of the four classes in~(a) with $r=1+x+x^2$. For $\rho=1+x+x^2$, $xG$ is the generating function of Stern's sequence $(s(n))_{n\ge0}$, and $H_n(G)=\det(s(i+j+1))_{0\le i,j\le n-1}$ is
the shifted determinant for which a conjecture is stated in~\cite{HanStern}.

\begin{Proposition}\label{A:U:prop:stern}
Let $\rho=1+x+x^2+4\tau$ with $\tau=\sum_{i=1}^8\tau_ix^i\in x\Z[x]$. Then $\vv(H_n(G))=n-2$ if $n\ge2$ and $n\equiv2,3\pmod4$. The law
\begin{equation}\label{A:U:eq:sternclass}
\vv(H_n(G))=n-2+[\,n\equiv0,1\!\!\pmod4\,]\qquad(n\ge1)
\end{equation}
holds if and only if the four integers $\tau_2+\tau_6+\tau_8$, $\tau_3+\tau_6$, $\tau_5+\tau_6$ and $\tau_7+\tau_8$ are odd.
\end{Proposition}

\begin{proof}
Here $h=2$, $p=2$, $(k_0,k_1)=(0,2)$, $U_1=1$, $U_2=1+x+x^2$, $a=1+x+x^2$, $T=4$ and $E=0$; the only gap class is $c=1$, and $K_1=3$. The relations~\eqref{A:U:eq:check}, the hypothesis~(H) and the hypothesis of Lemma~\ref{A:A51:lem:inj} are verified by a finite computation. The four conditions are the
system $\sum_i\bar\tau_iM_{1,i}=\Theta_1(1+x+x^2)$ given by Theorem~\ref{A:th:A52a}(iii), for $i\le8$, computed by the program \texttt{stern.sage}.
\end{proof}

For example, \eqref{A:U:eq:sternclass} holds for $\rho=1+x+x^2+4x^6+4x^7$. For Stern's sequence itself, $\tau=0$, the four conditions fail, and \eqref{A:U:eq:sternclass} is false; this agrees with the exceptional value $H_4=0$ in the conjecture of~\cite{HanStern}. So this sequence needs a finer
analysis, which the present method does not give. For $xG$ the class of $1+x+x^2$ modulo~$4$ is treated in Part~E (Theorem~\ref{E:E1:th}).

\subsection{The data in one class}
For A6b (and A6c), $\bar\Phi$ has the H-fraction with $k=(1,0)^*$ and $U_j=1$, so $Q_0=1$, $Q_1=1$, $Q_2=1+x^3$, $a=1$, $T=3$, $E=0$, $\mathcal V=(1+y)^2x^3+y$, and $\mathcal C=\{0\}$. Here $s_0=0$,
$R_0=Q_2+Q_0=x^3$, $g_0=x^3+yx^3$, and at the roots $x^3=y/(1+y)^2$, $\mathcal V'=(1+y)^2x^2$; so $w_{0,0}=1/(1+y)$. Next $A_0=x^{-1}$, so $m_0=x^{-1}/(1+y)=\frac{1+y}{y}x^2$ in~$K$. One finds
$m_0^4=\frac1{y(1+y)}m_0$, so $P_0(w)=w^4+\frac{w}{y(1+y)}$, and
$$
\begin{gathered}
M_{0,1}=M_{0,2}=\frac1{y(1+y)^2},\qquad M_{0,3}=M_{0,6}=0,\\
M_{0,4}=M_{0,8}=\frac1{(1+y)^4},\qquad M_{0,5}=\frac{y^2}{(1+y)^8},\qquad M_{0,7}=\frac y{(1+y)^6}.
\end{gathered}
$$

\subsection{What remains}\label{A:A51:sec:remains}

\begin{enumerate}
\item \emph{Classes without a polynomial with the law.} In some classes which satisfy~(H) we found no polynomial with the law, almost always for $\bar\rho=1+x+x^2$ (Theorem~\ref{A:U:th:class}(d)). We have no explanation, and
we do not know if the bound on the degree of~$\tau$ can be removed there.
\item \emph{Reach.} The law~\eqref{A:A51:eq:law} has slope~$1$ and excess at most~$1$. Every such law observed in the search is now proved, so these theorems do not prove any of the sequences that are still open (Section~\ref{A:sec:open});
a larger excess at some gaps needs one more level of lifting.
\item \emph{Extensions.} \redtext{The same proof should work for an ultimately periodic H-fraction (finitely many corrections in~\eqref{A:A51:eq:genQ}), and for $\deg\bar\rho\ge3$ when the
number of grafts is adapted}; neither is done.
\end{enumerate}

\section{How the methods are related}\label{A:sec:rel}

\begin{Proposition}
Theorem~\ref{A:th:A3} is contained in Theorems~\ref{A:th:A1} and~\ref{A:th:A2}.
\end{Proposition}

\begin{proof}
Let $\rho=1+cx$ and $t=\nu_2(c(c-1))\ge1$. Then $c_1+c_2-c_1^{\,2}=-c(c-1)\equiv2^t\pmod{2^{t+1}}$, and the other conditions of
Theorem~\ref{A:th:A1} (if $t=1$) or of Theorem~\ref{A:th:A2} (if $t\ge2$) hold, since $c_j=0$ for $j\ge2$.
\end{proof}

Theorem~\ref{A:th:A4} is of a different nature: its condition is modulo an odd prime~$p$, and it gives an information at the
prime~$p$. In degree~$1$ its polynomials $\rho=1+cx$ are covered by Theorem~\ref{A:th:A3}, since $c^2\equiv-1\pmod p$ with $p$ odd
excludes $c=0$ and $c=1$. In degree $\ge2$ it reaches polynomials to which no other theorem applies, for instance $1+2x+5x^2$
(Example~\ref{A:ex:A4deg2}): $c_2$ is odd, which excludes Theorems~\ref{A:th:A1} and~\ref{A:th:A2}, and it is
$\equiv1+2x+x^2\pmod4$, which is none of the classes A5a--A13a, A14a and A14b;
it is in the class of Theorem~\ref{A:th:A18a}, but with $t=x^2$ and $c(t)=1$, for which~\eqref{A:A18a:eq:S} fails. It also meets the other theorems: $1+2x$ satisfies Theorems~\ref{A:th:A1} and~\ref{A:th:A4}, and
$1+12x-5x^2+10x^3$ satisfies Theorem~\ref{A:th:A4} with $p=5$ and, in the class A5a, the condition~\eqref{A:A51:eq:condiii}.

The $28$ classes A5a--A13a are different classes modulo~$4$. They do not meet Theorem~\ref{A:th:A2}, and they meet Theorem~\ref{A:th:A1} at most when
$\bar\rho\in\{1,1+x\}$, that is in A6, A8, A11 and A12. In A6 and A8 we have $c_1+c_2-c_1^{\,2}\equiv0\pmod4$, which excludes Theorem~\ref{A:th:A1}. In A11 and A12,
$\nu_2(H_3)\ge3$ by Theorem~\ref{A:th:A51}(i), whereas Theorem~\ref{A:th:A1} gives $\nu_2(H_3)=2$. The classes N1 and~N2 are different from these $28$ classes, and they meet neither Theorem~\ref{A:th:A1} nor Theorem~\ref{A:th:A2}: in N1, $c_2$ is odd; in N2,
$c_1+c_2-c_1^{\,2}\equiv0\pmod4$, and $\nu_2(H_n)=n-1$ for infinitely many~$n$.

Theorems~\ref{A:th:A14a} and~\ref{A:th:A14b} are disjoint from each other, since their classes modulo~$4$ are different, and from all the other theorems of this part except possibly~\ref{A:th:A4}, \ref{A:th:A19a}, \ref{A:th:A19b}
and~\ref{A:th:A20a}, since $\bar\rho=(1+x)^3$ only in them.

Theorems~\ref{A:th:A18a} and~\ref{A:th:A18b} are disjoint from each other, since their classes modulo~$4$ are different, and from all the other theorems of this part
except possibly~\ref{A:th:A4}, \ref{A:th:A19a}, \ref{A:th:A19b} and~\ref{A:th:A20a}: in them $\nu_2(H_2)\le1$ and $\nu_2(H_n)=2n+O(1)$, whereas in the others either $\nu_2(H_n)=n+O(1)$, or (Theorem~\ref{A:th:A2}) $\nu_2(H_n)=t(n-1)$ with
$\nu_2(H_2)=t\ge2$.

Theorem~\ref{A:th:A20a}, like Theorem~\ref{A:th:A4}, gives an information at an odd prime~$p$, but the two are never satisfied at the same~$p$: in A4, $p\nmid c_1$, and in A20a, $p\mid c_1$. For odd~$p$ its
condition is modulo~$p^2$ and is independent of the conditions modulo powers of~$2$ of the other theorems, so it can hold together with them: $1+3x$ satisfies Theorems~\ref{A:th:A1} and~\ref{A:th:A20a} ($p=3$). To the $12$ polynomials
of Subsection~\ref{A:A20:sec:search} no other theorem applies.

Theorems~\ref{A:th:A19a} and~\ref{A:th:A19b} are of the same kind, with conditions modulo~$p^3$. At one prime~$p$, at most one of the Theorems~\ref{A:th:A4}, \ref{A:th:A19a}, \ref{A:th:A19b} and~\ref{A:th:A20a} applies: A4 needs $p\nmid c_1$; in A19a, in the notation of A20a,
$a+b\equiv0$, which A20a excludes; and in~A19b, unlike A19a and~A20a, $c_3$ is not divisible by~$p^2$. For $p=2$ they give the laws of the classes A8a and A6b (Remark~\ref{A:A19:rem:two}).

The direct proof of Theorem~\ref{A:th:A3} remains useful: Proposition~\ref{A:prop:fix} gives the $J$-fraction itself and works at
every prime, which is what Theorem~\ref{A:th:A4} uses.

\section{What is not proved}\label{A:sec:open}

A computer search tested $1064052$ polynomials~$\rho$ (every $\rho$ of degree $d$ with $|c_i|\le C$ for $(d,C)$ up to $(1,10),\dots,(4,10)$, $(5,6)$, $(6,3)$,
$(7,2)$, $(8,2)$, $(9,1)$, $(10,1)$, those of the form $\rho(x)=\sigma(x^m)$, $m>1$, being left out). It kept the $19608$ polynomials for which $H_n\ne0$ for
$n\le2000$ and some law is observed. The theorems of this part prove $H_n\ne0$ for every $n$ for $17453$ of them. This section describes the other $2155$.
\redtext{All the laws of this section are numerical observations, not proofs.}

We class the laws by their excess and their slope, as for a law of the form~\eqref{A:eq:lawform}, now at a prime~$p$:
$\nu_p(H_n)=(\text{slope})\cdot n+\text{const}+\varepsilon(n)$ with $\varepsilon$ periodic. A law $p\nmid H_n$, with $p$ odd, has slope~$0$ and excess~$0$.
The sequences whose law is not of this form are put together under ``more''. The open sequences are distributed as follows:
\begin{itemize}
\item excess and slope, at $p=2$: $2071$;
\item excess and slope, at an odd prime: $6$;
\item more: $18$ with a bounded excess which is not periodic, and $60$ with a law on the real size of~$H_n$.
\end{itemize}
The search looked for a law at an odd prime $p$, other than $p\nmid H_n$, only when it found no law at~$2$.

\subsection{Excess and slope at \texorpdfstring{$p=2$}{p = 2}}

No open sequence has excess~$0$, and none has slope~$1$ and excess~$1$: all the $2$-adic laws of these two kinds that were observed are proved.
\begin{center}
\footnotesize\renewcommand{\arraystretch}{1.12}
\begin{tabular}{c|rrrr|r}
excess & slope $1$ & slope $2$ & slope $3$ & slope $4$ & total\\ \hline
$1$ & & $76$ & $42$ & $8$ & $126$\\
$2$ & $563$ & $186$ & $11$ & $1$ & $761$\\
$3$ & $1043$ & $41$ & $1$ & & $1085$\\
$4$ & $30$ & $8$ & $2$ & & $40$\\
$5$ & $53$ & $2$ & $2$ & & $57$\\
$7$ & $2$ & & & & $2$\\ \hline
total & $1691$ & $313$ & $58$ & $9$ & $2071$
\end{tabular}
\end{center}
For slope~$1$ the details are:
\begin{center}
\footnotesize\renewcommand{\arraystretch}{1.12}
\begin{tabular}{c|r|l|l|l}
excess & sequences & periods & main $\bar\rho$ (sequences) & an example\\ \hline
$2$ & $563$ & $3$ to $64$ & $1$ ($417$), $1+x$ ($89$), $1+x+x^2$ ($57$) & $1-x-2x^4-2x^5$\\
$3$ & $1043$ & $3$ to $32$ & $1+x^4$ ($710$), $1$ ($292$) & $1+2x+2x^3-x^4$\\
$4$ & $30$ & $16,32$ & $1$ ($30$) & $1+6x+10x^2-2x^4$\\
$5$ & $53$ & $16,32$ & $1$ ($53$) & $1+8x+8x^2+2x^4$\\
$7$ & $2$ & $32$ & $1$ ($2$) & $1-8x-8x^2-6x^4$
\end{tabular}
\end{center}

\paragraph{Slope $1$, excess $2$ and more.} Theorem~\ref{A:th:A51}(i) gives at most an inequality at the gaps. The largest families have $\bar\rho=1+x^4$ and excess~$3$:
the laws of period $32$ ($296$ sequences, A15), of period $24$ ($225$ sequences, A16) and of period $12$ ($180$ sequences, A17), all with
$\min_n(\nu_2(H_n)-n)=-4$. Excess~$2$ is proved here in two classes only (A14a and~A14b).

\paragraph{Slope $2$ and more.} There are $380$ open sequences. Theorem~\ref{A:th:A2} covers excess~$0$, and Theorems~\ref{A:th:A18a} and~\ref{A:th:A18b} one law of
slope~$2$ and excess~$1$; none of the other laws of slope at least~$2$ has a proof.

\paragraph{Classes without an example in the search.} For the classes called A14c and A14d a law is observed only for polynomials outside the
range of the search; they are open too.

\subsection{Excess and slope at an odd prime}

There are $6$ open sequences, all with $p=3$ and slope~$1$.
\begin{center}
\footnotesize\renewcommand{\arraystretch}{1.12}
\begin{tabular}{c|c|r|l}
$p$ & excess & sequences & an example\\ \hline
$3$ & $0$ & $5$ & $1-3x-3x^3-6x^4$\\
$3$ & $2$ & $1$ & $1+3x-3x^2+3x^4$
\end{tabular}
\end{center}
All six satisfy $\rho\equiv1\pmod3$. In the five of excess~$0$ the coefficient of $x^3$ is not $0$ modulo~$9$; then the series $\sum_kx^{3\cdot2^k}$ enters, to which the proof of
Theorem~\ref{A:th:A20a} does not apply. No open sequence has slope~$0$: of the $1221$ observed laws $p\nmid H_n$ (slope~$0$, excess~$0$), Theorem~\ref{A:th:A4} proves $1220$, and the remaining one,
$\rho=1+6x$ with $p=13$, belongs to a sequence which is proved by another theorem.

\subsection{More}

\begin{itemize}
\item \emph{Bounded excess, not periodic} ($18$ sequences). The slope is~$1$: $\nu_2(H_n)-n$ stays in an interval of length~$2$, but is not periodic
(observed for $12\le n\le500$). All have $\bar\rho=1+x$; an example is $1-3x-2x^2-2x^3+8x^4$.
\item \emph{Real size} ($60$ sequences). No law at a prime was found. For $n$ odd the signs of $v_n=H_{n+1}H_{n-1}/H_n^{\,2}$ are periodic and $|v_n|$ stays
between two positive constants (observed for $12\le n\le300$); an example is $1-2x+3x^2-5x^3$. We have no method for this case.
\end{itemize}

\startcase{B}
\part{Base two, no shift, exactly one zero: the open cases}

\section{Setting}

Let $\rho(x)=1+c_1x+\cdots+c_rx^r\in\Z[x]$ and
\begin{equation}\label{B:eq:G}
G(x)=\sum_{n\ge0}g_nx^n=\prod_{k\ge0}\rho\bigl(x^{2^k}\bigr),\qquad G(x)=\rho(x)\,G(x^2),\quad G(0)=1 .
\end{equation}
For a power series $F=\sum_iF_ix^i$ let $H_n(F)=\det(F_{i+j})_{0\le i,j\le n-1}$, $H_0(F)=1$. We write $H_n=H_n(G)$, $\nu_2$ for the $2$-adic valuation and a bar
for the reduction modulo~$2$. This part is about one case: base $b=2$, no shift ($f=G$), and \emph{exactly one} vanishing determinant:
$$
H_m=0\quad\text{for exactly one }m\ge1,\qquad H_n\ne0\quad(n\ne m).
$$
\emph{No polynomial of this case is proved.} This part collects the open cases (Section~\ref{B:sec:conj}), in red, with the numerical evidence, and the few
statements that are proved: the polynomials $\rho(x)=\sigma(x^k)$ are never in this case (Proposition~\ref{B:prop:sigma}), and for $\rho=1+2\sigma$ with $\sigma_1$ odd (all $c_i$ even,
$c_1\equiv2\pmod4$) the nonvanishing holds on explicit classes of~$n$ (Proposition~\ref{B:prop:partial}).

\medskip\noindent\emph{The search} (Section~\ref{intro:search} of the introduction). It tested $1064052$ polynomials (degree $d$ and $|c_i|\le C$, with $(d,C)$ up to
$(1,10),\dots,(4,10),(5,6),(6,3),(7,2),(8,2),(9,1),(10,1)$, those of the form $\sigma(x^k)$, $k\ge2$, left out). For $n\le130$, $930933$ of them have no zero,
$26495$ have two zeros or more, and $106624$ have exactly one. Among these, a law (a formula for $\nu_p(H_n)$, or a bound on the real size of $H_n$, for all large
$n$) was observed for only~$2$, and both observations fail beyond the tested range (Section~\ref{B:sec:L5}). So, in contrast with the cases without zero, the
search gives no family to prove. In a sample ($\deg\rho\le5$, $|c_i|\le3$) the only zero is at $m=2$ for $1155$ polynomials, at $m=3$ for $288$, and at most at
$m=19$.

\section{Known results}\label{B:sec:known}

\begin{Lemma}[grafting, {\cite[Lem.~2.2, case $k=0$]{p94}}]\label{B:lem:graft}
If $F=1/(1+ux-x^2F_1)$, where $u$ is a constant and $F_1$ a power series, then $H_n(F)=H_{n-1}(F_1)$ for every $n\ge1$.
\end{Lemma}

\begin{Lemma}[{\cite[Thm.~1.1, case (i)]{p94}}]\label{B:lem:per}
Let $F\in\F_2[[x]]$ with $A+F+CF^2=0$, where $A,C\in\F_2[x]$, $C(0)=0$ and $C\ne0$. Then the H-fraction of $F$ is ultimately periodic.
\end{Lemma}

\begin{Lemma}[{\cite[Prop.~1.4]{p94}}]\label{B:lem:sternpart}
For $\rho=1+x+x^2$, $H_n/2^{n-2}$ is an odd integer for every $n\equiv2,3\pmod4$.
\end{Lemma}

(For $\rho=1+x+x^2$, $G(x)=\sum_{n\ge0}s(n+1)x^n$, where $s$ is Stern's diatomic sequence.)

\section{The polynomials \texorpdfstring{$\sigma(x^k)$}{sigma(x\^{}k)}}

\begin{Proposition}\label{B:prop:sigma}
Let $\rho(x)=\sigma(x^k)$ with $k\ge2$ and $\sigma\in\Z[x]$, $\sigma(0)=1$. Then $\rho$ does not have exactly one zero $H_m=0$.
\begin{enumerate}
\item[(a)] If $k\ge3$, then $H_n=0$ for every $n\equiv2\pmod k$.
\item[(b)] If $k=2$, let $G_\sigma=\prod_j\sigma(x^{2^j})$. Then $H_n=\pm H_{\lceil n/2\rceil}(G_\sigma)\,H_{\lfloor n/2\rfloor}\bigl((G_\sigma-1)/x\bigr)$. Hence
the zeros of $(H_n)$ come in pairs: a zero of $H_i(G_\sigma)$ gives $H_{2i-1}=H_{2i}=0$, and a zero of $H_i((G_\sigma-1)/x)$ gives $H_{2i}=H_{2i+1}=0$.
\end{enumerate}
\end{Proposition}

\begin{proof}
Here $G(x)=G_\sigma(x^k)$, so $g_i=0$ unless $k\mid i$. In the Hankel matrix $(g_{i+j})$ the rows $i\equiv1\pmod k$ have their nonzero entries in the columns
$j\equiv-1\pmod k$.

(a) Let $n=ak+2$, $a\ge0$. The rows $1,k+1,\dots,ak+1$ are $a+1$ rows, and the columns $j\le n-1$ with $j\equiv-1\pmod k$ are $k-1,2k-1,\dots$; there are $a$ of
them, since $(a+1)k-1>ak+1$ for $k\ge3$. So these $a+1$ rows lie in a space of dimension~$a$, and $H_n=0$. In particular $H_2=0$ and $H_{k+2}=0$: two zeros.

(b) For $k=2$, order the rows and the columns as even indices, then odd indices. The matrix becomes block diagonal: the even block is
$(g_{2i'+2j'})=((G_\sigma)_{i'+j'})$, of order $\lceil n/2\rceil$, and the odd block is $(g_{2i'+2j'+2})=((G_\sigma)_{i'+j'+1})$, of order $\lfloor n/2\rfloor$, which is
the Hankel matrix of $(G_\sigma-1)/x$. If $H_i(G_\sigma)=0$, then $i\ge2$ (as $H_1(G_\sigma)=1$), and $\lceil n/2\rceil=i$ for $n=2i-1,2i$. If
$H_i((G_\sigma-1)/x)=0$, then $\lfloor n/2\rfloor=i$ for $n=2i,2i+1$. In both cases there are two zeros.
\end{proof}

So the polynomials left out of the search do not belong to this case.

\section{A partial nonvanishing for \texorpdfstring{$c_1\equiv2\pmod4$}{c1 = 2 mod 4} and \texorpdfstring{$\rho\equiv1\pmod2$}{rho = 1 mod 2}}

\subsection{Continued fractions over \texorpdfstring{$\F_2$}{F2}}
Let $K=\F_2$ and $\cL=K((z^{-1}))$, with $|w|=2^{\deg w}$, where $\deg w$ is the largest exponent of~$z$ in $w\ne0$, and $|0|=0$; $\lfloor w\rfloor\in K[z]$ is the sum of
the terms $z^k$, $k\ge0$, of~$w$. For $u=\sum_{m\ge1}u_mx^m\in xK[[x]]$ put $\hat u=\sum_{m\ge1}u_mz^{-m}$. If $\hat u\notin K(z)$, put $\zeta_1=1/\hat u$,
$a_j=\lfloor\zeta_j\rfloor$, $\zeta_{j+1}=1/(\zeta_j-a_j)$; then $\deg a_j\ge1$, $\hat u=[0;a_1,a_2,\dots]$. With $q_{-1}=0$, $q_0=1$, $q_j=a_jq_{j-1}+q_{j-2}$ and
$p_{-1}=1$, $p_0=0$, $p_j=a_jp_{j-1}+p_{j-2}$, let $s_j=\deg q_j$; so $0=s_0<s_1<\cdots$. As for real numbers, $p_jq_{j-1}-p_{j-1}q_j=1$ and
\begin{equation}\label{B:eq:err}
|q_j\hat u-p_j|=2^{-s_{j+1}}\qquad(j\ge0).
\end{equation}

\begin{Lemma}\label{B:lem:hank2}
Let $u\in xK[[x]]$ with $\hat u\notin K(z)$, and $n\ge1$. Then $H_n(u/x)=\det(u_{i+l+1})_{0\le i,l\le n-1}$ is nonzero if and only if $n$ is one of the~$s_j$.
\end{Lemma}

\begin{proof}
\emph{Best approximation.} Let $Q\in K[z]$ be nonzero with $\deg Q<s_{j+1}$, and $P\in K[z]$. Write $Q=\alpha q_j+\beta q_{j+1}$, $P=\alpha p_j+\beta p_{j+1}$ with
$\alpha,\beta\in K[z]$ (the determinant is~$1$), and $e_i=q_i\hat u-p_i$. If $\beta=0$, then $|Q\hat u-P|=|\alpha e_j|\ge2^{-s_{j+1}}$. If $\beta\ne0$, then $\alpha\ne0$,
$|\alpha|=|\beta|2^{s_{j+1}-s_j}$, $|\alpha e_j|=|\beta|2^{-s_j}>|\beta e_{j+1}|$, and again $|Q\hat u-P|=|\alpha|2^{-s_{j+1}}\ge2^{-s_{j+1}}$.

\emph{The lemma.} The coefficient of $z^{-i-1}$ in $Q\hat u$ is $\sum_lQ_lu_{i+l+1}$. So $H_n(u/x)=0$ if and only if some nonzero $Q$ with $\deg Q<n$ satisfies
$|Q\hat u-\lfloor Q\hat u\rfloor|\le2^{-n-1}$. Let $s_j<n\le s_{j+1}$. If $n=s_{j+1}$, there is no such $Q$, by best approximation. If $n<s_{j+1}$, $Q=q_j$ works,
by~\eqref{B:eq:err}.
\end{proof}

\subsection{The proposition}

\begin{Proposition}\label{B:prop:partial}
Let $\rho=1+2\sigma$ with $\sigma=\sum_{i\ge1}\sigma_ix^i\in x\Z[x]$ and $\sigma_1$ odd, and suppose $\bar\sigma\ne v+v^2$ for every $v\in xK[x]$. Let
$\psi=\sum_{k\ge0}\bar\sigma(x^{2^k})\in K[[x]]$, so that $\psi+\psi^2=\bar\sigma$, let $u=(\psi+x)/x\in xK[[x]]$, so that
$$
\hat u=1+z\hat\psi,
$$
and let $s_0<s_1<\cdots$ be the degrees of the convergent denominators of $\hat u$. Then $\nu_2(H_n)=n-1$ if $n-1$ is one of the $s_j$, and $\nu_2(H_n)\ge n$
otherwise. In particular $H_n\ne0$ whenever $n-1\in\{s_0,s_1,\dots\}$. The continued fraction of $\hat u$ is ultimately periodic.
\end{Proposition}

\begin{proof}
Every factor of~\eqref{B:eq:G} is $\equiv1\pmod2$, so $G=1+2\gamma$ with $\gamma\in x\Z[[x]]$; from $G(x)=\rho(x)G(x^2)$, $\gamma=\sigma+\gamma(x^2)+2\sigma\gamma(x^2)$, so
$\bar\gamma=\bar\sigma+\bar\gamma^2$, that is $\bar\gamma=\psi$ (the only solution without constant term). Next $1/G\equiv1\pmod2$, so
$1/G=1-c_1x-2x^2\Phi$ with $\Phi\in\Z[[x]]$, and by Lemma~\ref{B:lem:graft} $H_n=H_{n-1}(2\Phi)=2^{n-1}H_{n-1}(\Phi)$. Modulo~$4$, $1/G\equiv1-2\gamma$; as $c_1=2\sigma_1$,
$2x^2\Phi\equiv2\gamma-2\sigma_1x\pmod4$, so $x^2\bar\Phi=\psi+x$. Since $\psi=x+O(x^2)$ ($\bar\sigma_1=1$), $u=x\bar\Phi\in xK[[x]]$, and
$\hat u=z(\hat\psi+z^{-1})=1+z\hat\psi$. The series $\hat\psi$ is not rational (otherwise $\psi$ would be a polynomial $v$ with $\bar\sigma=v+v^2$), so neither is
$\hat u$, and Lemma~\ref{B:lem:hank2} gives: $H_{n-1}(\Phi)$ is odd if and only if $n-1$ is one of the $s_j$.

Periodicity: from $\psi=x^2\bar\Phi+x$ and $\psi+\psi^2=\bar\sigma$ we get $A+\bar\Phi+x^2\bar\Phi^2=0$ with $A=(x+x^2+\bar\sigma)/x^2\in K[x]$. By Lemma~\ref{B:lem:per} the
H-fraction of $\bar\Phi$ is ultimately periodic. Over $K$ it reads $\bar\Phi=\Phi_0$, $\Phi_j=x^{k_j}/(U_{j+1}+x^{k_j+2}\Phi_{j+1})$, and $\omega_j=z^{-1}\Phi_j(1/z)$
satisfies $\omega_j=1/(z^{k_j+1}U_{j+1}(1/z)+\omega_{j+1})$ with $|\omega_{j+1}|<1$. As $\omega_0=\hat u$, the partial quotients of $\hat u$ are the
$z^{k_j+1}U_{j+1}(1/z)$, which are ultimately periodic.
\end{proof}

For a given $\bar\sigma$ the continued fraction of $\hat u$ is computed exactly in the quadratic field $K(z)(\hat\psi)$, $\hat\psi^2+\hat\psi=\bar\sigma(1/z)$: its complete
quotients $A+B\hat\psi$ ($A,B\in K(z)$) repeat after finitely many steps. Proposition~\ref{B:prop:partial} says nothing at the $n$ with $n-1$ a gap; there the
determinant is $\equiv0\pmod{2^n}$, and it may vanish.

\begin{Example}\label{B:ex:5}
$\bar\sigma=x+x^4+x^5$. The exact computation gives $\hat u=[0;\overline{z,z^2,z,z}\,]$ (the complete quotients satisfy $\zeta_5=\zeta_1$). So
$\{s_j\}=\{m\ge0:\ m\not\equiv2\pmod5\}$, and for \emph{every} $\rho=1+2\sigma$ with $\sigma\equiv x+x^4+x^5\pmod2$:
$$
\nu_2(H_n)=n-1\quad(n\not\equiv3\pmod5),\qquad \nu_2(H_n)\ge n\quad(n\equiv3\pmod5).
$$
For $\rho=1+2x+2x^4-2x^5$ and $\rho=1+2x+2x^4+2x^5$, the determinants $H_1,\dots,H_7$ are
$$
1,\ -2,\ 0,\ 72,\ 720,\ -8352,\ -211904\qquad\text{and}\qquad 1,\ -2,\ 0,\ 8,\ -48,\ 160,\ 59328 .
$$
\end{Example}

\begin{Example}\label{B:ex:7}
$\bar\sigma=x+x^3+x^5$. The exact computation gives $\hat u=[0;\overline{z+1,z^4,z+1,z}\,]$. So the gaps are the $m\equiv2,3,4\pmod7$, and for every
$\rho=1+2\sigma$ with $\sigma\equiv x+x^3+x^5\pmod2$: $\nu_2(H_n)=n-1$ for $n\equiv0,1,2,6\pmod7$, and $\nu_2(H_n)\ge n$ for $n\equiv3,4,5\pmod7$. For
$\rho=1+2x-2x^3-2x^5$, $H_1,\dots,H_7=1,-2,0,32,384,-2592,-96576$.
\end{Example}

\section{The open cases}\label{B:sec:conj}

\redtext{All the statements of this section are conjectures.} ``Checked'' means: $H_n\not\equiv0$ modulo the prime $2^{61}-1$ for every $n\ne m$ with $n\le1500$
(which proves $H_n\ne0$ for these~$n$), and $H_m=0$ exactly.

\subsection{Stern's diatomic sequence}

\begin{Conjecture}[{\cite[Conj.~5.1]{HanStern}}]\label{B:conj:stern}
\redtext{Let $\rho=1+x+x^2$, so that $H_n=\det\bigl(s(i+j+1)\bigr)_{0\le i,j\le n-1}$. Then $H_n\ne0$ for every $n\ge1$, $n\ne4$.}
\end{Conjecture}

Here $H_1,\dots,H_{10}$ are $1,\ 1,\ -2,\ 0,\ 32,\ 16,\ -32,\ 128,\ 256,\ -2816$. Checked for $n\le1500$. By Lemma~\ref{B:lem:sternpart} it holds for $n\equiv2,3\pmod4$, with
$\nu_2(H_n)=n-2$. For $n\equiv0,1\pmod4$, $n\ge5$, the excess $\nu_2(H_n)-(n-2)$ is irregular: for $n=5,8,9,12,13,16,17,20,21$ it is
$$
2,\ 1,\ 1,\ 2,\ 3,\ 6,\ 2,\ 1,\ 1,
$$
and for $n\le400$ it reaches $7$ for $n\equiv0$ and $13$ for $n\equiv1\pmod4$. So the method of~\cite{HanStern}, which works modulo~$4$, does not apply
\cite[Sect.~5.1]{HanStern}. The same holds for the shifted versions $\det(s(i+j+2^a))$ \cite[Conj.~5.2]{HanStern}; only $a=0$ belongs to this case.

\subsection{Two sequences with a real law that fails}\label{B:sec:L5}

The search recorded a law on the real size of $H_n$ (for $n$ odd, the signs of $v_n=H_{n+1}H_{n-1}/H_n^2$ are periodic and $\max|v_n|\le1000\min|v_n|$, tested for $n\le300$) for two
polynomials, both with $m=3$. Beyond $n=300$ the ratio $\max|v_n|/\min|v_n|$ exceeds $1000$, so no law is known.

\begin{Conjecture}\label{B:conj:L5a}
\redtext{For $\rho=1+5x+10x^2+10x^3$, $H_n\ne0$ for every $n\ge1$, $n\ne3$.}
\end{Conjecture}

Here $H_1,\dots,H_7=1,-10,0,16000,1210000,-80100000,-56889000000$. Checked for $n\le1500$. Note that $\rho$ is $(1+x)^5$ without its two last terms.

\begin{Conjecture}\label{B:conj:L5b}
\redtext{For $\rho=1-3x^2+6x^3-x^5$, $H_n\ne0$ for every $n\ge1$, $n\ne3$.}
\end{Conjecture}

Here $H_1,\dots,H_7=1,-3,0,363,-11897,-1879796,1714704$. Checked for $n\le1500$.

\subsection{Three sequences with a partial law}

The polynomials of Examples~\ref{B:ex:5} and~\ref{B:ex:7} have $H_3=0$. Proposition~\ref{B:prop:partial} proves $H_n\ne0$ outside the gap classes; the conjecture is
about the gap classes.

\begin{Conjecture}\label{B:conj:part}
\redtext{For $\rho=1+2x+2x^4-2x^5$, $\rho=1+2x+2x^4+2x^5$ and $\rho=1+2x-2x^3-2x^5$, $H_n\ne0$ for every $n\ge1$, $n\ne3$.}
\end{Conjecture}

Checked for $n\le1500$. By Proposition~\ref{B:prop:partial} what remains is $n\equiv3\pmod5$, $n\ne3$ (first two), and $n\equiv3,4,5\pmod7$ (third). There
$\nu_2(H_n)-(n-1)$ is irregular: for $n\le400$, $n\ne3$, it lies between $1$ and $7$ (first), $1$ and $8$ (second), $1$ and $8$ (third), and both bounds are
attained.
For instance, for $\rho=1+2x+2x^4-2x^5$ and $n=8,13,18,23,28,33$ it is $4,1,1,1,1,2$.

\section{What is missing}

\begin{itemize}
\item \emph{No law.} Every method of the cases without zero proves a formula for $\nu_2(H_n)$ (or $\nu_p(H_n)$) for all~$n$. Here $H_m=0$ lies in a class of
$n$ on which $H_n$ is divisible by a higher power of~$2$, and in all the examples above the valuations on this class are irregular.
A proof needs either a lifting beyond modulo~$4$ with unbounded excess, or another prime, or a method for the real size of $H_n$, and we have none.
\item \emph{The search.} The $106622$ polynomials with exactly one zero and no observed law were only counted; a law of a long period can be missed. In
particular the polynomials of Examples~\ref{B:ex:5} and~\ref{B:ex:7} have no observed law, but Proposition~\ref{B:prop:partial} applies to whole classes modulo~$2$,
which may contain other polynomials with exactly one zero.
\end{itemize}

\startcase{C}
\part{Base two, shift one: the methods that prove $H_n\neq0$ for all $n$}

\section{Setting}

Let $\rho(x)=1+c_1x+c_2x^2+\cdots+c_rx^r\in\Z[x]$ and
\begin{equation}\label{C:eq:G}
G(x)=\sum_{n\ge0}g_nx^n=\prod_{k\ge0}\rho\bigl(x^{2^k}\bigr),\qquad\text{so that}\qquad G(x)=\rho(x)\,G(x^2),\quad G(0)=1 .
\end{equation}
For a power series $F=\sum_{i\ge0}F_ix^i$ let $H_n(F)=\det(F_{i+j})_{0\le i,j\le n-1}$, with $H_0(F)=1$. This part is devoted to one case:
the base is $b=2$, the series is
$$
f=\frac{G-1}x=\sum_{n\ge0}g_{n+1}x^n,\qquad\text{so that}\qquad H_n(f)=\det(g_{i+j+1})_{0\le i,j\le n-1}
$$
(shift $s=1$), and \emph{no} Hankel determinant vanishes ($z=0$): $H_n(f)\ne0$ for every $n\ge1$. We write $\nu_2$ for the $2$-adic
valuation, a bar for the reduction modulo~$2$, and $[\,P\,]$ for $1$ if $P$ holds and $0$ otherwise.

We prove $H_n(f)\ne0$ by computing a valuation. A \emph{law} for $\rho$ is an explicit formula for $\nu_2(H_n(f))$, valid for every $n\ge1$. All the
laws of this part have the form
\begin{equation}\label{C:eq:lawform}
\nu_2(H_n(f))=an-b+\varepsilon(n),\qquad \varepsilon(n)\in\{0,1,2\},
\end{equation}
where $a\ge1$ is the \emph{slope}, $b\ge0$ is an integer, and $\varepsilon$ is periodic; the largest value of $\varepsilon$ is the \emph{excess} of the law (it is $0$ or~$1$,
except in Theorems~C8 and~C9, where it is~$2$). Theorems~C1, C2, C3, C5, C6, C8, C9 concern the polynomials with
$$
\rho\equiv1\pmod2,\qquad\text{that is}\qquad \rho=1+2^t\sigma,\quad t\ge1,\quad\sigma=\sum_{i\ge1}\sigma_ix^i\in x\Z[x],\quad\bar\sigma\ne0 ,
$$
where $t=\min_i\nu_2(c_i)$; Theorems~C4, C4a, C4b, C7, C7b concern those with $\rho\equiv1+x\pmod2$.

\medskip
\begin{center}
\footnotesize\renewcommand{\arraystretch}{1.15}\setlength{\tabcolsep}{2pt}
\begin{tabular}{c|l|l|l}
 & hypothesis on $\rho$ & law, every $n\ge1$ & method\\ \hline
C1 & $\rho=1+2^t\sigma$, $\bar\sigma_1=1$, $\bar\sigma_{2k}=\bar\sigma_{2k+1}$ $(k\ge1)$ & $\nu_2(H_n)=tn$ & content, $0$-$1$ criterion\\ \hline
C2 & $\rho=1+2^t\sigma$, $\bar\sigma\ne v+v^2$; the partial & $\nu_2(H_n)=tn+[\,n\text{ is a gap}\,]$ & continued fraction of $\hat\psi$ \\[-2pt]
   & quotients of $\hat\psi$ have degree $\le3$, & & over $\F_2[z]$,\\[-2pt]
   & and $D_j=1$ at every gap (finite check) & & a determinant modulo~$4$\\ \hline
C3 & $\rho=1+2^t\sigma$, $\bar\sigma=x^m$, $m\in\{2,3\}$, & $\nu_2(H_n)=tn+[\,m\nmid n\,]$ & C2, with the $a_j$ and\\[-2pt]
   & $\sigma_1\equiv2$, $\sigma_{2mk+1}\equiv0\ (4)$ $(k\ge1)$ & & $D_j$ in closed form\\ \hline
C4a & $\rho\equiv(1+x)(1+2\sigma)\ (8)$, a condition on & $\nu_2(H_n)=n-1+[\,n-1\text{ is a gap}\,]$ & one graft, then as C2\\[-2pt]
   & $\sigma$ mod $4$, and as in C2 ($16$ classes mod $8$) & & \\ \hline
C4b & $\frac12(\rho-1-x)\equiv x^2$ or $x+x^2+x^3\ (2)$, and & $\nu_2(H_n)=n-1+[\,n\text{ even}\,]$ & one graft, trace to\\[-2pt]
   & a linear condition mod $2$ & & $\F_2((1/(z^2+z)))$\\ \hline
C5 & $\rho=1+2^t\sigma$, $\bar\sigma=x+x^2$, and as in C2 & $\nu_2(H_n)=(t+1)n-1+[\,n-1\text{ is a gap}\,]$ & one graft, then as C2\\ \hline
C6 & C2 for a class $\bar\sigma$ of $\sigma$ modulo $2$: & $\nu_2(H_n)=tn+[\,n\text{ is a gap}\,]$ & recurrence of period $2P$\\[-2pt]
   & explicit congruences on $\sigma$ mod $4$ & & for the $q_j$\\ \hline
C7 & $\rho=1+x+2^t\kappa$, $t\ge2$, and as in C4 & $\nu_2(H_n)=t(n-1)+[\,n-1\text{ is a gap}\,]$ & C4 with slope $t$\\ \hline
C7b & $\kappa\equiv x^2$ or $x+x^2+x^3\ (2)$, and & $\nu_2(H_n)=t(n-1)+[\,n\text{ even}\,]$ & C4b with slope $t$\\[-2pt]
   & a linear condition mod $2$ & & \\ \hline
C8 & $\rho=1+2^t\sigma$, $\deg a_j\le5$ for all $j$, & $\nu_2(H_n)=tn+\varepsilon(n)$, & determinants modulo $8$\\[-2pt]
   & $D_j=1$, $b_{j,1}+b_{j,2}=1$ (degrees $4,5$); & $\varepsilon(n)\in\{0,1,2\}$ & in a long gap\\[-2pt]
   & decided: $\bar\sigma=x^4,x^5$; $t=1$ and (H) & & \\ \hline
C9 & $\rho=1+2^t\sigma$, $\bar\sigma=x^2$, $\sigma_{4k+1}\equiv0\ (4)$; & $\nu_2(H_n)=tn+2[\,n\text{ odd}\,]$ & determinants modulo $8$\\[-2pt]
   & $\sigma_1\equiv4$, $\sigma_{4k+1}\equiv2\sigma_{4k-1}\ (8)$ $(k\ge1)$ & & at the gaps
\end{tabular}
\end{center}

\medskip\noindent
In words:
\begin{itemize}
\item[C1.] (Excess $0$.) $\nu_2(H_n(f))=tn$ for every $n\ge1$ if and only if $\bar\sigma_1=1$ and $\bar\sigma_{2k}=\bar\sigma_{2k+1}$ for every $k\ge1$.
\item[C2.] (Excess at most $1$.) Let $\psi=\sum_k\bar\sigma(x^{2^k})\in\F_2[[x]]$. Read at $x=1/z$, it has a continued fraction over $\F_2[z]$, with convergents
$p_j/q_j$ and $s_j=\deg q_j$. Then $H_n(f)/2^{tn}$ is odd if and only if $n$ is one of the $s_j$; the other $n$ are the \emph{gaps}. At the first and the last gap
after $s_j$, $H_n(f)/2^{tn}\equiv2D_j\pmod4$, where $D_j\in\F_2$ is an explicit quadratic expression in the coefficients of $q_j$ and~$p_j$, which involves only
$\sigma$ modulo~$4$ and $q_j,p_j$ modulo $z^{\deg\sigma}$. Hence the law of excess $\le1$ is decided by a finite computation.
\item[C3.] (A closed form.) For $\bar\sigma=x^2$ and $\bar\sigma=x^3$ the continued fraction and all the $D_j$ are explicit, and the law holds if and only if
$\sigma_1\equiv2\pmod4$ and $\sigma_{2mk+1}\equiv0\pmod4$ for every $k\ge1$.
\item[C4.] ($\rho\equiv1+x$.) Here $\bar f$ is rational, and one graft gives $\nu_2(H_n(f))=n-1+\nu_2(H_{n-1}(\Phi))$, where $\bar\Phi$ is quadratic. Theorem~C4 is the analogue of Theorem~C2 for~$\Phi$;
its $D_j$ contain a series $\lambda$ which is not always in the quadratic field of~$\bar\Phi$. Theorem~C4a treats the case where it is; Theorem~C4b treats two classes where it need not be, by a trace, and
its condition is necessary and sufficient. The two corollaries give the laws of $16+8$ classes of $\rho$ modulo~$8$, without computer.
\item[C5.] ($\bar\sigma=x+x^2$.) Here $\psi=x$ is a polynomial, and C2 does not apply. After one graft the method of C2 applies again, with a new $D_j$. In three families the condition is a list of
congruences modulo $4$ and~$8$.
\item[C6.] (C2 without computation for each $\rho$.) For a class $\bar\sigma$, the condition ``$D_j=1$ for all $j$'' of C2 is a finite list of linear congruences on the numbers
$(\sigma_i-\bar\sigma_i)/2$ modulo~$2$, $i$ odd. This holds for all the $44$ classes with gaps found by the search.
\item[C7.] ($\rho\equiv1+x\pmod4$.) Theorems C4 and C4b with the slope $t\ge2$ in the place of~$1$: the same graft and continued fraction; the formula for $D_j$ and the condition of C7b
change by one term.
\item[C8.] (Partial quotients of degree $4$ and~$5$.) At the interior points of a gap of degree $d\in\{4,5\}$, Lemma~\ref{C:C8:mod8} gives $H_n(f)/2^{tn}\equiv4(D_jb_{j,2}+b_{j,1})\pmod8$,
with $b_{j,1}$, $b_{j,2}$ explicit; this gives a law of excess~$2$. For $\bar\sigma=x^4$ and $x^5$ the condition is a list of congruences modulo~$4$; for $t=1$ under a hypothesis (H) it is a
finite computation, as in~C2.
\item[C9.] (Some $D_j=0$.) At a gap where $D_j=0$, Proposition~\ref{C:C9:prop} gives the Hankel determinant modulo~$8$, for every~$\bar\sigma$. For $\bar\sigma=x^2$ with all
$D_j=0$ everything is explicit: the law $\nu_2(H_n(f))=tn+2[\,n\text{ odd}\,]$ holds if and only if $\sigma_1\equiv4$ and $\sigma_{4k+1}\equiv2\sigma_{4k-1}\pmod8$.
\end{itemize}

\medskip
\noindent\emph{Reach.} A computer search (Section~\ref{intro:search} of the introduction) tested $1064052$ polynomials and kept $17508$ for which $H_n(f)\ne0$ for $n\le2000$ and some law is
observed. The theorems prove $H_n(f)\ne0$ for every $n\ge1$ for $13631$ of them: $11328$ by~C2 (among them $4358$ by~C1 and $816$ by~C3; C6 gives the same~$11328$), $1035$ by~C4a, $324$ by~C4b, $480$ by~C5,
$28$ by~C7b, $256$ by~C8 and $180$ by~C9. Section~\ref{C:sec:open} describes the other $3877$.

Section~\ref{C:sec:known} quotes the known results, with references; what is not quoted is proved. Section~\ref{C:sec:cf} contains elementary facts on continued
fractions over $\F_2$ and the key lemma (Lemma~\ref{C:lem:gap}), which computes a Hankel determinant modulo~$4$ at the first gap.
Sections~\ref{C:sec:C1}--\ref{C:sec:C9} contain the methods, in the order of their names.

\section{Known results}\label{C:sec:known}

We use the H-fraction of a power series, its exponents $k_j$, its indices $s_j=k_0+\cdots+k_{j-1}+j$ and its convergent denominators, as recalled in
\cite[Sect.~2]{HanStern}. By \cite[Thm.~2.1]{p94}, the indices $s_j$ of the H-fraction of a series over a field are exactly the integers $m\ge0$ with $H_m\ne0$.

\begin{Lemma}[{\cite[Thm.~2.4]{HanStern}}]\label{C:lem:mod4}
Let $F\in\Z[[x]]$, and let $s_j$, $k_j$ be the indices and exponents of the H-fraction of $\bar F$ over~$\F_2$. If $k_j\ge1$, then $H_{s_j+1}(F)\equiv H_{s_j+k_j}(F)\pmod4$, and $H_{s_j+r}(F)\equiv0\pmod4$ for $2\le r\le k_j-1$.
\end{Lemma}

\begin{Lemma}[{\cite[Thm.~1.1, case (i)]{p94}}]\label{C:lem:p94per}
Let $p$ be a prime and $F\in\F_p[[x]]$ with $A+BF+CF^2=0$, where $A,B,C\in\F_p[x]$, $B(0)=1$, $C(0)=0$ and $C\ne0$. Then the H-fraction of $F$ is ultimately
periodic.
\end{Lemma}

(Theorem~2.4 of \cite{HanStern} also gives the common value of $H_{s_j+1}(F)$ and $H_{s_j+k_j}(F)$ modulo~$4$, in terms of a lift of the H-fraction; we compute
it differently, in Lemma~\ref{C:lem:gap}.)

For $S=\sum_kS_kx^k\in\F_2[[x]]$ put $T(S)=\sum_kS_{2k}x^{2k}+x\sum_kS_{2k+1}x^{2k+1}$: the terms of even degree are kept, and each term of odd degree is
multiplied by~$x$.

\begin{Lemma}[$0$-$1$ criterion, {\cite[Thm.~1.5 and Lem.~3.1]{p113}}]\label{C:lem:crit}
Let $D=\sum_{i\ge0}d_ix^i\in\F_2[[x]]$. Then $H_m(D)=1$ for every $m\ge1$ if and only if $d_0=1$ and $d_i=d_{2i+1}+d_{2i+2}$ for every $i\ge0$, that is, if and only if
$T(D)=1+x^2D(x^2)$.
\end{Lemma}

\begin{Lemma}[grafting, {\cite[Lem.~2.1]{HanStern}}, see \cite{p94}]\label{C:lem:graft}
Let $R$ be an integral domain, $v\in R$ and $u\in R$, $v\ne0$, and $F,F_1\in R[[x]]$ with $F=v/(1+ux-x^2F_1)$. Then $H_n(F)=v^n\,H_{n-1}(F_1)$ for every $n\ge1$.
\end{Lemma}

\section{Continued fractions over \texorpdfstring{$\F_2$}{F2}, and two Hankel lemmas}\label{C:sec:cf}

\subsection{Notation}
Let $K=\F_2$ and $\cL=K((z^{-1}))$, the field of Laurent series in $1/z$. For $0\ne w\in\cL$ let $\deg w$ be the largest $k$ such that the coefficient of $z^k$ in $w$ is
not~$0$, and put $|w|=2^{\deg w}$, $|0|=0$. This absolute value is multiplicative and ultrametric. The \emph{polynomial part} $\lfloor w\rfloor\in K[z]$ is the sum
of the terms $z^k$, $k\ge0$, of~$w$, and $\Res w$ is the coefficient of $z^{-1}$; thus $\Res w=0$ if $w\in K[z]$ or $|w|\le1/4$.

For a series $v=\sum_{m\ge1}v_mx^m$ without constant term (over $\Z$ or over~$K$) put $\hat v=v(1/z)=\sum_{m\ge1}v_mz^{-m}$, and for a polynomial
$F=\sum_mF_mz^m$ put
\begin{equation}\label{C:eq:pair}
\pa Fv=\sum_{m\ge0}F_m\,v_{m+1},\qquad\text{so that}\qquad \pa Fv=\Res\bigl(F\,\hat v\bigr)\quad\text{over }K .
\end{equation}
This pairing is bilinear, and $\pa F{vw}=\Res(F\hat v\hat w)$ over~$K$, since $\widehat{vw}=\hat v\hat w$. It involves only the coefficients $F_0,\dots,F_{d-1}$
of $F$ if $v$ is a polynomial of degree~$d$. Note that $\det(v_{i+l+1})_{0\le i,l\le n-1}=H_n(v/x)$.

\subsection{Continued fractions}
Let $u\in xK[[x]]$ with $\hat u\notin K(z)$. Put $\zeta_1=1/\hat u$, and $a_j=\lfloor\zeta_j\rfloor$, $\zeta_{j+1}=1/(\zeta_j-a_j)$ for $j\ge1$. As $\hat u$ is not
rational, no $\zeta_j$ is rational, $0<|\zeta_j-a_j|<1$, and $\deg a_j=\deg\zeta_j\ge1$ for every $j\ge1$ (for $j=1$ because $|\hat u|\le1/2$). We write
$\hat u=[0;a_1,a_2,\dots]$. Let
$$
p_{-1}=1,\quad p_0=0,\quad q_{-1}=0,\quad q_0=1,\qquad p_j=a_jp_{j-1}+p_{j-2},\quad q_j=a_jq_{j-1}+q_{j-2}\quad(j\ge1),
$$
and $s_j=\deg q_j=\deg a_1+\cdots+\deg a_j$, so that $0=s_0<s_1<s_2<\cdots$. As for real numbers, by induction on~$j$,
$$
\hat u=\frac{p_j\zeta_{j+1}+p_{j-1}}{q_j\zeta_{j+1}+q_{j-1}},\qquad p_jq_{j-1}-p_{j-1}q_j=1,\qquad\text{hence}\qquad q_j\hat u-p_j=\frac{1}{q_j\zeta_{j+1}+q_{j-1}}
$$
(signs do not matter over~$K$). As $|q_{j-1}|<|q_j|<|q_j\zeta_{j+1}|$, we get $|q_j\zeta_{j+1}+q_{j-1}|=2^{s_j+\deg a_{j+1}}$, that is
\begin{equation}\label{C:eq:err}
|q_j\hat u-p_j|=2^{-s_{j+1}}\qquad(j\ge0).
\end{equation}

\begin{Lemma}[best approximation]\label{C:lem:best}
Let $j\ge0$, let $Q\in K[z]$ be nonzero with $\deg Q<s_{j+1}$, and let $P\in K[z]$. Then $|Q\hat u-P|\ge2^{-s_{j+1}}$.
\end{Lemma}

\begin{proof}
The matrix with columns $(q_j,p_j)$ and $(q_{j+1},p_{j+1})$ has determinant~$1$, so $Q=\alpha q_j+\beta q_{j+1}$ and $P=\alpha p_j+\beta p_{j+1}$ with
$\alpha,\beta\in K[z]$. Put $e_i=q_i\hat u-p_i$; then $Q\hat u-P=\alpha e_j+\beta e_{j+1}$. If $\beta=0$, then $\alpha\ne0$ and $|Q\hat u-P|=|\alpha|\,2^{-s_{j+1}}\ge2^{-s_{j+1}}$.
If $\beta\ne0$, then $\deg(\beta q_{j+1})\ge s_{j+1}>\deg Q$, so $\alpha\ne0$ and $\deg(\alpha q_j)=\deg(\beta q_{j+1})$, that is $|\alpha|=|\beta|\,2^{s_{j+1}-s_j}$.
Hence $|\alpha e_j|=|\beta|\,2^{-s_j}>|\beta|\,2^{-s_{j+2}}=|\beta e_{j+1}|$, and $|Q\hat u-P|=|\alpha e_j|=|\alpha|\,2^{-s_{j+1}}\ge2^{-s_{j+1}}$.
\end{proof}

\begin{Lemma}[Hankel determinants over $\F_2$]\label{C:lem:hank2}
Let $u\in xK[[x]]$ with $\hat u\notin K(z)$, and $n\ge1$. Then $H_n(u/x)=\det(u_{i+l+1})_{0\le i,l\le n-1}$ is nonzero if and only if $n$ is one of the~$s_j$.
\end{Lemma}

\begin{proof}
The coefficient of $z^{-i-1}$ in $Q\hat u$, for $Q=\sum_lQ_lz^l$, is $\sum_lQ_lu_{i+l+1}$. So $H_n(u/x)=0$ if and only if there is a nonzero $Q\in K[z]$ with $\deg Q<n$
such that the coefficients of $z^{-1},\dots,z^{-n}$ in $Q\hat u$ vanish, that is, $|Q\hat u-\lfloor Q\hat u\rfloor|\le2^{-n-1}$. Let $j$ be such that $s_j<n\le s_{j+1}$.
If $n=s_{j+1}$, Lemma~\ref{C:lem:best} shows that no such $Q$ exists. If $n<s_{j+1}$, then $Q=q_j$ has $\deg q_j=s_j<n$ and, by~\eqref{C:eq:err},
$|q_j\hat u-p_j|=2^{-s_{j+1}}\le2^{-n-1}$.
\end{proof}

So the indices of the H-fraction of $u/x$ over~$K$ are the $s_j$, and its exponents are $k_j=s_{j+1}-s_j-1=\deg a_{j+1}-1$. The \emph{gaps} are the integers $n$
with $s_j<n<s_{j+1}$ for some~$j$; they exist after $s_j$ exactly when $\deg a_{j+1}\ge2$.

\begin{Lemma}[the first gap, modulo $4$]\label{C:lem:gap}
Let $F=\sum_{m\ge0}F_mx^m\in\Z[[x]]$, let $u=x\bar F$, suppose $\hat u\notin K(z)$, and let $j\ge0$ with $d=\deg a_{j+1}\ge2$. Put $s=s_j$, and let $Q\in\Z[z]$ be monic
of degree~$s$ with $\bar Q=q_j$. Then
$$
\Lambda=\sum_{0\le i,l\le s}Q_iQ_l\,F_{i+l}=\pa{Q^2}{xF}
$$
is even, and $H_{s+1}(F)\equiv\Lambda\pmod4$.
\end{Lemma}

\begin{proof}
In the Hankel matrix of order $s+1$ of $F$ (rows and columns $0,\dots,s$) replace the last column by $\sum_lQ_l$ (column $l$); as $Q_s=1$, the determinant does not
change. The new entries $c_i=\sum_lQ_lF_{i+l}$ $(0\le i\le s)$ are the coefficients of $z^{-i-1}$ in $Q(z)\widehat{xF}(z)$, whose reduction is $q_j\hat u$. By~\eqref{C:eq:err},
$|q_j\hat u-p_j|=2^{-s-d}$ and $i+1\le s+1<s+d$, so every $c_i$ is even. Next replace the last row by $\sum_iQ_i$ (row $i$): its first $s$ entries become
$\sum_iQ_iF_{i+l}=c_l$ $(l<s)$, and the last one becomes $\sum_iQ_ic_i=\Lambda$, which is even. So
$$
H_{s+1}(F)=\det\begin{pmatrix}M&c\\c^{\mathsf T}&\Lambda\end{pmatrix}=\Lambda\det M-c^{\mathsf T}\operatorname{adj}(M)\,c,\qquad c=(c_0,\dots,c_{s-1})^{\mathsf T},
$$
where $M$ is the Hankel matrix of order $s$ of~$F$. As $c$ is even, $H_{s+1}(F)\equiv\Lambda H_s(F)\pmod4$. By Lemma~\ref{C:lem:hank2}, $H_s(F)$ is odd (for $s=0$, $H_0=1$),
and $\Lambda$ is even; hence $H_{s+1}(F)\equiv\Lambda\pmod4$.
\end{proof}

\section{The series \texorpdfstring{$\gamma$}{gamma}}

\begin{Lemma}\label{C:lem:gamma}
Let $t\ge1$, $\rho=1+2^t\sigma$ with $\sigma\in x\Z[x]$, and $\bar\sigma\ne0$. Then $G=1+2^t\gamma$ with $\gamma\in x\Z[[x]]$,
\begin{align}
\gamma(x)&=\sigma(x)+\gamma(x^2)+2^t\sigma(x)\gamma(x^2),\label{C:eq:gamma}\\
H_n(f)&=2^{tn}H_n(\gamma/x)\qquad(n\ge0),\label{C:eq:Hf}
\end{align}
and $\psi=\bar\gamma=\sum_{k\ge0}\bar\sigma(x^{2^k})$ is the unique solution in $xK[[x]]$ of
\begin{equation}\label{C:eq:psi}
\psi+\psi^2=\bar\sigma .
\end{equation}
Moreover $\hat\psi\in K(z)$ if and only if $\psi$ is a polynomial, if and only if $\bar\sigma=v+v^2$ for some $v\in xK[x]$.
\end{Lemma}

\begin{proof}
Every factor of~\eqref{C:eq:G} is $\equiv1\pmod{2^t}$ and $G(0)=1$, so $\gamma=(G-1)/2^t\in x\Z[[x]]$. Inserting $G=1+2^t\gamma$ in $G(x)=\rho(x)G(x^2)$ and dividing by $2^t$
gives~\eqref{C:eq:gamma}. As $f=2^t\gamma/x$, the Hankel matrix of order $n$ of $f$ is $2^t$ times that of $\gamma/x$. Modulo~$2$, \eqref{C:eq:gamma} is
$\psi=\bar\sigma+\psi(x^2)=\bar\sigma+\psi^2$, and its only solution without constant term is the given sum. If $\hat\psi$ is rational, so is $\psi$; write $\psi=A/B$ with
$\gcd(A,B)=1$; then $B^2$ divides $A^2+AB$ by~\eqref{C:eq:psi}, so $B$ divides $A^2$ and $B$ is constant. If $\psi$ is a polynomial, take $v=\psi$; conversely, if
$\bar\sigma=v+v^2$, then $\psi=v$ by uniqueness.
\end{proof}

\section{Method C1: excess zero}\label{C:sec:C1}

\begin{MTheorem}\label{C:th:C1}
Let $t\ge1$ and $\rho=1+2^t\sigma$ with $\sigma=\sum_{i\ge1}\sigma_ix^i\in x\Z[x]$. Then $\nu_2(H_n(f))\ge tn$ for every $n\ge1$, and
$$
\nu_2(H_n(f))=tn\ \text{ for every }n\ge1\iff\sigma_1\text{ is odd and }\sigma_{2k}\equiv\sigma_{2k+1}\pmod2\quad(k\ge1).
$$
Under these conditions $H_n(f)\ne0$ for every $n\ge1$.
\end{MTheorem}

\begin{proof}
By~\eqref{C:eq:Hf}, $\nu_2(H_n(f))\ge tn$, with equality for every $n\ge1$ if and only if $H_n(D)=1$ for every $n\ge1$, where $D=\psi/x\in K[[x]]$. By~\eqref{C:eq:psi},
$D=\bar\sigma/x+x\,D(x^2)$. The map $T$ is additive, $T(A(x^2)S)=A(x^2)T(S)$, $T(x^{2i})=T(x^{2i-1})=x^{2i}$; so $T(D)=T(\bar\sigma/x)+x^2D(x^2)$, and by
Lemma~\ref{C:lem:crit} the condition is $T(\bar\sigma/x)=1$. As $\bar\sigma/x=\sum_{m\ge0}\bar\sigma_{m+1}x^m$,
$$
T(\bar\sigma/x)=\bar\sigma_1+\sum_{k\ge1}(\bar\sigma_{2k}+\bar\sigma_{2k+1})\,x^{2k},
$$
which is $1$ exactly under the stated conditions.
\end{proof}

By Lemma~\ref{C:lem:hank2}, the conditions of Theorem~\ref{C:th:C1} mean that all the partial quotients of $\hat\psi$ have degree~$1$; this is the case of
Theorem~\ref{C:th:C2} without gaps.

\begin{Example}
$\rho=1+2x$: $t=1$, $\sigma=x$. Here $f=2+2x+4x^2+2x^3+4x^4+4x^5+8x^6+\cdots$ (the coefficient of $x^n$ is $2^{s(n+1)}$, where $s(m)$ is the number of
digits~$1$ of~$m$ in base~$2$), and $H_1,\dots,H_6=2,\ 4,\ -24,\ -112,\ 544,\ -2496$, with $\nu_2(H_n)=n$. Here $\hat\psi=[0;z+1,z,z,\dots]$.
\end{Example}

\begin{Example}
$\rho=1+4x+4x^2+4x^3$: $t=2$, $\sigma=x+x^2+x^3$, $(\bar\sigma_2,\bar\sigma_3)=(1,1)$. So $\nu_2(H_n(f))=2n$ for every $n\ge1$:
$H_1,\dots,H_4=4,\ 16,\ -1856=-2^6\cdot29,\ -14592=-2^8\cdot57$.
\end{Example}

\section{Method C2: excess at most one}\label{C:sec:C2}

\subsection{The theorem}
Let $t\ge1$, $\rho=1+2^t\sigma$ with $\sigma\in x\Z[x]$, and suppose that $\bar\sigma\ne v+v^2$ for every $v\in xK[x]$. By Lemma~\ref{C:lem:gamma}, $\hat\psi\notin K(z)$; let
$\hat\psi=[0;a_1,a_2,\dots]$, with $p_j,q_j,s_j$ as in Section~\ref{C:sec:cf}. For $j\ge0$ let $Q_j\in\Z[z]$ be the lift of $q_j$ with coefficients in $\{0,1\}$,
let $q_j\od$ be the odd part of $q_j$ (the sum of its terms $z^i$, $i$ odd), and put
\begin{equation}\label{C:eq:D}
D_j=\frac12\pa{Q_j^2}{\sigma}+\pa{q_jq_j\od}{\bar\sigma}+[\,t=1\,]\,\pa{p_j^2}{\bar\sigma}\ \bmod2 .
\end{equation}
(The integer $\pa{Q_j^2}\sigma$ is even when $\deg a_{j+1}\ge2$; see the proof.) Explicitly, with $q_j=\sum_iq_{j,i}z^i$ and $p_j=\sum_ip_{j,i}z^i$,
$$
\pa{Q_j^2}\sigma=\sum_{i,l}Q_{j,i}Q_{j,l}\,\sigma_{i+l+1},\qquad
\pa{q_jq_j\od}{\bar\sigma}=\sum_{i,\ l\text{ odd}}q_{j,i}q_{j,l}\,\bar\sigma_{i+l+1},\qquad
\pa{p_j^2}{\bar\sigma}=\sum_ip_{j,i}\,\bar\sigma_{2i+1}.
$$

\begin{MTheorem}\label{C:th:C2}
With these notations:
\begin{enumerate}
\item[(i)] $\nu_2(H_n(f))=tn$ if $n$ is one of the $s_j$, and $\nu_2(H_n(f))\ge tn+1$ if $n$ is a gap.
\item[(ii)] Let $j\ge0$ with $d=\deg a_{j+1}\ge2$. For $n=s_j+1$ and for $n=s_j+d-1$: $\nu_2(H_n(f))=tn+1$ if $D_j=1$, and $\nu_2(H_n(f))\ge tn+2$ if $D_j=0$.
For $s_j+2\le n\le s_j+d-2$: $\nu_2(H_n(f))\ge tn+2$.
\item[(iii)] The law
\begin{equation}\label{C:eq:law}
\nu_2(H_n(f))=tn+[\,n\text{ is a gap}\,]\qquad(n\ge1)
\end{equation}
holds if and only if $\deg a_j\le3$ for every $j\ge1$ and $D_j=1$ for every $j\ge0$ with $\deg a_{j+1}\ge2$. When it holds, $H_n(f)\ne0$ for every $n\ge0$.
\item[(iv)] $D_j$ depends only on $[\,t=1\,]$, on $\sigma$ modulo~$4$, and on $q_j$ and $p_j$ modulo $z^N$, where $N=\deg\sigma$. If $\tau\in x\Z[x]$, then
$\rho'=1+2^t(\sigma+2\tau)$ has the same $\psi$, the same $a_j,p_j,q_j$, and
\begin{equation}\label{C:eq:twist}
D_j(\sigma+2\tau)=D_j(\sigma)+\pa{q_j^2}{\bar\tau}=D_j(\sigma)+\sum_{i\ge0}q_{j,i}\,\bar\tau_{2i+1}.
\end{equation}
\end{enumerate}
\end{MTheorem}

So Theorem~\ref{C:th:C2}(i) does not depend on $\sigma$ modulo~$4$, and only (ii) does, through the $D_j$. The case where all the $a_j$ have degree~$1$ is Theorem~\ref{C:th:C1}.

\subsection{The value at the first gap}

\begin{Lemma}\label{C:lem:Lambda}
Let $j\ge0$ with $d=\deg a_{j+1}\ge2$, and $\Lambda_j=\pa{Q_j^2}\gamma$. Then $\Lambda_j$ and $\pa{Q_j^2}\sigma$ are even, and
$$
\Lambda_j\equiv\pa{Q_j^2}\sigma+2\pa{q_jq_j\od}{\bar\sigma}+2\,[\,t=1\,]\,\pa{p_j^2}{\bar\sigma}\pmod4,\qquad\text{that is}\qquad\Lambda_j\equiv2D_j\pmod4 .
$$
\end{Lemma}

\begin{proof}
Write $q=q_j$, $p=p_j$, $Q=Q_j$, $s=s_j$ and $e=q\hat\psi-p$; by~\eqref{C:eq:err}, $|e|=2^{-s-d}\le2^{-s-2}$. By Lemma~\ref{C:lem:gap} with $F=\gamma/x$ (so that $xF=\gamma$ and
$u=\psi$), $\Lambda_j$ is even. By~\eqref{C:eq:gamma}, modulo~$4$,
\begin{gather*}
\gamma\equiv\sigma+\gamma(x^2)+2\,[\,t=1\,]\,\sigma\gamma(x^2),\qquad\text{so}\\
\Lambda_j\equiv\pa{Q^2}\sigma+\pa{Q^2}{\gamma(x^2)}+2\,[\,t=1\,]\,\pa{Q^2}{\sigma\gamma(x^2)}\pmod4 .
\end{gather*}

\emph{The second term.} As $Q_i^2=Q_i$, $Q^2=\sum_iQ_iz^{2i}+2\sum_{i<l}Q_iQ_lz^{i+l}$. A series $v$ with only even powers of $x$ satisfies $\pa{z^m}v=v_{m+1}=0$ for
$m$ even. Hence
$$
\pa{Q^2}{\gamma(x^2)}=2\sum_{i<l,\ i+l\text{ odd}}Q_iQ_l\,\gamma_{(i+l+1)/2}\equiv2\pa{q\ev q\od}{\psi(x^2)}\pmod4,
$$
because the pairs $i<l$ with $i+l$ odd are the pairs made of one even and one odd index, and $q\ev q\od=\sum_{i\text{ even},\,l\text{ odd}}q_iq_lz^{i+l}$. Now
$\psi(x^2)=\psi^2=\psi+\bar\sigma$ and $q\ev q\od=q\,q\od+(q\od)^2$ over~$K$. First, $\pa{q\,q\od}\psi=\Res(q\od\,q\hat\psi)=\Res(q\od p)+\Res(q\od e)=0$, since
$q\od p\in K[z]$ and $|q\od e|\le2^{s-s-d}\le1/4$. Second, $(q\od)^2$ has only even exponents and $\psi^2$ only even powers of~$x$, so
$\pa{(q\od)^2}{\psi^2}=0$ and $\pa{(q\od)^2}\psi=\pa{(q\od)^2}{\psi^2+\bar\sigma}=\pa{(q\od)^2}{\bar\sigma}$. Therefore
$$
\pa{q\ev q\od}{\psi(x^2)}=\pa{(q\od)^2}{\bar\sigma}+\pa{q\ev q\od}{\bar\sigma}=\pa{q\,q\od}{\bar\sigma}.
$$

\emph{The third term} (only for $t=1$). Modulo~$2$, $\pa{Q^2}{\sigma\gamma(x^2)}\equiv\pa{q^2}{\bar\sigma\psi^2}=\Res\bigl(\hat{\bar\sigma}\,(q\hat\psi)^2\bigr)
=\Res\bigl(\hat{\bar\sigma}\,(p+e)^2\bigr)=\Res(\hat{\bar\sigma}p^2)+\Res(\hat{\bar\sigma}e^2)$, and $|\hat{\bar\sigma}e^2|\le2^{-1-2s-2d}\le1/4$. So it is
$\pa{p^2}{\bar\sigma}$.

Altogether $\Lambda_j\equiv\pa{Q^2}\sigma+2\pa{q\,q\od}{\bar\sigma}+2[\,t=1\,]\pa{p^2}{\bar\sigma}\pmod4$. As $\Lambda_j$ is even, so is $\pa{Q^2}\sigma$, and $\Lambda_j\equiv2D_j$.
\end{proof}

\subsection{Proof of Theorem~\ref{C:th:C2}}
Let $F=\gamma/x$; then $\bar F=\psi/x$, and $\nu_2(H_n(f))=tn+\nu_2(H_n(F))$ by~\eqref{C:eq:Hf}.

(i) By Lemma~\ref{C:lem:hank2} with $u=\psi$, $H_n(F)$ is odd if and only if $n$ is one of the $s_j$.

(ii) By Lemma~\ref{C:lem:gap}, $H_{s_j+1}(F)\equiv\Lambda_j\equiv2D_j\pmod4$ (Lemma~\ref{C:lem:Lambda}). By Lemma~\ref{C:lem:hank2}, the indices and exponents of the H-fraction of
$\bar F$ are the $s_j$ and $k_j=d-1$; so Lemma~\ref{C:lem:mod4} gives $H_{s_j+d-1}(F)\equiv H_{s_j+1}(F)\pmod4$, and $H_n(F)\equiv0\pmod4$ for $s_j+2\le n\le s_j+d-2$.

(iii) By (i) and (ii), the law~\eqref{C:eq:law} holds if and only if there is no $n$ with $s_j+2\le n\le s_j+\deg a_{j+1}-2$, that is $\deg a_{j+1}\le3$ for all $j$, and
$D_j=1$ whenever $\deg a_{j+1}\ge2$. Then every $\nu_2(H_n(f))$ is finite.

(iv) The pairing $\pa Fv$ with a polynomial $v$ of degree at most $N$ involves only $F_0,\dots,F_{N-1}$, and the coefficients of $z^0,\dots,z^{N-1}$ in $Q_j^2$,
$q_jq_j\od$ and $p_j^2$ depend only on $q_j$ and $p_j$ modulo $z^N$. The integer $\pa{Q_j^2}\sigma$ is needed modulo~$4$ only. For $\sigma'=\sigma+2\tau$ we have
$\bar\sigma'=\bar\sigma$, hence the same $\psi$ and the same continued fraction, and $\pa{Q_j^2}{\sigma'}=\pa{Q_j^2}\sigma+2\pa{Q_j^2}\tau$ with
$\pa{Q_j^2}\tau\equiv\pa{q_j^2}{\bar\tau}=\pa{q_j(z^2)}{\bar\tau}=\sum_iq_{j,i}\bar\tau_{2i+1}\pmod2$. \qed

\subsection{A finite computation}

The condition of Theorem~\ref{C:th:C2}(iii) is about infinitely many~$j$. It reduces to finitely many $j$ as follows.

\begin{Lemma}[periodicity]\label{C:lem:per}
Let $\bar\sigma\in xK[x]$, $\bar\sigma\ne v+v^2$ for every $v\in xK[x]$. Then the continued fraction of $\hat\psi$ is ultimately periodic: there are $j_0\ge1$ and
$P\ge1$ with $a_{j+P}=a_j$ for every $j\ge j_0$.
\end{Lemma}

\begin{proof}
Let $D=\psi/x$. By~\eqref{C:eq:psi}, $x^2D^2+xD+\bar\sigma=0$; dividing by $x$,
$$
\frac{\bar\sigma}x+D+xD^2=0 ,
$$
which is the equation of Lemma~\ref{C:lem:p94per} with $p=2$, $A=\bar\sigma/x$, $B=1$, $C=x$. So the H-fraction of $D$ is ultimately periodic. Over $K=\F_2$ all its
coefficients $v_j$ are~$1$, and it reads $D=\Phi_0$, where
$$
\Phi_j(x)=\frac{x^{k_j}}{U_{j+1}(x)+x^{k_j+2}\,\Phi_{j+1}(x)}\qquad(j\ge0),
$$
with $U_{j+1}(0)=1$, $\deg U_{j+1}\le k_j+1$, and $\Phi_{j+1}$ of order $k_{j+1}$ (signs do not matter over~$K$). Put $\omega_j=z^{-1}\Phi_j(1/z)\in\cL$. Substituting
$x=1/z$ and dividing by~$z$ gives
$$
\omega_j=\frac1{a'_{j+1}+\omega_{j+1}},\qquad a'_{j+1}=z^{k_j+1}\,U_{j+1}(1/z)\in K[z],
$$
with $\deg a'_{j+1}=k_j+1\ge1$ and $|\omega_{j+1}|=2^{-k_{j+1}-1}<1$.
Hence $\lfloor1/\omega_j\rfloor=a'_{j+1}$, and since $\omega_0=z^{-1}D(1/z)=\hat\psi$, the partial quotients of $\hat\psi$ are $a_j=a'_j$ $(j\ge1)$. The $a'_j$ are
determined by the $U_j$ and the $k_{j-1}$, which are ultimately periodic.
\end{proof}

\begin{Proposition}\label{C:prop:finite}
Let $j_0$ and $P$ be as in Lemma~\ref{C:lem:per}. Let $N=\deg\sigma$ and, for $j\ge0$,
$$
E_j=\bigl(\,\bar\jmath,\ q_j,\ q_{j-1},\ p_j,\ p_{j-1}\bigr)\bmod z^N,\qquad \bar\jmath=\begin{cases}j&(j<j_0),\\ j_0+((j-j_0)\bmod P)&(j\ge j_0),\end{cases}
$$
where only the four polynomials are reduced modulo $z^N$.
Then $E_{j+1}$ is a function of $E_j$, the $E_j$ take finitely many values, and $\bigl(\deg a_{j+1},D_j\bigr)$ is a function of $E_j$. Hence, if $E_{j_2}=E_{j_1}$ with $j_1<j_2$,
the law~\eqref{C:eq:law} holds if and only if $\deg a_j\le3$ for $1\le j<j_0+P$, and $D_j=1$ for every $j<j_2$ with $\deg a_{j+1}\ge2$.
\end{Proposition}

\begin{proof}
$a_{j+1}$ is determined by $\bar\jmath$, and $q_{j+1}=a_{j+1}q_j+q_{j-1}$, $p_{j+1}=a_{j+1}p_j+p_{j-1}$ modulo $z^N$. By Theorem~\ref{C:th:C2}(iv), $D_j$ is a function of $E_j$.
If $E_{j_2}=E_{j_1}$, the sequence $(E_j)$ is periodic from $j_1$ on, with period $j_2-j_1$, and so are $\deg a_{j+1}$ and $D_j$.
\end{proof}

The periodicity of the continued fraction is itself a finite computation: the complete quotients $\zeta_j$ lie in the quadratic field $K(z)(\hat\psi)$, where
$\hat\psi^2+\hat\psi=\bar\sigma(1/z)$, and are computed exactly there, in the form $\zeta_j=A_j+B_j\hat\psi$ with $A_j,B_j\in K(z)$ (the inverse of $A+B\hat\psi$ is
$(A+B+B\hat\psi)/(A^2+AB+B^2\bar\sigma(1/z))$). As $\zeta_{j+1}$ is a function of $\zeta_j$, an equality $\zeta_{j_0+P}=\zeta_{j_0}$ gives $a_{j+P}=a_j$ for every $j\ge j_0$. By Lemma~\ref{C:lem:per} such an equality always occurs, so this computation always
stops; it gives explicit $j_0$ and~$P$.

The program \texttt{cfcrit.sage} does both computations exactly, over $\F_2$: it finds $j_0$, $P$ and the period of the states $E_j$, and evaluates the
$D_j$ by~\eqref{C:eq:D}. For each $\rho$, Theorem~\ref{C:th:C2} and Proposition~\ref{C:prop:finite}, together with this finite computation, prove the law~\eqref{C:eq:law}, or
show that it fails. This was done for every polynomial of the search. By Proposition~\ref{C:prop:pure} below, one can always take $j_0=2$: the continued
fraction is $[0;a_1,\overline{a_2,\dots,a_{P+1}}]$.

\begin{Proposition}[pure periodicity, and the trace of the period]\label{C:prop:pure}
Let $\bar\sigma\in xK[x]$ have degree $N$, $\bar\sigma\ne v+v^2$ for every $v\in xK[x]$, and $S(z)=z^N\bar\sigma(1/z)$.
\begin{enumerate}
\item[(a)] There is $P\ge1$ with $a_{j+P}=a_j$ for every $j\ge2$: $\hat\psi=[0;a_1,\overline{a_2,\dots,a_{P+1}}\,]$.
\item[(b)] Let $A_j=\left(\begin{smallmatrix}a_j&1\\1&0\end{smallmatrix}\right)$ and let $a$ be the trace of $M=A_{P+1}\cdots A_3A_2$. Then $a=z^Np_P/S(z)$; in particular
$z^N$ divides~$a$.
\end{enumerate}
\end{Proposition}

\begin{proof}
Put $X=\hat\psi$ and $c=\bar\sigma(1/z)=S/z^N$, so that $X^2+X=c$. The field $E=K(z)(X)$ has degree~$2$ over $K(z)$, and $X\mapsto X+1$ defines an
automorphism $w\mapsto w'$ of $E$ over $K(z)$; the complete quotients $\zeta_j$ lie in~$E$.

\emph{The $\zeta_j$, $j\ge2$, are reduced:} $|\zeta_j|>1$ and $|\zeta_j'|<1$. Indeed $|\zeta_j|=2^{\deg a_j}$. Next $\zeta_1'=1/(X+1)=1+w$ with $|w|<1$, so
$\zeta_2'=1/(1+a_1+w)$ with $|1+a_1+w|=|a_1|\ge2$. If $|\zeta_j'|<1$ $(j\ge2)$, then $\zeta_{j+1}'=1/(\zeta_j'-a_j)$ with $|\zeta_j'-a_j|=|a_j|\ge2$. Consequently, for
$j\ge3$, the conjugate of $\zeta_{j-1}=a_{j-1}+1/\zeta_j$ gives $1/\zeta_j'=a_{j-1}+\zeta_{j-1}'$ with $|\zeta_{j-1}'|<1$, that is $a_{j-1}=\lfloor1/\zeta_j'\rfloor$.

(a) By Lemma~\ref{C:lem:per}, $\zeta_{j+P}=\zeta_j$ for $j\ge j_0$, for some $j_0\ge2$ and $P\ge1$. If $j\ge3$ and $\zeta_{j+P}=\zeta_j$, then
$a_{j-1+P}=\lfloor1/\zeta_{j+P}'\rfloor=a_{j-1}$ and $\zeta_{j-1+P}=a_{j-1+P}+1/\zeta_{j+P}=\zeta_{j-1}$. By descending induction $\zeta_{P+2}=\zeta_2$.

(b) Put $e_j=q_jX+p_j$ $(j\ge-1)$, so $e_{-1}=1$, $e_0=X$. From $X=(p_j\zeta_{j+1}+p_{j-1})/(q_j\zeta_{j+1}+q_{j-1})$ and $p_jq_{j-1}+p_{j-1}q_j=1$ we get
$e_{j-1}=\zeta_{j+1}e_j$ $(j\ge0)$. Hence, with $\lambda=\zeta_2\cdots\zeta_{P+1}$ and $\zeta_{P+2}=\zeta_2$: $e_0=\lambda e_P$ and $e_1=\lambda e_{P+1}$. Also
$\binom{e_{P+1}}{e_P}=M\binom{e_1}{e_0}$, so $\mu=\lambda^{-1}$ is an eigenvalue of $M$, and $\mu^2+a\mu+1=0$ since $\det M=1$ in~$K$. Now
$\mu=e_P/e_0=q_P+p_P/X=q_P+p_P(X+1)/c$, as $X(X+1)=c$. Since $p_P\ne0$, $\mu\notin K(z)$, so the two roots of $T^2+aT+1$ are $\mu$ and $\mu'$, and
$a=\mu+\mu'=p_P/c=z^Np_P/S$. As $S(0)=\bar\sigma_N=1$, $S$ is prime to $z^N$, and $z^N$ divides~$a$.
\end{proof}

\begin{Remark}\label{C:rem:pure}
Part~(a) is the analogue, for the equation $X^2+X=c$, of Galois' theorem on purely periodic continued fractions: $\zeta_2$ is reduced. The proof also gives
$a_{P+1}=a_1+1$: indeed $a_{P+1}=\lfloor1/\zeta_{P+2}'\rfloor=\lfloor1/\zeta_2'\rfloor$, and $1/\zeta_2'=1+a_1+w$ with $|w|<1$. So $\deg a_{P+1}=\deg a_1$, and
$s_{j+P}=s_j+\ell$ for every $j\ge0$, where $\ell=\deg a_2+\cdots+\deg a_{P+1}$: the set of the gaps is periodic with period~$\ell$, from $n=1$ on. For a given~$\rho$
it is therefore enough to check $\deg a_j\le3$ for $1\le j\le P+1$.
\end{Remark}

\subsection{Examples}

\begin{Example}\label{C:ex:C2a}
$\rho=1+2x+2x^3$: $t=1$, $\sigma=\bar\sigma=x+x^3$. We claim that
$$
\hat\psi=[0;z+1,\overline{z^3,z,z}\,].
$$
Let $\eta=[z^3;\overline{z,z,z^3}\,]$, so that $\eta=z^3+1/(z+1/(z+1/\eta))=z^3+\dfrac{z\eta+1}{(z^2+1)\eta+z}$. Clearing the denominators and dividing
by $z^2+1=(z+1)^2$ gives $\eta^2+z^3\eta+z^2+1=0$. Put $\mu=\eta+z^2+z+1$; then $\mu^2+z^3\mu=z^3(z+1)^2$, and $\xi=[0;z+1,\eta]=(z+1)^2/\mu$, since
$z+1+1/\eta=z+1+(\eta+z^3)/(z+1)^2=\mu/(z+1)^2$. Hence $\xi^2+\xi=(z+1)^2\bigl((z+1)^2+\mu\bigr)/\mu^2=(z+1)^2/z^3=z^{-1}+z^{-3}$, and $|\xi|=1/2$. The two roots
of $X^2+X=z^{-1}+z^{-3}$ in $\cL$ are $\hat\psi$ and $\hat\psi+1$, and $|\hat\psi+1|=1$; so $\xi=\hat\psi$. Thus $\deg a_j=1,3,1,1,3,1,1,\dots$, the $s_j$ are
$0,1,4,5,6,9,10,11,\dots$, and the gaps are the $n\equiv2,3\pmod5$.

For $j=1$: $q_1=z+1$, $p_1=1$, $Q_1^2=1+2z+z^2$, so $\pa{Q_1^2}\sigma=\sigma_1+2\sigma_2+\sigma_3=2$, $\pa{q_1q_1\od}{\bar\sigma}=\pa{z+z^2}{\bar\sigma}=\bar\sigma_2+\bar\sigma_3=1$,
$\pa{p_1^2}{\bar\sigma}=\bar\sigma_1=1$, and $D_1=1+1+1=1$. The program finds $E_8=E_2$ and $D_1=D_4=D_7=1$. Hence
$$
\nu_2(H_n(f))=n+[\,n\equiv2,3\pmod5\,]\qquad(n\ge1).
$$
Indeed
$$
H_1,\dots,H_8=2,\ 8,\ -112,\ -848,\ 14304,\ -234304,\ -17500416,\ -293656064,
$$
with valuations $1,3,4,4,5,6,8,9$. For $\rho=1+2x+6x^3$ instead
($\tau=x^3$), \eqref{C:eq:twist} gives $D_1=1+\bar\tau_3q_{1,1}=0$, and indeed $H_2=16$, $\nu_2(H_2)=4=2+2$.
\end{Example}

\begin{Example}\label{C:ex:C2b}
$\rho=1+2x+2x^2+2x^3+2x^4$: $t=1$, $\bar\sigma=x+x^2+x^3+x^4$. The program finds
$$
\hat\psi=[0;z,\overline{z+1,\ z^3+z^2+z+1,\ z^3+z^2+z+1,\ z+1,\ z+1,\ z+1}\,],
$$
so the degrees are $1;\ \overline{1,3,3,1,1,1}$, the period of the law is $T=10$ and the gaps are the $n\equiv3,4,6,7\pmod{10}$. The states repeat ($E_{14}=E_2$),
and $D_2=D_3=D_8=D_9=1$. Hence $\nu_2(H_n(f))=n+[\,n\equiv3,4,6,7\pmod{10}\,]$ for every $n\ge1$. Indeed
$$
H_1,\dots,H_8=2,\ -4,\ 16,\ 96,\ 32,\ -2944,\ 14592,\ 124672,
$$
with valuations $1,2,4,5,5,7,8,8$.
\end{Example}

\subsection{The classes found by the search}\label{C:sec:classes}

The table lists the $52$ classes of $\bar\sigma$ in which Theorem~\ref{C:th:C2} proves the law for at least one polynomial of the search: the values of $t$, the
degrees of the partial quotients ($\deg a_1$; then one period), the period $T$ of the law (the sum of the degrees over one period), the gaps (all the gaps
$n\ge1$ are the $n$ with $n\bmod T$ in this list), and the number of polynomials proved. ``None'' means no gap: Theorem~\ref{C:th:C1}.
\begin{center}\footnotesize
\renewcommand{\arraystretch}{1.08}\setlength{\tabcolsep}{3pt}
\begin{tabular}{l|c|l|r|l|r}
$\bar\sigma$ & $t$ & degrees & $T$ & gaps mod $T$ & proved\\ \hline
$x+x^{2}+x^{3}$ & $1,2,3$ & $1;\ 111$ & $3$ & none & $1496$\\
$x+x^{2}+x^{3}+x^{4}+x^{5}$ & $1,2$ & $1;\ 1111111$ & $7$ & none & $1056$\\
$x$ & $1,2,3$ & $1;\ 1$ & $1$ & none & $1022$\\
$x+x^{2}+x^{3}+x^{4}$ & $1,2,3$ & $1;\ 133111$ & $10$ & $3,4,6,7$ & $920$\\
$x+x^{2}+x^{4}$ & $1,2$ & $1;\ 211$ & $4$ & $2$ & $792$\\
$x+x^{3}+x^{4}$ & $1,2,3$ & $1;\ 2211$ & $6$ & $2,4$ & $748$\\
$x^{2}+x^{3}+x^{4}$ & $1,2$ & $2;\ 1122$ & $6$ & $1,5$ & $704$\\
$x+x^{3}$ & $1,2,3$ & $1;\ 311$ & $5$ & $2,3$ & $614$\\
$x+x^{4}+x^{5}$ & $1,2$ & $1;\ 11111$ & $5$ & none & $584$\\
$x^{3}+x^{4}$ & $1,2$ & $3;\ 111133$ & $10$ & $1,2,8,9$ & $576$\\
$x^{3}$ & $1,2$ & $3;\ 3$ & $3$ & $1,2$ & $480$\\
$x^{2}+x^{4}+x^{5}$ & $1$ & $2;\ 122$ & $5$ & $1,4$ & $384$\\
$x^{3}+x^{4}+x^{5}$ & $1$ & $3;\ 133$ & $7$ & $1,2,5,6$ & $384$\\
$x^{2}+x^{3}$ & $1$ & $2;\ 122$ & $5$ & $1,4$ & $360$\\
$x^{2}$ & $1,2$ & $2;\ 2$ & $2$ & $1$ & $336$\\
$x+x^{2}+x^{5}$ & $1$ & $1;\ 311$ & $5$ & $2,3$ & $192$\\
$x+x^{2}+x^{3}+x^{4}+x^{5}+x^{6}+x^{7}$ & $1$ & $1;\ 11111111111$ & $11$ & none & $128$\\
$x+x^{2}+x^{4}+x^{5}+x^{6}+x^{7}$ & $1$ & $1;\ 2111211$ & $9$ & $2,7$ & $64$\\
$x+x^{2}+x^{3}+x^{4}+x^{5}+x^{7}$ & $1$ & $1;\ 1131111$ & $9$ & $4,5$ & $32$\\
$x+x^{2}+x^{3}+x^{4}+x^{6}+x^{7}+x^{8}$ & $1$ & $1;\ 12332111$ & $14$ & $3,5,6,8,9,11$ & $32$\\
$x+x^{2}+x^{3}+x^{6}+x^{7}$ & $1$ & $1;\ 1111111$ & $7$ & none & $32$\\
$x+x^{2}+x^{3}+x^{6}+x^{8}$ & $1$ & $1;\ 1121111$ & $8$ & $4$ & $32$\\
$x+x^{2}+x^{4}+x^{6}+x^{8}$ & $1$ & $1;\ 2111111211$ & $12$ & $2,10$ & $32$\\
$x+x^{4}+x^{5}+x^{6}+x^{7}$ & $1$ & $1;\ 1111111111111$ & $13$ & none & $32$\\
$x+x^{2}+x^{3}+x^{4}+x^{5}+x^{7}+x^{8}$ & $1$ & $1;\ 1122123321221111$ & $26$ & $4,6,9,11,12,14,15,17,20,22$ & $16$\\
$x+x^{2}+x^{3}+x^{4}+x^{6}$ & $1$ & $1;\ 122111$ & $8$ & $3,5$ & $16$\\
$x+x^{2}+x^{3}+x^{4}+x^{8}$ & $1$ & $1;\ 13113111$ & $12$ & $3,4,8,9$ & $16$\\
$x+x^{2}+x^{3}+x^{5}+x^{6}$ & $1$ & $1;\ 133111$ & $10$ & $3,4,6,7$ & $16$\\
$x+x^{2}+x^{4}+x^{5}+x^{7}$ & $1$ & $1;\ 2131211$ & $11$ & $2,5,6,9$ & $16$\\
$x+x^{2}+x^{4}+x^{6}$ & $1$ & $1;\ 2121211$ & $10$ & $2,5,8$ & $16$\\
$x+x^{2}+x^{5}+x^{6}+x^{7}$ & $1$ & $1;\ 3212311$ & $13$ & $2,3,5,8,10,11$ & $16$\\
$x+x^{3}+x^{4}+x^{5}+x^{6}+x^{7}+x^{8}$ & $1$ & $1;\ 21212222121211$ & $22$ & $2,5,8,10,12,14,17,20$ & $16$\\
$x+x^{3}+x^{4}+x^{6}+x^{7}$ & $1$ & $1;\ 21211$ & $7$ & $2,5$ & $16$\\
$x+x^{4}+x^{5}+x^{6}+x^{7}+x^{8}$ & $1$ & $1;\ 11121221211111$ & $18$ & $5,8,10,13$ & $16$\\
$x+x^{4}+x^{5}+x^{7}+x^{8}$ & $1$ & $1;\ 1131112211131111$ & $22$ & $4,5,10,12,17,18$ & $16$\\
$x+x^{2}+x^{3}+x^{5}+x^{7}+x^{8}$ & $1$ & $1;\ 1223322111$ & $18$ & $3,5,7,8,10,11,13,15$ & $8$\\
$x+x^{2}+x^{3}+x^{8}$ & $1$ & $1;\ 11132112311111$ & $20$ & $5,6,8,12,14,15$ & $8$\\
$x+x^{3}+x^{4}+x^{5}+x^{6}$ & $1$ & $1;\ 222211$ & $10$ & $2,4,6,8$ & $8$\\
$x+x^{3}+x^{4}+x^{5}+x^{7}$ & $1$ & $1;\ 211311211$ & $13$ & $2,6,7,11$ & $8$\\
$x+x^{3}+x^{4}+x^{5}+x^{7}+x^{8}$ & $1$ & $1;\ 2132231211$ & $18$ & $2,5,6,8,10,12,13,16$ & $8$\\
$x+x^{3}+x^{4}+x^{8}$ & $1$ & $1;\ 23111111113211$ & $20$ & $2,4,5,15,16,18$ & $8$\\
$x+x^{3}+x^{6}+x^{7}+x^{8}$ & $1$ & $1;\ 31221311$ & $14$ & $2,3,6,8,11,12$ & $8$\\
$x+x^{4}+x^{5}+x^{6}$ & $1$ & $1;\ 113211122111231111$ & $26$ & $4,5,7,12,14,19,21,22$ & $8$\\
$x+x^{4}+x^{6}$ & $1$ & $1;\ 12111$ & $6$ & $3$ & $8$\\
$x+x^{4}+x^{7}$ & $1$ & $1;\ 13111$ & $7$ & $3,4$ & $8$\\
$x+x^{5}+x^{6}+x^{7}$ & $1$ & $1;\ 1212111$ & $9$ & $3,6$ & $8$\\
$x+x^{6}+x^{7}$ & $1$ & $1;\ 11111111111111111$ & $17$ & none & $8$\\
$x+x^{6}+x^{8}$ & $1$ & $1;\ 1121121111$ & $12$ & $4,8$ & $8$\\
$x+x^{3}+x^{6}$ & $1$ & $1;\ 3311$ & $8$ & $2,3,5,6$ & $4$\\
$x+x^{3}+x^{8}$ & $1$ & $1;\ 31111311$ & $12$ & $2,3,9,10$ & $4$\\
$x+x^{5}+x^{6}$ & $1$ & $1;\ 1212212111$ & $14$ & $3,6,8,11$ & $4$\\
$x+x^{7}+x^{8}$ & $1$ & $1;\ 1122221111$ & $14$ & $4,6,8,10$ & $4$
\end{tabular}
\end{center}
Total: $11328$. In these classes, the $1433$ other polynomials of the search have some $D_j=0$ (the search observed for them a law of a larger
excess, Section~\ref{C:sec:open}); by~\eqref{C:eq:twist}, whether $D_j=1$ for all~$j$ depends only on $\bar\tau_1,\bar\tau_3,\bar\tau_5,\dots$ and on $[\,t=1\,]$.

\section{Method C3: \texorpdfstring{$\bar\sigma=x^m$}{sigma = x^m mod 2}}\label{C:sec:C3}

\begin{MTheorem}\label{C:th:C3}
Let $m\ge2$, $t\ge1$, and $\rho=1+2^t\sigma$ with $\sigma\in x\Z[x]$ and $\bar\sigma=x^m$.
\begin{enumerate}
\item[(i)] $\hat\psi=[0;z^m+1,z^m,z^m,\dots]$, and $s_j=mj$.
\item[(ii)] Suppose that
\begin{equation}\label{C:eq:C3cond}
\sigma_1\equiv2\pmod4\qquad\text{and}\qquad\sigma_{2mk+1}\equiv0\pmod4\quad(k\ge1).
\end{equation}
Then, for every $n\ge1$: $\nu_2(H_n(f))=tn$ if $m\mid n$; $\nu_2(H_n(f))=tn+1$ if $n\equiv\pm1\pmod m$ and $m\nmid n$; $\nu_2(H_n(f))\ge tn+2$ otherwise.
If \eqref{C:eq:C3cond} fails, then $\nu_2(H_n(f))\ge tn+2$ for some $n\equiv1\pmod m$.
\item[(iii)] For $m\in\{2,3\}$:
$$
\nu_2(H_n(f))=tn+[\,m\nmid n\,]\ \text{ for every }n\ge1\iff\eqref{C:eq:C3cond}\text{ holds},
$$
and then $H_n(f)\ne0$ for every $n\ge1$.
\end{enumerate}
\end{MTheorem}

\begin{proof}
(i) Let $\eta=[z^m;z^m,z^m,\dots]\in\cL$; then $\eta=z^m+1/\eta$, that is $\eta^2+z^m\eta+1=0$, and $|\eta|=2^m$. Let $\xi=[0;z^m+1,\eta]=1/(z^m+1+1/\eta)$. As
$1/\eta=\eta+z^m$, we get $\xi=1/(1+\eta)$, and, using $1+\eta^2=z^m\eta$,
$$
\xi^2+\xi=\frac{1+(1+\eta)}{(1+\eta)^2}=\frac{\eta}{1+\eta^2}=z^{-m}.
$$
By~\eqref{C:eq:psi}, $\hat\psi^2+\hat\psi=z^{-m}$; the roots of this equation in $\cL$ are $\hat\psi$ and $\hat\psi+1$, and $|\hat\psi+1|=1>|\xi|$. So $\xi=\hat\psi$.
The partial quotients have degree $m$, so $s_j=mj$, and every $j\ge0$ has $\deg a_{j+1}=m\ge2$.

\emph{The convergents.} Put $w=z^m$. Then $q_j=r_j(w)$ and $p_j=\pi_j(w)$, where $r_0=1$, $r_1=1+w$, $\pi_0=0$, $\pi_1=1$, and
$r_{j+1}=wr_j+r_{j-1}$, $\pi_{j+1}=w\pi_j+\pi_{j-1}$. Over $K$,
\begin{equation}\label{C:eq:rgen}
\sum_{j\ge0}r_j\,y^j=\frac{1+y}{1+wy+y^2},\qquad\text{so}\qquad\sum_{j\ge0}[w^k]r_j\;y^j=\frac{y^k}{(1+y)^{2k+1}}\quad(k\ge0),
\end{equation}
since $(1+wy+y^2)\sum_jr_jy^j=1+(r_1+w)y=1+y$, and $1/(1+y^2+wy)=\sum_k(wy)^k/(1+y)^{2k+2}$.

\emph{The $D_j$ for $\sigma=x^m$.} Then $\pa{Q_j^2}{x^m}$ is the coefficient of $z^{m-1}$ in $Q_j^2$, a polynomial in $z^m$ (as $Q_j$ is the $0$-$1$ lift of
$r_j(z^m)$); since $m\ge2$, $m\nmid m-1$, and it is~$0$. In the same way $q_jq_j\od\in K[z^m]$ and $p_j^2\in K[z^{2m}]$ have no term $z^{m-1}$. So $D_j(x^m)=0$ for every $j\ge0$.

\emph{The general case.} Write $\sigma=x^m+2\tau$ with $\tau\in x\Z[x]$. By~\eqref{C:eq:twist} and since $q_{j,i}=0$ unless $m\mid i$, with $q_{j,mk}=[w^k]r_j$,
$$
D_j(\sigma)=\sum_{k\ge0}[w^k]r_j\;\bar\tau_{2mk+1},\qquad\text{so}\qquad\sum_{j\ge0}D_jy^j=\sum_{k\ge0}\bar\tau_{2mk+1}\frac{y^k}{(1+y)^{2k+1}}
=\frac1{1+y}\sum_{k\ge0}\bar\tau_{2mk+1}\,v^k,
$$
with $v=y/(1+y)^2$, by~\eqref{C:eq:rgen}. As $v$ has order $1$ in $y$, $D_j=1$ for every $j$ (that is, $\sum_jD_jy^j=1/(1+y)$) if and only if
$\sum_k\bar\tau_{2mk+1}v^k=1$, that is $\bar\tau_1=1$ and $\bar\tau_{2mk+1}=0$ for $k\ge1$. Since $m\ge2$, $1\ne m$ and $2mk+1\ne m$, so $\sigma_1=2\tau_1$ and
$\sigma_{2mk+1}=2\tau_{2mk+1}$; the condition is~\eqref{C:eq:C3cond}.

(ii) and (iii) now follow from Theorem~\ref{C:th:C2}(ii), (iii): the gaps after $s_j=mj$ are $mj+1,\dots,mj+m-1$, the first and the last of them are $mj+1$ and $mj+m-1$,
and there is no other one when $m\le3$.
\end{proof}

For $m=1$ the partial quotients have degree~$1$ and Theorem~\ref{C:th:C1} applies: $\nu_2(H_n(f))=tn$ if $\sigma\equiv x\pmod2$.

\begin{Example}
$\rho=1+4x+2x^2$: $t=1$, $m=2$, $\sigma=2x+x^2$. By Theorem~\ref{C:th:C3}, $\nu_2(H_n(f))=n+[\,n\text{ odd}\,]$. Indeed
$H_1,\dots,H_6=4,\ 28,\ -1520,\ -36592,\ 2653248,\ -260489792$, with valuations $2,2,4,4,6,6$. With $t=2$: $\rho=1+8x+4x^2$ gives $\nu_2(H_n(f))=2n+[\,n\text{ odd}\,]$;
$H_1,\dots,H_4=8,\ 368,\ -174720,\ -59385600$, with valuations $3,4,7,8$.
\end{Example}

\begin{Example}
$\rho=1+4x+2x^3$: $t=1$, $m=3$, $\sigma=2x+x^3$. By Theorem~\ref{C:th:C3}, $\nu_2(H_n(f))=n+[\,3\nmid n\,]$. Indeed
$H_1,\dots,H_6=4,\ 56,\ -3976,\ -210976,\ 18271680,\ -4588730304$, with valuations $2,3,3,5,6,6$. For $\rho=1+8x+2x^3$ the condition~\eqref{C:eq:C3cond} fails
($\sigma_1=4$), and $\nu_2(H_1(f))=\nu_2(8)=3=1+2$.
\end{Example}

\section{Method C4: \texorpdfstring{$\rho\equiv1+x$ modulo $2$}{rho = 1+x mod 2}, one graft}\label{C:sec:C4}

The letters $\mu,\psi,w,u,\lambda,\kappa,a_j,p_j,q_j,s_j,D_j$ have in this section the meaning given here.

\subsection{The theorems}\label{C:C4:sec:results}
Let
\begin{equation}\label{C:C4:eq:rho}
\rho=1+x+2\kappa,\quad\kappa=\sum_{i\ge1}\kappa_ix^i\in x\Z[x],\qquad G=\prod_{k\ge0}\rho(x^{2^k}),\qquad f=\frac{G-1}x,\qquad H_n=H_n(f).
\end{equation}
Put
\begin{equation}\label{C:C4:eq:mu}
\mu=\frac{\kappa}{1+x}\in x\Z[[x]],\qquad\text{so that}\qquad\rho=(1+x)(1+2\mu),
\end{equation}
and let $\psi=\sum_{k\ge0}\bar\mu(x^{2^k})\in x\F_2[[x]]$, the unique solution without constant term of $\psi+\psi^2=\bar\mu$. The notation $K,\cL,\hat v,\Res$ is that
of Section~\ref{C:sec:cf}. We write
$$
w=z^2+z .
$$
We suppose throughout that $\psi$ is not a rational function. This holds if and only if $\bar\kappa\ne(1+x)(v+v^2)$ for every $v\in xK[x]$: if $\psi=A/B$ with
coprime $A,B\in K[x]$, then $(1+x)A(A+B)=\bar\kappa B^2$, so $B^2$ divides $1+x$ and $B$ is constant; the converse is clear, with $\psi=v$. (The same holds in
Section~\ref{C:sec:C7}, with $2^t\kappa$ in place of $2\kappa$.) Let
\begin{equation}\label{C:C4:eq:omega}
w\hat\psi=[a_0;a_1,a_2,\dots],\qquad a_0=\lfloor w\hat\psi\rfloor=\bar\kappa_1z+\bar\kappa_1+\bar\kappa_2,\qquad u=w\hat\psi-a_0=[0;a_1,a_2,\dots],
\end{equation}
be the continued fraction over $K[z]$, let $p_j/q_j$ be the convergents of $u$, $s_j=\deg q_j=\deg a_1+\cdots+\deg a_j$, and $P_j=p_j+a_0q_j$. So $P_j/q_j$ are the convergents of $w\hat\psi$, and
$P_{-1}=1$, $P_0=a_0$, $P_j=a_jP_{j-1}+P_{j-2}$. The \emph{gaps} are the integers $m$ with $s_j<m<s_{j+1}$ for some $j\ge0$. The values $P_j(0),P_j(1)\in\F_2$ are read as the
integers $0,1$, and $Q_j\in\Z[z]$ is the lift of $q_j$ with coefficients in $\{0,1\}$. For $F\in\Z[[x]]$ let
\begin{equation}\label{C:C4:eq:delta}
\delta(F)=\frac{F(x^2)-F(x)^2}2\bmod2\ \in K[[x]] .
\end{equation}

\begin{MTheorem}\label{C:C4:th:main}
Let $\rho$ be as in \eqref{C:C4:eq:rho}, and suppose that $\psi$ is not rational.
\begin{enumerate}
\item[(i)] $\nu_2(H_n)=n-1$ if $n-1$ is one of the $s_j$, and $\nu_2(H_n)\ge n$ if $n-1$ is a gap. The sequence $(a_j)$ is ultimately periodic, so the set of the $n$ with
$\nu_2(H_n)=n-1$ is ultimately periodic; for these $n$, $H_n\ne0$.
\item[(ii)] Let $\lambda\in xK[[x]]$ be the solution of $\lambda+\lambda^2=\delta(\mu)$. Let $j\ge0$ with $d=\deg a_{j+1}\ge2$. Then there is $D_j\in\{0,1\}$ with
\begin{equation}\label{C:C4:eq:D}
2D_j\equiv\Res\Bigl(Q_j^2\,\frac{z^2(z-1)}{z+1}\,\hat\kappa\Bigr)+3P_j(1)-P_j(0)+2\Res\bigl(q_j^2\,w\,\hat\lambda\bigr)\pmod4 .
\end{equation}
For $n-1=s_j+1$ and $n-1=s_j+d-1$: $\nu_2(H_n)=n$ if $D_j=1$, and $\nu_2(H_n)\ge n+1$ if $D_j=0$. For $s_j+2\le n-1\le s_j+d-2$: $\nu_2(H_n)\ge n+1$.
\item[(iii)] The law
\begin{equation}\label{C:C4:eq:law}
\nu_2(H_n)=n-1+[\,n-1\text{ is a gap}\,]\qquad(n\ge1)
\end{equation}
holds if and only if $\deg a_j\le3$ for every $j\ge1$ and $D_j=1$ for every $j\ge0$ with $\deg a_{j+1}\ge2$. When it holds, $H_n\ne0$ for every $n\ge1$.
\end{enumerate}
\end{MTheorem}

The last term of \eqref{C:C4:eq:D} involves the series $\lambda$, which in general lies in another quadratic extension of $K(x)$ than $\psi$. There are two situations where this
term can be computed: when $\lambda\in K(x)+K\psi$ (Theorem~\ref{C:C4:th:a}), and when the $q_j$ are polynomials in $w$ (Theorem~\ref{C:C4:th:b}).

\begin{MTheoremSub}\label{C:C4:th:a}
Suppose that $\rho\equiv(1+x)(1+2\sigma)\pmod8$ with $\sigma=\sum_{i=1}^N\sigma_ix^i\in x\Z[x]$, that $\bar\sigma$ is not of the form $g+g^2$ $(g\in xK[x])$, and that
\begin{equation}\label{C:C4:eq:split}
\sum_{i}\binom{\sigma_i}2x^{2i}+\sum_{i<l}\sigma_i\sigma_l\,x^{i+l}\equiv v+v^2+c\,\bar\sigma\pmod2\qquad\text{for some }c\in\{0,1\},\ v=\sum_{i=1}^{N}v_ix^i\in xK[x].
\end{equation}
Then $\psi$ is not rational, $\psi+\psi^2=\bar\sigma$, and for every $j\ge0$ with $\deg a_{j+1}\ge2$
\begin{equation}\label{C:C4:eq:Da}
2D_j\equiv\sum_{i\ge2}\sigma_i\bigl([z^{i-3}]Q_j^2-[z^{i-2}]Q_j^2\bigr)+3P_j(1)-P_j(0)+2\sum_{i\ge2}v_i\,q_{j,\lfloor i/2\rfloor-1}\pmod4,
\end{equation}
where $q_{j,m}=[z^m]q_j$ and $[z^{-1}]Q_j^2=0$. The right side depends only on $\sigma$ modulo~$4$, on $q_j$ modulo $z^N$ and on $P_j(0),P_j(1)$. Hence, for a given $\rho$, whether the law
\eqref{C:C4:eq:law} holds is decided by a finite computation.
\end{MTheoremSub}

\begin{Corollary}\label{C:C4:cor:sixteen}
Suppose that $\rho$ is congruent modulo $8$ to one of the following $16$ polynomials.
\begin{center}\footnotesize\renewcommand{\arraystretch}{1.15}\setlength{\tabcolsep}{3pt}
\begin{tabular}{c|l|l}
$\bar\sigma$ & $\rho$ modulo $8$ & law, every $n\ge1$\\ \hline
$x$ & $1+3x+2x^2$,\quad $1+3x+6x^2+4x^3$, & $\nu_2(H_n)=n-1+[\,n\equiv0\ (3)\,]$\\
      & $1+7x+6x^2$,\quad $1+7x+2x^2+4x^3$ & \\
$x^2$ & $1+x+2x^2+2x^3$,\quad $1+x+6x^2+6x^3$, & $\nu_2(H_n)=n-1+[\,n\equiv0\ (3)\,]$\\
      & $1+5x+6x^2+2x^3$,\quad $1+5x+2x^2+6x^3$ & \\
$x^3$ & $1+x+2x^3+2x^4$,\quad $1+x+6x^3+6x^4$, & $\nu_2(H_n)=n-1+[\,n\equiv0,4,5\ (9)\,]$\\
      & $1+5x+6x^3+2x^4$,\quad $1+5x+2x^3+6x^4$ & \\
$x+x^3$ & $1+3x+2x^2+6x^3+6x^4$,\quad $1+3x+6x^2+6x^3+2x^4$, & $\nu_2(H_n)=n-1+[\,n\equiv0,2,3\ (5)\,]$\\
      & $1+7x+6x^2+2x^3+2x^4$,\quad $1+7x+2x^2+2x^3+6x^4$ &
\end{tabular}
\end{center}
Then the law in the table holds, and $H_n\ne0$ for every $n\ge1$.
\end{Corollary}

\begin{MTheoremSub}\label{C:C4:th:b}
Suppose that $\kappa=\kappa^{(0)}+2\tau$ with $\kappa^{(0)}\in\{x^2,\ x+x^2+x^3\}$ and $\tau=\sum_{i\ge1}\tau_ix^i\in x\Z[x]$. Define $S_k\in K[y]$ $(k\ge-1)$ by
$S_{-1}=1$, $S_0=0$, $S_{k+1}=y(S_k+S_{k-1})$, and
\begin{equation}\label{C:C4:eq:R}
R=y+y^3+\sum_{i\ge1}\bar\tau_i\,y\,S_{i-2}(y)=\sum_mR_my^m\in yK[y] .
\end{equation}
Then $\nu_2(H_n)=n-1$ for $n$ odd, $\nu_2(H_n)\ge n$ for $n$ even, and
$$
\nu_2(H_n)=n-1+[\,n\text{ even}\,]\ \text{ for every }n\ge1\iff R=g+g^2\text{ for some odd }g\in yK[y]
$$
(odd: with only odd powers of~$y$), that is, if and only if $R_{2m}=R_m$ for $m$ odd and $R_{4m}=0$ for $m\ge1$. Under this condition $H_n\ne0$ for every $n\ge1$.
\end{MTheoremSub}

\begin{Corollary}\label{C:C4:cor:eight}
In Theorem~\ref{C:C4:th:b} let $\deg\rho\le6$. The law $\nu_2(H_n)=n-1+[\,n\text{ even}\,]$ $(n\ge1)$ holds if and only if $\tau_4$ and $\tau_1+\tau_3$ are odd and $\tau_5$, $\tau_6$ are even;
that is, if and only if $\rho$ is congruent modulo $8$ to one of the four polynomials
$$
1+x+2x^2+4x^3+4x^4,\quad 1+5x+2x^2+4x^4,\quad 1+3x+2x^2+6x^3+4x^4,\quad 1+7x+2x^2+2x^3+4x^4,
$$
or to one of them plus $4x^2$.
\end{Corollary}

\noindent\emph{Reach.} The search kept $1499$ polynomials with $\rho\equiv1+x\pmod2$; $1359$ of them have an observed law of slope $1$ and excess~$1$. Corollary~\ref{C:C4:cor:sixteen}
proves $1035$ of them ($225$ with $\bar\sigma=x$, and $270$ for each of the three other $\bar\sigma$) and Corollary~\ref{C:C4:cor:eight} the other $324$. These proofs use no computer.
The other $140$ polynomials are not proved (Section~\ref{C:sec:open}).

\subsection{The graft}

Let $\Z_2$ be the ring of $2$-adic integers. Lemmas~\ref{C:lem:mod4}, \ref{C:lem:hank2} and~\ref{C:lem:gap} on Hankel determinants modulo $2$ and $4$ are stated for series over~$\Z$; they hold over $\Z_2$, since these determinants
modulo~$4$ depend only on the series modulo~$4$.

\begin{Lemma}\label{C:C4:lem:gamma}
$G=\dfrac{1+2\gamma}{1-x}$, where $\gamma\in x\Z[[x]]$ satisfies
\begin{equation}\label{C:C4:eq:gamma}
\gamma=\mu+\gamma(x^2)+2\mu\,\gamma(x^2),\qquad\text{and}\qquad\bar\gamma=\psi .
\end{equation}
\end{Lemma}

\begin{proof}
Let $B=(1-x)G$. By \eqref{C:C4:eq:mu}, $B(x)=(1-x)(1+x)(1+2\mu)G(x^2)=(1+2\mu)B(x^2)$, so $B=\prod_k(1+2\mu(x^{2^k}))=1+2\gamma$ with $\gamma\in x\Z[[x]]$. Inserting this in the
functional equation gives \eqref{C:C4:eq:gamma}, and modulo $2$ it reads $\bar\gamma=\bar\mu+\bar\gamma^2$.
\end{proof}

\begin{Proposition}\label{C:C4:prop:graft}
Let $c_1=1+2\kappa_1$, the coefficient of $x$ in $\rho$. There is $\Phi\in\Z_2[[x]]$ such that
\begin{equation}\label{C:C4:eq:HPhi}
H_n(f)=c_1^n\,2^{n-1}H_{n-1}(\Phi)\qquad(n\ge1),
\end{equation}
and there is a polynomial $A\in\Z_2[z]$ of degree at most $1$ with
\begin{equation}\label{C:C4:eq:Phi}
\widehat{x\Phi}\equiv A+c_1E\pmod4,\qquad E=(z^2-z)\hat\gamma-2z^2(z-1)\hat\gamma^2 .
\end{equation}
\end{Proposition}

\begin{proof}
As $f(0)=c_1$ is a unit of $\Z_2$, we can write $f=c_1/(1+bx-x^2F_1)$ with $b\in\Z_2$ and $F_1\in\Z_2[[x]]$. By Lemma~\ref{C:C4:lem:gamma}, $\bar G=1/(1+x)$, so $\bar f=1/(1+x)$ and
$1+\bar bx+x^2\bar F_1=1+x$; thus $F_1=2\Phi$ with $\Phi\in\Z_2[[x]]$. By Lemma~\ref{C:lem:graft}, $H_n(f)=c_1^nH_{n-1}(F_1)=c_1^n2^{n-1}H_{n-1}(\Phi)$.

Next, $1+bx-x^2F_1=c_1x/(G-1)$ and, by Lemma~\ref{C:C4:lem:gamma}, $G-1=(x+2\gamma)/(1-x)$. Multiply by $x^{-1}$ and put $x=1/z$:
$$
z+b-2\,\widehat{x\Phi}=\frac{c_1}{\hat G-1}=c_1\,\frac{z-1}{1+2z\hat\gamma}=c_1(z-1)-2c_1(z-1)\bigl(z\hat\gamma-2z^2\hat\gamma^2+4z^3\hat\gamma^3-\cdots\bigr).
$$
The last series converges $2$-adically, since $z\hat\gamma\in\Z[[z^{-1}]]$. So $2\widehat{x\Phi}=\bigl(z+b-c_1(z-1)\bigr)+2c_1E'$ with $E'\equiv E\pmod4$. The polynomial in parentheses
is then divisible by~$2$; let $A$ be its half.
\end{proof}

\subsection{Proof of Theorem~\ref{C:C4:th:main}}\label{C:C4:sec:proof}

\subsubsection{Part (i)}
Modulo $2$, $E\equiv w\hat\psi$, so \eqref{C:C4:eq:Phi} gives $\widehat{x\bar\Phi}=w\hat\psi+\bar A$. As $|\widehat{x\bar\Phi}|\le1/2$, $\bar A=a_0$ and
\begin{equation}\label{C:C4:eq:u}
\widehat{x\bar\Phi}=u .
\end{equation}
(The value of $a_0$ in \eqref{C:C4:eq:omega}: $w\hat\psi=\psi_1z+(\psi_1+\psi_2)+\cdots$, with $\psi_1=\bar\mu_1=\bar\kappa_1$ and $\psi_2=\bar\mu_2+\bar\mu_1=\bar\kappa_2$; so
$\psi_1+\psi_2=\bar\kappa_1+\bar\kappa_2$.) Since $\psi$ is not rational, $u\notin K(z)$. By Lemma~\ref{C:lem:hank2}, $H_m(\Phi)$ is odd if and only if $m$ is one of the $s_j$. With
\eqref{C:C4:eq:HPhi} for $m=n-1$, this is the first sentence of~(i).

For the periodicity, $\psi^2+\psi=\bar\mu$ gives $(w\hat\psi)^2+w(w\hat\psi)=w^2\hat{\bar\mu}$, so
\begin{equation}\label{C:C4:eq:uquad}
u^2+wu=w^2\hat{\bar\mu}+a_0^2+wa_0 .
\end{equation}
Put $z=1/x$, $u=x\bar\Phi$, $w=(1+x)/x^2$ and multiply by~$x$: $x^3\bar\Phi^2+(1+x)\bar\Phi+C=0$, where $C=x\bigl(w^2\bar\mu+a_0^2+wa_0\bigr)$. As $w^2\bar\mu=(1+x)\bar\kappa/x^4$, $C$ is a
Laurent polynomial in $x$; it is also a power series, hence a polynomial. By Lemma~\ref{C:lem:p94per}, the H-fraction of $\bar\Phi$ is ultimately periodic, and so is $(a_j)$, as in the proof of
Lemma~\ref{C:lem:per} (which translates the H-fraction of $\bar\Phi$ into the continued fraction of~$\widehat{x\bar\Phi}$).

\subsubsection{The value at the first gap}
Let $j\ge0$ with $d=\deg a_{j+1}\ge2$. Write $q=q_j$, $Q=Q_j$, $s=s_j$, $e=qu-p_j$; then
\begin{equation}\label{C:C4:eq:e}
q\,w\hat\psi=P_j+e,\qquad|e|=2^{-s-d}\le2^{-s-2} .
\end{equation}
By Lemma~\ref{C:lem:gap} applied to $\Phi$, and by \eqref{C:C4:eq:Phi} (the polynomial $Q^2A$ has no residue),
\begin{equation}\label{C:C4:eq:Lambda}
H_{s+1}(\Phi)\equiv\Res\bigl(Q^2\,\widehat{x\Phi}\bigr)\equiv c_1\Lambda\pmod4,\qquad\Lambda:=\Res(Q^2E),
\end{equation}
and $\Lambda$ is even; so $H_{s+1}(\Phi)\equiv\Lambda\pmod4$, as $c_1$ is odd. We compute $\Lambda$ modulo~$4$.

\begin{Lemma}\label{C:C4:lem:lambda}
Let $\tilde\psi\in x\Z[[x]]$ be the solution of $\tilde\psi-\tilde\psi^2=\mu$. Then $\gamma=\tilde\psi+2\lambda_0$ with $\lambda_0\in x\Z[[x]]$, and $\lambda=\bar\lambda_0$ satisfies
$\lambda+\lambda^2=\delta(\mu)$.
\end{Lemma}

\begin{proof}
The reduction of $\tilde\psi$ is $\psi=\bar\gamma$, so $\lambda_0$ exists. For $A,B\in\Z[[x]]$, \eqref{C:C4:eq:delta} gives $\delta(A)=\delta(A')$ if $A\equiv A'\pmod4$ and, modulo~$2$,
\begin{equation}\label{C:C4:eq:rules}
\delta(A+B)=\delta(A)+\delta(B)+AB,\qquad\delta(AB)=A^2\delta(B)+B^2\delta(A),\qquad\delta(2A)=A^2,\qquad\delta(-1)=1 .
\end{equation}
So $\delta(\tilde\psi^2)=0$, $\delta(-\tilde\psi^2)=\psi^4$ and $\delta(\mu)=\delta(\tilde\psi)+\psi^4+\psi^3=\delta(\tilde\psi)+\psi^2\bar\mu$. Now insert $\gamma=\tilde\psi+2\lambda_0$ in
\eqref{C:C4:eq:gamma}, using $\tilde\psi(x^2)\equiv\tilde\psi^2+2\delta(\tilde\psi)$ and $\gamma(x^2)\equiv\psi^2\pmod2$:
$$
\tilde\psi+2\lambda\equiv\mu+\tilde\psi^2+2\delta(\tilde\psi)+2\lambda^2+2\bar\mu\psi^2\pmod4 .
$$
As $\mu+\tilde\psi^2=\tilde\psi$, this is $\lambda+\lambda^2=\delta(\tilde\psi)+\bar\mu\psi^2=\delta(\mu)$.
\end{proof}

Put $Y=(z^2-z)\hat{\tilde\psi}$. By Lemma~\ref{C:C4:lem:lambda} and \eqref{C:C4:eq:Phi}, $E\equiv Y+2w\hat\lambda+2z^2(z+1)\hat\psi^2\pmod4$, so
\begin{equation}\label{C:C4:eq:three}
\Lambda\equiv\Res(Q^2Y)+2\Res(q^2w\hat\lambda)+2\Res\bigl(q^2z^2(z+1)\hat\psi^2\bigr)\pmod4 .
\end{equation}

\emph{The third term.} As $z^2(z+1)=w^2/(z+1)$, \eqref{C:C4:eq:e} gives $q^2z^2(z+1)\hat\psi^2=(P_j^2+e^2)/(z+1)$. For $F\in K[z]$, $\Res(F/(z+1))=F(1)$, and $|e^2/(z+1)|<1/4$. So the
third term is $2P_j(1)$.

\emph{The first term.} Let $P\in\Z[z]$ be the lift of $P_j$ with coefficients in $\{0,1\}$, and $\varepsilon=QY-P$, a series whose reduction is $e$, by~\eqref{C:C4:eq:e}. Then
$\Res(Q^2Y)=\Res(QP)+\Res(Q\varepsilon)=\Res(Q\varepsilon)$. Since $Y(z^2-z-Y)=(z^2-z)^2(\hat{\tilde\psi}-\hat{\tilde\psi}^2)=(z^2-z)^2\hat\mu$,
$$
\varepsilon\bigl(Q(z^2-z)-2P-\varepsilon\bigr)=(QY-P)\bigl(Q(z^2-z)-QY-P\bigr)=P^2-(z^2-z)PQ+(z^2-z)^2Q^2\hat\mu .
$$
The leading coefficient of $z^2-z$ is $1$, so we can divide by it in $\Z((z^{-1}))$:
$$
Q\varepsilon=\frac{P^2}{z^2-z}-PQ+(z^2-z)Q^2\hat\mu+\frac{2P\varepsilon+\varepsilon^2}{z^2-z} .
$$
The last fraction has residue $0$ modulo~$4$. Indeed $\deg P\le s+1$, so $|P_je|\le2^{-1}$ and $2P\varepsilon/(z^2-z)$, which modulo~$4$ depends only on $P_je$, has only powers $z^{-m}$, $m\ge3$.
Also $\varepsilon=e_0+2\theta$, where $e_0$ is a lift of $e$ with only powers $z^{-m}$, $m\ge s+2$, so that $\varepsilon^2\equiv e_0^2\pmod4$ has only powers $z^{-m}$, $m\ge2s+4$. The polynomial $PQ$ has
residue~$0$. Finally $\frac1{z^2-z}=\frac1{z-1}-\frac1z$ and $\Res\frac{F}{z-a}=F(a)$ for $F\in\Z[z]$, $a\in\Z$; so the first fraction has residue
$P(1)^2-P(0)^2\equiv P_j(1)-P_j(0)\pmod4$, since the square of an odd integer is $1$ and the square of an even one is $0$ modulo~$4$. As $\hat\mu=z\hat\kappa/(z+1)$, altogether
$$
\Res(Q^2Y)\equiv\Res\Bigl(Q^2\,\frac{z^2(z-1)}{z+1}\,\hat\kappa\Bigr)+P_j(1)-P_j(0)\pmod4 .
$$
With \eqref{C:C4:eq:three}, $\Lambda$ is congruent to the right side of \eqref{C:C4:eq:D}; it is even, so $D_j$ exists and
\begin{equation}\label{C:C4:eq:Hgap}
H_{s_j+1}(\Phi)\equiv2D_j\pmod4 .
\end{equation}

\subsubsection{End of the proof}
(ii) The indices and exponents of the H-fraction of $\bar\Phi$ are the $s_j$ and $k_j=\deg a_{j+1}-1$. By Lemma~\ref{C:lem:mod4}, $H_{s_j+d-1}(\Phi)\equiv H_{s_j+1}(\Phi)\equiv2D_j\pmod4$ and
$H_m(\Phi)\equiv0\pmod4$ for $s_j+2\le m\le s_j+d-2$. Use $\nu_2(H_n)=n-1+\nu_2(H_{n-1}(\Phi))$, from \eqref{C:C4:eq:HPhi}.

(iii) By (i) and (ii) the law holds if and only if there is no $m$ with $s_j+2\le m\le s_j+\deg a_{j+1}-2$, that is $\deg a_{j+1}\le3$ for all~$j$, and $D_j=1$ whenever $\deg a_{j+1}\ge2$.
Then every $\nu_2(H_n)$ is finite. \qed

\subsection{Proof of Theorem~\ref{C:C4:th:a} and of Corollary~\ref{C:C4:cor:sixteen}}

\subsubsection{The theorem}
From $(1+x)(1+2\mu)=\rho\equiv(1+x)(1+2\sigma)\pmod8$ we get $\mu\equiv\sigma\pmod4$. So $\bar\mu=\bar\sigma$ and $\psi+\psi^2=\bar\sigma$; by Lemma~\ref{C:lem:gamma}, $\psi$ is not rational. Moreover
$\delta(\mu)=\delta(\sigma)$, and
$$
\frac{\sigma(x^2)-\sigma^2}2=-\sum_i\binom{\sigma_i}2x^{2i}-\sum_{i<l}\sigma_i\sigma_lx^{i+l},
$$
so $\delta(\sigma)$ is the left side of~\eqref{C:C4:eq:split}. Hence $\lambda':=v+c\psi$ satisfies $\lambda'+\lambda'^2=v+v^2+c\bar\sigma=\delta(\mu)$, and $\lambda=v+c\psi$ by uniqueness. By~\eqref{C:C4:eq:e},
$\Res(q_j^2w\hat\psi)=\Res(q_jP_j)+\Res(q_je)=0$, since $|q_je|\le1/4$. Therefore
$$
\Res(q_j^2w\hat\lambda)=\Res(q_j^2w\hat v)=\sum_{i\ge1}v_i\,[z^{i-1}]\bigl((z^2+z)q_j(z^2)\bigr)=\sum_{i\ge2}v_i\,q_{j,\lfloor i/2\rfloor-1},
$$
because exactly one of $i-2$, $i-3$ is even, and its half is $\lfloor i/2\rfloor-1$ (for $i=1$ the coefficient is $0$). In the same way, as
$\frac{z^2(z-1)}{z+1}\hat\kappa=(z^2-z)\hat\mu\equiv(z^2-z)\hat\sigma\pmod4$,
$$
\Res\bigl(Q_j^2(z^2-z)\hat\sigma\bigr)=\sum_{i\ge1}\sigma_i\bigl([z^{i-3}]Q_j^2-[z^{i-2}]Q_j^2\bigr),
$$
where the term $i=1$ is~$0$. This proves~\eqref{C:C4:eq:Da}.

Since $(a_j)$ is ultimately periodic and $q_{j+1}=a_{j+1}q_j+q_{j-1}$, $P_{j+1}=a_{j+1}P_j+P_{j-1}$, the state formed by the position of $j$ in the period of $(a_j)$ and by the residues of
$q_j,q_{j-1}$ modulo $z^N$ and the values of $P_j,P_{j-1}$ at $0$ and~$1$ determines the next state and takes finitely many values. So it is ultimately periodic, and $(\deg a_{j+1},D_j)$ is a
function of it: with Theorem~\ref{C:C4:th:main}(iii), the law is decided by finitely many~$j$. \qed

\subsubsection{The corollary}
Here $\sigma=\sigma_1x+\sigma_2x^2+\sigma_3x^3$, $[z^0]Q_j^2=q_{j,0}$ and $[z^1]Q_j^2=2q_{j,0}q_{j,1}$ (with $q_{j,i}\in\{0,1\}$), and \eqref{C:C4:eq:Da} is
\begin{equation}\label{C:C4:eq:D3}
2D_j\equiv\bigl(\sigma_3-\sigma_2+2v_2+2v_3+2\sigma_3\,q_{j,1}\bigr)q_{j,0}+3P_j(1)-P_j(0)\pmod4 .
\end{equation}
The $16$ polynomials are the $(1+x)(1+2\sigma)$ modulo $8$ for the $\sigma$ of the following table, where $\delta=\delta(\sigma)$ is the left side of~\eqref{C:C4:eq:split}; the
identity $\delta=v+v^2+c\bar\sigma$ is checked directly.
\begin{center}\footnotesize\renewcommand{\arraystretch}{1.12}
\begin{tabular}{c|c|l|c|l||c|c|l|c|l}
$\bar\sigma$ & $\sigma$ mod $4$ & $\delta$ & $c$ & $v$ & $\bar\sigma$ & $\sigma$ mod $4$ & $\delta$ & $c$ & $v$\\ \hline
$x$ & $x$ & $0$ & $0$ & $0$ & $x^3$ & $x^3$ & $0$ & $0$ & $0$\\
$x$ & $x+2x^2$ & $x^4$ & $1$ & $x+x^2$ & $x^3$ & $3x^3$ & $x^6$ & $1$ & $x^3$\\
$x$ & $3x$ & $x^2$ & $1$ & $x$ & $x^3$ & $2x+2x^2+x^3$ & $x^2+x^4$ & $0$ & $x^2$\\
$x$ & $3x+2x^2$ & $x^2+x^4$ & $0$ & $x^2$ & $x^3$ & $2x+2x^2+3x^3$ & $x^2+x^4+x^6$ & $1$ & $x^2+x^3$\\ \hline
$x^2$ & $x^2$ & $0$ & $0$ & $0$ & $x+x^3$ & $x+3x^3$ & $x^4+x^6$ & $1$ & $x+x^2+x^3$\\
$x^2$ & $3x^2$ & $x^4$ & $1$ & $x^2$ & $x+x^3$ & $x+2x^2+x^3$ & $0$ & $0$ & $0$\\
$x^2$ & $2x+x^2$ & $x^2$ & $1$ & $0$ & $x+x^3$ & $3x+x^3$ & $x^2+x^4$ & $0$ & $x^2$\\
$x^2$ & $2x+3x^2$ & $x^2+x^4$ & $0$ & $x^2$ & $x+x^3$ & $3x+2x^2+3x^3$ & $x^2+x^6$ & $1$ & $x+x^3$
\end{tabular}
\end{center}

\emph{The continued fractions.} By \eqref{C:C4:eq:uquad}, $u$ is the root of absolute value less than $1$ of $X^2+wX=\theta$ (the other root is $u+w$), with
$\theta=w^2\hat{\bar\sigma}+a_0^2+wa_0$ and $a_0=\bar\sigma_1z+\bar\sigma_2$. This gives $\theta$ in the next table, and we claim the continued fractions shown there, where $B=z^3+z^2$.
\begin{center}\footnotesize\renewcommand{\arraystretch}{1.15}\setlength{\tabcolsep}{2.5pt}
\begin{tabular}{c|c|c|l|c|l}
$\bar\sigma$ & $a_0$ & $\theta$ & $u$ & gaps & $\bigl(q_{j,0},q_{j,1};P_j(0),P_j(1)\bigr)$ for $\deg a_{j+1}\ge2$\\ \hline
$x$ & $z$ & $z$ & $[0;\overline{z+1,w}\,]$ & $2\ (3)$ & $(1,1;1,1),(0,1;1,1),(1,1;1,1),(0,0;1,1)$; $j=1,3,5,7$\\
$x^2$ & $1$ & $z$ & $[0;\overline{z+1,w}\,]$ & $2\ (3)$ & $(1,1;0,1),(0,1;1,1),(1,1;0,1),(0,0;1,1)$; $j=1,3,5,7$\\
$x^3$ & $0$ & $(z+1)^2/z$ & $[0;\overline{z+1,z,B,z,z+1,w}\,]$ & $3,4,8\ (9)$ & $(1,1;0,1),(0,0;1,1)$; $j=2,5$\\
$x+x^3$ & $z$ & $1/z$ & $[0;\overline{B,w}\,]$ & $1,2,4\ (5)$ & $(1,0;0,1),(0,0;1,1)$; $j=0,1$
\end{tabular}
\end{center}
Indeed $\xi=[0;\overline{A,w}\,]$ satisfies $\xi=1/(A+1/(w+\xi))$, that is $\xi^2+w\xi=w/A$, which is $z$ for $A=z+1$ and $1/z$ for $A=B=z^2(z+1)$. For $\bar\sigma=x^3$ the word
$z+1,z,B,z,z+1$ is a palindrome, and
$$
\begin{pmatrix}z+1&1\\1&0\end{pmatrix}\!\begin{pmatrix}z&1\\1&0\end{pmatrix}\!\begin{pmatrix}B&1\\1&0\end{pmatrix}\!\begin{pmatrix}z&1\\1&0\end{pmatrix}\!
\begin{pmatrix}z+1&1\\1&0\end{pmatrix}=\begin{pmatrix}\alpha&\beta\\\beta&\chi\end{pmatrix},\qquad
\begin{aligned}\alpha&=z^2(z+1)(z^2+z+1)^2,\\ \beta&=z^6+z^3+1,\quad\chi=z^5+z^4.\end{aligned}
$$
So $\xi=[0;\overline{z+1,z,B,z,z+1,w}\,]$ satisfies $\xi=(\beta(w+\xi)+\chi)/(\alpha(w+\xi)+\beta)$, that is $\xi^2+w\xi=(\beta w+\chi)/\alpha=(z+1)^2/z$. In each case $|\xi|<1$, so $\xi=u$.

The gaps follow from the degrees $1,2$; $1,1,3,1,1,2$; $3,2$. All the $a_j$ $(j\ge1)$ have degree at most~$3$.

\emph{The states.} The last column of the table is computed with the recurrences, starting from $q_{-1}=0$, $q_0=1$, $P_{-1}=1$, $P_0=a_0$.
\begin{itemize}
\item $\bar\sigma\in\{x,x^2\}$. Modulo $z^2$, $q_1,\dots,q_8=1+z,\,1+z,\,z,\,1+z,\,1+z,\,1,\,0,\,1$, and $(q_7,q_8)\equiv(q_{-1},q_0)$: period~$8$. At $z=1$ all $a_j$ $(j\ge1)$ vanish, so
$P_j(1)=P_{j-2}(1)=1$ for all~$j$. At $z=0$, $a_j=1,0,1,0,\dots$: for $\bar\sigma=x$, $P_j(0)=1$ for $j$ odd and $0$ for $j$ even; for $\bar\sigma=x^2$, $P_j(0)=1$ for $j$ even and
$P_1(0),P_3(0),\dots=0,1,0,1,\dots$ The gaps are after the odd~$j$.
\item $\bar\sigma=x^3$. Modulo $z^2$, $q_1,\dots,q_6=1+z,\,1+z,\,1+z,\,1,\,0,\,1$; $P_1(0),\dots,P_6(0)=1,0,1,0,1,0$ and $P_1(1),\dots,P_6(1)=1,1,1,0,1,0$: all have period~$6$. The gaps are
after $j\equiv2,5\pmod6$.
\item $\bar\sigma=x+x^3$. Modulo $z^2$, $q_1,q_2=0,1$; $P_1(0),P_2(0)=1,0$; $P_j(1)=1$ for all~$j$: period~$2$. There are gaps after every~$j$.
\end{itemize}

\emph{The values $D_j$.} Whenever $q_{j,0}=0$ in the table, $P_j(0)=P_j(1)=1$, and \eqref{C:C4:eq:D3} gives $2D_j\equiv3-1=2$. For the states with $q_{j,0}=1$, \eqref{C:C4:eq:D3} gives
$2D_j\equiv2\pmod4$ if and only if
\begin{align*}
\bar\sigma=x:&\quad\sigma_2+\sigma_3\equiv2(v_2+v_3)\pmod4;\\
\bar\sigma\in\{x^2,x^3\}:&\quad\sigma_2+\sigma_3\equiv1+2(v_2+v_3)\pmod4;\\
\bar\sigma=x+x^3:&\quad\sigma_2-\sigma_3\equiv1+2(v_2+v_3)\pmod4 .
\end{align*}
Each of the $16$ rows of the first table satisfies its condition. So $D_j=1$ at every gap, and Theorem~\ref{C:C4:th:main}(iii) gives the law; $n-1$ is a gap exactly for the $n$ of
Corollary~\ref{C:C4:cor:sixteen}. \qed

\subsection{Proof of Theorem~\ref{C:C4:th:b} and of Corollary~\ref{C:C4:cor:eight}}\label{C:C4:sec:b}

\subsubsection{The continued fraction}
Here $\bar\kappa=\kappa^{(0)}$ and $w^2\hat{\bar\mu}=z^3(z+1)\hat{\bar\kappa}$. If $\bar\kappa=x^2$, then $a_0=1$ and \eqref{C:C4:eq:uquad} is $u^2+wu=z(z+1)+1+w=1$. If $\bar\kappa=x+x^2+x^3$, then
$a_0=z$ and $u^2+wu=(z+1)(z^2+z+1)+z^2+wz=1$. (These computations assume nothing on $\psi$; if $\psi$ were rational, $u=\alpha/\beta$ in lowest terms would give $\beta\mid\alpha^2$, so
$u\in K[z]$, and $|u|<1$ would give $u=0$, which is not a solution.) Hence, in both cases,
$$
u=\frac1{w+u}=[0;w,w,w,\dots],\qquad s_j=2j,\qquad q_j=F_j(w),\quad p_j=F_{j-1}(w),
$$
where $F_{-1}=0$, $F_0=1$, $F_{j+1}(w)=wF_j(w)+F_{j-1}(w)$. All the $a_j$ $(j\ge1)$ have degree $2$, and the gaps are the odd integers. By Theorem~\ref{C:C4:th:main}(i),(iii),
$\nu_2(H_n)=n-1$ for $n$ odd, $\nu_2(H_n)\ge n$ for $n$ even, and the law holds if and only if $D_j=1$ for every $j\ge0$. Note that $F_j$ is monic of degree $j$, and that $F_j(0)=[\,j\text{ even}\,]$. As $w=0$ at
$z=0$ and at $z=1$, $q_j(0)=q_j(1)=[\,j\text{ even}\,]$.

\subsubsection{The value \texorpdfstring{$D_j$}{Dj}}
\begin{Lemma}\label{C:C4:lem:DT}
In both cases, $D_j=[\,j\text{ odd}\,]+\Res(q_j^2z^2\hat\tau)+\Res(q_j^2w\hat\lambda)$ in $\F_2$.
\end{Lemma}

\begin{proof}
In \eqref{C:C4:eq:D}, the part $2\tau$ of $\kappa$ contributes $2\Res(q_j^2z^2\hat\tau)$, since $(z-1)/(z+1)\equiv1\pmod2$. Recall that $\Res(F/(z-a))=F(a)$. It remains to show that
$$
\Res\Bigl(Q_j^2\frac{z^2(z-1)}{z+1}\hat\kappa^{(0)}\Bigr)+3P_j(1)-P_j(0)\equiv2\,[\,j\text{ odd}\,]\pmod4 .
$$
If $\kappa^{(0)}=x^2$, then $\frac{z-1}{z+1}=1-\frac2{z+1}$, and the residue is $-2Q_j(-1)^2\equiv2q_j(1)=2[\,j\text{ even}\,]$. Also $P_j=p_j+q_j=F_{j-1}(w)+F_j(w)$, so $P_j(0)=P_j(1)=1$. The sum is
$2[\,j\text{ even}\,]+2\equiv2[\,j\text{ odd}\,]$.

If $\kappa^{(0)}=x+x^2+x^3$, the residue is that of $Q_j^2\,\frac{(z-1)(z^2+z+1)}{z(z+1)}$, that is $-Q_j(0)^2+2Q_j(-1)^2\equiv-[\,j\text{ even}\,]+2[\,j\text{ even}\,]=[\,j\text{ even}\,]$ (the residues at $z=0$ and
$z=-1$). Also $P_j=F_{j-1}(w)+zF_j(w)$, so $P_j(0)=[\,j\text{ odd}\,]$ and $P_j(1)=1$. The sum is $[\,j\text{ even}\,]+3-[\,j\text{ odd}\,]$, which is $4$ for $j$ even and $2$ for $j$ odd.
\end{proof}

\subsubsection{The trace}
The substitution $z\mapsto z+1$ is a continuous automorphism of $\cL$, which fixes $w$. For $h\in\cL$ let $\Tr h=h(z)+h(z+1)$. Let $\Res_w$ be the coefficient of $w^{-1}$ in $K((w^{-1}))$.

\begin{Lemma}\label{C:C4:lem:trace}
$\Tr h\in K((w^{-1}))$ for $h\in\cL$, and $\Res(Fh)=\Res_w(F\,\Tr h)$ for $F\in K[w]$.
\end{Lemma}

\begin{proof}
We have $\cL=K((w^{-1}))\oplus z\,K((w^{-1}))$, because the elements $w^k$ and $zw^k$ $(k\in\Z)$ have the degrees $2k$ and $2k+1$. If $h=h_0+zh_1$ with $h_0,h_1\in K((w^{-1}))$, then $\Tr h=h_1$. By linearity
and continuity it suffices that $\Res(w^k)=0$ for every $k$, and $\Res(zw^k)=[\,k=-1\,]$. For $k\ge0$ these are residues of polynomials; for $k\le-1$, $\deg w^k\le-2$; $\deg(zw^k)\le-3$ for $k\le-2$; and
$zw^{-1}=1/(z+1)$ has residue~$1$.
\end{proof}

Let $T=\bar\tau/(1+x)$, so that $\hat T=z\hat\tau/(z+1)$ and $w\hat T=z^2\hat\tau$ over~$K$. By Lemma~\ref{C:C4:lem:DT}, with $\lambda_1=\lambda+T$,
\begin{equation}\label{C:C4:eq:D1}
D_j=[\,j\text{ odd}\,]+\Res(q_j^2w\hat\lambda_1)=[\,j\text{ odd}\,]+\Res_w\bigl(F_j^2\,w\Tr\hat\lambda_1\bigr).
\end{equation}

\begin{Lemma}\label{C:C4:lem:L}
Put $y=1/w$ and $L=\Tr\hat\lambda_1+y^2+y$. Then $L\in yK[[y]]$, $L+L^2=R$ with $R$ as in \eqref{C:C4:eq:R}, and
$$
D_j=1+\Res_w(F_j^2\,w\,L)\qquad(j\ge0).
$$
\end{Lemma}

\begin{proof}
By the rules \eqref{C:C4:eq:rules} and $\delta\bigl(\frac1{1+x}\bigr)=\frac12\bigl(\frac1{1+x^2}-\frac1{(1+x)^2}\bigr)=\frac{x}{(1+x)^4}$ over~$K$,
$$
\delta(\mu)=\frac{\delta(\kappa)}{(1+x)^2}+\frac{x\,\bar\kappa^2}{(1+x)^4},\qquad\delta(\kappa)=\delta(\kappa^{(0)})+\bar\tau^2 .
$$
As $T^2=\bar\tau^2/(1+x)^2$, we get $\lambda_1+\lambda_1^2=\delta(\mu)+T+T^2=T+r$ with $r=\dfrac{\delta(\kappa^{(0)})}{(1+x)^2}+\dfrac{x(\kappa^{(0)})^2}{(1+x)^4}$.

\emph{Case $\kappa^{(0)}=x^2$.} Then $\delta(\kappa^{(0)})=0$, $\hat r=\frac{1}{z(z+1)^4}$, and
$$
\Tr\hat r=\frac{z^3+(z+1)^3}{w^4}=\frac{z^2+z+1}{w^4}=\frac{w+1}{w^4}=y^3+y^4 .
$$

\emph{Case $\kappa^{(0)}=x+x^2+x^3$.} Then $\delta(\kappa^{(0)})=x^3+x^4+x^5$. As $1+x+x^2=(w+1)/z^2$ and $1+x=(z+1)/z$,
$$
\hat r=\frac{w+1}{z^3(z+1)^2}+\frac{(w+1)^2}{z^3(z+1)^4},\qquad
\Tr\hat r=\frac{w+1}{w^3}+\frac{(w+1)^2}{w^4}=y^3+y^4,
$$
since $\frac1{z^3(z+1)^2}+\frac1{(z+1)^3z^2}=\frac1{w^3}$ and $\frac1{z^3(z+1)^4}+\frac1{(z+1)^3z^4}=\frac1{w^4}$.

\emph{The trace of $\hat T$.} $\hat T=\sum_i\bar\tau_i\,z^{1-i}/(z+1)$ and
$$
\Tr\frac{z^{1-i}}{z+1}=\frac{z^{1-i}}{z+1}+\frac{(z+1)^{1-i}}{z}=y\bigl(z^{2-i}+(z+1)^{2-i}\bigr)=y\,S_{i-2},\qquad S_k:=z^{-k}+(z+1)^{-k} .
$$
Here $S_{-1}=1$, $S_0=0$, and $S_{k+1}=y(S_k+S_{k-1})$, because $\frac1z$ and $\frac1{z+1}$ have sum $y$ and product~$y$. So these are the $S_k$ of the theorem, and
$\Tr\hat T=\sum_i\bar\tau_i\,y\,S_{i-2}$.

\emph{Conclusion.} $\Tr$ commutes with squaring, so $\Lambda_1=\Tr\hat\lambda_1$ satisfies $\Lambda_1+\Lambda_1^2=\Tr\hat T+y^3+y^4$, and
$$
L+L^2=\Tr\hat T+y^3+y^4+(y^2+y)+(y^4+y^2)=\Tr\hat T+y+y^3=R .
$$
As $\lambda_1\in xK[[x]]$, $\Tr\hat\lambda_1$ has only negative powers of $z$, so $L\in yK[[y]]$. Finally $\Res_w(F_j^2w(y^2+y))=\Res_w(F_j^2y)+\Res_w(F_j^2)=F_j(0)^2=[\,j\text{ even}\,]$; insert this in
\eqref{C:C4:eq:D1}.
\end{proof}

\subsubsection{End of the proof}
Over $K$, $F_j^2=F_j(w^2)$ is a monic polynomial of degree $j$ in $w^2$, so the $F_j^2$ $(j\ge0)$ form a basis of $K[w^2]$. By Lemma~\ref{C:C4:lem:L}, $D_j=1$ for every $j\ge0$ if and only if
$\Res_w(w^{2m}\,wL)=0$ for every $m\ge0$, that is, if and only if the coefficient of $y^{2m+2}$ in $L$ is $0$ for every $m\ge0$: $L$ has only odd powers of~$y$.

If $L$ has only odd powers, then $L^2$ has only even ones, $L$ is the odd part of the polynomial $R$, and $R=g+g^2$ with $g=L$. Conversely, if $R=g+g^2$ with $g\in yK[y]$ odd, then
$L=g$, because $L+L^2=R$ has only one solution in $yK[[y]]$. In terms of coefficients, with $g=\sum_{m\text{ odd}}R_my^m$, the condition is $R_{2m}=R_m$ for $m$ odd and $R_{4m}=0$ for $m\ge1$. \qed

\subsubsection{The corollary}
The first polynomials are $S_1=y$, $S_2=y^2$, $S_3=y^3+y^2$, $S_4=y^4$. If $\deg\rho\le6$,
$$
R=(1+\bar\tau_1)y+\bar\tau_3y^2+(1+\bar\tau_4+\bar\tau_5)y^3+\bar\tau_5y^4+\bar\tau_6y^5 .
$$
The conditions are $R_4=0$, $R_2=R_1$, $R_3=R_6=0$, $R_5=R_{10}=0$, that is $\bar\tau_5=0$, $\bar\tau_3=1+\bar\tau_1$, $\bar\tau_4=1$, $\bar\tau_6=0$; $\bar\tau_2$ is free. The polynomials $\rho$ are
$1+x+2\kappa^{(0)}+4\tau$ modulo~$8$. \qed

\subsection{Examples}

\begin{Example}
$\rho=1-x-2x^2=(1+x)(1-2x)$: $\sigma=-x\equiv3x$. By Corollary~\ref{C:C4:cor:sixteen}, $\nu_2(H_n)=n-1+[\,3\mid n\,]$. Indeed
$$
H_1,\dots,H_8=-1,\ -10,\ -24,\ 792,\ 9072,\ -191808,\ 1010880,\ 116733312,
$$
with valuations $0,1,3,3,4,6,6,7$.
\end{Example}

\begin{Example}
$\rho=1+x+2x^3+2x^4=(1+x)(1+2x^3)$: $\sigma=x^3$. By Corollary~\ref{C:C4:cor:sixteen}, $\nu_2(H_n)=n-1+[\,n\equiv0,4,5\pmod9\,]$. Indeed
$$
H_1,\dots,H_9=1,\ 2,\ -12,\ 16,\ 32,\ 32,\ -960,\ 5760,\ 41472,
$$
with valuations $0,1,2,4,5,5,6,7,9$.
\end{Example}

\begin{Example}
$\rho=1-3x-2x^2+4x^4\equiv1+5x+2x^2+4x^4+4x^2\pmod8$: $\kappa=-2x-x^2+2x^4$, $\kappa^{(0)}=x^2$, $\tau=-x-x^2+x^4$. By Corollary~\ref{C:C4:cor:eight}, $\nu_2(H_n)=n-1+[\,n\text{ even}\,]$. Indeed
$$
H_1,\dots,H_8=-3,\ -52,\ -1884,\ 74736,\ 3047376,\ -452715328,\ 229574760768,\ 112828692933376,
$$
with valuations $0,2,2,4,4,6,6,8$.
\end{Example}

\begin{Example}
$\rho=1-x-2x^2+2x^3+4x^4\equiv1+7x+2x^2+2x^3+4x^4+4x^2\pmod8$: $\kappa=-x-x^2+x^3+2x^4$, $\kappa^{(0)}=x+x^2+x^3$, $\tau=-x-x^2+x^4$. By Corollary~\ref{C:C4:cor:eight}, the same law holds. Indeed
$$
H_1,\dots,H_8=-1,\ -12,\ -84,\ 1648,\ 1200,\ -50112,\ 19355328,\ 163130112,
$$
with valuations $0,2,2,4,4,6,6,8$.
\end{Example}

\begin{Remark}
The program \texttt{cfcritC4.sage} decides the hypotheses of Theorems~\ref{C:C4:th:a} and~\ref{C:C4:th:b} for a given $\rho$ and evaluates \eqref{C:C4:eq:Da} on all the states (exactly, over $\F_2$ and
modulo~$4$). It is needed only for polynomials outside Corollaries~\ref{C:C4:cor:sixteen} and~\ref{C:C4:cor:eight}.
\end{Remark}

\section{Method C5: \texorpdfstring{$\bar\sigma=x+x^2$}{sigma = x+x2 mod 2}, one graft}\label{C:sec:C5}

In this section $\rho=1+2^t\sigma$ as in Section~\ref{C:sec:C2}, $q\ev$ and $q\od$ are the even and the odd part of a polynomial~$q$, and the letters
$\tau,\theta,\lambda,y,\kappa,a_j,p_j,q_j,s_j,D_j$ have the meaning given here. For a given $\rho$, the criterion of Theorem~\ref{C:C5:th}(iii) is a finite computation
(Proposition~\ref{C:C5:finite}); the closed form of Proposition~\ref{C:C5:closed} needs no computer.

\subsection{The results}
Suppose that
$$
\bar\sigma=x+x^2 .
$$
This case is excluded from Theorem~\ref{C:th:C2}, since $\bar\sigma=v+v^2$ with $v=x$: the series $\psi=\bar\gamma$ is the polynomial~$x$. Put
\begin{equation}\label{C:C5:tau}
\sigma=x-x^2+2\tau,\qquad \tau\in x\Z[x],
\end{equation}
\begin{equation}\label{C:C5:Theta}
\Theta=\tau+[\,t=1\,]\,(x^3-x^4+2x^2\tau)+2\,[\,t=2\,]\,(x^3+x^4)\in x\Z[x],\qquad \theta=\bar\Theta\in xK[x].
\end{equation}
So $\theta=\bar\tau$ if $t\ge2$, and $\theta=\bar\tau+x^3+x^4$ if $t=1$. Let $\lambda=\sum_{k\ge0}\theta(x^{2^k})\in xK[[x]]$; it is the only solution in $xK[[x]]$ of
\begin{equation}\label{C:C5:lambda}
\lambda+\lambda^2=\theta,\qquad\text{and}\qquad\lambda_1=\theta_1,\quad\lambda_2=\theta_1+\theta_2 .
\end{equation}
Let $y=\sum_{i\ge1}\lambda_{i+2}x^i$, that is
\begin{equation}\label{C:C5:y}
\hat y=z^2\hat\lambda+\lambda_1z+\lambda_2 .
\end{equation}

\begin{Lemma}\label{C:C5:quad}
The series $y$ is the only solution in $xK[[x]]$ of
\begin{equation}\label{C:C5:kappa}
y+x^2y^2=\kappa,\qquad\kappa=\lambda_2x^2+\sum_{i\ge3}\theta_i\,x^{i-2}\in xK[x].
\end{equation}
Moreover $\hat y\in K(z)$ if and only if $\theta=v+v^2$ for some $v\in xK[x]$.
\end{Lemma}

\begin{proof}
We have $\lambda=x^2y+\lambda_1x+\lambda_2x^2$ and $\lambda^2=x^4y^2+\lambda_1x^2+\lambda_2x^4$. By~\eqref{C:C5:lambda}, the sum is~$\theta$; the terms in $x$ and $x^2$ cancel, and
dividing by $x^2$ gives~\eqref{C:C5:kappa}. Uniqueness: \eqref{C:C5:kappa} determines the coefficients of $y$ one after the other. By~\eqref{C:C5:y}, $\hat y\in K(z)$ if and only
if $\hat\lambda\in K(z)$, and Lemma~\ref{C:lem:gamma} (its last statement, with $\theta$ for $\bar\sigma$ and $\lambda$ for~$\psi$; its proof uses only $\lambda+\lambda^2=\theta$) gives the condition.
\end{proof}

Suppose from now on that $\theta\ne v+v^2$ for every $v\in xK[x]$. Let $\hat y=[0;a_1,a_2,\dots]$ be the continued fraction over $K[z]$, with convergents $p_j/q_j$ and
$s_j=\deg q_j$, as in Section~\ref{C:sec:cf}. A \emph{gap} is an integer $m\ge1$ which is not one of the~$s_j$. Write $q_j=\sum_iq_{j,i}z^i$, $p_j=\sum_ip_{j,i}z^i$, let $Q_j\in\Z[z]$
be the lift of $q_j$ with coefficients in $\{0,1\}$, and put
\begin{equation}\label{C:C5:D}
D_j=\tfrac12\pa{z^2Q_j^2}{\Theta}+\pa{z^2q_jq_j\ev}{\theta}+p_{j,0}+\lambda_2q_{j,0}+[\,t=1\,]\bigl(p_{j,1}+\lambda_2q_{j,1}+\lambda_1q_{j,0}\bigr)\ \bmod2 .
\end{equation}
(The integer $\pa{z^2Q_j^2}\Theta$ is even when $\deg a_{j+1}\ge2$: Lemma~\ref{C:C5:Lambda}.)

\begin{MTheorem}\label{C:C5:th}
Let $\rho=1+2^t\sigma$ with $t\ge1$, $\bar\sigma=x+x^2$, and $\theta\ne v+v^2$ for every $v\in xK[x]$.
\begin{enumerate}
\item[(i)] For $n\ge1$: $\nu_2(H_n(f))=(t+1)n-1$ if $n-1$ is one of the $s_j$, and $\nu_2(H_n(f))\ge(t+1)n$ if $n-1$ is a gap.
\item[(ii)] Let $j\ge0$ with $d=\deg a_{j+1}\ge2$. For $n-1=s_j+1$ and for $n-1=s_j+d-1$: $\nu_2(H_n(f))=(t+1)n$ if $D_j=1$, and $\nu_2(H_n(f))\ge(t+1)n+1$ if $D_j=0$.
For $s_j+2\le n-1\le s_j+d-2$: $\nu_2(H_n(f))\ge(t+1)n+1$.
\item[(iii)] The law
\begin{equation}\label{C:C5:law}
\nu_2(H_n(f))=(t+1)n-1+[\,n-1\text{ is a gap}\,]\qquad(n\ge1)
\end{equation}
holds if and only if $\deg a_j\le3$ for every $j\ge1$ and $D_j=1$ for every $j\ge0$ with $\deg a_{j+1}\ge2$. When it holds, $H_n(f)\ne0$ for every $n\ge1$.
\item[(iv)] The $a_j$, $p_j$, $q_j$ depend only on $\sigma$ modulo~$4$ and on $[\,t=1\,]$; the $D_j$ depend only on $\sigma$ modulo~$8$, on $\min(t,3)$, and on $q_j,p_j$ modulo $z^N$,
$N=\max(2,\deg\Theta)$. If $\omega\in x\Z[x]$, then
\begin{equation}\label{C:C5:twist}
D_j(\sigma+4\omega)=D_j(\sigma)+\sum_{i\ge0}q_{j,i}\,\bar\omega_{2i+3}.
\end{equation}
\end{enumerate}
\end{MTheorem}

In three families all the $D_j$ can be computed by hand, and the condition becomes a list of congruences.

\begin{Proposition}[closed form]\label{C:C5:closed}
Let $m\in\{1,2,3\}$, and suppose that, for every $i\ge3$,
\begin{equation}\label{C:C5:class}
\sigma_i\equiv2\,[\,i=m+2\,]+(\sigma_1+\sigma_2)\,[\,i=4\,]+2\,[\,t=1\,]\bigl([\,i=3\,]+[\,i=4\,]\bigr)\pmod4 .
\end{equation}
Then $\kappa=x^m$ and $\hat y=[0;\overline{z^m,z^2}\,]$. The law
\begin{equation}\label{C:C5:closedlaw}
\nu_2(H_n(f))=(t+1)n-1+[\,n\not\equiv1,\,m+1\!\!\pmod{m+2}\,]\qquad(n\ge1)
\end{equation}
holds if and only if
\begin{itemize}
\item for $m=1$: $\ \sigma_5\equiv2\,[\,t=1\,](\sigma_1+\sigma_2)\pmod8$, and $\sigma_{6k+5}\equiv0\pmod8$ for $k\ge1$;
\item for $m=2$: $\ \sigma_3\equiv c_t+2(\sigma_1+\sigma_2)\pmod8$, and $\sigma_{4k+3}\equiv0\pmod8$ for $k\ge1$;
\item for $m=3$: $\ \sigma_3\equiv c_t+2(\sigma_1+\sigma_2)\pmod8$, and $\sigma_{10k+3}\equiv0$ $(k\ge1)$, $\sigma_{10k+9}\equiv0$ $(k\ge0)\pmod8$;
\end{itemize}
where $c_1=2$, $c_2=0$ and $c_t=4$ for $t\ge3$. When the law holds, $H_n(f)\ne0$ for every $n\ge1$.
\end{Proposition}

So the exceptional $n$ (those with $\nu_2(H_n(f))=(t+1)n$) are $n\equiv0\pmod3$ for $m=1$, $n\equiv0\pmod2$ for $m=2$, and $n\equiv0,2,3\pmod5$ for $m=3$.

\subsection{The graft}

Let $R=\Z_{(2)}$ be the ring of rational numbers with odd denominator; $\nu_2$, congruences modulo $2^k$ and reduction modulo~$2$ make sense in~$R$. By Lemma~\ref{C:lem:gamma},
$G=1+2^t\gamma$ with $\gamma\in x\Z[[x]]$, $H_n(f)=2^{tn}H_n(\gamma/x)$, $\bar\gamma=x$, and
\begin{equation}\label{C:C5:gamma}
\gamma=\sigma+\gamma(x^2)+2^t\sigma\,\gamma(x^2).
\end{equation}
Hence $\gamma=x+2\delta$ with $\delta\in x\Z[[x]]$, and $\gamma_1=\sigma_1=1+2\delta_1$.

\begin{Lemma}\label{C:C5:delta}
Modulo $4$, $\ \delta\equiv\Theta+\delta(x^2)+2\,[\,t=1\,]\,(x+x^2)\,\delta(x^2)$. In particular $\bar\delta=\lambda$.
\end{Lemma}

\begin{proof}
Insert $\gamma=x+2\delta$ and~\eqref{C:C5:tau} in~\eqref{C:C5:gamma}: $x+2\delta=x-x^2+2\tau+x^2+2\delta(x^2)+2^t\sigma\gamma(x^2)$, so
$$
\delta=\tau+\delta(x^2)+2^{t-1}\sigma\,\gamma(x^2),\qquad\sigma\,\gamma(x^2)=(x-x^2+2\tau)\bigl(x^2+2\delta(x^2)\bigr).
$$
For $t=1$ the last product is $\equiv x^3-x^4+2x^2\tau+2(x+x^2)\delta(x^2)\pmod4$; for $t=2$ twice the product is $\equiv2(x^3+x^4)$; for $t\ge3$ the term vanishes modulo~$4$. This is the
statement, by~\eqref{C:C5:Theta}. Modulo~$2$ it reads $\bar\delta=\theta+\bar\delta^2$, so $\bar\delta=\lambda$ by~\eqref{C:C5:lambda}.
\end{proof}

\begin{Lemma}\label{C:C5:graft}
There are $u\in R$ and $\Phi\in R[[x]]$ with
\begin{equation}\label{C:C5:Phi}
\frac{\gamma}{x}=\frac{\gamma_1}{1+ux-x^2\cdot2\Phi},\qquad\text{and}\qquad H_n(f)=2^{(t+1)n-1}\,\gamma_1^{\,n}\,H_{n-1}(\Phi)\quad(n\ge1).
\end{equation}
Put $\varphi=x\Phi\in xR[[x]]$. Then $\bar\varphi=y$, and there are $\alpha,\beta\in R$ with
\begin{equation}\label{C:C5:phi4}
\hat\varphi\equiv\alpha z+\beta+\gamma_1z^2\hat\delta-2z^3\hat\delta^2\pmod4 .
\end{equation}
\end{Lemma}

\begin{proof}
Let $\varepsilon=\delta/x\in\Z[[x]]$. Then $\gamma/x=1+2\varepsilon$, and $\gamma_1x/\gamma=\gamma_1/(1+2\varepsilon)$ has constant term~$1$ and is $\equiv1$ modulo~$2$. So
it can be written $1+ux-2x^2\Phi$ with $u\in2R$ and $\Phi\in R[[x]]$. Lemma~\ref{C:lem:graft} gives
$H_n(\gamma/x)=\gamma_1^nH_{n-1}(2\Phi)=\gamma_1^n2^{n-1}H_{n-1}(\Phi)$, and $H_n(f)=2^{tn}H_n(\gamma/x)$.

Next, $1/(1+2\varepsilon)\equiv1-2\varepsilon+4\varepsilon^2\pmod8$, and $4\gamma_1\equiv4\pmod8$; so $2x\varphi=1+ux-\gamma_1/(1+2\varepsilon)\equiv1-\gamma_1+ux+2\gamma_1\varepsilon-4\varepsilon^2\pmod8$. As
$1-\gamma_1=-2\delta_1$ and $u\in2R$, dividing by~$2$ gives $x\varphi\equiv-\delta_1+\frac u2x+\gamma_1\varepsilon-2\varepsilon^2\pmod4$. Read this at $x=1/z$, where $\hat\varepsilon=z\hat\delta$, and multiply
by~$z$: this is~\eqref{C:C5:phi4}, with $\alpha=-\delta_1$ and $\beta=u/2$. Modulo~$2$ it gives $\hat{\bar\varphi}=z^2\hat\lambda+\bar\alpha z+\bar\beta$. As $\bar\varphi$ has no constant term,
$\bar\alpha=\lambda_1$ and $\bar\beta=\lambda_2$, and $\bar\varphi=y$ by~\eqref{C:C5:y}.
\end{proof}

\subsection{The value at the first gap}

The residue $\Res$ and the pairing $\pa Fv=\Res(F\hat v)$ are also used over~$R$; $\Res$ vanishes on $R[z]$.

\begin{Lemma}\label{C:C5:Lambda}
Let $j\ge0$ with $d=\deg a_{j+1}\ge2$. Then $\pa{Q_j^2}\varphi$ and $\pa{z^2Q_j^2}\Theta$ are even, and
$$
H_{s_j+1}(\Phi)\equiv\pa{Q_j^2}\varphi\equiv2D_j\pmod4 .
$$
\end{Lemma}

\begin{proof}
Write $q=q_j$, $p=p_j$, $Q=Q_j$, $s=s_j$, $\Lambda=\pa{Q^2}\varphi$. Let $\Phi^*\in\Z[[x]]$ with $\Phi^*\equiv\Phi\pmod4$ (coefficient by coefficient). By Lemma~\ref{C:C5:graft}, $x\bar\Phi^*=y$, and
$\hat y\notin K(z)$; so Lemma~\ref{C:lem:gap}, applied to $\Phi^*$, says that $\Lambda$ is even and $H_{s+1}(\Phi)\equiv\Lambda\pmod4$.

\emph{Reduction to $\delta$.} Multiply~\eqref{C:C5:phi4} by $Q^2$ and take residues; the polynomial $Q^2(\alpha z+\beta)$ contributes~$0$:
$$
\Lambda\equiv\gamma_1\pa{z^2Q^2}\delta-2\Res(z^3Q^2\hat\delta^2)\pmod4 .
$$
As $\Lambda$ is even and $\gamma_1$ is odd, $\pa{z^2Q^2}\delta$ is even; so the factor $\gamma_1$ can be omitted. By Lemma~\ref{C:C5:delta},
\begin{equation}\label{C:C5:four}
\Lambda\equiv\pa{z^2Q^2}\Theta+\pa{z^2Q^2}{\delta(x^2)}+2[\,t=1\,]\Res\bigl((x+x^2)z^2q^2\hat\lambda^2\bigr)+2\Res(z^3q^2\hat\lambda^2)\pmod4,
\end{equation}
where $x$ stands for $1/z$, and the arguments of the last two residues are taken over~$K$.

\emph{The product $q\hat\lambda$.} Let $e=q\hat y-p$; by~\eqref{C:eq:err}, $|e|=2^{-s-d}\le2^{-s-2}$. By~\eqref{C:C5:y},
\begin{equation}\label{C:C5:P}
z^2q\hat\lambda=P+e,\qquad P=p+\lambda_2q+\lambda_1zq\in K[z],\qquad\text{so}\qquad z^2q^2\hat\lambda^2=x^2(P^2+e^2).
\end{equation}
The series $x\,e^2$, $x^3e^2$ and $x^4e^2$ have absolute value $\le2^{-5}$, hence residue~$0$. Write $P=\sum_iP_iz^i$; then $P^2=\sum_iP_iz^{2i}$.

\emph{The fourth term.} $\Res(z^3q^2\hat\lambda^2)=\Res(xP^2)=P_0=p_{j,0}+\lambda_2q_{j,0}$.

\emph{The third term.} $\Res\bigl((x+x^2)x^2P^2\bigr)=\Res(x^3P^2)+\Res(x^4P^2)$ is the sum of the coefficients of $z^2$ and of $z^3$ in $P^2$, that is
$P_1=p_{j,1}+\lambda_2q_{j,1}+\lambda_1q_{j,0}$.

\emph{The second term.} Let $r=zq$ and let $A=zQ$ be its lift, with coefficients in $\{0,1\}$. As $A_i^2=A_i$, $A^2=\sum_iA_iz^{2i}+2\sum_{i<l}A_iA_lz^{i+l}$. In
$\delta(x^2)$ only even powers of $x$ occur, so $\pa{z^m}{\delta(x^2)}=0$ for $m$ even, and
$$
\pa{A^2}{\delta(x^2)}\equiv2\pa{r\ev r\od}{\lambda^2}\pmod4 ,
$$
because the pairs $i<l$ with $i+l$ odd consist of one even and one odd index. Over $K$, $r\ev r\od=r\,r\od+(r\od)^2$. The polynomial $(r\od)^2$ has only even exponents, so
$\pa{(r\od)^2}{\lambda^2}=0$. By~\eqref{C:C5:lambda}, $\pa{r\,r\od}{\lambda^2}=\pa{r\,r\od}\lambda+\pa{r\,r\od}\theta$. Now $r\od=z\,q\ev$, so by~\eqref{C:C5:P}
$$
\pa{r\,r\od}\lambda=\Res\bigl(q\ev\cdot z^2q\hat\lambda\bigr)=\Res(q\ev P)+\Res(q\ev e)=0,
$$
since $q\ev P\in K[z]$ and $|q\ev e|\le2^{s-s-2}=1/4$. Therefore $\pa{z^2Q^2}{\delta(x^2)}\equiv2\pa{z^2q\,q\ev}\theta\pmod4$.

Insert the three values in~\eqref{C:C5:four}. All the terms except $\pa{z^2Q^2}\Theta$ are even, and $\Lambda$ is even; so $\pa{z^2Q^2}\Theta$ is even, and $\Lambda\equiv2D_j\pmod4$ by~\eqref{C:C5:D}.
\end{proof}

\subsection{Proof of Theorem~\ref{C:C5:th}, and the finite computation}

\begin{proof}[Proof of Theorem~\ref{C:C5:th}]
By~\eqref{C:C5:Phi}, $\nu_2(H_n(f))=(t+1)n-1+\nu_2(H_{n-1}(\Phi))$ for $n\ge1$; and $H_0(\Phi)=1$. Let $\Phi^*\in\Z[[x]]$ with $\Phi^*\equiv\Phi\pmod4$; then $H_m(\Phi)\equiv H_m(\Phi^*)\pmod4$ for all~$m$.

(i) As $x\bar\Phi=y$, Lemma~\ref{C:lem:hank2} says that $H_m(\Phi)$ is odd if and only if $m$ is one of the~$s_j$.

(ii) By Lemma~\ref{C:C5:Lambda}, $H_{s_j+1}(\Phi)\equiv2D_j\pmod4$. The H-fraction of $\bar\Phi$ has the indices $s_j$ and the exponents $k_j=\deg a_{j+1}-1$ (Section~\ref{C:sec:cf}); so Lemma~\ref{C:lem:mod4}
gives $H_{s_j+d-1}(\Phi)\equiv H_{s_j+1}(\Phi)$ and $H_m(\Phi)\equiv0\pmod4$ for $s_j+2\le m\le s_j+d-2$.

(iii) By (i) and (ii), \eqref{C:C5:law} holds if and only if no $m$ satisfies $s_j+2\le m\le s_j+\deg a_{j+1}-2$ for some~$j$, that is $\deg a_{j+1}\le3$ for all~$j$, and $D_j=1$ whenever $\deg a_{j+1}\ge2$.

(iv) By~\eqref{C:C5:Theta}, $\theta$ depends only on $\bar\tau$ and $[\,t=1\,]$, and $\Theta$ modulo~$4$ only on $\tau$ modulo~$4$ and $\min(t,3)$; and $\tau$ modulo $2^k$ is given by $\sigma$ modulo $2^{k+1}$. In~\eqref{C:C5:D} only
the coefficients of $q_j$ and $p_j$ of index at most $\max(1,\deg\Theta-3)$ occur. Replacing $\sigma$ by $\sigma+4\omega$ replaces $\tau$ by $\tau+2\omega$ and, modulo~$4$, $\Theta$ by $\Theta+2\omega$. So
$\theta,\lambda,p_j,q_j$ do not change, and $D_j$ increases by $\pa{z^2q_j^2}{\bar\omega}=\sum_iq_{j,i}\bar\omega_{2i+3}$.
\end{proof}

\begin{Proposition}\label{C:C5:finite}
Under the hypotheses of Theorem~\ref{C:C5:th}, the continued fraction of $\hat y$ is ultimately periodic, say $a_{j+T}=a_j$ for $j\ge j_0$, and the condition in Theorem~\ref{C:C5:th}(iii) is decided by finitely many~$j$: if
$\bar\jmath$ denotes the position of $j$ in the preperiod or in the period, the states
$$
E_j=(\,\bar\jmath,\ q_j,\ q_{j-1},\ p_j,\ p_{j-1})\bmod z^N
$$
(only the four polynomials are reduced) take finitely many values, $E_{j+1}$ is a function of $E_j$, and $(\deg a_{j+1},D_j)$ is a function of $E_j$.
\end{Proposition}

\begin{proof}
Let $D=y/x$. Dividing~\eqref{C:C5:kappa} by $x$ gives $\kappa/x+D+x^3D^2=0$, the equation of Lemma~\ref{C:lem:p94per} with $A=\kappa/x$, $B=1$, $C=x^3$. So the H-fraction of $D$ is ultimately periodic, and
so are the $a_j$, by the argument of Lemma~\ref{C:lem:per}. The rest is the proof of Proposition~\ref{C:prop:finite}, with Theorem~\ref{C:C5:th}(iv).
\end{proof}

\begin{Remark}[pure periodicity]\label{C:C5:rem:pure}
The continued fractions of $u$ in Theorems~\ref{C:C4:th:main} and~\ref{C:C7:th}, and of $\hat y$ in Theorem~\ref{C:C5:th}, are \emph{purely} periodic, and the trace of the
period matrix $A_P\cdots A_1$ is $b\,q_{P-1}$, with $b=w$, resp.\ $b=z^2$. Indeed $u$ is a root of $X^2+wX=\theta$ by~\eqref{C:C4:eq:uquad}, and $\hat y$ of
$X^2+z^2X=z^2\hat\kappa$ by~\eqref{C:C5:kappa}; the other root has absolute value $|b|\ge2$, so every complete quotient $\zeta_j$ $(j\ge1)$ is reduced:
$|\zeta_j|>1>|\zeta_j'|$. As in the proof of Proposition~\ref{C:prop:pure}, $a_{j-1}=\lfloor1/\zeta_j'\rfloor$ for $j\ge2$, so the period goes back to $j=1$; and
$\mu=q_{P-1}u+p_{P-1}$ is an eigenvalue of the period matrix, whose trace is $\mu+\mu'=b\,q_{P-1}$. This agrees with the tables of
Section~\ref{C:C4:sec:results} and Section~\ref{C:sec:C5} (see also \cite[Prop.~2.6]{HanM6}).
\end{Remark}

The program \texttt{cfcritC5.sage} does this computation exactly. The complete quotients of $\hat y$ are computed in $K(z)(\hat\lambda)$, where $\hat\lambda^2+\hat\lambda=\hat\theta$,
starting from $\hat y=\lambda_1z+\lambda_2+z^2\hat\lambda$; the period is found by the repetition of a complete quotient. Then the states are followed until one repeats, and the $D_j$ are evaluated by~\eqref{C:C5:D}.

\subsection{Proof of Proposition~\ref{C:C5:closed}}

\emph{The class.} For $i\ge3$ we have $\sigma_i=2\tau_i$ and $\theta_i=\bar\tau_i+[\,t=1\,]([\,i=3\,]+[\,i=4\,])$; and $\sigma_1+\sigma_2=2(\tau_1+\tau_2)\equiv2\lambda_2\pmod4$,
by~\eqref{C:C5:tau} and~\eqref{C:C5:lambda}. So~\eqref{C:C5:class} means
\begin{equation}\label{C:C5:thetam}
\theta_i=[\,i=m+2\,]+\lambda_2\,[\,i=4\,]\quad(i\ge3),\qquad\text{that is}\qquad\kappa=x^m .
\end{equation}

\emph{The continued fraction.} Let $\eta=[z^m;\overline{z^2,z^m}\,]\in\cL$. Then $\eta=z^m+1/(z^2+1/\eta)=z^m+\eta/(z^2\eta+1)$. Multiplying by $z^2\eta+1$ and dividing by $z^2$,
$\eta^2=z^m\eta+z^{m-2}$. For $\xi=1/\eta$ this gives
$$
\xi+z^{-2}\xi^2=\frac{\eta+z^{-2}}{\eta^2}=\frac{z^{-m}(z^m\eta+z^{m-2})}{\eta^2}=z^{-m},
$$
and $|\xi|=2^{-m}<1$. By the uniqueness in Lemma~\ref{C:C5:quad}, $\xi=\hat y$. So $\hat y$ is not rational, $\hat y=[0;\overline{z^m,z^2}\,]$, and Theorem~\ref{C:C5:th} applies.

\emph{The convergents.} Put $w=z^{m+2}$, and define $R_i,S_i\in K[w]$ by $S_{-1}=0$, $R_0=1$, $S_i=R_i+S_{i-1}$, $R_{i+1}=wS_i+R_i$. Then, for $i\ge0$,
\begin{equation}\label{C:C5:conv}
q_{2i}=R_i(w),\quad q_{2i+1}=z^mS_i(w),\quad p_{2i}=z^2S_{i-1}(w),\quad p_{2i+1}=R_i(w),
\end{equation}
by induction: $q_0=1$, $q_1=z^m$, $p_0=0$, $p_1=1$, and
\begin{align*}
z^2q_{2i+1}+q_{2i}&=wS_i+R_i=R_{i+1}, & z^mq_{2i+2}+q_{2i+1}&=z^m(R_{i+1}+S_i)=z^mS_{i+1},\\
z^2p_{2i+1}+p_{2i}&=z^2(R_i+S_{i-1})=z^2S_i, & z^mp_{2i+2}+p_{2i+1}&=wS_i+R_i=R_{i+1}.
\end{align*}
Moreover $R_i$ and $S_i$ are monic of degree $i$ in~$w$, and $R_i(0)=1$. So $s_{2i}=(m+2)i$ and $s_{2i+1}=(m+2)i+m$: the integer $n-1$ is a gap if and only if $n-1\not\equiv0,m\pmod{m+2}$. Thus
\eqref{C:C5:closedlaw} is the law~\eqref{C:C5:law}, and since the partial quotients have degree $m\le3$ and~$2$, it holds if and only if $D_j=1$ for every odd $j$ and, when $m\ge2$, for every even~$j$.

\emph{The numbers $D_j$.} Let $j$ be odd, or let $j$ be even and $m\ge2$. We compute the terms of~\eqref{C:C5:D}.

By~\eqref{C:C5:thetam}, the only indices $i\ge3$ for which $\Theta_i$ can be odd are $4$ and $m+2$. In $\pa{z^2Q_j^2}\Theta$ and in $\pa{z^2q_jq_j\ev}\theta$, $\Theta_i$ and
$\theta_i$ are multiplied by the coefficient of $z^{i-3}$ in $Q_j^2$ and in $q_jq_j\ev$ respectively. For $i=4$ and $i=m+2$ (when $\ge3$) these are the coefficients of $z$ and of $z^{m-1}$. They vanish: if $j$ is odd, all the exponents
in $Q_j^2$ and $q_jq_j\ev$ are at least $2m>\max(1,m-1)$; if $j$ is even and $m\ge2$, they are multiples of $m+2$, and $1$ and $m-1$ are not. So $\pa{z^2q_jq_j\ev}\theta=0$, and only even
$\Theta_i$ contribute to $\pa{z^2Q_j^2}\Theta$. As $Q_j^2\equiv\sum_iq_{j,i}z^{2i}\pmod2$,
\begin{equation}\label{C:C5:half}
\tfrac12\pa{z^2Q_j^2}\Theta\equiv\sum_{i}q_{j,i}\,\tfrac12\Theta_{2i+3}\pmod2,
\end{equation}
where the sum is over the $i$ with $q_{j,i}=1$, for which $\Theta_{2i+3}$ is even. By~\eqref{C:C5:conv}, $p_{j,1}=0$ for every~$j$, and:
$$
\begin{array}{c|c|c|c}
 & q_{j,0} & p_{j,0} & q_{j,1}\\ \hline
j=2i,\ m\ge2 & 1 & 0 & 0\\
j=2i+1 & 0 & 1 & [\,m=1\,]\,S_i(0)
\end{array}
$$
Write $[w^k]$ for the coefficient of $w^k$. Then~\eqref{C:C5:D} becomes
\begin{align}
D_{2i}&=\lambda_2+[\,t=1\,]\lambda_1+\sum_{k\ge0}[w^k]R_i\cdot\tfrac12\Theta_{2(m+2)k+3}&&(m\ge2),\label{C:C5:Deven}\\
D_{2i+1}&=1+[\,t=1\,][\,m=1\,]\lambda_2\,S_i(0)+\sum_{k\ge0}[w^k]S_i\cdot\tfrac12\Theta_{2(m+2)k+2m+3}.\label{C:C5:Dodd}
\end{align}

As $R_i$ has degree $i$, $(R_i)_{i\ge0}$ is a basis of $K[w]$, and so is $(S_i)_{i\ge0}$. Hence a linear form on $K[w]$ is determined by its values on the $R_i$, or on the $S_i$. By~\eqref{C:C5:Deven}, $D_{2i}=1$ for all $i$ if
and only if the form $w^k\mapsto\frac12\Theta_{2(m+2)k+3}$ takes the value $1+\lambda_2+[\,t=1\,]\lambda_1$ on every~$R_i$; since $R_i(0)=1$, the form $B\mapsto(1+\lambda_2+[\,t=1\,]\lambda_1)B(0)$ does, so the condition is
\begin{equation}\label{C:C5:ceven}
\Theta_3\equiv2\bigl(1+\lambda_2+[\,t=1\,]\lambda_1\bigr),\qquad\Theta_{2(m+2)k+3}\equiv0\quad(k\ge1)\pmod4 .
\end{equation}
In the same way, by~\eqref{C:C5:Dodd}, $D_{2i+1}=1$ for all $i$ if and only if
\begin{equation}\label{C:C5:codd}
\Theta_{2m+3}\equiv2\,[\,t=1\,][\,m=1\,]\,\lambda_2,\qquad\Theta_{2(m+2)k+2m+3}\equiv0\quad(k\ge1)\pmod4 .
\end{equation}

\emph{In terms of $\sigma$.} By~\eqref{C:C5:Theta}, for $i\ge3$ odd,
$$
\Theta_i\equiv\tau_i+[\,t=1\,]\bigl([\,i=3\,]+2\tau_{i-2}\bigr)+2\,[\,t=2\,][\,i=3\,]\pmod4,\qquad\sigma_i=2\tau_i .
$$

Let $i\ge5$ be one of the indices in~\eqref{C:C5:ceven} (with $m\ge2$) or in~\eqref{C:C5:codd}. If $t=1$, then $\tau_{i-2}$ is even. Indeed $i-2$ is odd and $\ge3$. If $i-2\ge5$, then
$\bar\tau_{i-2}=\theta_{i-2}$, which is $0$ by~\eqref{C:C5:thetam} unless $i=m+4$; but $m+4$ is even for $m=2$, and it is $7$ for $m=3$, where the indices are congruent to $3$ or $9$ modulo~$10$. If $i-2=3$, then $i=5$, which occurs only for
$m=1$, and $\bar\tau_3=\theta_3+1=0$. So $\Theta_i\equiv\tau_i\pmod4$ for all these $i$, and $\Theta_i\equiv0\pmod4$ means $\sigma_i\equiv0\pmod8$. For $m=1$ the condition~\eqref{C:C5:codd} is
$\sigma_5\equiv4[\,t=1\,]\lambda_2\equiv2[\,t=1\,](\sigma_1+\sigma_2)\pmod8$ and $\sigma_{6k+5}\equiv0\pmod8$ for $k\ge1$.

Let $m\in\{2,3\}$. For $i=3$, \eqref{C:C5:ceven} reads: $\tau_3\equiv2+2\lambda_2$ if $t\ge3$; $\tau_3\equiv2\lambda_2$ if $t=2$; and $\tau_3+1+2\tau_1\equiv2+2\lambda_2+2\lambda_1$ if $t=1$, that is
$\tau_3\equiv1+2\lambda_2$, as $\lambda_1=\theta_1=\bar\tau_1$. Since $4\lambda_2\equiv2(\sigma_1+\sigma_2)\pmod8$, this is $\sigma_3\equiv c_t+2(\sigma_1+\sigma_2)\pmod8$. The other indices are $8k+3$ $(k\ge1)$ and $8k+7$ $(k\ge0)$ for $m=2$, that
is $4k+3$ with $k\ge1$; and $10k+3$ $(k\ge1)$, $10k+9$ $(k\ge0)$ for $m=3$. \qed

\subsection{Examples}

\begin{Example}[$m=2$]
$\rho=1-8x-8x^2$: $t=3$, $\sigma=-x-x^2$, $\sigma_1+\sigma_2=-2$. For $m=2$, \eqref{C:C5:class} requires $\sigma_3\equiv0$ and $\sigma_4\equiv2-2=0\pmod4$, and the condition is
$\sigma_3\equiv4-4=0\pmod8$. So $\nu_2(H_n(f))=4n-1+[\,n\text{ even}\,]$. Indeed
$$
H_1,\dots,H_8=-8,\ -768,\ -440320,\ 382271488,\ 490347167744,\ -3413818835206144,
$$
$$
81811940252370075648,\ 641966815861357202636800,
$$
with valuations $3,8,11,16,19,24,27,32$. For $\rho=1-4x-4x^2$ instead, $t=2$ and the condition is $\sigma_3\equiv-4\pmod8$; it fails, the valuations of $H_1,\dots,H_4$ are
$2,7,8,12$, and already $\nu_2(H_2)=7=3\cdot2+1$.
\end{Example}

\begin{Example}[$m=3$]
$\rho=1+2x-2x^2+4x^3-4x^4-4x^5$: $t=1$, $\sigma=x-x^2+2x^3-2x^4-2x^5$, $\sigma_1+\sigma_2=0$. Modulo~$4$, \eqref{C:C5:class} requires $(\sigma_3,\sigma_4,\sigma_5)\equiv(2,2,2)$, and the condition is
$\sigma_3\equiv2\pmod8$. So $\nu_2(H_n(f))=2n-1+[\,n\equiv0,2,3\pmod5\,]$. Indeed
$$
H_1,\dots,H_8=2,\ 16,\ -576,\ -5760,\ 91136,\ -4061184,\ -3037675520,\ 1003923767296,
$$
with valuations $1,4,6,7,10,11,14,16$. Directly from~\eqref{C:C5:D} for $j=0$: here $\tau=x^3-x^4-x^5$, $\Theta\equiv2x^3+2x^4+x^5+2x^6+2x^7\pmod4$, $\theta=x^5$, $\lambda_1=\lambda_2=0$, $q_0=1$, $p_0=0$, so $D_0=\frac12\Theta_3=1$, in
agreement with $\nu_2(H_2)=4$.
\end{Example}

\begin{Example}[$m=1$]
$\rho=1+4x-4x^2+8x^3$: $t=2$, $\sigma=x-x^2+2x^3$, and all the conditions hold. So $\nu_2(H_n(f))=3n-1+[\,3\mid n\,]$. Indeed
$$
H_1,\dots,H_6=4,\ 96,\ -11776,\ -1792000,\ 316686336,\ -61174185984,
$$
with valuations $2,5,9,11,14,18$.
\end{Example}

\begin{Example}[a finite computation]
$\rho=1+4x+4x^2+8x^3$: $t=2$, $\sigma=x+x^2+2x^3$, $\tau=x^2+x^3$, $\theta=x^2+x^3$, $\lambda_2=1$, $\kappa=x+x^2$. The program finds $\hat y=[0;\overline{z+1,z,z+1,z^2}\,]$, so the gaps are the $m\equiv4\pmod5$; the states repeat
($E_{17}=E_1$, with $N=4$), and $D_j=1$ for all $j\equiv3\pmod4$. Hence $\nu_2(H_n(f))=3n-1+[\,5\mid n\,]$ for every $n\ge1$. Indeed
$$
H_1,\dots,H_8=4,\ 32,\ -4864,\ 26624,\ -2850816,\ -6463029248,\ -1545025355776,
$$
$$
-853936680468480,
$$
with valuations $2,5,8,11,15,17,20,23$.
\end{Example}

\subsection{The sequences of the search}

The search kept $710$ polynomials with $\rho=1+2^t\sigma$ and $\bar\sigma=x+x^2$. Theorem~\ref{C:C5:th}(iii) proves the law, and $H_n(f)\ne0$ for every $n\ge1$, for $480$ of them: the $408$ for which the search recorded a
law of slope $t+1$ and excess~$1$, and $72$ others, recorded as ``bounded'' because their periods, $13$ and~$15$, are not in the list of the search. They form $7$ classes; $a_1,a_2,\dots$ is purely periodic in each of them.
Proposition~\ref{C:C5:closed} covers $120+96+48=264$ polynomials. In the table, $T$ is the period of the law, and the column ``$n\bmod T$'' lists the residues with $\nu_2(H_n(f))=(t+1)n$; for the other $n$ the valuation is $(t+1)n-1$.

\begin{center}\footnotesize
\renewcommand{\arraystretch}{1.15}\setlength{\tabcolsep}{4pt}
\begin{tabular}{l|l|r|l|r|l}
$\kappa$ & $a_1,a_2,\dots$ (one period) & $T$ & $n\bmod T$ & proved & example\\ \hline
$x$ & $z,\ z^2$ & $3$ & $0$ & $120$ & $1+4x-4x^2+8x^3$\\
$x+x^2$ & $z+1,\ z,\ z+1,\ z^2$ & $5$ & $0$ & $120$ & $1+4x+4x^2+8x^3$\\
$x^2$ & $z^2$ & $2$ & $0$ & $96$ & $1-8x-8x^2$\\
$x^3$ & $z^3,\ z^2$ & $5$ & $0,2,3$ & $48$ & $1+2x+2x^2-4x^3+4x^5$\\
$x^2+x^3$ & $z^2{+}z{+}1,\ z,\ z{+}1,\ z{+}1,\ z^3,$ & $15$ & $0,2,7,8,13$ & $48$ & $1+2x-2x^2+4x^3+4x^5$\\[-2pt]
 & $z{+}1,\ z{+}1,\ z,\ z^2{+}z{+}1,\ z^2$ & & & &\\
$x+x^2+x^3$ & $z+1,\ z^3,\ z+1,\ z^2$ & $7$ & $0,3,4$ & $24$ & $1+2x-2x^2+4x^5$\\
$x+x^3$ & $z,\ z{+}1,\ z^2{+}z{+}1,\ z^3,$ & $13$ & $0,4,6,7,9$ & $24$ & $1+2x+2x^2-4x^5$\\[-2pt]
 & $z^2{+}z{+}1,\ z{+}1,\ z,\ z^2$ & & & &
\end{tabular}
\end{center}

\noindent
The other $230$ polynomials are not proved here. For $179$ of them some $D_j=0$: the law~\eqref{C:C5:law} is false, and $H_n$ is needed modulo a higher power of~$2$. For the last $51$, $\theta=v+v^2$ (for example
$\rho=1-10x-10x^2+4x^3$), $\Phi$ is rational modulo~$2$, and another graft is needed first.

\section{Method C6: Theorem~\ref{C:th:C2} as explicit congruences}\label{C:sec:C6}

Here we return to $\rho=1+2^t\sigma$ with $\bar\sigma\ne v+v^2$, and to the notation of Section~\ref{C:sec:C2}: $\psi$, $a_j$, $p_j$, $q_j$, $s_j$, and $D_j$ from~\eqref{C:eq:D}. For each $\rho$,
Theorem~\ref{C:th:C2} decides by a finite computation whether the law~\eqref{C:eq:law} holds. Theorem~\ref{C:C6:th} turns it into explicit congruences on $\sigma$ modulo~$4$, valid for all $\rho$ of a class
$\bar\sigma$ at once, as Theorem~\ref{C:th:C3} does for $\bar\sigma=x^2,x^3$. It proves no new sequence. Its hypotheses reduce to $\deg a_j\le3$ (one period of the continued fraction):
the period starts at $a_2$ and the trace is divisible by $z^N$ for every class (Proposition~\ref{C:prop:pure}). For the five classes of Section~\ref{C:C6:sec:cor} all the data are given and can be
checked by hand.

Write $\sigma=\bar\sigma+2\tau$, where $\bar\sigma$ is read as a polynomial with coefficients $0,1$ and $\tau\in x\Z[x]$; so
$\bar\tau_i=\bigl((\sigma_i-\bar\sigma_i)/2\bigr)\bmod2$. For $F=\sum_iF_iz^i\in K[z]$ put
$$
\Lt(F)=\sum_{i\ge0}F_i\,\bar\tau_{2i+1}=\pa{F^2}{\bar\tau}\in K .
$$
By~\eqref{C:eq:twist}, $D_j(\sigma)=D_j(\bar\sigma)+\Lt(q_j)$. For $j\ge1$ let $A_j=\begin{pmatrix}a_j&1\\1&0\end{pmatrix}$.

\subsection{The theorem}\label{C:C6:sec:th}

\begin{MTheorem}\label{C:C6:th}
Let $\bar\sigma\in xK[x]$ of degree $N$, $\bar\sigma\ne v+v^2$ for $v\in xK[x]$, and suppose
\begin{enumerate}
\item[(P)] $\deg a_j\le3$ for all $j\ge1$.
\end{enumerate}
Let $P$ and $a$ be as in Proposition~\ref{C:prop:pure}: thus $\hat\psi=[0;a_1,\overline{a_2,\dots,a_{P+1}}\,]$, the trace of
$M=A_{P+1}\cdots A_3A_2$ is~$a$, and $z^N$ divides~$a$. Let $\mathcal C=\{c:\ 1\le c\le P,\ \deg a_{c+1}\ge2\}$, and for $c\in\mathcal C$ put
$$
R_c=q_{c+P}+a\,q_c,\qquad e_{c,0}=1+D_c(\bar\sigma),\qquad e_{c,1}=1+D_{c+P}(\bar\sigma),
$$
where $D_j(\bar\sigma)$ is $D_j$ for $\sigma=\bar\sigma$; it depends on $t$ only through $[\,t=1\,]$. Let $t\ge1$, $\tau\in x\Z[x]$ and
$\rho=1+2^t(\bar\sigma+2\tau)$. Then the law~\eqref{C:eq:law} holds if and only if
\begin{enumerate}
\item[(a)] $\bar\tau_1=1$, in case $\deg a_1\ge2$;
\item[(b)] for every $c\in\mathcal C$ and every $m\ge0$,
\begin{equation}\label{C:C6:eq:cond}
\Lt(a^mq_c)=[\,m=0\,]\,e_{c,0},\qquad \Lt(a^mR_c)=[\,m=0\,]\,e_{c,1}.
\end{equation}
\end{enumerate}
Since $z^{Nm}$ divides $a^m$, the conditions with $m\ge1$ and $2Nm+1>\deg\tau$ hold trivially. When the law holds, $H_n(f)\ne0$ for every $n\ge1$.
\end{MTheorem}

\begin{Lemma}\label{C:C6:lem:rec}
For every $j\ge1$: $q_{j+2P}=a\,q_{j+P}+q_j$ and $p_{j+2P}=a\,p_{j+P}+p_j$.
\end{Lemma}

\begin{proof}
$\binom{q_{j+P}}{q_{j+P-1}}=M_j\binom{q_j}{q_{j-1}}$ with $M_j=A_{j+P}\cdots A_{j+1}$, and the same for $p$. For $j\ge1$ the indices $j+1,\dots,j+P$ are $\ge2$,
so $A_{j+P+1}=A_{j+1}$ and $M_{j+1}=A_{j+1}M_jA_{j+1}^{-1}$; hence every $M_j$ $(j\ge1)$ is conjugate to $M_1=M$, has trace $a$ and determinant
$(-1)^P=1$ in $K$, and $M_{j+P}=M_j$. By Cayley--Hamilton, $M_j^2=aM_j+I$ over~$K$. Applying $M_{j+P}M_j=M_j^2$ to $\binom{q_j}{q_{j-1}}$ gives the claim.
\end{proof}

\begin{Lemma}\label{C:C6:lem:gen}
For $1\le c\le P$, in $K[z][[y]]$,
$$
\sum_{k\ge0}q_{c+kP}\,y^k=\frac{q_c+y\,R_c}{1+ay+y^2}=\sum_{m\ge0}\bigl(q_c+yR_c\bigr)\frac{a^my^m}{(1+y)^{2m+2}} .
$$
\end{Lemma}

\begin{proof}
By Lemma~\ref{C:C6:lem:rec}, $(1+ay+y^2)\sum_kq_{c+kP}y^k=q_c+(q_{c+P}+aq_c)y$. Next $1+ay+y^2=(1+y)^2\bigl(1+ay/(1+y)^2\bigr)$ over~$K$, and the geometric series
converges $y$-adically.
\end{proof}

\begin{Lemma}\label{C:C6:lem:irr}
Let $V=y/(1+y)^2\in yK[[y]]$. If $F,G\in K[V]$ are polynomials with $F(V)+y\,G(V)=0$ in $K[[y]]$, then $F=G=0$.
\end{Lemma}

\begin{proof}
If $G\ne0$, then $y=F(V)/G(V)$ is rational in~$V$: $y=A(V)/B(V)$ with $A,B\in K[V]$ coprime. Over~$K$, $(1+y)^2=1+y^2$, so $V(1+y^2)=y$, that is
$V(A^2+B^2)=AB$. Hence $A$ divides $VB^2$ and $B$ divides $VA^2$, so $A,B\in\{1,V\}$, and none of the three coprime pairs satisfies $V(A^2+B^2)=AB$.
So $G=0$, and then $F=0$, since $V\mapsto y/(1+y)^2$ is injective on $K[V]$ ($V$ has order~$1$ in~$y$).
\end{proof}

\begin{proof}[Proof of Theorem~\ref{C:C6:th}]
By Proposition~\ref{C:prop:pure}(a) the gap indices are $j=0$ if $\deg a_1\ge2$, and the $j=c+kP$ with $c\in\mathcal C$, $k\ge0$ (for $j\ge1$, $\deg a_{j+1}$ depends only on $j\bmod P$).
Since all $\deg a_j\le3$, by Theorem~\ref{C:th:C2}(iii) the law holds if and only if $D_j=1$ at all these~$j$.

\emph{The index $0$.} If $\deg a_1\ge2$ then $\bar\sigma_1=0$, since $\deg a_1$ is the order of~$\psi$, which is the order of~$\bar\sigma$. With $q_0=1$, $p_0=0$,
\eqref{C:eq:D} gives $D_0(\bar\sigma)=\tfrac12\pa1{\bar\sigma}=\bar\sigma_1/2=0$, and $D_0(\sigma)=\Lt(1)=\bar\tau_1$. This is~(a).

\emph{A class $c\in\mathcal C$.} By Proposition~\ref{C:prop:pure}(b) and Lemma~\ref{C:C6:lem:rec}, $q_{j+2P}\equiv q_j$ and $p_{j+2P}\equiv p_j\pmod{z^N}$ for $j\ge1$. By Theorem~\ref{C:th:C2}(iv), $D_j(\bar\sigma)$
depends only on $q_j,p_j$ modulo $z^N$ ($N=\deg\bar\sigma$). Hence $D_{c+kP}(\bar\sigma)=1+e_{c,k\bmod2}$, and the condition ``$D_{c+kP}(\sigma)=1$ for all $k$'' reads
$$
\sum_{k\ge0}\Lt(q_{c+kP})\,y^k=\sum_{k\ge0}e_{c,k\bmod2}\,y^k=\frac{e_{c,0}+e_{c,1}y}{(1+y)^2}.
$$
Apply $\Lt$ coefficientwise to Lemma~\ref{C:C6:lem:gen} (each coefficient of $y^k$ is a finite sum) and multiply by $(1+y)^2$: with $V=y/(1+y)^2$,
$$
\sum_{m\ge0}\Bigl(\Lt(a^mq_c)+y\,\Lt(a^mR_c)\Bigr)V^m=e_{c,0}+e_{c,1}\,y .
$$
As $\tau$ is a polynomial and $z^{Nm}\mid a^m$, both sums $\sum_m\Lt(a^mq_c)V^m$ and $\sum_m\Lt(a^mR_c)V^m$ are polynomials in~$V$. By Lemma~\ref{C:C6:lem:irr} the
identity holds if and only if $\sum_m\Lt(a^mq_c)V^m=e_{c,0}$ and $\sum_m\Lt(a^mR_c)V^m=e_{c,1}$, that is~\eqref{C:C6:eq:cond}.
\end{proof}

\subsection{The classes}\label{C:C6:sec:table}

The $52$ classes of Section~\ref{C:sec:classes} all satisfy~(P). The $8$ classes without gap are covered by Theorem~\ref{C:th:C1}. The table lists the $44$
others: $N=\deg\bar\sigma$, the period $P$, the order of $a$ at $z=0$, the gap classes $\mathcal C$, whether $j=0$ is a gap ($\deg a_1\ge2$), and the number of
polynomials of the search. In all of them $\operatorname{ord}_za\ge N$, as it must be by Proposition~\ref{C:prop:pure}(b); Theorem~\ref{C:C6:th} applies to all of them. These data are
computed exactly by \texttt{cfcrit.sage} and \texttt{cfcritC6.sage}; the quantities $a$, $q_c$, $R_c$, $e_{c,0}$, $e_{c,1}$ of each class are computed the same way.
\begin{center}\footnotesize
\renewcommand{\arraystretch}{1.08}\setlength{\tabcolsep}{4pt}
\begin{tabular}{l|r|r|r|l|c|r}
$\bar\sigma$ & $N$ & $P$ & $\operatorname{ord}_za$ & $\mathcal C$ & $j=0$ gap & sequences\\ \hline
$x+x^{2}+x^{3}+x^{4}$ & $4$ & $6$ & $6$ & $2,3$ & no & $920$\\
$x+x^{2}+x^{4}$ & $4$ & $3$ & $4$ & $1$ & no & $792$\\
$x+x^{3}+x^{4}$ & $4$ & $4$ & $6$ & $1,2$ & no & $748$\\
$x^{2}+x^{3}+x^{4}$ & $4$ & $4$ & $6$ & $3,4$ & yes & $704$\\
$x+x^{3}$ & $3$ & $3$ & $3$ & $1$ & no & $614$\\
$x^{3}+x^{4}$ & $4$ & $6$ & $6$ & $5,6$ & yes & $576$\\
$x^{3}$ & $3$ & $1$ & $3$ & $1$ & yes & $480$\\
$x^{2}+x^{4}+x^{5}$ & $5$ & $3$ & $5$ & $2,3$ & yes & $384$\\
$x^{3}+x^{4}+x^{5}$ & $5$ & $3$ & $5$ & $2,3$ & yes & $384$\\
$x^{2}+x^{3}$ & $3$ & $3$ & $3$ & $2,3$ & yes & $360$\\
$x^{2}$ & $2$ & $1$ & $2$ & $1$ & yes & $336$\\
$x+x^{2}+x^{5}$ & $5$ & $3$ & $5$ & $1$ & no & $192$\\
$x+x^{2}+x^{4}+x^{5}+x^{6}+x^{7}$ & $7$ & $7$ & $7$ & $1,5$ & no & $64$\\
$x+x^{2}+x^{3}+x^{4}+x^{5}+x^{7}$ & $7$ & $7$ & $7$ & $3$ & no & $32$\\
$x+x^{2}+x^{3}+x^{4}+x^{6}+x^{7}+x^{8}$ & $8$ & $8$ & $14$ & $2,3,4,5$ & no & $32$\\
$x+x^{2}+x^{3}+x^{6}+x^{8}$ & $8$ & $7$ & $8$ & $3$ & no & $32$\\
$x+x^{2}+x^{4}+x^{6}+x^{8}$ & $8$ & $10$ & $12$ & $1,8$ & no & $32$\\
$x+x^{2}+x^{3}+x^{4}+x^{5}+x^{7}+x^{8}$ & $8$ & $16$ & $14$ & $3,4,6,7,8,9,11,12$ & no & $16$\\
$x+x^{2}+x^{3}+x^{4}+x^{6}$ & $6$ & $6$ & $8$ & $2,3$ & no & $16$\\
$x+x^{2}+x^{3}+x^{4}+x^{8}$ & $8$ & $8$ & $12$ & $2,5$ & no & $16$\\
$x+x^{2}+x^{3}+x^{5}+x^{6}$ & $6$ & $6$ & $10$ & $2,3$ & no & $16$\\
$x+x^{2}+x^{4}+x^{5}+x^{7}$ & $7$ & $7$ & $7$ & $1,3,5$ & no & $16$\\
$x+x^{2}+x^{4}+x^{6}$ & $6$ & $7$ & $6$ & $1,3,5$ & no & $16$\\
$x+x^{2}+x^{5}+x^{6}+x^{7}$ & $7$ & $7$ & $7$ & $1,2,4,5$ & no & $16$\\
$x+x^{3}+x^{4}+x^{5}+x^{6}+x^{7}+x^{8}$ & $8$ & $14$ & $14$ & $1,3,5,6,7,8,10,12$ & no & $16$\\
$x+x^{3}+x^{4}+x^{6}+x^{7}$ & $7$ & $5$ & $7$ & $1,3$ & no & $16$\\
$x+x^{4}+x^{5}+x^{6}+x^{7}+x^{8}$ & $8$ & $14$ & $14$ & $4,6,7,9$ & no & $16$\\
$x+x^{4}+x^{5}+x^{7}+x^{8}$ & $8$ & $16$ & $14$ & $3,7,8,12$ & no & $16$\\
$x+x^{2}+x^{3}+x^{5}+x^{7}+x^{8}$ & $8$ & $10$ & $14$ & $2,3,4,5,6,7$ & no & $8$\\
$x+x^{2}+x^{3}+x^{8}$ & $8$ & $14$ & $12$ & $4,5,8,9$ & no & $8$\\
$x+x^{3}+x^{4}+x^{5}+x^{6}$ & $6$ & $6$ & $10$ & $1,2,3,4$ & no & $8$\\
$x+x^{3}+x^{4}+x^{5}+x^{7}$ & $7$ & $9$ & $7$ & $1,4,7$ & no & $8$\\
$x+x^{3}+x^{4}+x^{5}+x^{7}+x^{8}$ & $8$ & $10$ & $14$ & $1,3,4,5,6,8$ & no & $8$\\
$x+x^{3}+x^{4}+x^{8}$ & $8$ & $14$ & $12$ & $1,2,11,12$ & no & $8$\\
$x+x^{3}+x^{6}+x^{7}+x^{8}$ & $8$ & $8$ & $14$ & $1,3,4,6$ & no & $8$\\
$x+x^{4}+x^{5}+x^{6}$ & $6$ & $18$ & $10$ & $3,4,8,9,13,14$ & no & $8$\\
$x+x^{4}+x^{6}$ & $6$ & $5$ & $6$ & $2$ & no & $8$\\
$x+x^{4}+x^{7}$ & $7$ & $5$ & $7$ & $2$ & no & $8$\\
$x+x^{5}+x^{6}+x^{7}$ & $7$ & $7$ & $7$ & $2,4$ & no & $8$\\
$x+x^{6}+x^{8}$ & $8$ & $10$ & $12$ & $3,6$ & no & $8$\\
$x+x^{3}+x^{6}$ & $6$ & $4$ & $8$ & $1,2$ & no & $4$\\
$x+x^{3}+x^{8}$ & $8$ & $8$ & $12$ & $1,6$ & no & $4$\\
$x+x^{5}+x^{6}$ & $6$ & $10$ & $10$ & $2,4,5,7$ & no & $4$\\
$x+x^{7}+x^{8}$ & $8$ & $10$ & $14$ & $3,4,5,6$ & no & $4$
\end{tabular}
\end{center}

\begin{Proposition}[all classes of degree at most $8$]\label{C:C6:prop:count}
Among the $255$ polynomials $\bar\sigma\in xK[x]$ of degree $1\le N\le8$: $15$ are of the form $v+v^2$; $8$ have all partial quotients of degree~$1$
(Theorem~\ref{C:th:C1} applies); $110$ satisfy~(P) and have a gap, so Theorem~\ref{C:C6:th} applies (of degree $2,\dots,8$: $1,3,5,8,15,24,54$ classes); and $122$ have a
partial quotient of degree $\ge4$, so that the law~\eqref{C:eq:law} fails for every $\rho$ of the class, by Theorem~\ref{C:th:C2}(iii).
\end{Proposition}

\begin{proof}
A finite computation (program \texttt{m2certificate.sage} of~\cite{HanM2}, mode \texttt{proof}): for each $\bar\sigma$, test whether $\bar\sigma=v+v^2$; otherwise compute the
continued fraction of $\hat\psi$ exactly in $K(z)(\hat\psi)$ until a complete quotient repeats (Section~\ref{C:sec:C2}), which gives $P$; by Proposition~\ref{C:prop:pure} and
Remark~\ref{C:rem:pure} the degrees $\deg a_j$, $1\le j\le P+1$, give all of them.
\end{proof}

The table above contains only the $44$ classes with a gap met by the search. The next lemma and proposition show which of the $110$ classes contain a polynomial with
the law. Theorem~\ref{C:C6:th} is a linear system over~$K$ in the unknowns $u_i=\bar\tau_{2i+1}$ $(i\ge0)$, with infinitely many equations; only finitely many of them
are nontrivial for a given~$\tau$, but $\deg\tau$ is not bounded a priori. Fix $t$ and a class $\bar\sigma$ as in Theorem~\ref{C:C6:th}, and let $w=\operatorname{ord}_za$
($w\ge N$ by Proposition~\ref{C:prop:pure}). Let $\mathcal V$ be the list of the polynomials $q_c$, $R_c$ $(c\in\mathcal C)$, with the targets $\varepsilon_{q_c}=e_{c,0}$ and
$\varepsilon_{R_c}=e_{c,1}$. As $a=z^w\cdot(\text{unit})$ in $K[[z]]$, the ring $K[[z]]$ is a free $K[[a]]$-module with basis $1,z,\dots,z^{w-1}$. Let
$$
\Theta\colon K[[a]]^{\mathcal V}\to K[[z]],\qquad (A_v)_{v\in\mathcal V}\mapsto\sum_{v\in\mathcal V}A_v(a)\,v .
$$
Suppose that $\Theta$ has rank~$w$, and let $a^{d_1},\dots,a^{d_w}$ be its elementary divisors (Smith normal form over the discrete valuation ring $K[[a]]$);
put $d=\max_id_i$.

\begin{Lemma}\label{C:C6:lem:bound}
Suppose that $\Theta$ has rank~$w$. If some $\tau\in x\Z[x]$ gives the law~\eqref{C:eq:law} for $\rho=1+2^t(\bar\sigma+2\tau)$, then some $\tau$ with
$\bar\tau_{2i+1}=0$ for all $i\ge w(d+1)$ does.
\end{Lemma}

\begin{proof}
For $I\ge1$ let $(S_I)$ be the system of Theorem~\ref{C:C6:th} in the unknowns $u_0,\dots,u_{I-1}$, with $u_i=0$ for $i\ge I$. A solution of $(S_I)$ gives a $\tau$ with the
law, and it is also a solution of $(S_{I'})$ for every $I'\ge I$. The equations of $(S_I)$ are $\Lt(a^mv)=[\,m=0\,]\,\varepsilon_v$ $(v\in\mathcal V,\ m\ge0)$, and
$\Lt(1)=1$ if $\deg a_1\ge2$; those with $mw\ge I$ read $0=0$, and $\Lt(F)$ only depends on the coefficients of $z^0,\dots,z^{I-1}$ in~$F$. By linear algebra over~$K$,
$(S_I)$ has no solution if and only if some linear combination of its equations reads $0=1$, that is, if and only if there are $A\in K[a]^{\mathcal V}$ and
$\alpha\in K$ ($\alpha=0$ if $\deg a_1=1$) with
\begin{equation}\label{C:C6:eq:obstr}
\Theta(A)+\alpha\in z^IK[[z]]\qquad\text{and}\qquad\sum_{v\in\mathcal V}A_v(0)\,\varepsilon_v+\alpha=1 .
\end{equation}
Let $I_0=w(d+1)$, suppose that $(S_{I_0})$ has no solution, and take $A$, $\alpha$ as in~\eqref{C:C6:eq:obstr} with $I=I_0$. Write $\Theta=U\Delta W$, with $U$, $W$ invertible
over $K[[a]]$ and $\Delta$ the $w\times|\mathcal V|$ matrix with the diagonal $a^{d_1},\dots,a^{d_w}$, in the coordinates of the basis $1,\dots,z^{w-1}$. Every
$g\in a^dK[[z]]$ is in the image of~$\Theta$, since the coordinates of $U^{-1}g$ are divisible by every $a^{d_i}$. As $z^{I_0}K[[z]]=a^{d+1}K[[z]]$, we get
$\Theta(A)+\alpha=a\,\Theta(B')=\Theta(B)$ with $B=aB'\in aK[[a]]^{\mathcal V}$, so that $\Theta(A+B)+\alpha=0$ (in characteristic~$2$) and $(A+B)(0)=A(0)$. For every
$I\ge I_0$, the truncation of $A+B$ at a large degree in~$a$ satisfies~\eqref{C:C6:eq:obstr}, so $(S_I)$ has no solution. Hence, if $(S_I)$ has a solution for some~$I$,
then $(S_{I_0})$ has one.
\end{proof}

\begin{Proposition}\label{C:C6:prop:exist}
For $t=1$, and also for every $t\ge2$: among the $110$ classes of Proposition~\ref{C:C6:prop:count} with a gap, exactly $107$ contain a polynomial $\rho=1+2^t\sigma$ with
the law~\eqref{C:eq:law}; in each of them one can take $\sigma=\bar\sigma+2\tau$ with $\deg\tau\le35$. The three exceptions are
$x+x^2+x^4+x^7$, $x^2+x^4+x^6+x^7$, $x^3+x^5+x^6+x^7$ for $t=1$, and $x+x^2+x^4+x^7$, $x+x^4+x^6+x^7$, $x^3+x^5+x^6+x^7$ for $t\ge2$.
\end{Proposition}

\begin{proof}
For the $107$ classes, a solution of $(S_{18})$ is computed and checked against the conditions of Theorem~\ref{C:C6:th}. For the six exceptional pairs (class,~$t$),
$w=7$, the map $\Theta$ has rank~$7$ and the elementary divisors $1,1,1,1,1,1,a$, so $d=1$, and the system $(S_{14})$ has no solution; by Lemma~\ref{C:C6:lem:bound}
no $\tau$ gives the law. These are exact computations over $\F_2$ and $\F_2[[a]]$ (program \texttt{m2certificate.sage} of~\cite{HanM2}, mode \texttt{proof}; the elementary
divisors are obtained at the precision $a^{40}$, much larger than the valuations involved).
\end{proof}

\subsection{Five classes in closed form}\label{C:C6:sec:cor}

In each corollary the continued fraction is checked as follows: the periodic tail $\eta=[\,\overline{a_2,\dots,a_{P+1}}\,]$ satisfies the quadratic
equation obtained from $\eta=[a_2;a_3,\dots,a_{P+1},\eta]$, and $\xi=[0;a_1,\eta]=\eta/(a_1\eta+1)$ satisfies $\xi^2+\xi=\bar\sigma(1/z)$ modulo this equation, with
$|\xi|<1$; as in Example~\ref{C:ex:C2a}, $\xi=\hat\psi$. The values $D_c(\bar\sigma)$, $D_{c+P}(\bar\sigma)$ are computed by~\eqref{C:eq:D} from $q_j,p_j$ modulo $z^N$, which are
given. We write $\varepsilon=[\,t\ge2\,]$.

\begin{Corollary}[$\bar\sigma=x+x^3$]\label{C:C6:cor:a}
Let $\rho=1+2^t\sigma$, $\sigma\equiv x+x^3\pmod2$. Then $\nu_2(H_n(f))=tn+[\,n\equiv2,3\pmod5\,]$ for every $n\ge1$ if and only if, for every $m\ge0$,
$$
\sum_{l=0}^{2m+1}\binom{2m+1}{l}\bar\tau_{6m+2l+1}\equiv[\,m=0\,]\,\varepsilon\pmod2 .
$$
For $m=0,1$: $\bar\tau_1+\bar\tau_3=\varepsilon$ and $\bar\tau_7+\bar\tau_9+\bar\tau_{11}+\bar\tau_{13}=0$.
\end{Corollary}

\begin{proof}
$\hat\psi=[0;z+1,\overline{z^3,z,z}\,]$ (Example~\ref{C:ex:C2a}; $\eta^2+z^3\eta+z^2+1=0$), $P=3$, $a=z^3(1+z)^2$, $\mathcal C=\{1\}$, $j=0$ is not a gap,
$q_1=R_1=1+z$. Modulo $z^3$: $q_1\equiv q_4\equiv1+z$, $p_1=1$, $p_4\equiv z$. With $\pa F{\bar\sigma}=F_0+F_2$: $\tfrac12\pa{Q^2}{\bar\sigma}=\tfrac12(1+1)=1$,
$\pa{qq\od}{\bar\sigma}=\pa{z+z^2}{\bar\sigma}=1$, $\pa{p^2}{\bar\sigma}=1$ for $p=1$ and for $p\equiv z$. So $D_1(\bar\sigma)=D_4(\bar\sigma)=[\,t=1\,]$ and
$e_{1,0}=e_{1,1}=\varepsilon$. Finally $a^mq_1=a^mR_1=z^{3m}(1+z)^{2m+1}$, and $\Lt\bigl(z^{3m}(1+z)^{2m+1}\bigr)=\sum_l\binom{2m+1}l\bar\tau_{6m+2l+1}$.
\end{proof}

\begin{Example}
$\rho=1+2x+2x^3$ ($t=1$, $\tau=0$): 
$$
H_1,\dots,H_8:\quad 2,\ 8,\ -112,\ -848,\ 14304,\ -234304,\ -17500416,\ -293656064,
$$
 and $\nu_2(H_n)-n$ is
$0,1,1,0,0,0,1,1,0,0$ for $n\le10$. $\rho=1+4x+12x^3$ ($t=2$, $\sigma=x+3x^3$, $\bar\tau_3=1$): 
$$
H_1,\dots,H_4:\quad 4,\ 96,\ -14976,\ -435456,
$$
 and
$\nu_2(H_n)-2n$ is $0,1,1,0,0,0,1,1,0,0$. For $\rho=1+2x+6x^3$ the condition $m=0$ fails, and $\nu_2(H_n)-n$ is $0,2,2,0,0,0,2,2,0,0$.
\end{Example}

\begin{Corollary}[$\bar\sigma=x+x^2+x^4$]\label{C:C6:cor:b}
Let $\rho=1+2^t\sigma$, $\sigma\equiv x+x^2+x^4\pmod2$. Then $\nu_2(H_n(f))=tn+[\,n\equiv2\pmod4\,]$ for every $n\ge1$ if and only if
$$
\bar\tau_3=\varepsilon\qquad\text{and}\qquad\bar\tau_{8m+3}=0\quad(m\ge1),
$$
that is, $\sigma_3\equiv2\varepsilon\pmod4$ and $\sigma_{8m+3}\equiv0\pmod4$ for $m\ge1$.
\end{Corollary}

\begin{proof}
$\hat\psi=[0;z,\overline{z^2,z+1,z+1}\,]$: here $z^2\eta^2+z^4\eta+z^3+z^2+1=0$. $P=3$, $a=z^4$, $\mathcal C=\{1\}$, $j=0$ is not a gap, $q_1=R_1=z$. Modulo $z^4$:
$q_1\equiv q_4\equiv z$, $p_1=1$, $p_4\equiv1+z$. With $\pa F{\bar\sigma}=F_0+F_1+F_3$: $Q^2\equiv z^2$ and $qq\od\equiv z^2$ give $0$, and $\pa{p^2}{\bar\sigma}=1$ for
both $p$. So $e_{1,0}=e_{1,1}=\varepsilon$, and $\Lt(a^mz)=\Lt(z^{4m+1})=\bar\tau_{8m+3}$. As $\bar\sigma_3=0$, $\bar\tau_3=(\sigma_3/2)\bmod2$.
\end{proof}

\begin{Example}
$\rho=1+2x+2x^2+2x^4$ ($t=1$): 
$$
H_1,\dots,H_8:\quad 2,\ -8,\ -8,\ 848,\ 6240,\ -609920,\ 16670336,\ 372715776,
$$
 $\nu_2(H_n)-n$ is $0,1,0,0,0,1,0,0,0,1$.
$\rho=1+4x+4x^2+8x^3+4x^4$ ($t=2$, $\bar\tau_3=1$): 
$$
H_1,\dots,H_4:\quad 4,\ 32,\ -4160,\ -1792,
$$
 $\nu_2(H_n)-2n$ is $0,1,0,0,0,1,0,0,0,1$. For
$\rho=1+2x+2x^2+4x^3+2x^4$ ($t=1$, $\bar\tau_3=1$) the law fails, and even $H_2=0$.
\end{Example}

\begin{Corollary}[$\bar\sigma=x+x^3+x^4$]\label{C:C6:cor:c}
Let $\rho=1+2^t\sigma$, $\sigma\equiv x+x^3+x^4\pmod2$. Then $\nu_2(H_n(f))=tn+[\,n\equiv2,4\pmod6\,]$ for every $n\ge1$ if and only if
$$
\bar\tau_1+\bar\tau_3=\varepsilon,\qquad \bar\tau_{12m+1}=\bar\tau_{12m+3}\quad(m\ge1),\qquad \bar\tau_{12m+7}=0\quad(m\ge0).
$$
\end{Corollary}

\begin{proof}
$\hat\psi=[0;z+1,\overline{z^2+z,z^2+z,z,z}\,]$: here $(z^2+z+1)\eta^2+z^4\eta+z^3+z+1=0$. $P=4$, $a=z^6$, $\mathcal C=\{1,2\}$, $j=0$ is not a gap;
$q_1=R_2=1+z$, $q_2=R_1=1+z+z^3$. Modulo $z^4$: $q_1\equiv q_6\equiv1+z$, $q_2\equiv q_5\equiv1+z+z^3$, $p_1=1$, $p_5\equiv1+z^2+z^3$, $p_2=z+z^2$, $p_6\equiv z$.
With $\pa F{\bar\sigma}=F_0+F_2+F_3$: for $q\equiv1+z$, $\tfrac12\pa{Q^2}{\bar\sigma}=1$ and $\pa{qq\od}{\bar\sigma}=\pa{z+z^2}{\bar\sigma}=1$; for $q\equiv1+z+z^3$,
$Q^2\equiv1+2z+z^2+2z^3$ gives $\tfrac12\cdot4=0$ and $qq\od\equiv z+z^2+z^3$ gives $0$; and $\pa{p^2}{\bar\sigma}=1$ for the four values of~$p$. So all
$e_{c,i}=\varepsilon$. The conditions~\eqref{C:C6:eq:cond} are $\Lt(z^{6m}(1+z))=\bar\tau_{12m+1}+\bar\tau_{12m+3}$ and
$\Lt(z^{6m}(1+z+z^3))=\bar\tau_{12m+1}+\bar\tau_{12m+3}+\bar\tau_{12m+7}$, both equal to $[\,m=0\,]\varepsilon$ (for $c=1$ and $c=2$ alike).
\end{proof}

\begin{Example}
$\rho=1+2x+2x^3+2x^4$ ($t=1$, $\tau=0$): 
$$
H_1,\dots,H_8:\quad 2,\ 8,\ -88,\ -352,\ 11808,\ 104256,\ -4224384,\ -64489984,
$$
 $\nu_2(H_n)-n$ is
$0,1,0,1,0,0,0,1,0,1$. For $\rho=1+2x+2x^3+2x^4+4x^7$ ($\bar\tau_7=1$) the law fails: $\nu_2(H_n)-n$ is $0,1,0,2,0,0,0,5,0,1$.
\end{Example}

\begin{Corollary}[$\bar\sigma=x^2+x^3+x^4$]\label{C:C6:cor:d}
Let $\rho=1+2^t\sigma$, $\sigma\equiv x^2+x^3+x^4\pmod2$. Then $\nu_2(H_n(f))=tn+[\,n\equiv1,5\pmod6\,]$ for every $n\ge1$ if and only if
$$
\bar\tau_1=1,\qquad \bar\tau_{12m+1}=0\quad(m\ge1),\qquad \bar\tau_{12m+7}=\bar\tau_{12m+9}\quad(m\ge0);
$$
in particular $\sigma_1\equiv2\pmod4$. The condition does not depend on~$t$.
\end{Corollary}

\begin{proof}
$\hat\psi=[0;z^2+z+1,\overline{z,z,z^2+z,z^2+z}\,]$: here $(z^3+z+1)\eta^2+z^4\eta+z^2+z+1=0$. $P=4$, $a=z^6$, $\mathcal C=\{3,4\}$, and $j=0$ is a gap, which gives
$\bar\tau_1=1$. $q_3=z^4+z^3+1$, $q_4=z^6+z^4+z^3+1$, $R_3=R_4=1$. Modulo $z^4$: $q_3\equiv q_4\equiv1+z^3$, $q_7\equiv q_8\equiv1$, $p_3\equiv1+z^2$, $p_4\equiv z^2+z^3$,
$p_7\equiv1$, $p_8\equiv0$. With $\pa F{\bar\sigma}=F_1+F_2+F_3$: for $q\equiv1+z^3$, $\tfrac12\pa{Q^2}{\bar\sigma}=1$ and $\pa{qq\od}{\bar\sigma}=\pa{z^3}{\bar\sigma}=1$; for $q\equiv1$
both are~$0$; and $\pa{p^2}{\bar\sigma}=0$ for the four values of $p$ ($p^2\equiv1$ or $0$ modulo $z^4$). So all $D(\bar\sigma)=0$ and $e_{c,i}=1$. The conditions are
$\Lt(z^{6m})=\bar\tau_{12m+1}=[\,m=0\,]$ ($R_c=1$), $\Lt(z^{6m}q_3)=\bar\tau_{12m+1}+\bar\tau_{12m+7}+\bar\tau_{12m+9}=[\,m=0\,]$, and
$\Lt(z^{6m}q_4)=\bar\tau_{12m+1}+\bar\tau_{12m+7}+\bar\tau_{12m+9}+\bar\tau_{12m+13}=[\,m=0\,]$; the last one follows from the others.
\end{proof}

\begin{Example}
$\rho=1+4x+2x^2+2x^3+2x^4$ ($t=1$, $\tau=x$): 
$$
H_1,\dots,H_8:\quad 4,\ 36,\ -2248,\ -50096,\ 5837504,\ -653539264,\ -345411504384,\ -28917570398976,
$$

$\nu_2(H_n)-n$ is $1,0,0,0,1,0,1,0,0,0$. For $\rho=1+2x^2+2x^3+2x^4$ ($\bar\tau_1=0$) the law fails: $H_1=0$.
\end{Example}

\begin{Corollary}[$\bar\sigma=x+x^2+x^3+x^4$]\label{C:C6:cor:e}
Let $\rho=1+2^t\sigma$, $\sigma\equiv x+x^2+x^3+x^4\pmod2$. Then $\nu_2(H_n(f))=tn+[\,n\equiv3,4,6,7\pmod{10}\,]$ for every $n\ge1$ if and only if, for every
$m\ge0$,
\begin{gather*}
\sum_{l=0}^m\binom ml\bigl(\bar\tau_{12m+8l+1}+\bar\tau_{12m+8l+3}+\bar\tau_{12m+8l+5}\bigr)\equiv0\pmod2,\\
\sum_{l=0}^m\binom ml\bigl(\bar\tau_{12m+8l+7}+\bar\tau_{12m+8l+11}\bigr)\equiv0\pmod2 .
\end{gather*}
For $m=0$: $\bar\tau_1+\bar\tau_3+\bar\tau_5=0$ and $\bar\tau_7=\bar\tau_{11}$. The condition does not depend on~$t$.
\end{Corollary}

\begin{proof}
$\hat\psi=[0;z,\overline{z+1,u,u,z+1,z+1,z+1}\,]$ with $u=z^3+z^2+z+1$: here $z^2(z+1)\eta^2+z^4\eta+(z^2+1)(z+1)=0$. $P=6$, $a=z^6(1+z)^4=z^6(1+z^4)$,
$\mathcal C=\{2,3\}$, $j=0$ is not a gap; $q_2=R_3=1+z+z^2$, $q_3=R_2=1+z+z^2+z^3+z^5$. Modulo $z^4$: $q_2\equiv q_9\equiv1+z+z^2$, $q_3\equiv q_8\equiv1+z+z^2+z^3$,
$p_2=1+z$, $p_8\equiv1+z+z^2+z^3$, $p_3\equiv0$, $p_9\equiv z^2$. With $\pa F{\bar\sigma}=F_0+F_1+F_2+F_3$:
for $q\equiv1+z+z^2$, $Q^2\equiv1+2z+3z^2+2z^3$ gives $\tfrac12\cdot8=0$ and $qq\od\equiv z+z^2+z^3$ gives $1$; for $q\equiv1+z+z^2+z^3$, $Q^2\equiv1+2z+3z^2+4z^3$ gives
$\tfrac12\cdot10=1$ and $qq\od\equiv z+z^2$ gives $0$; and $p^2\equiv1+z^2$, $1+z^2$, $0$, $0$ give $\pa{p^2}{\bar\sigma}=0$. So all $D(\bar\sigma)=1$ and $e_{c,i}=0$.
The conditions are $\Lt\bigl(z^{6m}(1+z^4)^mq_2\bigr)=0$ and $\Lt\bigl(z^{6m}(1+z^4)^mq_3\bigr)=0$; the second minus the first is
$\Lt\bigl(z^{6m}(1+z^4)^m(z^3+z^5)\bigr)=0$. Expanding $(1+z^4)^m=\sum_l\binom mlz^{4l}$ gives the two sums.
\end{proof}

\begin{Example}
$\rho=1+2x+2x^2+2x^3+2x^4$ ($t=1$, $\tau=0$): 
$$
H_1,\dots,H_8:\quad 2,\ -4,\ 16,\ 96,\ 32,\ -2944,\ 14592,\ 124672,
$$
 $\nu_2(H_n)-n$ is $0,0,1,1,0,1,1,0,0,0$
(Example~\ref{C:ex:C2b}). For $\rho=1+6x+2x^2+2x^3+2x^4$ ($\bar\tau_1=1$, so the first sum is $1$ for $m=0$) the law fails: $\nu_2(H_n)-n$ is $0,0,5,4,0,2,2,0,0,0$.
\end{Example}

\begin{Remark}
For $\bar\sigma=x^m$, $m=2,3$, Theorem~\ref{C:C6:th} gives back Theorem~\ref{C:th:C3}: $P=1$, $a=z^m$, $j=0$ is a gap, $\mathcal C=\{1\}$, $q_1=1+z^m$, $R_1=1$, all
$D(\bar\sigma)=0$; condition (a) is $\bar\tau_1=1$, and \eqref{C:C6:eq:cond} gives $\bar\tau_{2mk+1}=0$ for $k\ge1$.
\end{Remark}

\section{Method C7: \texorpdfstring{$\rho\equiv1+x$ modulo $4$}{rho = 1+x mod 4}, slope \texorpdfstring{$t\ge2$}{t >= 2}}\label{C:sec:C7}

This section extends Section~\ref{C:sec:C4} (Theorems~\ref{C:C4:th:main} and~\ref{C:C4:th:b}) to the slope $t\ge2$. The proofs follow those of Section~\ref{C:sec:C4} and give only the changes.

\subsection{The theorems}\label{C:C7:sec:results}

Let $t\ge2$ and
\begin{equation}\label{C:C7:eq:rho}
\rho=1+x+2^t\kappa,\qquad\kappa=\sum_{i\ge1}\kappa_ix^i\in x\Z[x],\quad\bar\kappa\ne0,\qquad f=\frac{G-1}x,\qquad H_n=H_n(f).
\end{equation}
So $\rho\equiv1+x\pmod4$ and $t$ is the smallest $2$-adic valuation of the coefficients of $\rho-1-x$. Put $\mu=\kappa/(1+x)$, so that $\rho=(1+x)(1+2^t\mu)$, and let $\psi\in xK[[x]]$,
$K=\F_2$, be the solution of $\psi+\psi^2=\bar\mu$. Everything else is as in Section~\ref{C:C4:sec:results}: $w=z^2+z$; $w\hat\psi=[a_0;a_1,a_2,\dots]$ with $a_0$ as in \eqref{C:C4:eq:omega}; $u=w\hat\psi-a_0$; the
convergents $p_j/q_j$ of $u$, $s_j=\deg q_j$, $P_j=p_j+a_0q_j$, $Q_j$ the $0$-$1$ lift of $q_j$; the gaps; and $\delta$ of \eqref{C:C4:eq:delta}. (For $t=1$ this is the setting of Theorem~\ref{C:C4:th:main}.)

\begin{MTheorem}\label{C:C7:th}
Let $\rho$ be as in \eqref{C:C7:eq:rho}, with $t\ge2$, and suppose that $\psi$ is not rational.
\begin{enumerate}
\item[(i)] $\nu_2(H_n)=t(n-1)$ if $n-1$ is one of the $s_j$, and $\nu_2(H_n)\ge t(n-1)+1$ if $n-1$ is a gap. The sequence $(a_j)$ is ultimately periodic.
\item[(ii)] Let $\lambda\in xK[[x]]$ be the solution of
\begin{equation}\label{C:C7:eq:lambda}
\lambda+\lambda^2=\delta(\mu)+\bar\mu\,\psi^2 .
\end{equation}
Let $j\ge0$ with $d=\deg a_{j+1}\ge2$. Then there is $D_j\in\{0,1\}$ with
\begin{equation}\label{C:C7:eq:D}
2D_j\equiv\Res\Bigl(Q_j^2\,\frac{z^2(z-1)}{z+1}\,\hat\kappa\Bigr)+P_j(1)-P_j(0)+2\Res\bigl(q_j^2\,w\,\hat\lambda\bigr)\pmod4 .
\end{equation}
For $n-1=s_j+1$ and $n-1=s_j+d-1$: $\nu_2(H_n)=t(n-1)+1$ if $D_j=1$, and $\nu_2(H_n)\ge t(n-1)+2$ if $D_j=0$. For $s_j+2\le n-1\le s_j+d-2$: $\nu_2(H_n)\ge t(n-1)+2$.
\item[(iii)] The law
\begin{equation}\label{C:C7:eq:law}
\nu_2(H_n)=t(n-1)+[\,n-1\text{ is a gap}\,]\qquad(n\ge1)
\end{equation}
holds if and only if $\deg a_j\le3$ for every $j\ge1$ and $D_j=1$ for every $j\ge0$ with $\deg a_{j+1}\ge2$. When it holds, $H_n\ne0$ for every $n\ge1$.
\end{enumerate}
\end{MTheorem}

Compared with Theorem~\ref{C:C4:th:main} ($t=1$): the slope is $t$; in \eqref{C:C7:eq:D} the term $3P_j(1)$ becomes $P_j(1)$; and $\lambda$ has the extra term $\bar\mu\psi^2$ in \eqref{C:C7:eq:lambda}.

\begin{MTheoremSeven}\label{C:C7:th:b}
In Theorem~\ref{C:C7:th} let $\kappa=\kappa^{(0)}+2\tau$ with $\kappa^{(0)}\in\{x^2,\ x+x^2+x^3\}$ and $\tau=\sum_{i\ge1}\tau_ix^i\in x\Z[x]$. Let $S_k$ and
$R=y+y^3+\sum_{i\ge1}\bar\tau_i\,yS_{i-2}(y)$ be as in \eqref{C:C4:eq:R}, and put $\varepsilon=1$ if $\kappa^{(0)}=x^2$, $\varepsilon=0$ if $\kappa^{(0)}=x+x^2+x^3$. Then $\nu_2(H_n)=t(n-1)$ for $n$ odd,
$\nu_2(H_n)\ge t(n-1)+1$ for $n$ even, and
$$
\nu_2(H_n)=t(n-1)+[\,n\text{ even}\,]\ \text{ for every }n\ge1\iff R+\varepsilon y^2=g+g^2\text{ for some odd }g\in yK[y],
$$
that is, writing $R'=R+\varepsilon y^2=\sum_mR'_my^m$: $R'_{2m}=R'_m$ for $m$ odd and $R'_{4m}=0$ for $m\ge1$. Under this condition $H_n\ne0$ for every $n\ge1$.
\end{MTheoremSeven}

For $\kappa^{(0)}=x+x^2+x^3$ the condition is the same as in Theorem~\ref{C:C4:th:b} ($t=1$); for $\kappa^{(0)}=x^2$ it differs by the term $y^2$.

\begin{Corollary}\label{C:C7:cor}
In Theorem~\ref{C:C7:th:b} let $\deg\rho\le6$. The law $\nu_2(H_n)=t(n-1)+[\,n\text{ even}\,]$ $(n\ge1)$ holds if and only if $\bar\tau_4=1$, $\bar\tau_5=\bar\tau_6=0$, and
$$
\bar\tau_3=\bar\tau_1\quad\text{if }\kappa^{(0)}=x^2,\qquad\bar\tau_3=1+\bar\tau_1\quad\text{if }\kappa^{(0)}=x+x^2+x^3 .
$$
That is, $\rho\equiv1+x+2^t\kappa^{(0)}+2^{t+1}(\bar\tau_1x+\bar\tau_2x^2+\bar\tau_3x^3+x^4)\pmod{2^{t+2}}$ with these $\bar\tau_3$ and $\bar\tau_2$ free.
\end{Corollary}

\noindent\emph{Reach.} The search found $28$ polynomials with $\rho\equiv1+x\pmod2$, $t\ge2$, and a law of slope $t$ and excess $1$ (all with $t=2$); $20$ have $\kappa^{(0)}=x^2$
and $8$ have $\kappa^{(0)}=x+x^2+x^3$, all of degree at most $4$. All $28$ satisfy the condition of Corollary~\ref{C:C7:cor}, which therefore proves them.

\subsection{Proof of Theorem~\ref{C:C7:th}}

\begin{Lemma}\label{C:C7:lem:gamma}
$G=(1+2^t\gamma)/(1-x)$, where $\gamma\in x\Z[[x]]$ satisfies $\gamma=\mu+\gamma(x^2)+2^t\mu\,\gamma(x^2)$, and $\bar\gamma=\psi$.
\end{Lemma}

\begin{proof}
As for Lemma~\ref{C:C4:lem:gamma}: $B=(1-x)G$ satisfies $B(x)=(1+2^t\mu)B(x^2)$, so $B=\prod_k(1+2^t\mu(x^{2^k}))=1+2^t\gamma$.
\end{proof}

\begin{Proposition}\label{C:C7:prop:graft}
Let $c_1=1+2^t\kappa_1$, the coefficient of $x$ in $\rho$. There is $\Phi\in\Z_2[[x]]$ with
\begin{equation}\label{C:C7:eq:HPhi}
H_n=c_1^n\,2^{t(n-1)}H_{n-1}(\Phi)\qquad(n\ge1),
\end{equation}
and a polynomial $A\in\Z_2[z]$ of degree at most $1$ with
\begin{equation}\label{C:C7:eq:Phi}
\widehat{x\Phi}\equiv A+c_1(z^2-z)\hat\gamma\pmod4 .
\end{equation}
\end{Proposition}

\begin{proof}
As in Proposition~\ref{C:C4:prop:graft}, $f=c_1/(1+bx-x^2F_1)$ with $b\in\Z_2$, $F_1\in\Z_2[[x]]$, and, by Lemma~\ref{C:C7:lem:gamma}, $G-1=(x+2^t\gamma)/(1-x)$. Multiplying by $x^{-1}$ and putting $x=1/z$,
$$
z+b-\widehat{xF_1}=c_1\frac{z-1}{1+2^tz\hat\gamma}=c_1(z-1)-2^tc_1(z^2-z)\hat\gamma+2^{2t}X,\qquad X=c_1(z-1)\frac{z^2\hat\gamma^2}{1+2^tz\hat\gamma},
$$
where $X$ converges $2$-adically. As $\widehat{xF_1}$ has no polynomial part, the polynomial $z+b-c_1(z-1)$ is the polynomial part of $2^tc_1(z^2-z)\hat\gamma-2^{2t}X$, hence divisible by $2^t$.
So $\widehat{xF_1}=2^t\widehat{x\Phi}$ with $\widehat{x\Phi}=A+c_1(z^2-z)\hat\gamma-2^tX$ and $A=(z+b-c_1(z-1))/2^t$. Thus $F_1=2^t\Phi$, \eqref{C:C7:eq:Phi} holds since $t\ge2$, and by
Lemma~\ref{C:lem:graft}, $H_n=c_1^nH_{n-1}(2^t\Phi)=c_1^n2^{t(n-1)}H_{n-1}(\Phi)$.
\end{proof}

\emph{Part (i).} Modulo $2$, \eqref{C:C7:eq:Phi} gives $\widehat{x\bar\Phi}=\bar A+w\hat\psi$, so $\widehat{x\bar\Phi}=u$ exactly as in \eqref{C:C4:eq:u}, and the proof of Theorem~\ref{C:C4:th:main}(i) Section~\ref{C:C4:sec:proof} applies
word for word (Lemma~\ref{C:lem:hank2}, equation \eqref{C:C4:eq:uquad}, Lemma~\ref{C:lem:p94per}). With \eqref{C:C7:eq:HPhi}, $\nu_2(H_n)=t(n-1)+\nu_2(H_{n-1}(\Phi))$.

\begin{Lemma}\label{C:C7:lem:lambda}
Let $\tilde\psi\in x\Z[[x]]$ be the solution of $\tilde\psi-\tilde\psi^2=\mu$. Then $\gamma=\tilde\psi+2\lambda_0$ with $\lambda_0\in x\Z[[x]]$, and $\lambda=\bar\lambda_0$ satisfies \eqref{C:C7:eq:lambda}.
\end{Lemma}

\begin{proof}
As $t\ge2$, Lemma~\ref{C:C7:lem:gamma} gives $\gamma\equiv\mu+\gamma(x^2)\pmod4$. Insert $\gamma=\tilde\psi+2\lambda_0$, with $\tilde\psi(x^2)\equiv\tilde\psi^2+2\delta(\tilde\psi)$ and
$\lambda_0(x^2)\equiv\lambda^2\pmod2$:
$$
\tilde\psi+2\lambda\equiv\mu+\tilde\psi^2+2\delta(\tilde\psi)+2\lambda^2\pmod4 .
$$
As $\mu+\tilde\psi^2=\tilde\psi$, this is $\lambda+\lambda^2=\delta(\tilde\psi)$. In the proof of Lemma~\ref{C:C4:lem:lambda} it is shown that $\delta(\mu)=\delta(\tilde\psi)+\psi^2\bar\mu$; hence \eqref{C:C7:eq:lambda}.
\end{proof}

\emph{The value at the first gap.} Let $j\ge0$ with $d=\deg a_{j+1}\ge2$, and $q,Q,s,e$ as in \eqref{C:C4:eq:e}. By Lemma~\ref{C:lem:gap} applied to $\Phi$ and by \eqref{C:C7:eq:Phi},
$H_{s+1}(\Phi)\equiv c_1\Lambda\equiv\Lambda\pmod4$ with $\Lambda=\Res\bigl(Q^2(z^2-z)\hat\gamma\bigr)$, which is even. Put $Y=(z^2-z)\hat{\tilde\psi}$. By Lemma~\ref{C:C7:lem:lambda},
$(z^2-z)\hat\gamma\equiv Y+2w\hat\lambda\pmod4$, so
$$
\Lambda\equiv\Res(Q^2Y)+2\Res(q^2w\hat\lambda)\pmod4 .
$$
In Section~\ref{C:C4:sec:proof} (``The first term''), using only $\tilde\psi-\tilde\psi^2=\mu$, $\hat\mu=z\hat\kappa/(z+1)$ and \eqref{C:C4:eq:e}, it is shown that
$\Res(Q^2Y)\equiv\Res\bigl(Q^2\frac{z^2(z-1)}{z+1}\hat\kappa\bigr)+P_j(1)-P_j(0)\pmod4$. So $\Lambda$ is congruent to the right side of \eqref{C:C7:eq:D}; it is even, so $D_j$ exists and
$H_{s_j+1}(\Phi)\equiv2D_j\pmod4$. (In Theorem~\ref{C:C4:th:main} there is one more term, $2P_j(1)$, coming from $-2z^2(z-1)\hat\gamma^2$ in \eqref{C:C4:eq:Phi}; here it is multiplied by $2^t$.)

\emph{End of the proof.} (ii) and (iii) follow as in Section~\ref{C:C4:sec:proof} (``End of the proof''), from Lemma~\ref{C:lem:mod4} and $\nu_2(H_n)=t(n-1)+\nu_2(H_{n-1}(\Phi))$. \qed

\subsection{Proof of Theorem~\ref{C:C7:th:b} and of Corollary~\ref{C:C7:cor}}

\subsubsection{The continued fraction}
The continued fraction depends only on $\bar\mu=\bar\kappa/(1+x)$, which is the same as in Theorem~\ref{C:C4:th:b}. So, by Section~\ref{C:C4:sec:b}, $\psi$ is not rational,
$$
u=[0;w,w,w,\dots],\qquad s_j=2j,\qquad q_j=F_j(w),\quad p_j=F_{j-1}(w),
$$
with $F_{-1}=0$, $F_0=1$, $F_{j+1}=wF_j+F_{j-1}$; $a_0=1$ if $\kappa^{(0)}=x^2$ and $a_0=z$ if $\kappa^{(0)}=x+x^2+x^3$; the gaps are the odd integers. By Theorem~\ref{C:C7:th}(i),(iii), $\nu_2(H_n)=t(n-1)$ for
$n$ odd, $\nu_2(H_n)\ge t(n-1)+1$ for $n$ even, and the law holds if and only if $D_j=1$ for every $j\ge0$. Moreover $u^2+wu=1$; with $y=1/w$ this is $u=y+yu^2$, so
\begin{equation}\label{C:C7:eq:u}
u=\sum_{k\ge1}y^{2^k-1}\in yK[[y]],\qquad u^2=1+u/y .
\end{equation}

\subsubsection{The value \texorpdfstring{$D_j$}{Dj}}

\begin{Lemma}\label{C:C7:lem:DT}
In both cases, $D_j=[\,j\text{ even}\,]+\Res(q_j^2z^2\hat\tau)+\Res(q_j^2w\hat\lambda)$ in $\F_2$.
\end{Lemma}

\begin{proof}
As in Lemma~\ref{C:C4:lem:DT}, the part $2\tau$ of $\kappa$ contributes $2\Res(q_j^2z^2\hat\tau)$ to \eqref{C:C7:eq:D}, and the residue for $\kappa^{(0)}$ is $\equiv2[\,j\text{ even}\,]$ if
$\kappa^{(0)}=x^2$ and $\equiv[\,j\text{ even}\,]$ if $\kappa^{(0)}=x+x^2+x^3$ (modulo $4$). By Lemma~\ref{C:C4:lem:DT}, $P_j(0)=P_j(1)=1$ in the first case and $P_j(0)=[\,j\text{ odd}\,]$, $P_j(1)=1$ in the
second. So the sum of the first three terms of \eqref{C:C7:eq:D} is $2[\,j\text{ even}\,]+0$, resp.\ $[\,j\text{ even}\,]+1-[\,j\text{ odd}\,]=2[\,j\text{ even}\,]$, modulo $4$.
\end{proof}

With $T=\bar\tau/(1+x)$, $\lambda_1=\lambda+T$, the trace $\Tr$ and $\Res_w$ of Lemma~\ref{C:C4:lem:trace}, and $w\hat T=z^2\hat\tau$:
\begin{equation}\label{C:C7:eq:D1}
D_j=[\,j\text{ even}\,]+\Res_w\bigl(F_j^2\,w\Tr\hat\lambda_1\bigr).
\end{equation}

\begin{Lemma}\label{C:C7:lem:L}
Put $L=\Tr\hat\lambda_1+y^2+y$. Then $L\in yK[[y]]$, $D_j=\Res_w(F_j^2wL)$ for $j\ge0$, and
$$
L+L^2=R+E,\qquad E=\Tr\bigl(\hat{\bar\mu}\,\hat\psi^2\bigr)=\begin{cases}0&\text{if }\kappa^{(0)}=x^2,\\ y^2+y^4+(y^2+y^3)u&\text{if }\kappa^{(0)}=x+x^2+x^3 .\end{cases}
$$
\end{Lemma}

\begin{proof}
By \eqref{C:C7:eq:lambda}, $\lambda_1+\lambda_1^2=\delta(\mu)+T+T^2+\bar\mu\psi^2$. In the proof of Lemma~\ref{C:C4:lem:L} it is shown that $\Tr$ of $\delta(\mu)+T+T^2$ is $\Tr\hat T+y^3+y^4$ and that
$\Tr\hat T+y^3+y^4+(y^2+y)+(y^2+y)^2=R$. As $\Tr$ is additive and commutes with squaring, $L+L^2=R+E$ with $E=\Tr(\hat{\bar\mu}\hat\psi^2)$. Also
$\Res_w(F_j^2w(y^2+y))=F_j(0)^2=[\,j\text{ even}\,]$; with \eqref{C:C7:eq:D1} this gives $D_j=\Res_w(F_j^2wL)$. As in Lemma~\ref{C:C4:lem:L}, $L\in yK[[y]]$.

\emph{The value of $E$.} Recall $\Tr h=h_1$ if $h=h_0+zh_1$ with $h_0,h_1\in K((y))$ (proof of Lemma~\ref{C:C4:lem:trace}), and $z^2=z+w$. As $\psi^2+\psi=\bar\mu$,
$E=\Tr(\hat\psi^3+\hat\psi^4)=\Tr(\hat\psi^3)+(\Tr\hat\psi)^4$.

If $\kappa^{(0)}=x^2$, then $a_0=1$ and $\hat\psi=y(u+1)\in K((y))$; so every power of $\hat\psi$ has trace $0$, and $E=0$.

If $\kappa^{(0)}=x+x^2+x^3$, then $a_0=z$ and $\hat\psi=h_0+zh_1$ with $h_0=uy$, $h_1=y$. Then $\hat\psi^2=(h_0^2+wh_1^2)+zh_1^2$, and
$$
\hat\psi^3=(h_0+zh_1)\bigl((h_0^2+wh_1^2)+zh_1^2\bigr),\qquad \Tr\hat\psi^3=h_1(h_0^2+wh_1^2)+h_0h_1^2+h_1^3=u^2y^3+y^2+uy^3+y^3 .
$$
By \eqref{C:C7:eq:u}, $u^2y^3=uy^2+y^3$, so $\Tr\hat\psi^3=u(y^2+y^3)+y^2$; and $(\Tr\hat\psi)^4=y^4$.
\end{proof}

\subsubsection{End of the proof}
Let $\ell_m=[y^{2m+2}]L$. As $F_j^2=F_j(w^2)$ and $\Res_w(w^{2m}\,wL)=\ell_m$, Lemma~\ref{C:C7:lem:L} gives $D_j=\sum_m[W^m]F_j(W)\,\ell_m$. Since $\sum_{j\ge0}F_j(W)Y^j=1/(1+WY+Y^2)$ and
$1/(1+WY+Y^2)=\sum_mW^mY^m/(1+Y)^{2m+2}$,
$$
\sum_{j\ge0}D_jY^j=\sum_{m\ge0}\ell_m\frac{Y^m}{(1+Y)^{2m+2}} .
$$
So $D_j=1$ for all $j$ if and only if this equals $1/(1+Y)$, that is, with $V=Y/(1+Y)^2$, if and only if $\sum_m\ell_mV^m=1+Y$. From $V(1+Y^2)=Y$ we get $Y=V+VY^2$, whose solution
in $VK[[V]]$ is $Y=\sum_{k\ge1}V^{2^k-1}$; as $V$ has order $1$ in $Y$, the $\ell_m$ are determined: $\ell_0=1$, $\ell_{2^k-1}=1$ $(k\ge1)$, and $\ell_m=0$ otherwise. In other
words, the even part of $L$ must be $\sum_{k\ge1}y^{2^k}=\theta+y$, where $\theta=\sum_{k\ge0}y^{2^k}$, $\theta+\theta^2=y$.

So the law holds if and only if $L=g+\theta+y$ with $g\in yK[[y]]$ odd. Then $L+L^2=g+g^2+y^2$. Conversely, if $L+L^2=g+g^2+y^2$ with $g$ odd, then $g+\theta+y$ is a solution in
$yK[[y]]$ of the same equation, which has only one; so $L=g+\theta+y$. Hence: the law holds if and only if $R+E+y^2=g+g^2$ for some odd $g\in yK[[y]]$.

If $\kappa^{(0)}=x^2$, $E=0$, and the condition is $R+y^2=g+g^2$. If $\kappa^{(0)}=x+x^2+x^3$, then by \eqref{C:C7:eq:u}
$$
E+y^2=y^4+\sum_{k\ge1}\bigl(y^{2^k+1}+y^{2^k+2}\bigr)=\sum_{k\ge1}y^{2^k+1}+\sum_{k\ge2}y^{2^k+2}=g_E+g_E^2,\qquad g_E=\sum_{k\ge1}y^{2^k+1},
$$
which is odd; so the condition is $R=(g+g_E)+(g+g_E)^2$, that is $R=g'+g'^2$ with $g'$ odd. In both cases the left side is the polynomial $R'=R+\varepsilon y^2$, so $g$ (resp.\ $g'$) is its odd
part, a polynomial, and the condition reads $R'_{2m}=R'_m$ ($m$ odd), $R'_{4m}=0$ ($m\ge1$). \qed

\subsubsection{The corollary}
As in Section~\ref{C:C4:sec:b}, for $\deg\rho\le6$, $R=(1+\bar\tau_1)y+\bar\tau_3y^2+(1+\bar\tau_4+\bar\tau_5)y^3+\bar\tau_5y^4+\bar\tau_6y^5$. The conditions on $R'=R+\varepsilon y^2$ are
$R'_2=R'_1$, $R'_6=R'_3$, $R'_{10}=R'_5$, $R'_4=0$: that is $\bar\tau_3+\varepsilon=1+\bar\tau_1$, $\bar\tau_4=1$ (with $\bar\tau_5=0$), $\bar\tau_6=0$, $\bar\tau_5=0$. \qed

\subsection{Examples}

\begin{Example}
$\rho=1-7x-4x^2+8x^3-8x^4$: $t=2$, $\kappa=-2x-x^2+2x^3-2x^4$, $\kappa^{(0)}=x^2$, $\bar\tau=x+x^2+x^3+x^4$. By Corollary~\ref{C:C7:cor}, $\nu_2(H_n)=2(n-1)+[\,n\text{ even}\,]$. Indeed
\begin{gather*}
H_1,\dots,H_8:\quad-7,\ -520,\ -206832,\ 127851136,\ 21257317632,\\
-323873571649536,\ 7382605113397923840,\ 44977567325329933369344,
\end{gather*}
and $\nu_2(H_n)-2(n-1)$ is $0,1,0,1,0,1,0,1,0,1$ for $n\le10$. With $t=3$: $\rho=1+x-8x^2-16x^4$ ($\bar\tau=x^2+x^4$) gives
$$
H_1,\dots,H_4:\quad1,\ -48,\ -192,\ 1608704,
$$
and $\nu_2(H_n)-3(n-1)$ is $0,1,0,1,0,1,0,1,0,1$.
\end{Example}

\begin{Example}
$\rho=1+5x-4x^2-4x^3+8x^4$: $t=2$, $\kappa=x-x^2-x^3+2x^4$, $\kappa^{(0)}=x+x^2+x^3$, $\bar\tau=x^2+x^3+x^4$, so $\bar\tau_3=1+\bar\tau_1$ and $\bar\tau_4=1$. Indeed
\begin{gather*}
H_1,\dots,H_8:\quad5,\ 104,\ -11888,\ -1735296,\ 54968576,\\
81365952512,\ -459053707751424,\ -389979044143333376,
\end{gather*}
and $\nu_2(H_n)-2(n-1)$ is $0,1,0,1,0,1,0,1,0,1$. For $\rho=1+5x+4x^2+4x^3$ ($\tau=0$) the condition fails, and $\nu_2(H_n)-2(n-1)$ is $0,4,0,8,0,1,0,4,0,1$. For
$\rho=1+x+4x^2$ ($\kappa^{(0)}=x^2$, $\tau=0$, $\bar\tau_4=0$) it fails too: $\nu_2(H_n)-2(n-1)$ is $0,1,0,1,0,2,0,1,0,2$.
\end{Example}

\begin{Remark}
The program \texttt{cfcritC7.sage} decides the hypotheses of
Theorem~\ref{C:C7:th:b} for a given $\rho$. It is not needed for the polynomials of Corollary~\ref{C:C7:cor}.
\end{Remark}

\section{Method C8: partial quotients of degree \texorpdfstring{$4$ and $5$}{4 and 5}, a law of excess two}\label{C:sec:C8}

Theorem~\ref{C:th:C2}(ii) gives $H_n(f)$ modulo $4\cdot2^{tn}$ at every gap, but at the interior points of a gap of degree $d\ge4$ it gives only
$\nu_2(H_n(f))\ge tn+2$. This section computes $H_n(f)$ modulo $8\cdot2^{tn}$ at these points when $d\in\{4,5\}$ (Lemma~\ref{C:C8:mod8}, a bordered determinant as in
Lemma~\ref{C:lem:gap}), and gives the law of excess~$2$ for $\bar\sigma=x^4,x^5$ (closed form, every $t$) and, for $t=1$, under a hypothesis~\eqref{C:C8:H} which is checked by a finite
computation. For a given $\rho$, the criterion of Proposition~\ref{C:C8:finite} is a finite computation, done by \texttt{cfcritC8.sage}; Proposition~\ref{C:C8:closed} needs no computer.

\subsection{The theorem}\label{C:C8:sec:th}

As in Theorem~\ref{C:th:C2}: $t\ge1$, $\rho=1+2^t\sigma$ with $\sigma=\sum_{i\ge1}\sigma_ix^i\in x\Z[x]$ of degree $N$, $\bar\sigma\ne v+v^2$ for every $v\in xK[x]$, where
$K=\F_2$; $G=1+2^t\gamma$, $F=\gamma/x$, $H_n(f)=2^{tn}H_n(F)$, $\psi=\bar\gamma=\sum_k\bar\sigma(x^{2^k})$; $\hat\psi=[0;a_1,a_2,\dots]$ over $K[z]$, with convergents
$p_j/q_j$, $s_j=\deg q_j$, $Q_j$ the lift of $q_j$ with coefficients in $\{0,1\}$, and $D_j$ given by~\eqref{C:eq:D}. The pairing is $\pa Fv=\sum_mF_mv_{m+1}$, and
$\pa Fv=\Res(F\hat v)$ over~$K$. For a polynomial $q$, $q\od$ is its odd part.

We also use the following notation. For $w\in xK[[x]]$, $\lift w\in x\Z[[x]]$ is its lift with coefficients in $\{0,1\}$,
$$
w^*=\sum_{k\ge0}w(x^{2^k}),\qquad\text{so that}\qquad w^*+(w^*)^2=w,\qquad (v+v^2)^*=v\quad(v\in xK[[x]]),\qquad\bar\sigma^*=\psi,
$$
and $\etwo(w)=\sum_{i<k}w_iw_k\,x^{i+k}$. Put
\begin{equation}\label{C:C8:tau}
\tau=\frac{\sigma-\lift{\bar\sigma}}2\in x\Z[x],\qquad\text{so}\qquad\bar\tau_n=\frac{\sigma_n}2\bmod2\ \text{ if }\bar\sigma_n=0,\qquad
\bar\tau_n=\frac{\sigma_n-1}2\bmod2\ \text{ if }\bar\sigma_n=1 .
\end{equation}

\medskip
Theorem~\ref{C:th:C2} gives $H_n(F)$ modulo~$4$ for every~$n$. At a gap $s_j<n<s_{j+1}$ with $d=\deg a_{j+1}\ge4$, its \emph{interior} points $s_j+2\le n\le s_j+d-2$ have
$H_n(F)\equiv0\pmod4$. This section computes $H_n(F)$ modulo~$8$ at these points when $d\in\{4,5\}$. For $j\ge0$ and $i\ge0$ put
\begin{equation}\label{C:C8:alpha}
\alpha_{j,i}=\pa{z^iQ_j^2}\gamma=\sum_{l,m}Q_{j,l}Q_{j,m}\,\gamma_{l+m+i+1}.
\end{equation}
By Lemma~\ref{C:lem:Lambda}, $\alpha_{j,0}\equiv2D_j\pmod4$ when $\deg a_{j+1}\ge2$. When $\deg a_{j+1}\ge4$, $\alpha_{j,1}$ and $\alpha_{j,2}$ are even (Lemma~\ref{C:C8:mod8}), and we put
$$
b_{j,1}=\tfrac12\alpha_{j,1}\bmod2,\qquad b_{j,2}=\tfrac12\alpha_{j,2}\bmod2 .
$$

\setcounter{MTheorem}{7}
\begin{MTheorem}\label{C:C8:th}
With these notations, let $j\ge0$, $d=\deg a_{j+1}$ and $s=s_j$.
\begin{enumerate}
\item[(i)] If $d\ge4$, then $H_{s+2}(f)/2^{t(s+2)}\equiv4\,(D_jb_{j,2}+b_{j,1})\pmod8$.
\item[(ii)] If $d=5$, then $H_{s+3}(f)/2^{t(s+3)}\equiv H_{s+2}(f)/2^{t(s+2)}\pmod8$.\\ If $d\ge6$, then $H_{s+3}(f)/2^{t(s+3)}\equiv0\pmod8$.
\item[(iii)] For $n\ge1$ let $\varepsilon(n)=0$ if $n$ is one of the $s_j$; $\varepsilon(n)=1$ if $n=s_j+1$ or $n=s_j+\deg a_{j+1}-1$ for some $j$ with
$\deg a_{j+1}\ge2$; and $\varepsilon(n)=2$ otherwise (the interior points). The law
\begin{equation}\label{C:C8:law}
\nu_2(H_n(f))=tn+\varepsilon(n)\qquad(n\ge1)
\end{equation}
holds if and only if $\deg a_j\le5$ for every $j\ge1$, $D_j=1$ for every $j\ge0$ with $\deg a_{j+1}\ge2$, and $b_{j,1}+b_{j,2}=1$ for every $j\ge0$ with
$\deg a_{j+1}\in\{4,5\}$. When it holds, $H_n(f)\ne0$ for every $n\ge1$.
\item[(iv)] If $d\ge4$, the integers $\pa{zQ_j^2}\sigma$ and $\pa{z^2Q_j^2}\sigma$ are even, and, modulo~$2$,
\begin{align}
b_{j,2}&=\tfrac12\pa{z^2Q_j^2}\sigma+\pa{z^2q_jq_j\od}{\bar\sigma}+[\,t=1\,]\,\pa{z^2p_j^2}{\bar\sigma},\label{C:C8:b2}\\
b_{j,1}&=\tfrac12\pa{zQ_j^2}\sigma+\pa{zq_j^2}{\etwo(\bar\sigma)}+\pa{q_j}{(\etwo(\bar\sigma)+\bar\tau)^*}
+[\,t\ge2\,]\bigl(\pa{zp_j^2}{\bar\sigma}+\pa{q_j}{(\bar\sigma\psi^2)^*}\bigr).\label{C:C8:b1}
\end{align}
\end{enumerate}
\end{MTheorem}

If all the partial quotients have degree at most~$3$, \eqref{C:C8:law} is the law~\eqref{C:eq:law} of Theorem~\ref{C:th:C2}. In~\eqref{C:C8:b1} the series $(\etwo(\bar\sigma)+\bar\tau)^*$ and
$(\bar\sigma\psi^2)^*$ are infinite, so the finiteness argument of Proposition~\ref{C:prop:finite} does not apply to $b_{j,1}$ directly (Remark~\ref{C:C8:rem:open}). It applies in two cases.

\begin{Proposition}[finite computation]\label{C:C8:finite}
Let $t=1$, and suppose
\begin{equation}\label{C:C8:H}
\etwo(\bar\sigma)+\bar\tau=\kappa\,\bar\sigma+v+v^2\qquad\text{for some }\kappa\in\{0,1\}\text{ and }v\in xK[x].
\end{equation}
Then $\deg v<N$, and $b_{j,1}=\frac12\pa{zQ_j^2}\sigma+\pa{zq_j^2}{\etwo(\bar\sigma)}+\pa{q_j}v$ when $\deg a_{j+1}\ge4$. With
$E_j=(\bar\jmath,q_j,q_{j-1},p_j,p_{j-1})\bmod z^N$ as in Proposition~\ref{C:prop:finite}, $E_{j+1}$ is a function of $E_j$, the $E_j$ take finitely many values, and
$(\deg a_{j+1},D_j,b_{j,1},b_{j,2})$ is a function of $E_j$. Hence, if $E_{j_2}=E_{j_1}$ with $j_1<j_2$, the law~\eqref{C:C8:law} holds if and only if $\deg a_j\le5$ for
$1\le j<j_0+P$ (where $a_{j+P}=a_j$ for $j\ge j_0$, Lemma~\ref{C:lem:per}) and the conditions of Theorem~\ref{C:C8:th}(iii) hold for every $j<j_2$.
\end{Proposition}

\begin{Proposition}[closed form]\label{C:C8:closed}
Let $m\in\{4,5\}$ and $\bar\sigma=x^m$, with any $t\ge1$. For $n\ne m$, $\sigma_n$ is even. The law
\begin{equation}\label{C:C8:closedlaw}
\nu_2(H_n(f))=tn+\varepsilon_m(n)\quad(n\ge1),\qquad
\bigl(\varepsilon_4(n)\bigr)_{n\bmod4}=(0,1,2,1),\quad\bigl(\varepsilon_5(n)\bigr)_{n\bmod5}=(0,1,2,2,1)
\end{equation}
holds if and only if
\begin{enumerate}
\item[(a)] $\sigma_1\equiv2\pmod4$ and $\sigma_{2mK+1}\equiv0\pmod4$ for $K\ge1$;
\item[(b)] $\sigma_2\equiv\sigma_3\pmod4$;
\item[(c)] $\displaystyle\sum_{e\ge0,\ 2^e\mid 2mK+2}\sigma_{(2mK+2)/2^e}+\sigma_{2mK+3}\equiv0\pmod4$ for every $K\ge1$.
\end{enumerate}
For $m=4$, (c) reads $\sigma_{8K+2}+\sigma_{4K+1}+\sigma_{8K+3}\equiv0\pmod4$. Under (a)--(c), $H_n(f)\ne0$ for every $n\ge1$.
\end{Proposition}

Since $\sigma$ is a polynomial, (a)--(c) are finitely many conditions (see the proof). Condition~(a) is the condition~\eqref{C:eq:C3cond} of Theorem~\ref{C:th:C3}.

\subsection{Hankel determinants modulo \texorpdfstring{$8$}{8} inside a long gap}

\begin{Lemma}\label{C:C8:mod8}
Let $\Phi=\sum_{m\ge0}\Phi_mx^m\in\Z[[x]]$, $u=x\bar\Phi$, and suppose $\hat u\notin K(z)$. Let $\hat u=[0;a_1,a_2,\dots]$, with convergents $p_j/q_j$, $s_j=\deg q_j$. Let $j\ge0$ with
$d=\deg a_{j+1}\ge4$, $s=s_j$, let $Q\in\Z[z]$ be monic of degree~$s$ with $\bar Q=q_j$, and $\alpha_i=\pa{z^iQ^2}{x\Phi}$ $(i\ge0)$. Then $\alpha_0$, $\alpha_1$, $\alpha_2$ are even, and
\begin{enumerate}
\item[(i)] $H_{s+2}(\Phi)\equiv H_s(\Phi)\,(\alpha_0\alpha_2-\alpha_1^2)\equiv4\Bigl(\dfrac{\alpha_0}2\cdot\dfrac{\alpha_2}2+\dfrac{\alpha_1}2\Bigr)\pmod8$;
\item[(ii)] if $d=5$, then $H_{s+3}(\Phi)\equiv H_{s+2}(\Phi)\pmod8$; if $d\ge6$, then $H_{s+3}(\Phi)\equiv0\pmod8$.
\end{enumerate}
\end{Lemma}

\begin{proof}
Let $r\in\{2,3\}$, with $r=3$ only if $d\ge5$, and let $M$ be the Hankel matrix of order $s+r$ of~$\Phi$, rows and columns $0,\dots,s+r-1$. For $k=r-1,r-2,\dots,0$, in this order, replace
column $s+k$ by $\sum_lQ_l\cdot(\text{column }l+k)$. Each step uses column $s+k$ with coefficient $Q_s=1$ and columns of smaller index which have not been changed yet; so the
determinant does not change. The new entries are
$$
c^{(k)}_i=\sum_lQ_l\Phi_{i+l+k}\qquad(0\le i\le s+r-1),
$$
the coefficient of $z^{-(i+k+1)}$ in $Q\,\widehat{x\Phi}$, whose reduction is $q_j\hat u=p_j+e$ with $|e|=2^{-s-d}$ by~\eqref{C:eq:err}. As $p_j$ is a polynomial, $c^{(k)}_i$ is odd if and only if
the coefficient of $z^{-(i+k+1)}$ in $e$ is~$1$; this requires $i+k+1\ge s+d$. Here $i+k+1\le s+2r-1$. So all the $c^{(k)}_i$ are even if $2r\le d$, and if $r=3$, $d=5$, the
only odd one is $c^{(2)}_{s+2}$. Next, for $k=r-1,\dots,0$, replace row $s+k$ by $\sum_iQ_i\cdot(\text{row }i+k)$, in the same way. As the matrix is symmetric, we get
$$
\det\begin{pmatrix}M_s&C\\ C^{\mathsf T}&A\end{pmatrix},\qquad A=(\alpha_{k+k'})_{0\le k,k'\le r-1},\qquad C=\bigl(c^{(k)}_i\bigr)_{0\le i<s,\ 0\le k<r},
$$
where $M_s$ is the Hankel matrix of order $s$ of $\Phi$: indeed the entry in row $s+k'$ and column $s+k$ is $\sum_iQ_ic^{(k)}_{i+k'}=\sum_{i,l}Q_iQ_l\Phi_{i+l+k+k'}=\alpha_{k+k'}$. The
matrix $C$ is even. The $\alpha_{k+k'}=\sum_iQ_ic^{(k)}_{i+k'}$ are even, except $\alpha_4=\sum_iQ_ic^{(2)}_{i+2}$ when $r=3$, $d=5$, which is odd, since $c^{(2)}_{i+2}$ is odd only for $i=s$ and
$Q_s=1$. (With $r=2$ this shows that $\alpha_0,\alpha_1,\alpha_2$ are even whenever $d\ge4$.)

By Lemma~\ref{C:lem:hank2}, $\det M_s=H_s(\Phi)$ is odd. So $M_s$ is invertible over $\Z_{(2)}$, and
$$
H_{s+r}(\Phi)=H_s(\Phi)\det(A-B),\qquad B=C^{\mathsf T}M_s^{-1}C\equiv0\pmod4 .
$$
For $r=2$: $\det(A-B)=(\alpha_0-B_{00})(\alpha_2-B_{11})-(\alpha_1-B_{01})^2\equiv\alpha_0\alpha_2-\alpha_1^2\pmod8$, since the $\alpha$'s are even and $B\equiv0\pmod4$. With
$\alpha_i=2\beta_i$: $\alpha_0\alpha_2-\alpha_1^2=4(\beta_0\beta_2-\beta_1^2)\equiv4(\beta_0\beta_2+\beta_1)\pmod8$, and $H_s(\Phi)$ is odd. This is~(i).

For $r=3$, let $A'=A-B=(a'_{kk'})$; it is symmetric, $a'_{kk'}\equiv\alpha_{k+k'}\pmod4$. If $d\ge6$, all its entries are even and $\det A'\equiv0\pmod8$. If $d=5$, all are even except $a'_{22}$, and
$$
\det A'=a'_{00}a'_{11}a'_{22}+2a'_{01}a'_{12}a'_{02}-a'_{00}(a'_{12})^2-a'_{11}(a'_{02})^2-a'_{22}(a'_{01})^2\equiv a'_{22}\bigl(\alpha_0\alpha_2-\alpha_1^2\bigr)\pmod8,
$$
because the second, third and fourth terms are divisible by $8$, and $a'_{00}a'_{11}\equiv\alpha_0\alpha_2$, $(a'_{01})^2\equiv\alpha_1^2\pmod8$. As $a'_{22}$ is odd and
$\alpha_0\alpha_2-\alpha_1^2\equiv0\pmod4$, $\det A'\equiv\alpha_0\alpha_2-\alpha_1^2\pmod8$. With~(i), this gives~(ii).
\end{proof}

\subsection{The number \texorpdfstring{$b_{j,2}$}{b2}}

In this section and the next, $j\ge0$ with $d=\deg a_{j+1}\ge4$; we write $q=q_j$, $p=p_j$, $Q=Q_j$, $s=s_j$, and $e=q\hat\psi-p$, so that $|e|=2^{-s-d}\le2^{-s-4}$ and
$\deg p\le s-1$ (for $j=0$, $p=0$). By Lemma~\ref{C:C8:mod8} with $\Phi=F$ ($x\Phi=\gamma$, $u=\psi$), $\alpha_{j,1}$ and $\alpha_{j,2}$ are even. We use~\eqref{C:eq:gamma} modulo~$4$:
\begin{equation}\label{C:C8:gamma4}
\gamma\equiv\sigma+\gamma(x^2)+2\,[\,t=1\,]\,\sigma\gamma(x^2)\pmod4 ,
\end{equation}
and three facts on residues: for $i\in\{0,1,2\}$,
\begin{equation}\label{C:C8:res}
\pa{z^iq^2}{\bar\sigma\psi^2}=\Res\bigl(z^i\hat{\bar\sigma}(p+e)^2\bigr)=\pa{z^ip^2}{\bar\sigma},
\end{equation}
since $|z^i\hat{\bar\sigma}e^2|\le2^{i-1-2s-2d}\le1/4$; next $\pa q\psi=\Res(p+e)=0$; and a series $w$ with only even powers of $x$ has $\pa{z^k}w=w_{k+1}=0$ for $k$ even.

\begin{Lemma}\label{C:C8:lemb2}
$\pa{z^2Q^2}\sigma$ is even, and $b_{j,2}$ is given by~\eqref{C:C8:b2}.
\end{Lemma}

\begin{proof}
This is the proof of Lemma~\ref{C:lem:Lambda} with $z^2Q^2$ in place of $Q^2$. By~\eqref{C:C8:gamma4} and~\eqref{C:C8:res},
$\alpha_{j,2}\equiv\pa{z^2Q^2}\sigma+\pa{z^2Q^2}{\gamma(x^2)}+2[\,t=1\,]\pa{z^2p^2}{\bar\sigma}\pmod4$. As $Q^2=\sum_iQ_iz^{2i}+2\sum_{i<l}Q_iQ_lz^{i+l}$ and $z^2\sum_iQ_iz^{2i}$
has only even exponents, $\pa{z^2Q^2}{\gamma(x^2)}\equiv2\pa{z^2q\ev q\od}{\psi^2}\pmod4$: only the pairs $i<l$ with $i+l$ odd contribute, and they consist of one even and one odd
index. Over $K$, $q\ev q\od=q\,q\od+(q\od)^2$; $\pa{z^2(q\od)^2}{\psi^2}=0$ (even exponents), and, as $\psi^2=\psi+\bar\sigma$,
$$
\pa{z^2q\,q\od}{\psi^2}=\Res\bigl(z^2q\od(p+e)\bigr)+\pa{z^2q\,q\od}{\bar\sigma}=\pa{z^2q\,q\od}{\bar\sigma},
$$
since $|z^2q\od e|\le2^{2+s-s-d}\le1/4$ (this is where $d\ge4$ is used). So $\alpha_{j,2}\equiv\pa{z^2Q^2}\sigma+2\pa{z^2qq\od}{\bar\sigma}+2[\,t=1\,]\pa{z^2p^2}{\bar\sigma}\pmod4$. As
$\alpha_{j,2}$ is even, so is $\pa{z^2Q^2}\sigma$, and \eqref{C:C8:b2} follows.
\end{proof}

\subsection{The number \texorpdfstring{$b_{j,1}$}{b1}}

The method of Lemma~\ref{C:C8:lemb2} fails for $\alpha_{j,1}$: $zQ^2$ has odd exponents modulo~$2$, and $\pa{zQ^2}{\gamma(x^2)}$ contains $\sum_lQ_l\gamma_{l+1}=\pa Q\gamma$, which is
needed modulo~$4$. We first describe $\gamma$ modulo~$4$, and then use a congruence which removes the quadratic terms. Put
$$
\mu=\sum_n\bar\sigma_n\,\psi_{n/2}\,x^n\in xK[x]\qquad(\psi_{n/2}=0\text{ for $n$ odd}),
$$
the coefficientwise product of $\bar\sigma$ and $\psi(x^2)=\psi^2$.

\begin{Lemma}\label{C:C8:delta}
$\gamma=\lift\psi+2\delta$ with $\delta\in x\Z[[x]]$, and
$$
\bar\delta=\bigl(\bar\tau+\mu+[\,t=1\,]\,\bar\sigma\psi^2\bigr)^*,\qquad \etwo(\psi)=\bigl(\etwo(\bar\sigma)+\bar\sigma\psi^2+\mu^2\bigr)^*.
$$
\end{Lemma}

\begin{proof}
Over $\Z$, $\lift\psi_n=\lift{\bar\sigma}_n+\lift\psi_{n/2}-2\mu_n$ for every $n\ge1$ (with $\lift\psi_{n/2}=0$ for $n$ odd): check the four values of $(\bar\sigma_n,\psi_{n/2})$, using
$\psi_n=\bar\sigma_n+\psi_{n/2}$ in~$K$. That is,
\begin{equation}\label{C:C8:liftpsi}
\lift\psi=\lift{\bar\sigma}+\lift\psi(x^2)-2\lift\mu .
\end{equation}
As $\gamma\equiv\lift\psi\pmod2$, $\delta=(\gamma-\lift\psi)/2\in x\Z[[x]]$. Subtract~\eqref{C:C8:liftpsi} from the exact equation $\gamma=\sigma+\gamma(x^2)+2^t\sigma\gamma(x^2)$ and divide by~$2$:
$\delta=\tau+\lift\mu+\delta(x^2)+2^{t-1}\sigma\gamma(x^2)$. Modulo~$2$, $\bar\delta+\bar\delta^2=\bar\tau+\mu+[\,t=1\,]\bar\sigma\psi^2$, and $\bar\delta$ has no constant term; this
gives~$\bar\delta$.

Square~\eqref{C:C8:liftpsi} modulo~$4$: $\lift\psi^2\equiv\lift{\bar\sigma}^2+2\lift{\bar\sigma}\lift\psi(x^2)+\lift\psi(x^2)^2$. For a series $w$ with coefficients in $\{0,1\}$ and without constant term,
$w^2=w(x^2)+2\sum_{i<k}w_iw_kx^{i+k}\equiv w(x^2)+2\,\lift{\etwo(\bar w)}\pmod4$. Hence
$$
\lift\psi(x^2)+2\lift{\etwo(\psi)}\equiv\lift{\bar\sigma}(x^2)+2\lift{\etwo(\bar\sigma)}+2\lift{\bar\sigma\psi^2}+\lift\psi(x^4)+2\lift{\etwo(\psi)}(x^2)\pmod4 .
$$
By~\eqref{C:C8:liftpsi} at $x^2$, $\lift\psi(x^2)=\lift{\bar\sigma}(x^2)+\lift\psi(x^4)-2\lift\mu(x^2)$. Inserting this and dividing by~$2$ gives, modulo~$2$,
$\etwo(\psi)+\etwo(\psi)^2=\etwo(\bar\sigma)+\bar\sigma\psi^2+\mu^2$.
\end{proof}

\begin{Lemma}\label{C:C8:witt}
With $X=\sum_{l<m}Q_lQ_mz^{l+m}$, so that $Q^2=Q(z^2)+2X$,
$$
\pa Q{\lift\psi}+2\pa{z\bar X}{\psi^2}+2\pa{zq^2}{\etwo(\psi)}\equiv0\pmod4 .
$$
\end{Lemma}

\begin{proof}
Let $\Psi=\widehat{\lift\psi}=\sum_{k\ge1}\lift\psi_kz^{-k}$ and $W=Q\Psi$. Write $W=P+E$ with $P\in\Z[z]$ and $E=\sum_{k\ge1}E_kz^{-k}$. Then $E_1=\pa Q{\lift\psi}$, and $\bar P=p$, $\bar E=e$.
We compute $\Res(zW^2)$ modulo $4$ in two ways. First, $\Res(zW^2)=\Res(zP^2)+2\Res(zPE)+\Res(zE^2)=0+2\Res(zPE)+E_1^2$. Here $E_1$ is even ($\bar E_1=\Res(e)=0$), and
$\Res(zPE)\equiv\Res(zpe)=0\pmod2$, since $|zpe|\le2^{1+(s-1)-s-d}\le1/16$. So $\Res(zW^2)\equiv0\pmod4$. Second, $\Psi^2=\Psi(z^2)+2Y$ with $Y=\sum_{k<k'}\lift\psi_k\lift\psi_{k'}z^{-k-k'}$, and
$$
zW^2\equiv zQ(z^2)\Psi(z^2)+2zX\Psi(z^2)+2zQ(z^2)Y\pmod4 .
$$
The residue of $zQ(z^2)\Psi(z^2)=z\,W(z^2)$ is the coefficient of $z^{-1}$ in $W$, that is $E_1$. The residue of $zX\Psi(z^2)$ is $\sum_{l<m,\ l+m\text{ even}}Q_lQ_m\lift\psi_{(l+m+2)/2}$, which is
$\pa{z\bar X}{\psi^2}$ modulo~$2$. The residue of $zQ(z^2)Y$ is $\sum_lQ_l\sum_{k<k',\,k+k'=2l+2}\lift\psi_k\lift\psi_{k'}$, which is $\pa{zq^2}{\etwo(\psi)}$ modulo~$2$.
\end{proof}

\begin{Lemma}\label{C:C8:lemb1}
$\pa{zQ^2}\sigma$ is even, and $b_{j,1}$ is given by~\eqref{C:C8:b1}.
\end{Lemma}

\begin{proof}
By~\eqref{C:C8:gamma4} and~\eqref{C:C8:res}, $\alpha_{j,1}\equiv\pa{zQ^2}\sigma+\pa{zQ^2}{\gamma(x^2)}+2[\,t=1\,]\pa{zp^2}{\bar\sigma}\pmod4$. As $Q^2=Q(z^2)+2X$ and
$\pa{zQ(z^2)}{\gamma(x^2)}=\sum_lQ_l\gamma_{l+1}=\pa Q\gamma$ exactly,
$$
\pa{zQ^2}{\gamma(x^2)}\equiv\pa Q\gamma+2\pa{z\bar X}{\psi^2}\equiv\pa Q{\lift\psi}+2\pa q{\bar\delta}+2\pa{z\bar X}{\psi^2}\equiv2\pa q{\bar\delta}+2\pa{zq^2}{\etwo(\psi)}\pmod4,
$$
by Lemmas~\ref{C:C8:delta} and~\ref{C:C8:witt}. So
\begin{equation}\label{C:C8:a1}
\alpha_{j,1}\equiv\pa{zQ^2}\sigma+2\Bigl(\pa{zq^2}{\etwo(\psi)}+\pa q{\bar\delta}+[\,t=1\,]\pa{zp^2}{\bar\sigma}\Bigr)\pmod4 .
\end{equation}
In particular $\pa{zQ^2}\sigma$ is even. Now we use two rules, valid for $w\in xK[[x]]$: if $W=w^*$, then $W_{2n}=w_{2n}+W_n$, so
\begin{equation}\label{C:C8:rule}
\pa{zq^2}{w^*}=\sum_lq_l\,(w^*)_{2l+2}=\pa{zq^2}w+\pa q{w^*};\qquad\text{and}\qquad\pa{zq^2}{w^2}=\pa qw .
\end{equation}
With $w=\etwo(\bar\sigma)+\bar\sigma\psi^2+\mu^2$ (Lemma~\ref{C:C8:delta}), \eqref{C:C8:rule} and~\eqref{C:C8:res} give
$$
\pa{zq^2}{\etwo(\psi)}=\pa{zq^2}{\etwo(\bar\sigma)}+\pa{zp^2}{\bar\sigma}+\pa q\mu+\pa q{\etwo(\psi)} .
$$
By Lemma~\ref{C:C8:delta}, $\etwo(\psi)+\bar\delta=\bigl(\etwo(\bar\sigma)+\bar\tau+(1+[\,t=1\,])\bar\sigma\psi^2+\mu+\mu^2\bigr)^*=(\etwo(\bar\sigma)+\bar\tau)^*+[\,t\ge2\,](\bar\sigma\psi^2)^*+\mu$,
since $(\mu+\mu^2)^*=\mu$. Inserting both in~\eqref{C:C8:a1}, the two terms $\pa q\mu$ cancel and the terms $\pa{zp^2}{\bar\sigma}$ add up to $[\,t\ge2\,]\pa{zp^2}{\bar\sigma}$. This
is~\eqref{C:C8:b1}.
\end{proof}

\subsection{Proof of Theorem~\ref{C:C8:th} and of Proposition~\ref{C:C8:finite}}

\begin{proof}[Proof of Theorem~\ref{C:C8:th}]
Apply Lemma~\ref{C:C8:mod8} with $\Phi=F$, so that $x\Phi=\gamma$, $u=\psi$, $\alpha_i=\alpha_{j,i}$, and $H_n(F)=H_n(f)/2^{tn}$. As $\alpha_{j,0}\equiv2D_j\pmod4$, (i) and (ii) follow,
and (iv) is Lemmas~\ref{C:C8:lemb2} and~\ref{C:C8:lemb1}.

(iii) By Theorem~\ref{C:th:C2}, $\nu_2(H_n(F))=0$ if $n$ is an $s_j$; at $n=s_j+1$ and $n=s_j+d-1$ (a gap with $d=\deg a_{j+1}\ge2$), $\nu_2(H_n(F))=1$ if $D_j=1$ and $\ge2$ if $D_j=0$;
and at the interior points $\nu_2(H_n(F))\ge2$. The interior points are $s_j+2$ ($d=4$), $s_j+2$ and $s_j+3$ ($d=5$), and include $s_j+3$ if $d\ge6$. So, by (i) and (ii),
\eqref{C:C8:law} holds if and only if $D_j=1$ for every gap, no partial quotient has degree $\ge6$, and $D_jb_{j,2}+b_{j,1}=b_{j,2}+b_{j,1}=1$ at every gap with $d\in\{4,5\}$.
\end{proof}

\begin{proof}[Proof of Proposition~\ref{C:C8:finite}]
By~\eqref{C:C8:H}, $(\etwo(\bar\sigma)+\bar\tau)^*=\kappa\psi+v$, and $\pa{q_j}\psi=0$; so the formula for $b_{j,1}$ follows from~\eqref{C:C8:b1} with $t=1$. The polynomial
$v+v^2=\etwo(\bar\sigma)+\bar\tau+\kappa\bar\sigma$ has degree at most $2N-1$, so $\deg v\le N-1$. In~\eqref{C:C8:b2} and in this formula for $b_{j,1}$ only the coefficients of $q_j$ and $p_j$
of index at most $N-1$ occur: the pairings with $\sigma$, $\bar\sigma$ and $v$ involve the coefficients of $z^0,\dots,z^{N-1}$; and $\pa{zq_j^2}{\etwo(\bar\sigma)}=\sum_lq_{j,l}\,\etwo(\bar\sigma)_{2l+2}$
with $2l+2\le2N-1$. The coefficients of $z^0,\dots,z^{N-1}$ of $Q_j^2$, $q_jq_j\od$, $p_j^2$ depend only on $q_j$, $p_j$ modulo~$z^N$. The rest is the proof of Proposition~\ref{C:prop:finite},
together with Lemma~\ref{C:lem:per} (the continued fraction is ultimately periodic, $a_{j+P}=a_j$ for $j\ge j_0$).
\end{proof}

The program \texttt{cfcritC8.sage} does this computation: it computes $\kappa$ and $v$ (a polynomial $w$ is of the form $v+v^2$ if and only if the following reduction ends at $0$: while
$w\ne0$, its degree $n$ must be even, and $w$ is replaced by $w+x^{n/2}+x^n$), the continued fraction (with \texttt{cfcrit.sage}), the states $E_j$ until one repeats, and $D_j$, $b_{j,1}$,
$b_{j,2}$ by~\eqref{C:eq:D}, \eqref{C:C8:b2} and the formula of Proposition~\ref{C:C8:finite}.

\begin{Remark}\label{C:C8:rem:open}
If \eqref{C:C8:H} fails, then $w=\etwo(\bar\sigma)+\bar\tau$ and $w+\bar\sigma$ are not of the form $v+v^2$, and \eqref{C:C8:b1} contains $\pa{q_j}{w^*}$, to which the argument of Proposition~\ref{C:C8:finite}
does not apply; if $t\ge2$, it also contains $\pa{q_j}{(\bar\sigma\psi^2)^*}$. The twist rule is: replacing $\sigma$ by $\sigma+2\omega$ ($\omega\in x\Z[x]$) changes $b_{j,1}$ by $\pa{zq_j^2}{\bar\omega}+\pa{q_j}{\bar\omega^*}$ and $b_{j,2}$ by
$\pa{z^2q_j^2}{\bar\omega}$, by~\eqref{C:C8:b1}, \eqref{C:C8:b2}.
For $\bar\sigma=x^m$ the explicit convergents make all these terms computable; this is Proposition~\ref{C:C8:closed}.
\end{Remark}

\subsection{Proof of Proposition~\ref{C:C8:closed}}

Let $m\in\{4,5\}$, $\bar\sigma=x^m$. By Theorem~\ref{C:th:C3}(i) (valid for every $m\ge2$), $\hat\psi=[0;z^m+1,z^m,z^m,\dots]$, every $a_j$ has degree $m$, $s_j=mj$, and every $j\ge0$ is
followed by a gap with $d=m$. So $\varepsilon=\varepsilon_m$, and by Theorem~\ref{C:C8:th}(iii) the law~\eqref{C:C8:closedlaw} holds if and only if $D_j=1$ and $b_{j,1}+b_{j,2}=1$ for every
$j\ge0$. By the proof of Theorem~\ref{C:th:C3}, with $w=z^m$: $q_j=r_j(w)$ and $p_j=\pi_j(w)$ are polynomials in~$w$, $Q_j^2\in\Z[w]$, and
\begin{equation}\label{C:C8:gen}
\sum_{j\ge0}[w^K]r_j\;y^j=\frac{y^K}{(1+y)^{2K+1}}\qquad(K\ge0).
\end{equation}
Here $\lift{\bar\sigma}=x^m$, so $\sigma=x^m+2\tau$, and $D_j=\sum_K[w^K]r_j\,\bar\tau_{2mK+1}$ (proof of Theorem~\ref{C:th:C3}).

\emph{The number $b_{j,2}$.} In~\eqref{C:C8:b2}: $\pa{z^2Q_j^2}{x^m}$ is the coefficient of $z^{m-3}$ in $Q_j^2\in\Z[z^m]$, which is $0$ as $m\ge4$; so
$\frac12\pa{z^2Q_j^2}\sigma=\pa{z^2Q_j^2}\tau\equiv\pa{z^2q_j^2}{\bar\tau}=\sum_lq_{j,l}\bar\tau_{2l+3}$. In the same way $q_jq_j\od$ and $p_j^2$ lie in $K[z^m]$ and have no term $z^{m-3}$.
So $b_{j,2}=\sum_K[w^K]r_j\,\bar\tau_{2mK+3}$.

\emph{The number $b_{j,1}$.} In~\eqref{C:C8:b1}: $\etwo(x^m)=0$; $\frac12\pa{zQ_j^2}\sigma\equiv\pa{zq_j^2}{\bar\tau}$, since $Q_j^2$ has no term $z^{m-2}$; $p_j^2\in K[z^{2m}]$ has no term
$z^{m-2}$; and $(\bar\sigma\psi^2)^*$ has only exponents of the form $m(1+2^k)2^e$, which are $\not\equiv1\pmod m$, while $\pa{q_j}{\cdot}$ only sees the exponents $mK+1$. So
$b_{j,1}=\pa{zq_j^2}{\bar\tau}+\pa{q_j}{\bar\tau^*}=\pa{zq_j^2}{\bar\tau^*}$ by~\eqref{C:C8:rule}, that is
$$
b_{j,1}=\sum_K[w^K]r_j\,\bar\tau^*_{2mK+2},\qquad\bar\tau^*_n=\sum_{e\ge0,\ 2^e\mid n}\bar\tau_{n/2^e}.
$$

\emph{The conditions.} By~\eqref{C:C8:gen}, for a sequence $(c_K)$ in~$K$,
$$
\sum_{j\ge0}\Bigl(\sum_K[w^K]r_j\,c_K\Bigr)y^j=\frac1{1+y}\sum_{K\ge0}c_K\,v^K,\qquad v=\frac y{(1+y)^2},
$$
and as $v$ has order $1$ in~$y$, $\sum_K[w^K]r_jc_K=1$ for every $j$ if and only if $c_0=1$ and $c_K=0$ for $K\ge1$. With $c_K=\bar\tau_{2mK+1}$ this is: $\bar\tau_1=1$ and
$\bar\tau_{2mK+1}=0$ $(K\ge1)$. With $c_K=\bar\tau^*_{2mK+2}+\bar\tau_{2mK+3}$ it is: $\bar\tau^*_2+\bar\tau_3=\bar\tau_2+\bar\tau_1+\bar\tau_3=1$, that is $\bar\tau_2=\bar\tau_3$ once
$\bar\tau_1=1$; and $\bar\tau^*_{2mK+2}+\bar\tau_{2mK+3}=0$ for $K\ge1$. None of the indices in these conditions is equal to~$m$: for $m=4$ they are $1$, $8K+1$, $2$, $3$, $8K+2$, $4K+1$, $8K+3$;
for $m=5$, $(10K+2)/2^e$ is never $5$, since $5\nmid10K+2$. So $\bar\tau_n=\sigma_n/2\bmod2$ for all of them, and the conditions are (a), (b), (c). For $m=4$, $8K+2=2(4K+1)$ with $4K+1$ odd,
which gives the form of (c).

\emph{Finitely many conditions.} Let $10K+2=i\,2^E$ ($m=5$; the case $m=4$ is similar and simpler), $i$ odd. If $i>N$ and $10K+3>N$, (c) is empty. If $i\le N$, the sum in (c) is
$\sum_{e\le E,\ i2^e\le N}\sigma_{i2^e}$, which does not depend on $E$ once $i2^E>N$; the admissible $E$ for a given $i$ form one class modulo~$4$. So (c) reduces to the $K$ with
$10K+2\le32N$, and (a) to $K\le N/(2m)$. (The program checks $K\le7N+8$.)

\subsection{Examples}

\begin{Example}[$\bar\sigma=x^4$]
$\rho=1-4x-4x^2-4x^3+2x^4$: $t=1$, $\sigma=-2x-2x^2-2x^3+x^4$. Conditions (a)--(c) hold: $\sigma_1=-2$, $\sigma_2=\sigma_3$, and all the other coefficients vanish. So
$\nu_2(H_n(f))=n+\varepsilon_4(n)$, with $\varepsilon_4=(0,1,2,1)$ on $n\bmod4$. Indeed
$$
H_1,\dots,H_8=-4,\ -112,\ -8624,\ 880656,\ 211734080,\ -96025582336,
$$
$$
50898740306688,\ 106658233356767488,
$$
with valuations $2,4,4,4,6,8,8,8$. At $j=0$: $\bar\tau=x+x^2+x^3$, $D_0=\bar\tau_1=1$, $b_{0,1}=\bar\tau^*_2=\bar\tau_2+\bar\tau_1=0$, $b_{0,2}=\bar\tau_3=1$, so
$H_2(F)=-112/4=-28\equiv4\pmod8$, as Theorem~\ref{C:C8:th}(i) says. For $\rho=1-4x-4x^3+2x^4$ instead, (b) fails ($\sigma_2=0$, $\sigma_3=-2$), and $\nu_2(H_2(f))=6$.
\end{Example}

\begin{Example}[$\bar\sigma=x+x^5$, a finite computation]
$\rho=1+2x-4x^3-4x^4-2x^5$: $t=1$, $\sigma=x-2x^3-2x^4-x^5$, $\lift{\bar\sigma}=x+x^5$, $\tau=-x^3-x^4-x^5$, $\etwo(\bar\sigma)=x^6$. Then
$\etwo(\bar\sigma)+\bar\tau+\bar\sigma=x+x^3+x^4+x^6=v+v^2$ with $v=x+x^2+x^3$: \eqref{C:C8:H} holds with $\kappa=1$. The program finds
$\hat\psi=[0;z+1,\overline{z,\ z^3+z,\ z^5,\ z^3+z,\ z,\ z,\ z}\,]$, $E_{58}=E_2$, and the conditions of Theorem~\ref{C:C8:th}(iii). The degrees give $T=15$ and
$\varepsilon(n)=1$ for $n\equiv3,4,6,9,11,12$, $\varepsilon(n)=2$ for $n\equiv7,8$, $\varepsilon(n)=0$ otherwise $\pmod{15}$. Hence $\nu_2(H_n(f))=n+\varepsilon(n)$ for every $n\ge1$. Indeed
$$
H_1,\dots,H_8=2,\ -4,\ 16,\ -32,\ -96,\ 4224,\ 283136,\ 3394560,
$$
with valuations $1,2,4,5,5,7,9,10$.
\end{Example}

\begin{Example}[$\bar\sigma=x^5$]
$\rho=1-4x-4x^4-2x^5$: $t=1$, $\sigma=-2x-2x^4-x^5$. (a), (b) hold. In (c), a sum can be nonzero only if its chain $10K+2,5K+1,\dots$ meets $1$ or $4$, that is $10K+2=2^E$ ($E\equiv1\pmod4$, $E\ge5$);
then it is $\sigma_4+\sigma_2+\sigma_1=-4\equiv0$ (for $K=3$ the chain is $32,16,8,4,2,1$). So $\nu_2(H_n(f))=n+\varepsilon_5(n)$; the valuations of $H_1,\dots,H_8$ are $2,4,5,5,5,7,9,10$.
\end{Example}

\subsection{The sequences of the search}\label{C:C8:sec:search}

Among the sequences of the search not proved by Theorems C1--C7 and~C9, $898$ have $\rho\equiv1\pmod2$ and a partial quotient of degree $4$ or~$5$ (none of degree $\ge6$).
The law~\eqref{C:C8:law} is proved for $256$ of them (program \texttt{cfcritC8.sage}):
\begin{center}\footnotesize
\renewcommand{\arraystretch}{1.15}\setlength{\tabcolsep}{4pt}
\begin{tabular}{l|c|l|r|l|r|l|l}
$\bar\sigma$ & $t$ & degrees & $T$ & $\varepsilon(n)$, $n\bmod T$ & proved & by & example\\ \hline
$x^4$ & $1,2$ & $4;\ 4$ & $4$ & $0,1,2,1$ & $176$ & Prop.~\ref{C:C8:closed} & $1-4x-4x^2-4x^3+2x^4$\\
$x^5$ & $1$ & $5;\ 5$ & $5$ & $0,1,2,2,1$ & $16$ & Prop.~\ref{C:C8:closed} & $1-4x-4x^4-2x^5$\\
$x+x^5$ & $1$ & $1;\ 1353111$ & $15$ & $1$ at $3,4,6,9,11,12$; $2$ at $7,8$ & $32$ & Prop.~\ref{C:C8:finite} & $1+2x-4x^3-4x^4-2x^5$\\
$x+x^3+x^5$ & $1$ & $1;\ 511$ & $7$ & $1$ at $2,5$; $2$ at $3,4$ & $32$ & Prop.~\ref{C:C8:finite} & $1+2x+2x^3-4x^4-2x^5$
\end{tabular}
\end{center}
For $641$ of the other $642$, Theorem~\ref{C:C8:th}(iii) together with Proposition~\ref{C:C8:closed} or~\ref{C:C8:finite} shows that the law~\eqref{C:C8:law} is false (some $D_j=0$ or some
$b_{j,1}+b_{j,2}=0$; the search observed for them other laws: of excess~$2$ with some $D_j=0$, or of excess $\ge3$): $545$ with $\bar\sigma=x^4$, $48$ with $x+x^3+x^5$, $32$ with $x^3+x^5$, $16$ with $x+x^5$. The last one,
$\rho=1-2x+2x^4+2x^8$ ($\bar\sigma=x+x^4+x^8$), does not satisfy~\eqref{C:C8:H}, and is not decided.

\section{Method C9: \texorpdfstring{$\bar\sigma=x^2$}{sigma = x2 mod 2} with all \texorpdfstring{$D_j=0$}{Dj = 0}, the determinants modulo \texorpdfstring{$8$}{8}}\label{C:sec:C9}

Theorem~\ref{C:th:C2}(ii) leaves open the gaps where $D_j=0$. This section computes the Hankel determinants modulo~$8$ at the first gap (Proposition~\ref{C:C9:prop}, for every $\bar\sigma$), and settles the class $\bar\sigma=x^2$ with all $D_j=0$ (Theorem~\ref{C:C9:th}), whose laws have excess~$2$.

\subsection{The theorem}\label{C:C9:sec:th}

As in Section~\ref{C:sec:C2}, $\rho=1+2^t\sigma$ with $t\ge1$ and $\sigma=\sum_{i\ge1}\sigma_ix^i\in x\Z[x]$, $G=1+2^t\gamma$, $F=\gamma/x$, so that $H_n(f)=2^{tn}H_n(F)$
\eqref{C:eq:Hf}; $\psi=\bar\gamma$, $K=\F_2$, $\hat\psi=[0;a_1,a_2,\dots]$ with convergents $p_j/q_j$, $s_j=\deg q_j$, $Q_j\in\Z[z]$ the lift of $q_j$ with coefficients in
$\{0,1\}$, and $\pa Gv=\sum_mG_mv_{m+1}$ for $G=\sum_mG_mz^m\in\Z[z]$. Put
$$
L(G)=\pa G\gamma\qquad(G\in\Z[z]),\qquad\text{so that}\qquad L(z^m)=\gamma_{m+1}=F_m,\qquad \Lambda_j=L(Q_j^2).
$$
By Lemma~\ref{C:lem:Lambda}, $\Lambda_j\equiv2D_j\pmod4$ whenever $\deg a_{j+1}\ge2$.

The main case of this section is $\bar\sigma=x^2$. By Theorem~\ref{C:th:C3}(i), $\hat\psi=[0;z^2+1,z^2,z^2,\dots]$, $s_j=2j$, every odd $n$ is a gap, and $q_j=r_j(z^2)$, where
$r_0=1$, $r_1=1+w$, $r_{j+1}=wr_j+r_{j-1}$ in $K[w]$. We write
\begin{equation}\label{C:C9:eq:eps}
\varepsilon_{j,k}=[w^k]\,r_j=\binom{j+k}{2k}\bmod2
\end{equation}
(the second equality is \eqref{C:eq:rgen}: $\sum_j[w^k]r_j\,y^j=y^k/(1+y)^{2k+1}$). By the proof of Theorem~\ref{C:th:C3}, $D_j=\sum_k\varepsilon_{j,k}\bar\tau_{4k+1}$ with $\sigma=x^2+2\tau$, so
\begin{equation}\label{C:C9:eq:H}
D_j=0\text{ for every }j\ge0\iff\sigma_{4k+1}\equiv0\pmod4\text{ for every }k\ge0 .
\end{equation}

\setcounter{MTheorem}{8}
\begin{MTheorem}\label{C:C9:th}
Let $t\ge1$ and $\rho=1+2^t\sigma$ with $\bar\sigma=x^2$ and $\sigma_{4k+1}\equiv0\pmod4$ for every $k\ge0$. Put $\sigma_{-1}=0$ and
$$
\kappa_k=\frac{\sigma_{4k+1}+2\sigma_{4k-1}}4\bmod2\qquad(k\ge0).
$$
\begin{enumerate}
\item[(i)] $\nu_2(H_n(f))=tn$ for every even $n\ge0$.
\item[(ii)] For every $j\ge0$,
$$
\frac{H_{2j+1}(f)}{2^{t(2j+1)}}\equiv4\sum_{k=0}^{j}\binom{j+k}{2k}\kappa_k\pmod8 .
$$
So $\nu_2(H_{2j+1}(f))=t(2j+1)+2$ if the sum is odd, and $\nu_2(H_{2j+1}(f))\ge t(2j+1)+3$ if it is even.
\item[(iii)] The law
\begin{equation}\label{C:C9:eq:law}
\nu_2(H_n(f))=tn+2\,[\,n\text{ odd}\,]\qquad(n\ge1)
\end{equation}
holds if and only if
\begin{equation}\label{C:C9:eq:cond}
\sigma_1\equiv4\pmod8\qquad\text{and}\qquad\sigma_{4k+1}\equiv2\,\sigma_{4k-1}\pmod8\quad(k\ge1).
\end{equation}
When it holds, $H_n(f)\ne0$ for every $n\ge1$.
\end{enumerate}
\end{MTheorem}

Note that $\sigma_{4k-1}$ is even, so $2\sigma_{4k-1}\equiv0\pmod4$, and the conditions~\eqref{C:C9:eq:cond} refine $\sigma_{4k+1}\equiv0\pmod4$. They leave $\sigma_2$, the
$\sigma_{2i}$ and the $\sigma_{4k+3}$ free (except for parity), and they hold for one class of $\sigma_{4k+1}$ modulo~$8$ for each $k$. For $\deg\sigma\le4$ they read $\sigma_1\equiv4\pmod8$
and $\sigma_3\equiv0\pmod4$.

The first step of the proof holds for every $\bar\sigma$, and is stated separately, for later use on the other classes.

\begin{Proposition}[the first gap modulo $8$]\label{C:C9:prop}
Let $\bar\sigma\ne v+v^2$ for every $v\in xK[x]$, and let $j\ge0$ with $\deg a_{j+1}\ge2$ and $D_j=0$. For $0\le k<j$ let $d_k=\deg a_{k+1}$,
$$
\omega_k=q_k\,(q_k\hat\psi-p_k)\in\cL,\qquad B_k=\bigl(\Res(z^{a+b}\omega_k)\bigr)_{0\le a,b<d_k}\in K^{d_k\times d_k},
$$
and let $\beta_{k,a}\in K$ be the diagonal entries of $B_k^{-1}$ ($B_k$ is invertible). Then the integers $L(z^aQ_kQ_j)$ $(a<d_k)$ are even, and
$$
H_{s_j+1}(F)\equiv\Lambda_j+4\sum_{k=0}^{j-1}\sum_{a=0}^{d_k-1}\beta_{k,a}\,u_{k,a}\pmod8,\qquad u_{k,a}=\tfrac12L(z^aQ_kQ_j)\bmod2 .
$$
\end{Proposition}

\noindent\emph{Reach.} The search kept $240$ open polynomials with $\bar\sigma=x^2$ and $\sigma_{4k+1}\equiv0\pmod4$ for every $k$. The $180$ of them for which it found the law
\eqref{C:C9:eq:law} (for instance $1-8x-2x^2$, $1-8x-6x^2$) satisfy~\eqref{C:C9:eq:cond}, so Theorem~\ref{C:C9:th} proves them. The other $60$ do not satisfy~\eqref{C:C9:eq:cond} (the search
found a law of excess~$4$ for them); for these, (ii) gives the valuation at the odd $n$ where the sum is odd.

\subsection{Proof of Proposition~\ref{C:C9:prop}}

Let $s=s_j$ and $d=\deg a_{j+1}$, and write $e_k=q_k\hat\psi-p_k$; by \eqref{C:eq:err}, $|e_k|=2^{-s_{k+1}}$, so $|\omega_k|=2^{-d_k}$.

\emph{A basis.} If $g_0,\dots,g_{n-1}\in\Z[z]$ are monic with $\deg g_a=a$, then $(g_a)$ is obtained from $(z^a)$ by a lower unitriangular integer matrix $T$, so that
$\bigl(L(g_ag_b)\bigr)=T\bigl(L(z^{a+b})\bigr)T^{\mathsf T}$ and $H_n(F)=\det\bigl(L(g_ag_b)\bigr)_{0\le a,b<n}$. Take $n=s+1$ and the monic polynomials
$z^aQ_k$ $(0\le k<j$, $0\le a<d_k)$, of degree $s_k+a$, together with $Q_j$. As $s_{k+1}=s_k+d_k$, the degrees $s_k+a$ are exactly $0,1,\dots,s-1$. Hence
$$
H_{s+1}(F)=\det\begin{pmatrix}N&c\\c^{\mathsf T}&\Lambda_j\end{pmatrix},\qquad N=\bigl(L(z^{a+b}Q_kQ_{k'})\bigr),\quad c=\bigl(L(z^aQ_kQ_j)\bigr),
$$
with rows and columns indexed by the pairs $(k,a)$.

\emph{Reduction modulo $2$.} As $\bar\gamma=\psi$, $L(G)\bmod2=\Res(\bar G\hat\psi)$ \eqref{C:eq:pair}.
For an entry of $c$: $z^aq_kq_j\hat\psi=z^aq_kp_j+z^aq_ke_j$, with $\deg(z^aq_k)\le s-1$ and $|e_j|=2^{-s-d}$; so $|z^aq_ke_j|\le2^{-1-d}\le1/8$, the residue is $0$, and $c=2c'$ with
$c'$ integral. For an entry of $N$ with $k<k'$: in the same way its reduction is $\Res(z^{a+b}q_ke_{k'})$, and
$|z^{a+b}q_ke_{k'}|\le2^{(d_k-1)+(d_{k'}-1)+s_k-s_{k'+1}}=2^{s_{k+1}-s_{k'}-2}\le1/4$, since $s_{k+1}\le s_{k'}$; so it is $0$. For $k=k'$ the reduction is
$\Res(z^{a+b}(q_kp_k+\omega_k))=\Res(z^{a+b}\omega_k)$. Hence $\bar N$ is block diagonal, with the blocks $B_k$. In $B_k$, the entry $(a,b)$ is $0$ if $a+b\le d_k-2$ (then
$|z^{a+b}\omega_k|\le1/4$) and $1$ if $a+b=d_k-1$ (the leading coefficient of $\omega_k$); so $\det B_k=1$. In particular $\det N\equiv\det\bar N=1\pmod2$.

\emph{The bordered determinant.} Over any commutative ring,
$\det\begin{pmatrix}N&c\\c^{\mathsf T}&\Lambda\end{pmatrix}=\Lambda\det N-c^{\mathsf T}\operatorname{adj}(N)\,c$ (expand along the last row and the last column). Here
$c^{\mathsf T}\operatorname{adj}(N)c=4\,c'^{\mathsf T}\operatorname{adj}(N)c'$, and, as $\operatorname{adj}(N)$ is symmetric and $c_g'^2\equiv c'_g\pmod 2$,
$$
c'^{\mathsf T}\operatorname{adj}(N)c'\equiv\sum_g\operatorname{adj}(N)_{gg}\,c'_g\pmod2 .
$$
Modulo $2$, $\operatorname{adj}(N)\equiv\det(\bar N)\,\bar N^{-1}=\bar N^{-1}$, which is block diagonal with the blocks $B_k^{-1}$; so the last sum is
$\sum_{k,a}\beta_{k,a}u_{k,a}$. Finally $\Lambda_j\equiv2D_j=0\pmod4$ Lemma~\ref{C:lem:Lambda} and $\det N$ is odd, so $\Lambda_j\det N\equiv\Lambda_j\pmod8$. Since $-4\equiv4\pmod8$, this proves the proposition. \qed

\subsection{The case \texorpdfstring{$\bar\sigma=x^2$}{sigma = x2 mod 2}}

\begin{Lemma}\label{C:C9:lem:diag}
Let $\bar\sigma=x^2$ and $j\ge0$ with $D_j=0$. Then $H_{2j+1}(F)\equiv\Lambda_j\pmod8$.
\end{Lemma}

\begin{proof}
Here $d_k=2$ for every $k$, $\hat\psi=\sum_{i\ge1}z^{-2^i}$, $q_k=r_k(z^2)$ and $p_k\in K[z^2]$ (proof of Theorem~\ref{C:th:C3}). So $\omega_k$ is a series in $z^{-2}$, and
$\Res(z^{a+b}\omega_k)=0$ for $a+b$ even. Hence $B_k=\begin{pmatrix}0&1\\1&0\end{pmatrix}=B_k^{-1}$, all $\beta_{k,a}$ are $0$, and Proposition~\ref{C:C9:prop} gives the claim.
\end{proof}

From now on suppose that $\bar\sigma=x^2$ and $\sigma_{4k+1}\equiv0\pmod4$ for every $k$. Write $\sigma_i=2\tau_i$ for $i$ odd, $\bar\tau_i=\tau_i\bmod2$, and $\varsigma_k=\sigma_{4k+1}/4\bmod2$;
so $\bar\tau_{4k+1}=0$ for every $k$.

\begin{Lemma}\label{C:C9:lem:Lambda}
For every $j\ge0$,
$$
\frac{\Lambda_j}4\equiv\sum_k\varepsilon_{j,k}\,\varsigma_k+\sum_{k\text{ even},\ l\text{ odd}}\varepsilon_{j,k}\,\varepsilon_{j,l}\,\bar\tau_{2k+2l+1}\pmod2,
$$
and $\Lambda_j\equiv0\pmod4$; in particular $D_j=0$.
\end{Lemma}

\begin{proof}
By \eqref{C:eq:gamma}, $\gamma=\sigma+\gamma(x^2)+2^t\sigma\gamma(x^2)$; as $\gamma(x^2)$ has only even powers of~$x$, for every $i\ge0$
\begin{equation}\label{C:C9:eq:godd}
\gamma_{2i+1}=\sigma_{2i+1}+2^t\sum_{m\ge1}\sigma_{2i+1-2m}\,\gamma_m\qquad(\sigma_l=0\text{ for }l\le0).
\end{equation}
All the $\sigma_{2i+1-2m}$ are even. Hence (a) $\gamma_{2i+1}\equiv\sigma_{2i+1}\pmod4$. Moreover (b) $\gamma_{4k+1}\equiv\sigma_{4k+1}\pmod8$: for $t\ge2$ the sum in~\eqref{C:C9:eq:godd} is
multiplied by $2^t\cdot2\equiv0\pmod8$; for $t=1$ it is $2\sum_m2\tau_{4k+1-2m}\gamma_m\equiv4\sum_m\bar\tau_{4k+1-2m}\psi_m\pmod8$, and $\psi_m=1$ only for $m=2^e$, $e\ge1$, where the index
$4k+1-2^{e+1}$ is $\equiv1\pmod4$, so that $\bar\tau_{4k+1-2^{e+1}}=0$.

Now $Q_j=\sum_k\varepsilon_{j,k}z^{2k}$ with $\varepsilon_{j,k}\in\{0,1\}$, so $Q_j^2=\sum_k\varepsilon_{j,k}z^{4k}+2\sum_{k<l}\varepsilon_{j,k}\varepsilon_{j,l}z^{2k+2l}$ and
$$
\Lambda_j=\sum_k\varepsilon_{j,k}\gamma_{4k+1}+2\sum_{k<l}\varepsilon_{j,k}\varepsilon_{j,l}\gamma_{2k+2l+1}
\equiv4\sum_k\varepsilon_{j,k}\varsigma_k+4\sum_{k<l}\varepsilon_{j,k}\varepsilon_{j,l}\bar\tau_{2k+2l+1}\pmod8,
$$
by (b) and by (a) ($2\gamma_{2i+1}\equiv2\sigma_{2i+1}=4\tau_{2i+1}\pmod8$). If $k+l$ is even, $\bar\tau_{2k+2l+1}=0$; the pairs $k<l$ with $k+l$ odd are the pairs made of one even and one odd index.
The same computation modulo $4$ gives $\Lambda_j\equiv0\pmod4$, so $D_j=0$ by Lemma~\ref{C:lem:Lambda}.
\end{proof}

\begin{Lemma}\label{C:C9:lem:norm}
In $K[w]$ write $r_j=E_j+O_j$, where $E_j$ and $O_j$ have only even and only odd powers of $w$. Then, for every $j\ge0$,
$$
E_j^2+wE_jO_j+O_j^2=1,\qquad\text{hence}\qquad [w^{2m+1}](E_jO_j)=\varepsilon_{j,m+1}\quad(m\ge0).
$$
\end{Lemma}

\begin{proof}
Put $\Phi_j=E_j^2+wE_jO_j+O_j^2$ and $\Psi_j=E_jE_{j-1}+O_jO_{j-1}$. Taking the even and the odd parts of $r_{j+1}=wr_j+r_{j-1}$ gives $E_{j+1}=wO_j+E_{j-1}$ and
$O_{j+1}=wE_j+O_{j-1}$. Then, over $K$,
$$
\Psi_{j+1}=(wO_j+E_{j-1})E_j+(wE_j+O_{j-1})O_j=\Psi_j,\qquad
\Phi_{j+1}=w^2\Phi_j+\Phi_{j-1}+w^2\Psi_j,
$$
by expanding $E_{j+1}^2=w^2O_j^2+E_{j-1}^2$, $O_{j+1}^2=w^2E_j^2+O_{j-1}^2$ and $wE_{j+1}O_{j+1}=w^3E_jO_j+w^2(O_jO_{j-1}+E_jE_{j-1})+wE_{j-1}O_{j-1}$. From $E_0=1$, $O_0=0$,
$E_1=1$, $O_1=w$ we get $\Phi_0=\Phi_1=1$ and $\Psi_1=1$; so $\Psi_j=1$ for $j\ge1$, and by induction $\Phi_j=1$ for every $j$.

As $E_j^2+O_j^2=r_j^2=r_j(w^2)$ over $K$, the identity reads $wE_jO_j=r_j(w^2)+1$. Compare the coefficients of $w^{2m+2}$.
\end{proof}

\begin{proof}[Proof of Theorem~\ref{C:C9:th}]
(i) The even $n$ are the $s_j=2j$, and $\nu_2(H_{s_j}(f))=ts_j$ by Theorem~\ref{C:th:C2}(i).

(ii) In Lemma~\ref{C:C9:lem:Lambda}, the pairs ($k$ even, $l$ odd) with $k+l=2m+1$ contribute to $\bar\tau_{4m+3}$ the coefficient $\sum\varepsilon_{j,k}\varepsilon_{j,l}=[w^{2m+1}](E_jO_j)$,
which is $\varepsilon_{j,m+1}$ by Lemma~\ref{C:C9:lem:norm}. So
$$
\frac{\Lambda_j}4\equiv\sum_k\varepsilon_{j,k}\varsigma_k+\sum_{m\ge0}\varepsilon_{j,m+1}\bar\tau_{4m+3}=\sum_k\varepsilon_{j,k}\kappa_k\pmod2,
$$
because $\kappa_0=\varsigma_0$ and $\kappa_k=\varsigma_k+\bar\tau_{4k-1}$ for $k\ge1$ (indeed $2\sigma_{4k-1}/4=\tau_{4k-1}$). By Lemma~\ref{C:C9:lem:Lambda}, $D_j=0$, so Lemma~\ref{C:C9:lem:diag} gives
$H_{2j+1}(F)\equiv\Lambda_j\pmod8$. With $H_n(f)=2^{tn}H_n(F)$ and~\eqref{C:C9:eq:eps} this is~(ii); note $\varepsilon_{j,k}=0$ for $k>j$.

(iii) By (i) and (ii), the law holds if and only if $\sum_k\varepsilon_{j,k}\kappa_k=1$ for every $j\ge0$. Here $\varepsilon_{j,0}=1$, $\varepsilon_{j,j}=1$ and $\varepsilon_{j,k}=0$ for
$k>j$. If $\kappa_0=1$ and $\kappa_k=0$ for $k\ge1$, every sum is $\varepsilon_{j,0}=1$. Conversely, $j=0$ gives $\kappa_0=1$, and if $\kappa_1=\dots=\kappa_{j-1}=0$, the equation for $j$
reads $1+\kappa_j=1$, so $\kappa_j=0$. Finally $\kappa_0=1$ means $\sigma_1\equiv4\pmod8$, and $\kappa_k=0$ means $\sigma_{4k+1}\equiv-2\sigma_{4k-1}\equiv2\sigma_{4k-1}\pmod8$
(as $4\mid2\sigma_{4k-1}$). Then every $\nu_2(H_n(f))$ is finite.
\end{proof}

\begin{Remark}
As in Theorem~\ref{C:th:C3}, (ii) has a generating function: over $K$,
$$
\sum_{j\ge0}\frac{\Lambda_j}4\,y^j\equiv\frac1{1+y}\sum_k\kappa_k\Bigl(\frac y{(1+y)^2}\Bigr)^k .
$$
So, for every $\sigma$ of the theorem, the set of the odd $n$ with $\nu_2(H_n(f))=tn+2$ is given by an explicit linear recurrent sequence over~$K$.
\end{Remark}

\subsection{Examples}

\begin{Example}
$\rho=1-8x-2x^2$: $t=1$, $\sigma=-4x-x^2$, $\sigma_1=-4\equiv4\pmod8$. By Theorem~\ref{C:C9:th}, $\nu_2(H_n(f))=n+2[\,n\text{ odd}\,]$. Indeed
$$
H_1,\dots,H_8=-8,\ 612,\ 318496,\ 208524688,\ 153650403200,\ 741707356820032,
$$
$$
-19835982141502422528,\ 109914205101283367805184,
$$
with valuations $3,2,5,4,7,6,9,8$.
\end{Example}

\begin{Example}
$\rho=1+16x+4x^2+8x^3+16x^5$: $t=2$, $\sigma=4x+x^2+2x^3+4x^5$; $\sigma_1=4$ and $\sigma_5=4\equiv2\sigma_3\pmod8$. By Theorem~\ref{C:C9:th}, $\nu_2(H_n(f))=2n+2[\,n\text{ odd}\,]$. Indeed
$$
H_1,\dots,H_8=16,\ -3824,\ 15851264,\ -59740999424,\ 441852426694656,
$$
$$
31077398955879534592,\ 19581102425589661934223360,\ -1014472751462471285698939781120,
$$
with valuations $4,4,8,8,12,12,16,16$. For $\rho=1+16x+4x^2+8x^3$ instead, $\sigma_5=0\not\equiv4$: $\kappa=(1,1)$, and (ii) gives $H_3(f)/2^6\equiv4(\varepsilon_{1,0}+\varepsilon_{1,1})=0\pmod8$. Indeed
$H_3=15912448=2^9\cdot31079$, and $\nu_2(H_3)=9\ge2\cdot3+3$.
\end{Example}

\subsection{The other classes}\label{C:C9:sec:other}

For the other classes in which some $D_j=0$ and all partial quotients have degree at most~$3$ (in the search: $\bar\sigma=x+x^2+x^4$, $x^2+x^3+x^4$, $x^2+x^3$, $x^3$, $x+x^3$, about $1100$
open polynomials with a law of excess~$2$), Proposition~\ref{C:C9:prop} reduces $H_{s_j+1}(F)$ modulo $8$ to two quantities: $\Lambda_j$ modulo $8$, and the correction
$\sum\beta_{k,a}u_{k,a}$. For $\bar\sigma=x^2$ the correction vanishes because everything is a function of $z^2$ (Lemma~\ref{C:C9:lem:diag}), and $\Lambda_j$ needs only $\sigma$ modulo~$8$
(Lemma~\ref{C:C9:lem:Lambda}). In general the $\beta_{k,a}$ need not vanish, the $u_{k,a}$ are pairings of $\gamma$ with products $z^aQ_kQ_j$ for $k<j$ (they are not of the
finite-state form of Proposition~\ref{C:prop:finite} in an obvious way), and $\Lambda_j$ modulo~$8$ involves $\gamma$ modulo~$8$, where the term $2^t\sigma\gamma(x^2)$ no longer disappears. These are
the two steps to be done for each class. Also, for a gap of degree $d=3$ the point $s_j+2$ must be treated too; Lemma~\ref{C:lem:mod4} gives it only modulo~$4$.

\section{How the methods are related}\label{C:sec:rel}

Theorem~\ref{C:th:C1} is the case of Theorem~\ref{C:th:C2} in which every partial quotient of $\hat\psi$ has degree~$1$ (Lemma~\ref{C:lem:hank2}). Theorem~\ref{C:th:C3}, for
$m\in\{2,3\}$, is the case $\bar\sigma=x^m$ of Theorem~\ref{C:th:C2}, made explicit, and Theorem~\ref{C:C6:th} does the same for every class with all $\deg a_j\le3$. So every polynomial with
$\rho\equiv1\pmod2$ and $\bar\sigma\ne v+v^2$ proved here is proved by Theorem~\ref{C:th:C2}.

Theorems~\ref{C:C4:th:main}, \ref{C:C4:th:a}, \ref{C:C4:th:b} and~\ref{C:C5:th} treat polynomials to which Theorem~\ref{C:th:C2} does not apply: in both cases the reduction of the series is rational, one graft is made, and the
key Lemma~\ref{C:lem:gap} is applied to the new series~$\Phi$. In Theorem~\ref{C:C4:th:main} the series $\gamma$ satisfies the equation~\eqref{C:eq:gamma} with $t=1$ and the rational function $\mu$ in the
place of~$\sigma$. Theorems~\ref{C:C7:th} and~\ref{C:C7:th:b} are Theorems~\ref{C:C4:th:main} and~\ref{C:C4:th:b} for the slopes $t\ge2$, with the same proofs.

Theorems~\ref{C:C8:th} and~\ref{C:C9:th} go one level beyond Theorem~\ref{C:th:C2}. Theorem~\ref{C:C8:th} treats the interior points of the gaps of degree $4$ and~$5$, where
Theorem~\ref{C:th:C2}(ii) gives only $\nu_2\ge tn+2$; its Lemma~\ref{C:C8:mod8} is Lemma~\ref{C:lem:gap} with a $2\times2$ (or $3\times3$) block in the place of $\Lambda_j$, and its $b_{j,2}$ is computed as $D_j$ in
Lemma~\ref{C:lem:Lambda}; for $b_{j,1}$ a congruence modulo~$4$ (Lemma~\ref{C:C8:witt}) is needed. Its polynomials are not proved by Theorem~\ref{C:th:C2}, as a partial quotient has degree $\ge4$. Theorem~\ref{C:C9:th} treats the first point $s_j+1$ of the gaps where $D_j=0$: Lemma~\ref{C:lem:gap} gives $H_{s_j+1}$ modulo~$4$, and Proposition~\ref{C:C9:prop} gives it modulo~$8$ when this is~$0$
modulo~$4$, by the same bordered determinant. Its polynomials are not proved by Theorem~\ref{C:th:C2}, as some $D_j=0$.

\section{What is not proved}\label{C:sec:open}

The search kept $17508$ polynomials; $13631$ are proved here. \redtext{The laws of the other $3877$ are numerical observations
($12\le n\le500$), not proofs.} They are of the following kinds.

\begin{center}
\footnotesize\renewcommand{\arraystretch}{1.12}
\begin{tabular}{l|r|l}
kind & sequences & an example\\ \hline
$\rho\equiv1\ (2)$, $\deg a_j\le3$ for all $j$, but some $D_j=0$, not proved by C9 & $1253$ & $1-2x+2x^3$\\
$\rho\equiv1\ (2)$, a partial quotient of degree $\ge4$, not proved by C8 & $642$ & $1-4x+2x^4$\\
$\rho\equiv1\ (2)$, $\psi$ a polynomial ($\bar\sigma=v+v^2$), not proved by C5 & $427$ & $1-4x-4x^2$\\
$\bar\rho=1+x$, not proved by C4a, C4b, C7b & $112$ & $1+x-4x^2-8x^4$\\
$\bar\rho=1+x^2$ & $808$ & $1-2x-x^2$\\
$\bar\rho=1+x+x^2+x^3$ & $384$ & $1-x+x^2+x^3+2x^4$\\
$\bar\rho=1+x^4$ & $101$ & $1+4x+2x^3-x^4-2x^5$\\
$\bar\rho=1+x+x^2$ & $78$ & $1+x-7x^2$\\
$\bar\rho$ of degree $3$ to $6$, other & $72$ &
\end{tabular}
\end{center}

\begin{itemize}
\item \emph{Some $D_j=0$.} Theorem~\ref{C:th:C2}(ii) gives $\nu_2(H_n(f))\ge tn+2$ at the corresponding gaps; the laws observed there have slope~$t$ and excess $2$ to~$5$ ($4$ of
them have a bounded excess which is not periodic). They need
the next level: $H_{s_j+1}(f)$ modulo~$8$. Proposition~\ref{C:C9:prop} gives it for every $\bar\sigma$, and Theorem~\ref{C:C9:th} settles $\bar\sigma=x^2$ with all $D_j=0$ ($180$ polynomials;
the other $60$ of this class have a law of excess~$4$). The next family is $\bar\sigma=x^3$ with $\sigma_1\equiv0\pmod4$, for instance $\rho=1+8x+2x^3$, with the observed law
$\nu_2(H_n)=n+2[\,3\nmid n\,]$; Section~\ref{C:C9:sec:other} lists what is missing for the other classes.
\item \emph{A partial quotient of degree at least $4$}: $\bar\sigma\in\{x^4,\ x^5,\ x+x^5,\ x^3+x^5,\ x+x^3+x^5,\ x+x^4+x^8\}$ ($898$ polynomials, all their partial quotients have
degree at most~$5$). Theorem~\ref{C:C8:th} proves $256$ of them (Section~\ref{C:C8:sec:search}). For $641$ of the other $642$ it shows that the law of excess~$2$ is false (some $D_j=0$ or some
$b_{j,1}+b_{j,2}=0$): they need the determinants modulo $16$, or modulo~$8$ at a first gap with $D_j=0$ (as in Proposition~\ref{C:C9:prop}). The last one, $1-2x+2x^4+2x^8$, does not satisfy (H).
\item \emph{$\psi$ a polynomial}: $\bar\sigma\in\{x+x^2,\ x+x^4,\ x^2+x^4\}$. Then $H_n(\psi/x)=0$ for $n>\deg\psi$, so $H_n(f)/2^{tn}$ is even for these~$n$, and a graft is needed. For $\bar\sigma=x+x^2$ the search
kept $710$ polynomials, and Theorem~\ref{C:C5:th} proves $480$ of them. For $179$ others some $D_j=0$, and for the last $51$ a second graft is needed. The other $197$ polynomials have $\bar\sigma=x+x^4$ or $x^2+x^4$.
The observed laws have slope $t+1$ (most of them), $t+2$ or $t+3$; for $2$ polynomials only a law on the real size of $H_n$ is observed.
\item \emph{$\bar\rho=1+x$.} Theorems~\ref{C:C4:th:main}(i) and~\ref{C:C7:th}(i) still give $\nu_2(H_n)=t(n-1)$ on an explicit set of~$n$ when $\psi$ is not rational. Theorem~\ref{C:C4:th:a} applies to $8$ of the $112$ polynomials, but some $D_j=0$ or a partial
quotient has degree $\ge4$; Theorem~\ref{C:C4:th:b} applies to $6$ of them and Theorem~\ref{C:C7:th:b} to $1$, but the condition fails. For the other $97$ no theorem applies.
\item \emph{$\bar\rho\ne1,\,1+x$.} Then $\bar f=(1/\bar\rho-1)/x$ is a rational function, all its Hankel determinants vanish for large $n$, and one or more grafts are needed
first.
\end{itemize}

\startcase{D}
\part{Base two, shift one: Hankel determinants with exactly one zero}

\section{Setting}

Let $\rho(x)=1+c_1x+\cdots+c_rx^r\in\Z[x]$, let
\begin{equation}\label{D:eq:G}
G(x)=\sum_{i\ge0}g_ix^i=\prod_{k\ge0}\rho\bigl(x^{2^k}\bigr),\qquad\text{so that}\qquad G(x)=\rho(x)\,G(x^2),\quad G(0)=1,
\end{equation}
and let $f=(G-1)/x$. For a power series $F=\sum_if_ix^i$ let $H_n(F)=\det(f_{i+j})_{0\le i,j\le n-1}$, with $H_0(F)=1$. This part is
devoted to the shifted determinants
$$
H_n:=H_n(f)=\det(g_{i+j+1})_{0\le i,j\le n-1}\qquad(n\ge1)
$$
in the case where \emph{exactly one} of them vanishes. As $H_1=g_1=c_1$, the condition $c_1=0$ gives the zero $H_1=0$; then the problem is to
prove $H_n\ne0$ for every $n\ge2$. We do this by computing $\nu_2(H_n)$, where $\nu_2$ is the $2$-adic valuation. A bar is the reduction modulo~$2$.
As in the other parts, the \emph{slope} of a law $\nu_2(H_n)=tn+\mathrm{const}+\varepsilon(n)$, with $\varepsilon\ge0$ periodic of minimum~$0$, is~$t$,
and its \emph{excess} is the largest value of~$\varepsilon$.

Section~\ref{D:sec:class} explains where the laws of this case come from, and classifies them. Section~\ref{D:sec:D1} contains the first theorem: an infinite family, with
one law for each slope $t\ge2$. Its proof is in Sections~\ref{D:sec:forms}--\ref{D:sec:end}. Section~\ref{D:sec:open} says what is not proved.

\section{Classification: perturbations of a rational series}\label{D:sec:class}

Let $\Z_{(2)}\subset\Q$ be the ring of the fractions with an odd denominator.

\begin{Proposition}\label{D:prop:rat}
Let $t\ge1$ and let $f_0\in\Z_{(2)}[[x]]$ be a rational function whose Hankel matrix $(f_{0,i+j})_{i,j\ge0}$ has the rank $r$ over~$\Q$. If $f\equiv f_0\pmod{2^t}$, then
$\nu_2(H_n(f))\ge t(n-r)$ for every $n\ge r$.

In particular this holds if $\rho(x)\equiv P(x^2)/P(x)\pmod{2^t}$ with a rational function $P\in\Z_{(2)}[[x]]$, $P(0)=1$, and $f_0=(1/P-1)/x$.
\end{Proposition}

\begin{proof}
Let $M_0$ and $M_0+2^tM_1$ be the Hankel matrices of order $n$ of $f_0$ and~$f$. In $\det(M_0+XM_1)$, the coefficient of $X^k$ is a sum of products of a minor of
order $n-k$ of $M_0$ and a minor of $M_1$, up to signs. It vanishes for $k<n-r$. For the second statement, the products $\prod_{k<K}\rho(x^{2^k})\equiv P(x^{2^K})/P(x)$ converge to
$G\equiv1/P\pmod{2^t}$.
\end{proof}

The search (Section~\ref{intro:search} of the introduction) found $36$ polynomials with exactly one zero and a law; $25$ of them have a periodic $2$-adic law. For all these $25$
polynomials the class of $\rho$ modulo~$4$ is one of the following four, and in each of the four classes $\rho\equiv P(x^2)/P(x)\pmod 4$ with $P$ rational.
\begin{center}
\footnotesize\renewcommand{\arraystretch}{1.15}\setlength{\tabcolsep}{3pt}
\begin{tabular}{c|l|l|r|l|l}
 & $\rho$ modulo $4$ & $P$ & seq. & slope: excess, period & simplest $\rho$\\ \hline
I & $1+x^2$ & $1-x^2$ & $10$ & $2$: $3$, $8$ \ ($6$ seq.) & $1-3x^2+4x^3$\\
 & & & & $2$: $2$, $16$ \ ($2$ seq.) & $1+x^2-4x^4+4x^5$\\
 & & & & $3$: $4$, $16$ \ ($2$ seq.) & $1-7x^2+8x^3$\\ \hline
II & $1+x^4$ & $1-x^4$ & $5$ & $2$: $6$, $32$ \ ($4$ seq.) & $1+4x^2-3x^4-4x^5$\\
 & & & & $2$: $6$, $16$ \ ($1$ seq., $H_2=0$) & $1+4x+4x^2-3x^4+4x^5$\\ \hline
III & $1+2x^2+x^4$ & $(1-x^2)^2$ & $4$ & $2$: $6$ or $7$, $16$ or $32$ & $1-2x^2-4x^3+5x^4-4x^5$\\ \hline
IV & $1-x^2+2x^3+2x^4$ & $(1-x^2)\Bigl(1+\dfrac{2x^2}{1+x}\Bigr)$ & $6$ & $2$: $2$, $8$ \ ($5$ seq.) & $1-x^2+2x^3-2x^4$\\
 & & & & $3$: $2$, $8$ \ ($1$ seq.) & $1-5x^2-2x^3-2x^4+4x^5$
\end{tabular}
\end{center}
For the families I, II and III the value of $P$ is clear. For IV, modulo~$4$, $P(x^2)/P(x)$ is $(1+x^2)(1+2s)$ with
$$
s=\frac{x^2}{1+x}+\frac{x^4}{1+x^2}\equiv\frac{x^2+x^3+x^4}{1+x^2}\pmod2,
$$
which gives $1+x^2+2(x^2+x^3+x^4)$. So Proposition~\ref{D:prop:rat} gives $\nu_2(H_n)\ge2n+O(1)$ for the $25$ polynomials: this is where the slope~$2$ comes from. In
the family~I, if $\rho\equiv1+x^2\pmod{2^t}$, then $P=1-x^2$ works modulo $2^t$, $f_0=x/(1-x^2)$, $r=2$, and
\begin{equation}\label{D:eq:lower}
\nu_2(H_n)\ge t(n-2)\qquad(n\ge2).
\end{equation}

\begin{Remark}
\redtext{(Numerical.)} For each of the $25$ polynomials, the slope of the law is the largest $t$ for which $G$ modulo~$2^t$ is seen to be ultimately periodic. This suggests to look for
laws by starting from a rational function $1/P$, and not from the coefficients of~$\rho$.
\end{Remark}

\section{Theorem D1}\label{D:sec:D1}

We study the family~I: $\rho=1+x^2+2^t\sigma$ with $t\ge2$. We need some notation. In $\F_2[[y]]$ let
\begin{equation}\label{D:eq:mu}
\mu=\frac y{(1+y)^2},\qquad e=\frac y{1+y},\qquad\text{so that}\qquad e+e^2=\mu .
\end{equation}
Define $p_m\in\F_2[\mu,\mu^{-1}]$, $m\in\Z$, by
\begin{equation}\label{D:eq:p}
p_0=p_1=p_2=0,\quad p_3=\mu,\qquad p_{m+4}=\mu\,(p_{m+1}+p_m)\quad(m\in\Z).
\end{equation}
Thus $p_{-1}=p_{-2}=p_{-3}=p_{-4}=1$, $p_4=p_5=0$, $p_6=p_7=\mu^2$. For $l\ge1$ let $h_l\in y\F_2[[y]]$ be the unique solution of
\begin{equation}\label{D:eq:h}
h_l+h_l^2=\mu\,p_{l-4},\qquad\text{that is,}\qquad h_l=\sum_{k\ge0}(\mu\,p_{l-4})^{2^k};
\end{equation}
note that $\mu p_{l-4}\in y\F_2[[y]]$ for $l\ge1$. Put, with $[\,P\,]=1$ if $P$ holds and $0$ otherwise,
\begin{equation}\label{D:eq:AB}
A_l=h_l+[\,l\text{ odd}\,]\,p_{(l-1)/2},\qquad B_l=h_l+[\,l\text{ even}\,]\,p_{l/2}\qquad(l\ge1),
\end{equation}
and let $\Ev(S)$ be the even part of $S\in\F_2[[y]]$, that is, $\Ev(\sum s_iy^i)=\sum s_{2i}y^{2i}$. The first values are
\begin{equation}\label{D:eq:table}
\renewcommand{\arraystretch}{1.15}
\begin{array}{c|ccccccccc}
l&1&2&3&4&5&6&7&8&9\\ \hline
h_l&e&e&e&0&0&0&e^2&0&0\\
A_l&e&e&e&0&0&0&e&0&0\\
B_l&e&e&e&0&0&\mu&e^2&0&0
\end{array}
\end{equation}

\begin{MTheorem}\label{D:th:D1}
Let $t\ge2$ and $\rho=1+x^2+2^t\sigma$, where $\sigma=\sum_{i\ge2}\sigma_ix^i\in\Z[x]$ satisfies
\begin{equation}\label{D:eq:hyp}
\sigma=x^4+x^5+\epsilon\,(x^2+x^6)+2\tau,\qquad\epsilon\in\{0,1\},\quad\tau=\tau_3x^3+\tau_5x^5+\sum_{l\ge1}\tau_{2l}x^{2l}\in\Z[x].
\end{equation}
Let $\tau'=\tau+\epsilon x^6$, with the coefficients $\tau'_i$.
\begin{enumerate}
\item[(i)] $H_1=0$. For $n\ge2$, put $N=n-2$. Then
$$
\nu_2(H_n)=\begin{cases}t(n-2)&\text{if }N\equiv0,1,3,4\pmod8,\\t(n-2)+1&\text{if }N\equiv2\pmod8\text{ or }N\equiv5,7\pmod{16},\end{cases}
$$
and $\nu_2(H_n)\ge t(n-2)+2$ if $N\equiv6\pmod8$ or $N\equiv13,15\pmod{16}$.
\item[(ii)] The law
\begin{equation}\label{D:eq:law}
\nu_2(H_n)=t(n-2)+E(n-2),\qquad E=(0,0,1,0,0,1,2,1,0,0,1,0,0,2,2,2)^*,
\end{equation}
where $E$ has the period~$16$, holds for every $n\ge2$ if and only if
\begin{equation}\label{D:eq:cond}
\bar\tau'_5\,e+\sum_{l\ge1}\bar\tau'_{2l}A_l=e\qquad\text{and}\qquad\Ev\Bigl(\bar\tau'_5\,e+\sum_{l\ge1}\bar\tau'_{2l}B_l\Bigr)=e^2\qquad\text{in }\F_2[[y]].
\end{equation}
\end{enumerate}
When the law holds, $H_1=0$ is the only zero: $H_n\ne0$ for every $n\ge2$.
\end{MTheorem}

\begin{Corollary}\label{D:cor:D1}
Let $\sigma$ be as in~\eqref{D:eq:hyp}, of degree at most~$19$. Then the law~\eqref{D:eq:law} holds if and only if
\begin{equation}\label{D:eq:corcond}
\sigma_2+\sigma_4+\sigma_5+\sigma_6+\sigma_{14}\equiv0\pmod4 .
\end{equation}
\end{Corollary}

\begin{proof}
Only $l\le9$ occurs. Let $S=\bar\tau'_2+\bar\tau'_4+\bar\tau'_5+\bar\tau'_6+\bar\tau'_{14}$. By~\eqref{D:eq:table} the first condition of~\eqref{D:eq:cond} is $Se=e$, that is, $S=1$. In the
second one, $\Ev(\mu)=0$ and $\Ev(e^2)=e^2$, since $\mu=y/(1+y^2)$ is odd and $e^2$ is even; so $\Ev(e)=\Ev(\mu+e^2)=e^2$, and the condition is $Se^2=e^2$, again $S=1$. Finally the
left-hand side of~\eqref{D:eq:corcond} is $2+2\epsilon+2(\tau_2+\tau_4+\tau_5+\tau_6+\tau_{14})\equiv2+2S\pmod4$, because
$\tau'_6=\tau_6+\epsilon$.
\end{proof}

The conditions depend only on $\sigma$ modulo~$4$; they do not depend on~$t$, on $\tau_3$, nor, in the corollary, on the coefficients
$\sigma_8$, $\sigma_{10}$, $\sigma_{12}$, $\sigma_{16}$ and $\sigma_{18}$ (which have to be even).

\subsection*{Examples}

\begin{Example}\label{D:ex:1}
$\sigma=\pm(x^4-x^5)$: for every $t\ge2$ the polynomials
$$
\rho=1+x^2+2^tx^4-2^tx^5\qquad\text{and}\qquad\rho=1+x^2-2^tx^4+2^tx^5
$$
satisfy the law~\eqref{D:eq:law}, since $\sigma_4+\sigma_5=0$. For $t=2$ these are the two sequences of the search with this law. For $\rho=1+x^2+4x^4-4x^5$ we have
$f=x+5x^3-4x^4+x^5+\cdots$, and $H_1,\dots,H_5$ are $0$, $-1$, $4=2^2$, $736=2^5\cdot23$, $6848=2^6\cdot107$.
\end{Example}

\begin{Example}\label{D:ex:2}
$\epsilon=1$: $\sigma=x^2+x^4+x^5+x^6$ has $\sigma_2+\sigma_4+\sigma_5+\sigma_6=4$. So $\rho=1+x^2+2^t(x^2+x^4+x^5+x^6)$ satisfies the law for every $t\ge2$. For $t=2$,
$\rho=1+5x^2+4x^4+4x^5+4x^6$, and $H_1,\dots,H_5$ are $0$, $-25$, $-100=-2^2\cdot25$, $5536=2^5\cdot173$, $-216768=-2^6\cdot3387$.
\end{Example}

\begin{Example}
The condition is necessary: for $\sigma=x^4+x^5$, $\sigma_4+\sigma_5=2$, and the law fails. For $\rho=1+x^2+4x^4+4x^5$ the first failure is at $n=8$, where $\nu_2(H_n)=16$ and not~$14$.
\end{Example}

\section{Known results}\label{D:sec:known}

These results are quoted without proof. We use the H-fraction of a power series and its indices $s_j$ and exponents~$k_j$, as recalled in~\cite[Sect.~2]{HanStern}.

\begin{Lemma}[grafting, {\cite{p94}}; {\cite[Lem.~2.1]{HanStern}}]\label{D:lem:graft}
If $F=vx^k/(U-x^{k+2}F_1)$ with a constant $v\ne0$, $\deg U\le k+1$ and $U(0)=1$, then $H_n(F)=(-1)^{k(k+1)/2}v^nH_{n-k-1}(F_1)$ for $n\ge k+1$.
\end{Lemma}

\begin{Lemma}[{\cite[Lem.~2.2]{HanStern}}]\label{D:lem:adj}
Let $S$ be a symmetric matrix over $\F_2$ of order $m$ and of rank $m-1$, and let $w$ be the nonzero vector of its kernel. Then $\adj(S)=ww\T$. If the rank is smaller than $m-1$, then
$\adj(S)=0$.
\end{Lemma}

In the next lemma $\operatorname{val}$ is the valuation of $\F_2((y))$ with $\operatorname{val}(y)=1$, extended to an algebraic closure.

\begin{Lemma}[{\cite[Lem.~3.9]{HanStern}}]\label{D:lem:res}
Let $\eta\in\F_2[[y]]$ with $\eta(0)\ne0$, let $W\in\F_2[[y]][x]$ have degree less than $d$ in~$x$, and suppose that $V=\eta(y)x^d+yW(x)$ has $d$ distinct roots
$x_1,\dots,x_d$. Then $\operatorname{val}(x_i)\ge1/d$, and for every $F\in\F_2[[x]]$, in $\F_2((x))[[y]]$,
$$
[x^{-1}]\,\frac{F(x)}{V(x)}=\sum_{i=1}^d\frac{F(x_i)}{V'(x_i)} .
$$
\end{Lemma}

\section{Step 1: one graft, and three ternary quadratic forms}\label{D:sec:forms}

For a Laurent series $S$ let $[S]_+$ be the part of $S$ formed by the powers $x^k$ with $k\ge0$. For $S\in\F_2((x))$ let $S^{[0]}=\sum_is_{2i}x^i$ and
$S^{[1]}=\sum_is_{2i+1}x^i$, so that $S=S^{[0]}(x)^2+xS^{[1]}(x)^2$.

In this section and in the next one, $\sigma\in x^2\Z[x]$ is a polynomial whose only odd powers are $x^3$ and~$x^5$, with $\sigma_3$ even and $\sigma_5$ odd. Put
\begin{equation}\label{D:eq:Lam}
w=\frac{\sigma}{1+x^2},\qquad\Lambda=\sum_{k\ge0}w\bigl(x^{2^k}\bigr),\qquad\Lambda=w+\Lambda(x^2),\qquad
\Psi_0=\Bigl[\frac{(1-x^2)\Lambda}{x^5}\Bigr]_+\in\Z[[x]].
\end{equation}

\begin{Lemma}[one graft]\label{D:lem:one}
Let $t\ge2$, $\rho=1+x^2+2^t\sigma$ and $c=1+2^t\sigma_2$. There is $\Psi\in\Z_{(2)}[[x]]$ with
\begin{equation}\label{D:eq:HPsi}
H_n(f)=-c^{\,n}\,2^{t(n-2)}H_{n-2}(\Psi)\qquad(n\ge2),
\end{equation}
and $\Psi\equiv c\,\Psi_0\pmod8$ if $t\ge3$, while $\Psi\equiv c\,(\Psi_0+4\Theta)\pmod8$ if $t=2$, with $\Theta\in\Z[[x]]$ and
\begin{equation}\label{D:eq:Theta}
\bar\Theta^{[0]}=\bar\Lambda .
\end{equation}
\end{Lemma}

\begin{proof}
As $\prod_k(1+x^{2^{k+1}})=1/(1-x^2)$, we have $G=(1-x^2)^{-1}\prod_k\bigl(1+2^tw(x^{2^k})\bigr)$. Let $\Lambda_2=\sum_{k<l}w(x^{2^k})w(x^{2^l})$. Since $w\in x^2\Z[[x]]$, the series
$\Lambda/x^2$ and $\Lambda_2/x^2$ are in $\Z[[x]]$, and, as $1/(1-x^2)=1+x^2/(1-x^2)$,
$$
\frac fx=\frac{G-1}{x^2}\equiv\frac1{1-x^2}\Bigl(1+2^t\frac{\Lambda}{x^2}+2^{2t}\frac{\Lambda_2}{x^2}\Bigr)\pmod{2^{3t}} .
$$
The constant term is $c$, which is odd. Hence
$$
\frac{c\,x}f\equiv c\,(1-x^2)\Bigl(1-2^t\frac{\Lambda}{x^2}+2^{2t}\Bigl(\frac{\Lambda^2}{x^4}-\frac{\Lambda_2}{x^2}\Bigr)\Bigr)\pmod{2^{3t}} .
$$
We write $cx/f=U-x^3F$ with $U$ of degree at most~$2$, $U(0)=1$. The terms of degree at least~$3$ are divisible by $2^t$, so $F=2^t\Psi$, and
$$
\Psi\equiv c\,\Psi_0+2^tc\,\Theta\pmod{2^{2t}},\qquad\Theta=\Bigl[(1-x^2)\Bigl(\frac{\Lambda_2}{x^5}-\frac{\Lambda^2}{x^7}\Bigr)\Bigr]_+ .
$$
Lemma~\ref{D:lem:graft} with $k=1$ gives $H_n(f)=-c^nH_{n-2}(2^t\Psi)$, that is~\eqref{D:eq:HPsi}. Now $2^{2t}$ is divisible by~$16$, and $2^t$ by~$8$ if $t\ge3$.

It remains to compute the even part of~$\bar\Theta$. Modulo~$2$, $\Lambda^2$ is a series in~$x^2$, so the second term of $\Theta$ has only odd powers. From
$\Lambda_2=w\,\Lambda(x^2)+\Lambda_2(x^2)$ we see that the odd part of $\Lambda_2$ is that of~$w$ times $\Lambda(x^2)$; modulo~$2$ the odd part of $w$ is
$x^5/(1+x^2)$. So the even part of $\bar\Theta$ is $(1+x^2)\cdot x^{-5}\cdot x^5/(1+x^2)\cdot\bar\Lambda(x^2)=\bar\Lambda(x^2)$.
\end{proof}

Let $\mathsf e(X)=\sum_{l\ge1}\sigma_{2l}X^l$, so that $\sigma=\mathsf e(x^2)+\sigma_3x^3+\sigma_5x^5$, and put
\begin{equation}\label{D:eq:B}
a=-\sigma_5,\qquad\kappa=\sigma_5-\sigma_3,\qquad B=\Bigl[\frac{1-x}{x^3}\Bigl(\Lambda+\frac{\mathsf e(x)}{1+x}\Bigr)\Bigr]_+=\sum_{i\ge0}B_ix^i\in\Z[[x]] .
\end{equation}
The integers $a$ and $\kappa$ are odd.

\begin{Lemma}[splitting]\label{D:lem:split}
$\Psi_0(x)=A(x^2)+x\,B(x^2)$ with $A(X)=a+\dfrac{2\kappa}{1+X}$.
\end{Lemma}

\begin{proof}
As $\Lambda=w+\Lambda(x^2)$, the odd part of $\Lambda$ is that of $w$, that is $(\sigma_3x^3+\sigma_5x^5)/(1+x^2)$, and its even part is $\Lambda(x^2)+\mathsf e(x^2)/(1+x^2)$. The second one
gives $xB(x^2)$. The first one gives, with $X=x^2$, the series
$$
\Bigl[\frac{1-X}{1+X}\Bigl(\frac{\sigma_3}X+\sigma_5\Bigr)\Bigr]_+ ,\qquad\frac{1-X}{1+X}=-1+\frac2{1+X},\qquad\frac{1-X}{X(1+X)}=\frac1X-\frac2{1+X},
$$
which is $-\sigma_5+2(\sigma_5-\sigma_3)/(1+X)$.
\end{proof}

For $m\ge0$ let $B_{(m)}=(B_{i+j})_{0\le i,j<m}$, let $N_{(m)}$ be the $(m+1)\times m$ matrix $(B_{i+j})_{0\le i\le m,\,0\le j<m}$, let $\mathbf e=(1,0,0,\dots)\T$ and
$\mathbf v=(1,-1,1,-1,\dots)\T$, vectors of the length required by the context, and put
\begin{equation}\label{D:eq:XYZ}
\begin{gathered}
X_m=\det B_{(m)},\qquad Y_m=\mathbf e\T\adj(B_{(m)})\,\mathbf v,\qquad Z_m=\mathbf v\T\adj(B_{(m)})\,\mathbf v,\\
X'_m=\det(B_{i+j+1})_{0\le i,j<m},\qquad Y'_m=\det\bigl(\mathbf v\mid N_{(m)}\bigr),\qquad
Z'_m=\det\begin{pmatrix}\mathbf e&\mathbf v&N_{(m)}\\0&0&\mathbf v\T\end{pmatrix}.
\end{gathered}
\end{equation}

\begin{Proposition}\label{D:prop:forms}
For every $m\ge0$,
\begin{align}
(-1)^mH_{2m}(\Psi_0)&=X_m^2+2a\kappa\,Y_m^2+4\kappa^2\,Z_m^2,\label{D:eq:even}\\
(-1)^mH_{2m+1}(\Psi_0)&=a\,X_m'^{\,2}+2\kappa\,Y_m'^{\,2}+4a\kappa^2\,Z_m'^{\,2}.\label{D:eq:odd}
\end{align}
\end{Proposition}

\begin{proof}
Take in the Hankel matrix of $\Psi_0$ the rows and the columns with an even index first. By Lemma~\ref{D:lem:split}, $A_{i+j}=a\,[\,i=j=0\,]+2\kappa(-1)^{i+j}$ and $A_{i+j+1}=-2\kappa(-1)^{i+j}$. So,
with $r=2\kappa$ and $P=a\,\mathbf e\mathbf e\T+r\,\mathbf v\mathbf v\T$, the matrices of order $2m$ and $2m+1$ become
$$
\begin{pmatrix}P&B_{(m)}\\B_{(m)}&-r\,\mathbf v\mathbf v\T\end{pmatrix},\qquad
\begin{pmatrix}P&N_{(m)}\\N_{(m)}\T&-r\,\mathbf v\mathbf v\T\end{pmatrix}.
$$
Both formulas are polynomial identities in $a$, $r$ and the~$B_i$; so we may suppose that $r\ne0$ and that $B_{(m)}$ is invertible.

\emph{Order $2m$.} We exchange the two block columns, which gives the sign $(-1)^m$, and take a Schur complement. The determinant is
$$
(-1)^mX_m^2\det\bigl(I+r\,B_{(m)}^{-1}\mathbf v\mathbf v\T B_{(m)}^{-1}P\bigr)=(-1)^mX_m^2\bigl(1+r\,\mathbf v\T B_{(m)}^{-1}PB_{(m)}^{-1}\mathbf v\bigr),
$$
and $X_m^2\,\mathbf v\T B_{(m)}^{-1}PB_{(m)}^{-1}\mathbf v=aY_m^2+rZ_m^2$.

\emph{Order $2m+1$.} We add one row and one column, of index $\ast$: by a Schur complement with respect to the entry $1/r$,
$$
\det\begin{pmatrix}P&N_{(m)}\\N_{(m)}\T&-r\mathbf v\mathbf v\T\end{pmatrix}=r\det\begin{pmatrix}P&0&N_{(m)}\\0&1/r&\mathbf v\T\\N_{(m)}\T&\mathbf v&0\end{pmatrix}
=r\det\begin{pmatrix}P''&N''\\N''^{\mathsf T}&0\end{pmatrix},\qquad N''=\begin{pmatrix}N_{(m)}\\\mathbf v\T\end{pmatrix},
$$
where $P''=a\,\mathbf e\mathbf e\T+r\,\mathbf v\mathbf v\T+\frac1r\mathbf g\mathbf g\T$ has the order $m+2$; here $\mathbf e$ and $\mathbf v$ are extended by~$0$, and $\mathbf g$ is the basis vector of
index~$\ast$. Let $F$ be the matrix with the columns $\mathbf e,\mathbf v,\mathbf g$ and $D=\operatorname{diag}(a,r,1/r)$. Then
$$
\begin{pmatrix}FDF\T&N''\\N''^{\mathsf T}&0\end{pmatrix}=\mathcal K\begin{pmatrix}D&0&0\\0&0&I_m\\0&I_m&0\end{pmatrix}\mathcal K\T,\qquad
\mathcal K=\begin{pmatrix}F&N''&0\\0&0&I_m\end{pmatrix}.
$$
By the Cauchy--Binet formula the determinant is a sum over pairs $(S,S')$ of sets of $2m+2$ columns of~$\mathcal K$. A minor of $\mathcal K$ is zero if one of the last $m$ columns is missing; then the
middle matrix forces the $m$ columns of $N''$ to be in $S$ and in~$S'$, and the two remaining columns, taken in~$F$, to be the same in $S$ and~$S'$. Hence the determinant is
$$
(-1)^m\Bigl(ar\det(\mathbf e,\mathbf v,N'')^2+\frac ar\det(\mathbf e,\mathbf g,N'')^2+\det(\mathbf v,\mathbf g,N'')^2\Bigr)=(-1)^m\Bigl(ar\,Z_m'^{\,2}+\frac ar\,X_m'^{\,2}+Y_m'^{\,2}\Bigr).
$$
We multiply by~$r=2\kappa$.
\end{proof}

As $a$ and $\kappa$ are odd, this has the following consequence. Let $(X,Y,Z)$ be $(X_m,Y_m,Z_m)$ if $N=2m$, and $(X'_m,Y'_m,Z'_m)$ if $N=2m+1$. Then
\begin{equation}\label{D:eq:rule}
\begin{array}{ll}
X\text{ odd}&\Rightarrow\ \nu_2(H_N(\Psi_0))=0,\\
X\text{ even, }Y\text{ odd}&\Rightarrow\ \nu_2(H_N(\Psi_0))=1,\\
X,Y\text{ even}&\Rightarrow\ H_N(\Psi_0)\equiv4\,(X/2+Z)\pmod8 .
\end{array}
\end{equation}
So the determinants of $\Psi_0$ modulo~$8$ follow from $X$ modulo~$4$ and from $Y$ and $Z$ modulo~$2$.

\section{Step 2: the parities}\label{D:sec:par}

From now on $\sigma$ is as in~\eqref{D:eq:hyp}. Let $\Gamma,K\in\Z[[x]]$ be defined by
\begin{equation}\label{D:eq:Gamma}
\Gamma=\cfrac x{1+\cfrac{x^4}{1+x+x^3\,\Gamma}},\qquad\text{that is,}\qquad x^3\Gamma^2+(1+x)\Gamma=x(1+x),\qquad\Gamma=\frac{(1+x)K}{x^3} .
\end{equation}
Then $K\in x^4\Z[[x]]$ and
\begin{equation}\label{D:eq:K}
K+K^2=\frac{x^4}{1+x} .
\end{equation}

\begin{Lemma}\label{D:lem:Delta}
We have $B=\Gamma+2\Delta$ with $\Delta\in\Z[[x]]$ and
\begin{equation}\label{D:eq:Delta}
\bar\Delta=\Bigl[\frac{\bar K}{x^2}+\frac{(1+x)\,\theta+\bar\tau'_{\mathrm{ev}}}{x^3}+\frac1{1+x}\Bigr]_+,\qquad\tau'_{\mathrm{ev}}(x)=\sum_{l\ge1}\tau'_{2l}x^l,
\end{equation}
where $\theta\in x\F_2[[x]]$ is the solution of
\begin{equation}\label{D:eq:theta}
\theta+\theta^2=R+\frac{\bar\tau'}{(1+x)^2},\qquad R=\frac{x^5}{(1+x)^3}+\frac{x^9}{(1+x)^4}+\frac{x^4\bar K}{1+x} .
\end{equation}
Moreover $\bar\Lambda=\bar K+\epsilon x^2$.
\end{Lemma}

\begin{proof}
Modulo~$2$, $\bar\Lambda+\bar\Lambda^2=\bar w=x^4/(1+x)+\epsilon(x^2+x^4)$, because $(x^2+x^6)/(1+x^2)=x^2+x^4$. So $\bar\Lambda=\bar K+\epsilon x^2$, both sides being in $x\F_2[[x]]$. We
write $\Lambda=K+\epsilon x^2+2\Lambda'$ and $\theta=\bar\Lambda'$.

\emph{Equation of $\theta$.} Let $K(x^2)=K^2+2\delta$. By~\eqref{D:eq:K} at $x^2$, $K^2+K^4+2\delta\equiv x^8/(1+x^2)\pmod4$. By~\eqref{D:eq:K}, $K^4=\bigl(x^4/(1+x)-K\bigr)^2=x^8/(1+x)^2-2x^4K/(1+x)+K^2$. So
$$
2\delta\equiv\frac{x^8}{1+x^2}-\frac{x^8}{(1+x)^2}+\frac{2x^4K}{1+x}-2K^2,\qquad\bar\delta=\frac{x^9}{(1+x)^4}+\frac{x^4\bar K}{1+x}+\bar K^2 .
$$
We insert $\Lambda=K+\epsilon x^2+2\Lambda'$ in $\Lambda-\Lambda(x^2)=w$ and use $-K+K^2=-x^4/(1+x)+2K^2$:
$$
2(\theta+\theta^2)\equiv\Bigl(w-\frac{x^4}{1+x}-\epsilon(x^2-x^4)\Bigr)+2K^2+2\delta\pmod4 .
$$
Here $w=(x^4+x^5)/(1+x^2)+\epsilon(x^2+x^6)/(1+x^2)+2\tau/(1+x^2)$, and
$$
\frac{x^4+x^5}{1+x^2}-\frac{x^4}{1+x}=\frac{2x^5}{(1+x)(1+x^2)},\qquad\frac{x^2+x^6}{1+x^2}-(x^2-x^4)=\frac{2x^6}{1+x^2} .
$$
This gives~\eqref{D:eq:theta}, since $\tau'=\tau+\epsilon x^6$.

\emph{The series $B$.} We have $\mathsf e(x)=x^2+\epsilon(x+x^3)+2\tau_{\mathrm{ev}}(x)$, where $\tau_{\mathrm{ev}}=\sum_l\tau_{2l}x^l$. In~\eqref{D:eq:B}, modulo~$4$ and up to negative powers of~$x$, we have the
contributions
$$
\frac{(1-x)K}{x^3}=\Gamma-\frac{2K}{x^2},\qquad\frac{2(1-x)\Lambda'}{x^3},\qquad\frac{(1-x)x^2}{(1+x)x^3}=\frac1x-\frac2{1+x},\qquad\frac{2(1-x)\tau_{\mathrm{ev}}}{(1+x)x^3}\equiv\frac{2\tau_{\mathrm{ev}}}{x^3},
$$
and, if $\epsilon=1$,
$$
\frac{(1-x)x^2}{x^3}+\frac{(1-x)(x+x^3)}{(1+x)x^3}=\frac1x-1+\Bigl(\frac1{x^2}+1\Bigr)\Bigl(-1+\frac2{1+x}\Bigr)=\frac1{x^2}-\frac1x-2+\frac4{1+x}\equiv\frac1{x^2}-\frac1x+2 .
$$
The last constant is $2\epsilon x^3/x^3$, which changes $\tau_{\mathrm{ev}}$ into $\tau'_{\mathrm{ev}}$. The sum is~\eqref{D:eq:Delta}.
\end{proof}

Let $Q_j,P_j\in\Z[x]$ be the convergents of~$\Gamma$: $Q_0=Q_1=1$, $P_0=0$, $P_1=x$, and for $j\ge2$
\begin{equation}\label{D:eq:Q}
Q_j=(1+[\,j\text{ even}\,]\,x)\,Q_{j-1}+x^4Q_{j-2},\qquad P_j=(1+[\,j\text{ even}\,]\,x)\,P_{j-1}+x^4P_{j-2}.
\end{equation}

\begin{Lemma}\label{D:lem:Q}
\begin{enumerate}
\item[(a)] $\bar B=\bar\Gamma$ has the exponents $k_j=1$ and the indices $s_j=2j$ $(j\ge0)$; so $X_m$ is odd if and only if $m$ is even.
\item[(b)] $Q_j(0)=1$, $\deg Q_j\le2j$, $\deg P_j\le2j-1$ for $j\ge1$, and $Q_j\Gamma-P_j\in x^{4j+1}\Z[[x]]$.
\item[(c)] If $j$ is even, then $[x^{2j}]Q_j=1$ and $Q_j(1)$ is odd. If $j$ is odd, then $\deg Q_j\le2j-1$, and $Q_j(1)$ is odd if and only if $j\equiv1\pmod4$.
\end{enumerate}
\end{Lemma}

\begin{proof}
(a) Iterating~\eqref{D:eq:Gamma} gives a continued fraction with the numerators $x,x^4,x^4,\dots$ and the denominators $1,1+x,1,1+x,\dots$. Modulo~$2$ this is an H-fraction with $k_j=1$ for every~$j$, so
$s_j=k_0+\cdots+k_{j-1}+j=2j$.
(b) This is clear by induction from~\eqref{D:eq:Q}; $Q_j\Gamma-P_j$ has the order $1+4j$, because
$Q_{j}\Gamma-P_{j}=\pm x^{1+4j}/(\text{a series with constant term }1)$.
(c) In~\eqref{D:eq:Q} the first term has a degree at most $1+(2j-2)=2j-1$. So $[x^{2j}]Q_j=[x^{2j-4}]Q_{j-2}$, and this is $1$ or~$0$ as for $Q_0=1$ or $Q_1=1$ (with $[x^2]Q_1=0$). At $x=1$,
modulo~$2$: if $j$ is even, $Q_j(1)\equiv Q_{j-2}(1)$; if $j$ is odd, $Q_j(1)\equiv Q_{j-1}(1)+Q_{j-2}(1)\equiv1+Q_{j-2}(1)$.
\end{proof}

\begin{Proposition}\label{D:prop:par}
Let $m\ge0$ and $j=\lfloor m/2\rfloor$.
\begin{enumerate}
\item[(a)] If $m=2j+1$, then $Y_m\equiv[x^{2j}]Q_j\cdot Q_j(1)$ and $Z_m\equiv Q_j(1)\pmod2$.
\item[(b)] $X'_m\equiv[x^{2j}]Q_j$ and $Y'_m\equiv Q_j(1)\pmod2$. If both are even, then $Z'_m$ is even.
\item[(c)] If $j$ is odd, then
$$
X_{2j+1}\equiv2\,[x^{4j}]\bigl(Q_j^2\Delta\bigr)\pmod4,\qquad X'_{2j}\equiv X'_{2j+1}\equiv2\,[x^{4j-1}]\bigl(Q_j^2\Delta\bigr)\pmod4 .
$$
\end{enumerate}
\end{Proposition}

\begin{proof}
Let $q_i=[x^{2j-i}]Q_j$ for $0\le i\le2j$ and $q=(q_0,\dots,q_{2j})\T$. Then $q_{2j}=1$, $q_0=[x^{2j}]Q_j$ and $\mathbf v\T q\equiv Q_j(1)$ modulo~$2$. For $0\le i\le2j$,
\begin{equation}\label{D:eq:ker}
\sum_lq_lB_{i+l}=[x^{2j+i}](Q_jB)\equiv[x^{2j+i}](Q_j\Gamma-P_j)\equiv0\pmod2,
\end{equation}
by Lemma~\ref{D:lem:Q}(b), as $2j+i>\deg P_j$ and $2j+i<4j+1$ (for $j=0$: $B_0$ is even).

(a) By~\eqref{D:eq:ker}, $\bar q$ is in the kernel of $\bar B_{(2j+1)}$. This matrix has the rank~$2j$, since $X_{2j}$ is odd. By Lemma~\ref{D:lem:adj}, its adjugate is $\bar q\bar q\T$, and
$Y_m\equiv q_0\,Q_j(1)$, $Z_m\equiv Q_j(1)^2$.

(b) Let $\mathbf c=(\mathbf c_0,\dots,\mathbf c_m)$ be the vector of the signed maximal minors of $N_{(m)}$, so that $\mathbf c\T N_{(m)}=0$, $X'_m=\pm\mathbf c_0$ and $Y'_m=\pm\mathbf c\T\mathbf v$. The matrix
$\bar N_{(m)}$ has the rank~$m$: if $m=2j$ its first $m$ rows form $\bar B_{(2j)}$, and if $m=2j+1$ its columns are columns of the invertible matrix $\bar B_{(2j+2)}$. So $\bar{\mathbf c}$ is
the only nonzero vector with $\bar{\mathbf c}\T\bar N_{(m)}=0$. By~\eqref{D:eq:ker}, it is $\bar q$ if $m=2j$ and $(\bar q,0)$ if $m=2j+1$. This gives $X'_m$ and~$Y'_m$. If $\mathbf c_0$ and
$\mathbf c\T\mathbf v$ are even, then the combination $(\bar{\mathbf c},0)$ of the rows of the matrix of $Z'_m$ in~\eqref{D:eq:XYZ} is zero modulo~$2$, so $Z'_m$ is even.

(c) We use the following remark. \emph{Let $S$ be a symmetric integer matrix of order $m$ such that $\bar S$ has the rank $m-1$, and let $\tilde q\in\Z^m$ be a vector whose reduction is the nonzero
vector of the kernel of~$\bar S$. Then $\det S\equiv\tilde q\T S\tilde q\pmod4$.} Indeed, let $U$ be a matrix over $\Z_{(2)}$ with an odd determinant and with the first column~$\tilde q$. Then
$U\T SU=\bigl(\begin{smallmatrix}\alpha&b\T\\b&S'\end{smallmatrix}\bigr)$, where $\alpha=\tilde q\T S\tilde q$ and $b$ are even and $\det S'$ is odd. So
$(\det U)^2\det S=\alpha\det S'-b\T\adj(S')\,b\equiv\alpha\pmod4$, and $(\det U)^2\equiv1\pmod8$.

Let $j$ be odd. For $S=B_{(2j+1)}$ and $\tilde q=q$, $q\T Sq=\sum_{i,l}q_iq_lB_{i+l}=[x^{4j}](Q_j^2B)$. For $S=(B_{i+l+1})_{0\le i,l<m}$, $m\in\{2j,2j+1\}$, we have $q_0=0$ by Lemma~\ref{D:lem:Q}(c), and we
take $\tilde q=(q_1,\dots,q_{2j})\T$, followed by~$0$ if $m=2j+1$. It is in the kernel modulo~$2$ by~\eqref{D:eq:ker}, and the rank of $\bar S$ is $m-1$, because $\bar S$ is $\bar N_{(m)}$ without its first row and $X'_m$ is
even. Now $\tilde q\T S\tilde q=\sum_{i,l\ge1}q_iq_lB_{i+l-1}=[x^{4j-1}](Q_j^2B)$. So it remains to see that
$$
[x^{4j}](Q_j^2\Gamma)=[x^{4j-1}](Q_j^2\Gamma)=0 .
$$
By Lemma~\ref{D:lem:Q}, $Q_j^2\Gamma-Q_jP_j\in x^{4j+1}\Z[[x]]$, and $\deg(Q_jP_j)\le(2j-1)+(2j-1)=4j-2$.
\end{proof}

\begin{Corollary}\label{D:cor:rule}
For $i\ge0$ let
\begin{equation}\label{D:eq:albe}
\alpha_i=[x^{4i+2}]\bigl(\bar Q_{2i+1}\bar\Delta^{[0]}\bigr),\qquad\beta_i=[x^{4i+1}]\bigl(\bar Q_{2i+1}\bar\Delta^{[1]}\bigr)\qquad\text{in }\F_2 .
\end{equation}
Then
\begin{enumerate}
\item[(a)] $\nu_2(H_N(\Psi_0))=0$ if $N\equiv0,1,3,4\pmod8$, and $\nu_2(H_N(\Psi_0))=1$ if $N\equiv2\pmod8$ or $N\equiv5,7\pmod{16}$.
\item[(b)] If $N=8i+6$, then $H_N(\Psi_0)\equiv4\bigl(\alpha_i+[\,i\text{ even}\,]\bigr)\pmod8$.
\item[(c)] If $N=8i+5$ or $N=8i+7$ with $i$ odd, then $H_N(\Psi_0)\equiv4\beta_i\pmod8$.
\end{enumerate}
\end{Corollary}

\begin{proof}
We use~\eqref{D:eq:rule}. Let $N=2m$. If $m$ is even, $X_m$ is odd. If $m=2j+1$, then $X_m$ is even, and, by Proposition~\ref{D:prop:par}(a) and Lemma~\ref{D:lem:Q}(c), $Y_m$ is odd for $j$ even ($N\equiv2$ modulo~$8$)
and even for $j=2i+1$ ($N=8i+6$). In the last case $Z_m\equiv Q_j(1)\equiv[\,i\text{ even}\,]$, and
$X_m/2\equiv[x^{4j}](Q_j(x^2)\bar\Delta)=[x^{2j}](\bar Q_j\bar\Delta^{[0]})=\alpha_i$.

Let $N=2m+1$ and $j=\lfloor m/2\rfloor$, that is, $N\in\{4j+1,4j+3\}$. If $j$ is even, $X'_m$ is odd. If $j\equiv1\pmod4$, that is $N\equiv5,7\pmod{16}$, then $X'_m$ is even and $Y'_m$ is odd. If
$j=2i+1$ with $i$ odd, $X'_m$, $Y'_m$ and $Z'_m$ are even, and $X'_m/2\equiv[x^{4j-1}](Q_j(x^2)\bar\Delta)=[x^{2j-1}](\bar Q_j\bar\Delta^{[1]})=\beta_i$.
\end{proof}

\section{Step 3: the quartic trace}\label{D:sec:trace}

Let $V=(1+y)^2x^4+y(1+x)$. As $V'=y\ne0$, $V$ has four distinct roots $x_1,\dots,x_4$, with $\operatorname{val}(x_i)\ge1/4$. For $S\in\F_2((x))$ let $\Tr(S)=\sum_iS(x_i)$. At the roots, by~\eqref{D:eq:mu},
\begin{equation}\label{D:eq:roots}
x^4=\mu\,(1+x),\qquad\frac1{1+x}=\frac{\mu}{x^4},\qquad\bar K=e .
\end{equation}
The last equation holds because $\bar K+\bar K^2=x^4/(1+x)=\mu$ and $\bar K$ has a positive valuation there. The elementary symmetric functions of the roots are $0,0,\mu,\mu$; hence
$\Tr(x^m)=p_m$ for every $m\in\Z$, with $p_m$ as in~\eqref{D:eq:p}. The trace is additive, $\Tr(S^2)=\Tr(S)^2$, $\Tr(\mu S)=\mu\Tr(S)$ and $\Tr(\bar KS)=e\Tr(S)$; and $\Tr(S)\in y\F_2[[y]]$ if
$S\in x\F_2[[x]]$.

\begin{Lemma}\label{D:lem:gen}
For $S\in\F_2[[x]]$,
$$
\sum_{i\ge0}[x^{4i+2}]\bigl(\bar Q_{2i+1}S\bigr)y^{i+1}=\Tr(xS),\qquad\sum_{i\ge0}[x^{4i+1}]\bigl(\bar Q_{2i+1}S\bigr)y^{i+1}=\Tr(x^2S).
$$
\end{Lemma}

\begin{proof}
By~\eqref{D:eq:Q}, modulo~$2$, $Q_{2i+3}=Q_{2i+2}+x^4Q_{2i+1}=(1+x+x^4)Q_{2i+1}+x^4Q_{2i}$ and $Q_{2i}=Q_{2i+1}+x^4Q_{2i-1}$, so
$$
\bar Q_{2i+3}=(1+x)\,\bar Q_{2i+1}+x^8\,\bar Q_{2i-1}\quad(i\ge1),\qquad\bar Q_1=1,\ \bar Q_3=1+x .
$$
Hence $\sum_i\bar Q_{2i+1}(y/x^4)^i=1/\bigl(1+(1+x)x^{-4}y+y^2\bigr)=x^4/V$. The two sums, divided by~$y$, are $[x^2](x^4S/V)=[x^{-1}](xS/V)$ and $[x^1](x^4S/V)=[x^{-1}](x^2S/V)$. Lemma~\ref{D:lem:res} applies
with $d=4$, $\eta=(1+y)^2$, $W=1+x$, and $V'=y$.
\end{proof}

\begin{Proposition}\label{D:prop:traces}
We have
$$
\Tr(x\bar\Delta^{[0]})=\mu+\bar\tau'_5\,e+\sum_{l\ge1}\bar\tau'_{2l}A_l,\qquad\Tr(x^2\bar\Delta^{[1]})=\bar\tau'_5\,e+\sum_{l\ge1}\bar\tau'_{2l}B_l .
$$
\end{Proposition}

\begin{proof}
\emph{Reduction to $\theta$.} In~\eqref{D:eq:Delta} we may omit the brackets $[\ ]_+$: since $\theta\in x^2\F_2[[x]]$ and $\tau'_{\mathrm{ev}}\in x\F_2[x]$, the omitted terms are multiples of $x^{-1}$ and
$x^{-2}$, and they contribute $\Tr(x^2x^{-1})=p_1=0$ and $\Tr(x\,x^{-1})=p_0=0$. Let $\pi=x^2/(1+x)$. As $x^4/(1+x)=(x^4+x^5)/(1+x^2)$, \eqref{D:eq:K} gives
\begin{equation}\label{D:eq:Kparts}
\bar K^{[0]}=\bar K+\pi,\qquad\bar K^{[1]}=\pi .
\end{equation}
Both parts of $1/(1+x)=(1+x)/(1+x^2)$ are $1/(1+x)$, and
$$
\Bigl(\frac{(1+x)\theta}{x^3}\Bigr)^{[0]}=\frac{\theta^{[0]}+\theta^{[1]}}x,\qquad\Bigl(\frac{(1+x)\theta}{x^3}\Bigr)^{[1]}=\frac{\theta^{[0]}+x\,\theta^{[1]}}{x^2},\qquad
\Bigl(\frac{\bar K}{x^2}\Bigr)^{[r]}=\frac{\bar K^{[r]}}x .
$$
Since $\pi+x/(1+x)=x$ and $x\pi+x^2/(1+x)=x^2$, we obtain, up to terms of trace~$0$,
\begin{equation}\label{D:eq:red}
x\bar\Delta^{[0]}=\bar K+x+\theta^{[0]}+\theta^{[1]}+x\Bigl(\frac{\bar\tau'_{\mathrm{ev}}}{x^3}\Bigr)^{[0]},\qquad
x^2\bar\Delta^{[1]}=x^2+\theta^{[0]}+x\,\theta^{[1]}+x^2\Bigl(\frac{\bar\tau'_{\mathrm{ev}}}{x^3}\Bigr)^{[1]} .
\end{equation}
Moreover $\Tr(\bar K)=4e=0$ and $\Tr(x)=\Tr(x^2)=0$.

Everything is additive: $\theta=\theta_*+\sum_i\bar\tau'_i\theta_i$, where $\theta_*,\theta_i\in x\F_2[[x]]$, $\theta_*+\theta_*^2=R$ and $\theta_i+\theta_i^2=r_i:=x^i/(1+x)^2$.

\emph{The part $\theta_*$.} From $\theta_*=\theta_*^2+R$ we get $\theta_*^{[0]}=\theta_*+R^{[0]}$ and $\theta_*^{[1]}=R^{[1]}$. As $x^5/(1+x)^3=(x^5+x^6)/(1+x^4)$,
$x^9/(1+x)^4=x^9/(1+x^4)$, and, by~\eqref{D:eq:Kparts}, the parts of $x^4\bar K/(1+x)$ are $\pi(\bar K+\pi)+x\pi^2=\pi\bar K+x^4/(1+x)$ and $\pi\cdot\pi+\pi(\bar K+\pi)=\pi\bar K$,
$$
R^{[0]}=\frac{x^3}{(1+x)^2}+\pi\bar K+\frac{x^4}{1+x},\qquad R^{[1]}=\frac{x^2+x^4}{(1+x)^2}+\pi\bar K=x^2+\pi\bar K .
$$
Let $g=\Tr(\theta_*)$. By~\eqref{D:eq:roots}, $\Tr(x^4\bar K/(1+x))=\mu e\Tr(1)=0$, so
$$
g+g^2=\Tr(R)=\Tr(\mu^3x^{-7}+\mu^4x^{-7})=(\mu^3+\mu^4)\,p_{-7}=(\mu^3+\mu^4)(\mu^{-1}+1)=\mu^2+\mu^4,
$$
because $p_{-5}=\mu^{-1}+1$, $p_{-6}=1$, $p_{-7}=\mu^{-1}+1$ by~\eqref{D:eq:p}. As $g\in y\F_2[[y]]$, $g=\mu^2$. Next, $x^3/(1+x)^2=\mu^2x^{-5}$ has the trace $\mu^2p_{-5}=\mu+\mu^2$, and
$\Tr(x^4/(1+x))=\Tr(\mu)=0$. Hence
$$
\begin{aligned}
\Tr(\theta_*^{[0]}+\theta_*^{[1]})&=\mu^2+(\mu+\mu^2)+\Tr(x^2)=\mu,\\
\Tr(\theta_*^{[0]}+x\theta_*^{[1]})&=\mu^2+(\mu+\mu^2)+\Tr\bigl((1+x)\pi\bar K\bigr)+\Tr(x^3)=\mu+e\,p_2+\mu=0 .
\end{aligned}
$$

\emph{The parts $\theta_i$.} Let $g_i=\Tr(\theta_i)\in y\F_2[[y]]$. As $r_i=\mu^2x^{i-8}$ at the roots, $g_i+g_i^2=\mu^2p_{i-8}$.

Let $i=2l$. Then $r_i^{[0]}=x^l/(1+x)$ and $r_i^{[1]}=0$, so $\theta_i^{[0]}=\theta_i+x^l/(1+x)$, $\theta_i^{[1]}=0$. As $p_{2l-8}=\Tr(x^{l-4})^2=p_{l-4}^2$, we get $g_{2l}+g_{2l}^2=(\mu p_{l-4})^2$, so $g_{2l}=h_l^2=h_l+\mu p_{l-4}$
by~\eqref{D:eq:h}. Thus $\Tr(\theta_i^{[0]})=h_l+\mu p_{l-4}+\mu p_{l-4}=h_l$. The last terms in~\eqref{D:eq:red} come from $x^{l-3}$; they are $x\cdot x^{(l-3)/2}$ for the first formula if $l$ is odd, and
$x^2\cdot x^{(l-4)/2}$ for the second one if $l$ is even. So the contributions are $A_l$ and~$B_l$.

Let $i=3$ or~$5$. Then $r_i^{[0]}=0$ and $r_i^{[1]}=x^{(i-1)/2}/(1+x)$, so $\theta_i^{[0]}=\theta_i$ and $\theta_i^{[1]}=\mu x^{(i-9)/2}$ at the roots. The contributions are $g_i+\mu p_{(i-9)/2}$ and
$g_i+\mu p_{(i-7)/2}$. For $i=3$, $g_3+g_3^2=\mu^2p_{-5}=\mu+\mu^2$, so $g_3=\mu$, and both contributions are $\mu+\mu=0$, since $p_{-3}=p_{-2}=1$. For $i=5$,
$g_5+g_5^2=\mu^2p_{-3}=\mu^2$, so $g_5=e^2$, and both contributions are $e^2+\mu=e$, since $p_{-2}=p_{-1}=1$.
\end{proof}

\section{End of the proof of Theorem D1}\label{D:sec:end}

\begin{Lemma}[the case $t=2$]\label{D:lem:t2}
Let $\Theta$ be the series of Lemma~\textup{\ref{D:lem:one}}. If $N\equiv6\pmod8$ or $N\equiv13,15\pmod{16}$, then $H_N(\Psi_0+4\Theta)\equiv H_N(\Psi_0)\pmod8$.
\end{Lemma}

\begin{proof}
Let $M$ and $M_1$ be the Hankel matrices of order $N$ of $\Psi_0$ and~$\Theta$, with the even indices first. Then $\det(M+4M_1)\equiv\det M+4\Tr(\adj(\bar M)\bar M_1)\pmod8$, where $\Tr$ is here the trace of a matrix.
As $a$ is odd,
$$
\bar M=\begin{pmatrix}\mathbf e\mathbf e\T&\bar B_{(m)}\\\bar B_{(m)}&0\end{pmatrix}\ (N=2m),\qquad\bar M=\begin{pmatrix}\mathbf e\mathbf e\T&\bar N_{(m)}\\\bar N_{(m)}\T&0\end{pmatrix}\ (N=2m+1).
$$

Let $N=8i+6$, $m=2j+1$, $j=2i+1$. The vector $\bar q$ of the proof of Proposition~\ref{D:prop:par} satisfies $\bar B_{(m)}\bar q=0$ and $\bar q_0=0$. So $(\bar q,0)$ and $(0,\bar q)$ are in the kernel of
$\bar M$, and $\adj(\bar M)=0$.

Let $N=2m+1\in\{4j+1,4j+3\}$, $j=2i+1$ with $i$ odd. Now $\bar{\mathbf c}\T\bar N_{(m)}=0$ and $\bar{\mathbf c}_0=0$, so $k=(\bar{\mathbf c},0)$ is in the kernel of~$\bar M$. By Lemma~\ref{D:lem:adj},
$\adj(\bar M)$ is $0$ or $kk\T$, and it is enough to show that $k\T\bar M_1k=0$. The upper left block of $M_1$ is $(\Theta_{2(i'+l)})$, $0\le i',l\le m$; by~\eqref{D:eq:Theta} it is, modulo~$2$, the Hankel matrix of $\bar\Lambda$.
Since it is symmetric and $\bar{\mathbf c}$ is $\bar q$ or $(\bar q,0)$,
$$
k\T\bar M_1k=\sum_l\bar q_l\,\bar\Lambda_{2l}=[x^{2j}]\bigl(\bar Q_j\,\bar\Lambda^{[0]}\bigr) .
$$
By Lemma~\ref{D:lem:gen}, this is the coefficient of $y^{i+1}$ in $\Tr(x\bar\Lambda^{[0]})$. As $\bar\Lambda=\bar K+\epsilon x^2$, \eqref{D:eq:Kparts} gives $\bar\Lambda^{[0]}=\bar K+x^2/(1+x)+\epsilon x$, and
$$
\Tr(x\bar\Lambda^{[0]})=e\,p_1+\mu\,p_{-1}+\epsilon\,p_2=\mu=\frac y{1+y^2} .
$$
This is an odd function of~$y$, and $i+1$ is even. So the coefficient is~$0$.
\end{proof}

\begin{proof}[Proof of Theorem~\ref{D:th:D1}]
$H_1=g_1=0$. Let $n\ge2$ and $N=n-2$. By~\eqref{D:eq:HPsi}, $\nu_2(H_n)=t(n-2)+\nu_2(H_N(\Psi))$. By Lemma~\ref{D:lem:one}, $\Psi\equiv c\,\Psi_0\pmod4$ with $c$ odd. So, by Corollary~\ref{D:cor:rule}, $\nu_2(H_N(\Psi))$ is $0$ or $1$ as
stated in~(i), and it is at least~$2$ for the other~$N$, which are $N\equiv6\pmod8$ and $N\equiv13,15\pmod{16}$. This proves~(i).

For these other $N$, $H_N(\Psi)\equiv c^NH_N(\Psi_0)\pmod8$, by Lemma~\ref{D:lem:one} if $t\ge3$, and by Lemmas~\ref{D:lem:one} and~\ref{D:lem:t2} if $t=2$. The law~\eqref{D:eq:law} says that these determinants are not divisible
by~$8$. By Corollary~\ref{D:cor:rule} it holds if and only if
$$
\alpha_i=[\,i\text{ odd}\,]\quad(i\ge0)\qquad\text{and}\qquad\beta_i=1\quad(i\text{ odd}).
$$
By Lemma~\ref{D:lem:gen}, $\sum_i\alpha_iy^{i+1}=\Tr(x\bar\Delta^{[0]})$ and $\sum_i\beta_iy^{i+1}=\Tr(x^2\bar\Delta^{[1]})$. As $\sum_{i\text{ odd}}y^{i+1}=y^2/(1+y^2)=e^2$, the conditions are
$$
\Tr(x\bar\Delta^{[0]})=e^2\qquad\text{and}\qquad\Ev\bigl(\Tr(x^2\bar\Delta^{[1]})\bigr)=e^2 .
$$
By Proposition~\ref{D:prop:traces} and $\mu+e^2=e$, this is~\eqref{D:eq:cond}.
\end{proof}

\section{What is not proved}\label{D:sec:open}

Theorem~\ref{D:th:D1} proves the law of $2$ of the $25$ polynomials with a $2$-adic law, those of Example~\ref{D:ex:1} with $t=2$, and gives infinitely many new ones, which were
outside of the range of the search. \redtext{For the other $23$, and for the $11$ polynomials with a law on the real size of~$H_n$, nothing is proved beyond Proposition~\ref{D:prop:rat}; the laws are numerical
observations.}

\subsection*{Family I, \texorpdfstring{$\bar\sigma=x^2+x^3$}{sigma = x2+x3 mod 2}} This is the case of $1-3x^2+4x^3$ and of $1-7x^2+8x^3$. For $\sigma=\mathsf e(x^2)+\sigma_3x^3$ the proofs of Lemma~\ref{D:lem:split} and
Proposition~\ref{D:prop:forms} hold with $a=0$ and $\kappa=-\sigma_3$. The forms degenerate:
$$
(-1)^mH_{2m}(\Psi_0)=X_m^2+4\kappa^2Z_m^2,\qquad(-1)^mH_{2m+1}(\Psi_0)=2\kappa\,Y_m'^{\,2} .
$$
\redtext{Numerically, for $\sigma=x^2-x^3$, the valuations of the $Y'_m$ do not seem to be periodic, and the law depends on~$t$: it has excess~$3$ and period~$8$ for $t=2$, excess~$4$ and period~$16$ for $t=3$, and no
law is seen for $4\le t\le7$ ($n\le200$, periods at most~$48$).} So here the terms of higher order in $2^t$ matter, and a proof needs the determinants modulo $16$ $(t=2)$.

\subsection*{Families II and III} The method should start in the same way, from $f_0=(1/P-1)/x$. But here the first graft is not exact over $\Z_{(2)}$:
for the polynomials of the search, $f\equiv x^3/(1-x^4)\pmod4$ (family~II) while $f_1\ne0$. The observed excess is $6$ or~$7$.

\subsection*{Family IV}
Let $P_c=(1-x^2)\bigl(1+cx^2/(1+x)\bigr)$ with $c\equiv2\pmod4$. Then $P_c=(1-x)(1+x+cx^2)=:D_c$ and
$$
f_0=\frac{1/P_c-1}x=\frac{x\,\bigl((1-c)+cx\bigr)}{D_c},\qquad
\frac{D_c}{1-\beta x}=1+\beta x+(c-1+\beta^2)x^2+\frac{\beta^3x^3}{1-\beta x},\qquad\beta=\frac c{c-1}.
$$
So the graft of~$f_0$, the analogue of Lemma~\ref{D:lem:one}, leaves the rank-one series $\beta^3/(1-\beta x)$, which is divisible by~$8$. For $c=2$, $P_c(x^2)/P_c(x)\equiv1-x^2+2x^3+2x^4\pmod4$; this is
family~IV. For the slope-$3$ polynomial $1-5x^2-2x^3-2x^4+4x^5$ of the search, $\rho\equiv P_{-2}(x^2)/P_{-2}(x)\pmod 8$. If $\rho\equiv P_c(x^2)/P_c(x)\pmod{2^t}$,
then $G=P_c^{-1}\prod_k(1+2^tw(x^{2^k}))$ with a rational~$w$, as in Lemma~\ref{D:lem:one}. After one graft we get $F=8R+2^t\Phi+\cdots$ with $R$ of rank one.
\redtext{The following is numerical, for $t=2$ and the polynomials of the search. The series $\Psi=F/4$ satisfies $\bar\Psi=1+x\bar\Gamma(x^2)$, as in Theorem~\ref{D:th:D1}, so that
$H_N(\Psi)$ is odd exactly for $N\equiv0,1,3,4\pmod8$. But the even part $a+2S$ of~$\Psi$ satisfies $(1+X)\bar S=X^2\bar B+\gamma(X)$ with $\gamma\in\{X,X^2\}$.}
As $\bar B=\bar\Gamma$ is not rational, $\bar S$ is not rational, and Proposition~\ref{D:prop:forms} has no analogue.
\redtext{The two laws observed in family~IV have $\nu_2(H_N(\Psi))=2$ for $N\equiv5,7\pmod8$, for every member. So the terms of first order (modulo~$4$) vanish there
identically, and a proof needs $H_N(\Psi)$ modulo~$8$ at positions where the Hankel matrix of~$\bar\Psi$ has corank~$1$, a second-order lifting step that we do not have. In the
classes found, the law depends only on $\rho$ modulo~$16$.}

\subsection*{Other odd parts of \texorpdfstring{$\sigma$}{sigma}} If $\sigma$ has odd powers $x^7,x^9,\dots$ with even coefficients, then $A$ in Lemma~\ref{D:lem:split} has more terms, and
Proposition~\ref{D:prop:forms} has to be extended.

\startcase{E}
\part{Base two, shift $-1$: the methods that prove $H_n(xG)\neq0$ for all $n\ge2$}

\section{Setting}\label{E:sec:setting}

Let $\rho\in\Z[x]$ with $\rho(0)=1$, let $G(x)=\prod_{k\ge0}\rho(x^{2^k})=\sum_{n\ge0}g_nx^n$, and let
$$
f(x)=xG(x)=\sum_{n\ge0}f_nx^n,\qquad H_n=H_n(f)=\det\bigl(f_{i+j}\bigr)_{0\le i,j\le n-1}\qquad(n\ge1).
$$
Since $f_0=0$, we have $H_1=0$ for every $\rho$; this zero is never counted. This part is about the $\rho$ with $H_n\ne0$ for every $n\ge2$.
A computer search (Section~\ref{intro:search} of the introduction) gives $1411$ polynomials with a law which is seen numerically; the theorems of this part prove $903$ of them.

\begin{center}
\begin{tabular}{llll}
method & $\rho$ & $\vv(H_n)$, $n\ge2$ & sequences\\ \hline
E1 & $\rho\equiv1+x+x^2\ (4)$, and~\eqref{E:E1:eq:cond} & $n-2+[\,n\equiv1\ (4)\,]$ & $415$\\
E2a & $\rho\equiv1+x+2x^2\ (4)$, and~\eqref{E:E2:eq:cond} & $n-2+[\,n\text{ odd}\,]$ & $156$\\
E2b & $\rho\equiv1-x+2x^2+2x^3\ (4)$, and~\eqref{E:E2:eq:cond} & $n-2+[\,n\text{ odd}\,]$ & $48$\\
E3 & $\rho\equiv1-x+x^2+2x^3+2x^5\ (4)$, and~\eqref{E:E3:eq:cond} & $n-2+[\,n\equiv1\ (8)\,]$ & $216$\\
E4 & $\rho\equiv1+cx+x^2\ (p)$, $c^2\equiv3\ (p)$, $p\ge5$ & $p\nmid H_n$ & $14$\\
E5 & $\rho\equiv\rho_1\ (8)$ (four $\rho_1$), and~\eqref{E:E5:eq:cond} & $2(n-2)+[\,n\text{ odd}\,]$ & $49$\\
E6 & $\rho\equiv1+x^2\ (3)$, $c_i\equiv0\ (9)$ for $i\ge3$, $c_1\not\equiv0\ (9)$ & $\nu_3(H_n)=n-2$ & $8$
\end{tabular}
\end{center}

\noindent
The last column is the number of sequences of the search with this law and this class (for E4: with the law ``$H_n$ prime to~$p$''; for E6: with a law at $p=3$); each theorem proves all of
them (three of the $14$ sequences of E4 are also proved by E1).
Stern's diatomic sequence is $\rho=1+x+x^2$: its generating function is $f$, and Theorem~1.1 of~\cite{HanStern} is the case $\tau=0$ of
Theorem~\ref{E:E1:th}.
The proofs of E1, E2 and E3 follow the lifting method of~\cite[Section~2.3]{HanStern}; part of the proof of E3 is an exact computation by
the program \texttt{certE3.sage}. Method E4 is of another kind (an exact H-fraction over $\mathbb Q(\sqrt3)$, produced by a finite
transducer); its proof uses the exact computation of \texttt{certE4.sage}. The proof of E5 is that of E2 with $4$ in place of~$2$.
E6 is a law at $p=3$; its proof uses the transducer of E4 over $\F_3$ and the exact computation of \texttt{certE6.sage}.

\section{Known results}\label{E:sec:known}

The results of this section are quoted from~\cite{HanStern}, without proof.

We use the following results of~\cite{HanStern} (G.-N.~Han, \emph{Nonvanishing of the Hankel determinants of Stern's diatomic
sequence}, arXiv:2612.26228; numbering of the final version). For a power series $F\in\F_2[[x]]$, $F^e$ and $F^o$ are its even and odd parts,
$F=(F^e)^2+x(F^o)^2$~\cite[(2.1)]{HanStern}; a bar means reduction modulo~$2$.
\begin{itemize}
\item \cite[Lemma~2.1]{HanStern} (grafting): if $F=v_0x^k/(U-x^{k+2}F_1)$ with $v_0\ne0$, $\deg U\le k+1$, $U(0)=1$, then
$H_n(F)=(-1)^{k(k+1)/2}v_0^nH_{n-k-1}(F_1)$ for $n\ge k+1$.
\item \cite[Theorem~2.4]{HanStern} (Hankel determinants modulo~$4$).
\item \cite[Proposition~3.2 and Corollary~3.3]{HanStern}: the unique solution $\bar\Psi_0\in\F_2[[x]]$ of
$x^3\bar\Psi_0^2+\rho_0\bar\Psi_0+1=0$ has a purely periodic H-fraction with $k=(0,0,1)^*$, and
$H_m(\Psi)$ is odd if and only if $m\not\equiv3\pmod4$, for every $\Psi\in\Z[[x]]$ with $\bar\Psi=\bar\Psi_0$.
\item The lift $\Gamma\in\Z[[x]]$ of this H-fraction~\cite[(3.4)]{HanStern}, and the series $\Delta_0\in\Z[[x]]$ defined by
$\Psi_0=\Gamma+2\Delta_0$~\cite[(3.6)]{HanStern}, where $\Psi_0$ is the series~$\Psi$ of~\cite[(3.1)]{HanStern} for $\rho=\rho_0$.
\item \cite[Proposition~3.5]{HanStern}: polynomials $C_i\in\F_2[x]$ with $\sum_iC_it^i=1/(1+\rho_0t+x^8t^2)$,
and \cite[Corollary~3.6]{HanStern}: for every $\Psi\in\Z[[x]]$ with $\bar\Psi=\bar\Psi_0$, writing $\Psi=\Gamma+2\Delta$, one has
$H_{4i+3}(\Psi)\equiv2D_{4i+3}\pmod4$ with $D_{4i+3}=[x^{4i+2}](C_i\bar\Delta^e)$. (The proof there uses only Theorem~2.4 and the
H-fraction of $\bar\Psi$, so it applies to every such~$\Psi$.)
\item The identity~\cite[(3.11)]{HanStern}: for $Z\in\F_2[[x]]$,
$\sum_{i\ge0}[x^{4i+2}](C_iZ)\,y^i=[x^{-1}]\bigl(xZ/V\bigr)$ in $\F_2((x))[[y]]$, with $V=(1+y)^2x^4+y\rho_0(x)$ (it is derived
from the generating function of the $C_i$ only).
\item \cite[Lemma~3.7]{HanStern}: if $q(z)=c_2z^2+c_1z+c_0$ with $c_0,c_1,c_2\in\Z((x))$, $q(\gamma)=0$ and $z_0\equiv\gamma\pmod2$, then
$q(z_0)\equiv c_1(z_0-\gamma)\pmod4$.
\item \cite[Lemma~3.9]{HanStern} (residues), \cite[Lemma~3.10]{HanStern} (sums of roots of $u^2+u=a$), and
\cite[Proposition~3.11]{HanStern}: $\sum_{i\ge0}[x^{4i+2}](C_i\bar\Delta_0^e)\,y^i=1/(1+y)$.
\end{itemize}

\section{Method E1: Stern's class}\label{E:sec:E1}

Let $\rho\in\Z[x]$ with $\rho(0)=1$, let $G(x)=\prod_{k\ge0}\rho(x^{2^k})$, $f(x)=xG(x)=\sum_{n\ge0}f_nx^n$, and
$$
H_n=H_n(f)=\det\bigl(f_{i+j}\bigr)_{0\le i,j\le n-1}\qquad(n\ge1).
$$
Since $f_0=0$, we have $H_1=0$ for every $\rho$. We assume that $\rho$ is in \emph{Stern's class}, $\rho\equiv1+x+x^2\pmod4$,
and write
$$
\rho=\rho_0+4\tau,\qquad \rho_0=1+x+x^2,\qquad \tau=\sum_{i\ge1}\tau_ix^i\in\Z[x].
$$
For $\rho=\rho_0$, $f$ is the generating function of Stern's diatomic sequence~\cite{HanStern}.

Let $\mu$ be an indeterminate. Define $p_k\in\F_2[\mu,\mu^{-1}]$ for $k\in\Z$ by
\begin{equation}\label{E:E1:eq:p}
p_0=p_1=p_2=0,\qquad p_3=\mu,\qquad p_k=\mu\,(p_{k-2}+p_{k-3}+p_{k-4})\quad(k\in\Z);
\end{equation}
the recurrence determines $p_k$ for $k\ge4$ and, read as $p_{k-4}=\mu^{-1}p_k+p_{k-2}+p_{k-3}$, for $k<0$. For instance
$p_{-1}=p_{-2}=1$, $p_{-3}=0$, $p_4=0$, $p_5=p_6=\mu^2$, and $p_k\in\F_2[\mu]$ for $k\ge0$. Put
\begin{equation}\label{E:E1:eq:r}
r_{2j+1}=p_j+\mu\,(p_{j-1}+p_{j-2})^2,\qquad r_{2j+2}=\mu\,p_{j-1}^2\qquad(j\ge0).
\end{equation}
The first values are
\begin{gather*}
r_1=0,\quad r_2=r_3=\mu,\quad r_4=r_5=r_6=0,\quad r_7=\mu,\quad r_8=0,\\
r_9=r_{10}=\mu^3,\quad r_{11}=\mu^2+\mu^3,\quad r_{12}=0,\quad r_{13}=\mu^2+\mu^5,\quad r_{14}=\mu^5 .
\end{gather*}
Every $r_i$ lies in $\mu\F_2[\mu]$, since $p_k\in\mu\F_2[\mu]$ for $k\ge0$ and $p_{-1}=p_{-2}=1$.

\renewcommand{\theMTheorem}{E1}%
\begin{MTheorem}\label{E:E1:th}
Let $\rho\equiv1+x+x^2\pmod4$, $\rho=\rho_0+4\tau$ as above, and write $\bar\tau_i=\tau_i\bmod2$.
\begin{enumerate}
\item[(i)] For every $n\ge2$: $\vv(H_n)=n-2$ if $n\not\equiv1\pmod4$, and $\vv(H_n)\ge n-1$ if $n\equiv1\pmod4$.
\item[(ii)] The law
\begin{equation}\label{E:E1:eq:law}
\vv(H_n)=n-2+[\,n\equiv1\pmod4\,]\qquad\text{for every }n\ge2
\end{equation}
holds if and only if
\begin{equation}\label{E:E1:eq:cond}
\sum_{i\ge1}\bar\tau_i\,r_i=0\qquad\text{in }\F_2[\mu].
\end{equation}
\end{enumerate}
Under this condition $H_n\ne0$ for every $n\ge2$.
\end{MTheorem}

Condition~\eqref{E:E1:eq:cond} is a system of linear congruences modulo~$2$ on the $\tau_i$, one for each power of~$\mu$; the
coefficients of $\mu$, $\mu^2$, $\mu^3$ give, when $\deg\tau\le16$,
$$
\tau_2+\tau_3+\tau_7\equiv0,\qquad \tau_{11}+\tau_{13}+\tau_{15}\equiv0,\qquad \tau_9+\tau_{10}+\tau_{11}+\tau_{15}\equiv0\pmod2 .
$$
For $\tau=0$, Theorem~\ref{E:E1:th} is Theorem~1.1 of~\cite{HanStern}.

\begin{Corollary}\label{E:E1:cor}
Let $\rho=1+c_1x+\cdots+c_8x^8\in\Z[x]$ with $\rho\equiv1+x+x^2\pmod4$. Then the law~\eqref{E:E1:eq:law} holds if and only if
$$
c_2+c_3+c_7\equiv1\pmod8 .
$$
In particular $H_n\ne0$ for every $n\ge2$ under this congruence. Otherwise $c_2+c_3+c_7\equiv5\pmod8$, and then $\vv(H_n)\ge n$ for every
$n\ge5$ with $n\equiv1\pmod4$.
\end{Corollary}

\begin{proof}
Here $c_2=1+4\tau_2$, $c_3=4\tau_3$, $c_7=4\tau_7$, and $r_1,\dots,r_8$ are $0,\mu,\mu,0,0,0,\mu,0$. So~\eqref{E:E1:eq:cond} reads
$\bar\tau_2+\bar\tau_3+\bar\tau_7=0$, that is, $c_2+c_3+c_7=1+4(\tau_2+\tau_3+\tau_7)\equiv1\pmod8$. The last assertion is proved after Theorem~\ref{E:E1:th:D}.
\end{proof}

\begin{Remark}
In the search, the congruence of Corollary~\ref{E:E1:cor} gives exactly the $415$ polynomials
$\rho$ found with the law~\eqref{E:E1:eq:law}. Some $\rho$ of the class have a zero $H_n$ with $n\equiv1\pmod4$ (Example~\ref{E:E1:ex:zero}); this is allowed by~(i).
\end{Remark}

\subsection{Proof of Theorem E1}\label{E:E1:sec:proof}

\subsubsection*{Step 1. Grafting}
Since $G(x)=\rho(x)G(x^2)$ and $G(x^2)\equiv G(x)^2\pmod2$, we get $G\equiv\rho G^2$, so $1/G\equiv\rho\equiv\rho_0\pmod2$.
Let $U(x)=1+u_1x+u_2x^2$ be the sum of the terms of degree $\le2$ of $1/G$. Since $G=1+c_1x+(c_1+c_2)x^2+\cdots$ (where $\rho=\sum c_ix^i$),
\begin{equation}\label{E:E1:eq:U}
u_1=-c_1,\qquad u_2=c_1^2-c_1-c_2 .
\end{equation}
All other coefficients of $1/G$ are even, so $1/G=U+2x^3\Psi$ with $\Psi\in\Z[[x]]$. Then $f=x/(U-x^3(-2\Psi))$, and Lemma~2.1 of~\cite{HanStern}
with $k=1$, $v_0=1$, $F_1=-2\Psi$ gives, for $n\ge2$,
\begin{equation}\label{E:E1:eq:graft}
H_n=-H_{n-2}(-2\Psi)=(-1)^{n-1}2^{n-2}H_{n-2}(\Psi).
\end{equation}

\subsubsection*{Step 2. The Mahler equation}
From $1/G(x^2)=\rho(x)/G(x)$ we get $U(x^2)+2x^6\Psi(x^2)=\rho U+2x^3\rho\Psi$, that is,
\begin{equation}\label{E:E1:eq:mahler}
\rho\Psi=N+x^3\Psi(x^2),\qquad N=\frac{U(x^2)-\rho U}{2x^3}.
\end{equation}
Since $U(x^2)-\rho U=2x^3(\rho\Psi-x^3\Psi(x^2))$, this polynomial is divisible by $x^3$ and $N=\rho\Psi-x^3\Psi(x^2)$ lies in $\Z[x]$.

We compute $N$ modulo~$4$. By~\eqref{E:E1:eq:U}, $c_1=1+4\tau_1$ and $c_2=1+4\tau_2$ give $U=U_0+4u$ with
$$
U_0=1-x-x^2,\qquad u=-\tau_1x+(\tau_1+4\tau_1^2-\tau_2)x^2 .
$$
A direct computation gives $U_0(x^2)-\rho_0U_0=2x^3$. Hence
$$
2x^3(N-1)=4K-16\tau u,\qquad K=u(x^2)-\rho_0u-\tau U_0\in\Z[x].
$$
So $x^3(N-1)=2(K-4\tau u)$; as $N-1\in\Z[x]$, the polynomial $K-4\tau u$ is divisible by $x^3$, and
\begin{equation}\label{E:E1:eq:N}
N=1+2\nu,\qquad \nu=\frac{K-4\tau u}{x^3}\in\Z[x].
\end{equation}
Modulo~$2$, $x^3\bar\nu=\bar K=\bar u(x^2)+\rho_0(\bar u+\bar\tau)$, since $\bar U_0=\rho_0$. Here $\bar u=\bar\tau_1x+(\bar\tau_1+\bar\tau_2)x^2$, so
$\bar u+\bar\tau=\bar\tau_1x^2+\sum_{i\ge3}\bar\tau_ix^i$, and
$\bar K=\bar\tau_1(x^2+x^2+x^3+x^4)+(\bar\tau_1+\bar\tau_2)x^4+\rho_0\sum_{i\ge3}\bar\tau_ix^i$. Hence
\begin{equation}\label{E:E1:eq:nu}
\bar\nu=\bar\tau_1+\bar\tau_2\,x+\rho_0(x)\sum_{i\ge3}\bar\tau_i\,x^{i-3}.
\end{equation}
For $\tau=0$ we get $N=1$, which is~\cite[(3.2)]{HanStern}.

\subsubsection*{Step 3. Reduction modulo \texorpdfstring{$2$}{2}; part (i)}
Reducing~\eqref{E:E1:eq:mahler} modulo~$2$ and using $\bar\Psi(x^2)=\bar\Psi^2$ and $\bar N=1$, we get $x^3\bar\Psi^2+\rho_0\bar\Psi+1=0$.
This equation has only one solution in $\F_2[[x]]$ (its coefficients are determined recursively, since $\rho_0(0)=1$), so
$\bar\Psi=\bar\Psi_0$. By~\cite[Corollary~3.3]{HanStern}, $H_m(\Psi)$ is odd if and only if $m\not\equiv3\pmod4$. With~\eqref{E:E1:eq:graft},
$\vv(H_n)=n-2+\vv(H_{n-2}(\Psi))$ for $n\ge2$, and $n-2\equiv3\pmod4$ if and only if $n\equiv1\pmod4$. This proves~(i).

\subsubsection*{Step 4. Reduction modulo \texorpdfstring{$4$}{4}}
Since $\bar\Psi=\bar\Psi_0$, the lift $\Gamma$ of~\cite[(3.4)]{HanStern} is also a lift of the H-fraction of~$\bar\Psi$. Write $\Psi=\Gamma+2\Delta$ with
$\Delta\in\Z[[x]]$. By~\cite[Corollary~3.6]{HanStern}, for $i\ge0$,
\begin{equation}\label{E:E1:eq:D}
H_{4i+3}(\Psi)\equiv2D_{4i+3}(\rho)\pmod4,\qquad D_{4i+3}(\rho)=[x^{4i+2}]\bigl(C_i\bar\Delta^e\bigr)\in\F_2 .
\end{equation}
By~\eqref{E:E1:eq:graft}, for $n=4i+5$ we get $\vv(H_n)=n-1$ if $D_{4i+3}(\rho)=1$ and $\vv(H_n)\ge n$ if $D_{4i+3}(\rho)=0$. With~(i), the
law~\eqref{E:E1:eq:law} holds if and only if $D_{4i+3}(\rho)=1$ for every $i\ge0$, that is, if and only if
\begin{equation}\label{E:E1:eq:A}
\mathcal A_\rho(y):=\sum_{i\ge0}D_{4i+3}(\rho)\,y^i=\frac1{1+y}\qquad\text{in }\F_2[[y]].
\end{equation}

\subsubsection*{Step 5. The difference with Stern's sequence}
Insert $\Psi=\Gamma+2\Delta$ in~\eqref{E:E1:eq:mahler}, with $N=1+2\nu$ and $\rho=\rho_0+4\tau$:
$$
2\bigl(\rho\Delta-x^3\Delta(x^2)\bigr)=\bigl(1+x^3\Gamma(x^2)-\rho_0\Gamma\bigr)+2\nu-4\tau\Gamma .
$$
For $\tau=0$ this is $2(\rho_0\Delta_0-x^3\Delta_0(x^2))=1+x^3\Gamma(x^2)-\rho_0\Gamma$. Subtract, divide by~$2$ and reduce modulo~$2$, using
$\bar\rho=\rho_0$ and $\bar\Delta(x^2)=\bar\Delta^2$. Since squaring is additive in characteristic~$2$, the series $E=\bar\Delta-\bar\Delta_0\in\F_2[[x]]$
satisfies
\begin{equation}\label{E:E1:eq:E}
\rho_0E+x^3E^2=\bar\nu .
\end{equation}
Taking even parts is additive, so $\bar\Delta^e=\bar\Delta_0^e+E^e$, and by~\eqref{E:E1:eq:D} and~\cite[(3.11), Proposition~3.11]{HanStern},
\begin{equation}\label{E:E1:eq:Adiff}
\mathcal A_\rho(y)=\frac1{1+y}+\sum_{i\ge0}[x^{4i+2}]\bigl(C_iE^e\bigr)\,y^i=\frac1{1+y}+[x^{-1}]\frac{xE^e(x)}{V(x)},\qquad V=(1+y)^2x^4+y\rho_0(x).
\end{equation}

\subsubsection*{Step 6. The even part of \texorpdfstring{$E$}{E}}
Write $Z=E^e$, $Y=E^o$, so that $E=Z^2+xY^2$, and $a=\bar\nu^e$, $b=\bar\nu^o$, so that $\bar\nu=a^2+xb^2$. Directly,
$$
\bigl((1+x)Z+xY\bigr)^2+x\bigl(Z+(1+x)Y+xE\bigr)^2=(1+x+x^2)Z^2+(x+x^2+x^3)Y^2+x^3E^2=\rho_0E+x^3E^2 .
$$
By~\eqref{E:E1:eq:E} and the uniqueness of the even and odd parts, $(1+x)Z+xY=a$ and $Z+(1+x)Y+xE=b$. Multiplying the first equation by
$1+x$, the second by~$x$, and adding, we get $\rho_0Z+x^2E=(1+x)a+xb$. Moreover
$x^2E=x^2Z^2+x(xY)^2=x^2Z^2+x\bigl(a+(1+x)Z\bigr)^2=xa^2+x\rho_0Z^2$. Hence
$\rho_0(Z+xZ^2)=(1+x)a+xb+xa^2$, and the series $w=xZ\in x\F_2[[x]]$ satisfies
\begin{equation}\label{E:E1:eq:w}
w^2+w=c,\qquad c=\frac{x\bigl((1+x)a+xb+xa^2\bigr)}{\rho_0}\in\F_2[[x]] .
\end{equation}

\subsubsection*{Step 7. Residues}
As in the proof of~\cite[Proposition~3.11]{HanStern}, $V$ satisfies the hypotheses of~\cite[Lemma~3.9]{HanStern} with $d=4$, $\eta=(1+y)^2$, $W=\rho_0$,
and $V'=y$ is a nonzero constant, so $V$ has four distinct roots $x_1,\dots,x_4$ with $\val(x_j)\ge1/4$. By~\cite[Lemma~3.9]{HanStern}
and~\eqref{E:E1:eq:Adiff},
$$
\mathcal A_\rho(y)=\frac1{1+y}+\frac\Theta y,\qquad \Theta=\sum_{j=1}^4x_jE^e(x_j)=\sum_{j=1}^4w(x_j).
$$
Since $\mathcal A_\rho(y)\in\F_2[[y]]$, $\Theta\in y\F_2[[y]]$. By~\eqref{E:E1:eq:w} and~\cite[Lemma~3.10(a)]{HanStern},
\begin{equation}\label{E:E1:eq:Theta}
\Theta^2+\Theta=\gamma,\qquad \gamma=\sum_{j=1}^4c(x_j).
\end{equation}
By~\eqref{E:E1:eq:A}, the law holds if and only if $\Theta=0$. If $\Theta=0$, then $\gamma=0$. Conversely, if $\gamma=0$, then
$\Theta\in\{0,1\}$, and $\Theta\in y\F_2[[y]]$ gives $\Theta=0$. Hence
\begin{equation}\label{E:E1:eq:gamma0}
\text{the law~\eqref{E:E1:eq:law} holds}\iff\gamma=0 .
\end{equation}

\subsubsection*{Step 8. Computation of \texorpdfstring{$\gamma$}{gamma}}
Put $\mu=y/(1+y)^2\in\F_2[[y]]$, which is transcendental over $\F_2$. Dividing $V(x_j)=0$ by $(1+y)^2$ gives $x_j^4=\mu\rho_0(x_j)$, so
the $x_j$ are the roots of $X^4+\mu X^2+\mu X+\mu$; they are nonzero. Let $P_k=\sum_jx_j^k$ for $k\in\Z$. The elementary symmetric
functions of the $x_j$ are $0,\mu,\mu,\mu$, so Newton's identities give $P_0=4=0$, $P_1=0$, $P_2=P_1^2=0$ and $P_3=3\mu=\mu$. Multiplying
$x_j^4=\mu(x_j^2+x_j+1)$ by $x_j^{k-4}$ and summing, $P_k=\mu(P_{k-2}+P_{k-3}+P_{k-4})$ for every $k\in\Z$. These relations determine all $P_k$
from $P_0,\dots,P_3$, so $P_k$ is the value of $p_k$ of~\eqref{E:E1:eq:p} at $\mu=y/(1+y)^2$.

Since $\rho_0(x_j)=x_j^4/\mu\ne0$, \eqref{E:E1:eq:w} gives $c(x_j)=\mu x_j^{-3}\bigl((1+x_j)a(x_j)+x_jb(x_j)+x_ja(x_j)^2\bigr)$, where $a,b$ are
polynomials. The maps $\bar\tau\mapsto\bar\nu\mapsto(a,b)\mapsto c$ are additive (squaring is additive), so $\gamma=\sum_i\bar\tau_i\gamma_i$, where $\gamma_i$
is the value of $\gamma$ for $\tau=x^i$. By~\eqref{E:E1:eq:nu}:
\begin{itemize}
\item $i=1$: $\bar\nu=1$, $a=1$, $b=0$, $c(x_j)=\mu x_j^{-3}$, so $\gamma_1=\mu p_{-3}=0=r_1$ (as $r_1=p_0+\mu(p_{-1}+p_{-2})^2=0$).
\item $i=2$: $\bar\nu=x$, $a=0$, $b=1$, $c(x_j)=\mu x_j^{-2}$, so $\gamma_2=\mu p_{-2}=\mu=r_2$.
\item $i=2m+3$, $m\ge0$: $\bar\nu=\rho_0x^{2m}=x^{2m}+x^{2m+1}+x^{2m+2}$, $a=x^m+x^{m+1}$, $b=x^m$, and
$(1+x)a+xb+xa^2=x^m+x^{m+1}+x^{m+2}+x^{2m+1}+x^{2m+3}$. So $\gamma_i=\mu(p_{m-3}+p_{m-2}+p_{m-1})+\mu(p_{2m-2}+p_{2m})=p_{m+1}+\mu(p_{m-1}+p_m)^2=r_i$, by the recurrence~\eqref{E:E1:eq:p} and since
$p_{2k}=p_k^2$ (squaring is additive).
\item $i=2m+4$, $m\ge0$: $\bar\nu=x^{2m+1}+x^{2m+2}+x^{2m+3}$, $a=x^{m+1}$, $b=x^m+x^{m+1}$, and $(1+x)a+xb+xa^2=x^{2m+3}$. So $\gamma_i=\mu p_{2m}=\mu p_m^2=r_i$.
\end{itemize}
Hence $\gamma=\sum_i\bar\tau_ir_i$, evaluated at $\mu=y/(1+y)^2$. Since $\mu$ is transcendental, $\gamma=0$ if and only if~\eqref{E:E1:eq:cond}
holds in $\F_2[\mu]$. With~\eqref{E:E1:eq:gamma0} this proves~(ii). Under the law every $\vv(H_n)$, $n\ge2$, is finite, so $H_n\ne0$.
\qed

\begin{Remark}
The polynomial form~\eqref{E:E1:eq:cond} is equivalent to
$\sum_jx_jE^e(x_j)=0$, that is, to the vanishing of the trace of $xE^e$ from $\F_2((x))$ to $\F_2((\mu))$, $\mu=x^4/(1+x+x^2)$.
\end{Remark}

\subsection{The valuations at \texorpdfstring{$n\equiv1\pmod4$}{n = 1 mod 4}}\label{E:E1:sec:D}

The proof of Theorem~E1 gives more: it describes $\vv(H_n)$, $n\equiv1\pmod4$, for every $\rho$ of the class.

\begin{Theorem}\label{E:E1:th:D}
Let $\rho\equiv1+x+x^2\pmod4$, and let $D_{4i+3}(\rho)\in\F_2$ be as in~\eqref{E:E1:eq:D}, so that $\vv(H_{4i+5})=4i+4$ if and only if $D_{4i+3}(\rho)=1$. Then, in $\F_2[[y]]$,
$$
\sum_{i\ge0}D_{4i+3}(\rho)\,y^i=\frac1{1+y}+\frac1y\sum_{k\ge0}\gamma(y)^{2^k},\qquad
\gamma(y)=\sum_{i\ge1}\bar\tau_i\,r_i\Bigl(\frac y{(1+y)^2}\Bigr)\in y\F_2[[y]].
$$
In particular the set of the $n\ge2$ with $\vv(H_n)=n-1$ is $2$-automatic.
\end{Theorem}

\begin{proof}
By Steps~7 and~8, the left-hand side is $1/(1+y)+\Theta/y$, with $\Theta\in y\F_2[[y]]$ and $\Theta^2+\Theta=\gamma$. Since $r_i\in\mu\F_2[\mu]$, $\gamma$ lies in $y\F_2[[y]]$, and
$\sum_k\gamma^{2^k}\in y\F_2[[y]]$ is a solution of the same equation. Two solutions in $\F_2[[y]]$ are equal or differ by~$1$, so $\Theta=\sum_k\gamma^{2^k}$. Since $\gamma\in\F_2(y)$, the series
is algebraic over $\F_2(y)$, and its coefficients form a $2$-automatic sequence by the theorem of Christol, Kamae, Mend\`es France and Rauzy~\cite{CKMR80}. By part~(i) of Theorem~E1, the $n\ge2$ with
$\vv(H_n)=n-1$ are the $n=4i+5$ with $D_{4i+3}(\rho)=1$.
\end{proof}

\begin{proof}[End of the proof of Corollary~\ref{E:E1:cor}]
If $c_2+c_3+c_7\equiv5\pmod8$, then $\gamma=y/(1+y)^2$. The series $\Theta=y/(1+y)$ satisfies $\Theta^2+\Theta=\gamma$, so every $D_{4i+3}(\rho)$ is~$0$, and $\vv(H_n)\ge n$ for every
$n=4i+5$.
\end{proof}

\subsection{The polynomials \texorpdfstring{$r_i$}{r\_i}}\label{E:E1:sec:r}

\begin{Lemma}\label{E:E1:lem:p}
\begin{enumerate}
\item[(a)] For $k\ge0$, $p_k=\sum_{l\ge0,\,2l+3\le k}\bigl([t^{k-3-2l}](1+t+t^2)^l\bigr)\mu^{l+1}$.
\item[(b)] If $k\ge3$ is odd, then $\deg p_k=(k-1)/2$. If $k=2^ak'$ with $a\ge1$ and $k'\ge3$ odd, then $\deg p_k=(k-2^a)/2$. For $k\ge0$, $p_k=0$ if and only if $k=0$ or $k$ is
a power of~$2$ (including $k=1$).
\item[(c)] For $k\ge0$, $p_k$ is divisible by $\mu^{\lceil(k+1)/4\rceil}$; if $k\equiv3\pmod4$, the coefficient of $\mu^{(k+1)/4}$ in $p_k$ is~$1$.
\end{enumerate}
\end{Lemma}

\begin{proof}
(a) By Step~8, the $p_k$ are the power sums of the roots $x_j$ of $X^4+\mu(X^2+X+1)$. With $R(t)=\prod_j(1+x_jt)=1+\mu(t^2+t^3+t^4)$ we have $tR'(t)=\mu t^3$, and
$$
\sum_{k\ge1}p_kt^k=\frac{tR'(t)}{R(t)}=\frac{\mu t^3}{1+\mu t^2(1+t+t^2)}=\sum_{l\ge0}\mu^{l+1}t^{2l+3}(1+t+t^2)^l .
$$
(b) For $k\ge3$ odd, the largest $l$ in~(a) is $(k-3)/2$, with coefficient $[t^0](1+t+t^2)^l=1$. For $k=2^ak'$, $p_k=p_{k'}^{2^a}$, and $p_1=0$.
(c) The coefficient of $\mu^{l+1}$ in~(a) is zero unless $k-3-2l\le2l$, that is, $l+1\ge(k+1)/4$. In the case of equality it is $[t^{2l}](1+t+t^2)^l=1$.
\end{proof}

\begin{Theorem}\label{E:E1:th:mono}
We have $r_i=0$ if and only if $i=1$, $i=4$ or $i=2^a+4$ with $a\ge0$. Consequently, for $i\ge1$ and $c$ odd, the law~\eqref{E:E1:eq:law} holds for $\rho=1+x+x^2+4c\,x^i$ if and
only if $i\in\{1,4\}\cup\{2^a+4:a\ge0\}=\{1,4,5,6,8,12,20,36,\dots\}$.
\end{Theorem}

\begin{proof}
By~\eqref{E:E1:eq:r}, $r_{2j+2}=0$ if and only if $p_{j-1}=0$, that is, by Lemma~\ref{E:E1:lem:p}(b) and $p_{-1}=1$, $j-1=0$ or $j-1=2^b$ with $b\ge0$; then $2j+2=4$ or $2j+2=2^{b+1}+4$.

For the odd indices, $r_1=r_5=0$ (and $5=2^0+4$) and $r_3=\mu$. Let $j\ge3$; we show that $r_{2j+1}=p_j+\mu(p_{j-1}+p_{j-2})^2\ne0$.
If $j\equiv3\pmod4$, then by Lemma~\ref{E:E1:lem:p}(c) the coefficient of $\mu^{(j+1)/4}$ in $p_j$ is~$1$, and $p_{j-1}$, $p_{j-2}$ are divisible by $\mu^{(j+1)/4}$, so the second term is
divisible by $\mu^{1+(j+1)/2}$. If $j$ is even, then $\deg p_{j-1}=(j-2)/2$ and $p_{j-2}$ is zero or of degree at most $(j-4)/2$, so the second term has degree $j-1$, and $p_j$ is zero or of degree
at most $(j-2)/2<j-1$. If $j\equiv1\pmod4$, then $\deg p_{j-2}=(j-3)/2$ and $p_{j-1}$ is zero or of degree at most $(j-5)/2$ (as $4$ divides $j-1$), so the second term has degree $j-2$, and
$\deg p_j=(j-1)/2<j-2$. The second assertion follows from Theorem~E1(ii).
\end{proof}

For $\deg\tau\le d$, the number of independent congruences in~\eqref{E:E1:eq:cond} is the rank of $r_1,\dots,r_d$ over~$\F_2$.

\begin{Conjecture}\label{E:E1:conj:rank}
\redtext{For every $q\ge1$, the polynomials $r_1,\dots,r_{8q}$ generate a subspace of $\F_2[\mu]$ of dimension $3q-2$.}
\end{Conjecture}

We checked this for $q\le128$ (program \texttt{m5check.sage} of~\cite{HanM5}). In this range the rank of $r_1,\dots,r_d$ increases exactly at $d=2$ and at
$d=8q+1$, $8q+3$, $8q+5$ with $q\ge1$. By Theorem~E1(ii), the conjecture means that, for every $q\ge1$, among the $2^{8q}$ classes modulo~$8$ of the polynomials $\rho$ of degree at
most~$8q$ in Stern's class, exactly $2^{5q+2}$ satisfy the law~\eqref{E:E1:eq:law}.

\subsection{Examples}\label{E:E1:sec:ex}

\begin{Example}
$\rho=1+x+x^2$ ($\tau=0$, Stern's sequence). The determinants $H_1,\dots,H_8$ are
$$
0,\ -1,\ 2,\ 2^2,\ -2^4,\ -2^4\cdot3,\ -2^5,\ 2^6 .
$$
\end{Example}

\begin{Example}
$\rho=1-3x+x^2$ ($\tau=-x$; $r_1=0$, so there is no condition on $\tau_1$). The determinants $H_1,\dots,H_8$ are
$$
0,\ -1,\ 2\cdot15,\ 2^2\cdot225,\ 2^4\cdot3375,\ 2^4\cdot50625,\ -2^5\cdot3796875,\ 2^6\cdot284765625 .
$$
\end{Example}

\begin{Example}
$\rho=1+x-3x^2+4x^3$ ($\tau=-x^2+x^3$; $c_2+c_3+c_7=1$). The determinants $H_1,\dots,H_8$ are
$$
0,\ -1,\ -2\cdot5,\ -2^2,\ -2^4\cdot5,\ 2^4\cdot13759,\ -2^5\cdot531917,\ -2^6\cdot919065 .
$$
\end{Example}

\begin{Example}[the condition is needed]
For $\rho=1+x+5x^2$ we have $c_2+c_3+c_7=5$, and $H_5=-2^6\cdot125$, so $\vv(H_5)=6\ne4$. For $\rho=1+x+x^2+4x^3$ we have $c_3=4$, and
$H_5=2^5\cdot27$, so $\vv(H_5)=5\ne4$.
\end{Example}

\begin{Example}[a zero in the class]\label{E:E1:ex:zero}
For $\rho=1+x-3x^2-8x^3-8x^4$ we have $c_2+c_3+c_7=-11\equiv5\pmod8$, and $H_1,\dots,H_8$ are
$$
0,\ -1,\ 2,\ 2^2\cdot19,\ 0,\ -2^4\cdot20691,\ -2^5\cdot676269,\ 2^6\cdot11037627 .
$$
\end{Example}

\section{Method E2: the law of period 2}\label{E:sec:E2}

Here $\rho\equiv1+x\pmod2$. The Hankel continued fraction of the reduced series is purely periodic of period~$1$, and the law has one gap
in each period, at the odd~$n$. Unlike E1, no polynomial of the class has a known law, so the first one is computed here (Step~5).

Let $\mu$ be an indeterminate, and define $P_k\in\F_2[\mu,\mu^{-1}]$ for $k\in\Z$ by
\begin{equation}\label{E:E2:eq:P}
P_0=0,\qquad P_1=\mu,\qquad P_k=\mu\,(P_{k-1}+P_{k-2})\quad(k\in\Z),
\end{equation}
so that $P_{-1}=P_{-2}=1$, $P_{-3}=1+\mu^{-1}$, $P_2=\mu^2$, $P_3=\mu^2+\mu^3$, $P_4=\mu^4$, and $P_k\in\mu\F_2[\mu]$ for $k\ge1$. Put $t_1=\mu$, $t_2=0$ and,
for $m\ge0$,
\begin{equation}\label{E:E2:eq:t}
t_{2m+3}=\mu\,\bigl(P_{m-1}+P_m+P_{2m}\bigr),\qquad t_{2m+4}=\mu\,P_{2m+2}.
\end{equation}
The first values are $t_3=\mu$, $t_4=\mu^3$, $t_5=\mu^2+\mu^3$, $t_6=\mu^5$, $t_7=\mu^2+\mu^3+\mu^5$, $t_8=\mu^5+\mu^7$, and every $t_i$ lies in $\mu\F_2[\mu]$.

\renewcommand{\theMTheorem}{E2}%
\begin{MTheorem}\label{E:E2:th}
Let $\rho\in\Z[x]$, $\rho(0)=1$, $f=xG$, $H_n=H_n(f)$, and suppose that $\rho=\rho_0+4\tau$, $\tau=\sum_{i\ge1}\tau_ix^i\in\Z[x]$, with
$$
\text{(E2a)}\quad \rho_0=1+x+2x^2,\ \ \varepsilon=\mu^3,\qquad\text{or}\qquad \text{(E2b)}\quad \rho_0=1-x+2x^2+2x^3,\ \ \varepsilon=\mu^2+\mu^3 .
$$
\begin{enumerate}
\item[(i)] For every $n\ge2$: $\vv(H_n)=n-2$ if $n$ is even, and $\vv(H_n)\ge n-1$ if $n$ is odd.
\item[(ii)] The law
\begin{equation}\label{E:E2:eq:law}
\vv(H_n)=n-2+[\,n\text{ odd}\,]\qquad\text{for every }n\ge2
\end{equation}
holds if and only if
\begin{equation}\label{E:E2:eq:cond}
\sum_{i\ge1}\bar\tau_i\,t_i=\varepsilon\qquad\text{in }\F_2[\mu].
\end{equation}
\end{enumerate}
Under this condition $H_n\ne0$ for every $n\ge2$.
\end{MTheorem}

\begin{Corollary}\label{E:E2:cor}
Let $\rho=1+c_1x+\cdots+c_7x^7\in\Z[x]$.
\begin{enumerate}
\item[(a)] If $\rho\equiv1+x+2x^2\pmod4$, the law~\eqref{E:E2:eq:law} holds if and only if
$c_1+c_3\equiv1$, $c_4\equiv4$ and $c_5\equiv c_6\equiv c_7\pmod8$.
\item[(b)] If $\rho\equiv1-x+2x^2+2x^3\pmod4$, the law~\eqref{E:E2:eq:law} holds if and only if
$c_1+c_3\equiv1$, $c_4\equiv0$, $c_5+c_7\equiv4$ and $c_6\equiv c_7\pmod8$.
\end{enumerate}
There is no condition modulo~$8$ on~$c_2$.
\end{Corollary}

\begin{proof}
For $\deg\tau\le7$, the coefficients of $\mu,\mu^2,\mu^3,\mu^5$ in $\sum_i\bar\tau_it_i$ are $\bar\tau_1+\bar\tau_3$, $\bar\tau_5+\bar\tau_7$, $\bar\tau_4+\bar\tau_5+\bar\tau_7$ and
$\bar\tau_6+\bar\tau_7$, and there are no other powers. In case (a), $\varepsilon=\mu^3$ gives $\tau_1+\tau_3\equiv0$, $\tau_5\equiv\tau_7\equiv\tau_6$, $\tau_4\equiv1$; with
$c_1=1+4\tau_1$, $c_3=4\tau_3$, $c_4=4\tau_4$, \dots, this is~(a). In case (b), $\varepsilon=\mu^2+\mu^3$ gives $\tau_1+\tau_3\equiv0$, $\tau_5+\tau_7\equiv1$,
$\tau_4\equiv0$, $\tau_6\equiv\tau_7$; with $c_1=-1+4\tau_1$, $c_3=2+4\tau_3$, $c_4=4\tau_4$, \dots, this is~(b).
\end{proof}

\begin{Remark}
In the search, the condition~\eqref{E:E2:eq:cond} gives exactly the $156$ (E2a) and $48$ (E2b) sequences found with the law~\eqref{E:E2:eq:law}.
\end{Remark}

\subsection{Proof of Theorem E2}\label{E:E2:sec:proof}

\subsubsection*{Step 1. Grafting and the Mahler equation}
As in Step~1 of the proof of Theorem~E1, $1/G\equiv\bar\rho=1+x\pmod2$, so $1/G=U+2x^3\Psi$ with $U=1+u_1x+u_2x^2$, $u_1=-c_1$,
$u_2=c_1^2-c_1-c_2$, $\Psi\in\Z[[x]]$, and
\begin{equation}\label{E:E2:eq:graft}
H_n=(-1)^{n-1}2^{n-2}H_{n-2}(\Psi)\qquad(n\ge2).
\end{equation}
As in Step~2 of the proof of Theorem~E1, $\rho\Psi=N+x^3\Psi(x^2)$ with $N=(U(x^2)-\rho U)/(2x^3)\in\Z[x]$.

\subsubsection*{Step 2. The polynomial $N$}
Let $U_0$ be the polynomial $U$ of $\rho_0$: $U_0=1-x-2x^2$ in case (a), $U_0=1+x$ in case (b). Directly,
$U_0(x^2)-\rho_0U_0=2x^3N_0$ with $N_0=2+x$ in case (a) and $N_0=-2-x$ in case (b). In both cases $c_1=\pm1+4\tau_1$ and $c_2=2+4\tau_2$ give
$U=U_0+4u$ with $u\equiv\tau_1x+(\tau_1+\tau_2)x^2\pmod2$. Exactly as in Step~2 of the proof of Theorem~E1 (with $\rho_0$, $U_0$ of this section),
$N=N_0+2\nu$ with $\nu\in\Z[x]$, and $x^3\bar\nu=\bar u(x^2)+(1+x)(\bar u+\bar\tau)$, since $\bar\rho_0=\bar U_0=1+x$. Hence
\begin{equation}\label{E:E2:eq:nu}
\bar N=x,\qquad \bar\nu=\bar\tau_1+(\bar\tau_1+\bar\tau_2)x+(1+x)\sum_{i\ge3}\bar\tau_i\,x^{i-3}.
\end{equation}

\subsubsection*{Step 3. Reduction modulo $2$; part (i)}
By~\eqref{E:E2:eq:nu}, $\bar\Psi$ satisfies $x^3\bar\Psi^2+(1+x)\bar\Psi+x=0$, which has only one solution in $\F_2[[x]]$. Hence
$$
\bar\Psi=\cfrac{x}{1+x+x^3\bar\Psi},
$$
and since $\bar\Psi$ has valuation~$1$, this is the H-fraction of $\bar\Psi$: it is purely periodic with $(v_j,k_j,U_{j+1})=(1,1,1+x)^*$, so $s_j=2j$.
Hence $H_m(\Psi)$ is odd if and only if $m$ is even, and with~\eqref{E:E2:eq:graft} this proves~(i). The convergent denominators satisfy
$Q_0=1$, $Q_1=1+x$ and $Q_j=(1+x)Q_{j-1}+x^4Q_{j-2}$ ($e_j=4$), that is,
\begin{equation}\label{E:E2:eq:Q}
\sum_{j\ge0}Q_j\,t^j=\frac1{1+(1+x)t+x^4t^2}\qquad\text{in }\F_2[x][[t]].
\end{equation}

\subsubsection*{Step 4. Reduction modulo $4$}
Let $\Gamma\in\Z[[x]]$ be defined by $\Gamma=x/(1+x+x^3\Gamma)$; it is the lift of the H-fraction of $\bar\Psi$ with $v_0=1$, $v_j=-1$ ($j\ge1$),
$U_j=1+x$, and it satisfies
\begin{equation}\label{E:E2:eq:Gamma}
x^3\Gamma^2+(1+x)\Gamma-x=0 .
\end{equation}
Write $\Psi=\Gamma+2\Delta$, $\Delta\in\Z[[x]]$, and $Z=\bar\Delta^e$. Theorem~2.4(i) of~\cite{HanStern} with $s_j=2j$, $k_j=t=1$ gives
$H_{2j+1}(\Psi)\equiv2D_j\pmod4$ with $D_j=[x^{2j}](Q_jZ)$. By~\eqref{E:E2:eq:graft}, the law~\eqref{E:E2:eq:law} holds if and only if
$D_j=1$ for every $j\ge0$, that is, if and only if $\mathcal A(y):=\sum_{j\ge0}D_jy^j=1/(1+y)$.

\subsubsection*{Step 5. The series $\bar\Delta$}
Put $\beta=(\Gamma^2-\Gamma(x^2))/2\in\Z[[x]]$. The series $\Gamma(x^2)$ is a root of $q(z)=x^6z^2+(1+x^2)z-x^2$, and $\Gamma^2\equiv\Gamma(x^2)\pmod2$, so
\cite[Lemma~3.7]{HanStern} gives $q(\Gamma^2)\equiv2(1+x^2)\beta\pmod4$. By~\eqref{E:E2:eq:Gamma}, $x^6\Gamma^4=(x-(1+x)\Gamma)^2$, so
$q(\Gamma^2)=2\bigl((1+x+x^2)\Gamma^2-x(1+x)\Gamma\bigr)$. Hence, using $x^3\bar\Gamma^2=x+(1+x)\bar\Gamma$,
\begin{equation}\label{E:E2:eq:beta}
x^3\bar\beta=\frac{(1+x+x^2)\bigl(x+(1+x)\bar\Gamma\bigr)+x^4(1+x)\bar\Gamma}{(1+x)^2}
=\frac{x(1+x+x^2)}{(1+x)^2}+\frac{1+x+x^2+x^4}{1+x}\,\bar\Gamma .
\end{equation}
Write $\rho=1+x+2\sigma$ with $\sigma\in\Z[x]$; then $\bar\sigma=x^2$ in case (a) and $\bar\sigma=x+x^2+x^3$ in case (b), for every~$\tau$. Insert $\Psi=\Gamma+2\Delta$
in $\rho\Psi=N+x^3\Psi(x^2)$, and use $x^3\Gamma(x^2)=x^3\Gamma^2-2x^3\beta=x-(1+x)\Gamma-2x^3\beta$:
$$
2\bigl(\rho\Delta-x^3\Delta(x^2)\bigr)=N+x^3\Gamma(x^2)-\rho\Gamma=2\Bigl(\frac{N-x}2+x-(1+x+\sigma)\Gamma-x^3\beta\Bigr).
$$
Divide by~$2$ and reduce modulo~$2$; with $\frac{N-x}2\equiv\frac{N_0-x}2+\nu$, $\frac{N_0-x}2\equiv1$ (a) or $1+x$ (b), and~\eqref{E:E2:eq:beta}:
\begin{equation}\label{E:E2:eq:Delta}
(1+x)\bar\Delta+x^3\bar\Delta^2=\bar R,\qquad \bar R=\frac1{(1+x)^2}+\kappa+\bar\nu+B\,\bar\Gamma,
\end{equation}
where $\kappa=0$, $B=x(1+x)^2$ in case (a), and $\kappa=x$, $B=0$ in case (b). (Indeed $B=1+x+\bar\sigma+(1+x+x^2+x^4)/(1+x)=x+x^2+x^3+\bar\sigma$.)

\subsubsection*{Step 6. The even part}
For $S\in\F_2[[x]]$ write $S=a_S^2+x\,b_S^2$ ($a_S=S^e$, $b_S=S^o$), and put
\begin{equation}\label{E:E2:eq:L}
\ell(S)=\frac{x\,\bigl(a_S+xb_S+xa_S^2\bigr)}{1+x}.
\end{equation}
The map $\ell$ is additive. Write $\bar\Delta=Z^2+xY^2$. Then $(1+x)\bar\Delta+x^3\bar\Delta^2=(Z+xY)^2+x(Z+Y+x\bar\Delta)^2$, so $Z+xY=a_{\bar R}$ and
$Z+Y+x\bar\Delta=b_{\bar R}$. Multiplying the second equation by~$x$ and adding the first: $(1+x)Z+x^2\bar\Delta=a_{\bar R}+xb_{\bar R}$; and
$x^2\bar\Delta=x^2Z^2+x(a_{\bar R}+Z)^2=x(1+x)Z^2+xa_{\bar R}^2$. Hence $(1+x)(Z+xZ^2)=a_{\bar R}+xb_{\bar R}+xa_{\bar R}^2$, and $w=xZ\in x\F_2[[x]]$ satisfies
\begin{equation}\label{E:E2:eq:w}
w^2+w=\ell(\bar R).
\end{equation}
We compute $\ell(\bar R)$. First, $1/(1+x)^2$ has $a=1/(1+x)$, $b=0$, so $\ell(1/(1+x)^2)=x/(1+x)^3$; and $\ell(x)=x^2/(1+x)$. Next, in case (a),
$B\bar\Gamma=x(1+x)^2\bar\Gamma$. Write $\bar\Gamma=g_e^2+xg_o^2$. The even and odd parts of~\eqref{E:E2:eq:Gamma} reduced modulo~$2$ give $g_e=xg_o$ and
$x\bar\Gamma=(1+x)g_o+1$, so $\bar\Gamma=x(1+x)g_o^2$ and $B\bar\Gamma=(1+x)\,h^2=h^2+xh^2$ with $h=x(1+x)g_o=x+x^2\bar\Gamma$. Hence
$\ell(B\bar\Gamma)=x\bigl(h+xh+xh^2\bigr)/(1+x)$ and, by~\eqref{E:E2:eq:Gamma}, $h+xh+xh^2=x+x^2+x^3+(x^2+x^3)\bar\Gamma+x^5\bar\Gamma^2=x+x^2$:
the series $\bar\Gamma$ disappears, and $\ell(B\bar\Gamma)=x^2$. Altogether
\begin{equation}\label{E:E2:eq:c}
\ell(\bar R)=\frac{x}{(1+x)^3}+\frac{x^2}{1+x}\,[\text{case (b)}]+x^2\,[\text{case (a)}]+\ell(\bar\nu).
\end{equation}

\subsubsection*{Step 7. Residues}
Substituting $t=y/x^2$ in~\eqref{E:E2:eq:Q} gives $\sum_jQ_jx^{-2j}y^j=x^2/V$ with $V=(1+y)^2x^2+y(1+x)$. Hence, in $\F_2((x))[[y]]$,
$\mathcal A(y)=[x^0]\bigl(x^2Z/V\bigr)=[x^{-1}]\bigl(xZ/V\bigr)$. The polynomial $V$ satisfies the hypotheses of~\cite[Lemma~3.9]{HanStern} with $d=2$,
$\eta=(1+y)^2$, $W=1+x$, and $V'=y$, so it has two distinct roots $x_1,x_2$ with $\val(x_i)\ge1/2$, and
$$
\mathcal A(y)=\frac{\Theta}y,\qquad \Theta=\sum_{i=1}^2x_iZ(x_i)=\sum_{i=1}^2w(x_i)\in y\F_2[[y]] .
$$
By~\eqref{E:E2:eq:w} and~\cite[Lemma~3.10(a)]{HanStern}, $\Theta^2+\Theta=\gamma:=\sum_i\ell(\bar R)(x_i)$. The law holds if and only if $\Theta=y/(1+y)$. The two roots of
$z^2+z=\mu$, with $\mu=y/(1+y)^2$, are $y/(1+y)$ and $1/(1+y)$, and only the first has positive valuation; so, by~\cite[Lemma~3.10(b)]{HanStern}, the law holds if
and only if $\gamma=\mu$.

\subsubsection*{Step 8. Computation of $\gamma$}
Dividing $V(x_i)=0$ by $(1+y)^2$ gives $x_i^2=\mu(1+x_i)$, so the $x_i$ are the roots of $X^2+\mu X+\mu$, and $1+x_i=x_i^2/\mu$. Their power sums
$\sum_ix_i^k$ satisfy $\sum_i1=0$, $\sum_ix_i=\mu$ and the recurrence of~\eqref{E:E2:eq:P} for all $k\in\Z$, so they equal $P_k$ (at $\mu=y/(1+y)^2$).
Hence $\sum_i\frac{x_i}{(1+x_i)^3}=\mu^3P_{-5}=\mu^3(\mu^{-2}+\mu^{-1}+1)=\mu+\mu^2+\mu^3$, $\sum_ix_i^2=P_2=\mu^2$ and $\sum_i\frac{x_i^2}{1+x_i}=\mu P_0=0$. So the
constant part of~\eqref{E:E2:eq:c} contributes $\mu+\mu^3$ in case (a) and $\mu+\mu^2+\mu^3$ in case (b), that is, $\mu+\varepsilon$ in both cases.

Since $\ell$ and $\tau\mapsto\bar\nu$ are additive, $\sum_i\ell(\bar\nu)(x_i)=\sum_k\bar\tau_k\,\theta_k$, where $\theta_k$ is the value for $\tau=x^k$; and
$\ell(S)(x_i)=\mu x_i^{-1}(a_S+xb_S+xa_S^2)(x_i)$. By~\eqref{E:E2:eq:nu}:
\begin{itemize}
\item $k=1$: $\bar\nu=1+x$, $a=b=1$, $a+xb+xa^2=1$, so $\theta_1=\mu P_{-1}=\mu=t_1$.
\item $k=2$: $\bar\nu=x$, $a=0$, $b=1$, $a+xb+xa^2=x$, so $\theta_2=\mu P_0=0=t_2$.
\item $k=2m+3$: $\bar\nu=x^{2m}+x^{2m+1}$, $a=b=x^m$, $a+xb+xa^2=x^m+x^{m+1}+x^{2m+1}$, so $\theta_k=\mu(P_{m-1}+P_m+P_{2m})=t_k$.
\item $k=2m+4$: $\bar\nu=x^{2m+1}+x^{2m+2}$, $a=x^{m+1}$, $b=x^m$, $a+xb+xa^2=x^{2m+3}$, so $\theta_k=\mu P_{2m+2}=t_k$.
\end{itemize}
Hence $\gamma=\mu+\varepsilon+\sum_k\bar\tau_kt_k$, and $\gamma=\mu$ if and only if~\eqref{E:E2:eq:cond} holds ($\mu$ is transcendental over~$\F_2$). This proves~(ii);
under the law every $\vv(H_n)$, $n\ge2$, is finite, so $H_n\ne0$. \qed

\subsection{Examples}\label{E:E2:sec:ex}

\begin{Example}
(E2a) $\rho=1+x-2x^2-4x^4$ ($\tau=-x^2-x^4$; $\sum\bar\tau_it_i=t_2+t_4=\mu^3$). The determinants $H_1,\dots,H_8$ are
$$
0,\ -1,\ -2^2,\ 2^2\cdot23,\ 2^4\cdot25,\ -2^4\cdot9773,\ 2^6\cdot24675,\ 2^6\cdot3098075 .
$$
\end{Example}

\begin{Example}
(E2b) $\rho=1-x-2x^2+2x^3-4x^5$ ($\tau=-x^2-x^5$; $t_2+t_5=\mu^2+\mu^3$). The determinants $H_1,\dots,H_8$ are
$$
0,\ -1,\ 2^2,\ 2^2\cdot31,\ 2^4\cdot13,\ 2^4\cdot15,\ -2^6\cdot895,\ 2^6\cdot133231 .
$$
\end{Example}

\begin{Example}[the condition is needed]
For $\rho_0=1+x+2x^2$ itself ($\tau=0$, $\sum\bar\tau_it_i=0\ne\mu^3$) the law fails first at $n=7$: $H_7=-2^7\cdot63$. For $\rho_0=1-x+2x^2+2x^3$ it fails first
at $n=5$: $H_5=-2^5\cdot9$. For $\rho=1+5x+2x^2+4x^4$ ($t_1+t_4=\mu+\mu^3$) it fails at $n=3$: $H_3=-2^4\cdot5$.
\end{Example}

\section{Method E3: the law of period 8}\label{E:sec:E3}

Here $\bar\rho=1+x+x^2$, as for Stern's class, but $\rho$ is in another class modulo~$4$; the H-fraction of the reduced series has period~$7$
and one gap, of length~$1$, in each period. The base polynomial $\rho_0$ satisfies the law, and this is proved by an exact computation
(Step~5), recorded in the program \texttt{certE3.sage}: it checks identities in $\Z[x]$, in a localization of $\Z[x]$, and in $\F_2(x)$.

Let $\mu$ be an indeterminate, and let $\pi_k\in\F_2[\mu,\mu^{-1}]$ ($k\in\Z$) be the power sums of the roots of $X^8+\mu(1+X+X^3+X^4)$: $\pi_0=0$,
$(\pi_1,\dots,\pi_8)=(0,0,0,0,\mu,0,\mu,0)$, and $\pi_k=\mu(\pi_{k-8}+\pi_{k-7}+\pi_{k-5}+\pi_{k-4})$ for $k\in\Z$. For a set $S$ of integers put
$\pi[S]=\sum_{k\in S}(\pi_{k-7}+\pi_{k-5})$, and let
\begin{equation}\label{E:E3:eq:r}
\begin{gathered}
r'_1=\mu\,\pi[\{0\}],\qquad r'_2=\mu\,\pi[\{1\}],\\
r'_{2m+3}=\mu\,\pi[\{m,m+1,m+2,2m+1,2m+3\}],\qquad r'_{2m+4}=\mu\,\pi[\{2m+3\}]\qquad(m\ge0),
\end{gathered}
\end{equation}
where an exponent that occurs twice in~$S$ counts twice (so it cancels). The first values are
$r'_1=0$, $r'_2=r'_3=\mu$, $r'_4=0$, $r'_5=r'_6=r'_7=\mu$, $r'_8=r'_9=r'_{10}=0$, $r'_{11}=\mu$, $r'_{12}=0$.

\renewcommand{\theMTheorem}{E3}%
\begin{MTheorem}\label{E:E3:th}
Let $\rho\in\Z[x]$, $\rho(0)=1$, $f=xG$, $H_n=H_n(f)$, and suppose that
$$
\rho=\rho_0+4\tau,\qquad \rho_0=1-x+x^2+2x^3+2x^5,\qquad \tau=\sum_{i\ge1}\tau_ix^i\in\Z[x].
$$
\begin{enumerate}
\item[(i)] For every $n\ge2$: $\vv(H_n)=n-2$ if $n\not\equiv1\pmod8$, and $\vv(H_n)\ge n-1$ if $n\equiv1\pmod8$.
\item[(ii)] The law
\begin{equation}\label{E:E3:eq:law}
\vv(H_n)=n-2+[\,n\equiv1\pmod8\,]\qquad\text{for every }n\ge2
\end{equation}
holds if and only if
\begin{equation}\label{E:E3:eq:cond}
\sum_{i\ge1}\bar\tau_i\,r'_i=0\qquad\text{in }\F_2[\mu,\mu^{-1}].
\end{equation}
\end{enumerate}
Under this condition $H_n\ne0$ for every $n\ge2$. In particular the law holds for $\rho_0$ itself.
\end{MTheorem}

\begin{Corollary}\label{E:E3:cor}
Let $\rho=1+c_1x+\cdots+c_8x^8\in\Z[x]$ with $\rho\equiv1-x+x^2+2x^3+2x^5\pmod4$. The law~\eqref{E:E3:eq:law} holds if and only if
$$
c_2+c_3+c_5+c_6+c_7\equiv5\pmod8 .
$$
\end{Corollary}

\begin{proof}
For $\deg\tau\le8$, \eqref{E:E3:eq:cond} reads $\bar\tau_2+\bar\tau_3+\bar\tau_5+\bar\tau_6+\bar\tau_7=0$, and
$c_2+c_3+c_5+c_6+c_7=5+4(\tau_2+\tau_3+\tau_5+\tau_6+\tau_7)$.
\end{proof}

\begin{Remark}
In the search, this congruence gives exactly the $216$ sequences found with the law~\eqref{E:E3:eq:law}.
\end{Remark}

\subsection{Proof of Theorem E3}\label{E:E3:sec:proof}

\subsubsection*{Step 1. Grafting and the polynomial $N$}
As in Steps~1 and~2 of the proof of Theorem~E1, $1/G=U+2x^3\Psi$ with $\Psi\in\Z[[x]]$, $H_n=(-1)^{n-1}2^{n-2}H_{n-2}(\Psi)$ for $n\ge2$, and
$\rho\Psi=N+x^3\Psi(x^2)$ with $N\in\Z[x]$. For $\rho_0$ we have $U_0=1+x+x^2$ and $U_0(x^2)-\rho_0U_0=2x^3N_0$ with
$N_0=-1-x-2x^2-x^3-x^4$. Since $c_1=-1+4\tau_1$ and $c_2=1+4\tau_2$, we get $U=U_0+4u$ with $\bar u=\bar\tau_1x+(\bar\tau_1+\bar\tau_2)x^2$ and, since
$\bar\rho_0=\bar U_0=1+x+x^2$, the computation of Step~2 of the proof of Theorem~E1 gives $N=N_0+2\nu$ with the same~$\bar\nu$:
\begin{equation}\label{E:E3:eq:nu}
\bar N=1+x+x^3+x^4,\qquad \bar\nu=\bar\tau_1+\bar\tau_2x+(1+x+x^2)\sum_{i\ge3}\bar\tau_ix^{i-3}.
\end{equation}

\subsubsection*{Step 2. Reduction modulo $2$; part (i)}
The series $\bar\Psi$ is the unique solution in $\F_2[[x]]$ of $x^3\bar\Psi^2+(1+x+x^2)\bar\Psi+\bar N=0$. One period of the continued fraction
$$
\bar\Psi=\cfrac{1}{1+\cfrac{x^2}{1+x+\cfrac{x^2}{1+x+\cfrac{x^2}{1+x+\cfrac{x^2}{1+x+\cfrac{x^2}{1+\cfrac{x^3}{1+x+x^2+x^3\bar\Psi}}}}}}}
$$
is a M\"obius map whose fixed points are the roots of this quadratic equation (\texttt{certE3.sage}, check~(2)). So this is the H-fraction of $\bar\Psi$: it is
purely periodic with $(k_j)=(0,0,0,0,0,0,1)^*$ and $(U_{j+1})=(1,1+x,1+x,1+x,1+x,1,1+x+x^2)^*$, all $v_j=1$. Hence $s_{7i+r}=8i+r$ for $0\le r\le6$,
$k_j\ge1$ only for $j=7i+6$, and $H_m(\Psi)$ is odd if and only if $m\not\equiv7\pmod8$. With $m=n-2$ this proves~(i).

The period matrix (product of the $\begin{pmatrix}U_j&x^{e_{j-1}}\\1&0\end{pmatrix}$ over one period) has trace $T=(1+x)^2(1+x+x^2)$ and determinant $x^{16}$, and
$C_i=Q_{7i+6}$ satisfies $C_0=(1+x)^2$, $C_1=TC_0$ (check~(3)). By the Cayley--Hamilton theorem, as in~\cite[Proposition~3.5]{HanStern},
\begin{equation}\label{E:E3:eq:C}
\sum_{i\ge0}C_it^i=\frac{(1+x)^2}{1+Tt+x^{16}t^2}\qquad\text{in }\F_2[x][[t]].
\end{equation}

\subsubsection*{Step 3. Reduction modulo $4$}
Let $\Gamma\in\Z[[x]]$ be the lift with $v_0=1$, $v_j=-1$ ($j\ge1$) and $U_j\in\Z[x]$ with coefficients $0,1$, purely periodic. It satisfies an exact
equation $a\Gamma^2+b\Gamma+c=0$ with $a=x^3p$, $p,b,c\in\Z[x]$, $p(0)=b(0)=1$ (check~(4); the polynomials are listed there). Write $\Psi=\Gamma+2\Delta$ and
$Z=\bar\Delta^e$. By~\cite[Theorem~2.4(i)]{HanStern} with $j=7i+6$, $s_j=8i+6$, $k_j=t=1$: $H_{8i+7}(\Psi)\equiv2D_i\pmod4$ with $D_i=[x^{8i+6}](C_iZ)$.
So the law holds if and only if $\mathcal A(y):=\sum_iD_iy^i=1/(1+y)$.

\subsubsection*{Step 4. The series $\bar\Delta$}
As in Step~5 of the proof of Theorem~E2: with $\beta=(\Gamma^2-\Gamma(x^2))/2$, \cite[Lemma~3.7]{HanStern} applied to $q(z)=a(x^2)z^2+b(x^2)z+c(x^2)$
gives $\bar\beta$ as an element of $\F_2(x)+\F_2(x)\bar\Gamma$ (check~(5)), and inserting $\Psi=\Gamma+2\Delta$ in $\rho\Psi=N+x^3\Psi(x^2)$, with
$x^3\Gamma^2=-(b\Gamma+c)/p$, gives
$$
(1+x+x^2)\bar\Delta+x^3\bar\Delta^2=\bar R_0+\bar\nu,
$$
where $\bar R_0$ depends only on $\rho_0$. The computation (check~(6)) gives that the coefficient of $\bar\Gamma$ in $\bar R_0$ vanishes, and
$$
\bar R_0=\frac{(1+x+x^3)(1+x+x^4)(1+x+x^3+x^4+x^5)(1+x+x^4+x^6+x^7)}{(1+x+x^2)^2}.
$$

\subsubsection*{Step 5. The even part and the base polynomial}
Let $\ell(S)=x\bigl((1+x)a_S+xb_S+xa_S^2\bigr)/(1+x+x^2)$ for $S=a_S^2+xb_S^2$. Step~6 of the proof of Theorem~E1 (where $\bar\rho_0=1+x+x^2$ as here) shows that
$w=xZ$ satisfies $w^2+w=\ell(\bar R_0)+\ell(\bar\nu)$. Check~(8) gives
$$
\ell(\bar R_0)=c_0:=\frac{x(1+x+x^3)(1+x^3+x^4)(1+x^3+x^6)}{(1+x+x^2)^3}.
$$

\subsubsection*{Step 6. Residues}
Substituting $t=y/x^8$ in~\eqref{E:E3:eq:C}, $\mathcal A(y)=[x^{-1}]\bigl((1+x)^2xZ/V\bigr)$ with $V=(1+y)^2x^8+yT(x)$. This $V$ satisfies the hypotheses
of~\cite[Lemma~3.9]{HanStern} with $d=8$, $\eta=(1+y)^2$, $W=T$, and $V'=yT'=y(1+x)^2$. At the roots $x_i$ we have $\val(x_i)>0$, so $V'(x_i)\ne0$: the
roots are distinct, and the factor $(1+x)^2$ cancels:
$$
\mathcal A(y)=\sum_{i=1}^8\frac{(1+x_i)^2x_iZ(x_i)}{y(1+x_i)^2}=\frac\Theta y,\qquad \Theta=\sum_iw(x_i)\in y\F_2[[y]] .
$$
As in Step~7 of the proof of Theorem~E2, $\Theta^2+\Theta=\gamma:=\sum_i\bigl(c_0+\ell(\bar\nu)\bigr)(x_i)$, and the law holds if and only if $\gamma=\mu$, where
$\mu=y/(1+y)^2$.

\subsubsection*{Step 7. Computation of $\gamma$}
Dividing $V(x_i)=0$ by $(1+y)^2$: $x_i^8=\mu T(x_i)=\mu(1+x_i+x_i^3+x_i^4)$, so $\sum_ix_i^k=\pi_k$ (Newton's identities give $\pi_1,\dots,\pi_8$, the relation
gives the recurrence), and $1+x_i+x_i^2=x_i^8/(\mu(1+x_i)^2)$. Check~(9) gives $\sum_ic_0(x_i)=\mu$. Next, $\ell(S)(x_i)=\mu(1+x_i^2)x_i^{-7}\bigl((1+x)a_S+xb_S+xa_S^2\bigr)(x_i)$,
and for $\tau=x^k$ the polynomial $(1+x)a+xb+xa^2$ was computed in Step~8 of the proof of Theorem~E1 (same $\bar\nu$): it is $1$, $x$,
$x^m+x^{m+1}+x^{m+2}+x^{2m+1}+x^{2m+3}$, $x^{2m+3}$ for $k=1$, $2$, $2m+3$, $2m+4$. Hence $\sum_i\ell(\bar\nu)(x_i)=\sum_k\bar\tau_kr'_k$, and $\gamma=\mu$ if and
only if~\eqref{E:E3:eq:cond} holds. This proves~(ii). \qed

\subsection{Examples}\label{E:E3:sec:ex}

\begin{Example}
$\rho=\rho_0=1-x+x^2+2x^3+2x^5$. The determinants $H_1,\dots,H_9$ are
$0,\ -1,\ -2,\ 2^2,\ 2^3\cdot11,\ -2^4\cdot15,\ -2^5\cdot215,\ -2^6\cdot851,\ 2^8\cdot5437$.
\end{Example}

\begin{Example}
$\rho=1-x+x^2-2x^3-2x^5$ ($\tau=-x^3-x^5$; $r'_3+r'_5=0$). The determinants $H_1,\dots,H_9$ are $0,\ -1,\ 2,\ 2^2,\ 2^3,\ -2^4\cdot3,\ -2^5,\ 2^6\cdot5,\ 2^8\cdot127$.
\end{Example}

\begin{Example}[the condition is needed]
For $\rho=1-x+5x^2+2x^3+2x^5$ ($\tau=x^2$, $r'_2=\mu$) the law fails first at $n=9$: $H_9=-2^9\cdot7947694827$.
\end{Example}

\section{Method E4: \texorpdfstring{$H_n$}{H\_n} prime to \texorpdfstring{$p$}{p} when \texorpdfstring{$\rho\equiv1+cx+x^2$}{rho = 1+cx+x\^2}, \texorpdfstring{$c^2\equiv3$}{c\^2 = 3}}\label{E:sec:E4}

This method is of another kind. It does not use the lifting method: the H-fraction of $f$ is computed exactly over the field
$K=\mathbb Q(\sqrt3)$, for $\rho=1+\sqrt3\,x+x^2$, and the result is reduced modulo the primes~$p$ for which $3$ is a square. The H-fraction is not
periodic. It is produced from itself by a finite transducer, because $G(x)=\rho(x)G(x^2)$, and the finiteness of this transducer is checked by
an exact computation, recorded in the program \texttt{certE4.sage}. In this section $s=\sqrt3$, and $\rho_s=1+sx+x^2$, $G_s$,
$F_s=xG_s$ are the series over $\Z[s]$.

We use the H-fractions of~\cite{p94}. Every power series $F$ with $F\ne0$ has a unique expansion
$F=v_0x^{k_0}/(U_1-v_1x^{k_0+k_1+2}/(U_2-v_2x^{k_1+k_2+2}/(U_3-\cdots)))$ with $v_j\ne0$ in the field of coefficients, $k_j\ge0$, $U_j$ a polynomial
of degree $\le k_{j-1}+1$ with $U_j(0)=1$, and, with $s_j=k_0+\dots+k_{j-1}+j$, \cite[Theorem~2.1]{p94}:
$H_n(F)=0$ if $n$ is not one of the $s_j$, and $H_{s_j}(F)=(-1)^{\epsilon_j}\prod_{i<j}v_i^{s_j-s_i}$ with $\epsilon_j=\sum_{i<j}k_i(k_i+1)/2$.

\renewcommand{\theMTheorem}{E4}%
\begin{MTheorem}\label{E:E4:th}
Let $p\ge5$ be a prime and $c\in\Z$ with $c^2\equiv3\pmod p$ (so $p\equiv\pm1\pmod{12}$). If $\rho\in\Z[x]$ and $\rho\equiv1+cx+x^2\pmod p$,
then $p$ divides no $H_n$, $n\ge2$. In particular $H_n\ne0$ for every $n\ge2$.
\end{MTheorem}

It follows from the next theorem, about the single series $F_s$.

\renewcommand{\theMTheorem}{E4$'$}
\begin{MTheorem}\label{E:E4:thK}
The H-fraction of $F_s=xG_s$ over $K$ has $k_0=1$ and $k_j=0$ for every $j\ge1$, with $v_0=1$, $U_1=1-sx+(2-s)x^2$, $v_1=s-3$, and, for $j\ge2$,
$$
v_j=-\tfrac12\ \ (j\equiv0\bmod4),\quad v_j\in\{s-1,\,-s-1\}\ \ (j\text{ odd}),\quad v_j\in\{-1,\,s-2,\,-s-2\}\ \ (j\equiv2\bmod4).
$$
Consequently $H_n(F_s)\ne0$ for every $n\ge2$, and
\begin{equation}\label{E:E4:eq:H}
H_n(F_s)=\pm\,\sqrt3^{\,n-2}\,(\sqrt3-1)^{\,n-2+[\,n\equiv1\ (4)\,]}\,(2+\sqrt3)^{C_n}\qquad\text{with }C_n\in\Z,
\end{equation}
so that the norm of $H_n(F_s)$ is $\pm3^{n-2}\,2^{\,n-2+[n\equiv1\ (4)]}$.
\end{MTheorem}

\begin{Remark}
Since $\rho_s\equiv1+x+x^2$ modulo the prime $\pi=\sqrt3-1$ above~$2$, the exponent of $\pi$ in~\eqref{E:E4:eq:H} is the $2$-adic law of
Stern's sequence~\cite[Theorem~1.1]{HanStern}. In the search, Theorem~E4 proves the $14$ sequences with a law ``$H_n$ prime to~$p$'': $p=11$, $c=5,6$ ($10$
sequences, for instance $1+5x+x^2$ and $1-6x-10x^2$), $p=13$, $c=4,9$ ($2$), $p=23$, $c=7,16$ ($2$). The primes $11,13,23$ are the primes
$p\le31$ (the limit of the search for these laws) with $p\equiv\pm1\pmod{12}$.
\end{Remark}

\subsection{The transducer}\label{E:E4:sec:tr}

For a matrix $M=\begin{pmatrix}a&b\\c&d\end{pmatrix}$ with entries in $K[x]$ and $\det M\ne0$, and a series $T$, write $M(T)=(aT+b)/(cT+d)$.
Two matrices which differ by a factor in $K(x)^*$ define the same map; the program normalizes them.

\begin{Lemma}\label{E:E4:lem:moves}
Let $A,B\in K[[x]]$ with $A(0)=B(0)=1$ and $A=M(B(x^2))$.
\begin{enumerate}
\item[(a)] (Input.) If $B=1/(U-vx^2B_1)$ with $U\in K[x]$, $v\in K$ and $B_1\in K[[x]]$, then $A=M'(B_1(x^2))$ with
$M'=M\begin{pmatrix}0&1\\-vx^4&U(x^2)\end{pmatrix}$.
\item[(b)] (Output.) Suppose that there are $u,w\in K$ such that $M(T)\equiv1+ux+wx^2\pmod{x^3}$ for every $T\in1+x^2K[[x^2]]$, and that
$v:=w-u^2\ne0$. Put $U=1-ux$. Then $A_1:=(U-1/A)/(vx^2)$ is a power series with $A_1(0)=1$, $A=1/(U-vx^2A_1)$, and $A_1=M'(B(x^2))$ with
$M'=\begin{pmatrix}U&-1\\vx^2&0\end{pmatrix}M$.
\end{enumerate}
\end{Lemma}

\begin{proof}
(a) Substitute $B(x^2)=1/(U(x^2)-vx^4B_1(x^2))$ in $M$. (b) Since $B(x^2)\in1+x^2K[[x^2]]$, $A\equiv1+ux+wx^2\pmod{x^3}$, so
$1/A\equiv1-ux+(u^2-w)x^2$ and $U-1/A=vx^2+O(x^3)$. The last formula is $A_1=(UA-1)/(vx^2A)$ written with $A=M(B(x^2))$.
\end{proof}

\noindent
The hypothesis of (b) is decided exactly: put $T=1+t_1x^2+t_2x^4+t_3x^6$ with indeterminates $t_i$. If $cT+d$ has valuation $e\le5$ with a
leading coefficient in $K^*$, and $aT+b$ has valuation $\ge e$, then the coefficients of $x^0,x^1,x^2$ of $M(T)$ depend only on the coefficients of
$T$ up to $x^{e+2}\le x^7$, and (b) applies if and only if they lie in $K$ (with constant term~$1$). Otherwise the program uses~(a).

\subsection{Proof of Theorem E4\texorpdfstring{$'$}{'}}

\subsubsection*{Step 1. The start}
Directly, $\rho_sU_1-U_1(x^2)=(s-3)x^3=v_1x^3$. Let $T_2\in K[[x]]$ be the unique solution of $\rho_s(x)T_2(x)=1+x^3T_2(x^2)$; then $T_2(0)=1$.
The series $L=1/(U_1-v_1x^3T_2)$ satisfies $L(0)=1$ and
$$
\rho_s(x)L(x^2)=\frac{\rho_s}{U_1(x^2)-v_1x^3\bigl(\rho_sT_2-1\bigr)}=\frac{\rho_s}{\rho_sU_1-v_1x^3\rho_sT_2}=L(x),
$$
so $L=G_s$, and $F_s=x/(U_1-v_1x^3T_2)$. Moreover $T_2=M_0(T_2(x^2))$ with $M_0=\begin{pmatrix}x^3&1\\0&\rho_s\end{pmatrix}$.

\subsubsection*{Step 2. The process}
Start with $M=M_0$, $o=i=2$. At each step, if Lemma~\ref{E:E4:lem:moves}(b) applies to $M$, \emph{emit}: this defines $U_o$, $v_o\ne0$ and
$T_{o+1}$ with $T_o=1/(U_o-v_ox^2T_{o+1})$, and $M\leftarrow M'$, $o\leftarrow o+1$. Otherwise \emph{consume}: if $i<o$, the relation
$T_i=1/(U_i-v_ix^2T_{i+1})$ is already known, and Lemma~\ref{E:E4:lem:moves}(a) gives $M\leftarrow M'$, $i\leftarrow i+1$. In both cases the
invariant $T_o=M(T_i(x^2))$ holds. The process can only stop if it must consume with $i=o$.

\subsubsection*{Step 3. The finite computation}
The program \texttt{certE4.sage} fixes a finite alphabet $\mathcal S$ of pairs $(U,v)$ ($31$ pairs), a finite set $\mathcal F$ of words of length
$3$ over $\mathcal S$ ($66$ words) and the first two letters $(U_2,v_2),(U_3,v_3)$; it chooses them by running the process, but the proof
does not depend on how they were chosen. It then computes the set of \emph{product states}
$$
(M,\ \text{last two consumed letters},\ \text{last two emitted letters},\ \min(o-i,6),\ o\bmod4)
$$
reachable from the start, where a consumption
may use any letter of $\mathcal S$ that makes, with the two previous consumed letters, a word of $\mathcal F$ (or the given first letters). It
checks: (i) this set is finite ($172$ product states, $53$ matrices); (ii) every emission gives a letter of $\mathcal S$ with $v\ne0$, which
makes with the two previous emitted letters a word of $\mathcal F$ (or the given first letters), and whose $v$ satisfies the condition of
Theorem~E4$'$ for $o\bmod4$; (iii) at every consumption $o-i\ge1$ (the stored value is a lower bound of the true one).

\subsubsection*{Step 4. Conclusion}
By induction on the number of steps of the process of Step~2, its state together with the last letters and $o\bmod4$ is one of the computed
product states: the consumed letters are letters emitted before (by~(iii)), so they are in $\mathcal S$ and their windows of length~$3$ are in
$\mathcal F$, by~(ii) applied to earlier emissions. Hence the process never stops, and it emits infinitely often (a consumption decreases
$o-i$, which stays $\ge1$). So $F_s=x/(U_1-v_1x^3/(U_2-v_2x^2/(U_3-\cdots)))$ with every $v_j\ne0$ and $\deg U_j\le1$ for $j\ge2$: by
uniqueness, this is the H-fraction of $F_s$, with $k_0=1$, $k_j=0$ ($j\ge1$), and the $v_j$ are as stated, by~(ii).

Now $s_j=j+1$ for $j\ge1$, so every $n\ge2$ is an $s_j$ and $H_n(F_s)\ne0$. Write $\pi=s-1$ and $\varepsilon=2+s$ (a unit). Then
$v_1=-s\pi$, $-\tfrac12=-\pi^{-2}\varepsilon^{-1}$, $s-1=\pi$, $-s-1=-\pi\varepsilon$, and $-1$, $s-2=-\varepsilon^{-1}$, $-s-2=-\varepsilon$ are units. The
exponent of $\pi$ in $H_n=\pm\prod_{i\le n-2}v_i^{\,n-s_i}$ is $e(n)=\sum_{i\le n-2}\alpha_i(n-s_i)$, where $\alpha_i$ is the exponent of $\pi$ in
$v_i$: $\alpha_0=0$, $\alpha_1=1$, and for $i\ge2$, $\alpha_i=-2,1,0,1$ for $i\equiv0,1,2,3\pmod4$. Hence
$e(n)-e(n-1)=\alpha_0+\dots+\alpha_{n-2}$, which is $1,1,2,0$ for $n\equiv3,0,1,2\pmod4$ ($n\ge3$), and $e(n)=n-2+[n\equiv1\ (4)]$. The
exponent of $s$ is that of $v_1$, namely $n-s_1=n-2$. This gives~\eqref{E:E4:eq:H}; the norms of $s$, $\pi$, $\varepsilon$ are $-3$, $-2$, $1$.
\qed

\subsection{Proof of Theorem E4}
The ring $\Z[s,\frac12]$ has a homomorphism $\varphi$ onto $\F_p$ with $\varphi(s)=c$. The coefficients of $G$ are polynomials with integer
coefficients in those of $\rho$, so $\varphi$ maps $G_s$ to $G$ modulo~$p$, and $H_n(f)\equiv\varphi(H_n(F_s))\pmod p$. By
Theorem~E4$'$, $H_n(F_s)=\pm\prod_{i\le n-2}v_i^{\,n-s_i}$ with $v_i\in\{1,\,s-3,\,-\frac12,\,\pm s-1,\,-1,\,\pm s-2\}$, and $\varphi(v_i)\ne0$:
$c\equiv3$ would give $p\mid6$, $c\equiv\pm1$ would give $p\mid2$, and $c\equiv\pm2$ would give $p\mid1$. \qed

\subsection{Examples}\label{E:E4:sec:ex}

\begin{Example}
Over $K$: $H_2,\dots,H_9$ of $F_s$ are $-1$, $3-s$, $12-6s$, $36-24s$, $36s-72$, $180s-324$, $432-216s$, $1296-864s$, that is
$\pm s^{n-2}\pi^{e(n)}\varepsilon^{C_n}$ with $(C_2,\dots,C_9)=(0,0,0,1,1,1,2,3)$.
\end{Example}

\begin{Example}
$\rho=1+5x+x^2$, $p=11$: $H_2,\dots,H_7$ are $-1$, $-2\cdot3^2\cdot5$, $2^2\cdot3^4\cdot5^2$, $2^4\cdot3^7\cdot5^3$, $-2^4\cdot3^8\cdot5^4\cdot7$,
$2^5\cdot3^{10}\cdot5^5\cdot29$. $\rho=1+4x+x^2$, $p=13$: $-1$, $-2^3\cdot5$, $2^6\cdot5^2$, $2^9\cdot5^4$, $-2^{13}\cdot3\cdot5^4$, $2^{15}\cdot5^5\cdot19$.
\end{Example}

\section{Method E5: the law of slope 2, \texorpdfstring{$\vv(H_n)=2(n-2)+[n\text{ odd}]$}{v(H\_n)=2(n-2)+[n odd]}}\label{E:sec:E5}

Here $\rho$ is in one of the classes
$$
\text{class A: }\rho\equiv1+x\pmod4,\qquad\text{class B: }\rho\equiv1-x+2x^3\pmod4 .
$$
In both classes $1/G$ is a polynomial modulo~$4$, so one grafting divides $H_n$ by $4^{n-2}$, and the remaining series has, in four classes
modulo~$8$, the same reduction modulo~$2$ as the series $\Psi$ of Theorem~E2. The proof is then that of Theorem~E2 with $4$ in place of $2$. We use
$P_k$ and $t_i$ of~\eqref{E:E2:eq:P} and~\eqref{E:E2:eq:t}.

\begin{center}
\begin{tabular}{llll}
subclass & $\rho_1$ ($\rho\equiv\rho_1\bmod8$) & $\varepsilon$ & sequences of the search\\ \hline
A1 & $1+x+4x^2$ & $\mu^3$ & $20$\\
A2 & $1+5x+4x^2+4x^3$ & $\mu+\mu^3$ & $8$\\
B1 & $1-x+2x^3+4x^4$ & $\mu$ & $12$\\
B2 & $1+3x+6x^3+4x^4$ & $0$ & $9$
\end{tabular}
\end{center}

\renewcommand{\theMTheorem}{E5}
\begin{MTheorem}\label{E:E5:th}
Let $\rho$ be in class A or B, $f=xG$, $H_n=H_n(f)$.
\begin{enumerate}
\item[(i)] $\Phi=(U-1/G)/(4x^3)$, where $U$ is the polynomial of degree $\le2$ with $1/G\equiv U\pmod{x^3}$, lies in $\Z[[x]]$, and for every $n\ge2$:
$\vv(H_n)\ge2(n-2)$, with equality if and only if $n-2$ is one of the indices $s_j$ of the H-fraction of $\bar\Phi$.
If $\rho$ is in one of the subclasses A1, A2, B1, B2 of the table, equality holds if and only if $n$ is even. These four subclasses are exactly the
classes modulo~$8$, inside the classes A and B, in which $\bar\Phi$ satisfies $x^3\bar\Phi^2+(1+x)\bar\Phi+x=0$.
\item[(ii)] Let $\rho=\rho_1+8\sigma$ with $\rho_1$ and $\varepsilon$ as in one line of the table and $\sigma=\sum_{i\ge1}\sigma_ix^i\in\Z[x]$. The law
\begin{equation}\label{E:E5:eq:law}
\vv(H_n)=2(n-2)+[\,n\text{ odd}\,]\qquad\text{for every }n\ge2
\end{equation}
holds if and only if
\begin{equation}\label{E:E5:eq:cond}
\sum_{i\ge1}\bar\sigma_i\,t_i=\varepsilon\qquad\text{in }\F_2[\mu].
\end{equation}
\end{enumerate}
Under this condition $H_n\ne0$ for every $n\ge2$.
\end{MTheorem}

\begin{Corollary}\label{E:E5:cor}
Let $\rho=1+c_1x+\cdots+c_7x^7\in\Z[x]$.
\begin{enumerate}
\item[(a)] If $\rho\equiv1+x+4x^2$ or $\rho\equiv1+5x+4x^2+4x^3\pmod8$, the law~\eqref{E:E5:eq:law} holds if and only if
$c_1+c_3\equiv1$, $c_4\equiv8$ and $c_5\equiv c_6\equiv c_7\pmod{16}$.
\item[(b)] If $\rho\equiv1-x+2x^3+4x^4$ or $\rho\equiv1+3x+6x^3+4x^4\pmod8$, the law~\eqref{E:E5:eq:law} holds if and only if
$c_1+c_3\equiv9$, $c_4\equiv4$ and $c_5\equiv c_6\equiv c_7\pmod{16}$.
\end{enumerate}
\end{Corollary}

\begin{proof}
For $\deg\sigma\le7$, as in the proof of Corollary~\ref{E:E2:cor}, \eqref{E:E5:eq:cond} reads: $\bar\sigma_5=\bar\sigma_6=\bar\sigma_7$, and $(\bar\sigma_1+\bar\sigma_3,\bar\sigma_4)=(0,1)$
(A1), $(1,1)$ (A2), $(1,0)$ (B1), $(0,0)$ (B2). With $c_i=\rho_{1,i}+8\sigma_i$: $c_1+c_3=1+8(\sigma_1+\sigma_3)$ in A1 and B1, $c_1+c_3=9+8(\sigma_1+\sigma_3)$ in A2 and B2;
$c_4=8\sigma_4$ (A), $c_4=4+8\sigma_4$ (B), and $c_i=8\sigma_i$ for $i\ge5$.
\end{proof}

\begin{Remark}
In the search, the condition~\eqref{E:E5:eq:cond} gives exactly the $49$ sequences found with the law~\eqref{E:E5:eq:law}. In the other classes modulo~$8$ of A and B, part~(i)
still describes the $n$ with $\vv(H_n)=2(n-2)$; the search found no sequence with the law~\eqref{E:E5:eq:law} there, and they are not treated here.
\end{Remark}

\subsection{Proof of Theorem E5}\label{E:E5:sec:proof}

\subsubsection*{Step 1. Grafting and the Mahler equation}
In class A, $G\equiv\prod_k(1+x^{2^k})=1/(1-x)$ and $1/G\equiv1-x\pmod4$. In class B, $\rho\equiv(1+x)(1+2x+2x^2)\pmod4$, so
$$
G\equiv\frac1{1-x}\prod_{k\ge0}\bigl(1+2(x+x^2)(x^{2^k})\bigr)\equiv\frac{1+2\sum_k(x^{2^k}+x^{2^{k+1}})}{1-x}\equiv\frac{1+2x}{1-x}\pmod4,
$$
and $1/G\equiv(1-x)(1+2x)\equiv1+x-2x^2\pmod4$. So $U-1/G\in4x^3\Z[[x]]$ and $\Phi\in\Z[[x]]$. Since $f=x/(U-x^3\cdot4\Phi)$,
\cite[Lemma~2.1]{HanStern} with $k=1$, $v_0=1$ gives
\begin{equation}\label{E:E5:eq:graft}
H_n=-H_{n-2}(4\Phi)=-4^{n-2}H_{n-2}(\Phi)\qquad(n\ge2).
\end{equation}
From $1/G(x^2)=\rho/G$ and $1/G=U-4x^3\Phi$:
\begin{equation}\label{E:E5:eq:mahler}
\rho\Phi-x^3\Phi(x^2)=N,\qquad N=\frac{\rho U-U(x^2)}{4x^3}\in\Z[x].
\end{equation}

\subsubsection*{Step 2. The polynomial $N$ modulo $2$; part (i)}
Let $\rho^*=1+x$ (class A) or $\rho^*=1-x+2x^3$ (class B), and write $\rho=\rho^*+4\tau$, $\tau=\sum_{i\ge1}\tau_ix^i$. Let $G^*$, $U^*$, $N^*$ be the objects of
$\rho^*$. In class A, $1/G^*=1-x$, $U^*=1-x$ and $N^*=0$. In class B, $1/G^*\equiv1+x+2x^2\pmod{x^3}$, so $U^*=1+x+2x^2$, and
$\rho^*U^*-U^*(x^2)=(1+x^2+2x^4+4x^5)-(1+x^2+2x^4)=4x^5$, so $N^*=x^2$.

With $a_k=\tau(x^{2^k})/\rho^*(x^{2^k})\in\Z[[x]]$, $G=G^*\prod_k(1+4a_k)$, and $\prod_k(1+4a_k)^{-1}\equiv1-4\sum_ka_k\pmod{16}$.
So $U=U^*-4u$, where $\bar u$ is the truncation at degree~$2$ of
$$
\overline{(1/G^*)}\sum_k\bar a_k=(1+x)\sum_{k\ge0}\frac{\bar\tau(x^{2^k})}{1+x^{2^k}},\qquad\text{that is,}\quad \bar u=\bar\tau_1x+(\bar\tau_1+\bar\tau_2)x^2.
$$
Then $\rho U-U(x^2)\equiv\rho^*U^*-U^*(x^2)+4\bigl(\tau U^*-\rho^*u+u(x^2)\bigr)$ modulo~$16$, and since $\bar\rho^*=\bar U^*=1+x$, exactly as in~\eqref{E:E2:eq:nu}:
\begin{equation}\label{E:E5:eq:nu}
\bar N=\bar N^*+\nu(\bar\tau),\qquad \nu(\bar\tau)=\bar\tau_1+(\bar\tau_1+\bar\tau_2)x+(1+x)\sum_{i\ge3}\bar\tau_ix^{i-3}.
\end{equation}
Reducing~\eqref{E:E5:eq:mahler} modulo~$2$: $x^3\bar\Phi^2+(1+x)\bar\Phi+\bar N=0$, which has exactly one solution in $\F_2[[x]]$. By~\cite[Theorem~2.1]{p94}
over $\F_2$, $H_m(\Phi)$ is odd if and only if $m$ is one of the $s_j$ of $\bar\Phi$, and~\eqref{E:E5:eq:graft} gives the first assertion of~(i).

Now $\bar N=x$ if and only if $\nu(\bar\tau)=x$ (class A), $\nu(\bar\tau)=x+x^2$ (class B). Write $S=\sum_{i\ge3}\bar\tau_ix^{i-3}$. In class A,
$(1+x)S=x+\bar\tau_1+(\bar\tau_1+\bar\tau_2)x$ forces $\bar\tau_2=1$ and then $\bar\tau=x^2$ ($S=0$) or $\bar\tau=x+x^2+x^3$ ($S=1$).
In class B, $(1+x)S=x+x^2+\bar\tau_1+(\bar\tau_1+\bar\tau_2)x$ forces $\bar\tau_2=0$ and then $\bar\tau=x^4$ ($S=x$) or $\bar\tau=x+x^3+x^4$ ($S=1+x$). These are the
subclasses A1, A2, B1, B2. In them $\bar\Phi$ is the series $\bar\Psi$ of Step~3 of the proof of Theorem~E2: its H-fraction is $(1,1,1+x)^*$, $s_j=2j$. This
proves~(i), and the convergent denominators satisfy~\eqref{E:E2:eq:Q}.

\subsubsection*{Step 3. The polynomial $N$ modulo $4$}
Now let $\rho=\rho_1+8\sigma$ as in~(ii), and let $G_1$, $U_1$, $N_1$ be the objects of $\rho_1$. Directly,
$$
N_1=-2-3x\ \text{(A1)},\quad 16+7x+16x^2\ \text{(A2)},\quad x+2x^2+2x^3\ \text{(B1)},\quad 6-5x+6x^2+6x^3\ \text{(B2)}.
$$
As in Step~2, with $8$ in place of $4$: $1/G\equiv(1/G_1)\bigl(1-8\sum_k\sigma(x^{2^k})/\rho_1(x^{2^k})\bigr)\pmod{16}$, $U=U_1-8u'$ with
$\bar u'=\bar\sigma_1x+(\bar\sigma_1+\bar\sigma_2)x^2$, and $\rho U-U(x^2)\equiv\rho_1U_1-U_1(x^2)+8(\sigma U_1-\rho_1u'+u'(x^2))\pmod{16}$. Hence
\begin{equation}\label{E:E5:eq:N}
N=N_1+2\nu',\qquad \bar\nu'=\nu(\bar\sigma).
\end{equation}

\subsubsection*{Step 4. Reduction modulo $4$}
Let $\Gamma$ be the lift of Step~4 of the proof of Theorem~E2, which satisfies~\eqref{E:E2:eq:Gamma}. Write $\Phi=\Gamma+2\Delta$ and $Z=\bar\Delta^e$. As there,
$H_{2j+1}(\Phi)\equiv2D_j\pmod4$ with $D_j=[x^{2j}](Q_jZ)$, and by~\eqref{E:E5:eq:graft} and part~(i) the law~\eqref{E:E5:eq:law} holds if and only if
$\mathcal A(y):=\sum_{j\ge0}D_jy^j=1/(1+y)$.

\subsubsection*{Step 5. The series $\bar\Delta$}
Let $\beta=(\Gamma^2-\Gamma(x^2))/2$, with $\bar\beta$ given by~\eqref{E:E2:eq:beta}. Write $\rho=1+x+2\lambda$ with $\lambda\in\Z[x]$: $\bar\lambda=0$ in class A,
$\bar\lambda=x+x^3$ in class B. Insert $\Phi=\Gamma+2\Delta$ in~\eqref{E:E5:eq:mahler} and use $x^3\Gamma(x^2)=x-(1+x)\Gamma-2x^3\beta$:
$$
2\bigl(\rho\Delta-x^3\Delta(x^2)\bigr)=N+x^3\Gamma(x^2)-\rho\Gamma=2\Bigl(\frac{N+x}2-(1+x+\lambda)\Gamma-x^3\beta\Bigr).
$$
Divide by~$2$ and reduce modulo~$2$, with~\eqref{E:E5:eq:N} and~\eqref{E:E2:eq:beta}:
\begin{equation}\label{E:E5:eq:Delta}
(1+x)\bar\Delta+x^3\bar\Delta^2=\bar R,\qquad \bar R=K+\bar\nu'+B\,\bar\Gamma,
\end{equation}
where $B=1+x+\bar\lambda+(1+x+x^2+x^4)/(1+x)=x+x^2+x^3+\bar\lambda$, that is, $B=x+x^2+x^3$ (class A) and $B=x^2$ (class B), and
$K=\overline{(N_1+x)/2}+x(1+x+x^2)/(1+x)^2$. With $\overline{(N_1+x)/2}=1+x$, $0$, $x+x^2+x^3$, $1+x^2+x^3$ in A1, A2, B1, B2:
$$
K_{A1}=\frac1{(1+x)^2},\quad K_{A2}=\frac{x(1+x+x^2)}{(1+x)^2},\quad K_{B1}=\frac{x^3(1+x+x^2)}{(1+x)^2},\quad K_{B2}=1+x^2+x^3+K_{A2}.
$$

\subsubsection*{Step 6. The even part}
With $\ell$ of~\eqref{E:E2:eq:L}, Step~6 of the proof of Theorem~E2 gives that $w=xZ$ satisfies $w^2+w=\ell(\bar R)=\ell(K)+\ell(B\bar\Gamma)+\ell(\bar\nu')$.

\emph{The constants.} Directly from~\eqref{E:E2:eq:L}: $\ell(1/(1+x)^2)=x/(1+x)^3$ ($a=1/(1+x)$, $b=0$);
$\ell\bigl(x(1+x+x^2)/(1+x)^2\bigr)=x^3/(1+x)^3$ ($a=x/(1+x)$, $b=1$); $\ell\bigl(x^3(1+x+x^2)/(1+x)^2\bigr)=x^4(1+x+x^2)/(1+x)^3$ ($a=x^2/(1+x)$, $b=x$);
$\ell(1)=x$, $\ell(x^2)=x^2(1+x)$, $\ell(x^3)=x^3/(1+x)$.

\emph{The series $\bar\Gamma$.} As in Step~6 of the proof of Theorem~E2, $\bar\Gamma=g_e^2+xg_o^2$ with $g_e=xg_o$ and $x\bar\Gamma=(1+x)g_o+1$; with
$x^2\bar\Gamma^2=(x+(1+x)\bar\Gamma)/x$ this gives $g_o^2=\bar\Gamma/(x(1+x))$. For $B=x^2$: $x^2\bar\Gamma=(xg_e)^2+x(xg_o)^2$, so $a=x^2g_o$, $b=xg_o$, and
$\ell(x^2\bar\Gamma)=x^6g_o^2/(1+x)=x^5\bar\Gamma/(1+x)^2$. For $B=x+x^2+x^3=x^2+x(1+x)^2$, Step~6 of the proof of Theorem~E2 gives $\ell(x(1+x)^2\bar\Gamma)=x^2$. Altogether
$$
\ell(\bar R)=c_0+\frac{x^5}{(1+x)^2}\,\bar\Gamma+\ell(\bar\nu'),
$$
with
$$
\begin{aligned}
c_0&=\frac x{(1+x)^3}+x^2\ \ (\text{A1}),& c_0&=\frac{x^3}{(1+x)^3}+x^2\ \ (\text{A2}),\\
c_0&=\frac{x^4(1+x+x^2)}{(1+x)^3}\ \ (\text{B1}),& c_0&=x+x^2+x^3+\frac{x^3}{1+x}+\frac{x^3}{(1+x)^3}\ \ (\text{B2}).
\end{aligned}
$$
Unlike in Theorem~E2, the series $\bar\Gamma$ does not disappear; its term contributes~$0$ in Step~7.

\subsubsection*{Step 7. Residues and the computation of $\gamma$}
As in Steps~7 and~8 of the proof of Theorem~E2, the law holds if and only if $\gamma:=\sum_{i=1}^2\ell(\bar R)(x_i)=\mu$, where $x_1,x_2$ are the roots of
$X^2+\mu X+\mu$, $1+x_i=x_i^2/\mu$, and $\sum_ix_i^k=P_k$.

\emph{The term with $\bar\Gamma$ contributes $0$.} At $x_i$, $x^5/(1+x)^2=\mu^2x_i$, so this term contributes $\mu^2(g_1+g_2)$ with $g_i=x_i\bar\Gamma(x_i)$. Evaluating
\eqref{E:E2:eq:Gamma} modulo~$2$ at $x_i$ and multiplying by $\mu/x_i$: $\mu g_i^2+g_i+\mu=0$. The product of the two roots of $\mu g^2+g+\mu$ is $1$, and both $g_i$
have positive valuation ($\bar\Gamma\in x\F_2[[x]]$), so $g_1=g_2$, and $g_1+g_2=0$.

\emph{The constants.} We have
$$
\sum_i\frac{x_i}{(1+x_i)^3}=\mu^3P_{-5}=\mu+\mu^2+\mu^3,\quad \sum_i\frac{x_i^3}{(1+x_i)^3}=\mu^3P_{-3}=\mu^2+\mu^3,\quad
\sum_i\frac{x_i^4(1+x_i+x_i^2)}{(1+x_i)^3}=0,
$$
since $P_{-2}+P_{-1}+P_0=0$; and $\sum_i\frac{x_i^3}{1+x_i}=\mu P_1=\mu^2$, $\sum_ix_i=\mu$, $\sum_ix_i^2=\mu^2$, $\sum_ix_i^3=\mu^2+\mu^3$. Hence $\sum_ic_0(x_i)$ equals $\mu+\mu^3$ (A1), $\mu^3$ (A2), $0$ (B1), $\mu$ (B2), that is, $\mu+\varepsilon$ in each case.

\emph{The variable part.} Since $\bar\nu'=\nu(\bar\sigma)$ is the polynomial $\bar\nu$ of~\eqref{E:E2:eq:nu} with $\bar\tau$ replaced by $\bar\sigma$, Step~8 of the proof of
Theorem~E2 gives $\sum_i\ell(\bar\nu')(x_i)=\sum_k\bar\sigma_kt_k$. Hence $\gamma=\mu+\varepsilon+\sum_k\bar\sigma_kt_k$, and $\gamma=\mu$ if and only if~\eqref{E:E5:eq:cond}
holds. This proves~(ii); under the law every $\vv(H_n)$, $n\ge2$, is finite, so $H_n\ne0$. \qed

\subsection{Examples}\label{E:E5:sec:ex}

\begin{Example}
The law holds for the following four $\rho$ (one in each subclass); $H_1,\dots,H_8$ are listed.
\begin{itemize}
\item A1, $\rho=1+x+4x^2+8x^4$ ($\sigma=x^4$, $t_4=\mu^3$): $0,\ -1,\ 2^3,\ 2^4\cdot11,\ -2^7\cdot121,\ -2^8\cdot10901,\ -2^{11}\cdot22329,\ 2^{12}\cdot1804943$.
\item A2, $\rho=1+5x+4x^2-4x^3-8x^4$ ($t_3+t_4=\mu+\mu^3$): $0,\ -1,\ -2^3\cdot7,\ 2^4\cdot43,\ 2^7\cdot2649,\ 2^8\cdot106407,\ -2^{11}\cdot4399191,\ 2^{12}\cdot1125527967$.
\item B1, $\rho=1-x-6x^3+4x^4$ ($\sigma=-x^3$, $t_3=\mu$): $0,\ -1,\ 2^3,\ -2^4,\ -2^7\cdot83,\ -2^8\cdot2625,\ -2^{11}\cdot26863,\ 2^{12}\cdot400099$.
\item B2, $\rho=\rho_1=1+3x+6x^3+4x^4$ ($\sigma=0$, $\varepsilon=0$): $0,\ -1,\ -2^3\cdot3,\ 2^4\cdot79,\ 2^7\cdot1425,\ -2^8\cdot45441,\ -2^{11}\cdot83943,\ 2^{12}\cdot22372443$.
\end{itemize}
\end{Example}

\begin{Example}[the condition is needed]
$\rho=1+x+4x^2$ (A1, $\sigma=0$): the law fails first at $n=7$, $H_7=-2^{13}\cdot1273$. $\rho=1+5x+4x^2+4x^3$ (A2, $\sigma=0$): it fails at $n=3$, $H_3=-2^6$.
$\rho=1-x+2x^3+4x^4$ (B1, $\sigma=0$): $H_3=0$.
\end{Example}

\section{Method E6: the law \texorpdfstring{$\nu_3(H_n)=n-2$}{v3(H\_n)=n-2} for \texorpdfstring{$\rho\equiv1+x^2\pmod3$}{rho = 1+x\^2 mod 3}}\label{E:sec:E6}

This is a law at $p=3$. One grafting divides $H_n$ by $3^{n-2}$. The remaining series is described modulo~$3$ by a Mahler equation,
and its H-fraction over $\F_3$ is produced by the transducer of Section~\ref{E:sec:E4}, with the moves of Lemma~\ref{E:E4:lem:moves} over $\F_3$.
Part~(ii) uses a finite exact computation, by the program \texttt{certE6.sage}.

Let $g_n$ be the coefficients of $G$. For a series $F=\sum_mF_mx^m$, $H_m(F)=\det(F_{i+j})_{0\le i,j\le m-1}$, with $H_0(F)=1$; $\nu_3$ is the $3$-adic valuation, and a bar
means reduction modulo~$3$. Suppose that
$$
\rho\equiv1+x^2\pmod3,\qquad\text{and write}\qquad\rho=1+x^2+3\tau,\quad \tau=\sum_{i\ge1}\tau_ix^i\in x\Z[x],\quad \tau'=\sum_{i\ge3}\tau_ix^{i-3}.
$$
Put
\begin{equation}\label{E:E6:eq:U}
U_1=1-g_1x+(g_1^2-g_2)x^2,
\end{equation}
the polynomial of degree $\le2$ with $1/G\equiv U_1\pmod{x^3}$.

\renewcommand{\theMTheorem}{E6}
\begin{MTheorem}\label{E:E6:th}
\begin{enumerate}
\item[(i)] There is $W\in\Z[[x]]$ with $1/G=U_1-3x^3W$, and for every $n\ge2$
$$
H_n(f)=-3^{\,n-2}\,H_{n-2}(W).
$$
The reduction $\bar W\in\F_3[[x]]$ is the unique solution of
\begin{equation}\label{E:E6:eq:W}
(1+x^2)\,\bar W=\bar\tau_1-\bar\tau_2\,x+(1-x^2)\,\bar\tau'+x^3\,\bar W(x^2).
\end{equation}
Hence $\nu_3(H_n)\ge n-2$ for every $n\ge2$, with equality if and only if $H_{n-2}(\bar W)\ne0$ in $\F_3$; this depends only on $\tau$ modulo~$3$.
\item[(ii)] Suppose that $\tau\equiv t_1x+t_2x^2\pmod3$. Then the law
$$
\nu_3(H_n)=n-2\qquad(n\ge2)
$$
holds if and only if $t_1\not\equiv0\pmod3$. When it holds, $H_n\ne0$ for every $n\ge2$.
\end{enumerate}
\end{MTheorem}

\noindent\emph{Reach.} The $8$ polynomials of the search with a law at $p=3$ are $1+3x+x^2$, $1+6x+4x^2-9x^3$, $1+6x+x^2+9x^3$,
$1+6x-5x^2-9x^4$, $1+3x+7x^2-9x^4$, $1-6x+4x^2-9x^3+9x^4$, $1+3x-5x^2+9x^4$, $1+3x+10x^2-9x^4$. Each is $\equiv1+x^2\pmod3$, its coefficients $c_i$ with $i\ge3$ are
$\equiv0\pmod9$ (so $\tau'\equiv0$), and $c_1\equiv3$ or $6\pmod9$ (so $t_1\ne0$). Theorem~E6(ii) proves all of them.

\noindent
We use the grafting lemma~\cite[Lemma~2.1]{HanStern}, the H-fractions of~\cite{p94} (Section~\ref{E:sec:E4}), and the two moves of
Lemma~\ref{E:E4:lem:moves}: they are stated there over $\mathbb Q(\sqrt3)$, but their proof is a direct substitution, and they hold over every field, here $\F_3$
(with $T\in1+x^2\F_3[[x^2]]$ in~(b)). Two matrices which differ by a factor in $\F_3(x)^*$ define the same map $T\mapsto M(T)$.

\subsection{Proof of Theorem E6}\label{E:E6:sec:proof}

\subsubsection*{Step 1. The graft (part (i), first half)}
Modulo $3$, $\rho\equiv1+x^2$ and $G\equiv\prod_{k\ge0}(1+x^{2^{k+1}})=1/(1-x^2)$, so $1/G\equiv1-x^2$. Also $g_1=c_1\equiv0$ and $g_2=c_2+c_1\equiv1$, so
$U_1\equiv1-x^2\pmod3$. By the choice of $U_1$, $U_1-1/G$ is divisible by $x^3$; it is also divisible by $3$. So $U_1-1/G=3x^3W$ with $W\in\Z[[x]]$, and
$$
f=\frac{x}{U_1-x^3\cdot3W}.
$$
The grafting lemma with $k=1$, $v_0=1$, $U=U_1$ and $F_1=3W$ gives $H_n(f)=-H_{n-2}(3W)=-3^{n-2}H_{n-2}(W)$ for $n\ge2$.

\subsubsection*{Step 2. The equation of $\bar W$ (part (i), second half)}
From $G(x)=\rho(x)G(x^2)$ we get $\rho(x)\bigl(U_1(x)-3x^3W(x)\bigr)=U_1(x^2)-3x^6W(x^2)$, that is
\begin{equation}\label{E:E6:eq:exact}
3x^3\bigl(\rho W-x^3W(x^2)\bigr)=\rho\,U_1-U_1(x^2).
\end{equation}
We compute the right side modulo $9$. Here $g_1=3\tau_1$ and $g_2=1+3\tau_1+3\tau_2$, so $U_1\equiv1-3\tau_1x-(1+3\tau_1+3\tau_2)x^2\pmod9$, and
$\rho U_1\equiv(1+x^2)U_1+3\tau(1-x^2)\pmod9$. A direct expansion gives
$$
\begin{gathered}
(1+x^2)U_1-U_1(x^2)\equiv-3\tau_1x-3\tau_2x^2-3\tau_1x^3,\\
3\tau(1-x^2)=3\tau_1x+3\tau_2x^2-3\tau_1x^3-3\tau_2x^4+3x^3(1-x^2)\tau',
\end{gathered}
$$
so $\rho U_1-U_1(x^2)\equiv3x^3\bigl(-2\tau_1-\tau_2x+(1-x^2)\tau'\bigr)\pmod9$. Dividing~\eqref{E:E6:eq:exact} by $3x^3$ and reducing modulo~$3$ (with $-2\equiv1$) gives
\eqref{E:E6:eq:W}. The equation~\eqref{E:E6:eq:W} determines the coefficients of $\bar W$ one after the other, so its solution is unique. The right side of~\eqref{E:E6:eq:W}
depends only on $\tau$ modulo~$3$, and with Step~1 this proves~(i).

\subsubsection*{Step 3. Reduction of (ii) to three series}
Let $\tau\equiv t_1x+t_2x^2\pmod3$, so $\bar\tau'=0$ and $(1+x^2)\bar W=t_1-t_2x+x^3\bar W(x^2)$. Then $\bar W(0)=t_1$, so $H_1(\bar W)=t_1$, and by~(i) $\nu_3(H_3)=1$ if and only if
$t_1\ne0$. So the condition $t_1\ne0$ is necessary.

Let $t_1\ne0$; then $t_1^{-1}=t_1$ in $\F_3$. The series $Y=t_1\bar W$ satisfies
\begin{equation}\label{E:E6:eq:Y}
(1+x^2)\,Y=1+a\,x+x^3\,Y(x^2),\qquad a=-t_1t_2\in\F_3,
\end{equation}
and $H_m(\bar W)=t_1^mH_m(Y)$. Call $Y_a$ the solution of~\eqref{E:E6:eq:Y}. By~(i), the law holds if and only if $H_m(Y_a)\ne0$ for every $m\ge0$. We prove this for
$a=0,1,2$ in Step~4.

\subsubsection*{Step 4. The H-fraction of $Y_a$}
We show that the H-fraction of $Y_a$ over $\F_3$ is
\begin{equation}\label{E:E6:eq:Hfrac}
Y_a=\cfrac{1}{U'_0-\cfrac{v_0x^2}{U_1'-\cfrac{v_1x^2}{U_2'-\cdots}}},\qquad U_j'=1-u_jx,\quad u_j\in\F_3,\quad v_j\in\F_3^*,
\end{equation}
that is, all $k_j=0$ and all $v_j\ne0$. Then every $m\ge0$ is an index $s_j$, and $H_m(Y_a)=\pm\prod_iv_i^{\,e_i}\ne0$ by~\cite[Theorem~2.1]{p94}.

\emph{The process.} By~\eqref{E:E6:eq:Y}, $T_0:=Y_a$ satisfies $T_0=M_0(T_0(x^2))$ with $M_0=\begin{pmatrix}x^3&1+ax\\0&1+x^2\end{pmatrix}$, and $T_0(0)=1$. Start with
$M=M_0$, $o=i=0$; the invariant is $T_o=M(T_i(x^2))$, where $T_0,\dots,T_o$ are the series already defined. At each step, if move~(b) applies to $M$ (decided as below),
\emph{emit}: it defines $u_o$, $v_o\ne0$ and $T_{o+1}$ with $T_o=1/(U'_o-v_ox^2T_{o+1})$, $T_{o+1}(0)=1$, and $M\leftarrow M'$, $o\leftarrow o+1$. Otherwise \emph{consume}: if
$i<o$, the relation $T_i=1/(U'_i-v_ix^2T_{i+1})$ is known, and move~(a) gives $M\leftarrow M'$, $i\leftarrow i+1$. The invariant is kept in both cases. The process stops only if it
must consume with $i=o$, or if (b) gives $v=0$.

\emph{The test for (b).} Put $T=1+t_1'x^2+t_2'x^4+t_3'x^6$ with indeterminates $t'_l$, and compute $cT+d$ and $aT+b$ in $\F_3[t'_1,t'_2,t'_3][x]$. If the first nonzero
coefficient of $cT+d$ has index $e\le5$ and is a nonzero constant, and the coefficients of $aT+b$ of index $<e$ vanish, then the coefficients of $x^0,x^1,x^2$ of $M(T)$ depend
only on the coefficients of $T$ of index $\le e+2\le7$, that is, on $t'_1,t'_2,t'_3$; if they lie in $\F_3$, move~(b) applies (the constant term is then $T_o(0)=1$).
Otherwise the process consumes. This rule is a function of~$M$ alone, and it only applies (b) when (b) is valid.

\emph{The finite computation.} The program \texttt{certE6.sage} normalizes each matrix (it divides by the gcd of the entries and makes a leading coefficient equal to~$1$; this does not
change the map) and computes, for each $a\in\F_3$, the set $\mathcal P_a$ of \emph{product states} $\bigl(M,\ \min(o-i,6)\bigr)$ reachable from $(M_0,0)$, where a consumption may use
\emph{any} of the six letters $(u,v)\in\F_3\times\F_3^*$. It checks:
(1) $\mathcal P_a$ is finite: $111$ product states and $25$ matrices, of degree $\le4$, for each $a$;
(2) every emission from a state of $\mathcal P_a$ gives $v\ne0$;
(3) every state of $\mathcal P_a$ that must consume has $\min(o-i,6)\ge1$.
(Emitting adds $1$ to $o-i$, consuming subtracts~$1$; the stored value $\min(o-i,6)$, updated as $\min(\cdot+1,6)$ and $\cdot-1$, is always a lower bound of the true $o-i$.)

\emph{Conclusion.} By induction on the number of steps, the state of the process, with $\min(o-i,6)$, lies in $\mathcal P_a$: a consumed letter $(u_i,v_i)$ was emitted before, and it is one of
the six letters. By~(2) and~(3) the process never stops. Moreover $o-i$ decreases by one at each consumption and stays $\ge0$, so there are only finitely many consecutive consumptions, and the
process emits infinitely often. Each emission gives an exact identity $T_o=1/(U'_o-v_ox^2T_{o+1})$ with a power
series $T_{o+1}$; so the finite truncations of the continued fraction~\eqref{E:E6:eq:Hfrac} agree with $Y_a$ to higher and higher order, and~\eqref{E:E6:eq:Hfrac} is an expansion of $Y_a$ of
the form of~\cite[Theorem~2.1]{p94} with $v_0=1$, all $k_j=0$, $\deg U'_j\le1$ and all $v_j\ne0$. By uniqueness it is the H-fraction of $Y_a$. This proves Step~4.

\subsubsection*{Step 5. End of the proof}
By Steps~3 and~4, if $t_1\ne0$ then $H_m(\bar W)=t_1^mH_m(Y_a)\ne0$ for every $m\ge0$, and by~(i) $\nu_3(H_n)=n-2$ for every $n\ge2$; in particular $H_n\ne0$. If $t_1=0$, the law
fails at $n=3$ (Step~3). \qed

\begin{Remark}
The finite computation does not need the constraints on words of letters used for Theorem~E4 (Section~\ref{E:sec:E4}): here every letter is allowed at every consumption, and the set of product states is still finite.
The letters actually emitted by the process agree with the H-fraction of $Y_a$ computed directly; this comparison is not part of the proof.
\end{Remark}

\begin{Remark}\label{E:E6:rem:iii}
An open question: does the law fail as soon as $\bar\tau'\ne0$? By~(i) this amounts to: if $\bar\tau'\ne0$, some $H_m(\bar W)$ vanishes, where $\bar W$ is given
by~\eqref{E:E6:eq:W}. This is not proved here. For one given $\tau$ modulo $3$ it can be decided by the same process (it then stops with $v=0$); a proof for all $\tau$ would need a
uniform argument.
\end{Remark}

\subsection{Examples}\label{E:E6:sec:ex}

\begin{Example}
$\rho=1+3x+x^2$: $\tau=x$, $t_1=1$, $t_2=0$, $a=0$. Then
$$
H_2,\dots,H_8=-1,\ -12,\ 144,\ 6912,\ -103680,\ 2737152,\ 361304064,
$$
with $\nu_3(H_n)=0,1,2,3,4,5,6=n-2$.
\end{Example}

\begin{Example}
$\rho=1+3x+7x^2-9x^4$: $\tau=x+2x^2-3x^4\equiv x+2x^2$, $t_1=1$, $t_2=2$, $a=1$. Then
$$
H_2,\dots,H_8=-1,\ 24,\ 3825,\ -217134,\ -62893908,\ -22104094536,\ 30365637952608,
$$
with $\nu_3(H_n)=n-2$. For $\rho=1+9x+x^2$ instead ($t_1=0$): $H_3=-630=-2\cdot3^2\cdot5\cdot7$, and $\nu_3(H_3)=2$.
\end{Example}

\startcase{F}
\part{Base two, $f=xG$, exactly one zero: a conjecture}

\section{Setting}

Let $\rho(x)=1+c_1x+c_2x^2+\cdots\in\Z[x]$ be a polynomial and
\begin{equation}\label{F:eq:G}
G(x)=\sum_{n\ge0}g_nx^n=\prod_{k\ge0}\rho\bigl(x^{2^k}\bigr),\qquad G(x)=\rho(x)\,G(x^2),\qquad f(x)=x\,G(x)=\sum_{n\ge0}f_nx^n .
\end{equation}
Let $H_n=\det(f_{i+j})_{0\le i,j\le n-1}$ and let $\nu_2$ be the $2$-adic valuation. Since $f_0=0$ and $f_1=1$, we always have $H_1=0$ and $H_2=-1$. The value $H_1=0$ is not counted.
This part is about the polynomials for which there is \emph{exactly one} $m\ge2$ with $H_m=0$.

The search (Section~\ref{intro:search} of the introduction) tested $1064052$ polynomials. For $2\le n\le130$, exactly one determinant vanishes for $59976$ of them, and a law for
the valuations was observed for only one:
\begin{equation}\label{F:eq:rho0}
\rho_0=1+4x+6x^2-3x^4+4x^5 .
\end{equation}
Its first determinants $H_1,\dots,H_9$ are
$$
0,\ -1,\ 0,\ 729,\ -5840,\ -720656,\ -317248000,\ 23969555456,\ 61558112157696 .
$$

\section{The conjecture}\label{F:sec:conj}

Let $E$ be the function of period~$16$ given by
\begin{equation}\label{F:eq:E}
\begin{array}{c|cccccccccccccccc}
n\bmod16&0&1&2&3&4&5&6&7&8&9&10&11&12&13&14&15\\ \hline
E(n)&2&6&2&5&0&2&0&3&2&5&2&3&0&2&0&5
\end{array}
\end{equation}

\begin{Conjecture}\label{F:conj:one}
\redtext{For $\rho=\rho_0=1+4x+6x^2-3x^4+4x^5$,
$$
\nu_2(H_n)=2n-8+E(n)\qquad(n\ge4).
$$
In particular, $H_3=0$ is the only zero: $H_n\ne0$ for every $n\ge2$, $n\ne3$.}
\end{Conjecture}

The formula was checked for $4\le n\le500$, and $H_n\ne0$ for $2\le n\le10000$, $n\ne3$. The same law was observed for a whole class of polynomials.

\begin{Conjecture}\label{F:conj:class}
\redtext{Let $\rho=1+\sum_{i\ge1}c_ix^i$ be a polynomial of any degree, such that $\rho-\rho_0$ has its coefficients of $x,x^2,\dots,x^{10}$ divisible by~$32$ and all the others
divisible by~$256$. Then $\nu_2(H_n)=2n-8+E(n)$ for every $n\ge4$.}
\end{Conjecture}

This was checked for $192$ random polynomials of degree at most $10$ ($n\le52$), $200$ of degree at most $60$ ($n\le80$) and $18$ of degree at most $40$ ($n\le170$). The congruences are sufficient, not necessary: the
law was also observed ($n\le60$) for $\rho_0+8x^2$ and $\rho_0\pm8x^8$. But they cannot simply be replaced by $\rho\equiv\rho_0\pmod{32}$: the law is false for $\rho_0+32x^{11}$
(at $n=7$) and for $\rho_0+128x^{19}$ (at $n=15$).

\begin{Lemma}\label{F:lem:H3}
For every $\rho$, $H_3=2c_1c_2+c_1^2-c_1^3-c_3$.
\end{Lemma}

\begin{proof}
By~\eqref{F:eq:G}, $g_1=c_1$, $g_2=c_2+c_1$, $g_3=c_3+c_1^2$, and
$$
H_3=\det\begin{pmatrix}0&1&g_1\\1&g_1&g_2\\g_1&g_2&g_3\end{pmatrix}=2g_1g_2-g_3-g_1^3=2c_1c_2+c_1^2-c_1^3-c_3 .
$$
\end{proof}

So Conjecture~\ref{F:conj:class} would give infinitely many polynomials with exactly one zero: in this class, $H_3=0$ is the only zero if $c_3=2c_1c_2+c_1^2-c_1^3$
(for example for $\rho=\rho_0+32k\,x^4$, $k\in\Z$), and there is no zero $H_n$, $n\ge2$, otherwise.

\section{What is proved}\label{F:sec:proved}

\begin{Theorem}\label{F:th:F1}
{\rm(i)} If $\rho\equiv(1+x^2)^2\pmod4$, then $\nu_2(H_n)\ge2n-8$ for every $n\ge4$.

{\rm(ii)} If $\rho\equiv\rho_0\pmod8$, then for every $n\ge4$: $\nu_2(H_n)=2n-8$ if and only if $n\equiv4,6\pmod8$. In particular $H_n\ne0$ for every $n\ge4$ with $n\equiv4,6\pmod8$.
\end{Theorem}

Part (ii) is the part $E(n)=0$ of the conjectures. It applies to them, and to a larger class. For their nonvanishing statements, what remains is $n\not\equiv4,6\pmod8$.

\subsection{Reduction to a series modulo~\texorpdfstring{$2$}{2}}
Let $R=1/(1-x^2)^2$. Then $R(x)=(1+x^2)^2R(x^2)$. If $\rho\equiv(1+x^2)^2\pmod4$, then~\eqref{F:eq:G} gives $G\equiv R\pmod4$, so
\begin{equation}\label{F:eq:b}
f=xR+4b,\qquad b=\sum_{m\ge0}b_mx^m\in\Z[[x]] .
\end{equation}

\begin{Lemma}\label{F:lem:red}
Let $f$ be as in~\eqref{F:eq:b}, and $c_m^*=b_{m+8}+b_m$ $(m\ge0)$. For every $n\ge4$, $H_n/4^{n-4}$ is an integer and
$$
H_n/4^{n-4}\equiv\det(c_{i+j}^*)_{0\le i,j\le n-5}\pmod2 .
$$
\end{Lemma}

\begin{proof}
For a sequence $(y_m)$ put $(\Delta y)_m=y_{m+4}-2y_{m+2}+y_m$. The sequence $y$ of the coefficients of $xR$ satisfies $\Delta y=0$, since $(1-x^2)^2\,xR=x$ has degree less than~$4$.
In the matrix $(f_{i+j})_{0\le i,j\le n-1}$, replace the row~$i$ by (row~$i$)${}-2\,$(row~$i-2$)${}+{}$(row~$i-4$), successively for $i=n-1,n-2,\dots,4$; then do the same with the columns. The
determinant does not change, and the matrix becomes
$$
\begin{pmatrix}S+4A&4B\\4B^{T}&4C\end{pmatrix},\qquad S=\begin{pmatrix}0&1&0&2\\1&0&2&0\\0&2&0&3\\2&0&3&0\end{pmatrix},\qquad C=\bigl((\Delta^2b)_{i+j}\bigr)_{0\le i,j\le n-5},
$$
with integer matrices $A,B$. Take the factor~$4$ out of each of the $n-4$ last rows:
$$
H_n=4^{n-4}\det\begin{pmatrix}S+4A&4B\\B^{T}&C\end{pmatrix},\qquad H_n/4^{n-4}\equiv\det S\cdot\det C\pmod4 .
$$
Finally $\det S=\det\begin{pmatrix}1&2\\2&3\end{pmatrix}^2=1$ (separate the even and the odd indices), and $\Delta^2=(T^2-1)^4\equiv T^8+1\pmod2$, where $T$ is the shift $(Ty)_m=y_{m+1}$.
\end{proof}

This proves part (i) of the theorem.

\subsection{Continued fractions over \texorpdfstring{$\F_2$}{F2}}
Let $K=\F_2$ and $\cL=K((z^{-1}))$, with $|w|=2^{\deg w}$, $|0|=0$. Let $a_1,a_2,\dots\in K[z]$ be of degree at least~$1$ and $\omega=[0;a_1,a_2,\dots]\in\cL$. Let $p_j/q_j$ be the convergents
($q_{-1}=0$, $q_0=1$, $q_j=a_jq_{j-1}+q_{j-2}$; $p_{-1}=1$, $p_0=0$, $p_j=a_jp_{j-1}+p_{j-2}$) and $s_j=\deg q_j=\deg a_1+\cdots+\deg a_j$. Then $p_jq_{j-1}-p_{j-1}q_j=1$ and
$|q_j\omega-p_j|=2^{-s_{j+1}}$.

\begin{Lemma}\label{F:lem:hank2}
Write $\omega=\sum_{m\ge0}u_mz^{-m-1}$. For $n\ge1$, $\det(u_{i+l})_{0\le i,l\le n-1}\ne0$ if and only if $n$ is one of the~$s_j$.
\end{Lemma}

\begin{proof}
Let $Q\in K[z]$ be nonzero with $\deg Q<s_{j+1}$, and $P\in K[z]$. Write $Q=\alpha q_j+\beta q_{j+1}$, $P=\alpha p_j+\beta p_{j+1}$ with $\alpha,\beta\in K[z]$, and $e_i=q_i\omega-p_i$. Here
$\alpha\ne0$ because $\deg Q<s_{j+1}$. If $\beta=0$, then $|Q\omega-P|=|\alpha e_j|\ge2^{-s_{j+1}}$. If $\beta\ne0$, then $|\alpha q_j|=|\beta q_{j+1}|$, so
$|\alpha e_j|=|\beta|2^{-s_j}>|\beta e_{j+1}|$ and $|Q\omega-P|=|\alpha e_j|\ge2^{-s_{j+1}}$.

The coefficient of $z^{-i-1}$ in $Q\omega$ is $\sum_lQ_lu_{i+l}$. So the determinant is zero if and only if there are a nonzero $Q$ with $\deg Q<n$ and a $P$ with
$|Q\omega-P|\le2^{-n-1}$. Let $s_j<n\le s_{j+1}$. If $n=s_{j+1}$, there is no such~$Q$, by the first part. If $n<s_{j+1}$, then $Q=q_j$, $P=p_j$ work.
\end{proof}

\subsection{Proof of part (ii)}
Let $\rho\equiv\rho_0\pmod8$. As $\rho_0=(1+x^2)^2+4(x+x^2-x^4+x^5)$, the hypothesis of (i) holds. Write $G=R\,(1+4w)$ with $w\in x\Z[[x]]$. Dividing $G(x)=\rho(x)G(x^2)$ by
$R(x)=(1+x^2)^2R(x^2)$, we get modulo~$2$, where $w(x^2)=w(x)^2$,
$$
w+w^2=\kappa,\qquad\kappa=\frac{x+x^2+x^4+x^5}{(1+x)^4}=x+\frac{x^2(1+x)^2}{(1+x)^4}=x+\Bigl(\frac x{1+x}\Bigr)^2 .
$$
From now on all series are over~$K$. Put $w=\dfrac x{1+x}+y$. Then $y\in xK[[x]]$ and
\begin{equation}\label{F:eq:y}
y+y^2=x+\frac x{1+x}=\frac{x^2}{1+x} .
\end{equation}
By~\eqref{F:eq:b}, $b=xRw=xw/(1+x)^4$, so $(1+x^8)\,b=x(1+x)^4w$, and
$$
\sum_{m\ge0}c_m^*x^m=x^{-8}\,\bigl(\text{the terms of degree}\ge8\text{ of }x(1+x)^4w\bigr).
$$
The part $x/(1+x)$ of $w$ contributes $x^2(1+x)^3$, of degree~$5$: nothing. So $w$ may be replaced by~$y$. Put $x=1/z$ and $\hat y=y(1/z)$. The series
$\omega=\sum_{m\ge0}c_m^*z^{-m-1}$ is then the fractional part (the terms with a negative exponent of~$z$) of
$$
z^{8-1}\,z^{-1}\,(1+z^{-1})^4\,\hat y=z^2(z+1)^4\,\hat y .
$$

Let $a=z(z+1)$. By~\eqref{F:eq:y}, $\hat y+\hat y^2=1/a$. Put $e=1+a\hat y=a\hat y^2$. Since $\deg\hat y=-2$, $|e|<1$. Moreover
$$
e^2+ae+1=a^2(\hat y^2+\hat y)+a=0,\qquad\text{that is}\qquad e=\frac1{a+e}=[0;a,a,a,\dots].
$$
Now $a\hat y=1+e$ and $ae=1+e^2$ give
$$
z^2(z+1)^4\,\hat y=(z+1)^2\,a\cdot a\hat y=(z+1)^2(a+ae)=(z+1)^2(a+1)+\bigl((z+1)e\bigr)^2 .
$$
So $\omega=\theta^2$ with $\theta=(z+1)e$, provided that $|\theta|<1$, which holds because $\deg e=-2$. From $1/e=a+e$,
$$
\frac1\theta=\frac{a+e}{z+1}=z+\frac\theta{(z+1)^2},\qquad\frac{(z+1)^2}\theta=z(z+1)^2+\theta,
$$
so $\theta=[0;\overline{z,\,z(z+1)^2}\,]$. The map $v\mapsto v^2$ is a homomorphism of the field~$\cL$, and it is continuous. Hence
$$
\omega=\theta^2=[0;\overline{z^2,\ z^2(z+1)^4}\,].
$$
The partial quotients have the degrees $2,6,2,6,\dots$, so $\{s_j\}=\{0,2,8,10,16,18,\dots\}=\{m\ge0:\ m\equiv0,2\pmod8\}$. By Lemma~\ref{F:lem:hank2} (and trivially for $n=4$),
$\det(c^*_{i+j})_{0\le i,j\le n-5}$ is odd if and only if $n-4\equiv0,2\pmod8$. With Lemma~\ref{F:lem:red}, this is part~(ii). \qed

\section{What is missing}

For $n\not\equiv4,6\pmod8$ the determinant of Lemma~\ref{F:lem:red} is even, and the conjectures ask for the exact power of~$2$, which is up to~$2^6$. For $n\equiv5\pmod8$, the number
$n-4$ is the only integer between two consecutive $s_j$ (the partial quotient $z^2$, of degree~$2$); for $n\equiv7,0,1,2,3\pmod8$, it is one of the five integers between two consecutive
$s_j$ (the partial quotient $z^2(z+1)^4$, of degree~$6$). The value of $E(n)$ is not the same for
$n\equiv1$ and $n\equiv9\pmod{16}$, so the period doubles at a higher power of~$2$. A proof would need the determinants $H_n/4^{n-4}$ at least modulo~$2^7$. \redtext{We have no method for this.}

\startcase{G}
\part{Base three, no shift: the methods that prove $H_n\neq0$ for all $n$}

\section{Setting}\label{G:sec:setting}

Let $\rho(x)=1+c_1x+c_2x^2+\cdots+c_rx^r\in\Z[x]$, with $c_i=0$ for $i>r$, and
\begin{equation}\label{G:eq:G}
G(x)=\prod_{k\ge0}\rho\bigl(x^{3^k}\bigr)=\sum_{n\ge0}a_nx^n,\qquad\text{so that}\qquad G(x)=\rho(x)\,G(x^3),\quad G(0)=1 .
\end{equation}
For a power series $F=\sum f_ix^i$ let $H_n(F)=\det(f_{i+j})_{0\le i,j\le n-1}$, with $H_0(F)=1$. This part is devoted to one case: the base is $b=3$,
the series is $f=G$ (no shift), and \emph{no} Hankel determinant vanishes: $H_n(G)\ne0$ for every $n\ge1$. We write $\nu_p$ for the $p$-adic valuation,
a bar for the reduction modulo a prime which is clear from the context, $[\,P\,]$ for $1$ if $P$ holds and $0$ otherwise, and $s_1(n)$, $s_2(n)$ for the
numbers of digits $1$ and $2$ in the base-$3$ expansion of~$n$.

We prove $H_n(G)\ne0$ by computing a valuation, or by showing that $H_n(G)$ is prime to a prime~$p$. The prime that matters most is $p=3=b$:
modulo~$3$, $G(x^3)=G(x)^3$, so that $G=\rho G^3$ and $\bar\rho\,\bar G^2=1$ (Lemma~\ref{G:lem:sqrt}). The reduction $\bar G$ is a \emph{square root}, a quadratic
irrationality over $\F_3(x)$ as soon as $\bar\rho$ is not a square, and its continued fraction is periodic. This is the base-$3$ counterpart of the
case $\rho\equiv1\pmod2$ of base two, where the reduction is quadratic for the same reason (Frobenius); here no division by a content is needed.

\medskip
\begin{center}
\footnotesize\renewcommand{\arraystretch}{1.15}\setlength{\tabcolsep}{2pt}
\begin{tabular}{c|l|l|l}
 & hypothesis on $\rho$ & law, every $n\ge1$ & method\\ \hline
G1 & every partial quotient of $\hat u$ has degree $1$ ($\rho$ mod $3$) & $3\nmid H_n$ & $J$-fraction of $\bar\rho^{-1/2}$ over $\F_3$\\ \hline
G2 & $c_1,c_2$ odd, $c_2\equiv3\ (4)$, $c_i\equiv0\ (4)$ $(i\ge3)$ & $\nu_2(H_n)=n-1$ & base-$3$ digits, $0$-$1$ criterion\\ \hline
G3 & $c_1,c_2$ odd, $t=\nu_2(c_2-c_1^2)\le\nu_2(c_1^2-1)$, & $\nu_2(H_n)=t(n-1)$ & the same, every slope\\[-2pt]
   & $c_i\equiv0\ (2^{t+1})$ $(i\ge3)$ & & \\ \hline
G4 & the partial quotients of $\hat u$ have degree $\le3$, and & $\nu_3(H_n)=[\,n\text{ is a gap}\,]$ & continued fraction over $\F_3[z]$,\\[-2pt]
   & a finite automaton modulo $9$ never meets $0$ ($\rho$ mod $9$) & & determinants mod $9$, Frobenius
\end{tabular}
\end{center}

\medskip\noindent
Here $\hat u=\sum_{m\ge0}\bar a_mz^{-m-1}\in\F_3((z^{-1}))$, the \emph{gaps} are the integers which are not degrees of convergent denominators of~$\hat u$
(Section~\ref{G:sec:cf}), and $\nu_2$, $\nu_3$ are taken of $H_n=H_n(G)$.
\begin{itemize}
\item[G1.] (Method P.) If all the partial quotients of $\hat u$ have degree~$1$, then $\bar G$ has a $J$-fraction over~$\F_3$ and every $H_n(G)$ is prime to~$3$.
This depends only on $\rho$ modulo~$3$, and is decided by a finite computation (a repeated state of the quadratic continued fraction).
\item[G2, G3.] (The prime $2$.) For $\bar\rho=1+x+x^2$ over $\F_2$ all the coefficients of $G$ are odd; the $0$-$1$ criterion of~\cite{p113}, with a computation on the
base-$3$ digits, gives the exactly linear laws $\nu_2(H_n)=t(n-1)$.
\item[G4.] (The prime $3$ at the gaps.) In general $3\mid H_n$ exactly when $n$ is a gap. At the two ends of a gap, $\nu_3(H_n)=1$ if and only if an integer
$\Lambda_j$, read on a lift of the convergent denominator $q_j$, is not divisible by~$9$; inside a gap of length $\ge3$, $\nu_3(H_n)\ge2$. Whether $\Lambda_j\not\equiv0$
for \emph{every}~$j$ is decided by a finite automaton, built from the Frobenius $x\mapsto x^3$ and the functional equation~\eqref{G:eq:G}. This is new.
\end{itemize}

\medskip\noindent
\emph{Reach.} A computer search (Section~\ref{intro:search} of the introduction) tested $1064052$ polynomials (degree $d$ and $|c_i|\le C$, up to
$(d,C)=(1,10),\dots,(4,10),(5,6),(6,3),(7,2),(8,2),(9,1),(10,1)$) and kept $95888$ for which $H_n(G)\ne0$ for $n\le2000$ and some law is observed. The
theorems prove $H_n(G)\ne0$ for every $n\ge1$ for $94276$ of them: G1 proves the $88382$ polynomials with $H_n$ prime to~$3$
($42$ classes modulo~$3$), G3 the $1464$ with an exactly linear law at~$2$ ($1342$ of them also by G2), and G4 the laws at the prime $3$ of $4416$
polynomials. Section~\ref{G:sec:open} describes the other $1612$.

Section~\ref{G:sec:known} quotes the known results; Section~\ref{G:sec:tools} contains the elementary tools; Section~\ref{G:sec:cf} the continued fractions over~$\F_3$
and the key lemma at the gaps; Sections~\ref{G:sec:P}--\ref{G:sec:G4} the methods.

\section{Known results}\label{G:sec:known}

\begin{Lemma}[{\cite[Thm.~2.1]{p94}}]\label{G:lem:p94}
Let $K$ be a field and $F\in K[[x]]$. The integers $m\ge0$ with $H_m(F)\ne0$ are exactly the indices $s_j$ of the H-fraction of~$F$.
\end{Lemma}

\begin{Lemma}[{\cite[Thm.~1.1, case (i)]{p94}}]\label{G:lem:p94per}
Let $p$ be a prime and $F\in\F_p[[x]]$ with $A+BF+CF^2=0$, where $A,B,C\in\F_p[x]$, $B(0)\ne0$, $C(0)=0$ and $C\ne0$. Then the H-fraction of $F$ is ultimately
periodic.
\end{Lemma}

(Over a finite field, the ultimate periodicity of the continued fraction of a quadratic irrationality goes back to Artin~\cite{Artin}. In this part it is never
used as an assumption: for a given $\rho$ the periodicity is \emph{shown} by the computation, which finds a repeated state.)

The $0$-$1$ criterion of Guo, Han and Wu, used in Section~\ref{G:sec:A}, is Lemma~\ref{G:lem:crit}, and the formula of Heilermann for $J$-fractions is recalled
before~\eqref{G:eq:tails}. The known results on the nonvanishing of $H_n(G)$, which concern mostly the case $\deg\rho\le2$, are described in Remark~\ref{G:rem:Pknown}.

\section{Tools}\label{G:sec:tools}

\begin{Lemma}\label{G:lem:uniq}
Let $K$ be a field and $\sigma\in K[x]$ with $\sigma(0)=1$. Then $\prod_{k\ge0}\sigma(x^{3^k})$ is the only
$F\in K[[x]]$ with $F(0)=1$ and $F(x)=\sigma(x)F(x^3)$.
\end{Lemma}

\begin{proof}
If $F$ is another solution, $\Lambda=F/\prod_k\sigma(x^{3^k})$ satisfies $\Lambda(x)=\Lambda(x^3)$ and
$\Lambda(0)=1$. If $\Lambda\ne1$ and $m\ge1$ is the order of $\Lambda-1$, then $\Lambda(x^3)-1$ has order
$3m\ne m$, a contradiction.
\end{proof}

\begin{Lemma}\label{G:lem:digits}
If $\rho=1+c_1x+c_2x^2$, then $a_n=c_1^{\,s_1(n)}c_2^{\,s_2(n)}$ for every $n\ge0$.
\end{Lemma}

\begin{proof}
Expand $\prod_k(1+c_1x^{3^k}+c_2x^{2\cdot3^k})$: a term is the choice of $e_k\in\{0,1,2\}$ in each factor, it
contributes $c_1^{\#\{k:e_k=1\}}c_2^{\#\{k:e_k=2\}}x^{\sum_ke_k3^k}$, and the base-$3$ expansion is unique.
\end{proof}

For the reduction modulo~$2$ we use the criterion of~\cite{p113}.

\begin{Lemma}[{\cite[Thm.~1.5]{p113}}]\label{G:lem:crit}
Let $D=\sum d_ix^i\in\F_2[[x]]$. Then $H_k(D)=1$ for every $k\ge1$ if and only if $d_0=1$ and
$d_n=d_{2n+1}+d_{2n+2}$ for every $n\ge0$.
\end{Lemma}

\begin{Corollary}\label{G:cor:E}
Let $(\beta_n)_{n\ge0}$ be a sequence in $\F_2$, let $D=\sum_{m\ge0}(\beta_m+\beta_{m+2})x^m$ and
$$
E_n=\beta_n+\beta_{n+1}+\beta_{2n+1}+\beta_{2n+2}\qquad(n\ge0).
$$
Then $H_k(D)=1$ for every $k\ge1$ if and only if $E_n=1$ for every $n\ge0$.
\end{Corollary}

This is the $\pm1$ criterion \cite[Thm.~1.1]{p113} for the sequence $((-1)^{\beta_n})_n$, written additively.
It also follows at once from Lemma~\ref{G:lem:crit}: $d_0=\beta_0+\beta_2=E_0$ and
$d_n+d_{2n+1}+d_{2n+2}=E_n+E_{n+1}$, so the criterion says $E_0=1$ and $E_{n+1}=E_n$ for every~$n$.

The next lemma extends \cite[Lemma~3.4]{p113} (the case $t=1$, $\lambda=1$).

\begin{Lemma}\label{G:lem:lift}
Let $t\ge1$, let $\lambda$ be a unit of $\Z_2$, and let $(a_n)_{n\ge0}$ be a sequence in $\Z_2$ with
$a_n\equiv\lambda^n\pmod{2^t}$ for every~$n$. Define $\beta_n\in\Z_2$ by $a_n=\lambda^n(1+2^t\beta_n)$, and let
$D=\sum_{m\ge0}d_mx^m\in\F_2[[x]]$ with $d_m=\bar\beta_m+\bar\beta_{m+2}$. Then, for every $n\ge1$,
$$
H_n\bigl((a_n)\bigr)=\lambda^{n(n-1)}\,2^{\,t(n-1)}\,M_n\qquad\text{with }M_n\in\Z_2,\quad
M_n\equiv H_{n-1}(D)\pmod 2 .
$$
\end{Lemma}

\begin{proof}
Put $b_n=1+2^t\beta_n$. Taking out $\lambda^i$ from row~$i$ and $\lambda^j$ from column~$j$ gives
$H_n((a_n))=\lambda^{n(n-1)}H_n((b_n))$. In the matrix $(b_{i+j})_{0\le i,j<n}$ subtract from each column
$j\ge1$ the column $j-1$, starting with the last one. Column $j\ge1$ becomes $(2^te_{i+j-1})_i$ with
$e_m=\beta_{m+1}-\beta_m$, so $H_n((b_n))=2^{t(n-1)}M_n$, where $M_n$ is the determinant of the matrix with
first column $(b_i)_i$ and entries $e_{i+j-1}$ for $j\ge1$. Modulo~$2$ the first column is $(1,\dots,1)^T$.
Subtract from each row $i\ge1$ the row $i-1$, starting with the last one: modulo~$2$ the first column becomes
$(1,0,\dots,0)^T$, and for $i,j\ge1$ the entry becomes $e_{m+1}-e_m=\beta_{m+2}-2\beta_{m+1}+\beta_m\equiv
d_m$ with $m=(i-1)+(j-1)$. Hence $M_n\equiv H_{n-1}(D)\pmod2$.
\end{proof}

For the reduction modulo~$3$:

\begin{Lemma}[{see \cite[Thm.~1.1(iv)]{p94}}]\label{G:lem:sqrt}
In $\F_3[[x]]$, $\bar\rho\,\bar G^{\,2}=1$, that is $\bar G=\bar\rho^{-1/2}$.
\end{Lemma}

\begin{proof}
In characteristic~$3$, $\bar G(x^3)=\bar G(x)^3$, so \eqref{G:eq:G} gives $\bar G=\bar\rho\,\bar G^3$; as $\bar G(0)=1$, $\bar G$ is invertible, and $\bar\rho\bar G^2=1$.
\end{proof}

Finally, $J$-fractions. Over a field $K$, coefficients $u_j\in K$ $(j\ge1)$ and $v_j\in K^\times$ $(j\ge0)$
define a power series $F_0$, the $J$-fraction $v_0/(1+u_1x-v_1x^2/(1+u_2x-\cdots))$, and its tails $F_j$ satisfy
\begin{equation}\label{G:eq:tails}
F_j=\frac{v_j}{1+u_{j+1}x-x^2F_{j+1}}\qquad(j\ge0).
\end{equation}
A series has at most one $J$-fraction, and then $H_n(F_0)=\prod_{j=0}^{n-1}v_j^{\,n-j}$ (Heilermann; see
\cite[\S2]{p94}). Hence, if $(u_j,v_j)$ is periodic from the index $j_0$ on with
period~$\ell$, then $F_{j+\ell}=F_j$ for $j\ge j_0$, because both series have the same $J$-fraction.

\section{Continued fractions over \texorpdfstring{$\F_3$}{F3}, and the Hankel determinants modulo 9}\label{G:sec:cf}

\subsection{Notation}
Let $K=\F_3$ and $\cL=K((z^{-1}))$. For $0\ne w\in\cL$ let $\deg w$ be the largest $k$ with $[z^k]w\ne0$, and $|w|=3^{\deg w}$, $|0|=0$; this absolute
value is multiplicative and ultrametric. The \emph{polynomial part} $\lfloor w\rfloor\in K[z]$ is the sum of the terms $z^k$, $k\ge0$, of~$w$, and $\Res w$ is
the coefficient of~$z^{-1}$. For a power series $F=\sum_mF_mx^m$ (over $\Z$ or $K$) and a polynomial $Q=\sum_mQ_mz^m$ put
\begin{equation}\label{G:eq:pair}
L_F(Q)=\sum_{m\ge0}Q_mF_m,\qquad\text{so that}\qquad L_{F}(Q)=\Res\bigl(Q\,\hat F\bigr)\ \text{ over }K,\qquad \hat F=\sum_{m\ge0}F_mz^{-m-1} .
\end{equation}
Note that $\det\bigl(L_F(z^{i+l})\bigr)_{0\le i,l\le n-1}=H_n(F)$.

\subsection{Continued fractions}
Let $u\in\cL$ with $|u|<1$ and $u\notin K(z)$. Put $\zeta_1=1/u$, $a_j=\lfloor\zeta_j\rfloor$, $\zeta_{j+1}=1/(\zeta_j-a_j)$; then $\deg a_j\ge1$ and $u=[0;a_1,a_2,\dots]$.
With $p_{-1}=1$, $p_0=0$, $q_{-1}=0$, $q_0=1$, $p_j=a_jp_{j-1}+p_{j-2}$, $q_j=a_jq_{j-1}+q_{j-2}$, and $s_j=\deg q_j=\deg a_1+\cdots+\deg a_j$, one has, as for real
numbers, $p_jq_{j-1}-p_{j-1}q_j=\pm1$ and
\begin{equation}\label{G:eq:err}
e_j:=q_ju-p_j,\qquad |e_j|=3^{-s_{j+1}}\qquad(j\ge0).
\end{equation}
The \emph{gaps} are the integers $n$ with $s_j<n<s_{j+1}$ for some $j$; they exist after $s_j$ exactly when $d_{j+1}:=\deg a_{j+1}\ge2$.

\begin{Lemma}[best approximation]\label{G:lem:best}
Let $j\ge0$, $Q\in K[z]$ nonzero with $\deg Q<s_{j+1}$, and $P\in K[z]$. Then $|Qu-P|\ge3^{-s_{j+1}}$.
\end{Lemma}

\begin{proof}
Write $Q=\alpha q_j+\beta q_{j+1}$, $P=\alpha p_j+\beta p_{j+1}$ with $\alpha,\beta\in K[z]$ (the determinant is $\pm1$). If $\beta=0$, then $|Qu-P|=|\alpha e_j|\ge|e_j|$. If
$\beta\ne0$, then $|\alpha q_j|=|\beta q_{j+1}|$ (as $\deg Q<s_{j+1}$), so $\alpha\ne0$, $|\alpha e_j|=|\beta|3^{s_{j+1}-s_j}3^{-s_{j+1}}>|\beta e_{j+1}|$, and
$|Qu-P|=|\alpha e_j|\ge3^{-s_{j+1}}$.
\end{proof}

\begin{Lemma}\label{G:lem:hank3}
Let $F\in K[[x]]$ with $u=\hat F\notin K(z)$. Then $H_n(F)\ne0$ if and only if $n$ is one of the~$s_j$.
\end{Lemma}

\begin{proof}
$H_n(F)=0$ if and only if some nonzero $Q$ with $\deg Q<n$ has $L_F(z^iQ)=0$ for $0\le i<n$, that is $|Qu-\lfloor Qu\rfloor|\le3^{-n-1}$. Let $s_j<n\le s_{j+1}$.
If $n=s_{j+1}$ there is no such $Q$ by Lemma~\ref{G:lem:best}; if $n<s_{j+1}$, $Q=q_j$ works by~\eqref{G:eq:err}.
\end{proof}

\subsection{The determinants modulo 9 at a gap}

\begin{Lemma}[corank one]\label{G:lem:corank}
Let $A$ be a symmetric $n\times n$ matrix over $\Z_{(3)}$ whose reduction modulo~$3$ has rank~$n-\kappa$. Then $3^\kappa\mid\det A$. If $\kappa=1$ and
$w\in\Z_{(3)}^n$ reduces to a nonzero vector of the kernel of $\bar A$, then $\nu_3(\det A)=1$ if and only if $w^{\mathsf T}Aw\not\equiv0\pmod9$.
\end{Lemma}

\begin{proof}
There is $U\in GL_n(\Z_{(3)})$ such that the last $\kappa$ columns of $U$ reduce to a basis of $\ker\bar A$; then the last $\kappa$ columns of
$A'=U^{\mathsf T}AU$ are $\equiv0\pmod3$, and so are its last $\kappa$ rows, as $A'$ is symmetric; so $3^\kappa\mid\det A'=\pm\det A\cdot(\det U)^2$. If $\kappa=1$, take $w$ as the
last column of $U$ (possible, as $\bar w\ne0$). Write $A'=\begin{pmatrix}B&c\\c^{\mathsf T}&\lambda\end{pmatrix}$ with $\lambda=w^{\mathsf T}Aw$; $\bar B$ is invertible and
$c\equiv0\pmod3$, so $\det A'=\det B\,(\lambda-c^{\mathsf T}B^{-1}c)\equiv\det B\cdot\lambda\pmod9$, with $\det B$ a unit and $3\mid\lambda$.
\end{proof}

\begin{Lemma}[a gap modulo $9$]\label{G:lem:gap}
Let $F\in\Z[[x]]$, $u=\hat{\bar F}\notin K(z)$, and $j\ge0$ with $d=\deg a_{j+1}\ge2$. Let $Q\in\Z[z]$ with $\bar Q=q_j$ and $\deg Q\le s_j+d-2$, and put
$$
\Lambda_j=L_F(Q^2)=\sum_{i,l}Q_iQ_lF_{i+l}.
$$
Then $3\mid\Lambda_j$, the class of $\Lambda_j$ modulo $9$ does not depend on the choice of~$Q$, and, with $s=s_j$:
\begin{enumerate}
\item[(i)] $\nu_3(H_{s+r}(F))\ge\min(r,d-r)$ for $1\le r\le d-1$; in particular $\nu_3(H_{s+r}(F))\ge2$ for $2\le r\le d-2$;
\item[(ii)] for $r=1$ and for $r=d-1$: $\nu_3(H_{s+r}(F))=1$ if and only if $\Lambda_j\not\equiv0\pmod9$.
\end{enumerate}
\end{Lemma}

\begin{proof}
\emph{The class of $\Lambda_j$.} Modulo~$3$, $\Lambda_j\equiv\Res(q_j^2u)=\Res(q_jp_j)+\Res(q_je_j)=\Res(q_je_j)=0$, since $\deg(q_je_j)=-d\le-2$. If $Q'=Q+3T$ with
$\deg T\le s+d-2$, then $\Lambda'-\Lambda=6L_F(QT)+9L_F(T^2)$, and $L_F(QT)\equiv\Res(\bar Tq_ju)=\Res(\bar Te_j)=0\pmod3$, as $\deg(\bar Te_j)\le-2$.

\emph{A basis.} Let $n=s+r$. For $k<j$ and $0\le a<d_{k+1}$ let $Q_k\in\Z[z]$ be a lift of $q_k$ of the same degree, and take the polynomials $z^aQ_k$ $(k<j$,
$a<d_{k+1})$ and $z^aQ$ $(0\le a<r)$; we may take $\deg Q=s$. Their degrees are $0,1,\dots,n-1$, once each (as $s_{k+1}=s_k+d_{k+1}$), and their leading coefficients
are units. So the matrix $A=\bigl(L_F(gh)\bigr)_{g,h}$ is $T(L_F(z^{i+l}))T^{\mathsf T}$ with $T$ triangular with unit diagonal, and $\det A=\epsilon H_n(F)$ with $\epsilon$ a unit.

\emph{The reduction of $A$ modulo~$3$.} By~\eqref{G:eq:pair}, $\bar A$ has the entries $\Res(\bar g\bar h u)$. For $k<k'\le j$ and $a<d_{k+1}$, $b<d_{k'+1}$ (or
$b<r$ if $k'=j$): $\Res(z^{a+b}q_kq_{k'}u)=\Res(z^{a+b}q_ke_{k'})$, and $\deg(z^{a+b}q_ke_{k'})\le(d_{k+1}-1)+(d_{k'+1}-1)+s_k-s_{k'+1}\le-2$, so this is~$0$. For
$k=k'$ the entry is $\Res(z^{a+b}\omega_k)$ with $\omega_k=q_ke_k$, $\deg\omega_k=-d_{k+1}$: it is $0$ for $a+b\le d_{k+1}-2$ and a unit for $a+b=d_{k+1}-1$.
So $\bar A$ is block diagonal; the block of $k<j$ is invertible (triangular with respect to the anti-diagonal), and the block of $Q$ is the $r\times r$ Hankel
matrix $(h_{a+b})$ with $h_m=0$ for $m\le d-2$ and $h_{d-1}\ne0$. Its row $a$ is zero for $a<d-r$, and the rows $a\ge d-r$ are independent; so its corank is
$\min(r,d-r)$, and Lemma~\ref{G:lem:corank} gives~(i).

\emph{Corank one.} For $r=1$ and $r=d-1$ the corank is $1$, and the kernel of $\bar A$ is spanned by the basis vector of $Q$ itself ($a=0$): for $r=1$ the block is
$(h_0)=(0)$, and for $r=d-1$ the row $a=0$ of the block is zero. Lemma~\ref{G:lem:corank} with $w$ this vector gives $w^{\mathsf T}Aw=L_F(Q^2)=\Lambda_j$, hence~(ii).
\end{proof}

For $d=2$ the gap is the single integer $s+1$; for $d=3$ it is $\{s+1,s+2\}$ and both are decided by the same~$\Lambda_j$.

\section{Method G1 (P): a periodic \texorpdfstring{$J$}{J}-fraction modulo 3}\label{G:sec:P}

\emph{This method is proper to $b=3$.} For $b=2$ the reduction $\bar G=1/\bar\rho$ is rational, so
$H_n(G)$ is even for all large~$n$ and nothing of this kind is possible at $p=b$. For $b=3$,
Lemma~\ref{G:lem:sqrt} makes $\bar G$ a quadratic irrationality whenever $\bar\rho$ is not a square.

\begin{MTheorem}\label{G:th:P}
Let $f=G$, and suppose that $\bar f\in\F_3[[x]]$ is a $J$-fraction, that is, $\bar f=F_0$ for
series $F_j$ satisfying~\eqref{G:eq:tails} with $u_j\in\F_3$ and $v_j\in\F_3^\times$. Then
$$
H_n(f)\equiv\prod_{j=0}^{n-1}v_j^{\,n-j}\not\equiv0\pmod3\qquad(n\ge1);
$$
in particular $H_n(f)\ne0$. The hypothesis depends only on $\rho$ modulo~$3$, so it holds either for the whole
class of $\rho$ modulo~$3$ or for no member of it. If $\bar\rho$ is not a square, the $H$-fraction of $\bar f$
is ultimately periodic, and whether the hypothesis holds is decided by a finite computation.
\end{MTheorem}

\begin{proof}
Reduction modulo~$3$ commutes with determinants, so $H_n(f)\bmod3=H_n(\bar f)$, which is given by
Heilermann's formula. By Lemma~\ref{G:lem:sqrt}, $\bar G=\bar\rho^{-1/2}$,
so $\bar f$ depends only on~$\bar\rho$. The integers $n$ with $H_n(\bar f)\ne0$ are the degrees of the denominators of the
convergents of $F(z)=\sum_m\bar f_mz^{-m-1}\in\F_3((1/z))$ \cite[Thm.~2.1]{p94}, so $\bar f$ has a $J$-fraction
if and only if every partial quotient of $F$ has degree~$1$. If $\bar\rho$ is not a square, $F$ is a quadratic
irrationality over $\F_3(z)$, since $\bar\rho\,\bar G^2=1$. Its continued fraction runs through states $(P,Q)$
of bounded degree over the finite field $\F_3$, so it is ultimately periodic, and a repeated state proves the
periodicity (\cite{Artin}; function \texttt{quad\_period} of the program \texttt{cf3.sage}).
\end{proof}

The class of the first example is known for $\deg\rho\le2$ (Remark~\ref{G:rem:Pknown}); the second example is new. Their $J$-fractions are proved by hand.

\begin{Example}\label{G:ex:P1}
$\rho\equiv1+x^2\pmod3$, $f=G$; for instance $\rho=1+x^2$ or $\rho=1+3x+4x^2+3x^5$. Let $T\in\F_3[[x]]$ be the
series defined by $T=1/(1+x^2T)$. We claim that
\begin{equation}\label{G:eq:P1}
\bar G=\frac1{1-x^2T},\qquad T=\frac1{1+x^2T},
\end{equation}
so that the $J$-fraction of $\bar G$ has $u_j=0$ for all~$j$ and $v_0=v_1=1$, $v_j=-1$ $(j\ge2)$: indeed
$F_1=T$, and $F_j=-T=-1/(1-x^2(-T))$ for $j\ge2$. Hence
$$
H_n(G)\equiv(-1)^{(n-1)(n-2)/2}\pmod 3\qquad(n\ge1).
$$
\emph{Proof of~\eqref{G:eq:P1}.} From $T(1+x^2T)=1$ we get $x^2T^2=1-T$, so in characteristic~$3$
$$
(1-x^2T)^2=1-2x^2T+x^2\cdot x^2T^2=1+x^2T+x^2(1-T)=1+x^2=\bar\rho .
$$
Thus $Y=1/(1-x^2T)$ satisfies $\bar\rho Y^2=1=\bar\rho\bar G^{\,2}$. The only solutions of $Y^2=1/\bar\rho$ in
$\F_3[[x]]$ are $\pm\bar G$, distinguished by the constant term; both $Y$ and $\bar G$ have constant term~$1$,
so $Y=\bar G$. For $\rho=1+x^2$ the determinants $H_1,\dots,H_8$ are $1,1,-1,-1,-2,4,-4,2$, which are
$\equiv1,1,2,2,1,1,2,2\pmod3$.
\end{Example}

\begin{Example}\label{G:ex:P2}
$\rho\equiv1+x^2+x^3\pmod3$, $f=G$; for instance $\rho=1+x^2+x^3$ or $\rho=1+4x^2-2x^3$. The $J$-fraction of
$\bar G$ has $u_1=0$, $v_0=v_1=1$, $u_2=-1$, and from $j=2$ on it is periodic of period~$3$:
\begin{equation}\label{G:eq:P2data}
(v_j,u_{j+1})=(1,-1),\ (-1,0),\ (-1,-1)\qquad\text{for } j\equiv2,\,0,\,1\pmod 3,\ j\ge2 .
\end{equation}
Hence $v_0,v_1,v_2,\ldots=1,1,1,-1,-1,1,-1,-1,1,\ldots$, and, with $P_m=\prod_{j\le m}v_j$, which equals $-1$
exactly when $m\ge3$ and $3\mid m$, $H_n=\prod_{m=1}^{n-1}P_m$ gives
$$
H_n(G)\equiv(-1)^{\lfloor(n-1)/3\rfloor}\pmod 3\qquad(n\ge1).
$$
\emph{Proof.} Let $(F_j)$ be the series of the $J$-fraction with these data, and put $W=x^2F_2$. By
periodicity $F_5=F_2$, so
$$
F_4=\frac{-1}{1-x-W},\qquad F_3=\frac{-1}{1-x^2F_4}=-\frac{1-x-W}{(1+x)^2-W},\qquad
F_2=\frac1{1-x-x^2F_3},
$$
where we used $1-x+x^2=(1+x)^2$ in characteristic~$3$. Clearing denominators in the last identity, and using
$1-x+2x^2=1-x-x^2$ and $(1-x)(1-x-x^2)+x^2=1+x+x^2+x^3=(1+x)(1+x^2)$, we get
$(1+x)^2W^2-(1+x)(1+x^2)W+x^2(1+x)^2=0$, that is
\begin{equation}\label{G:eq:P2quad}
(1+x)W^2-(1+x^2)W+x^2(1+x)=0 .
\end{equation}
Next $F_1=1/(1-x-W)$ and $F_0=1/(1-x^2F_1)=(1-x-W)/(1-x-x^2-W)$. Put $a=W+x-1$, so that $F_0=a/(a+x^2)$. In
characteristic~$3$,
$$
(a+x^2)^2-\bar\rho\,a^2=-x^2\bigl((1+x)a^2+a-x^2\bigr),
$$
and expanding $(1+x)a^2+a-x^2$ in $W$ gives exactly the left-hand side of~\eqref{G:eq:P2quad}, which is~$0$. Hence
$\bar\rho F_0^2=1$, and $F_0=\bar G$ as in Example~\ref{G:ex:P1}. For $\rho=1+x^2+x^3$ the determinants
$H_1,\dots,H_8$ are $1,1,-2,-1,-1,14,-17,22$, which are $\equiv1,1,1,2,2,2,1,1\pmod3$.
\end{Example}

The same $\rho=1+x^2+x^3$ is the smallest member of the family of Corollary~\ref{K:cor:L} of Part~K, for the other series
$f=xG$. There $3\mid H_n$ for one third of the~$n$, and Method~P cannot be used.

\begin{Remark}\label{G:rem:Pknown}
\emph{For $\deg\rho\le2$, the conclusion of Theorem~\ref{G:th:P} is not new.} Let $\rho=1+ux+vx^2$ with $u,v\in\Z$. Badziahin and Eggins \cite[Thm.~1.1]{BE22} gave, for every
prime $p\ge3$, a list of congruences on $(u,v)$ modulo~$p$, each of which implies that all the partial quotients of the continued fraction of $z^{-1}G(z^{-1})$ over~$\Q$
are linear, that is, $H_n(G)\ne0$ for every $n\ge1$. In their proof the coefficients of the $J$-fraction are units at~$p$, so that $H_n(G)$ is prime to~$p$. For $p=3$
one of these congruences holds if and only if $(u,v)\not\equiv(0,0),(1,1),(2,1)\pmod3$, that is, if and only if $\bar\rho$ is not a square in $\F_3[x]$. So all the
polynomials of degree at most~$2$ to which Theorem~\ref{G:th:P} applies are covered by~\cite{BE22}; the polynomials of degree at least~$3$ are not.

There are other results for $\rho=1+ux+vx^2$. Badziahin \cite[Thms.~1.7 and~1.8]{Bad} proved $H_n(G)\ne0$ for every $n\ge1$ when exactly one of $u$, $v$ is~$0$, and when $u^2\ge6$ and
$v\ge\max(3u^2-1,2u^2+8)$. He also found the exceptions $(u,v)=(u,u^2)$, $(\pm s^3,-s^2(s^2+1))$ and $(\pm2,1)$, for which some $H_n(G)$ vanishes \cite[Thm.~1.9]{Bad}, and conjectured
that there are no others with $u,v\in\Z$ \cite[Conj.~A]{Bad}. For an arbitrary~$\rho$ with $G$ not rational modulo~$3$, Bugeaud, Han, Wen and Yao \cite[Thm.~2.5]{BHWY} proved that the numbers $G(1/a)$, $a\ge2$ an integer with
$\rho(a^{-3^k})\ne0$ for every $k\ge0$, have irrationality exponent~$2$; this does not need, and does not give, the nonvanishing of all the $H_n(G)$.

Two classes were known earlier, each through one member: $\bar\rho=1-x$ \cite[Thm.~1.3]{p84} and
$\bar\rho=1-x-x^2$ \cite[Thm.~2.7]{p84}. Theorem~\ref{G:th:P} turns each into a statement about every $\rho$ of the class.
The class $\bar\rho=1+x+x^3$ contains the generalized Stern sequence $\rho=1+x+x^3$.
The classes settled in the search are counted in Section~\ref{G:sec:open}. The class $1+x$ is the class $1-x$ after $x\mapsto-x$, which leaves $H_n(G)$
unchanged since $3^k$ is odd.
\end{Remark}

\section{Method G2 (A): odd coefficients and the derived sequence}\label{G:sec:A}

\emph{This is the method of the derived sequence of base two}, which proves the case $c_1$ odd of Theorem~A1. For $b=2$ it needs $\bar\rho=1+x$; for $b=3$ the
corresponding condition is $\bar\rho=1+x+x^2$, the polynomial for which all the coefficients of $G$ are odd.
Lemma~\ref{G:lem:lift} (with $t=1$, $\lambda=1$) is used unchanged. What does \emph{not} survive is the collapse
of the criterion (the collapse lemma of case~A): it needs a Mahler equation in $x^2$, while $G$ satisfies one in~$x^3$. It is replaced by
the digit computation \eqref{G:eq:Erec} below.

\begin{MTheorem}\label{G:th:A}
Let $c_1$ and $c_2$ be odd and $c_3,\dots,c_r$ even. Then $\nu_2(H_n(G))\ge n-1$ for every $n\ge1$, and
\begin{equation}\label{G:eq:congA}
\nu_2\bigl(H_n(G)\bigr)=n-1\ \text{ for every }n\ge1
\iff
\begin{cases}
c_2\equiv3\pmod4,\\
c_i\equiv0\pmod4\quad(i\ge3).
\end{cases}
\end{equation}
Under these congruences $H_n(G)\ne0$ for every $n\ge1$.
\end{MTheorem}

\begin{proof}
\emph{All the $a_n$ are odd.} In $\F_2[[x]]$, $(1+x+x^2)/(1+x^3)=1/(1+x)$, so $1/(1+x)$ satisfies
$F=\bar\rho F(x^3)$; by Lemma~\ref{G:lem:uniq}, $\bar G=1/(1+x)$.

\emph{Reduction.} Apply Lemma~\ref{G:lem:lift} with $t=1$ and $\lambda=c_1$ (any odd $a_n$ is $\equiv\lambda^n$
modulo~$2$). This gives $\nu_2(H_n(G))\ge n-1$, with equality for every $n\ge1$ if and only if $H_k(D)=1$ for
every $k\ge1$, where $D$ is built from $\bar\beta_n$, and $a_n=c_1^n(1+2\beta_n)$. By Corollary~\ref{G:cor:E}, this
holds if and only if $E_n=1$ for every~$n$. We now compute $\bar\beta_n$, which depends on $a_n$ modulo~$4$.

\emph{A recurrence modulo~$4$.} Let $\sigma_i\in\F_2$ be the class of $c_i/2$ $(i\ge3)$, and for $j\in\{0,1,2\}$
and $m\ge0$ let $\tau_j(m)=\sum_{k=1}^{m}\sigma_{3k+j}$. Taking $[x^{3m+j}]$ in $G=\rho(x)G(x^3)$,
$$
a_{3m+j}=c_ja_m+\sum_{k=1}^{m}c_{3k+j}\,a_{m-k}\equiv c_ja_m+2\tau_j(m)\pmod4,
$$
because $c_ia\equiv c_i\pmod4$ when $c_i$ is even and $a$ is odd. Let $\gamma\in\F_2$ be the class of
$(c_2-1)/2$. As $c_1^2\equiv1\pmod 8$, we have $c_j\equiv c_1^{\,j}(1+2\gamma[j=2])\pmod4$ for $j=0,1,2$, and
$c_1^{3m+j}\equiv c_1^{m+j}\pmod 8$. Dividing by the unit $c_1^{m+j}$ gives
$1+2\beta_{3m+j}\equiv(1+2\gamma[j=2])(1+2\beta_m)+2\tau_j(m)\pmod4$, that is
\begin{equation}\label{G:eq:betaA}
\bar\beta_{3m+j}=\bar\beta_m+\gamma\,[j=2]+\tau_j(m)\qquad(m\ge0,\ j=0,1,2).
\end{equation}

\emph{The digit computation.} By~\eqref{G:eq:betaA}, with $6m+1=3(2m)+1$, $6m+2=3(2m)+2$, $6m+3=3(2m+1)$, and so on,
\begin{equation}\label{G:eq:Erec}
E_{3m}=\gamma+B_0(m),\qquad E_{3m+1}=\gamma+B_1(m),\qquad E_{3m+2}=E_m+B_2(m),
\end{equation}
where
\begin{align*}
B_0(m)&=\tau_0(m)+\tau_1(m)+\tau_1(2m)+\tau_2(2m),\\
B_1(m)&=\tau_1(m)+\tau_2(m)+\tau_0(2m+1)+\tau_1(2m+1),\\
B_2(m)&=\tau_2(m)+\tau_0(m+1)+\tau_2(2m+1)+\tau_0(2m+2).
\end{align*}
For instance $E_{3m}=(\bar\beta_m+\tau_0(m))+(\bar\beta_m+\tau_1(m))+(\bar\beta_{2m}+\tau_1(2m))
+(\bar\beta_{2m}+\gamma+\tau_2(2m))$; the other two are similar, the terms $\bar\beta$ cancelling in pairs
except for $\bar\beta_m+\bar\beta_{m+1}+\bar\beta_{2m+1}+\bar\beta_{2m+2}=E_m$ in the third.

\emph{Sufficiency.} If $c_2\equiv3\pmod 4$ and all $c_i\equiv0\pmod4$ $(i\ge3)$, then $\gamma=1$ and
$B_0=B_1=B_2=0$, so $E_{3m}=E_{3m+1}=1$ and $E_{3m+2}=E_m$. By induction on~$n$, $E_n=1$ for all~$n$.

\emph{Necessity.} Suppose $E_n=1$ for all $n$. As $\tau_j(0)=0$, $E_0=\gamma$, so $\gamma=1$, i.e.
$c_2\equiv3\pmod4$; then \eqref{G:eq:Erec} gives $B_0(m)=B_1(m)=B_2(m)=0$ for every $m\ge0$. Put
$\theta_k=\sigma_k+\sigma_{k+1}$ $(k\ge3)$. The differences $B_j(m)-B_j(m-1)$, $m\ge1$, are
\begin{align*}
&\sigma_{3m}+\sigma_{3m+1}+\sigma_{6m-2}+\sigma_{6m+1}+\sigma_{6m-1}+\sigma_{6m+2},\\
&\sigma_{3m+1}+\sigma_{3m+2}+\sigma_{6m}+\sigma_{6m+3}+\sigma_{6m+1}+\sigma_{6m+4},\\
&\sigma_{3m+2}+\sigma_{3m+3}+\sigma_{6m+2}+\sigma_{6m+5}+\sigma_{6m+3}+\sigma_{6m+6},
\end{align*}
which all have the form $\theta_k+\theta_{2k-2}+\theta_{2k+1}$, with $k=3m$, $3m+1$, $3m+2$. Hence
$$
\theta_k=\theta_{2k-2}+\theta_{2k+1}\qquad(k\ge3).
$$
If some $\theta_k$ with $k\ge3$ were $1$, let $K$ be the largest such $k$ (there is one, since $\sigma_i=0$ for
$i>r$). As $2K-2>K$, the relation at $k=K$ gives $\theta_K=0$, a contradiction. So $\theta_k=0$ for all
$k\ge3$, i.e. $\sigma_3=\sigma_4=\cdots$, and these are $0$ since $\sigma_i=0$ for $i>r$. This is
$c_i\equiv0\pmod4$ for $i\ge3$.
\end{proof}

\begin{Example}[$F_3$]\label{G:ex:A1}
$\rho=1-x-x^2$, $G=\sum_n(-1)^{s_1(n)+s_2(n)}x^n$. Here $c_2=-1\equiv3\pmod 4$, so $\nu_2(H_n(G))=n-1$ for
every $n\ge1$: $G$ is apwenian. This is the theorem of~\cite{p93}; it is also the case $p=3$ of
\cite[Section~5]{p113}, which says that for $\pm1$ coefficients the only condition is $c_2=-1$. The
determinants $H_1,\dots,H_7$ are $1,\,-2,\,-4,\,8,\,16,\,-32,\,-64$.
\end{Example}

\begin{Example}\label{G:ex:A2}
$\rho=1+3x+3x^2$, $G=\sum_n3^{s_1(n)+s_2(n)}x^n=1+3x+3x^2+3x^3+9x^4+9x^5+3x^6+\cdots$. Here $c_2=3$, so
$\nu_2(H_n(G))=n-1$ for every $n\ge1$. This is a base-$3$ analogue of the Thue--Morse sequence at $p=2$. The reason is that $G\equiv F_3\pmod 4$,
and the law depends only on $G$ modulo~$4$. The determinants $H_1,\dots,H_6$ are
$1$, $-6=-2\cdot3$, $-36=-2^2\cdot9$, $216=2^3\cdot27$, $6480=2^4\cdot405$, $-163296=-2^5\cdot5103$.
\end{Example}

\begin{Remark}
The congruence on the $c_i$, $i\ge3$, cannot be weakened. For $\rho=1+x-x^2+2x^3$ the valuations are
$0,1,4,\dots$, and for $\rho=1+x-x^2+2x^3+2x^4$ (where $c_3\equiv c_4\pmod4$, the condition of base two) they
are $0,1,2,3,8,\dots$. For base two the condition pairs the coefficients two by two; for base three it kills
them all.
\end{Remark}

\section{Method G3 (F): every slope}\label{G:sec:F}

\emph{This is the method of Theorems~A1 and~A2 of base two} (grafting first, criterion second): there, one grafting step shows that the series is
congruent to $1/(1-c_1x)$ modulo $2^t$, and the slope $t$ is read off~$\rho$. For $b=3$ the same holds with
$\bar\rho=1+x+x^2$ (Remark~\ref{G:rem:graftF}), but the criterion step does not collapse, and we replace it by the
digit computation of Section~\ref{G:sec:A}. Put
$$
t=\nu_2(c_2-c_1^{\,2}),\qquad t_2=\nu_2(c_1^{\,2}-1)\in\{3,4,\dots\}\cup\{\infty\}.
$$

\begin{MTheorem}\label{G:th:F}
Let $c_1$ and $c_2$ be odd, $c_2\ne c_1^2$, and $c_i\equiv0\pmod{2^{t+1}}$ for every $i\ge3$. Then
$$
\nu_2\bigl(H_n(G)\bigr)=t(n-1)\ \text{ for every }n\ge1\iff t\le t_2 .
$$
In particular, if $t\le3$ the law holds, and then $H_n(G)\ne0$ for every $n\ge1$.
\end{MTheorem}

Equivalently, the conditions of the law are $c_1^2\equiv c_2\equiv1\pmod{2^t}$ and
$c_2\not\equiv c_1^2\pmod{2^{t+1}}$.

\begin{proof}
\emph{Reduction to degree~$2$.} Let $\rho_2=1+c_1x+c_2x^2$ and $G_2$ its product. Since
$\rho\equiv\rho_2\pmod{2^{t+1}}$, every factor of~\eqref{G:eq:G} is congruent to the corresponding factor of
$G_2$, so $a_n\equiv c_1^{\,s_1(n)}c_2^{\,s_2(n)}\pmod{2^{t+1}}$ by Lemma~\ref{G:lem:digits}. Write
$$
N(n)=\frac{n-s_1(n)-2s_2(n)}2=\sum_{i}d_i\frac{3^i-1}2\in\Z_{\ge0},\qquad\text{where }n=\sum_id_i3^i .
$$
Then $c_1^{\,s_1(n)}c_2^{\,s_2(n)}=c_1^{\,n}\kappa^{s_2(n)}\mu^{N(n)}$ with $\kappa=c_2c_1^{-2}$ and
$\mu=c_1^{-2}$, units of $\Z_2$ with $\nu_2(\kappa-1)=t$ and $\nu_2(\mu-1)=t_2$. Moreover
\begin{equation}\label{G:eq:digitsN}
s_2(3m+j)=s_2(m)+[j=2],\qquad N(3m+j)=N(m)+m\qquad(j=0,1,2),
\end{equation}
the second because $j-[j=1]-2[j=2]=0$.

\emph{Case $t\le t_2$.} Write $\kappa=1+2^t\nu$, $\nu$ odd, and $\mu=1+2^t\nu'$, $\nu'\in\Z_2$. Since
$2t\ge t+1$, $\kappa^s\mu^N\equiv1+2^t(s\nu+N\nu')\pmod{2^{t+1}}$. So $a_n\equiv c_1^n\pmod{2^t}$, and
Lemma~\ref{G:lem:lift} with $\lambda=c_1$ applies, with
$\bar\beta_n=s_2(n)+\varepsilon N(n)$, where $\varepsilon$ is the class of~$\nu'$. Then
$H_n(G)=c_1^{n(n-1)}2^{t(n-1)}M_n$ with $M_n\equiv H_{n-1}(D)$, and by Corollary~\ref{G:cor:E} it suffices to show
that $E_n=1$ for every~$n$. By~\eqref{G:eq:digitsN}, $\bar\beta_{3m+j}=\bar\beta_m+\varepsilon m+[j=2]$, hence
\begin{align*}
E_{3m}&=(\bar\beta_m+\varepsilon m)+(\bar\beta_m+\varepsilon m)+\bar\beta_{2m}+(\bar\beta_{2m}+1)=1,\\
E_{3m+1}&=(\bar\beta_m+\varepsilon m)+(\bar\beta_m+\varepsilon m+1)
         +(\bar\beta_{2m+1}+\varepsilon)+(\bar\beta_{2m+1}+\varepsilon)=1,\\
E_{3m+2}&=E_m+\varepsilon\bigl(m+(m+1)+(2m+1)+(2m+2)\bigr)+1+1=E_m ,
\end{align*}
using $\varepsilon\cdot2m=0$ in $\F_2$. By induction $E_n=1$ for every $n$, and $M_n$ is odd.

\emph{Case $t>t_2$.} Now $a_n\equiv c_1^n\pmod{2^{t_2}}$, since $\kappa\equiv1\pmod{2^{t_2+1}}$; apply
Lemma~\ref{G:lem:lift} with $t_2$ in place of~$t$: here $\bar\beta_n=N(n)$, because $\nu_2(\mu-1)=t_2$ exactly. The
first values are $N(0)=N(1)=N(2)=0$ and $N(3)=N(4)=1$, so $d_0=0$ and $d_1=d_2=1$, and
$H_2(D)=d_0d_2-d_1^2=1$. Hence $\nu_2(H_3(G))=2t_2<2t$, and the law fails at $n=3$.
\end{proof}

\begin{Remark}\label{G:rem:graftF}
In the language of Theorems~A1 and~A2: grafting gives $G=1/(1-c_1x-x^2f_1)$ and
$f_1=P/\rho+(x^4/\rho)f_1(x^3)$ with
$P=(c_2-c_1^2)+c_1(1-c_2)x$ when $\deg\rho=2$. Its $2$-content is $2^{\min(t,\nu_2(c_2-1))}$; and $t\le t_2$ is
the same as $\nu_2(c_2-1)\ge t$. So the law holds exactly when the content of $f_1$ equals $\nu_2(H_2)$.
\end{Remark}

\begin{Example}[every slope]\label{G:ex:F1}
$\rho=1+x+(1+2^t)x^2$ with $t\ge1$. Here $c_1=1$, so $t_2=\infty$, and $\nu_2(c_2-c_1^2)=t$. Hence
$\nu_2(H_n(G))=t(n-1)$ for every $n\ge1$ and every $t\ge1$. For $t=1$, $\rho=1+x+3x^2$ (also covered by
Theorem~\ref{G:th:A}), and $H_1,\dots,H_6$ are $1$, $2$, $-20$, $-40$, $-176$, $7328=2^5\cdot229$. For $t=2$,
$\rho=1+x+5x^2$, and $H_1,\dots,H_6$ are $1$, $4$, $-112=-2^4\cdot7$, $-448=-2^6\cdot7$,
$-7424=-2^8\cdot29$, $1137664=2^{10}\cdot1111$. As $1+x+5x^2\equiv1+x+2x^2\pmod 3$, this $\rho$ is also in a
class of Method~P (Remark~\ref{G:rem:Pknown}): its Hankel determinants are prime to~$3$, so there are two
proofs that $H_n\ne0$.
\end{Example}

\begin{Example}\label{G:ex:F2}
$\rho=1+9x-3x^2$: $c_2-c_1^2=-84$, $t=2$, and $c_1^2-1=80$, $t_2=4$. So $\nu_2(H_n(G))=2(n-1)$ for every
$n\ge1$. The determinants $H_1,\dots,H_5$ are $1$, $-84=-2^2\cdot21$, $-7344=-2^4\cdot459$,
$616896=2^6\cdot9639$, $4303031040=2^8\cdot16808715$. By contrast, for $\rho=1+3x+25x^2$ one has $t=4>t_2=3$,
and the valuations are $0,4,6,10,16,\dots$: the law fails at $n=3$, as the proof predicts ($2t_2=6$).
\end{Example}

\section{Method G4: the prime 3 at the gaps}\label{G:sec:G4}

Let $\rho\in\Z[x]$ with $\rho(0)=1$, and suppose that $\bar\rho\in\F_3[x]$ is not a square. By Lemma~\ref{G:lem:sqrt}, $\bar G^2=1/\bar\rho$, so
$u=\hat{\bar G}=\sum_m\bar a_mz^{-m-1}$ satisfies $u^2=z^{-2}/\bar\rho(1/z)$: it is a quadratic irrationality (not rational, as $\bar\rho$ is not a square), with
$|u|=3^{-1}$. Let $u=[0;a_1,a_2,\dots]$, with $p_j,q_j,s_j,d_j$ as in Section~\ref{G:sec:cf}, and for $j\ge0$ with $d_{j+1}\ge2$ let $\Lambda_j=L_G(Q_j^2)$, where $Q_j$
is a lift of $q_j$ of degree $s_j$. By Lemma~\ref{G:lem:gap}, $\Lambda_j\bmod9$ is well defined and divisible by~$3$.

Suppose the continued fraction is periodic from the index $j_0$ on, with period $\ell$: $a_{i+\ell}=a_i$ for $i>j_0$. Let
$M=\prod_{i=j_0+1}^{j_0+\ell}\begin{pmatrix}a_i&1\\1&0\end{pmatrix}$, $\tau=\operatorname{tr}M$, $\delta=\det M=(-1)^\ell$, and define $\alpha_k,\beta_k\in K[z]$ by
$M^k=\alpha_kM+\beta_kI$ (Cayley--Hamilton: $\alpha_0=0$, $\beta_0=1$, $\alpha_{k+1}=\tau\alpha_k+\beta_k$, $\beta_{k+1}=-\delta\alpha_k$). Let $A_k,B_k\in\Z[z]$ be
defined by $A_0=0$, $B_0=1$ and, for $k\ge0$ and $e\in\{0,1,2\}$,
\begin{equation}\label{G:eq:G4rec}
A_{3k+e}=A_k(z^3)\,\hat\alpha_{3+e}+B_k(z^3)\,\hat\alpha_e,\qquad B_{3k+e}=A_k(z^3)\,\hat\beta_{3+e}+B_k(z^3)\,\hat\beta_e,
\end{equation}
where $\hat\alpha_m,\hat\beta_m$ are the lifts of $\alpha_m,\beta_m$ with coefficients in $\{-1,0,1\}$. (For $k=0$ this is consistent: $A_e=\hat\alpha_e$, $B_e=\hat\beta_e$.)
Let $W=\{t\in\Z:\ t_-\le t\le t_+\}$ with $t_-=-\lfloor r/2\rfloor-2$ and $t_+$ larger than half the degree of every product of two of the $\hat\alpha_{m},\hat\beta_m$
$(m\le5)$ and than the degrees of the polynomials $X$ below, and put
$$
V_k=\Bigl(L_G(z^tA_k^2),\ L_G(z^tA_kB_k),\ L_G(z^tB_k^2)\Bigr)_{t\in W}\in(\Z/9\Z)^{3|W|},
$$
where $L_G(z^tF)=\sum_mF_m\,a_{m+t}$ with $a_{m}=0$ for $m<0$. For each $c$ with $j_0\le c<j_0+\ell$ and $d_{c+1}\ge2$ (a \emph{gap class}) let $\hat Q_c,\hat Q_{c+\ell}$ be
the lifts of $q_c,q_{c+\ell}$ with coefficients in $\{-1,0,1\}$, and let $\varphi_c$ be the linear form
$$
\varphi_c(V_k)=L_G\bigl(A_k^2\,\hat Q_{c+\ell}^2\bigr)+2L_G\bigl(A_kB_k\,\hat Q_{c+\ell}\hat Q_c\bigr)+L_G\bigl(B_k^2\,\hat Q_c^2\bigr)\bmod9,
$$
which is a linear combination of the coordinates of $V_k$ (expand $X=\hat Q_{c+\ell}^2,\ \hat Q_{c+\ell}\hat Q_c,\ \hat Q_c^2$ in powers of~$z$).

\begin{MTheorem}\label{G:th:G4}
Let $\rho\in\Z[x]$, $\rho(0)=1$, with $\bar\rho$ not a square modulo~$3$, and let $u$, $a_j$, $s_j$, $\Lambda_j$ be as above.
\begin{enumerate}
\item[(i)] $3\nmid H_n(G)$ if and only if $n$ is one of the $s_j$.
\item[(ii)] Let $j\ge0$ with $d=d_{j+1}\ge2$. Then $\nu_3(H_{s_j+r}(G))\ge2$ for $2\le r\le d-2$, and for $r\in\{1,d-1\}$:
$\nu_3(H_{s_j+r}(G))=1$ if and only if $\Lambda_j\not\equiv0\pmod9$.
\item[(iii)] The law
\begin{equation}\label{G:eq:G4law}
\nu_3\bigl(H_n(G)\bigr)=[\,n\text{ is a gap}\,]\qquad(n\ge1)
\end{equation}
holds if and only if $d_j\le3$ for every $j\ge1$ and $\Lambda_j\not\equiv0\pmod9$ for every $j\ge0$ with $d_{j+1}\ge2$. Then $H_n(G)\ne0$ for every $n\ge1$.
\item[(iv)] (The automaton.) There are matrices $M_0,M_1,M_2$ over $\Z/9\Z$ with $V_{3k+e}=M_eV_k$ for all $k\ge0$, $e\in\{0,1,2\}$; and $\Lambda_{c+\ell k}\equiv\varphi_c(V_k)\pmod9$
for every gap class $c$ and every $k\ge0$. Hence the set $\{V_k:k\ge1\}$ is the orbit of $\{M_1V_0,M_2V_0\}$ under the monoid generated by $M_0,M_1,M_2$ (write
$k\ge1$ in base~$3$: its leading digit is $1$ or $2$); it is finite.
\item[(v)] (Excused gaps.) Suppose that $d_j\le3$ for every $j$, and that $\varphi_c(V)\ne0$ for every $V$ in the orbit of~(iv) and every gap class~$c$. Let $E$ be the
(finite) set of the integers in the gaps after $s_j$, $j<j_0+\ell$, for which $\Lambda_j\equiv0\pmod9$. Then
$\nu_3(H_n(G))=[\,n\text{ is a gap}\,]$ for every $n\ge1$ with $n\notin E$. If moreover $H_n(G)\ne0$ for the $n\in E$, then $H_n(G)\ne0$ for every $n\ge1$.
\end{enumerate}
Everything depends only on $\rho$ modulo~$9$ (and on $r=\deg\rho$, through the size of the window~$W$).
\end{MTheorem}

So, for a given $\rho$, the law~\eqref{G:eq:G4law} (outside the finite set $E$) is decided by a finite computation: the continued fraction (a repeated state proves the
period), the $\Lambda_j$ of the first period, the orbit of~(iv), and the determinants $H_n(G)$, $n\in E$, computed exactly. This is done by the function
\texttt{analyse\_G} of the program \texttt{autoG.sage}, which is part of the proof for each~$\rho$; it was applied to every polynomial of the search.
The search only asks for the law for $n\ge12$, so a polynomial with $E\ne\emptyset$, all of whose elements are $<12$, has the law found by the search.

\begin{proof}
(i) is Lemma~\ref{G:lem:hank3} for $F=\bar G$, and (ii) is Lemma~\ref{G:lem:gap} for $F=G$. (iii) follows from (i) and~(ii): if some $d_{j+1}\ge4$, the integer $s_j+2$ is
a gap with $\nu_3\ge2$; if all $d_j\le3$, every gap is $s_j+1$ or $s_j+d_{j+1}-1$.

(iv) \emph{The convergents.} For $j_0\le c$ the matrices $\begin{pmatrix}a_i&1\\1&0\end{pmatrix}$, $c<i\le c+\ell$, multiply to a matrix $M_c$ conjugate to~$M$ (a
cyclic rotation of the same factors), so $M_c$ has trace $\tau$ and determinant $\delta$, and $M_c^k=\alpha_kM_c+\beta_kI$ with the same $\alpha_k,\beta_k$. As
$(q_{j},q_{j-1})=(q_{j-1},q_{j-2})\begin{pmatrix}a_j&1\\1&0\end{pmatrix}$, we get $(q_{c+\ell k},q_{c+\ell k-1})=(q_c,q_{c-1})M_c^k$, hence
\begin{equation}\label{G:eq:G4q}
q_{c+\ell k}=\alpha_k\,q_{c+\ell}+\beta_k\,q_c\qquad(k\ge0).
\end{equation}

\emph{Frobenius.} In characteristic~$3$, $(\alpha M+\beta I)^3=\alpha^3M^3+\beta^3I$, as $M$ and $I$ commute, and $\alpha^3=\alpha(z^3)$ for $\alpha\in K[z]$. So
$M^{3k+e}=(\alpha_k(z^3)M^3+\beta_k(z^3)I)M^e=\alpha_k(z^3)M^{3+e}+\beta_k(z^3)M^e$, that is, as $M$ is not a scalar matrix (its trace has degree $s_{j_0+\ell}-s_{j_0}\ge1$),
$\alpha_{3k+e}=\alpha_k(z^3)\alpha_{3+e}+\beta_k(z^3)\alpha_e$ and $\beta_{3k+e}=\alpha_k(z^3)\beta_{3+e}+\beta_k(z^3)\beta_e$. By induction on $k$ (every $k\ge1$ is $3k'+e$ with
$k'<k$), $A_k$ and $B_k$ reduce to $\alpha_k$ and~$\beta_k$.

\emph{Degrees.} Let $\lambda=\deg\tau=s_{j_0+\ell}-s_{j_0}\ge1$. Then $\deg\alpha_k=(k-1)\lambda$ for $k\ge1$ and $\deg\beta_k=(k-2)\lambda$ for $k\ge2$, $\beta_1=0$. In
\eqref{G:eq:G4rec} the first term has degree $3\deg\alpha_k+(2+e)\lambda$, larger than the degree of the second, so $\deg A_{3k+e}=\deg\alpha_{3k+e}$, and the leading
coefficient of $A_k$ is $\pm1$; the same holds for~$B_k$. Hence $\hat Q:=A_k\hat Q_{c+\ell}+B_k\hat Q_c$ is a lift of $q_{c+\ell k}$ (by~\eqref{G:eq:G4q}) of degree
$s_{c+\ell k}$, and by Lemma~\ref{G:lem:gap}, $\Lambda_{c+\ell k}\equiv L_G(\hat Q^2)=\varphi_c(V_k)\pmod9$.

\emph{The transfer.} For $S\in\Z[z]$ and $a\in\Z$, the equation $a_m=\sum_{i\equiv m\ (3)}c_ia_{(m-i)/3}$, coming from~\eqref{G:eq:G}, gives
\begin{equation}\label{G:eq:G4transfer}
L_G\bigl(z^aS(z^3)\bigr)=\sum_kS_k\,a_{3k+a}=\sum_{\substack{0\le i\le r\\ i\equiv a\ (3)}}c_i\,L_G\bigl(z^{(a-i)/3}S\bigr)
\end{equation}
(both sides vanish on the indices $<0$). Now $A_{3k+e}^2=A_k^2(z^3)\hat\alpha_{3+e}^2+2(A_kB_k)(z^3)\hat\alpha_{3+e}\hat\alpha_e+B_k^2(z^3)\hat\alpha_e^2$, and similarly for
$A_{3k+e}B_{3k+e}$ and $B_{3k+e}^2$. Expanding $z^t\hat\alpha_{3+e}^2$ etc.\ in powers $z^a$ and applying~\eqref{G:eq:G4transfer}, each coordinate of $V_{3k+e}$ is a fixed
linear combination (coefficients $c_i$ and coefficients of the $\hat\alpha,\hat\beta$, modulo~$9$) of the numbers $L_G(z^{t'}S)$, $S\in\{A_k^2,A_kB_k,B_k^2\}$, with
$t'=(t+a'-i)/3$. As $t_-\le t\le t_+$, $0\le a'\le 2t_+$ and $0\le i\le r$, we get $t_-\le(t_--r)/3\le t'\le t_+$ by the choice of $t_\pm$; so $t'\in W$, and
$V_{3k+e}=M_eV_k$ with $M_e$ independent of~$k$. Finally $V_k\in(\Z/9\Z)^{3|W|}$, a finite set.

(v) A gap after $s_j$ with $j\ge j_0+\ell$ is a gap after $s_{c+\ell k}$ with $k\ge1$ and $c$ a gap class, so $\Lambda_j\equiv\varphi_c(V_k)\not\equiv0\pmod9$, and (ii) gives
$\nu_3=1$ at its points. A gap after $s_j$ with $j<j_0+\ell$ has either $\Lambda_j\not\equiv0$, and then the same holds, or its points are in~$E$. At the $s_j$, $\nu_3=0$ by~(i).
\end{proof}

\begin{Remark}[the computation]
The vectors $V_k$ are long ($3|W|$ coordinates), but only the values $\varphi_c(V)$ matter. The program replaces $V$ by $(h_i\cdot V)_i$, where the $h_i$ form a
basis (Hermite normal form over $\Z$, together with $9\Z^{3|W|}$) of the module spanned by the forms $\varphi_cM_{e_1}\cdots M_{e_m}$; this module is stable under the
$M_e$, so the new vectors follow a linear recursion with small matrices, and the orbit has the same values of the~$\varphi_c$. In the search, the reduced orbits
have at most a few states. This changes nothing in the proof: it is the minimal automaton of the same sequence.
\end{Remark}

\begin{Example}\label{G:ex:G4a}
$\rho=1+x-x^2-x^3+2x^4-2x^5$, so $\bar\rho=1+x+2x^2+2x^3+2x^4+x^5$. The continued fraction of $u$ has $\deg a_1=1$ and then the period of degrees
$(1,1,1,2,1,1,1,1)$, of total degree~$9$; so the gaps are the $n\equiv5\pmod9$. The computation of Theorem~\ref{G:th:G4}(iv) succeeds and $E=\emptyset$, hence
$$
\nu_3\bigl(H_n(G)\bigr)=[\,n\equiv5\pmod 9\,]\qquad(n\ge1),
$$
and $H_n(G)\ne0$ for every $n\ge1$. The determinants $H_1,\dots,H_8$ are $1,\ -2,\ -5,\ -8,\ 372=2^2\cdot3\cdot31,\ -4180,\ 7355,\ 139517$.
\end{Example}

\begin{Example}\label{G:ex:G4b}
$\rho=1+x-2x^2+x^3+x^4-2x^5$. Here $\deg a_1=1$, followed by the period of degrees $(2,1)$: the gaps are the $n\equiv2\pmod3$, the computation succeeds and
$E=\emptyset$, so $\nu_3(H_n(G))=[\,n\equiv2\pmod3\,]$ for every $n\ge1$. The determinants $H_1,\dots,H_8$ are
$1,\ -3,\ -10,\ 50,\ 375=3\cdot5^3,\ -12200,\ -46360,\ 507927=3\cdot169309$.
\end{Example}

\subsection{Complete answers in small degree}\label{G:sec:G4small}

By Theorem~\ref{G:th:G4} the law~\eqref{G:eq:G4law} depends only on $\rho$ modulo~$9$, so it can be decided for all the classes modulo~$9$ of bounded degree at once. The
next theorem shows that the law with gaps needs a polynomial of degree at least~$5$ modulo~$9$, and gives all the classes of degree~$5$.

\begin{Theorem}\label{G:th:small}
Let $\rho\in\Z[x]$ with $\rho(0)=1$ and $\bar\rho$ not a square in $\F_3[x]$, and let $\varepsilon,\eta\in\{1,-1\}$.
\begin{enumerate}
\item[(i)] Suppose $c_i\equiv0\pmod9$ for every $i\ge5$. If $\bar\rho$ is one of the twenty polynomials
$$
\begin{gathered}
1+\varepsilon x,\qquad 1\pm x^2,\qquad 1+\varepsilon x-x^2,\qquad 1+x^2+\varepsilon x^3,\qquad 1+\varepsilon(x+x^3),\\
1+\varepsilon x-x^2-\varepsilon x^3,\qquad 1-x^2+\varepsilon x^3\pm x^4,\qquad 1+\varepsilon x-x^2+\varepsilon x^3\pm x^4
\end{gathered}
$$
of $\F_3[x]$, then $3\nmid H_n(G)$ for every $n\ge1$. Otherwise $\nu_3(H_n(G))\ge2$ for some $n\ge1$.
\item[(ii)] Suppose $c_i\equiv0\pmod9$ for every $i\ge6$, and that the continued fraction of~$u$ has a partial quotient of degree at least~$2$. Then the
law~\eqref{G:eq:G4law} holds if and only if, for some $\varepsilon,\eta\in\{1,-1\}$, one of the following holds:
\begin{enumerate}
\item[(A)] $\bar\rho=1+\varepsilon x+x^2\pm x^3$, $c_5\equiv3\varepsilon$ and $\varepsilon c_1+c_2\equiv-1\pmod9$;
\item[(B)] $\bar\rho=1+\eta x^2+\varepsilon x^3+x^4-\eta\varepsilon x^5$ and $c_1\equiv-3\varepsilon\pmod9$;
\item[(C)] $\bar\rho=1+\varepsilon x+x^2+\varepsilon x^3+x^4+\varepsilon x^5$, $\varepsilon(c_1-c_3-c_5)+c_2-c_4\equiv-1$ and $\varepsilon c_1+c_2\not\equiv2\pmod9$;
\item[(D)] $\bar\rho=1+\varepsilon x-x^2-\varepsilon x^3-x^4+\varepsilon x^5$, $\varepsilon(c_1-c_3)+c_4\equiv4$, $\varepsilon(c_3-c_5)\not\equiv4$ and $c_2-\varepsilon c_5\not\equiv7\pmod9$.
\end{enumerate}
In these cases $H_n(G)\ne0$ for every $n\ge1$. There are $612$ such classes modulo~$9$.
\end{enumerate}
\end{Theorem}

\begin{proof}
A finite computation, the program \texttt{m4certificate.sage} of~\cite{HanM4} (mode \texttt{tables}). It lists the classes $\bar\rho$ of degree at most~$D$ which are not squares
($D=4$ in~(i), $D=5$ in~(ii)), and computes their continued fractions, with a repeated complete quotient as a certificate of the period. If there are gaps and all
$d_j\le3$, it considers each of the $3^D$ lifts of~$\bar\rho$ modulo~$9$. It first computes the $\Lambda_j$ with $0\le j<j_0+2\ell$ and $d_{j+1}\ge2$ from their definition; if one of them is
$0$ modulo~$9$, the law fails by Theorem~\ref{G:th:G4}(iii). Otherwise it runs the automaton of Theorem~\ref{G:th:G4}(iv). Finally it checks that the classes with the law are exactly
those of the statement.

(i) There are $72$ classes $\bar\rho$ of degree at most~$4$ which are not squares. The twenty listed ones have $d_j=1$ for every~$j$, and Theorem~\ref{G:th:G4}(i) applies (this
is also Theorem~\ref{G:th:P}). The other $52$ have $d_j\le3$ for every~$j$ and gaps, and for each of their $4212$ lifts modulo~$9$ the program finds a gap with $\Lambda_j\equiv0\pmod9$;
by Theorem~\ref{G:th:G4}(ii), $\nu_3(H_{s_j+1}(G))\ge2$.
(ii) There are $234$ classes $\bar\rho$ of degree at most~$5$ which are not squares: $24$ have no gap, $78$ have a partial quotient of degree at least~$4$ (then the law fails
by Theorem~\ref{G:th:G4}(iii)), and among the $32076$ lifts modulo~$9$ of the other $132$ the program finds the law exactly for the $612$ classes of (A)--(D).
\end{proof}

The symmetry $\varepsilon\mapsto-\varepsilon$ is $x\mapsto-x$: $G(-x)$ is the product for $\rho(-x)$, as $3^k$ is odd, and $H_n(G(-x))=H_n(G(x))$. Example~\ref{G:ex:G4a} is in
the family~(D) and Example~\ref{G:ex:G4b} in the family~(C), both with $\varepsilon=1$. For $\deg\bar\rho\le2$ the first case of~(i) always occurs, and the nonvanishing is then
also a consequence of the theorem of Badziahin and Eggins (Remark~\ref{G:rem:Pknown}).

\begin{Remark}
Method~G1 is the case without gaps. Method~G4 is the base-$3$, no-shift form of the lifting method of~\cite{HanStern}; its shifted form, for $f=xG$, is Theorem~K2. Theorems~G1 and~G4 are the case $p=3$,
$f=G$ of Theorems~\ref{X:th:X1} and~\ref{X:th:X2} of Part~X, which hold for every odd prime base~$p$.
\end{Remark}

\section{How the methods are related}\label{G:sec:rel}

Theorem~\ref{G:th:P} (G1) is the case of Theorem~\ref{G:th:G4} (G4) without gaps. Theorems~\ref{G:th:A} (G2) and~\ref{G:th:F} (G3) work at the prime $2$, for
$\bar\rho=1+x+x^2$ modulo~$2$; G2 is the case $t=1$ of G3, with a stronger converse. A polynomial may be proved by a method at~$2$ and by a method at~$3$ (Example~\ref{G:ex:F1}).
G1 and G4 depend only on $\rho$ modulo~$3$ and modulo~$9$; G2 and G3 on $\rho$ modulo~$2^{t+1}$.

\section{What is not proved}\label{G:sec:open}

The search kept $95888$ polynomials; $94276$ are proved here. \redtext{The laws of the other $1612$ are numerical observations ($12\le n\le500$), not proofs.}
They are of the following kinds.

\begin{center}
\footnotesize\renewcommand{\arraystretch}{1.12}
\begin{tabular}{l|r|l}
kind & sequences & an example\\ \hline
$d_j\le3$, but $\Lambda_j\equiv0\pmod9$ at some gap of the periodic part & $946$ & $1-2x-7x^3$\\
a partial quotient of degree $\ge4$ & $534$ & $1-2x^2+2x^3+2x^5$\\
$\bar\rho$ a square, $\bar\rho\ne1$ ($\bar G$ rational) & $120$ & $1-4x+4x^2$\\
$\rho\equiv1\pmod3$ ($\bar G=1$) & $12$ & $1+3x$
\end{tabular}
\end{center}

\begin{itemize}
\item \emph{Excess $2$ at the prime $3$.} In the first two kinds, Theorem~\ref{G:th:G4}(ii) gives $\nu_3(H_n)\ge2$ at some gaps. The observed laws at~$3$ have excess $2$
or~$3$, for instance $\nu_3(H_n)=(0\ 0\ 0\ 0\ 1\ 2\ 1\ 0\ 0)$, period $9$ ($528$ polynomials, a partial quotient of degree~$4$), or $(0\ 0\ 1\ 0\ 0\ 2\ 0\ 0\ 1)$,
period~$9$ ($108$). They need the next level: the determinants modulo~$27$ at the gaps. For $712$ of these polynomials the search found instead that no $H_n$ is
divisible by~$7$ (for $24$ others: by~$13$); no method is known for this at a prime $p\ne b$ in base~$3$.
\item \emph{$\bar G$ rational.} If $\bar\rho$ is a square, $\bar G=\bar\rho^{-1/2}$ is rational and $3\mid H_n$ for all large~$n$; a graft is needed first, as in base two.
The search found for them only laws at another prime ($7$, $11$, $13$) or on the real size of~$H_n$.
\end{itemize}

\startcase{H}
\part{Base three, no shift, exactly one zero}

\section{Setting}\label{H:sec:setting}

Let $\rho(x)=1+c_1x+\cdots+c_rx^r\in\Z[x]$ and
\begin{equation}\label{H:eq:G}
G(x)=\prod_{k\ge0}\rho\bigl(x^{3^k}\bigr)=\sum_{n\ge0}a_nx^n,\qquad G(x)=\rho(x)\,G(x^3),\quad G(0)=1 ,
\end{equation}
and $H_n=H_n(G)=\det(a_{i+j})_{0\le i,j\le n-1}$. This part is about one case: base $b=3$, no shift, and \emph{exactly one} vanishing determinant:
$H_m=0$ for exactly one $m\ge1$, and $H_n\ne0$ for $n\ne m$. We write $\nu_3$ for the $3$-adic valuation and a bar for the reduction modulo~$3$.

\emph{The search} (Section~\ref{intro:search} of the introduction) tested $1064052$ polynomials (degree $d$ and $|c_i|\le C$, up to
$(d,C)=(1,10),\dots,(4,10),(5,6),(6,3),(7,2),(8,2),(9,1),(10,1)$; those of the form $\sigma(x^k)$, $k\ge2$, left out). For $n\le130$, $946270$ have no zero,
$30988$ have two zeros or more, and $86794$ have exactly one; among these, a law (Section~\ref{H:sec:H1}) was observed for only~$24$, all with the zero $H_2=0$.
\textbf{Theorem~\ref{H:th:H1} proves all~$24$}: $H_2(G)=0$ and $H_n(G)\ne0$ for every $n\ne2$.

The tool is the one of the case without zero (Part~G): modulo~$3$, $\bar\rho\bar G^2=1$ (Lemma~\ref{H:lem:sqrt}), the continued fraction of $\hat{\bar G}$ over $\F_3[z]$ is
periodic, $3\nmid H_n$ exactly at the degrees $s_j$ of its convergent denominators (Lemma~\ref{H:lem:hank3}), and at the gaps the determinants modulo~$9$ are read on a
finite automaton (Theorem~\ref{H:th:G4}). The zero $H_m=0$ lies in a gap; the automaton gives the valuations everywhere except at finitely many \emph{excused} integers,
where the determinants are computed exactly. Sections~\ref{H:sec:known}--\ref{H:sec:G4} are the same as in Part~G, and are repeated so that this part
can be read alone.

\section{Known results}\label{H:sec:known}

\begin{Lemma}[{\cite[Thm.~2.1]{p94}}]\label{H:lem:p94}
Let $K$ be a field and $F\in K[[x]]$. The integers $m\ge0$ with $H_m(F)\ne0$ are exactly the indices $s_j$ of the H-fraction of~$F$.
\end{Lemma}

\begin{Lemma}[{\cite[Thm.~1.1, case (i)]{p94}}]\label{H:lem:p94per}
Let $p$ be a prime and $F\in\F_p[[x]]$ with $A+BF+CF^2=0$, where $A,B,C\in\F_p[x]$, $B(0)\ne0$, $C(0)=0$ and $C\ne0$. Then the H-fraction of $F$ is ultimately
periodic.
\end{Lemma}

(Over a finite field, the ultimate periodicity of the continued fraction of a quadratic irrationality goes back to Artin~\cite{Artin}. In this part it is never
used as an assumption: for a given $\rho$ the periodicity is \emph{shown} by the computation, which finds a repeated state.)

\section{Tools}\label{H:sec:tools}

\begin{Lemma}\label{H:lem:uniq}
Let $K$ be a field and $\sigma\in K[x]$ with $\sigma(0)=1$. Then $\prod_{k\ge0}\sigma(x^{3^k})$ is the only
$F\in K[[x]]$ with $F(0)=1$ and $F(x)=\sigma(x)F(x^3)$.
\end{Lemma}

\begin{proof}
If $F$ is another solution, $\Lambda=F/\prod_k\sigma(x^{3^k})$ satisfies $\Lambda(x)=\Lambda(x^3)$ and
$\Lambda(0)=1$. If $\Lambda\ne1$ and $m\ge1$ is the order of $\Lambda-1$, then $\Lambda(x^3)-1$ has order
$3m\ne m$, a contradiction.
\end{proof}

\begin{Lemma}[{see \cite[Thm.~1.1(iv)]{p94}}]\label{H:lem:sqrt}
In $\F_3[[x]]$, $\bar\rho\,\bar G^{\,2}=1$, that is $\bar G=\bar\rho^{-1/2}$.
\end{Lemma}

\begin{proof}
In characteristic~$3$, $\bar G(x^3)=\bar G(x)^3$, so \eqref{H:eq:G} gives $\bar G=\bar\rho\,\bar G^3$; as $\bar G(0)=1$, $\bar G$ is invertible, and $\bar\rho\bar G^2=1$.
\end{proof}

\section{Continued fractions over \texorpdfstring{$\F_3$}{F3}, and the Hankel determinants modulo 9}\label{H:sec:cf}

\subsection{Notation}
Let $K=\F_3$ and $\cL=K((z^{-1}))$. For $0\ne w\in\cL$ let $\deg w$ be the largest $k$ with $[z^k]w\ne0$, and $|w|=3^{\deg w}$, $|0|=0$; this absolute
value is multiplicative and ultrametric. The \emph{polynomial part} $\lfloor w\rfloor\in K[z]$ is the sum of the terms $z^k$, $k\ge0$, of~$w$, and $\Res w$ is
the coefficient of~$z^{-1}$. For a power series $F=\sum_mF_mx^m$ (over $\Z$ or $K$) and a polynomial $Q=\sum_mQ_mz^m$ put
\begin{equation}\label{H:eq:pair}
L_F(Q)=\sum_{m\ge0}Q_mF_m,\qquad\text{so that}\qquad L_{F}(Q)=\Res\bigl(Q\,\hat F\bigr)\ \text{ over }K,\qquad \hat F=\sum_{m\ge0}F_mz^{-m-1} .
\end{equation}
Note that $\det\bigl(L_F(z^{i+l})\bigr)_{0\le i,l\le n-1}=H_n(F)$.

\subsection{Continued fractions}
Let $u\in\cL$ with $|u|<1$ and $u\notin K(z)$. Put $\zeta_1=1/u$, $a_j=\lfloor\zeta_j\rfloor$, $\zeta_{j+1}=1/(\zeta_j-a_j)$; then $\deg a_j\ge1$ and $u=[0;a_1,a_2,\dots]$.
With $p_{-1}=1$, $p_0=0$, $q_{-1}=0$, $q_0=1$, $p_j=a_jp_{j-1}+p_{j-2}$, $q_j=a_jq_{j-1}+q_{j-2}$, and $s_j=\deg q_j=\deg a_1+\cdots+\deg a_j$, one has, as for real
numbers, $p_jq_{j-1}-p_{j-1}q_j=\pm1$ and
\begin{equation}\label{H:eq:err}
e_j:=q_ju-p_j,\qquad |e_j|=3^{-s_{j+1}}\qquad(j\ge0).
\end{equation}
The \emph{gaps} are the integers $n$ with $s_j<n<s_{j+1}$ for some $j$; they exist after $s_j$ exactly when $d_{j+1}:=\deg a_{j+1}\ge2$.

\begin{Lemma}[best approximation]\label{H:lem:best}
Let $j\ge0$, $Q\in K[z]$ nonzero with $\deg Q<s_{j+1}$, and $P\in K[z]$. Then $|Qu-P|\ge3^{-s_{j+1}}$.
\end{Lemma}

\begin{proof}
Write $Q=\alpha q_j+\beta q_{j+1}$, $P=\alpha p_j+\beta p_{j+1}$ with $\alpha,\beta\in K[z]$ (the determinant is $\pm1$). If $\beta=0$, then $|Qu-P|=|\alpha e_j|\ge|e_j|$. If
$\beta\ne0$, then $|\alpha q_j|=|\beta q_{j+1}|$ (as $\deg Q<s_{j+1}$), so $\alpha\ne0$, $|\alpha e_j|=|\beta|3^{s_{j+1}-s_j}3^{-s_{j+1}}>|\beta e_{j+1}|$, and
$|Qu-P|=|\alpha e_j|\ge3^{-s_{j+1}}$.
\end{proof}

\begin{Lemma}\label{H:lem:hank3}
Let $F\in K[[x]]$ with $u=\hat F\notin K(z)$. Then $H_n(F)\ne0$ if and only if $n$ is one of the~$s_j$.
\end{Lemma}

\begin{proof}
$H_n(F)=0$ if and only if some nonzero $Q$ with $\deg Q<n$ has $L_F(z^iQ)=0$ for $0\le i<n$, that is $|Qu-\lfloor Qu\rfloor|\le3^{-n-1}$. Let $s_j<n\le s_{j+1}$.
If $n=s_{j+1}$ there is no such $Q$ by Lemma~\ref{H:lem:best}; if $n<s_{j+1}$, $Q=q_j$ works by~\eqref{H:eq:err}.
\end{proof}

\subsection{The determinants modulo 9 at a gap}

\begin{Lemma}[corank one]\label{H:lem:corank}
Let $A$ be a symmetric $n\times n$ matrix over $\Z_{(3)}$ whose reduction modulo~$3$ has rank~$n-\kappa$. Then $3^\kappa\mid\det A$. If $\kappa=1$ and
$w\in\Z_{(3)}^n$ reduces to a nonzero vector of the kernel of $\bar A$, then $\nu_3(\det A)=1$ if and only if $w^{\mathsf T}Aw\not\equiv0\pmod9$.
\end{Lemma}

\begin{proof}
There is $U\in GL_n(\Z_{(3)})$ such that the last $\kappa$ columns of $U$ reduce to a basis of $\ker\bar A$; then the last $\kappa$ columns of
$A'=U^{\mathsf T}AU$ are $\equiv0\pmod3$, and so are its last $\kappa$ rows, as $A'$ is symmetric; so $3^\kappa\mid\det A'=\pm\det A\cdot(\det U)^2$. If $\kappa=1$, take $w$ as the
last column of $U$ (possible, as $\bar w\ne0$). Write $A'=\begin{pmatrix}B&c\\c^{\mathsf T}&\lambda\end{pmatrix}$ with $\lambda=w^{\mathsf T}Aw$; $\bar B$ is invertible and
$c\equiv0\pmod3$, so $\det A'=\det B\,(\lambda-c^{\mathsf T}B^{-1}c)\equiv\det B\cdot\lambda\pmod9$, with $\det B$ a unit and $3\mid\lambda$.
\end{proof}

\begin{Lemma}[a gap modulo $9$]\label{H:lem:gap}
Let $F\in\Z[[x]]$, $u=\hat{\bar F}\notin K(z)$, and $j\ge0$ with $d=\deg a_{j+1}\ge2$. Let $Q\in\Z[z]$ with $\bar Q=q_j$ and $\deg Q\le s_j+d-2$, and put
$$
\Lambda_j=L_F(Q^2)=\sum_{i,l}Q_iQ_lF_{i+l}.
$$
Then $3\mid\Lambda_j$, the class of $\Lambda_j$ modulo $9$ does not depend on the choice of~$Q$, and, with $s=s_j$:
\begin{enumerate}
\item[(i)] $\nu_3(H_{s+r}(F))\ge\min(r,d-r)$ for $1\le r\le d-1$; in particular $\nu_3(H_{s+r}(F))\ge2$ for $2\le r\le d-2$;
\item[(ii)] for $r=1$ and for $r=d-1$: $\nu_3(H_{s+r}(F))=1$ if and only if $\Lambda_j\not\equiv0\pmod9$.
\end{enumerate}
\end{Lemma}

\begin{proof}
\emph{The class of $\Lambda_j$.} Modulo~$3$, $\Lambda_j\equiv\Res(q_j^2u)=\Res(q_jp_j)+\Res(q_je_j)=\Res(q_je_j)=0$, since $\deg(q_je_j)=-d\le-2$. If $Q'=Q+3T$ with
$\deg T\le s+d-2$, then $\Lambda'-\Lambda=6L_F(QT)+9L_F(T^2)$, and $L_F(QT)\equiv\Res(\bar Tq_ju)=\Res(\bar Te_j)=0\pmod3$, as $\deg(\bar Te_j)\le-2$.

\emph{A basis.} Let $n=s+r$. For $k<j$ and $0\le a<d_{k+1}$ let $Q_k\in\Z[z]$ be a lift of $q_k$ of the same degree, and take the polynomials $z^aQ_k$ $(k<j$,
$a<d_{k+1})$ and $z^aQ$ $(0\le a<r)$; we may take $\deg Q=s$. Their degrees are $0,1,\dots,n-1$, once each (as $s_{k+1}=s_k+d_{k+1}$), and their leading coefficients
are units. So the matrix $A=\bigl(L_F(gh)\bigr)_{g,h}$ is $T(L_F(z^{i+l}))T^{\mathsf T}$ with $T$ triangular with unit diagonal, and $\det A=\epsilon H_n(F)$ with $\epsilon$ a unit.

\emph{The reduction of $A$ modulo~$3$.} By~\eqref{H:eq:pair}, $\bar A$ has the entries $\Res(\bar g\bar h u)$. For $k<k'\le j$ and $a<d_{k+1}$, $b<d_{k'+1}$ (or
$b<r$ if $k'=j$): $\Res(z^{a+b}q_kq_{k'}u)=\Res(z^{a+b}q_ke_{k'})$, and $\deg(z^{a+b}q_ke_{k'})\le(d_{k+1}-1)+(d_{k'+1}-1)+s_k-s_{k'+1}\le-2$, so this is~$0$. For
$k=k'$ the entry is $\Res(z^{a+b}\omega_k)$ with $\omega_k=q_ke_k$, $\deg\omega_k=-d_{k+1}$: it is $0$ for $a+b\le d_{k+1}-2$ and a unit for $a+b=d_{k+1}-1$.
So $\bar A$ is block diagonal; the block of $k<j$ is invertible (triangular with respect to the anti-diagonal), and the block of $Q$ is the $r\times r$ Hankel
matrix $(h_{a+b})$ with $h_m=0$ for $m\le d-2$ and $h_{d-1}\ne0$. Its row $a$ is zero for $a<d-r$, and the rows $a\ge d-r$ are independent; so its corank is
$\min(r,d-r)$, and Lemma~\ref{H:lem:corank} gives~(i).

\emph{Corank one.} For $r=1$ and $r=d-1$ the corank is $1$, and the kernel of $\bar A$ is spanned by the basis vector of $Q$ itself ($a=0$): for $r=1$ the block is
$(h_0)=(0)$, and for $r=d-1$ the row $a=0$ of the block is zero. Lemma~\ref{H:lem:corank} with $w$ this vector gives $w^{\mathsf T}Aw=L_F(Q^2)=\Lambda_j$, hence~(ii).
\end{proof}

For $d=2$ the gap is the single integer $s+1$; for $d=3$ it is $\{s+1,s+2\}$ and both are decided by the same~$\Lambda_j$.

\section{The automaton at the prime 3}\label{H:sec:G4}

Let $\rho\in\Z[x]$ with $\rho(0)=1$, and suppose that $\bar\rho\in\F_3[x]$ is not a square. By Lemma~\ref{H:lem:sqrt}, $\bar G^2=1/\bar\rho$, so
$u=\hat{\bar G}=\sum_m\bar a_mz^{-m-1}$ satisfies $u^2=z^{-2}/\bar\rho(1/z)$: it is a quadratic irrationality (not rational, as $\bar\rho$ is not a square), with
$|u|=3^{-1}$. Let $u=[0;a_1,a_2,\dots]$, with $p_j,q_j,s_j,d_j$ as in Section~\ref{H:sec:cf}, and for $j\ge0$ with $d_{j+1}\ge2$ let $\Lambda_j=L_G(Q_j^2)$, where $Q_j$
is a lift of $q_j$ of degree $s_j$. By Lemma~\ref{H:lem:gap}, $\Lambda_j\bmod9$ is well defined and divisible by~$3$.

Suppose the continued fraction is periodic from the index $j_0$ on, with period $\ell$: $a_{i+\ell}=a_i$ for $i>j_0$. Let
$M=\prod_{i=j_0+1}^{j_0+\ell}\begin{pmatrix}a_i&1\\1&0\end{pmatrix}$, $\tau=\operatorname{tr}M$, $\delta=\det M=(-1)^\ell$, and define $\alpha_k,\beta_k\in K[z]$ by
$M^k=\alpha_kM+\beta_kI$ (Cayley--Hamilton: $\alpha_0=0$, $\beta_0=1$, $\alpha_{k+1}=\tau\alpha_k+\beta_k$, $\beta_{k+1}=-\delta\alpha_k$). Let $A_k,B_k\in\Z[z]$ be
defined by $A_0=0$, $B_0=1$ and, for $k\ge0$ and $e\in\{0,1,2\}$,
\begin{equation}\label{H:eq:G4rec}
A_{3k+e}=A_k(z^3)\,\hat\alpha_{3+e}+B_k(z^3)\,\hat\alpha_e,\qquad B_{3k+e}=A_k(z^3)\,\hat\beta_{3+e}+B_k(z^3)\,\hat\beta_e,
\end{equation}
where $\hat\alpha_m,\hat\beta_m$ are the lifts of $\alpha_m,\beta_m$ with coefficients in $\{-1,0,1\}$. (For $k=0$ this is consistent: $A_e=\hat\alpha_e$, $B_e=\hat\beta_e$.)
Let $W=\{t\in\Z:\ t_-\le t\le t_+\}$ with $t_-=-\lfloor r/2\rfloor-2$ and $t_+$ larger than half the degree of every product of two of the $\hat\alpha_{m},\hat\beta_m$
$(m\le5)$ and than the degrees of the polynomials $X$ below, and put
$$
V_k=\Bigl(L_G(z^tA_k^2),\ L_G(z^tA_kB_k),\ L_G(z^tB_k^2)\Bigr)_{t\in W}\in(\Z/9\Z)^{3|W|},
$$
where $L_G(z^tF)=\sum_mF_m\,a_{m+t}$ with $a_{m}=0$ for $m<0$. For each $c$ with $j_0\le c<j_0+\ell$ and $d_{c+1}\ge2$ (a \emph{gap class}) let $\hat Q_c,\hat Q_{c+\ell}$ be
the lifts of $q_c,q_{c+\ell}$ with coefficients in $\{-1,0,1\}$, and let $\varphi_c$ be the linear form
$$
\varphi_c(V_k)=L_G\bigl(A_k^2\,\hat Q_{c+\ell}^2\bigr)+2L_G\bigl(A_kB_k\,\hat Q_{c+\ell}\hat Q_c\bigr)+L_G\bigl(B_k^2\,\hat Q_c^2\bigr)\bmod9,
$$
which is a linear combination of the coordinates of $V_k$ (expand $X=\hat Q_{c+\ell}^2,\ \hat Q_{c+\ell}\hat Q_c,\ \hat Q_c^2$ in powers of~$z$).

\begin{MTheorem}\label{H:th:G4}
Let $\rho\in\Z[x]$, $\rho(0)=1$, with $\bar\rho$ not a square modulo~$3$, and let $u$, $a_j$, $s_j$, $\Lambda_j$ be as above.
\begin{enumerate}
\item[(i)] $3\nmid H_n(G)$ if and only if $n$ is one of the $s_j$.
\item[(ii)] Let $j\ge0$ with $d=d_{j+1}\ge2$. Then $\nu_3(H_{s_j+r}(G))\ge2$ for $2\le r\le d-2$, and for $r\in\{1,d-1\}$:
$\nu_3(H_{s_j+r}(G))=1$ if and only if $\Lambda_j\not\equiv0\pmod9$.
\item[(iii)] The law
\begin{equation}\label{H:eq:G4law}
\nu_3\bigl(H_n(G)\bigr)=[\,n\text{ is a gap}\,]\qquad(n\ge1)
\end{equation}
holds if and only if $d_j\le3$ for every $j\ge1$ and $\Lambda_j\not\equiv0\pmod9$ for every $j\ge0$ with $d_{j+1}\ge2$. Then $H_n(G)\ne0$ for every $n\ge1$.
\item[(iv)] (The automaton.) There are matrices $M_0,M_1,M_2$ over $\Z/9\Z$ with $V_{3k+e}=M_eV_k$ for all $k\ge0$, $e\in\{0,1,2\}$; and $\Lambda_{c+\ell k}\equiv\varphi_c(V_k)\pmod9$
for every gap class $c$ and every $k\ge0$. Hence the set $\{V_k:k\ge1\}$ is the orbit of $\{M_1V_0,M_2V_0\}$ under the monoid generated by $M_0,M_1,M_2$ (write
$k\ge1$ in base~$3$: its leading digit is $1$ or $2$); it is finite.
\item[(v)] (Excused gaps.) Suppose that $d_j\le3$ for every $j$, and that $\varphi_c(V)\ne0$ for every $V$ in the orbit of~(iv) and every gap class~$c$. Let $E$ be the
(finite) set of the integers in the gaps after $s_j$, $j<j_0+\ell$, for which $\Lambda_j\equiv0\pmod9$. Then
$\nu_3(H_n(G))=[\,n\text{ is a gap}\,]$ for every $n\ge1$ with $n\notin E$. If moreover $H_n(G)\ne0$ for the $n\in E$, then $H_n(G)\ne0$ for every $n\ge1$.
\end{enumerate}
Everything depends only on $\rho$ modulo~$9$ (and on $r=\deg\rho$, through the size of the window~$W$).
\end{MTheorem}

So, for a given $\rho$, the law~\eqref{H:eq:G4law} (outside the finite set $E$) is decided by a finite computation: the continued fraction (a repeated state proves the
period), the $\Lambda_j$ of the first period, the orbit of~(iv), and the determinants $H_n(G)$, $n\in E$, computed exactly. This is done by the function
\texttt{analyse\_G} of the program \texttt{autoG.sage}, which is part of the proof for each~$\rho$.
The search only asks for the law for $n\ge12$, so a polynomial with $E\ne\emptyset$, all of whose elements are $<12$, has the law found by the search.

\begin{proof}
(i) is Lemma~\ref{H:lem:hank3} for $F=\bar G$, and (ii) is Lemma~\ref{H:lem:gap} for $F=G$. (iii) follows from (i) and~(ii): if some $d_{j+1}\ge4$, the integer $s_j+2$ is
a gap with $\nu_3\ge2$; if all $d_j\le3$, every gap is $s_j+1$ or $s_j+d_{j+1}-1$.

(iv) \emph{The convergents.} For $j_0\le c$ the matrices $\begin{pmatrix}a_i&1\\1&0\end{pmatrix}$, $c<i\le c+\ell$, multiply to a matrix $M_c$ conjugate to~$M$ (a
cyclic rotation of the same factors), so $M_c$ has trace $\tau$ and determinant $\delta$, and $M_c^k=\alpha_kM_c+\beta_kI$ with the same $\alpha_k,\beta_k$. As
$(q_{j},q_{j-1})=(q_{j-1},q_{j-2})\begin{pmatrix}a_j&1\\1&0\end{pmatrix}$, we get $(q_{c+\ell k},q_{c+\ell k-1})=(q_c,q_{c-1})M_c^k$, hence
\begin{equation}\label{H:eq:G4q}
q_{c+\ell k}=\alpha_k\,q_{c+\ell}+\beta_k\,q_c\qquad(k\ge0).
\end{equation}

\emph{Frobenius.} In characteristic~$3$, $(\alpha M+\beta I)^3=\alpha^3M^3+\beta^3I$, as $M$ and $I$ commute, and $\alpha^3=\alpha(z^3)$ for $\alpha\in K[z]$. So
$M^{3k+e}=(\alpha_k(z^3)M^3+\beta_k(z^3)I)M^e=\alpha_k(z^3)M^{3+e}+\beta_k(z^3)M^e$, that is, as $M$ is not a scalar matrix (its trace has degree $s_{j_0+\ell}-s_{j_0}\ge1$),
$\alpha_{3k+e}=\alpha_k(z^3)\alpha_{3+e}+\beta_k(z^3)\alpha_e$ and $\beta_{3k+e}=\alpha_k(z^3)\beta_{3+e}+\beta_k(z^3)\beta_e$. By induction on $k$ (every $k\ge1$ is $3k'+e$ with
$k'<k$), $A_k$ and $B_k$ reduce to $\alpha_k$ and~$\beta_k$.

\emph{Degrees.} Let $\lambda=\deg\tau=s_{j_0+\ell}-s_{j_0}\ge1$. Then $\deg\alpha_k=(k-1)\lambda$ for $k\ge1$ and $\deg\beta_k=(k-2)\lambda$ for $k\ge2$, $\beta_1=0$. In
\eqref{H:eq:G4rec} the first term has degree $3\deg\alpha_k+(2+e)\lambda$, larger than the degree of the second, so $\deg A_{3k+e}=\deg\alpha_{3k+e}$, and the leading
coefficient of $A_k$ is $\pm1$; the same holds for~$B_k$. Hence $\hat Q:=A_k\hat Q_{c+\ell}+B_k\hat Q_c$ is a lift of $q_{c+\ell k}$ (by~\eqref{H:eq:G4q}) of degree
$s_{c+\ell k}$, and by Lemma~\ref{H:lem:gap}, $\Lambda_{c+\ell k}\equiv L_G(\hat Q^2)=\varphi_c(V_k)\pmod9$.

\emph{The transfer.} For $S\in\Z[z]$ and $a\in\Z$, the equation $a_m=\sum_{i\equiv m\ (3)}c_ia_{(m-i)/3}$, coming from~\eqref{H:eq:G}, gives
\begin{equation}\label{H:eq:G4transfer}
L_G\bigl(z^aS(z^3)\bigr)=\sum_kS_k\,a_{3k+a}=\sum_{\substack{0\le i\le r\\ i\equiv a\ (3)}}c_i\,L_G\bigl(z^{(a-i)/3}S\bigr)
\end{equation}
(both sides vanish on the indices $<0$). Now $A_{3k+e}^2=A_k^2(z^3)\hat\alpha_{3+e}^2+2(A_kB_k)(z^3)\hat\alpha_{3+e}\hat\alpha_e+B_k^2(z^3)\hat\alpha_e^2$, and similarly for
$A_{3k+e}B_{3k+e}$ and $B_{3k+e}^2$. Expanding $z^t\hat\alpha_{3+e}^2$ etc.\ in powers $z^a$ and applying~\eqref{H:eq:G4transfer}, each coordinate of $V_{3k+e}$ is a fixed
linear combination (coefficients $c_i$ and coefficients of the $\hat\alpha,\hat\beta$, modulo~$9$) of the numbers $L_G(z^{t'}S)$, $S\in\{A_k^2,A_kB_k,B_k^2\}$, with
$t'=(t+a'-i)/3$. As $t_-\le t\le t_+$, $0\le a'\le 2t_+$ and $0\le i\le r$, we get $t_-\le(t_--r)/3\le t'\le t_+$ by the choice of $t_\pm$; so $t'\in W$, and
$V_{3k+e}=M_eV_k$ with $M_e$ independent of~$k$. Finally $V_k\in(\Z/9\Z)^{3|W|}$, a finite set.

(v) A gap after $s_j$ with $j\ge j_0+\ell$ is a gap after $s_{c+\ell k}$ with $k\ge1$ and $c$ a gap class, so $\Lambda_j\equiv\varphi_c(V_k)\not\equiv0\pmod9$, and (ii) gives
$\nu_3=1$ at its points. A gap after $s_j$ with $j<j_0+\ell$ has either $\Lambda_j\not\equiv0$, and then the same holds, or its points are in~$E$. At the $s_j$, $\nu_3=0$ by~(i).
\end{proof}

\begin{Remark}[the computation]
The vectors $V_k$ are long ($3|W|$ coordinates), but only the values $\varphi_c(V)$ matter. The program replaces $V$ by $(h_i\cdot V)_i$, where the $h_i$ form a
basis (Hermite normal form over $\Z$, together with $9\Z^{3|W|}$) of the module spanned by the forms $\varphi_cM_{e_1}\cdots M_{e_m}$; this module is stable under the
$M_e$, so the new vectors follow a linear recursion with small matrices, and the orbit has the same values of the~$\varphi_c$. In the search, the reduced orbits
have at most a few states. This changes nothing in the proof: it is the minimal automaton of the same sequence.
\end{Remark}

\begin{Remark}
The automaton is the base-$3$, no-shift form of the lifting method of~\cite{HanStern}.
\end{Remark}

\section{The polynomials of the search}\label{H:sec:H1}

All the $24$ polynomials kept by the search have degree $6$ and the form
\begin{equation}\label{H:eq:H24}
\rho=1+c_3x^3+c_4x^4+c_5x^5+c_6x^6,\qquad c_3=\pm3,\quad c_4\in\{1,-2\},\quad c_5\in\{0,\pm3\},\quad c_6=\pm1 ,
\end{equation}
and they are the $24$ classes modulo~$9$ of these coefficients. So $\bar\rho=1+x^4\pm x^6$.

\begin{Lemma}\label{H:lem:H23}
If $c_1=c_2=0$, then $H_2(G)=0$ and $H_3(G)=-c_3^2$.
\end{Lemma}

\begin{proof}
By~\eqref{H:eq:G}, $a_0=1$, $a_1=c_1=0$, $a_2=c_2=0$ and $a_3=c_3+c_1=c_3$. So $H_2=a_0a_2-a_1^2=0$, and $H_3=\det\begin{pmatrix}1&0&0\\0&0&c_3\\0&c_3&a_4\end{pmatrix}=-c_3^2$.
\end{proof}

\begin{MTheorem}\label{H:th:H1}
Let $\rho$ be one of the polynomials~\eqref{H:eq:H24}. Then $H_2(G)=0$, and $H_n(G)\ne0$ for every $n\ne2$. More precisely, $\nu_3(H_3(G))=2$ and
$$
\nu_3\bigl(H_n(G)\bigr)=[\,n\equiv2,3,16,17\pmod{18}\,]\qquad(n\ge4).
$$
\end{MTheorem}

\begin{proof}
For $\bar\rho=1+x^4\pm x^6$ the continued fraction of $u=\hat{\bar G}$ has $\deg a_1=1$ and then the period of degrees $(3,1,1,1,1,1,1,1,1,1,1,1,3,1)$ (total degree
$18$); this is shown by the computation (a repeated state). So $s_1=1$, the first gap is $\{2,3\}$, and the gaps are the $n\equiv2,3,16,17\pmod{18}$. The
computation of Theorem~\ref{H:th:G4}(iv) succeeds for each of the $24$ classes modulo~$9$, and the excused set of Theorem~\ref{H:th:G4}(v) is $E=\{2,3\}$ (here
$\Lambda_1\equiv0\pmod9$, as $H_2=0$). By Theorem~\ref{H:th:G4}(v), $\nu_3(H_n)=[\,n\text{ is a gap}\,]$ for $n\ge4$. Finally $H_2=0$ and $H_3=-c_3^2=-9$ by
Lemma~\ref{H:lem:H23}. The computation is done by the program \texttt{certH1.sage} (with \texttt{autoG.sage}), and is part of the proof.
\end{proof}

\begin{MTheorem}\label{H:th:H2}
Let $\rho=1+c_3x^3+c_4x^4+c_5x^5+c_6x^6\in\Z[x]$ with
$$
c_3\equiv\pm3\pmod9,\qquad c_4\equiv1\pmod3,\qquad c_5\equiv0\pmod3,\qquad c_6\equiv1,4,5,8\pmod9 .
$$
Then $H_2(G)=0$, $\nu_3(H_3(G))=2$, $\nu_3(H_n(G))=[\,n\equiv2,3,16,17\pmod{18}\,]$ for $n\ge4$, and $H_n(G)\ne0$ for every $n\ne2$.
For $c_6\equiv2,7\pmod9$ (and the other conditions) the law fails at some gap of the periodic part: $\nu_3(H_n)\ge2$ there.
\end{MTheorem}

\begin{proof}
Here $\bar\rho=1+x^4\pm x^6$, as in Theorem~\ref{H:th:H1}, with the same continued fraction. The conditions define $2\cdot3\cdot3\cdot6=108$ classes of $\rho$ modulo~$9$
(of degree~$6$). For each of them the computation of Theorem~\ref{H:th:G4} was done (program \texttt{familyH.sage}, which is part of the proof): it succeeds, with the excused set
$E=\{2,3\}$, exactly for the $72$ classes with $c_6\equiv1,4,5,8\pmod9$, and it finds $\varphi_c(V)\equiv0$ for some $V$ of the orbit for the $36$ classes with
$c_6\equiv2,7\pmod9$. As the computation depends only on $\rho$ modulo~$9$ and on $\deg\rho=6$, Theorem~\ref{H:th:G4}(v) applies to every $\rho$ of the $72$ classes;
Lemma~\ref{H:lem:H23} gives $H_2=0$ and $H_3=-c_3^2$, with $\nu_3(c_3)=1$.
\end{proof}

Theorem~\ref{H:th:H1} is the case $c_3=\pm3$, $c_4\in\{1,-2\}$, $c_5\in\{0,\pm3\}$, $c_6=\pm1$ (that is $c_6\equiv1,8\pmod9$) of Theorem~\ref{H:th:H2}. The congruence on $c_6$ is
of the same kind as the condition $c_3\equiv1,4,5,8\pmod9$ of Method~L (case~K, for $f=xG$).

\begin{Example}
$\rho=1+3x^3+x^4+x^6$: $H_1,\dots,H_8=1,\ 0,\ -9,\ 71,\ 29,\ -484,\ -4364,\ 11168$, and the valuations $\nu_3(H_n)$ for $n=1,\dots,20$ are
$0,\ \infty,\ 2,\ 0,\dots,0,\ 1,\ 1,\ 0,\ 0,\ 1$ (the $1$'s at $n=16,17,20$).
\end{Example}

\section{What is not proved}\label{H:sec:open}

\begin{itemize}
\item \emph{The other polynomials with exactly one zero.} The search counts $86770$ polynomials with exactly one zero for $n\le130$ and no observed law; nothing is
proved for them. \redtext{In particular, for $\rho=1+x+x^2+x^3+x^4$ (for which we conjecture $H_n(G)\ne0$ for $n\ne2$) no law is
seen, and the statement is not proved.}
\item \emph{The whole family.} The classes modulo~$9$ with $c_1=c_2=0$, $\deg\rho=6$, $\bar\rho=1+x^4\pm x^6$ (and $c_3\equiv\pm3\pmod9$) are settled by Theorem~\ref{H:th:H2} for every $c_6\equiv1,4,5,8\pmod 9$; for $c_6\equiv2,7\pmod9$ the law of excess~$1$ fails, and
\redtext{whether $H_n\ne0$ for $n\ne2$ is not known} (an example: $\rho=1+3x^3+x^4+2x^6$).
\end{itemize}

\startcase{I}
\part{Base three, shift one, no zero: Method P and the prime 3 at the gaps}

\section{Setting}\label{I:sec:setting}

Let $\rho(x)=1+c_1x+c_2x^2+\cdots+c_rx^r\in\Z[x]$, with $c_i=0$ for $i>r$, and
\begin{equation}\label{I:eq:G}
G(x)=\prod_{k\ge0}\rho\bigl(x^{3^k}\bigr)=\sum_{n\ge0}g_nx^n,\qquad G(x)=\rho(x)\,G(x^3),\quad G(0)=1 .
\end{equation}
For a power series $F=\sum F_ix^i$ let $H_n(F)=\det(F_{i+j})_{0\le i,j\le n-1}$, $H_0(F)=1$. This part is about the series
$$
f=\frac{G-1}{x}=\sum_{m\ge0}g_{m+1}x^m,\qquad H_n:=H_n(f)=\det\bigl(g_{i+j+1}\bigr)_{0\le i,j\le n-1},
$$
in the case where \emph{no} $H_n$ vanishes. Since $H_1=f_0=g_1=c_1$, this needs $c_1\ne0$. We write $\nu_3$ for the $3$-adic valuation, a bar for the
reduction modulo~$3$, and $[\,P\,]$ for $1$ if $P$ holds and $0$ otherwise.

Both methods work at the prime $3=b$. Modulo~$3$, $\bar G=\bar\rho^{-1/2}$ (Lemma~\ref{I:lem:sqrt}), so the continued fraction of $\bar f$ over $\F_3(z)$ is periodic, and
$3\nmid H_n$ exactly when $n$ is the degree of a convergent denominator (Lemma~\ref{I:lem:hank3}). Method I1 is the case without gaps; Method I2 decides the $3$-adic
valuation at the gaps modulo~$9$ by a finite automaton. They are the methods G1 and G4 of the case $f=G$ (Theorems~\ref{G:th:P} and~\ref{G:th:G4}), adapted to the
shift. To keep this part self-contained, all the lemmas are stated and proved again.

\medskip
\begin{center}
\footnotesize\renewcommand{\arraystretch}{1.15}\setlength{\tabcolsep}{2pt}
\begin{tabular}{c|l|l|l}
 & hypothesis on $\rho$ & law, $n\ge1$ & method\\ \hline
I1 & every partial quotient of $\hat{\bar f}$ has degree $1$ ($\rho$ mod $3$) & $3\nmid H_n$ & periodic cont.\ fraction over $\F_3$\\ \hline
I2 & $c_1\ne0$, partial quotients of $\hat{\bar f}$ of degree $\le3$, & $\nu_3(H_n)=[\,n\text{ gap}\,]$ $(n\ge2)$ & cont.\ fraction over $\F_3[z]$,\\[-2pt]
   & an automaton mod $9$ never meets $0$ ($\rho$ mod $9$) & & determinants mod $9$, Frobenius
\end{tabular}
\end{center}

\medskip\noindent
\emph{Reach.} In the search (Section~\ref{intro:search} of the introduction; $\deg\rho\le10$, $|c_i|\le10$, $1064052$ polynomials) $20632$ sequences have no zero $H_n$ for $n\le2000$ and a law.
Theorems I1 and I2 prove $H_n\ne0$ for every $n\ge1$ for $20232$ of them: I1 (the $3\nmid H_n$ classes $\bar\rho=1\pm x$, $1\pm x+x^4$, $1+x+x^7$, $1-x-x^7$) for $17892$,
and I2 for the other $2340$, which have a $3$-adic law of period~$9$ (Examples~\ref{I:ex:deg3} and~\ref{I:ex:deg3b}). The other $400$ are open (Section~\ref{I:sec:open}).

\section{Known results}\label{I:sec:known}

\begin{Lemma}[{\cite[Thm.~2.1]{p94}}]\label{I:lem:p94}
Let $K$ be a field and $F\in K[[x]]$. The integers $m\ge0$ with $H_m(F)\ne0$ are exactly the indices $s_j$ of the H-fraction of~$F$.
\end{Lemma}

Lemma~\ref{I:lem:hank3} below is the form of this lemma that we use; we prove it, in the language of continued fractions over $\F_3(z)$.
Over a finite field, the ultimate periodicity of the continued fraction of a quadratic irrationality goes back to Artin~\cite{Artin}. In this part it is never
used as an assumption: for a given $\rho$ the periodicity is \emph{shown} by the computation, which finds a repeated state.

\section{Continued fractions over \texorpdfstring{$\F_3$}{F3}, and the Hankel determinants modulo 9}\label{I:sec:cf}

\begin{Lemma}\label{I:lem:sqrt}
In $\F_3[[x]]$, $\bar\rho\,\bar G^{\,2}=1$.
\end{Lemma}

\begin{proof}
In characteristic~$3$, $\bar G(x^3)=\bar G(x)^3$, so \eqref{I:eq:G} gives $\bar G=\bar\rho\,\bar G^3$; as $\bar G(0)=1$, $\bar G$ is invertible, and $\bar\rho\bar G^2=1$.
\end{proof}

\subsection{Notation}
Let $K=\F_3$ and $\cL=K((z^{-1}))$. For $0\ne w\in\cL$ let $\deg w$ be the largest $k$ with $[z^k]w\ne0$, and $|w|=3^{\deg w}$, $|0|=0$; this absolute
value is multiplicative and ultrametric. The \emph{polynomial part} $\lfloor w\rfloor\in K[z]$ is the sum of the terms $z^k$, $k\ge0$, of~$w$, and $\Res w$ is
the coefficient of~$z^{-1}$. For a power series $F=\sum_mF_mx^m$ (over $\Z$ or $K$) and a polynomial $Q=\sum_mQ_mz^m$ put
\begin{equation}\label{I:eq:pair}
L_F(Q)=\sum_{m\ge0}Q_mF_m,\qquad\text{so that}\qquad L_{F}(Q)=\Res\bigl(Q\,\hat F\bigr)\ \text{ over }K,\qquad \hat F=\sum_{m\ge0}F_mz^{-m-1} .
\end{equation}
Then $\det\bigl(L_F(z^{i+l})\bigr)_{0\le i,l\le n-1}=H_n(F)$. For the series of this part,
\begin{equation}\label{I:eq:shift}
L_f(Q)=\sum_mQ_m\,g_{m+1}=L_G(zQ)\qquad(Q\in\Z[z]),
\end{equation}
and, over $K$, $\hat{\bar f}=z\,\hat{\bar G}-1$.

\subsection{Continued fractions}
Let $u\in\cL$ with $|u|<1$ and $u\notin K(z)$. Put $\zeta_1=1/u$, $a_j=\lfloor\zeta_j\rfloor$, $\zeta_{j+1}=1/(\zeta_j-a_j)$; then $\deg a_j\ge1$ and $u=[0;a_1,a_2,\dots]$.
With $p_{-1}=1$, $p_0=0$, $q_{-1}=0$, $q_0=1$, $p_j=a_jp_{j-1}+p_{j-2}$, $q_j=a_jq_{j-1}+q_{j-2}$, and $s_j=\deg q_j=d_1+\cdots+d_j$, $d_j=\deg a_j$, one has
$p_jq_{j-1}-p_{j-1}q_j=\pm1$ and
\begin{equation}\label{I:eq:err}
e_j:=q_ju-p_j,\qquad |e_j|=3^{-s_{j+1}}\qquad(j\ge0).
\end{equation}
The \emph{gaps} are the integers $n$ with $s_j<n<s_{j+1}$ for some $j$; they exist after $s_j$ exactly when $d_{j+1}\ge2$.

\begin{Lemma}[best approximation]\label{I:lem:best}
Let $j\ge0$, $Q\in K[z]$ nonzero with $\deg Q<s_{j+1}$, and $P\in K[z]$. Then $|Qu-P|\ge3^{-s_{j+1}}$.
\end{Lemma}

\begin{proof}
Write $Q=\alpha q_j+\beta q_{j+1}$, $P=\alpha p_j+\beta p_{j+1}$ with $\alpha,\beta\in K[z]$ (the determinant is $\pm1$). If $\beta=0$, then $|Qu-P|=|\alpha e_j|\ge|e_j|$. If
$\beta\ne0$, then $|\alpha q_j|=|\beta q_{j+1}|$ (as $\deg Q<s_{j+1}$), so $\alpha\ne0$, $|\alpha e_j|=|\beta|3^{s_{j+1}-s_j}3^{-s_{j+1}}>|\beta e_{j+1}|$, and
$|Qu-P|=|\alpha e_j|\ge3^{-s_{j+1}}$.
\end{proof}

\begin{Lemma}\label{I:lem:hank3}
Let $F\in K[[x]]$ with $u=\hat F\notin K(z)$. Then $H_n(F)\ne0$ if and only if $n$ is one of the~$s_j$.
\end{Lemma}

\begin{proof}
$H_n(F)=0$ if and only if some nonzero $Q$ with $\deg Q<n$ has $L_F(z^iQ)=0$ for $0\le i<n$, that is $|Qu-\lfloor Qu\rfloor|\le3^{-n-1}$. Let $s_j<n\le s_{j+1}$.
If $n=s_{j+1}$ there is no such $Q$ by Lemma~\ref{I:lem:best}; if $n<s_{j+1}$, $Q=q_j$ works by~\eqref{I:eq:err}.
\end{proof}

\begin{Lemma}[corank one]\label{I:lem:corank}
Let $A$ be a symmetric $n\times n$ matrix over $\Z_{(3)}$ whose reduction modulo~$3$ has rank~$n-\kappa$. Then $3^\kappa\mid\det A$. If $\kappa=1$ and
$w\in\Z_{(3)}^n$ reduces to a nonzero vector of the kernel of $\bar A$, then $\nu_3(\det A)=1$ if and only if $w^{\mathsf T}Aw\not\equiv0\pmod9$.
\end{Lemma}

\begin{proof}
There is $U\in GL_n(\Z_{(3)})$ such that the last $\kappa$ columns of $U$ reduce to a basis of $\ker\bar A$; then the last $\kappa$ columns of
$A'=U^{\mathsf T}AU$ are $\equiv0\pmod3$, and so are its last $\kappa$ rows, as $A'$ is symmetric; so $3^\kappa\mid\det A'=\pm\det A\cdot(\det U)^2$. If $\kappa=1$, take $w$ as the
last column of $U$ (possible, as $\bar w\ne0$). Write $A'=\begin{pmatrix}B&c\\c^{\mathsf T}&\lambda\end{pmatrix}$ with $\lambda=w^{\mathsf T}Aw$; $\bar B$ is invertible and
$c\equiv0\pmod3$, so $\det A'=\det B\,(\lambda-c^{\mathsf T}B^{-1}c)\equiv\det B\cdot\lambda\pmod9$, with $\det B$ a unit and $3\mid\lambda$.
\end{proof}

\begin{Lemma}[a gap modulo $9$]\label{I:lem:gap}
Let $F\in\Z[[x]]$, $u=\hat{\bar F}\notin K(z)$, and $j\ge0$ with $d=d_{j+1}\ge2$. Let $Q\in\Z[z]$ with $\bar Q=q_j$ and $\deg Q\le s_j+d-2$, and put
$\Lambda_j=L_F(Q^2)=\sum_{i,l}Q_iQ_lF_{i+l}$. Then $3\mid\Lambda_j$, the class of $\Lambda_j$ modulo $9$ does not depend on the choice of~$Q$, and, with $s=s_j$:
\begin{enumerate}
\item[(i)] $\nu_3(H_{s+r}(F))\ge\min(r,d-r)$ for $1\le r\le d-1$; in particular $\nu_3(H_{s+r}(F))\ge2$ for $2\le r\le d-2$;
\item[(ii)] for $r=1$ and for $r=d-1$: $\nu_3(H_{s+r}(F))=1$ if and only if $\Lambda_j\not\equiv0\pmod9$.
\end{enumerate}
\end{Lemma}

\begin{proof}
\emph{The class of $\Lambda_j$.} Modulo~$3$, $\Lambda_j\equiv\Res(q_j^2u)=\Res(q_jp_j)+\Res(q_je_j)=\Res(q_je_j)=0$, since $\deg(q_je_j)=-d\le-2$. If $Q'=Q+3T$ with
$\deg T\le s+d-2$, then $L_F(Q'^2)-L_F(Q^2)=6L_F(QT)+9L_F(T^2)$, and $L_F(QT)\equiv\Res(\bar Tq_ju)=\Res(\bar Te_j)=0\pmod3$, as $\deg(\bar Te_j)\le-2$.

\emph{A basis.} Let $n=s+r$. For $k<j$ let $Q_k\in\Z[z]$ be a lift of $q_k$ of the same degree, and take the polynomials $z^aQ_k$ $(k<j$,
$0\le a<d_{k+1})$ and $z^aQ$ $(0\le a<r)$; we may take $\deg Q=s$. Their degrees are $0,1,\dots,n-1$, once each (as $s_{k+1}=s_k+d_{k+1}$), and their leading coefficients
are units. So the matrix $A=\bigl(L_F(gh)\bigr)_{g,h}$ is $T(L_F(z^{i+l}))T^{\mathsf T}$ with $T$ triangular with unit diagonal, and $\det A=\epsilon H_n(F)$ with $\epsilon$ a unit.

\emph{The reduction of $A$ modulo~$3$.} By~\eqref{I:eq:pair}, $\bar A$ has the entries $\Res(\bar g\bar h u)$. For $k<k'\le j$ and $a<d_{k+1}$, $b<d_{k'+1}$ (or
$b<r$ if $k'=j$): $\Res(z^{a+b}q_kq_{k'}u)=\Res(z^{a+b}q_ke_{k'})$, and $\deg(z^{a+b}q_ke_{k'})\le(d_{k+1}-1)+(d_{k'+1}-1)+s_k-s_{k'+1}\le-2$, so this is~$0$. For
$k=k'$ the entry is $\Res(z^{a+b}\omega_k)$ with $\omega_k=q_ke_k$, $\deg\omega_k=-d_{k+1}$: it is $0$ for $a+b\le d_{k+1}-2$ and a unit for $a+b=d_{k+1}-1$.
So $\bar A$ is block diagonal; the block of $k<j$ is invertible (triangular with respect to the anti-diagonal), and the block of $Q$ is the $r\times r$ Hankel
matrix $(h_{a+b})$ with $h_m=0$ for $m\le d-2$ and $h_{d-1}\ne0$. Its row $a$ is zero for $a<d-r$, and the rows $a\ge d-r$ are independent; so its corank is
$\min(r,d-r)$, and Lemma~\ref{I:lem:corank} gives~(i).

\emph{Corank one.} For $r=1$ and $r=d-1$ the corank is $1$, and the kernel of $\bar A$ is spanned by the basis vector of $Q$ itself ($a=0$): for $r=1$ the block is
$(h_0)=(0)$, and for $r=d-1$ the row $a=0$ of the block is zero. Lemma~\ref{I:lem:corank} with $w$ this vector gives $w^{\mathsf T}Aw=L_F(Q^2)=\Lambda_j$, hence~(ii).
\end{proof}

\section{Method I1 (P): no gap}\label{I:sec:P}

\begin{MTheorem}\label{I:th:P}
Let $\rho\in\Z[x]$, $\rho(0)=1$, and suppose that every partial quotient of the continued fraction of $u=\hat{\bar f}\in\F_3((z^{-1}))$ has degree~$1$. Then
$$
3\nmid H_n\qquad(n\ge1);
$$
in particular $H_n\ne0$ for every $n\ge1$. The hypothesis depends only on $\rho$ modulo~$3$. It implies $c_1\not\equiv0\pmod3$, and that $\bar\rho$ is not a square; when
$\bar\rho$ is not a square the continued fraction is ultimately periodic, and the hypothesis is decided by a finite computation.
\end{MTheorem}

\begin{proof}
Reduction modulo~$3$ commutes with determinants, so $H_n\bmod3=H_n(\bar f)$. If $\bar\rho$ is a square, $\bar G=\bar\rho^{-1/2}$ and $\bar f$ are rational, the
continued fraction of $u$ is finite and the hypothesis fails. Otherwise $u=z\hat{\bar G}-1$ is a quadratic irrationality (Section~\ref{I:sec:I2}), the partial quotients
have degree $\ge1$, and $s_j=d_1+\cdots+d_j=j$ for every $j$; by Lemma~\ref{I:lem:hank3}, $H_n(\bar f)\ne0$ for every~$n$. The first partial quotient has degree
$-\deg u=1$ if and only if $\bar f_0=c_1\not\equiv0$. Finally $\bar f$ depends only on $\bar\rho$, and the continued fraction of a quadratic irrationality over the finite field
$\F_3$ runs through finitely many states $(P,Q)$ (complete quotients $(P+\sqrt D)/Q$ of bounded degree), so it is ultimately periodic \cite{Artin}, and a repeated state is
a finite certificate (\texttt{quad\_period} of \texttt{cf3.sage}).
\end{proof}

\begin{Example}\label{I:ex:P}
For $\rho\equiv1-x\pmod 3$ (and $1+x$, its image under $x\mapsto-x$, which changes $H_n$ into $(-1)^nH_n$) the continued fraction of $u$ has $d_j=1$ for all $j$, with
period~$2$ after the first partial quotient. For $\rho=1-x$ the determinants $H_1,\dots,H_{10}$ are $-1,1,2,1,-1,1,2,4,-16,-20$, all prime to~$3$. On the other
hand $\rho=1+x+x^2$ gives $G=1/(1-x)$, $\bar\rho=(1-x)^2$ is a square, and $H_n=0$ for $n\ge2$.
\end{Example}

\section{Method I2: the prime 3 at the gaps}\label{I:sec:I2}

\subsection{The continued fraction}
Suppose that $\bar\rho$ is not a square in $\F_3[x]$. By Lemma~\ref{I:lem:sqrt}, $(z\hat{\bar G})^2=\bar G(1/z)^2=1/\bar\rho(1/z)$. So $u:=\hat{\bar f}=z\hat{\bar G}-1$ is a
quadratic irrationality over $K(z)$: it is not rational, for otherwise $\bar G$ would be a rational function whose square is $1/\bar\rho$, and $\bar\rho$ would be a square
(unique factorization, $\bar\rho(0)=1$). Let $u=[0;a_1,a_2,\dots]$, with $p_j,q_j,s_j,d_j$ as in Section~\ref{I:sec:cf}. As $(1+y)^{-1/2}\equiv1+y\pmod{(3,y^2)}$:
\begin{itemize}
\item if $c_1\not\equiv0\pmod3$, then $\bar f_0\ne0$, $d_1=1$, and $0$ and $1$ are not gaps;
\item if $c_1\equiv0\pmod3$ and $c_2\not\equiv0\pmod 3$, then $\bar G\equiv1+c_2x^2\pmod{x^3}$, $u=c_2z^{-2}+\cdots$, $d_1=2$, and the first gap is $\{1\}$;
\item if $c_1\equiv c_2\equiv0\pmod3$, then $d_1\ge3$, and the first gap contains $1$ and $2$.
\end{itemize}
In the second case we say that the gap $j=0$ is \emph{excused}: it contains only $n=1$, where $H_1=c_1$ is known (and $\ne0$ by assumption). In the other cases no gap is excused.
For $j\ge0$ with $d_{j+1}\ge2$ let $\Lambda_j=L_f(Q_j^2)=L_G(zQ_j^2)$, where $Q_j$ is a lift of $q_j$ of degree $s_j$; by Lemma~\ref{I:lem:gap}, $\Lambda_j\bmod9$ is well
defined and divisible by~$3$. Note $\Lambda_0=L_f(1)=f_0=c_1$.

\subsection{The automaton}
Suppose the continued fraction is periodic from the index $j_0$ on, with period $\ell$: $a_{i+\ell}=a_i$ for $i>j_0$. Let
$M=\prod_{i=j_0+1}^{j_0+\ell}\begin{pmatrix}a_i&1\\1&0\end{pmatrix}$, $\tau=\operatorname{tr}M$, $\delta=\det M=(-1)^\ell$, and define $\alpha_k,\beta_k\in K[z]$ by
$M^k=\alpha_kM+\beta_kI$ (Cayley--Hamilton: $\alpha_0=0$, $\beta_0=1$, $\alpha_{k+1}=\tau\alpha_k+\beta_k$, $\beta_{k+1}=-\delta\alpha_k$). Let $A_k,B_k\in\Z[z]$ be
defined by $A_0=0$, $B_0=1$ and, for $k\ge0$ and $e\in\{0,1,2\}$,
\begin{equation}\label{I:eq:rec}
A_{3k+e}=A_k(z^3)\,\hat\alpha_{3+e}+B_k(z^3)\,\hat\alpha_e,\qquad B_{3k+e}=A_k(z^3)\,\hat\beta_{3+e}+B_k(z^3)\,\hat\beta_e,
\end{equation}
where $\hat\alpha_m,\hat\beta_m$ are the lifts of $\alpha_m,\beta_m$ with coefficients in $\{-1,0,1\}$. For each $c$ with $j_0\le c<j_0+\ell$ and $d_{c+1}\ge2$ (a
\emph{gap class}) let $\hat Q_c,\hat Q_{c+\ell}$ be the lifts of $q_c,q_{c+\ell}$ with coefficients in $\{-1,0,1\}$.
Let $W=\{t\in\Z:\ t_-\le t\le t_+\}$ with $t_-=-\lfloor r/2\rfloor-2$ and $t_+$ at least half the degree of every product of two of the $\hat\alpha_m,\hat\beta_m$
$(m\le5)$, and larger than $1+\deg\hat Q_{c+\ell}^2$ for every gap class~$c$. Put
$$
V_k=\Bigl(L_G(z^tA_k^2),\ L_G(z^tA_kB_k),\ L_G(z^tB_k^2)\Bigr)_{t\in W}\in(\Z/9\Z)^{3|W|},
$$
where $L_G(z^tF)=\sum_mF_m\,g_{m+t}$ with $g_m=0$ for $m<0$, and for each gap class $c$ let $\varphi_c$ be the linear form
$$
\varphi_c(V_k)=L_G\bigl(zA_k^2\,\hat Q_{c+\ell}^2\bigr)+2L_G\bigl(zA_kB_k\,\hat Q_{c+\ell}\hat Q_c\bigr)+L_G\bigl(zB_k^2\,\hat Q_c^2\bigr)\bmod9,
$$
a linear combination of the coordinates of $V_k$ (expand $z\hat Q_{c+\ell}^2$, $z\hat Q_{c+\ell}\hat Q_c$, $z\hat Q_c^2$ in powers of~$z$; the exponents are in~$W$).

\begin{MTheorem}\label{I:th:I2}
Let $\rho\in\Z[x]$ with $\rho(0)=1$, $c_1\ne0$, and $\bar\rho$ not a square modulo~$3$; let $f=(G-1)/x$, and $u$, $a_j$, $s_j$, $\Lambda_j$ as above.
\begin{enumerate}
\item[(i)] For $n\ge0$: $3\nmid H_n$ if and only if $n$ is one of the $s_j$.
\item[(ii)] Let $j\ge0$ with $d=d_{j+1}\ge2$. Then $\nu_3(H_{s_j+r})\ge2$ for $2\le r\le d-2$, and for $r\in\{1,d-1\}$:
$\nu_3(H_{s_j+r})=1$ if and only if $\Lambda_j\not\equiv0\pmod9$.
\item[(iii)] The law
\begin{equation}\label{I:eq:I2law}
\nu_3\bigl(H_n\bigr)=[\,n\text{ is a gap}\,]\qquad(n\ge2)
\end{equation}
holds if and only if $d_j\le3$ for every $j\ge1$ and $\Lambda_j\not\equiv0\pmod9$ for every $j\ge0$ with $d_{j+1}\ge2$ which is not excused. Then $H_n\ne0$ for every $n\ge1$.
\item[(iv)] (The automaton.) There are matrices $M_0,M_1,M_2$ over $\Z/9\Z$ with $V_{3k+e}=M_eV_k$ for all $k\ge0$, $e\in\{0,1,2\}$; and $\Lambda_{c+\ell k}\equiv\varphi_c(V_k)\pmod9$
for every gap class $c$ and every $k\ge0$. Hence the set $\{V_k:k\ge0\}$ is the orbit of $V_0$ under the monoid generated by $M_0,M_1,M_2$; it is finite, and
the condition of~(iii) holds if and only if $d_j\le3$ for all~$j$, $\Lambda_j\not\equiv0\pmod 9$ for the gaps with $j<j_0$ which are not excused, and $\varphi_c(V_k)\ne0$ for every
gap class~$c$ and every $k\ge0$, except $(c,k)=(0,0)$ when $j_0=0$ and the gap $j=0$ is excused.
\end{enumerate}
Everything depends only on $\rho$ modulo~$9$ (with $c_1\ne0$) and on $r=\deg\rho$, through the size of the window~$W$.
\end{MTheorem}

So, for a given $\rho$, the law~\eqref{I:eq:I2law} is decided by a finite computation: the continued fraction (a repeated state proves the period), then the orbit of
$V_0$, computed through the reduction of Lemma~\ref{I:lem:reduce}. This is the program \texttt{autoG.sage} (function \texttt{analyse\_G} with \texttt{shift=-1},
and \texttt{zero\_at=1} when the gap $j=0$ is excused), which is part of the proof for each~$\rho$.

\begin{proof}
(i) is Lemma~\ref{I:lem:hank3} for $F=\bar f$, since $H_n(f)\bmod 3=H_n(\bar f)$. (ii) is Lemma~\ref{I:lem:gap} for $F=f$, with $L_f(Q^2)=L_G(zQ^2)$ by~\eqref{I:eq:shift}.

(iii) By (i), $\nu_3(H_n)=0$ at the $s_j$. A gap $n\ge2$ lies after some $s_j$, and $j$ is not excused (the excused gap is $\{1\}$). If some $d_{j+1}\ge4$, the integer
$s_j+2\ge2$ is a gap with $\nu_3\ge2$ by~(ii); if all $d_{j}\le3$, every gap is $s_j+1$ or $s_j+d_{j+1}-1$, and (ii) applies. So the law holds if and only if the condition
holds. Then every $\nu_3(H_n)$, $n\ge2$, is finite, and $H_1=c_1\ne0$.

(iv) This is the proof of Theorem~\ref{G:th:G4}, with the functional $L_f=L_G(z\,\cdot\,)$; we give it in full.
\emph{The convergents.} For $c\ge j_0$ the matrices $\begin{pmatrix}a_i&1\\1&0\end{pmatrix}$, $c<i\le c+\ell$, multiply to a matrix $M_c$ conjugate to~$M$ (a
cyclic rotation of the same factors), so $M_c^k=\alpha_kM_c+\beta_kI$ with the same $\alpha_k,\beta_k$. As
$(q_{j},q_{j-1})=(q_{j-1},q_{j-2})\begin{pmatrix}a_j&1\\1&0\end{pmatrix}$, we get $(q_{c+\ell k},q_{c+\ell k-1})=(q_c,q_{c-1})M_c^k$, hence
$q_{c+\ell k}=\alpha_k\,q_{c+\ell}+\beta_k\,q_c$ $(k\ge0)$.

\emph{Frobenius.} In characteristic~$3$, $(\alpha M+\beta I)^3=\alpha^3M^3+\beta^3I$, as $M$ and $I$ commute, and $\alpha^3=\alpha(z^3)$ for $\alpha\in K[z]$. So
$M^{3k+e}=\alpha_k(z^3)M^{3+e}+\beta_k(z^3)M^e$, that is, as $M$ is not a scalar matrix (its trace has degree $s_{j_0+\ell}-s_{j_0}\ge1$),
$\alpha_{3k+e}=\alpha_k(z^3)\alpha_{3+e}+\beta_k(z^3)\alpha_e$ and $\beta_{3k+e}=\alpha_k(z^3)\beta_{3+e}+\beta_k(z^3)\beta_e$. By induction on $k$,
$A_k$ and $B_k$ reduce to $\alpha_k$ and~$\beta_k$.

\emph{Degrees.} Let $\lambda=\deg\tau=s_{j_0+\ell}-s_{j_0}\ge1$. Then $\deg\alpha_k=(k-1)\lambda$ for $k\ge1$ and $\deg\beta_k=(k-2)\lambda$ for $k\ge2$, $\beta_1=0$. In
\eqref{I:eq:rec} the first term has the larger degree, so $\deg A_{3k+e}=\deg\alpha_{3k+e}$ and the leading coefficient of $A_k$ is $\pm1$; the same holds for~$B_k$.
Hence $\hat Q:=A_k\hat Q_{c+\ell}+B_k\hat Q_c$ is a lift of $q_{c+\ell k}$ of degree $s_{c+\ell k}$, and by Lemma~\ref{I:lem:gap} and~\eqref{I:eq:shift},
$\Lambda_{c+\ell k}\equiv L_G(z\hat Q^2)=\varphi_c(V_k)\pmod9$.

\emph{The transfer.} For $S\in\Z[z]$ and $a\in\Z$, the relation $g_m=\sum_{i\equiv m\ (3)}c_ig_{(m-i)/3}$, which is~\eqref{I:eq:G} (valid for every $m\in\Z$ with $g_m=0$ for $m<0$), gives
\begin{equation}\label{I:eq:transfer}
L_G\bigl(z^aS(z^3)\bigr)=\sum_kS_k\,g_{3k+a}=\sum_{\substack{0\le i\le r\\ i\equiv a\ (3)}}c_i\,L_G\bigl(z^{(a-i)/3}S\bigr).
\end{equation}
Now $A_{3k+e}^2=A_k^2(z^3)\hat\alpha_{3+e}^2+2(A_kB_k)(z^3)\hat\alpha_{3+e}\hat\alpha_e+B_k^2(z^3)\hat\alpha_e^2$, and similarly for
$A_{3k+e}B_{3k+e}$ and $B_{3k+e}^2$. Expanding $z^t\hat\alpha_{3+e}^2$ etc.\ in powers $z^a$ and applying~\eqref{I:eq:transfer}, each coordinate of $V_{3k+e}$ is a fixed
linear combination (coefficients $c_i$ and coefficients of the $\hat\alpha,\hat\beta$, modulo~$9$) of the numbers $L_G(z^{t'}S)$, $S\in\{A_k^2,A_kB_k,B_k^2\}$, with
$t'=(t+a'-i)/3$, $0\le a'\le 2t_+$, $0\le i\le r$. So $(t_--r)/3\le t'\le t_+$, and $(t_--r)/3\ge t_-$ as $t_-\le-r/2$: $t'\in W$, and
$V_{3k+e}=M_eV_k$ with $M_e$ independent of~$k$. Finally $V_k\in(\Z/9\Z)^{3|W|}$, a finite set. The exception $(c,k)=(0,0)$ is the excused gap $\{1\}$; for $k\ge1$ the
gap after $s_{c+\ell k}$ has $d=d_{c+1}$ and is tested.
\end{proof}

\begin{Lemma}[the reduction used by the program]\label{I:lem:reduce}
Let $N=3|W|$, let $O\subset(\Z/9\Z)^N$ (row vectors) be a submodule which contains every $\varphi_c$ and satisfies $OM_e\subset O$ $(e=0,1,2)$, and let
$h_1,\dots,h_D$ generate~$O$. Write $h_iM_e=\sum_lT_e[i,l]h_l$ and $\varphi_c=\sum_iF_c[i]h_i$, and put $y_k=(h_i\cdot V_k)_{1\le i\le D}\in(\Z/9\Z)^D$. Then
$y_{3k+e}=T_ey_k$ and $\varphi_c(V_k)=F_c\cdot y_k$. Hence the condition of Theorem~\ref{I:th:I2}(iv) on the $\varphi_c(V_k)$ holds if and only if $F_c\cdot y\ne0$ for every
$y$ in the orbit of $y_0$ under $T_0,T_1,T_2$ (for $k\ge1$: the words $T_{e_0}\cdots T_{e_m}y_0$ with $e_m\ne0$).
\end{Lemma}

\begin{proof}
$h_i\cdot V_{3k+e}=h_iM_eV_k=\sum_lT_e[i,l]\,h_l\cdot V_k$, and $\varphi_c\cdot V_k=\sum_iF_c[i]\,h_i\cdot V_k$. The base-$3$ digits of $k=\sum_{i\le m}e_i3^i$ ($e_m\ne0$) give
$V_k=M_{e_0}\cdots M_{e_m}V_0$.
\end{proof}

The program takes for $O$ the smallest such module (generated by the $\varphi_cM_{e_1}\cdots M_{e_m}$), stored in Howell form (an echelon basis over $\Z/9\Z$ in
which membership is tested by reduction); the coefficients $T_e$, $F_c$ are found by that reduction, and the identities of Lemma~\ref{I:lem:reduce} are then exact.
For instance, for $\rho=1-3x-2x^2-2x^3$ one has $N=234$, $D=63$, and the orbit of $y_0$ has one element; for $\rho=1+9x+x^2+x^3$, $D=62$ and $4$ elements.

\section{Examples}\label{I:sec:ex}

\begin{Example}\label{I:ex:deg3}
Let $\rho=1+c_1x+c_2x^2+c_3x^3$ with $c_1\equiv0\pmod 3$, $c_1\ne0$, $c_2\equiv1\pmod 3$ and $c_3\equiv\pm1\pmod3$, that is $\bar\rho=1+x^2\pm x^3$, which is not a square.
The continued fraction of $u=\hat{\bar f}$ has $d_1=2$ (the gap $\{1\}$ is excused), and then the degrees $(1,1,1,1,1,2,2,1,1,1,1,1,2,2)$ repeated (period $\ell=14$, $\lambda=18$);
so the gaps are $1$ and the $n\ge2$ with $n\equiv1$ or $8\pmod 9$. The automaton of Theorem~\ref{I:th:I2}, run on the $3\cdot3\cdot6=54$ classes of $(c_1,c_2,c_3)$ modulo~$9$, gives
$$
\nu_3(H_n)=[\,n\equiv1,8\pmod 9\,]\qquad(n\ge2)
$$
if and only if either $c_1\equiv0\pmod 9$ and $c_3\equiv\pm1,\pm4\pmod9$, or $c_1\equiv\pm3\pmod 9$ and $c_3\equiv\pm2\pmod 9$.
In these $24$ classes $H_n\ne0$ for every $n\ge1$. For instance, for $\rho=1-3x-2x^2-2x^3$ the determinants $H_1,\dots,H_{10}$ are
$-3$, $11$, $614$, $18931$, $-73447$, $-5064455$, $261896272$, $10794732960$, $-7780588361800$, $-423109943876760$, with $\nu_3=1,0,0,0,0,0,0,1,0,1$ (here the orbit of the
automaton has one state); for $\rho=1+9x+x^2+x^3$ they have $\nu_3=2,0,0,0,0,0,0,1,0,1$ ($H_1=9$, the excused gap). For $\rho=1+3x+x^2+x^3$, outside these classes,
$\nu_3(H_{10})=3$ and the law fails. The classes with $c_1\equiv0\pmod 9$ also contain $c_1=0$, where $H_1=0$ (the case with one zero), with the same condition on~$c_3$.
\end{Example}

\begin{Example}\label{I:ex:deg3b}
Let $\bar\rho=1\pm x+x^2\pm x^3$ (four classes modulo~$3$). The continued fraction of $u$ has $d_1=1$ and then the degrees $(1,1,3,1,1,1,1,1,1,3,1,1,1,1)$ repeated
($\ell=14$, $\lambda=18$), so the gaps are the pairs $\{n,n+1\}$ with $n\equiv4\pmod9$. Theorem~\ref{I:th:I2} proves $\nu_3(H_n)=[\,n\equiv4,5\pmod 9\,]$ $(n\ge2)$ for
$1296$ sequences of the search, for instance $\rho=1-2x+x^2+x^3+3x^5$ and $\rho=1+x-2x^2+x^3+3x^5$. Both integers of a gap are decided by the same~$\Lambda_j$. For
$\rho=1-2x+x^2+x^3+3x^5$ the gap classes are $c=3$ and $c=10$, $\Lambda_3\equiv6$ and $\Lambda_{10}\equiv3\pmod9$, and the reduced automaton has $5$ states, on which the
values of the forms $\varphi_c$ are $3$ or~$6$ (program \texttt{m4certificate.sage} of~\cite{HanM4}); for instance $H_4=300$, $H_5=-204$, $H_{13}=7669099869600$ and
$H_{14}=-606961685417568$ have $\nu_3=1$. For $\rho=1+x+x^2+x^3$ itself the automaton finds
$\Lambda_3\equiv0\pmod 9$ (the gap $\{4,5\}$), and the law fails.
\end{Example}

\section{What is not proved}\label{I:sec:open}

The $400$ open sequences of the search, by law. \redtext{For none of them is $H_n\ne0$ for all $n$ proved.}

\emph{(a) Laws at $p=3$ beyond the modulus $9$} ($28$ sequences). Two have $\nu_3(H_n)$ of period $27$ with values $0,1,2$ ($\rho=1-x-2x^2+x^3+3x^5-3x^6$ and its image
under $x\mapsto-x$; $\bar\rho=1\pm x+x^2\pm x^3$ as in Example~\ref{I:ex:deg3b}): the automaton finds $\Lambda_j\equiv0\pmod9$ for some $j$, where $\nu_3=2$. The $26$ sequences with $\nu_3(H_n)$ bounded,
without an observed period, have $\bar\rho=1+x+x^2+x^3+x^4+x^5$ or its image under $x\mapsto-x$: the period has $26$ partial quotients, all of degree $\le3$, and some $\Lambda_j\equiv0\pmod 9$.
Both need the gap lemma and the automaton modulo~$27$.

\emph{(b) Laws at $p=7$} ($304$ sequences: $7\nmid H_n$ for $12\le n\le 300$). All have $\rho\equiv1+cx\pmod 7$ with $c\in\{2,3,4,5\}$, and are not in a class of
Method~I1. Methods I1 and I2 work at the prime $3$ only (they use $\bar G^2=1/\bar\rho$ over $\F_3$), and say nothing modulo~$7$. Numerically, for $\rho=1+cx$, $c=2,3,4$, the
$J$-fraction of $\bar f$ over $\F_7$ exists for $400$ steps and its coefficients look $3$-automatic (the $3$-kernel, cut at $12$ terms, has $14$ elements); \redtext{a proof
would need this automatic $J$-fraction}.

\emph{(c) Other primes, and real laws} ($68$ sequences): $p\nmid H_n$ at $p=13$ ($14$, $\rho\equiv1+3x+10x^2+4x^3$ or $1+10x+10x^2+9x^3$ modulo $13$) and at $p=31$ ($\rho=1\pm6x$);
$\nu_{13}$ of period~$9$ ($\rho=1\pm9x+3x^2\pm x^3$); four covers of the classes of~$n$ by several primes; $46$ laws on the real size of~$H_n$ (for instance $\rho=1+x+2x^2+7x^3$). No method.

\startcase{J}
\part{Base three, shift one, one zero: the zero $H_1=0$ and the prime $3$ at the gaps}

\section{Setting}\label{J:sec:setting}

Let $\rho(x)=1+c_1x+c_2x^2+\cdots+c_rx^r\in\Z[x]$, with $c_i=0$ for $i>r$, and
\begin{equation}\label{J:eq:G}
G(x)=\prod_{k\ge0}\rho\bigl(x^{3^k}\bigr)=\sum_{n\ge0}g_nx^n,\qquad G(x)=\rho(x)\,G(x^3),\quad G(0)=1 .
\end{equation}
For a power series $F=\sum F_ix^i$ let $H_n(F)=\det(F_{i+j})_{0\le i,j\le n-1}$, $H_0(F)=1$. This part is about the series
$$
f=\frac{G-1}{x}=\sum_{m\ge0}g_{m+1}x^m,\qquad H_n:=H_n(f)=\det\bigl(g_{i+j+1}\bigr)_{0\le i,j\le n-1},
$$
in the case where \emph{exactly one} $H_m$ vanishes. In the search (Section~\ref{intro:search} of the introduction) all the sequences found with exactly one zero and a law
have the zero at $m=1$. Since $H_1=f_0=g_1=c_1$, this means $c_1=0$. We write $\nu_3$ for the $3$-adic valuation, a bar for the reduction modulo~$3$,
and $[\,P\,]$ for $1$ if $P$ holds and $0$ otherwise.

The method is the one of the case $f=G$ (Theorem~\ref{G:th:G4}), adapted to the shift: modulo~$3$ the series $\bar G$ is
the square root $\bar\rho^{-1/2}$ (Lemma~\ref{J:lem:sqrt}), the continued fraction of $\bar f$ over $\F_3(z)$ is periodic, $3\nmid H_n$ exactly when $n$ is the degree
of a convergent denominator, and the $3$-adic valuation at the other $n$ (the \emph{gaps}) is decided modulo~$9$ by a finite automaton. The zero $H_1=0$ sits
in the first gap. To keep this part self-contained, all the lemmas are stated and proved again.

\medskip
\begin{center}
\footnotesize\renewcommand{\arraystretch}{1.15}\setlength{\tabcolsep}{2pt}
\begin{tabular}{c|l|l|l}
 & hypothesis on $\rho$ & law & method\\ \hline
J1 & $c_1=0$, $c_2\not\equiv0\ (3)$, partial quotients of $\hat{\bar f}$ & $H_1=0$, & continued fraction over $\F_3[z]$,\\[-2pt]
   & of degree $\le3$, an automaton mod $9$ never meets $0$ & $\nu_3(H_n)=[\,n\text{ gap}\,]$ $(n\ge2)$ & determinants mod $9$, Frobenius
\end{tabular}
\end{center}

\medskip\noindent
\emph{Reach.} In the search ($\deg\rho\le10$, $|c_i|\le10$, $1064052$ polynomials) $378$ sequences have exactly one zero $H_m=0$ ($m\le130$, none
other for $n\le2000$) and a law; all have $m=1$. Theorem~J1 proves $374$ of them: for these, $H_1=0$ and $H_n\ne0$ for every $n\ge2$, with
$\nu_3(H_n)=[\,n\equiv1,8\pmod9\,]$ $(n\ge2)$. The other $4$ are open (Section~\ref{J:sec:open}).

\section{Known results}\label{J:sec:known}

\begin{Lemma}[{\cite[Thm.~2.1]{p94}}]\label{J:lem:p94}
Let $K$ be a field and $F\in K[[x]]$. The integers $m\ge0$ with $H_m(F)\ne0$ are exactly the indices $s_j$ of the H-fraction of~$F$.
\end{Lemma}

Lemma~\ref{J:lem:hank3} below is the form of this lemma that we use; we prove it, in the language of continued fractions over $\F_3(z)$.
Over a finite field, the ultimate periodicity of the continued fraction of a quadratic irrationality goes back to Artin~\cite{Artin}. In this part it is never
used as an assumption: for a given $\rho$ the periodicity is \emph{shown} by the computation, which finds a repeated state.

\section{Continued fractions over \texorpdfstring{$\F_3$}{F3}, and the Hankel determinants modulo 9}\label{J:sec:cf}

\begin{Lemma}\label{J:lem:sqrt}
In $\F_3[[x]]$, $\bar\rho\,\bar G^{\,2}=1$.
\end{Lemma}

\begin{proof}
In characteristic~$3$, $\bar G(x^3)=\bar G(x)^3$, so \eqref{J:eq:G} gives $\bar G=\bar\rho\,\bar G^3$; as $\bar G(0)=1$, $\bar G$ is invertible, and $\bar\rho\bar G^2=1$.
\end{proof}

\subsection{Notation}
Let $K=\F_3$ and $\cL=K((z^{-1}))$. For $0\ne w\in\cL$ let $\deg w$ be the largest $k$ with $[z^k]w\ne0$, and $|w|=3^{\deg w}$, $|0|=0$; this absolute
value is multiplicative and ultrametric. The \emph{polynomial part} $\lfloor w\rfloor\in K[z]$ is the sum of the terms $z^k$, $k\ge0$, of~$w$, and $\Res w$ is
the coefficient of~$z^{-1}$. For a power series $F=\sum_mF_mx^m$ (over $\Z$ or $K$) and a polynomial $Q=\sum_mQ_mz^m$ put
\begin{equation}\label{J:eq:pair}
L_F(Q)=\sum_{m\ge0}Q_mF_m,\qquad\text{so that}\qquad L_{F}(Q)=\Res\bigl(Q\,\hat F\bigr)\ \text{ over }K,\qquad \hat F=\sum_{m\ge0}F_mz^{-m-1} .
\end{equation}
Then $\det\bigl(L_F(z^{i+l})\bigr)_{0\le i,l\le n-1}=H_n(F)$. For the series of this part,
\begin{equation}\label{J:eq:shift}
L_f(Q)=\sum_mQ_m\,g_{m+1}=L_G(zQ)\qquad(Q\in\Z[z]),
\end{equation}
and, over $K$, $\hat{\bar f}=z\,\hat{\bar G}-1$.

\subsection{Continued fractions}
Let $u\in\cL$ with $|u|<1$ and $u\notin K(z)$. Put $\zeta_1=1/u$, $a_j=\lfloor\zeta_j\rfloor$, $\zeta_{j+1}=1/(\zeta_j-a_j)$; then $\deg a_j\ge1$ and $u=[0;a_1,a_2,\dots]$.
With $p_{-1}=1$, $p_0=0$, $q_{-1}=0$, $q_0=1$, $p_j=a_jp_{j-1}+p_{j-2}$, $q_j=a_jq_{j-1}+q_{j-2}$, and $s_j=\deg q_j=d_1+\cdots+d_j$, $d_j=\deg a_j$, one has
$p_jq_{j-1}-p_{j-1}q_j=\pm1$ and
\begin{equation}\label{J:eq:err}
e_j:=q_ju-p_j,\qquad |e_j|=3^{-s_{j+1}}\qquad(j\ge0).
\end{equation}
The \emph{gaps} are the integers $n$ with $s_j<n<s_{j+1}$ for some $j$; they exist after $s_j$ exactly when $d_{j+1}\ge2$.

\begin{Lemma}[best approximation]\label{J:lem:best}
Let $j\ge0$, $Q\in K[z]$ nonzero with $\deg Q<s_{j+1}$, and $P\in K[z]$. Then $|Qu-P|\ge3^{-s_{j+1}}$.
\end{Lemma}

\begin{proof}
Write $Q=\alpha q_j+\beta q_{j+1}$, $P=\alpha p_j+\beta p_{j+1}$ with $\alpha,\beta\in K[z]$ (the determinant is $\pm1$). If $\beta=0$, then $|Qu-P|=|\alpha e_j|\ge|e_j|$. If
$\beta\ne0$, then $|\alpha q_j|=|\beta q_{j+1}|$ (as $\deg Q<s_{j+1}$), so $\alpha\ne0$, $|\alpha e_j|=|\beta|3^{s_{j+1}-s_j}3^{-s_{j+1}}>|\beta e_{j+1}|$, and
$|Qu-P|=|\alpha e_j|\ge3^{-s_{j+1}}$.
\end{proof}

\begin{Lemma}\label{J:lem:hank3}
Let $F\in K[[x]]$ with $u=\hat F\notin K(z)$. Then $H_n(F)\ne0$ if and only if $n$ is one of the~$s_j$.
\end{Lemma}

\begin{proof}
$H_n(F)=0$ if and only if some nonzero $Q$ with $\deg Q<n$ has $L_F(z^iQ)=0$ for $0\le i<n$, that is $|Qu-\lfloor Qu\rfloor|\le3^{-n-1}$. Let $s_j<n\le s_{j+1}$.
If $n=s_{j+1}$ there is no such $Q$ by Lemma~\ref{J:lem:best}; if $n<s_{j+1}$, $Q=q_j$ works by~\eqref{J:eq:err}.
\end{proof}

\begin{Lemma}[corank one]\label{J:lem:corank}
Let $A$ be a symmetric $n\times n$ matrix over $\Z_{(3)}$ whose reduction modulo~$3$ has rank~$n-\kappa$. Then $3^\kappa\mid\det A$. If $\kappa=1$ and
$w\in\Z_{(3)}^n$ reduces to a nonzero vector of the kernel of $\bar A$, then $\nu_3(\det A)=1$ if and only if $w^{\mathsf T}Aw\not\equiv0\pmod9$.
\end{Lemma}

\begin{proof}
There is $U\in GL_n(\Z_{(3)})$ such that the last $\kappa$ columns of $U$ reduce to a basis of $\ker\bar A$; then the last $\kappa$ columns of
$A'=U^{\mathsf T}AU$ are $\equiv0\pmod3$, and so are its last $\kappa$ rows, as $A'$ is symmetric; so $3^\kappa\mid\det A'=\pm\det A\cdot(\det U)^2$. If $\kappa=1$, take $w$ as the
last column of $U$ (possible, as $\bar w\ne0$). Write $A'=\begin{pmatrix}B&c\\c^{\mathsf T}&\lambda\end{pmatrix}$ with $\lambda=w^{\mathsf T}Aw$; $\bar B$ is invertible and
$c\equiv0\pmod3$, so $\det A'=\det B\,(\lambda-c^{\mathsf T}B^{-1}c)\equiv\det B\cdot\lambda\pmod9$, with $\det B$ a unit and $3\mid\lambda$.
\end{proof}

\begin{Lemma}[a gap modulo $9$]\label{J:lem:gap}
Let $F\in\Z[[x]]$, $u=\hat{\bar F}\notin K(z)$, and $j\ge0$ with $d=d_{j+1}\ge2$. Let $Q\in\Z[z]$ with $\bar Q=q_j$ and $\deg Q\le s_j+d-2$, and put
$\Lambda_j=L_F(Q^2)=\sum_{i,l}Q_iQ_lF_{i+l}$. Then $3\mid\Lambda_j$, the class of $\Lambda_j$ modulo $9$ does not depend on the choice of~$Q$, and, with $s=s_j$:
\begin{enumerate}
\item[(i)] $\nu_3(H_{s+r}(F))\ge\min(r,d-r)$ for $1\le r\le d-1$; in particular $\nu_3(H_{s+r}(F))\ge2$ for $2\le r\le d-2$;
\item[(ii)] for $r=1$ and for $r=d-1$: $\nu_3(H_{s+r}(F))=1$ if and only if $\Lambda_j\not\equiv0\pmod9$.
\end{enumerate}
\end{Lemma}

\begin{proof}
\emph{The class of $\Lambda_j$.} Modulo~$3$, $\Lambda_j\equiv\Res(q_j^2u)=\Res(q_jp_j)+\Res(q_je_j)=\Res(q_je_j)=0$, since $\deg(q_je_j)=-d\le-2$. If $Q'=Q+3T$ with
$\deg T\le s+d-2$, then $L_F(Q'^2)-L_F(Q^2)=6L_F(QT)+9L_F(T^2)$, and $L_F(QT)\equiv\Res(\bar Tq_ju)=\Res(\bar Te_j)=0\pmod3$, as $\deg(\bar Te_j)\le-2$.

\emph{A basis.} Let $n=s+r$. For $k<j$ let $Q_k\in\Z[z]$ be a lift of $q_k$ of the same degree, and take the polynomials $z^aQ_k$ $(k<j$,
$0\le a<d_{k+1})$ and $z^aQ$ $(0\le a<r)$; we may take $\deg Q=s$. Their degrees are $0,1,\dots,n-1$, once each (as $s_{k+1}=s_k+d_{k+1}$), and their leading coefficients
are units. So the matrix $A=\bigl(L_F(gh)\bigr)_{g,h}$ is $T(L_F(z^{i+l}))T^{\mathsf T}$ with $T$ triangular with unit diagonal, and $\det A=\epsilon H_n(F)$ with $\epsilon$ a unit.

\emph{The reduction of $A$ modulo~$3$.} By~\eqref{J:eq:pair}, $\bar A$ has the entries $\Res(\bar g\bar h u)$. For $k<k'\le j$ and $a<d_{k+1}$, $b<d_{k'+1}$ (or
$b<r$ if $k'=j$): $\Res(z^{a+b}q_kq_{k'}u)=\Res(z^{a+b}q_ke_{k'})$, and $\deg(z^{a+b}q_ke_{k'})\le(d_{k+1}-1)+(d_{k'+1}-1)+s_k-s_{k'+1}\le-2$, so this is~$0$. For
$k=k'$ the entry is $\Res(z^{a+b}\omega_k)$ with $\omega_k=q_ke_k$, $\deg\omega_k=-d_{k+1}$: it is $0$ for $a+b\le d_{k+1}-2$ and a unit for $a+b=d_{k+1}-1$.
So $\bar A$ is block diagonal; the block of $k<j$ is invertible (triangular with respect to the anti-diagonal), and the block of $Q$ is the $r\times r$ Hankel
matrix $(h_{a+b})$ with $h_m=0$ for $m\le d-2$ and $h_{d-1}\ne0$. Its row $a$ is zero for $a<d-r$, and the rows $a\ge d-r$ are independent; so its corank is
$\min(r,d-r)$, and Lemma~\ref{J:lem:corank} gives~(i).

\emph{Corank one.} For $r=1$ and $r=d-1$ the corank is $1$, and the kernel of $\bar A$ is spanned by the basis vector of $Q$ itself ($a=0$): for $r=1$ the block is
$(h_0)=(0)$, and for $r=d-1$ the row $a=0$ of the block is zero. Lemma~\ref{J:lem:corank} with $w$ this vector gives $w^{\mathsf T}Aw=L_F(Q^2)=\Lambda_j$, hence~(ii).
\end{proof}

\section{Theorem J1: the zero \texorpdfstring{$H_1=0$}{H1=0} and the prime 3 at the gaps}\label{J:sec:J1}

\subsection{The continued fraction}
Let $c_1=0$ and suppose that $\bar\rho$ is not a square in $\F_3[x]$. By Lemma~\ref{J:lem:sqrt}, $(z\hat{\bar G})^2=\bar G(1/z)^2=1/\bar\rho(1/z)$. So
$u:=\hat{\bar f}=z\hat{\bar G}-1$ is a quadratic irrationality over $K(z)$: it is not rational, for otherwise $\bar G$ would be a rational function whose square is
$1/\bar\rho$, and $\bar\rho$ would be a square (unique factorization, $\bar\rho(0)=1$). Moreover, as $(1+y)^{-1/2}\equiv1+y\pmod{(3,y^2)}$,
$$
\bar G\equiv1+c_2x^2+c_3x^3\pmod{x^4},\qquad \bar f\equiv c_2x+c_3x^2\pmod{x^3},\qquad u=c_2z^{-2}+c_3z^{-3}+\cdots .
$$
Hence, if $c_2\not\equiv0\pmod 3$, then $\deg u=-2$, $d_1=\deg a_1=2$, $s_0=0$, $s_1=2$, and the first gap is $\{1\}$, where $H_1=f_0=c_1=0$.

Let $u=[0;a_1,a_2,\dots]$, with $p_j,q_j,s_j,d_j$ as in Section~\ref{J:sec:cf}, and for $j\ge1$ with $d_{j+1}\ge2$ let $\Lambda_j=L_f(Q_j^2)=L_G(zQ_j^2)$, where $Q_j$
is a lift of $q_j$ of degree $s_j$ (Lemma~\ref{J:lem:gap}: $\Lambda_j\bmod 9$ is well defined, and divisible by~$3$).

\subsection{The automaton}
Suppose the continued fraction is periodic from the index $j_0$ on, with period $\ell$: $a_{i+\ell}=a_i$ for $i>j_0$. Let
$M=\prod_{i=j_0+1}^{j_0+\ell}\begin{pmatrix}a_i&1\\1&0\end{pmatrix}$, $\tau=\operatorname{tr}M$, $\delta=\det M=(-1)^\ell$, and define $\alpha_k,\beta_k\in K[z]$ by
$M^k=\alpha_kM+\beta_kI$ (Cayley--Hamilton: $\alpha_0=0$, $\beta_0=1$, $\alpha_{k+1}=\tau\alpha_k+\beta_k$, $\beta_{k+1}=-\delta\alpha_k$). Let $A_k,B_k\in\Z[z]$ be
defined by $A_0=0$, $B_0=1$ and, for $k\ge0$ and $e\in\{0,1,2\}$,
\begin{equation}\label{J:eq:rec}
A_{3k+e}=A_k(z^3)\,\hat\alpha_{3+e}+B_k(z^3)\,\hat\alpha_e,\qquad B_{3k+e}=A_k(z^3)\,\hat\beta_{3+e}+B_k(z^3)\,\hat\beta_e,
\end{equation}
where $\hat\alpha_m,\hat\beta_m$ are the lifts of $\alpha_m,\beta_m$ with coefficients in $\{-1,0,1\}$. For each $c$ with $j_0\le c<j_0+\ell$ and $d_{c+1}\ge2$ (a
\emph{gap class}) let $\hat Q_c,\hat Q_{c+\ell}$ be the lifts of $q_c,q_{c+\ell}$ with coefficients in $\{-1,0,1\}$.
Let $W=\{t\in\Z:\ t_-\le t\le t_+\}$ with $t_-=-\lfloor r/2\rfloor-2$ and $t_+$ at least half the degree of every product of two of the $\hat\alpha_m,\hat\beta_m$
$(m\le5)$, and larger than $1+\deg\hat Q_{c+\ell}^2$ for every gap class~$c$. Put
$$
V_k=\Bigl(L_G(z^tA_k^2),\ L_G(z^tA_kB_k),\ L_G(z^tB_k^2)\Bigr)_{t\in W}\in(\Z/9\Z)^{3|W|},
$$
where $L_G(z^tF)=\sum_mF_m\,g_{m+t}$ with $g_m=0$ for $m<0$, and for each gap class $c$ let $\varphi_c$ be the linear form
$$
\varphi_c(V_k)=L_G\bigl(zA_k^2\,\hat Q_{c+\ell}^2\bigr)+2L_G\bigl(zA_kB_k\,\hat Q_{c+\ell}\hat Q_c\bigr)+L_G\bigl(zB_k^2\,\hat Q_c^2\bigr)\bmod9,
$$
a linear combination of the coordinates of $V_k$ (expand $z\hat Q_{c+\ell}^2$, $z\hat Q_{c+\ell}\hat Q_c$, $z\hat Q_c^2$ in powers of~$z$; the exponents are in~$W$).

\begin{MTheorem}\label{J:th:J1}
Let $\rho\in\Z[x]$ with $\rho(0)=1$, $c_1=0$, $c_2\not\equiv0\pmod 3$, and $\bar\rho$ not a square modulo~$3$; let $f=(G-1)/x$, and $u$, $a_j$, $s_j$, $\Lambda_j$ as above.
\begin{enumerate}
\item[(i)] $H_1=0$, and for $n\ge0$: $3\nmid H_n$ if and only if $n$ is one of the $s_j$.
\item[(ii)] Let $j\ge1$ with $d=d_{j+1}\ge2$. Then $\nu_3(H_{s_j+r})\ge2$ for $2\le r\le d-2$, and for $r\in\{1,d-1\}$:
$\nu_3(H_{s_j+r})=1$ if and only if $\Lambda_j\not\equiv0\pmod9$.
\item[(iii)] The law
\begin{equation}\label{J:eq:J1law}
\nu_3\bigl(H_n\bigr)=[\,n\text{ is a gap}\,]\qquad(n\ge2)
\end{equation}
holds if and only if $d_j\le3$ for every $j\ge1$ and $\Lambda_j\not\equiv0\pmod9$ for every $j\ge1$ with $d_{j+1}\ge2$. Then $H_1=0$ is the only zero:
$H_n\ne0$ for every $n\ge2$.
\item[(iv)] (The automaton.) There are matrices $M_0,M_1,M_2$ over $\Z/9\Z$ with $V_{3k+e}=M_eV_k$ for all $k\ge0$, $e\in\{0,1,2\}$; and $\Lambda_{c+\ell k}\equiv\varphi_c(V_k)\pmod9$
for every gap class $c$ and every $k\ge0$ with $c+\ell k\ge1$. Hence the set $\{V_k:k\ge0\}$ is the orbit of $V_0$ under the monoid generated by $M_0,M_1,M_2$; it is finite, and
the condition of~(iii) holds if and only if $d_j\le3$ for all~$j$, $\Lambda_j\not\equiv0\pmod 9$ for the gaps with $1\le j<j_0$, and $\varphi_c(V_k)\ne0$ for every gap class~$c$
and every $k\ge0$, except $(c,k)=(0,0)$ when $j_0=0$.
\end{enumerate}
Everything depends only on $\rho$ modulo~$9$ (with $c_1=0$) and on $r=\deg\rho$, through the size of the window~$W$.
\end{MTheorem}

So, for a given $\rho$, the law~\eqref{J:eq:J1law} is decided by a finite computation: the continued fraction (a repeated state proves the period), then the orbit of
$V_0$, computed through the reduction of Lemma~\ref{J:lem:reduce}. This is the program \texttt{autoG.sage} (function \texttt{analyse\_G} with \texttt{shift=-1},
\texttt{zero\_at=1}), which is part of the proof for each~$\rho$.

\begin{proof}
(i) $H_1=f_0=c_1=0$. The rest is Lemma~\ref{J:lem:hank3} for $F=\bar f$, since $H_n(f)\bmod 3=H_n(\bar f)$. (ii) is Lemma~\ref{J:lem:gap} for $F=f$, with
$L_f(Q^2)=L_G(zQ^2)$ by~\eqref{J:eq:shift}.

(iii) By (i), $\nu_3(H_n)=0$ at the $s_j$. Every gap $n\ge2$ lies after some $s_j$ with $j\ge1$, since the gap after $s_0=0$ is $\{1\}$ ($d_1=2$). If some $d_{j+1}\ge4$ ($j\ge1$),
the integer $s_j+2$ is a gap with $\nu_3\ge2$ by~(ii); if all $d_j\le3$, every gap $n\ge2$ is $s_j+1$ or $s_j+d_{j+1}-1$ with $j\ge1$, and (ii) applies. A finite valuation
means $H_n\ne0$.

(iv) \emph{The convergents.} For $c\ge j_0$ the matrices $\begin{pmatrix}a_i&1\\1&0\end{pmatrix}$, $c<i\le c+\ell$, multiply to a matrix $M_c$ conjugate to~$M$ (a
cyclic rotation of the same factors), so $M_c^k=\alpha_kM_c+\beta_kI$ with the same $\alpha_k,\beta_k$. As
$(q_{j},q_{j-1})=(q_{j-1},q_{j-2})\begin{pmatrix}a_j&1\\1&0\end{pmatrix}$, we get $(q_{c+\ell k},q_{c+\ell k-1})=(q_c,q_{c-1})M_c^k$, hence
\begin{equation}\label{J:eq:q}
q_{c+\ell k}=\alpha_k\,q_{c+\ell}+\beta_k\,q_c\qquad(k\ge0).
\end{equation}

\emph{Frobenius.} In characteristic~$3$, $(\alpha M+\beta I)^3=\alpha^3M^3+\beta^3I$, as $M$ and $I$ commute, and $\alpha^3=\alpha(z^3)$ for $\alpha\in K[z]$. So
$M^{3k+e}=\alpha_k(z^3)M^{3+e}+\beta_k(z^3)M^e$, that is, as $M$ is not a scalar matrix (its trace has degree $s_{j_0+\ell}-s_{j_0}\ge1$),
$\alpha_{3k+e}=\alpha_k(z^3)\alpha_{3+e}+\beta_k(z^3)\alpha_e$ and $\beta_{3k+e}=\alpha_k(z^3)\beta_{3+e}+\beta_k(z^3)\beta_e$. By induction on $k$,
$A_k$ and $B_k$ reduce to $\alpha_k$ and~$\beta_k$.

\emph{Degrees.} Let $\lambda=\deg\tau=s_{j_0+\ell}-s_{j_0}\ge1$. Then $\deg\alpha_k=(k-1)\lambda$ for $k\ge1$ and $\deg\beta_k=(k-2)\lambda$ for $k\ge2$, $\beta_1=0$. In
\eqref{J:eq:rec} the first term has the larger degree, so $\deg A_{3k+e}=\deg\alpha_{3k+e}$ and the leading coefficient of $A_k$ is $\pm1$; the same holds for~$B_k$.
Hence $\hat Q:=A_k\hat Q_{c+\ell}+B_k\hat Q_c$ is a lift of $q_{c+\ell k}$ (by~\eqref{J:eq:q}) of degree $s_{c+\ell k}$, and by Lemma~\ref{J:lem:gap} and~\eqref{J:eq:shift},
$\Lambda_{c+\ell k}\equiv L_G(z\hat Q^2)=\varphi_c(V_k)\pmod9$ when $c+\ell k\ge1$.

\emph{The transfer.} For $S\in\Z[z]$ and $a\in\Z$, the relation $g_m=\sum_{i\equiv m\ (3)}c_ig_{(m-i)/3}$, which is~\eqref{J:eq:G} (valid for every $m\in\Z$ with $g_m=0$ for $m<0$), gives
\begin{equation}\label{J:eq:transfer}
L_G\bigl(z^aS(z^3)\bigr)=\sum_kS_k\,g_{3k+a}=\sum_{\substack{0\le i\le r\\ i\equiv a\ (3)}}c_i\,L_G\bigl(z^{(a-i)/3}S\bigr).
\end{equation}
Now $A_{3k+e}^2=A_k^2(z^3)\hat\alpha_{3+e}^2+2(A_kB_k)(z^3)\hat\alpha_{3+e}\hat\alpha_e+B_k^2(z^3)\hat\alpha_e^2$, and similarly for
$A_{3k+e}B_{3k+e}$ and $B_{3k+e}^2$. Expanding $z^t\hat\alpha_{3+e}^2$ etc.\ in powers $z^a$ and applying~\eqref{J:eq:transfer}, each coordinate of $V_{3k+e}$ is a fixed
linear combination (coefficients $c_i$ and coefficients of the $\hat\alpha,\hat\beta$, modulo~$9$) of the numbers $L_G(z^{t'}S)$, $S\in\{A_k^2,A_kB_k,B_k^2\}$, with
$t'=(t+a'-i)/3$, $0\le a'\le 2t_+$, $0\le i\le r$. So $(t_--r)/3\le t'\le t_+$, and $(t_--r)/3\ge t_-$ as $t_-\le-r/2$: $t'\in W$, and
$V_{3k+e}=M_eV_k$ with $M_e$ independent of~$k$. Finally $V_k\in(\Z/9\Z)^{3|W|}$, a finite set. The exception $(c,k)=(0,0)$ is the gap $\{1\}$ of the zero, which is not
in~\eqref{J:eq:J1law}; for $k\ge1$ the gap after $s_{c+\ell k}$ has $d=d_{c+1}$ and is tested.
\end{proof}

\begin{Lemma}[the reduction used by the program]\label{J:lem:reduce}
Let $N=3|W|$, let $O\subset(\Z/9\Z)^N$ (row vectors) be a submodule which contains every $\varphi_c$ and satisfies $OM_e\subset O$ $(e=0,1,2)$, and let
$h_1,\dots,h_D$ generate~$O$. Write $h_iM_e=\sum_lT_e[i,l]h_l$ and $\varphi_c=\sum_iF_c[i]h_i$, and put $y_k=(h_i\cdot V_k)_{1\le i\le D}\in(\Z/9\Z)^D$. Then
$y_{3k+e}=T_ey_k$ and $\varphi_c(V_k)=F_c\cdot y_k$. Hence the condition of Theorem~\ref{J:th:J1}(iv) on the $\varphi_c(V_k)$ holds if and only if $F_c\cdot y\ne0$ for every
$y$ in the orbit of $y_0$ under $T_0,T_1,T_2$ (for $k\ge1$: the words $T_{e_0}\cdots T_{e_m}y_0$ with $e_m\ne0$).
\end{Lemma}

\begin{proof}
$h_i\cdot V_{3k+e}=h_iM_eV_k=\sum_lT_e[i,l]\,h_l\cdot V_k$, and $\varphi_c\cdot V_k=\sum_iF_c[i]\,h_i\cdot V_k$. The base-$3$ digits of $k=\sum_{i\le m}e_i3^i$ ($e_m\ne0$) give
$V_k=M_{e_0}\cdots M_{e_m}V_0$.
\end{proof}

The program takes for $O$ the smallest such module (generated by the $\varphi_cM_{e_1}\cdots M_{e_m}$), stored in Howell form (an echelon basis over $\Z/9\Z$ in
which membership is tested by reduction); the coefficients $T_e$, $F_c$ are found by that reduction, and the identities of Lemma~\ref{J:lem:reduce} are then exact.
For instance, for $\rho=1+x^2+x^3$ one has $N=234$, $D=62$, and the orbit of $y_0$ has $4$ elements.

\section{The classes of degree three}\label{J:sec:ex}

\begin{Example}\label{J:ex:deg3}
Let $\rho=1+c_2x^2+c_3x^3$ with $c_2\equiv1\pmod 3$ and $c_3\equiv\pm1\pmod3$, that is $\bar\rho=1+x^2\pm x^3$, which is not a square (its degree is odd). The continued fraction of
$u=\hat{\bar f}$ has $d_1=2$, and then the degrees $(1,1,1,1,1,2,2,1,1,1,1,1,2,2)$ repeated (period $\ell=14$, $\lambda=18$). So the gaps are $1$ and the $n\ge2$ with
$n\equiv1$ or $8\pmod 9$. The automaton of Theorem~\ref{J:th:J1} (orbit of $4$ states in each case) gives, for the $3\cdot 6$ classes of $(c_2,c_3)$ modulo~$9$:
$$
\nu_3(H_n)=[\,n\equiv1,8\pmod 9\,]\quad(n\ge2),\qquad H_1=0\qquad\text{if and only if}\qquad c_3\equiv\pm1,\pm4\pmod 9 .
$$
For the other six classes ($c_3\equiv\pm2\pmod9$) some $\Lambda_j\equiv0\pmod9$ and the law fails. For instance, for $\rho=1+x^2+x^3$, $H_1,\dots,H_{12}$ are
$0,-1,-1,1,5,-11,-20,96,293,-24,-77,61$ ($\nu_3=1$ at $n=8$ and $n=10$), and for $\rho=1+x^2+4x^3$ they are
$0,-1,-64,1,80,29884,-23120,-3291999,\dots$ ($-3291999=-3\cdot1097333$). For $\rho=1+x^2+2x^3$ the valuations at the gaps $n\le80$ are between $2$ and $4$, with no visible period.
When $c_2\equiv2\pmod 3$ the period contains a partial quotient of degree~$3$, and the automaton finds a $\Lambda_j\equiv0\pmod 9$ in every class.
\end{Example}

\begin{Remark}
The same condition $c_3\equiv1,4,5,8\pmod 9$ appears in Corollary~\ref{K:cor:L} of Part~K, for the other shift $f=xG$ and $c_1=0$, $c_2\equiv1\pmod3$, where
$\nu_3(H_n(xG))=[\,n\equiv1\pmod3\,]$. Here the shift changes the continued fraction completely (period $14$ instead of a power of a Pell unit), but not the
arithmetic condition. We have no explanation of this coincidence.
\end{Remark}

\section{What is not proved}\label{J:sec:open}

\emph{The four sequences with a bounded law.} They are $\rho=1-2x^2\pm x^3+c_4x^4\pm x^5$ with $c_4\in\{-3,6\}$ (the same sign twice), so
$\bar\rho=1+x^2\pm x^3\pm x^5$, and $c_4\equiv6\pmod 9$. The continued fraction of $\hat{\bar f}$ has $d_1=2$ and then a period of $30$ partial quotients, of degrees
$(1,3,2,1,1,1,5,1,1,1,2,3,1,2,2)$ twice. Because of the partial quotients of degree~$5$, Lemma~\ref{J:lem:gap} gives $\nu_3(H_{s_j+2})\ge2$ and $\nu_3(H_{s_j+3})\ge2$ inside those
gaps, so the law of Theorem~\ref{J:th:J1} does not hold; numerically some $\Lambda_j$ at gaps of length one are also $\equiv0\pmod9$. The computed valuations ($n\le500$) take only the
values $0,1,2$, without period. \redtext{That $H_n\ne0$ for every $n\ge2$ is not proved for these four $\rho$.} A proof would need the gap lemma modulo~$27$ (corank two inside a
gap of length~$\ge3$, and $\nu_3=2$ at the ends of a gap) and the corresponding automaton modulo~$27$. In the same class modulo~$3$, $\rho=1+x^2+x^3+x^5$ has many zeros.

\emph{Outside the list.} The search counts $169376$ sequences with exactly one zero for $n\le130$ but no law. Theorem~\ref{J:th:J1} says nothing about them; for instance
$\rho=1+x^2+2x^3$ (Example~\ref{J:ex:deg3}, $c_3\equiv2\pmod9$) has no zero for $2\le n\le80$, with $\nu_3(H_n)\in\{2,3,4\}$ at the gaps. Such sequences need higher valuations at the
gaps, which are not periodic.

\startcase{K}
\part{Base three, shift $-1$: the methods that prove $H_n(xG)\neq0$ for all $n\ge2$}

\section{Setting}\label{K:sec:setting}

Let $\rho(x)=1+c_1x+c_2x^2+\cdots+c_rx^r\in\Z[x]$, with $c_i=0$ for $i>r$, and
\begin{equation}\label{K:eq:G}
G(x)=\prod_{k\ge0}\rho\bigl(x^{3^k}\bigr)=\sum_{n\ge0}a_nx^n,\qquad\text{so that}\qquad G(x)=\rho(x)\,G(x^3),\quad G(0)=1 .
\end{equation}
For a power series $F=\sum F_ix^i$ let $H_n(F)=\det(F_{i+j})_{0\le i,j\le n-1}$, with $H_0(F)=1$. This part is devoted to one case: the base is $b=3$,
the series is
$$
f=xG=\sum_{m\ge0}f_mx^m,\qquad f_0=0,\quad f_m=a_{m-1}\ (m\ge1),
$$
and no Hankel determinant vanishes except the forced one: $H_1(f)=f_0=0$, and we want $H_n(f)\ne0$ for every $n\ge2$. We write $\nu_p$ for the
$p$-adic valuation, a bar for the reduction modulo a prime which is clear from the context, and $[\,P\,]$ for $1$ if $P$ holds and $0$ otherwise.

The prime that matters is $p=3=b$: modulo~$3$, $G(x^3)=G(x)^3$, so that $G=\rho G^3$ and $\bar\rho\,\bar G^2=1$ (Lemma~\ref{K:lem:sqrt}). So $\bar f=x\bar\rho^{-1/2}$ is a
quadratic irrationality over $\F_3(x)$ as soon as $\bar\rho$ is not a square, and its continued fraction is periodic. The two methods of this part are
the two methods at $p=3$ of the case $f=G$ (Theorems~\ref{G:th:P} and~\ref{G:th:G4}), adapted to the shift.

\medskip
\begin{center}
\footnotesize\renewcommand{\arraystretch}{1.15}\setlength{\tabcolsep}{3pt}
\begin{tabular}{c|l|l|l}
 & hypothesis on $\rho$ & law, every $n\ge2$ & method\\ \hline
K1 & every partial quotient of $u$ but $a_1$ has degree $1$ & $3\nmid H_n$ & periodic continued\\[-2pt]
   & ($\rho$ mod $3$) & & fraction over $\F_3$\\ \hline
K2 & the partial quotients of $u$ have degree $\le3$, & $\nu_3(H_n)=[\,n\text{ is a gap}\,]$ & continued fraction over $\F_3[z]$,\\[-2pt]
   & and an automaton mod $9$ never meets $0$ & & determinants mod $9$,\\[-2pt]
   & ($\rho$ mod $9$) & & Frobenius
\end{tabular}
\end{center}

\medskip\noindent
Here $u=\sum_{m\ge0}\bar f_mz^{-m-1}\in\F_3((z^{-1}))$, the \emph{gaps} are the integers $n\ge2$ which are not degrees of convergent denominators of~$u$
(Section~\ref{K:sec:cf}), and $\nu_3$ is taken of $H_n=H_n(xG)$.
\begin{itemize}
\item[K1.] (Method P.) The first partial quotient of $u$ always has degree~$2$ (this is $H_1=0$). If all the others have degree~$1$, every $H_n(xG)$, $n\ge2$, is prime to~$3$.
This depends only on $\rho$ modulo~$3$. \emph{No class of degree $\le9$ satisfies it} (Remark~\ref{K:rem:K1empty}).
\item[K2.] (The prime $3$ at the gaps.) In general $3\mid H_n$ exactly when $n$ is a gap. At the two ends of a gap, $\nu_3(H_n)=1$ if and only if an integer
$\Lambda_j$, read on a lift of the convergent denominator $q_j$, is not divisible by~$9$; inside a gap of length $\ge3$, $\nu_3(H_n)\ge2$. Whether $\Lambda_j\not\equiv0$
for \emph{every}~$j\ge1$ is decided by a finite automaton, built from the Frobenius $x\mapsto x^3$ and the functional equation~\eqref{K:eq:G}.
Its examples (Method~L, Section~\ref{K:sec:ex}) include an infinite family of every degree (Corollary~\ref{K:cor:L}).
\end{itemize}

\medskip\noindent
\emph{Reach.} In the search (Section~\ref{intro:search} of the introduction; $1064052$ polynomials; $\deg\rho\le10$, $|c_i|\le C$, $(2C+1)^d\le400000$), $14478$ polynomials have a law and no zero
$H_n$, $2\le n\le2000$; Theorem~\ref{K:th:K2} proves $H_n(xG)\ne0$ for every $n\ge2$ for $13992$ of them, and $486$ are open (Section~\ref{K:sec:open}). Theorem~\ref{K:th:P}
proves none: its hypothesis holds for no class of degree $\le9$. In degree $\le4$ modulo~$9$ the answer of Theorem~\ref{K:th:K2} is complete (Corollary~\ref{K:cor:deg4}).

Section~\ref{K:sec:known} quotes the known results; Section~\ref{K:sec:cf} contains the continued fractions over~$\F_3$ and the key lemma at the gaps;
Sections~\ref{K:sec:P} and~\ref{K:sec:K2} the methods; Section~\ref{K:sec:ex} the examples (Method~L); Section~\ref{K:sec:open} what is not proved.

\section{Known results}\label{K:sec:known}

\begin{Lemma}[{\cite[Thm.~2.1]{p94}}]\label{K:lem:p94}
Let $K$ be a field and $F\in K[[x]]$. The integers $m\ge0$ with $H_m(F)\ne0$ are exactly the indices $s_j$ of the H-fraction of~$F$.
\end{Lemma}

Over a finite field, the ultimate periodicity of the continued fraction of a quadratic irrationality goes back to Artin~\cite{Artin} (see also
\cite[Thm.~1.1]{p94}). In this part it is never used as an assumption: for a given $\rho$ the periodicity is \emph{shown} by the computation, which finds a repeated state.

\begin{Lemma}[{see \cite[Thm.~1.1(iv)]{p94}}]\label{K:lem:sqrt}
In $\F_3[[x]]$, $\bar\rho\,\bar G^{\,2}=1$, that is $\bar G=\bar\rho^{-1/2}$.
\end{Lemma}

\begin{proof}
In characteristic~$3$, $\bar G(x^3)=\bar G(x)^3$, so \eqref{K:eq:G} gives $\bar G=\bar\rho\,\bar G^3$; as $\bar G(0)=1$, $\bar G$ is invertible, and $\bar\rho\bar G^2=1$.
\end{proof}

\section{Continued fractions over \texorpdfstring{$\F_3$}{F3}, and the Hankel determinants modulo 9}\label{K:sec:cf}

This section is the same as for $f=G$ (Section~\ref{G:sec:cf} of Part~G); it is repeated to keep this part self-contained.

\subsection{Notation}
Let $K=\F_3$ and $\cL=K((z^{-1}))$. For $0\ne w\in\cL$ let $\deg w$ be the largest $k$ with $[z^k]w\ne0$, and $|w|=3^{\deg w}$, $|0|=0$; this absolute
value is multiplicative and ultrametric. The \emph{polynomial part} $\lfloor w\rfloor\in K[z]$ is the sum of the terms $z^k$, $k\ge0$, of~$w$, and $\Res w$ is
the coefficient of~$z^{-1}$. For a power series $F=\sum_mF_mx^m$ (over $\Z$ or $K$) and a polynomial $Q=\sum_mQ_mz^m$ put
\begin{equation}\label{K:eq:pair}
L_F(Q)=\sum_{m\ge0}Q_mF_m,\qquad\text{so that}\qquad L_{F}(Q)=\Res\bigl(Q\,\hat F\bigr)\ \text{ over }K,\qquad \hat F=\sum_{m\ge0}F_mz^{-m-1} .
\end{equation}
Note that $\det\bigl(L_F(z^{i+l})\bigr)_{0\le i,l\le n-1}=H_n(F)$.

\subsection{Continued fractions}
Let $u\in\cL$ with $|u|<1$ and $u\notin K(z)$. Put $\zeta_1=1/u$, $a_j=\lfloor\zeta_j\rfloor$, $\zeta_{j+1}=1/(\zeta_j-a_j)$; then $\deg a_j\ge1$ and $u=[0;a_1,a_2,\dots]$.
With $p_{-1}=1$, $p_0=0$, $q_{-1}=0$, $q_0=1$, $p_j=a_jp_{j-1}+p_{j-2}$, $q_j=a_jq_{j-1}+q_{j-2}$, and $s_j=\deg q_j=\deg a_1+\cdots+\deg a_j$, one has, as for real
numbers, $p_jq_{j-1}-p_{j-1}q_j=\pm1$ and
\begin{equation}\label{K:eq:err}
e_j:=q_ju-p_j,\qquad |e_j|=3^{-s_{j+1}}\qquad(j\ge0).
\end{equation}
The integers $n$ with $s_j<n<s_{j+1}$ for some $j$ exist after $s_j$ exactly when $d_{j+1}:=\deg a_{j+1}\ge2$.

\begin{Lemma}[best approximation]\label{K:lem:best}
Let $j\ge0$, $Q\in K[z]$ nonzero with $\deg Q<s_{j+1}$, and $P\in K[z]$. Then $|Qu-P|\ge3^{-s_{j+1}}$.
\end{Lemma}

\begin{proof}
Write $Q=\alpha q_j+\beta q_{j+1}$, $P=\alpha p_j+\beta p_{j+1}$ with $\alpha,\beta\in K[z]$ (the determinant is $\pm1$). If $\beta=0$, then $|Qu-P|=|\alpha e_j|\ge|e_j|$. If
$\beta\ne0$, then $|\alpha q_j|=|\beta q_{j+1}|$ (as $\deg Q<s_{j+1}$), so $\alpha\ne0$, $|\alpha e_j|=|\beta|3^{s_{j+1}-s_j}3^{-s_{j+1}}>|\beta e_{j+1}|$, and
$|Qu-P|=|\alpha e_j|\ge3^{-s_{j+1}}$.
\end{proof}

\begin{Lemma}\label{K:lem:hank3}
Let $F\in K[[x]]$ with $u=\hat F\notin K(z)$. Then $H_n(F)\ne0$ if and only if $n$ is one of the~$s_j$.
\end{Lemma}

\begin{proof}
$H_n(F)=0$ if and only if some nonzero $Q$ with $\deg Q<n$ has $L_F(z^iQ)=0$ for $0\le i<n$, that is $|Qu-\lfloor Qu\rfloor|\le3^{-n-1}$. Let $s_j<n\le s_{j+1}$.
If $n=s_{j+1}$ there is no such $Q$ by Lemma~\ref{K:lem:best}; if $n<s_{j+1}$, $Q=q_j$ works by~\eqref{K:eq:err}.
\end{proof}

\subsection{The determinants modulo 9 at a gap}

\begin{Lemma}[corank one]\label{K:lem:corank}
Let $A$ be a symmetric $n\times n$ matrix over $\Z_{(3)}$ whose reduction modulo~$3$ has rank~$n-\kappa$. Then $3^\kappa\mid\det A$. If $\kappa=1$ and
$w\in\Z_{(3)}^n$ reduces to a nonzero vector of the kernel of $\bar A$, then $\nu_3(\det A)=1$ if and only if $w^{\mathsf T}Aw\not\equiv0\pmod9$.
\end{Lemma}

\begin{proof}
There is $U\in GL_n(\Z_{(3)})$ such that the last $\kappa$ columns of $U$ reduce to a basis of $\ker\bar A$; then the last $\kappa$ columns of
$A'=U^{\mathsf T}AU$ are $\equiv0\pmod3$, and so are its last $\kappa$ rows, as $A'$ is symmetric; so $3^\kappa\mid\det A'=\det A\cdot(\det U)^2$. If $\kappa=1$, take $w$ as the
last column of $U$ (possible, as $\bar w\ne0$). Write $A'=\begin{pmatrix}B&c\\c^{\mathsf T}&\lambda\end{pmatrix}$ with $\lambda=w^{\mathsf T}Aw$; $\bar B$ is invertible and
$c\equiv0\pmod3$, so $\det A'=\det B\,(\lambda-c^{\mathsf T}B^{-1}c)\equiv\det B\cdot\lambda\pmod9$, with $\det B$ a unit and $3\mid\lambda$.
\end{proof}

\begin{Lemma}[a gap modulo $9$]\label{K:lem:gap}
Let $F\in\Z[[x]]$, $u=\hat{\bar F}\notin K(z)$, and $j\ge0$ with $d=\deg a_{j+1}\ge2$. Let $Q\in\Z[z]$ with $\bar Q=q_j$ and $\deg Q\le s_j+d-2$, and put
$$
\Lambda_j=L_F(Q^2)=\sum_{i,l}Q_iQ_lF_{i+l}.
$$
Then $3\mid\Lambda_j$, the class of $\Lambda_j$ modulo $9$ does not depend on the choice of~$Q$, and, with $s=s_j$:
\begin{enumerate}
\item[(i)] $\nu_3(H_{s+r}(F))\ge\min(r,d-r)$ for $1\le r\le d-1$; in particular $\nu_3(H_{s+r}(F))\ge2$ for $2\le r\le d-2$;
\item[(ii)] for $r=1$ and for $r=d-1$: $\nu_3(H_{s+r}(F))=1$ if and only if $\Lambda_j\not\equiv0\pmod9$.
\end{enumerate}
\end{Lemma}

\begin{proof}
\emph{The class of $\Lambda_j$.} Modulo~$3$, $\Lambda_j\equiv\Res(q_j^2u)=\Res(q_jp_j)+\Res(q_je_j)=\Res(q_je_j)=0$, since $\deg(q_je_j)=-d\le-2$. If $Q'=Q+3T$ with
$\deg T\le s+d-2$, then $\Lambda'-\Lambda=6L_F(QT)+9L_F(T^2)$, and $L_F(QT)\equiv\Res(\bar Tq_ju)=\Res(\bar Te_j)=0\pmod3$, as $\deg(\bar Te_j)\le-2$.

\emph{A basis.} Let $n=s+r$. For $k<j$ and $0\le a<d_{k+1}$ let $Q_k\in\Z[z]$ be a lift of $q_k$ of the same degree, and take the polynomials $z^aQ_k$ $(k<j$,
$a<d_{k+1})$ and $z^aQ$ $(0\le a<r)$; we may take $\deg Q=s$. Their degrees are $0,1,\dots,n-1$, once each (as $s_{k+1}=s_k+d_{k+1}$), and their leading coefficients
are units. So the matrix $A=\bigl(L_F(gh)\bigr)_{g,h}$ is $T(L_F(z^{i+l}))T^{\mathsf T}$ with $T$ triangular with unit diagonal, and $\det A=\epsilon H_n(F)$ with $\epsilon$ a unit.

\emph{The reduction of $A$ modulo~$3$.} By~\eqref{K:eq:pair}, $\bar A$ has the entries $\Res(\bar g\bar h u)$. For $k<k'\le j$ and $a<d_{k+1}$, $b<d_{k'+1}$ (or
$b<r$ if $k'=j$): $\Res(z^{a+b}q_kq_{k'}u)=\Res(z^{a+b}q_ke_{k'})$, and $\deg(z^{a+b}q_ke_{k'})\le(d_{k+1}-1)+(d_{k'+1}-1)+s_k-s_{k'+1}\le-2$, so this is~$0$. For
$k=k'$ the entry is $\Res(z^{a+b}\omega_k)$ with $\omega_k=q_ke_k$, $\deg\omega_k=-d_{k+1}$: it is $0$ for $a+b\le d_{k+1}-2$ and a unit for $a+b=d_{k+1}-1$.
So $\bar A$ is block diagonal; the block of $k<j$ is invertible (triangular with respect to the anti-diagonal), and the block of $Q$ is the $r\times r$ Hankel
matrix $(h_{a+b})$ with $h_m=0$ for $m\le d-2$ and $h_{d-1}\ne0$. Its row $a$ is zero for $a<d-r$, and the rows $a\ge d-r$ are independent; so its corank is
$\min(r,d-r)$, and Lemma~\ref{K:lem:corank} gives~(i).

\emph{Corank one.} For $r=1$ and $r=d-1$ the corank is $1$, and the kernel of $\bar A$ is spanned by the basis vector of $Q$ itself ($a=0$): for $r=1$ the block is
$(h_0)=(0)$, and for $r=d-1$ the row $a=0$ of the block is zero. Lemma~\ref{K:lem:corank} with $w$ this vector gives $w^{\mathsf T}Aw=L_F(Q^2)=\Lambda_j$, hence~(ii).
\end{proof}

For $d=2$ the gap is the single integer $s+1$; for $d=3$ it is $\{s+1,s+2\}$ and both are decided by the same~$\Lambda_j$.

\subsection{The shift}\label{K:sec:shift}
Now let $F=f=xG$. Then $\hat{\bar f}=\sum_m\bar a_{m}z^{-m-2}=z^{-1}\hat{\bar G}$, and by Lemma~\ref{K:lem:sqrt}
\begin{equation}\label{K:eq:u}
u:=\hat{\bar f}=\sum_{m\ge0}\bar a_mz^{-m-2},\qquad u^2=\frac{z^{-4}}{\bar\rho(1/z)} .
\end{equation}
Indeed $\hat{\bar G}(z)=z^{-1}\bar G(1/z)$, and $\bar G(1/z)^2=1/\bar\rho(1/z)$. If $\bar\rho$ is not a square in $\F_3[x]$, then $u\notin K(z)$; and $|u|=3^{-2}$, as
$\bar f_0=0$ and $\bar f_1=1$. Hence $\deg a_1=2$, $s_0=0$, $s_1=2$: the integer $1$ lies between $s_0$ and $s_1$, which is the forced zero $H_1(f)=0$.
In Lemma~\ref{K:lem:gap} for $j=0$ one may take $Q=1$, and $\Lambda_0=f_0=0$. So we call \emph{gaps} only the integers $n\ge2$ with $s_j<n<s_{j+1}$ (then $j\ge1$).

\section{Method K1 (P): all partial quotients but the first of degree 1}\label{K:sec:P}

\begin{MTheorem}\label{K:th:P}
Let $f=xG$, suppose that $\bar\rho$ is not a square, and that the partial quotients $a_j$ of~$u$~\eqref{K:eq:u} have degree $1$ for every $j\ge2$. Then
$H_n(f)\not\equiv0\pmod3$ for every $n\ge2$; in particular $H_n(f)\ne0$ for $n\ge2$. The hypothesis depends only on $\rho$ modulo~$3$, and whether it holds is decided
by a finite computation.
\end{MTheorem}

\begin{proof}
Reduction modulo~$3$ commutes with determinants, so $H_n(f)\bmod3=H_n(\bar f)$. By Section~\ref{K:sec:shift}, $s_0=0$ and $s_j=j+1$ for $j\ge1$, so every $n\ge2$ is an
$s_j$, and $H_n(\bar f)\ne0$ by Lemma~\ref{K:lem:hank3}. By Lemma~\ref{K:lem:sqrt}, $\bar f$ depends only on $\bar\rho$. As $u$ is a quadratic irrationality, its continued
fraction runs through states $(P,Q)$ of bounded degree over the finite field $\F_3$; a repeated state proves the periodicity and gives all the degrees
(\texttt{quad\_period} of \texttt{cf3.sage}, with $s=1$).
\end{proof}

\begin{Remark}\label{K:rem:K1empty}
For every $\bar\rho\in\F_3[x]$ with $\bar\rho(0)=1$ and $1\le\deg\bar\rho\le9$, a finite computation (program \texttt{classK1.sage}) shows: \emph{no} class satisfies the hypothesis of Theorem~\ref{K:th:P}; every non-square class has a partial quotient $a_j$ of degree $\ge2$ with $j\ge2$. So, in this range, $3$ divides some $H_n(xG)$, $n\ge2$,
for every~$\rho$, and Method~P is empty. \redtext{We do not know whether this holds in every degree.} The search agrees: no $\rho$ of this case has the law ``$H_n$ prime to $3$''.
\end{Remark}

\section{Method K2: the prime 3 at the gaps}\label{K:sec:K2}

Let $\rho\in\Z[x]$ with $\rho(0)=1$ and $\bar\rho$ not a square. Let $u=[0;a_1,a_2,\dots]$ as in~\eqref{K:eq:u}, with $p_j,q_j,s_j,d_j$ as in Section~\ref{K:sec:cf}, and for $j\ge1$
with $d_{j+1}\ge2$ let $\Lambda_j=L_f(Q_j^2)$, where $Q_j$ is a lift of $q_j$ of degree $s_j$. By Lemma~\ref{K:lem:gap}, $\Lambda_j\bmod9$ is well defined and divisible by~$3$.
Since $f_m=a_{m-1}$,
\begin{equation}\label{K:eq:LfLG}
L_f(z^tS)=L_G(z^{t-1}S)\qquad\text{where}\qquad L_G(z^{t}S)=\sum_mS_m\,a_{m+t},\quad a_m=0\ \ (m<0).
\end{equation}

Suppose the continued fraction is periodic from the index $j_0$ on, with period $\ell$: $a_{i+\ell}=a_i$ for $i>j_0$. Let
$M=\prod_{i=j_0+1}^{j_0+\ell}\begin{pmatrix}a_i&1\\1&0\end{pmatrix}$, $\tau=\operatorname{tr}M$, $\delta=\det M=(-1)^\ell$, and define $\alpha_k,\beta_k\in K[z]$ by
$M^k=\alpha_kM+\beta_kI$ (Cayley--Hamilton: $\alpha_0=0$, $\beta_0=1$, $\alpha_{k+1}=\tau\alpha_k+\beta_k$, $\beta_{k+1}=-\delta\alpha_k$). Let $A_k,B_k\in\Z[z]$ be
defined by $A_0=0$, $B_0=1$ and, for $k\ge0$ and $e\in\{0,1,2\}$,
\begin{equation}\label{K:eq:K2rec}
A_{3k+e}=A_k(z^3)\,\hat\alpha_{3+e}+B_k(z^3)\,\hat\alpha_e,\qquad B_{3k+e}=A_k(z^3)\,\hat\beta_{3+e}+B_k(z^3)\,\hat\beta_e,
\end{equation}
where $\hat\alpha_m,\hat\beta_m$ are the lifts of $\alpha_m,\beta_m$ with coefficients in $\{-1,0,1\}$. (For $k=0$ this is consistent: $A_e=\hat\alpha_e$, $B_e=\hat\beta_e$.)
For each $c$ with $j_0\le c<j_0+\ell$ and $d_{c+1}\ge2$ (a \emph{gap class}) let $\hat Q_c,\hat Q_{c+\ell}$ be the lifts of $q_c,q_{c+\ell}$ with coefficients in
$\{-1,0,1\}$. Let $W=\{t\in\Z:\ t_-\le t\le t_+\}$ with $t_-=-\lfloor r/2\rfloor-2$ and $t_+$ larger than half the degree of every product of two of the
$\hat\alpha_{m},\hat\beta_m$ $(m\le5)$ and than the degrees of the polynomials $X\in\{\hat Q_{c+\ell}^2,\hat Q_{c+\ell}\hat Q_c,\hat Q_c^2\}$, and put
$$
V_k=\Bigl(L_G(z^tA_k^2),\ L_G(z^tA_kB_k),\ L_G(z^tB_k^2)\Bigr)_{t\in W}\in(\Z/9\Z)^{3|W|}.
$$
For each gap class $c$ let $\varphi_c$ be the linear form
$$
\varphi_c(V_k)=L_G\bigl(z^{-1}A_k^2\,\hat Q_{c+\ell}^2\bigr)+2L_G\bigl(z^{-1}A_kB_k\,\hat Q_{c+\ell}\hat Q_c\bigr)+L_G\bigl(z^{-1}B_k^2\,\hat Q_c^2\bigr)\bmod9,
$$
which is a linear combination of the coordinates of $V_k$: expand each $X$ in powers $z^{t_0}$, $0\le t_0\le\deg X$; the coordinates used have $t=t_0-1\in W$.

\begin{MTheorem}\label{K:th:K2}
Let $\rho\in\Z[x]$, $\rho(0)=1$, with $\bar\rho$ not a square modulo~$3$, $f=xG$, and let $u$, $a_j$, $s_j$, $\Lambda_j$ be as above.
\begin{enumerate}
\item[(i)] For $n\ge1$: $3\nmid H_n(f)$ if and only if $n$ is one of the $s_j$. The integer $1$ is not an $s_j$, and $H_1(f)=0$.
\item[(ii)] Let $j\ge1$ with $d=d_{j+1}\ge2$. Then $\nu_3(H_{s_j+r}(f))\ge2$ for $2\le r\le d-2$, and for $r\in\{1,d-1\}$:
$\nu_3(H_{s_j+r}(f))=1$ if and only if $\Lambda_j\not\equiv0\pmod9$.
\item[(iii)] The law
\begin{equation}\label{K:eq:K2law}
\nu_3\bigl(H_n(xG)\bigr)=[\,n\text{ is a gap}\,]\qquad(n\ge2)
\end{equation}
holds if and only if $d_j\le3$ for every $j\ge2$ and $\Lambda_j\not\equiv0\pmod9$ for every $j\ge1$ with $d_{j+1}\ge2$. Then $H_n(xG)\ne0$ for every $n\ge2$.
\item[(iv)] (The automaton.) There are matrices $M_0,M_1,M_2$ over $\Z/9\Z$ with $V_{3k+e}=M_eV_k$ for all $k\ge0$, $e\in\{0,1,2\}$; and $\Lambda_{c+\ell k}\equiv\varphi_c(V_k)\pmod9$
for every gap class $c$ and every $k\ge0$ with $c+\ell k\ge1$. The set $\{V_k:k\ge1\}$ is the orbit of $\{M_1V_0,M_2V_0\}$ under the monoid generated by $M_0,M_1,M_2$; it is
finite, and the condition of~(iii) holds if and only if $d_j\le3$ for all~$j\ge2$, $\Lambda_j\not\equiv0\pmod 9$ for the $j$ with $1\le j<j_0$ and $d_{j+1}\ge2$,
$\varphi_c(V_0)\ne0$ for every gap class $c\ge1$, and $\varphi_c(V)\ne0$ for every $V$ in this orbit and every gap class~$c$.
\end{enumerate}
Everything depends only on $\rho$ modulo~$9$ (and on $r=\deg\rho$, through the size of the window~$W$).
\end{MTheorem}

So, for a given $\rho$, the law~\eqref{K:eq:K2law} is decided by a finite computation: the continued fraction (a repeated state proves the period), then the orbit.
This is done by the program \texttt{autoG.sage} (function \texttt{analyse\_G}, with \texttt{shift=1} and \texttt{zero\_at=(1,)}), which is part of the proof for each~$\rho$.
The program does not store the vectors $V$ themselves but their images in the quotient that the forms $\varphi_c\circ M_w$ ($w$ a word) can see (a $\Z$-module in
Hermite normal form, together with $9\Z^{3|W|}$); the values of the $\varphi_c$ on the orbit are the same, so this is exact.

\begin{proof}
(i) is Lemma~\ref{K:lem:hank3} for $F=\bar f$, together with Section~\ref{K:sec:shift}; (ii) is Lemma~\ref{K:lem:gap} for $F=f$. (iii) follows from (i) and~(ii): the gap $j=0$ is
$\{1\}$ only ($d_1=2$); if some $d_{j+1}\ge4$ with $j\ge1$, the integer $s_j+2\ge2$ is a gap with $\nu_3\ge2$; if all $d_{j+1}\le3$, every gap is $s_j+1$ or $s_j+d_{j+1}-1$ with $j\ge1$.

(iv) \emph{The convergents.} For $j_0\le c$ the matrices $\begin{pmatrix}a_i&1\\1&0\end{pmatrix}$, $c<i\le c+\ell$, multiply to a matrix $M_c$ conjugate to~$M$ (a
cyclic rotation of the same factors), so $M_c$ has trace $\tau$ and determinant $\delta$, and $M_c^k=\alpha_kM_c+\beta_kI$ with the same $\alpha_k,\beta_k$. As
$(q_{j},q_{j-1})=(q_{j-1},q_{j-2})\begin{pmatrix}a_j&1\\1&0\end{pmatrix}$, we get $(q_{c+\ell k},q_{c+\ell k-1})=(q_c,q_{c-1})M_c^k$, hence
\begin{equation}\label{K:eq:K2q}
q_{c+\ell k}=\alpha_k\,q_{c+\ell}+\beta_k\,q_c\qquad(k\ge0).
\end{equation}

\emph{Frobenius.} In characteristic~$3$, $(\alpha M+\beta I)^3=\alpha^3M^3+\beta^3I$, as $M$ and $I$ commute, and $\alpha^3=\alpha(z^3)$ for $\alpha\in K[z]$. So
$M^{3k+e}=(\alpha_k(z^3)M^3+\beta_k(z^3)I)M^e=\alpha_k(z^3)M^{3+e}+\beta_k(z^3)M^e$, that is, as $M$ is not a scalar matrix (its trace has degree $s_{j_0+\ell}-s_{j_0}\ge1$),
$\alpha_{3k+e}=\alpha_k(z^3)\alpha_{3+e}+\beta_k(z^3)\alpha_e$ and $\beta_{3k+e}=\alpha_k(z^3)\beta_{3+e}+\beta_k(z^3)\beta_e$. By induction on $k$ (every $k\ge1$ is $3k'+e$ with
$k'<k$), $A_k$ and $B_k$ reduce to $\alpha_k$ and~$\beta_k$.

\emph{Degrees.} Let $\lambda=\deg\tau=s_{j_0+\ell}-s_{j_0}\ge1$. Then $\deg\alpha_k=(k-1)\lambda$ for $k\ge1$ and $\deg\beta_k=(k-2)\lambda$ for $k\ge2$, $\beta_1=0$. In
\eqref{K:eq:K2rec} the first term has degree $3\deg\alpha_k+(2+e)\lambda$, larger than the degree of the second, so $\deg A_{3k+e}=\deg\alpha_{3k+e}$, and the leading
coefficient of $A_k$ is $\pm1$; the same holds for~$B_k$. Hence $\hat Q:=A_k\hat Q_{c+\ell}+B_k\hat Q_c$ is a lift of $q_{c+\ell k}$ (by~\eqref{K:eq:K2q}) of degree
$s_{c+\ell k}$, and by Lemma~\ref{K:lem:gap} and~\eqref{K:eq:LfLG}, $\Lambda_{c+\ell k}\equiv L_f(\hat Q^2)=L_G(z^{-1}\hat Q^2)=\varphi_c(V_k)\pmod9$.

\emph{The transfer.} For $S\in\Z[z]$ and $a\in\Z$, the equation $a_m=\sum_{i\equiv m\ (3)}c_ia_{(m-i)/3}$, coming from~\eqref{K:eq:G} (and true for $m<0$, both sides being~$0$), gives
\begin{equation}\label{K:eq:K2transfer}
L_G\bigl(z^aS(z^3)\bigr)=\sum_kS_k\,a_{3k+a}=\sum_{\substack{0\le i\le r\\ i\equiv a\ (3)}}c_i\,L_G\bigl(z^{(a-i)/3}S\bigr).
\end{equation}
Now $A_{3k+e}^2=A_k^2(z^3)\hat\alpha_{3+e}^2+2(A_kB_k)(z^3)\hat\alpha_{3+e}\hat\alpha_e+B_k^2(z^3)\hat\alpha_e^2$, and similarly for
$A_{3k+e}B_{3k+e}$ and $B_{3k+e}^2$. Expanding $z^t\hat\alpha_{3+e}^2$ etc.\ in powers $z^{a}$ and applying~\eqref{K:eq:K2transfer}, each coordinate of $V_{3k+e}$ is a fixed
linear combination (coefficients $c_i$ and coefficients of the $\hat\alpha,\hat\beta$, modulo~$9$) of the numbers $L_G(z^{t'}S)$, $S\in\{A_k^2,A_kB_k,B_k^2\}$, with
$t'=(t+a'-i)/3$, $0\le a'\le\deg$ of the product. As $t_-\le t\le t_+$, $a'<2t_+$ and $0\le i\le r$, we get $t_-\le(t_--r)/3\le t'\le t_+$ by the choice of $t_\pm$; so $t'\in W$, and
$V_{3k+e}=M_eV_k$ with $M_e$ independent of~$k$. The $V_k$ with $k\ge1$ are the $M_wV_0$ for the words $w=e_1\cdots e_m$ whose first letter $e_m$ (the leading digit of~$k$ in base~$3$)
is $1$ or~$2$. Finally $V_k\in(\Z/9\Z)^{3|W|}$, a finite set.

\emph{The excused index.} The only $j$ with $d_{j+1}\ge2$ that is not tested is $j=0$ (with $\Lambda_0=0$, Section~\ref{K:sec:shift}). It is the convergent $c=0$, $k=0$, when $j_0=0$
and $0$ is a gap class; this is why the value $\varphi_0(V_0)$ is not asked for. For $j\ge1$, either $j<j_0$ (tested directly) or $j=c+\ell k$ with $c+\ell k\ge1$.

The last sentence: the continued fraction of $u$ depends on $\bar\rho$ only, and $\Lambda_j\bmod9$ on $f\bmod9$, that is on $G\bmod9$; if $\rho\equiv\rho'\pmod9$, every factor
$\rho(x^{3^k})$ is congruent to $\rho'(x^{3^k})$, so $G\equiv G'\pmod9$.
\end{proof}

\begin{Remark}
Theorem~\ref{K:th:K2} is the shifted form of the method at the gaps for $f=G$; the only changes are the factor $z^{-1}$ in~\eqref{K:eq:LfLG} and the excused index $j=0$.
\end{Remark}

\section{Examples: Method L}\label{K:sec:ex}

Corollaries~\ref{K:cor:L}, \ref{K:cor:B} and~\ref{K:cor:deg4} are proved by Theorem~\ref{K:th:K2} and two finite computations, the programs
\texttt{certK.sage} and \texttt{tableK2.sage}, which are part of their proofs.

\begin{Corollary}\label{K:cor:L}
Let $\rho\in\Z[x]$, $\rho(0)=1$, with
$$
c_1\equiv0\pmod3,\qquad c_2\equiv1\pmod3,\qquad c_3\not\equiv0\pmod3,\qquad c_i\equiv0\pmod9\ \ (i\ge4).
$$
Then $u$ has the partial quotients of degrees $2,(1,2)^*$: the gaps are the $n\ge2$ with $n\equiv1\pmod3$, and
$$
\nu_3\bigl(H_n(xG)\bigr)=[\,n\equiv1\ (\mathrm{mod}\ 3)\,]\ \ \text{for every }n\ge2
\iff c_3\equiv1,4,5,8\pmod9 .
$$
In particular $H_n(xG)\ne0$ for every $n\ge2$ when $c_3\equiv1,4,5,8\pmod9$.
\end{Corollary}

\begin{proof}
Modulo $9$, $\rho\equiv1+c_1x+c_2x^2+c_3x^3$, and the law depends only on $\rho$ modulo~$9$ (Theorem~\ref{K:th:K2}). There are $3\cdot3\cdot6=54$ classes; for each of them
\texttt{certK.sage} runs the automaton of Theorem~\ref{K:th:K2}(iv). The continued fraction has degrees $2,(1,2)^*$ in all of them ($\bar\rho=1+x^2\pm x^3$), and the condition
of~(iii) holds for the $36$ classes with $c_3\equiv1,4,5,8$ and fails for the $18$ classes with $c_3\equiv2,7\pmod9$.
\end{proof}

The condition is on $\rho$ modulo~$9$ only, so the family contains polynomials of every degree; for $c_3\equiv2,7\pmod9$ the law
fails, that is $\nu_3(H_n)\ge2$ for some $n\equiv1\pmod3$.
The smallest member is $\rho=1+x^2+x^3$, with $H_1,\dots,H_8=0,-1,-1,3,-2,-11,-15,-1$. For its class modulo~$9$ the automaton gives a closed form of the~$\Lambda_j$.

\begin{Proposition}\label{K:prop:delta}
Let $\rho\equiv1+x^2+x^3\pmod9$. The gaps $n\ge2$ are the $n=3k+4$ $(k\ge0)$, the gap after $s_{2+2k}$, and
$$
\Lambda_{2+2k}\equiv-3\,\delta(k+1)\pmod9\qquad(k\ge0),
$$
where $\delta(m)\in\{1,2\}$ is the last nonzero digit of~$m$ in base~$3$.
\end{Proposition}

\begin{proof}
The continued fraction depends only on $\bar\rho$, and $\Lambda_j\bmod9$ only on $\rho$ modulo~$9$; so we may take $\rho=1+x^2+x^3$. Then $\bar\rho(1/z)=z^{-3}(z^3+z+1)$, and by
\eqref{K:eq:u} $u^2=z^{-4}/\bar\rho(1/z)=1/(z^4+z^2+z)$, so $1/u=\sqrt D$ with $D=z^4+z^2+z$ and $\sqrt D=z^2-1-z^{-1}+\cdots$. The complete quotients are
$\zeta_j=(B_j+\sqrt D)/C_j$, with $C_j\mid D-B_j^2$, $a_j=\lfloor\zeta_j\rfloor$, $B_{j+1}=a_jC_j-B_j$ and $C_{j+1}=(D-B_{j+1}^2)/C_j$:
$$
\begin{array}{c|cccc}
j&1&2&3&4\\ \hline
B_j&0&z^2-1&z^2-1&z^2-1\\
C_j&1&z-1&1&z-1\\
a_j&z^2-1&-(z+1)&-(z^2-1)&-(z+1)
\end{array}
$$
(for instance $D-(z^2-1)^2=3z^2+z-1=z-1$). As $(B_4,C_4)=(B_2,C_2)$, $a_1=z^2-1$, $a_{2i}=-(z+1)$ and $a_{2i+1}=-(z^2-1)$ for $i\ge1$. Hence $s_{2i}=3i$ and $s_{2i+1}=3i+2$,
the gaps are $1$ and the $3i+1$, $i\ge1$; in Theorem~\ref{K:th:K2}, $j_0=1$, $\ell=2$, and the only gap class is $c=2$. For $k=0$: $q_2=a_2a_1+1=-(z^3+z^2-z+1)$; with this
lift $Q_2$, $Q_2^2=z^6+2z^5-z^4+3z^2-2z+1$ and $\Lambda_2=L_G(z^{-1}Q_2^2)=-2a_0+3a_1-a_3+2a_4+a_5=-3$, as the coefficients $a_0,\dots,a_5$ of~$G$ are $1,0,1,1,0,0$.

The program \texttt{m4certificate.sage} of~\cite{HanM4} computes the automaton of Theorem~\ref{K:th:K2}(iv), reduced as described after it, runs through the finitely many reachable
states, and checks that $\Lambda_{2+2k}\bmod9$ is the output of the automaton with two states $\mathsf a$ (initial) and $\mathsf b$, which reads the digits of~$k$ from the most
significant one, with the transitions $\mathsf x\xrightarrow{0}\mathsf a$, $\mathsf x\xrightarrow{1}\mathsf b$, $\mathsf x\xrightarrow{2}\mathsf x$ $(\mathsf x\in\{\mathsf a,\mathsf b\})$
and the outputs $6$ at~$\mathsf a$, $3$ at~$\mathsf b$. So $\Lambda_{2+2k}\equiv6$ or $3\pmod9$ according as the last digit of~$k$ different from~$2$ is $0$ (or does not exist) or~$1$.
This digit, taken as $0$ if it does not exist, is $\delta(k+1)-1$.
\end{proof}

So, for this class, the law of Corollary~\ref{K:cor:L} comes with an explicit value of $\Lambda_j$ at every gap.

\begin{Corollary}\label{K:cor:B}
If $\rho\equiv1+x^2+2x^3+x^4\pmod9$, then $u$ has the partial quotients of degrees $2,(1,1,1,1,2)^*$, and $\nu_3(H_n(xG))=[\,n\equiv1\ (\mathrm{mod}\ 6)\,]$ for every $n\ge2$.
\end{Corollary}

\begin{proof}
One class modulo~$9$; \texttt{certK.sage} runs the automaton (4 states after reduction).
\end{proof}

The next corollary is the complete answer of Theorem~\ref{K:th:K2} in degree $\le4$ modulo~$9$; it contains Corollaries~\ref{K:cor:L} and~\ref{K:cor:B}.

\begin{Corollary}[degree $\le4$]\label{K:cor:deg4}
Let $\rho\in\Z[x]$, $\rho(0)=1$, with $c_i\equiv0\pmod9$ for every $i\ge5$, and $\bar\rho$ not a square in $\F_3[x]$. Then the law
$\nu_3(H_n(xG))=[\,n\text{ is a gap}\,]$ $(n\ge2)$ holds if and only if, for some $\varepsilon\in\{1,-1\}$, one of the following holds:
\begin{enumerate}
\item[(a)] $\rho\equiv1+x^2+\varepsilon x^3\pmod3$ and $\varepsilon c_3+c_4\not\equiv7\pmod9$; the gaps are the $n\ge2$ with $n\equiv1\pmod3$;
\item[(b)] $\rho\equiv1+x^2+\varepsilon x^3+x^4\pmod3$ and $\varepsilon(c_1+c_3)\not\equiv1\pmod9$; the gaps are the $n\ge2$ with $n\equiv1\pmod6$;
\item[(c)] $\rho\equiv1+\varepsilon x+x^2-\varepsilon x^3+x^4\pmod3$ and $\varepsilon(c_1-c_3)-c_4\not\equiv7\pmod9$; the gaps are the $n\ge2$ with $n\equiv1\pmod3$.
\end{enumerate}
In these cases $H_n(xG)\ne0$ for every $n\ge2$. Each of the six classes modulo~$3$ contains $54$ of its $81$ classes modulo~$9$ of degree $\le4$ with the law;
the other $5832-324$ classes modulo~$9$ of degree $\le4$ with $\bar\rho$ not a square do not have it.
\end{Corollary}

\begin{proof}
The program \texttt{tableK2.sage} runs the automaton of Theorem~\ref{K:th:K2} on each of the $5832$ classes of $\rho$ modulo~$9$ of degree $\le4$ with $\bar\rho$ not a
square (in each of them every partial quotient has degree $\le3$, so Theorem~\ref{K:th:K2}(iii) applies); \texttt{certK.sage}
checks that the $324$ classes with the law are exactly those of (a), (b), (c). The continued fractions are $2,(1,2)^*$ in (a) and~(c), and $2,(1,1,1,1,2)^*$ in~(b).
\end{proof}

The symmetry $\varepsilon\mapsto-\varepsilon$ is $x\mapsto-x$: $G(-x)$ is the product for $\rho(-x)$ (as $3^k$ is odd), and $H_n(-xG(-x))=(-1)^nH_n(xG(x))$.
For $c_4\equiv0\pmod9$, (a) is Corollary~\ref{K:cor:L}; $\rho=1+x^2+2x^3+x^4$ is in~(b) with $\varepsilon=-1$. Examples: $\rho=1+x+x^2-x^3+x^4$ is in~(c), with
$H_2,\dots,H_8=-1,1,6,2,-11,-6,350$. The condition modulo~$9$ cannot be dropped: $\rho=1+x^2+x^3+x^4$ is in the class~(b) modulo~$3$, but $c_1+c_3=1$, and indeed
$H_7=-18$, $\nu_3(H_7)=2$.

The search (Section~\ref{K:sec:open}) also finds $\rho$ with the law in other classes modulo~$3$; by Corollary~\ref{K:cor:deg4} they have some $c_i\not\equiv0\pmod9$
with $i\ge5$. For instance $\bar\rho=1\pm x+x^2\pm x^3$ (e.g. $\rho=1+x+x^2+x^3-3x^4-3x^5$) and $\bar\rho=1+2x^2+\varepsilon x^3+x^4+\varepsilon x^5$
(e.g. $\rho=1+3x-x^2-x^3+x^4+2x^5$): they are covered by Theorem~\ref{K:th:K2}, one class modulo~$9$ at a time.

\section{What is not proved}\label{K:sec:open}

The search (all $\rho$ of degree $d\le10$ with $|c_i|\le C$ and $(2C+1)^d\le400000$) gives the following picture.
Everything in this section is numerical (a law seen for $12\le n\le500$, no zero for $2\le n\le2000$), except what is proved by Theorem~\ref{K:th:K2}.
Of the $1064052$ polynomials tried, $86700$ have a zero $H_n$ with $2\le n\le130$, $962874$ have no zero for $n\le130$ but no law, and $14478$ have a law and no zero for
$2\le n\le2000$. Of these, \textbf{$13992$ are proved} (all by Theorem~\ref{K:th:K2}) and \textbf{$486$ are open}: $58+14$ with a $3$-adic law
not covered by Theorem~\ref{K:th:K2},
$26$ with a law ``$H_n$ prime to~$p$'', $p=7,17,29$, and $388$ with a law on the real size of~$H_n$.

\begin{enumerate}
\item \emph{The prime $3$.} $14050$ sequences have a periodic $3$-adic law. For $13992$ of them it is $\nu_3(H_n)=[\,n\text{ is a gap}\,]$, with the gaps $n\equiv1\pmod3$
($9032$ sequences) or $n\equiv1\pmod6$ ($4960$), and every one of them is proved by Theorem~\ref{K:th:K2}. The other $58$ have $\nu_3(H_n)=2$ at some gaps, where some
$\Lambda_j\equiv0\pmod9$: for $34$ of them the gaps are the $n\ge10$ with $n\equiv1\pmod9$, and $\nu_3(H_n)=2$ for $n\equiv1\pmod{27}$, $\nu_3(H_n)=1$ for $n\equiv10,19\pmod{27}$
(period~$27$; e.g.\ $\rho=1-x+x^4+3x^5+2x^6$); for $24$ of them $\nu_3(H_n)=2$ at every gap $n\equiv1\pmod9$ (period~$9$; e.g.\ $\rho=1-x-3x^2-2x^4+3x^5-x^6$).
$14$ more sequences have a bounded but non-periodic $\nu_3(H_n)$ (e.g.\ $\rho=1-x^2+x^3+x^4+4x^5$, where $\nu_3(H_n)\in\{1,2\}$ at the gaps $n\equiv1\pmod3$).
For these $72$ sequences the method needs the determinants modulo~$27$ at the gaps: \redtext{a gap lemma modulo~$27$ and an automaton modulo~$27$ are not written}.
The polynomials $\rho=1+x+x^2+x^3$ and $\rho=1+x+x^2+x^3+x^4$, for which we conjecture \redtext{$H_n(xG)\ne0$ for $n\ge2$}, are of this kind but with no law: the gaps are $n\equiv1\pmod3$, respectively $n\equiv1\pmod6$, and
$\nu_3(H_n)$ takes the values $1,2,3$ at the gaps for $n\le120$; Theorem~\ref{K:th:K2} shows that $\nu_3(H_n)\ge2$ at some gap.
\item \emph{Partial quotients of degree $\ge4$.} For $\deg\bar\rho\ge6$ most classes modulo~$3$ have a partial quotient of degree $\ge4$ (computation of Remark~\ref{K:rem:K1empty}: $258$ of the $468$ non-square classes in degree~$6$, $11384$ of $13122$ in degree~$9$); then $\nu_3(H_n)\ge2$ inside the gap, and Theorem~\ref{K:th:K2} does not apply.
\item \emph{$H_n$ prime to another prime.} The search tests ``$H_n$ prime to $p$'' only for $n\le\max(300,30p)$, which is too short here.
We tested every such law further, by the H-fraction of $x\bar G$ over~$\F_p$ (program \texttt{checkL3.sage}).
\begin{itemize}
\item $p=7$, $\rho\equiv1\pm3x-2x^4\pm x^5\pmod7$ (e.g. $\rho=(1+x+x^2)(1+2x-3x^2+x^3)$): the law is \emph{false}, $7\mid H_n$ for $n=301,305,306,314,\dots$
\item $p=17$ and $p=29$: $\rho=1\mp8x-3x^2\pm8x^3+x^4$, resp.\ $1\pm5x-3x^2\mp5x^3+x^4$. In both cases $\bar\rho=\sigma_b^2$ with $\sigma_b=1+bx-x^2$ and $b^2=-1$ in~$\F_p$,
so $\bar G=\prod_k\sigma_b(x^{3^k})^2$. For this family the first $n\ge2$ with $p\mid H_n$ is $27,81,243,726,2187$ for $p=5,13,41,61,73$, that is $3^{m+1}$, except $726=3^6-3$ for $p=61$, where $m$ is the least
integer with $3^m\equiv\pm1\pmod p$ (exact computations over~$\F_p$). For $p=17$ ($m=8$) the rule predicts $3^9=19683$, and indeed the first $n\ge2$ with $17\mid H_n$ is $n=19683$ (exact computation over $\F_{17}$, $n\le19997$; the two
signs of~$b$ correspond to $x\mapsto-x$): \emph{the law at $p=17$ is false}. For $p=29$ there is no $n\le2497$ with $29\mid H_n$; \redtext{the rule predicts
that the law fails at $n\approx3^{15}$, and that every law of this family is false}. Over $\Q(i)$ the series $x\prod_k\sigma_i(x^{3^k})^2$ has a $J$-fraction for $n\le60$ at least, whose coefficients $v_j$ have norms divisible by new primes
at the indices close to the powers of~$3$; so the finite transducer that proves such a law in base~$2$ (for $\rho=1+\sqrt3x+x^2$ over $\Q(\sqrt3)$) has no analogue here:
over~$\F_{29}$ the alphabet $\{(U_j,v_j)\}$ keeps growing ($71,77,80,84$ symbols for $1500,3000,6000,12000$ terms; program \texttt{certL3.sage}).
\end{itemize}
\item \emph{Laws on the real size.} $388$ sequences, with $|H_{n+1}H_{n-1}/H_n^2|$ bounded above and below (for $3\nmid n$) and periodic signs. There is no method for this law, as for $b=2$.
\item \emph{No law.} Most $\rho$ without a zero for $n\le130$ follow no law that the search can see; nothing is said about them.
\end{enumerate}

\startcase{M}
\part{Base five, no shift: the methods that prove $H_n\neq0$ for all $n$}

\section{Setting}\label{M:sec:setting}

Let $\rho(x)=1+c_1x+\cdots+c_rx^r\in\Z[x]$, with $c_i=0$ for $i>r$, and
\begin{equation}\label{M:eq:G}
G(x)=\prod_{k\ge0}\rho\bigl(x^{5^k}\bigr)=\sum_{n\ge0}a_nx^n,\qquad\text{so that}\qquad G(x)=\rho(x)\,G(x^5),\quad G(0)=1 .
\end{equation}
For a power series $F=\sum f_ix^i$ let $H_n(F)=\det(f_{i+j})_{0\le i,j\le n-1}$. This part is devoted to the base $b=5$, the series $f=G$, and the
polynomials with $H_n(G)\ne0$ for every $n\ge1$. We write $\nu_p$ for the $p$-adic valuation, a bar for a reduction modulo a prime clear from the context, and
$s_d(n)$ for the number of digits $d$ in the base-$5$ expansion of~$n$.

Modulo~$5$, $G(x^5)=G(x)^5$, so $\bar\rho\bar G^4=1$ (Lemma~\ref{M:lem:sqrt}): $\bar G=\bar\rho^{-1/4}$ has degree at most $4$ over $\F_5(x)$. It is quadratic when $\bar\rho$
is a square, and then the method of the prime $p=b$ of base three applies (Method M1). At the prime~$2$, Theorems~\ref{G:th:A} and~\ref{G:th:F} of base three
have a base-five form (Method M2). When $\bar\rho$ is not a square, $\bar G$ has degree~$4$ and its continued fraction is not periodic, but the equation
$\bar G=\bar\rho\,\bar G^5$ lets a finite transducer produce this continued fraction from itself; for the $16$ classes found by the search, a finite
computation shows that all its partial quotients have degree~$1$ (Method M3).

\medskip
\begin{center}
\footnotesize\renewcommand{\arraystretch}{1.15}\setlength{\tabcolsep}{3pt}
\begin{tabular}{c|l|l|l}
 & hypothesis on $\rho$ & law, every $n\ge1$ & method\\ \hline
M1 & $\bar\rho=\sigma^2$ ($\sigma$ not a square), every partial & $5\nmid H_n$ & continued fraction of $\sigma^{-1/2}$ over $\F_5$\\[-2pt]
   & quotient of $\hat{\bar G}$ of degree $1$ ($\rho$ mod $5$) & & \\ \hline
M2 & $c_1,\dots,c_4$ odd, $t=\nu_2(c_2-c_1^2)\le\nu_2(c_1^4-1)$, & $\nu_2(H_n)=t(n-1)$ & base-$5$ digits, $0$-$1$ criterion\\[-2pt]
   & $c_3\equiv c_1^3$, $c_4\equiv c_1^4$, $c_i\equiv0$ $(i\ge5)$ mod $2^{t+1}$ & & \\ \hline
M3 & $\bar\rho(x)=B_k(cx)$, $1\le k\le4$, $c\in\F_5^\times$ (Section~\ref{M:sec:M3}; & $5\nmid H_n$ & continued fraction of $\bar\rho^{-1/4}$ over $\F_5$\\[-2pt]
   & $16$ classes mod $5$, $\bar\rho$ not a square) & & produced by a finite transducer
\end{tabular}
\end{center}

\medskip\noindent
\emph{Reach.} A computer search (Section~\ref{intro:search} of the introduction) tested $1064052$ polynomials (degree $d$ and $|c_i|\le C$, up to
$(d,C)=(1,10),\dots,(4,10),(5,6),(6,3),(7,2),(8,2),(9,1),(10,1)$) and kept $22408$ for which $H_n(G)\ne0$ for $n\le2000$ and some law is observed. The
theorems prove $H_n(G)\ne0$ for every $n\ge1$ for $11238$ of them: M1 proves $8920$ (all the polynomials with $H_n$ prime to~$5$ and
$\bar\rho$ a square: $140$ classes modulo~$5$), M2 the $1638$ with an exactly linear law at~$2$, and M3 the $680$ with $H_n$ prime to~$5$ and $\bar\rho$ not a
square ($16$ classes modulo~$5$). Section~\ref{M:sec:open} describes the other $11170$; for most of them
the law is ``$H_n$ prime to $p$'' with $p\in\{3,7,11\}$, checked for $n\le2997$.

\section{Known results}\label{M:sec:known}

\begin{Lemma}[{\cite[Thm.~2.1]{p94}}]\label{M:lem:p94}
Let $K$ be a field and $F\in K[[x]]$. The integers $m\ge0$ with $H_m(F)\ne0$ are exactly the indices $s_j$ of the H-fraction of~$F$.
\end{Lemma}

\begin{Lemma}[{\cite[Thm.~1.1, case (i)]{p94}}]\label{M:lem:p94per}
Let $p$ be a prime and $F\in\F_p[[x]]$ with $A+BF+CF^2=0$, where $A,B,C\in\F_p[x]$, $B(0)\ne0$, $C(0)=0$ and $C\ne0$. Then the H-fraction of $F$ is ultimately
periodic.
\end{Lemma}

(Over a finite field, the ultimate periodicity of the continued fraction of a quadratic irrationality goes back to Artin~\cite{Artin}. In this part it is never
used as an assumption: for a given $\rho$ the periodicity is \emph{shown} by the computation, which finds a repeated state.)

The $0$-$1$ criterion of Guo, Han and Wu, used in Section~\ref{M:sec:M2}, is Lemma~\ref{M:lem:crit}.

\section{Tools}\label{M:sec:tools}

\begin{Lemma}\label{M:lem:uniq}
Let $K$ be a field and $\sigma\in K[x]$ with $\sigma(0)=1$. Then $\prod_{k\ge0}\sigma(x^{5^k})$ is the only
$F\in K[[x]]$ with $F(0)=1$ and $F(x)=\sigma(x)F(x^5)$.
\end{Lemma}

\begin{proof}
If $F$ is another solution, $\Lambda=F/\prod_k\sigma(x^{5^k})$ satisfies $\Lambda(x)=\Lambda(x^5)$ and
$\Lambda(0)=1$. If $\Lambda\ne1$ and $m\ge1$ is the order of $\Lambda-1$, then $\Lambda(x^5)-1$ has order
$5m\ne m$, a contradiction.
\end{proof}

\begin{Lemma}\label{M:lem:digits}
If $\deg\rho\le4$, then $a_n=\prod_kc_{d_k}$ for every $n\ge0$, where $n=\sum_kd_k5^k$ is the base-$5$ expansion and $c_0=1$; that is,
$a_n=c_1^{\,s_1(n)}c_2^{\,s_2(n)}c_3^{\,s_3(n)}c_4^{\,s_4(n)}$, with $s_d(n)$ the number of digits $d$ of~$n$.
\end{Lemma}

\begin{proof}
Expand $\prod_k(1+c_1x^{5^k}+\cdots+c_4x^{4\cdot5^k})$: a term is the choice of $e_k\in\{0,\dots,4\}$ in each factor, it contributes
$\prod_kc_{e_k}\,x^{\sum_ke_k5^k}$, and the base-$5$ expansion is unique.
\end{proof}

For the reduction modulo~$2$ we use the criterion of~\cite{p113}.

\begin{Lemma}[{\cite[Thm.~1.5]{p113}}]\label{M:lem:crit}
Let $D=\sum d_ix^i\in\F_2[[x]]$. Then $H_k(D)=1$ for every $k\ge1$ if and only if $d_0=1$ and
$d_n=d_{2n+1}+d_{2n+2}$ for every $n\ge0$.
\end{Lemma}

\begin{Corollary}\label{M:cor:E}
Let $(\beta_n)_{n\ge0}$ be a sequence in $\F_2$, let $D=\sum_{m\ge0}(\beta_m+\beta_{m+2})x^m$ and
$$
E_n=\beta_n+\beta_{n+1}+\beta_{2n+1}+\beta_{2n+2}\qquad(n\ge0).
$$
Then $H_k(D)=1$ for every $k\ge1$ if and only if $E_n=1$ for every $n\ge0$.
\end{Corollary}

This is the $\pm1$ criterion \cite[Thm.~1.1]{p113} for the sequence $((-1)^{\beta_n})_n$, written additively.
It also follows at once from Lemma~\ref{M:lem:crit}: $d_0=\beta_0+\beta_2=E_0$ and
$d_n+d_{2n+1}+d_{2n+2}=E_n+E_{n+1}$, so the criterion says $E_0=1$ and $E_{n+1}=E_n$ for every~$n$.

The next lemma extends \cite[Lemma~3.4]{p113} (the case $t=1$, $\lambda=1$).

\begin{Lemma}\label{M:lem:lift}
Let $t\ge1$, let $\lambda$ be a unit of $\Z_2$, and let $(a_n)_{n\ge0}$ be a sequence in $\Z_2$ with
$a_n\equiv\lambda^n\pmod{2^t}$ for every~$n$. Define $\beta_n\in\Z_2$ by $a_n=\lambda^n(1+2^t\beta_n)$, and let
$D=\sum_{m\ge0}d_mx^m\in\F_2[[x]]$ with $d_m=\bar\beta_m+\bar\beta_{m+2}$. Then, for every $n\ge1$,
$$
H_n\bigl((a_n)\bigr)=\lambda^{n(n-1)}\,2^{\,t(n-1)}\,M_n\qquad\text{with }M_n\in\Z_2,\quad
M_n\equiv H_{n-1}(D)\pmod 2 .
$$
\end{Lemma}

\begin{proof}
Put $b_n=1+2^t\beta_n$. Taking out $\lambda^i$ from row~$i$ and $\lambda^j$ from column~$j$ gives
$H_n((a_n))=\lambda^{n(n-1)}H_n((b_n))$. In the matrix $(b_{i+j})_{0\le i,j<n}$ subtract from each column
$j\ge1$ the column $j-1$, starting with the last one. Column $j\ge1$ becomes $(2^te_{i+j-1})_i$ with
$e_m=\beta_{m+1}-\beta_m$, so $H_n((b_n))=2^{t(n-1)}M_n$, where $M_n$ is the determinant of the matrix with
first column $(b_i)_i$ and entries $e_{i+j-1}$ for $j\ge1$. Modulo~$2$ the first column is $(1,\dots,1)^T$.
Subtract from each row $i\ge1$ the row $i-1$, starting with the last one: modulo~$2$ the first column becomes
$(1,0,\dots,0)^T$, and for $i,j\ge1$ the entry becomes $e_{m+1}-e_m=\beta_{m+2}-2\beta_{m+1}+\beta_m\equiv
d_m$ with $m=(i-1)+(j-1)$. Hence $M_n\equiv H_{n-1}(D)\pmod2$.
\end{proof}

For the reduction modulo~$5$:

\begin{Lemma}\label{M:lem:sqrt}
In $\F_5[[x]]$, $\bar\rho\,\bar G^{\,4}=1$. If $\bar\rho=\sigma^2$ with $\sigma\in\F_5[x]$, $\sigma(0)=1$, then $\bar G^{\,2}=1/\sigma$.
\end{Lemma}

\begin{proof}
In characteristic~$5$, $\bar G(x^5)=\bar G(x)^5$, so \eqref{M:eq:G} gives $\bar G=\bar\rho\,\bar G^5$; as $\bar G(0)=1$, $\bar G$ is invertible, and $\bar\rho\bar G^4=1$.
If $\bar\rho=\sigma^2$, then $(\sigma\bar G^2)^2=1$, so $\sigma\bar G^2=\pm1$, and the constant terms give $+1$.
\end{proof}

Finally, $J$-fractions. Over a field $K$, coefficients $u_j\in K$ $(j\ge1)$ and $v_j\in K^\times$ $(j\ge0)$
define a power series $F_0$, the $J$-fraction $v_0/(1+u_1x-v_1x^2/(1+u_2x-\cdots))$, and its tails $F_j$ satisfy
\begin{equation}\label{M:eq:tails}
F_j=\frac{v_j}{1+u_{j+1}x-x^2F_{j+1}}\qquad(j\ge0).
\end{equation}
A series has at most one $J$-fraction, and then $H_n(F_0)=\prod_{j=0}^{n-1}v_j^{\,n-j}$ (Heilermann; see
\cite[\S2]{p94}). Hence, if $(u_j,v_j)$ is periodic from the index $j_0$ on with
period~$\ell$, then $F_{j+\ell}=F_j$ for $j\ge j_0$, because both series have the same $J$-fraction.

\section{Continued fractions over \texorpdfstring{$\F_5$}{F5}}\label{M:sec:cf}

\subsection{Notation}
Let $K=\F_5$ and $\cL=K((z^{-1}))$. For $0\ne w\in\cL$ let $\deg w$ be the largest $k$ with $[z^k]w\ne0$, and $|w|=5^{\deg w}$, $|0|=0$; this absolute
value is multiplicative and ultrametric. The \emph{polynomial part} $\lfloor w\rfloor\in K[z]$ is the sum of the terms $z^k$, $k\ge0$, of~$w$, and $\Res w$ is
the coefficient of~$z^{-1}$. For a power series $F=\sum_mF_mx^m$ (over $\Z$ or $K$) and a polynomial $Q=\sum_mQ_mz^m$ put
\begin{equation}\label{M:eq:pair}
L_F(Q)=\sum_{m\ge0}Q_mF_m,\qquad\text{so that}\qquad L_{F}(Q)=\Res\bigl(Q\,\hat F\bigr)\ \text{ over }K,\qquad \hat F=\sum_{m\ge0}F_mz^{-m-1} .
\end{equation}
Note that $\det\bigl(L_F(z^{i+l})\bigr)_{0\le i,l\le n-1}=H_n(F)$.

\subsection{Continued fractions}
Let $u\in\cL$ with $|u|<1$ and $u\notin K(z)$. Put $\zeta_1=1/u$, $a_j=\lfloor\zeta_j\rfloor$, $\zeta_{j+1}=1/(\zeta_j-a_j)$; then $\deg a_j\ge1$ and $u=[0;a_1,a_2,\dots]$.
With $p_{-1}=1$, $p_0=0$, $q_{-1}=0$, $q_0=1$, $p_j=a_jp_{j-1}+p_{j-2}$, $q_j=a_jq_{j-1}+q_{j-2}$, and $s_j=\deg q_j=\deg a_1+\cdots+\deg a_j$, one has, as for real
numbers, $p_jq_{j-1}-p_{j-1}q_j=\pm1$ and
\begin{equation}\label{M:eq:err}
e_j:=q_ju-p_j,\qquad |e_j|=5^{-s_{j+1}}\qquad(j\ge0).
\end{equation}
The \emph{gaps} are the integers $n$ with $s_j<n<s_{j+1}$ for some $j$; they exist after $s_j$ exactly when $d_{j+1}:=\deg a_{j+1}\ge2$.

\begin{Lemma}[best approximation]\label{M:lem:best}
Let $j\ge0$, $Q\in K[z]$ nonzero with $\deg Q<s_{j+1}$, and $P\in K[z]$. Then $|Qu-P|\ge5^{-s_{j+1}}$.
\end{Lemma}

\begin{proof}
Write $Q=\alpha q_j+\beta q_{j+1}$, $P=\alpha p_j+\beta p_{j+1}$ with $\alpha,\beta\in K[z]$ (the determinant is $\pm1$). If $\beta=0$, then $|Qu-P|=|\alpha e_j|\ge|e_j|$. If
$\beta\ne0$, then $|\alpha q_j|=|\beta q_{j+1}|$ (as $\deg Q<s_{j+1}$), so $\alpha\ne0$, $|\alpha e_j|=|\beta|5^{s_{j+1}-s_j}5^{-s_{j+1}}>|\beta e_{j+1}|$, and
$|Qu-P|=|\alpha e_j|\ge5^{-s_{j+1}}$.
\end{proof}

\begin{Lemma}\label{M:lem:hank3}
Let $F\in K[[x]]$ with $u=\hat F\notin K(z)$. Then $H_n(F)\ne0$ if and only if $n$ is one of the~$s_j$.
\end{Lemma}

\begin{proof}
$H_n(F)=0$ if and only if some nonzero $Q$ with $\deg Q<n$ has $L_F(z^iQ)=0$ for $0\le i<n$, that is $|Qu-\lfloor Qu\rfloor|\le5^{-n-1}$. Let $s_j<n\le s_{j+1}$.
If $n=s_{j+1}$ there is no such $Q$ by Lemma~\ref{M:lem:best}; if $n<s_{j+1}$, $Q=q_j$ works by~\eqref{M:eq:err}.
\end{proof}

\section{Method M1: a periodic \texorpdfstring{$J$}{J}-fraction modulo 5}\label{M:sec:M1}

\begin{MTheorem}\label{M:th:M1}
Let $\rho\in\Z[x]$, $\rho(0)=1$, and suppose that $\bar\rho=\sigma^2$ with $\sigma\in\F_5[x]$, $\sigma(0)=1$, $\sigma$ not a square. Let
$u=\hat{\bar G}=\sum_m\bar a_mz^{-m-1}=[0;a_1,a_2,\dots]$ over $\F_5[z]$. Then $u$ is a quadratic irrationality, its continued fraction is ultimately periodic, and
$5\nmid H_n(G)$ if and only if $n$ is one of the degrees $s_j$ of the convergent denominators of~$u$. In particular, if every partial quotient $a_j$ has degree~$1$,
then $H_n(G)$ is prime to~$5$, hence nonzero, for every $n\ge1$. This depends only on $\rho$ modulo~$5$, and is decided by a finite computation.
\end{MTheorem}

\begin{proof}
By Lemma~\ref{M:lem:sqrt}, $\bar G^2=1/\sigma$, so $u^2=z^{-2}/\sigma(1/z)$ and $u$ is quadratic over $\F_5(z)$; it is not rational, since $\sigma$ is not a square. By
Lemma~\ref{M:lem:hank3}, $H_n(\bar G)\ne0$ if and only if $n$ is one of the~$s_j$, and $H_n(G)\bmod5=H_n(\bar G)$. The continued fraction runs through finitely many
states $(P,Q)$ (quadratic irrationality over a finite field), so a repeated state proves its periodicity: this is the computation of \texttt{autoP.sage}
(function \texttt{cf\_polys}). If all $\deg a_j=1$, the $s_j$ are all the integers $n\ge0$.
\end{proof}

\begin{Example}\label{M:ex:M1}
$\rho=(1+x)^2=1+2x+x^2$: $\sigma=1+x$, $\bar G=(1+x)^{-1/2}$, and every partial quotient of $u$ has degree~$1$ (pre-period $1$, period~$1$). So
$5\nmid H_n(G)$ for every $n\ge1$; the determinants $H_1,\dots,H_8$ are $1,3,1,8,36,108,756,243$. The same holds for every $\rho\equiv1+2x+x^2\pmod5$, e.g.\ $\rho=1+2x-4x^2$.
\end{Example}

\section{Method M2: the prime 2, every slope}\label{M:sec:M2}

This is Theorem~G3 of base three carried to base five: the digit computation in base~$3$ is replaced by one in base~$5$.

\begin{MTheorem}\label{M:th:M2}
Let $c_1,c_2,c_3,c_4$ be odd, $c_2\ne c_1^2$, $t=\nu_2(c_2-c_1^2)$, and suppose that
$$
c_3\equiv c_1^3,\quad c_4\equiv c_1^4\pmod{2^{t+1}},\qquad c_i\equiv0\pmod{2^{t+1}}\quad(i\ge5),\qquad t\le\nu_2(c_1^4-1).
$$
Then $\nu_2\bigl(H_n(G)\bigr)=t(n-1)$ for every $n\ge1$; in particular $H_n(G)\ne0$.
\end{MTheorem}

As $c_1$ is odd, $c_1^4\equiv1\pmod{16}$, so the last condition holds whenever $t\le4$.

\begin{proof}
\emph{Reduction to degree $4$.} Let $\rho_4=1+c_1x+\cdots+c_4x^4$. As $\rho\equiv\rho_4\pmod{2^{t+1}}$, every factor of~\eqref{M:eq:G} is congruent to the factor of the product for
$\rho_4$, so $a_n\equiv a_n(\rho_4)\pmod{2^{t+1}}$; we may and do assume $\rho=\rho_4$.

\emph{The coefficients.} Put $\kappa_j=c_jc_1^{-j}$ $(j=2,3,4)$ and $\mu=c_1^{-4}$, units of $\Z_2$, and for $n=\sum_kd_k5^k$ let $S(n)=\sum_kd_k$ and
$N(n)=(n-S(n))/4=\sum_kd_k\frac{5^k-1}4\in\Z_{\ge0}$. By Lemma~\ref{M:lem:digits},
$$
a_n=\prod_kc_{d_k}=c_1^{S(n)}\prod_{j=2}^4\kappa_j^{\,s_j(n)}=c_1^{\,n}\,\mu^{N(n)}\prod_{j=2}^4\kappa_j^{\,s_j(n)} .
$$
Here $\nu_2(\kappa_2-1)=t$, $\nu_2(\kappa_3-1)\ge t+1$, $\nu_2(\kappa_4-1)\ge t+1$ and $\nu_2(\mu-1)=\nu_2(c_1^4-1)\ge t$. Write $\kappa_2=1+2^t\nu$ with $\nu$ odd and
$\mu=1+2^t\nu'$. As $2t\ge t+1$,
$$
a_n\equiv c_1^{\,n}\bigl(1+2^t(\nu\,s_2(n)+\nu'N(n))\bigr)\pmod{2^{t+1}} .
$$
So $a_n\equiv c_1^n\pmod{2^t}$, and Lemma~\ref{M:lem:lift} applies with $\lambda=c_1$ and $\bar\beta_n=s_2(n)+\varepsilon N(n)$, where $\varepsilon\in\F_2$ is the class of~$\nu'$.
By Corollary~\ref{M:cor:E}, it suffices to show that $E_n=\bar\beta_n+\bar\beta_{n+1}+\bar\beta_{2n+1}+\bar\beta_{2n+2}=1$ for every $n\ge0$.

\emph{Digits.} For $m\ge0$ and $0\le d\le4$, $s_2(5m+d)=s_2(m)+[d=2]$ and $N(5m+d)=5N(m)+S(m)\equiv N(m)+m\pmod2$ (as $5\equiv1$, $S(m)\equiv m\pmod 2$). Hence
\begin{equation}\label{M:eq:M2beta}
\bar\beta_{5m+d}=\bar\beta_m+[d=2]+\varepsilon m .
\end{equation}
With $10m+5=5(2m+1)$, $10m+10=5(2m+2)$, \eqref{M:eq:M2beta} gives, the terms $\bar\beta$ and $\varepsilon$ cancelling in pairs:
\begin{align*}
E_{5m}&=\bar\beta_{5m}+\bar\beta_{5m+1}+\bar\beta_{5(2m)+1}+\bar\beta_{5(2m)+2}=1,\\
E_{5m+1}&=\bar\beta_{5m+1}+\bar\beta_{5m+2}+\bar\beta_{5(2m)+3}+\bar\beta_{5(2m)+4}=1,\\
E_{5m+2}&=\bar\beta_{5m+2}+\bar\beta_{5m+3}+\bar\beta_{5(2m+1)}+\bar\beta_{5(2m+1)+1}=1,\\
E_{5m+3}&=\bar\beta_{5m+3}+\bar\beta_{5m+4}+\bar\beta_{5(2m+1)+2}+\bar\beta_{5(2m+1)+3}=1,\\
E_{5m+4}&=\bar\beta_{5m+4}+\bar\beta_{5(m+1)}+\bar\beta_{5(2m+1)+4}+\bar\beta_{5(2m+2)}=E_m+\varepsilon(6m+4)=E_m .
\end{align*}
(In each of the first four lines exactly one index has the last digit~$2$.) By induction on~$n$, $E_n=1$ for every $n\ge0$, and Lemma~\ref{M:lem:lift} gives
$\nu_2(H_n(G))=t(n-1)$.
\end{proof}

\begin{Example}\label{M:ex:M2}
$\rho=1+x-x^2+x^3+x^4$, $t=1$: $G=\sum_n(\pm1)x^n$ is the apwenian sequence of Fu and Han \cite{p93} (base~$5$), and $\nu_2(H_n)=n-1$; $H_1,\dots,H_8=1,2,4,8,48,96,320,640$.
$\rho=1+x-3x^2+x^3+x^4$, $t=2$: $\nu_2(H_n)=2(n-1)$; $H_1,\dots,H_8=1,4,-16,64,256,1024,12288,114688$.
\end{Example}

\begin{Remark}
In the search, every polynomial with an exactly linear law at the prime~$2$ satisfies the hypotheses of Theorem~\ref{M:th:M2} (Section~\ref{M:sec:open}). \redtext{That the
hypotheses are also necessary, in degree $\le4$, is observed but not proved}; the value of $t$ is forced, since $H_2=c_2-c_1^2$.
\end{Remark}

\section{Method M3: a transducer modulo 5}\label{M:sec:M3}

When $\bar\rho$ is not a square, $\bar G=\bar\rho^{-1/4}$ has degree~$4$ over $\F_5(x)$, and Theorem~\ref{M:th:M1} does not apply. The equation
$\bar G=\bar\rho\,\bar G^5$ still makes $u=\hat{\bar G}$ a \emph{hyperquadratic} element: $u$ and $u^5$ are related by a linear fractional transformation
with coefficients in $\F_5[z]$. Continued fractions of hyperquadratic elements whose partial quotients all have degree~$1$ were found by Mills and
Robbins~\cite{MR86}, and a large family of them was described by Lasjaunias and Yao~\cite{LY15}; the series of this section are counterexamples to their conjecture that every such series comes from this family (Section~\ref{M:sec:LY}). Here, as in Method~E4 of base two
(Theorem~\ref{E:E4:th}), the continued fraction of~$u$ is produced from itself by a finite transducer, and a finite computation shows that all its partial
quotients have degree~$1$. In $\F_5[x]$ let
\begin{align*}
B_1&=1+3x+3x^4+x^5=(1+x)(1+x+x^2)^2, & B_3&=(1+x)^2B_1,\\
B_2&=1+2x+2x^2+x^3+3x^4+x^5=(x+4)(x^2+2x+3)^2, & B_4&=(1-x)^2B_2.
\end{align*}
The $16$ polynomials $B_k(cx)$ $(1\le k\le4$, $c\in\F_5^\times)$ are distinct; they have the form $\lambda\ell Q^2$
$(k=1,2)$ or $\lambda\ell^3Q^2$ $(k=3,4)$, with $\lambda\in\F_5^\times$, $\ell$ of degree~$1$ and $Q$ irreducible of degree~$2$, so they are not squares.

\begin{MTheorem}\label{M:th:M3}
Let $\rho\in\Z[x]$, $\rho(0)=1$, and suppose that $\bar\rho(x)=B_k(cx)$ for some $k\in\{1,2,3,4\}$ and $c\in\F_5^\times$. Then every partial quotient of
$u=\hat{\bar G}$ has degree~$1$, so $5\nmid H_n(G)$ for every $n\ge1$. Moreover the sequence of the partial quotients of~$u$ is $5$-automatic.
\end{MTheorem}

\subsection{The equation}
Let $d=\deg\bar\rho\in\{5,7\}$ and $\rho^*(z)=z^d\bar\rho(1/z)\in K[z]$, with $K=\F_5$ as in Section~\ref{M:sec:cf}. Write $u=[0;a_1,a_2,\dots]$ and let
$\zeta_1=1/u$, $\zeta_{j+1}=1/(\zeta_j-a_j)$ be the complete quotients, so that $\zeta_j=a_j+1/\zeta_{j+1}$ and $\deg\zeta_j=\deg a_j$.

\begin{Lemma}\label{M:lem:M3eq}
\emph{(a)} $\zeta_1=z^{d-4}\zeta_1^5/\rho^*(z)$, that is $\zeta_1^4=\rho^*(z)/z^{d-4}$; in particular $\zeta_1$ has degree~$4$ over $K(z)$.
\emph{(b)} For every $j\ge1$, $\zeta_j^5=a_j^5+1/\zeta_{j+1}^5$ and $\lfloor\zeta_j^5\rfloor=a_j^5$. If $a_j=\lambda z+\mu$, then $a_j^5=\lambda z^5+\mu$.
\end{Lemma}

\begin{proof}
(a) By the proof of Lemma~\ref{M:lem:sqrt}, $\bar G(x)=\bar\rho(x)\bar G(x)^5$. As $u=z^{-1}\bar G(1/z)$, the substitution $x=1/z$ gives
$zu=\bar\rho(1/z)\,z^5u^5$, that is $u=z^{4-d}\rho^*(z)\,u^5$, and $\zeta_1=1/u$. Write $\bar\rho=\lambda\ell^eQ^2$ ($e=1$ or $3$); then
$\rho^*/z^{d-4}=\lambda z^{-(d-4)}\ell^*(z)^eQ^*(z)^2$ with $\ell^*(z)=z\,\ell(1/z)$, $Q^*(z)=z^2Q(1/z)$ prime to~$z$, as $\bar\rho(0)=1$. Since $d-4$ is odd, it is not a
square in $K(z)$, so $X^4-\rho^*/z^{d-4}$ is irreducible over $K(z)$ (Capelli's theorem; $-4=1$ is a square in~$\F_5$).
(b) The map $w\mapsto w^5$ is a field endomorphism of~$\cL$, and $(\sum_kc_kz^k)^5=\sum_kc_kz^{5k}$ because $c^5=c$ in~$\F_5$; so it maps polynomial parts to
polynomial parts. Raise $\zeta_j=a_j+1/\zeta_{j+1}$ to the fifth power.
\end{proof}

So $\zeta_1$ is the fourth root of a rational function: for $\bar\rho=B_1$, Theorem~\ref{M:th:M3} says that the continued fraction of the element
$\zeta_1=z+\cdots$ of~$\cL$ with $\zeta_1^4=(1+z)(1+z+z^2)^2/z$ has all its partial quotients of degree~$1$.

\subsection{The transducer}
A \emph{state} is a matrix $M=\left(\begin{smallmatrix}A&B\\ C&D\end{smallmatrix}\right)$ with entries in $K[z]$ and $AD-BC\ne0$, taken up to a factor in
$K(z)^\times$; it acts by $M(w)=(Aw+B)/(Cw+D)$. A \emph{letter} is a polynomial $\lambda z+\mu$ with $\lambda\in K^\times$, $\mu\in K$. \emph{Reading} the
letter~$a$ replaces $M$ by $M\left(\begin{smallmatrix}a^5&1\\ 1&0\end{smallmatrix}\right)$. The state $M$ can \emph{write} if
\begin{equation}\label{M:eq:write}
C\ne0,\qquad \deg D\ne\deg C+5,\qquad \deg(AD-BC)<\deg C+\max(\deg C+5,\deg D);
\end{equation}
it then writes $a=A\operatorname{div}C$ (the quotient of the Euclidean division) and becomes
$\left(\begin{smallmatrix}0&1\\ 1&-a\end{smallmatrix}\right)M=\left(\begin{smallmatrix}C&D\\ A-aC&B-aD\end{smallmatrix}\right)$. For a state $M$ and a
letter~$a$, let $\delta(M,a)$ be the state obtained by reading~$a$ and then writing as long as~\eqref{M:eq:write} holds, and $\omega(M,a)$ the word of the
letters written. These are formal operations on polynomials.

\begin{Lemma}\label{M:lem:M3write}
If $M$ satisfies~\eqref{M:eq:write} and $w\in\cL$ has degree~$5$, then $\lfloor M(w)\rfloor=A\operatorname{div}C$.
\end{Lemma}

\begin{proof}
As $\deg D\ne\deg C+5$, $\deg(Cw+D)=\max(\deg C+5,\deg D)$. Hence $M(w)-A/C=(BC-AD)/\bigl(C(Cw+D)\bigr)$ has negative degree, and
$\lfloor M(w)\rfloor=\lfloor A/C\rfloor=A\operatorname{div}C$.
\end{proof}

Let $S_1=M_0=\left(\begin{smallmatrix}z^{d-4}&0\\ 0&\rho^*\end{smallmatrix}\right)$, and, as long as $a_1,\dots,a_i$ are letters (that is, have degree~$1$),
$S_{i+1}=\delta(S_i,a_i)$.

\begin{Lemma}\label{M:lem:M3run}
Let $i\ge0$, and suppose that $a_1,\dots,a_{i+1}$ have degree~$1$. Let $o-1$ be the length of the word
$\omega(S_1,a_1)\cdots\omega(S_i,a_i)$. Then this word is $a_1a_2\cdots a_{o-1}$, and $\zeta_o=S_{i+1}(\zeta_{i+1}^5)$.
\end{Lemma}

\begin{proof}
For $i=0$ the word is empty and $\zeta_1=M_0(\zeta_1^5)$ by Lemma~\ref{M:lem:M3eq}(a). Suppose the statement true for $i-1$: $\zeta_o=S_i(\zeta_i^5)$. By
Lemma~\ref{M:lem:M3eq}(b), $\zeta_i^5=a_i^5+1/\zeta_{i+1}^5$, so $\zeta_o=M(\zeta_{i+1}^5)$ for the state $M$ obtained from $S_i$ by reading~$a_i$. As
$\deg\zeta_{i+1}^5=5\deg a_{i+1}=5$, Lemma~\ref{M:lem:M3write} shows that each letter written is $a_o=\lfloor\zeta_o\rfloor$, and the new state $M'$
satisfies $M'(\zeta_{i+1}^5)=1/(\zeta_o-a_o)=\zeta_{o+1}$.
\end{proof}

\subsection{The certificate and the proof}
For each of the $16$ classes the program \texttt{certM3.sage} computes a finite set~$\mathcal P$ of pairs $(M,a)$ (a state and a letter) and a map~$\varphi$
on states, and checks:
\begin{enumerate}
\item[(C0)] $a_1=z-\bar c_1$ and $\bar c_2-\bar c_1^{\,2}\ne0$; $(M_0,a_1)\in\mathcal P$ and $\varphi(M_0)=M_0$;
\item[(C1)] for every $(M,a)\in\mathcal P$, the word $\omega(M,a)=w_0w_1w_2w_3w_4$ has exactly five letters (of degree~$1$);
\item[(C2)] for every $(M,a)\in\mathcal P$, with $t_0=\varphi(M)$ and $t_{k+1}=\delta(t_k,w_k)$ $(0\le k\le4)$: the pairs $(t_k,w_k)$ are in~$\mathcal P$
and $t_5=\varphi\bigl(\delta(M,a)\bigr)$.
\end{enumerate}
The set $\mathcal P$ has $41$, $45$ or $233$ elements, with $21$, $25$ or $97$ states. The map $\varphi$ is read off a run of the transducer
($\varphi(S_i)=S_{5i-4}$); it is not an assumption, since (C2) is checked.

\begin{proof}[Proof of Theorem~\ref{M:th:M3}]
The partial quotients depend only on~$\bar\rho$. As $H_1(\bar G)=1$ and $H_2(\bar G)=\bar c_2-\bar c_1^{\,2}\ne0$ by (C0), Lemma~\ref{M:lem:hank3} gives
$s_1=1$, $s_2=2$ (here $s_j=\deg a_1+\cdots+\deg a_j$), that is, $a_1$ and $a_2$ are letters. We prove by induction on $i\ge1$ the statement
$\mathcal S(i)$: \emph{$a_1,\dots,a_{5i}$ are letters, and for every $j\le i$, $(S_j,a_j)\in\mathcal P$ and $S_{5j-4}=\varphi(S_j)$.}

For $i=1$: $(S_1,a_1)=(M_0,a_1)\in\mathcal P$ and $\varphi(S_1)=S_1$ by (C0); as $a_1,a_2$ are letters, Lemma~\ref{M:lem:M3run} (for $i=1$) and (C1)
show that $\omega(S_1,a_1)=a_1\cdots a_5$ consists of letters.
Suppose $\mathcal S(i)$. For $j\le i$, $(S_j,a_j)\in\mathcal P$, so each word $\omega(S_j,a_j)$ has length~$5$ by (C1), and Lemma~\ref{M:lem:M3run}
(applicable since $a_{j+1}$ is a letter, $j+1\le5i$) gives $\omega(S_j,a_j)=a_{5j-4}\cdots a_{5j}$. Consider (C2) for the pair $(S_j,a_j)$, $j\le i$:
$t_0=\varphi(S_j)=S_{5j-4}$ and $w_k=a_{5j-4+k}$, so by induction on~$k$, $t_k=S_{5j-4+k}$ (as $t_{k+1}=\delta(S_{5j-4+k},a_{5j-4+k})=S_{5j-3+k}$,
$a_{5j-4+k}$ being a letter). Hence (C2) gives $(S_{5j-4+k},a_{5j-4+k})\in\mathcal P$ for $0\le k\le4$, in particular $(S_{i+1},a_{i+1})\in\mathcal P$
(write $i+1=5j-4+k$ with $1\le j\le i$); and, for $j=i$, $S_{5i+1}=t_5=\varphi(\delta(S_i,a_i))=\varphi(S_{i+1})$. Finally $a_{i+2}$ is a letter
($i+2\le5i$), so Lemma~\ref{M:lem:M3run} for $i+1$ and (C1) show that $a_1,\dots,a_{5i+5}$ are letters. This proves $\mathcal S(i+1)$.

So every $a_j$ has degree~$1$, $s_j=j$ for every~$j$, and Lemma~\ref{M:lem:hank3} ($u\notin K(z)$ by Lemma~\ref{M:lem:M3eq}(a)) gives
$H_n(\bar G)\ne0$ for every~$n\ge1$; as $H_n(G)\bmod5=H_n(\bar G)$, $5\nmid H_n(G)$.

The induction also shows that the pairs $e_n=(S_n,a_n)$ satisfy $e_{5j-4+k}=(t_k,w_k)$, where $(t_k,w_k)$ is computed from $e_j$ as in (C2). So
$(e_{n+1})_{n\ge0}$ is the fixed point, beginning with $(M_0,a_1)$, of the $5$-uniform morphism $(M,a)\mapsto(t_0,w_0)\cdots(t_4,w_4)$ on the finite
alphabet~$\mathcal P$, and $a_n$ is the second component of~$e_n$. By Cobham's theorem~\cite[Chap.~6]{AS03}, $(a_n)$ is $5$-automatic.
\end{proof}

\begin{Example}\label{M:ex:M3}
$\rho=1-x-2x^4-2x^5$, $\bar\rho=B_1(3x)$: the partial quotients of $u$ begin with $z+1$, $z+4$, $2z+2$, $3z+3$, $z+4$, $3z+2$, $z+4$, $3z+3$, $2z+1$, $z+2$,
and $H_1,\dots,H_8=1,-1,2,19,264,-1348,-267,-404$, all prime to~$5$.
\end{Example}

\subsection{A conjecture of Lasjaunias and Yao}\label{M:sec:LY}
Theorem~\ref{M:th:M3} gives counterexamples to a conjecture of Lasjaunias and Yao~\cite{LY15} (this is the subject of the short paper~\cite{HanM1}). Let $p$ be an odd prime, $q$
a power of~$p$, and $\cL_q=\F_q((z^{-1}))$, with the degree, the polynomial part and the continued fractions defined as in Section~\ref{M:sec:cf}. An irrational
$\alpha\in\cL_q$ is \emph{hyperquadratic} if $A\alpha^{r+1}+B\alpha^r+C\alpha+D=0$ for some $A,B,C,D\in\F_q[z]$, not all zero, and some power~$r$ of~$p$;
let $H(q)$ be the set of these elements. A matrix $M=\left(\begin{smallmatrix}A&B\\ C&D\end{smallmatrix}\right)$ with entries in $\F_q[z]$ and $\det M\ne0$ acts by
$M(w)=(Aw+B)/(Cw+D)$; its \emph{content} is the monic gcd of its entries, and $M$ is \emph{primitive} if its content is~$1$. If $U,V\in\operatorname{GL}_2(\F_q[z])$
(the matrices with $\det\in\F_q^\times$), then $UMV$ and $M$ have the same content, as the entries of each are $\F_q[z]$-linear combinations of those of the other.
For a power $r$ of~$p$, $M(w)^r=M^{(r)}(w^r)$, where $M^{(r)}$ has the entries of~$M$ raised to the power~$r$, and $\det M^{(r)}=(\det M)^r$.

Following~\cite{Las08}, let $r$ be a power of~$p$, $l\ge1$, and for $a\in\F_q^\times$ let $P_a=(z^2+a)^{(r-1)/2}$ and $Q_a=a^{-1}(zP_a-z^r)$. The set $E(r,l,a,q)$ consists of
the continued fractions $\beta=[a_1,\dots,a_l,\beta_{l+1}]\in\cL_q$ ($\beta_{l+1}$ the complete quotient) with $a_i=\lambda_iz+\mu_i$, $\lambda_i\in\F_q^\times$, $\mu_i\in\F_q$,
such that
\begin{equation}\label{M:eq:LY}
\beta^r=\varepsilon_1P_a\,\beta_{l+1}+\varepsilon_2Q_a\qquad(\varepsilon_1,\varepsilon_2\in\F_q^\times);
\end{equation}
$E^*(r,l,a,q)$ is the subset of the elements whose partial quotients all have degree~$1$, and $E^*(q)$ is the union of the $E^*(r,l,a,q)$ over $l\ge1$,
$a\in\F_q^\times$ and $r=p^t$, $t\ge0$. Lasjaunias and Yao give sufficient conditions for $\beta\in E^*(r,l,a,q)$, and conjecture \cite[p.~265]{LY15}: \emph{if
$\alpha\in H(q)$, $q$ odd, has all its partial quotients of degree~$1$, then $\alpha(z)=f(\beta(\lambda z+\mu))$ for some $\beta\in E^*(q)$, some
$(\lambda,\mu)\in\F_q^\times\times\F_q$, and some linear fractional transformation $f$ given by a matrix in $\operatorname{GL}_2(\F_q[z])$.}

\begin{Lemma}\label{M:lem:LYunique}
Let $\alpha\in\cL_q$ be algebraic of degree at least~$3$ over $\F_q(z)$, $r$ a power of~$p$, and $M,M'$ primitive matrices with entries in $\F_q[z]$ and nonzero
determinants such that $\alpha^r=M(\alpha)=M'(\alpha)$. Then $M'=\kappa M$ with $\kappa\in\F_q^\times$.
\end{Lemma}

\begin{proof}
Write $M=\left(\begin{smallmatrix}A&B\\ C&D\end{smallmatrix}\right)$, $M'=\left(\begin{smallmatrix}A'&B'\\ C'&D'\end{smallmatrix}\right)$. The denominators $C\alpha+D$
and $C'\alpha+D'$ are nonzero, as $\alpha$ is irrational and $(C,D)\ne(0,0)$. So $(A\alpha+B)(C'\alpha+D')-(A'\alpha+B')(C\alpha+D)=0$; this is a polynomial
of degree at most~$2$ in~$\alpha$ with coefficients in $\F_q[z]$, so all its coefficients vanish, and $M(t)=M'(t)$ for an indeterminate~$t$. Let
$N=\adj(M)M'=\left(\begin{smallmatrix}n_1&n_2\\ n_3&n_4\end{smallmatrix}\right)$; then $N(t)=M^{-1}(M'(t))=t$, so $n_1t+n_2=n_3t^2+n_4t$, that is $n_2=n_3=0$
and $n_1=n_4$. Hence $M'=(\det M)^{-1}MN=\kappa M$ with $\kappa=n_1/\det M\in\F_q(z)^\times$. Write $\kappa=u/v$ with coprime $u,v\in\F_q[z]$; then $vM'=uM$,
and comparing the contents, $u/v\in\F_q^\times$.
\end{proof}

So, for $\alpha$ of degree at least~$3$ with $\alpha^r=M(\alpha)$, $M$ primitive, the integer $D_r(\alpha)=\deg\det M$ does not depend on~$M$.

\begin{Lemma}\label{M:lem:LYinv}
Let $\alpha$, $r$ be as in Lemma~\ref{M:lem:LYunique}, with $\alpha^r=M(\alpha)$ for a matrix $M$ with $\det M\ne0$.
\emph{(a)} If $F\in\operatorname{GL}_2(\F_q[z])$, then $F(\alpha)$ has the same degree as $\alpha$ over $\F_q(z)$, and $D_r(F(\alpha))=D_r(\alpha)$.
\emph{(b)} Let $\sigma$ be the substitution $z\mapsto\lambda z+\mu$ $(\lambda\in\F_q^\times,\ \mu\in\F_q)$, a continuous automorphism of $\cL_q$ which maps $\F_q[z]$
onto itself and commutes with $w\mapsto w^r$. Then $\sigma(\alpha)$ has the same degree as~$\alpha$, and $D_r(\sigma(\alpha))=D_r(\alpha)$.
\end{Lemma}

\begin{proof}
(a) $F$ and $F^{-1}$ are linear fractional transformations over $\F_q(z)$, so $\F_q(z)(F(\alpha))=\F_q(z)(\alpha)$. Let $\gamma=F(\alpha)$ and $M$ primitive with
$\alpha^r=M(\alpha)$. Then $\gamma^r=F^{(r)}(\alpha^r)=F^{(r)}MF^{-1}(\gamma)$. The matrices $F^{(r)}$ and $F^{-1}$ are in $\operatorname{GL}_2(\F_q[z])$, so
$F^{(r)}MF^{-1}$ is primitive, and its determinant $(\det F)^{r-1}\det M$ has the degree of $\det M$.
(b) $\sigma$ maps $\F_q(z)$ onto itself, so $\sigma(\alpha)$ has the degree of~$\alpha$. Applying $\sigma$ to $\alpha^r=M(\alpha)$ gives
$\sigma(\alpha)^r=\sigma(M)(\sigma(\alpha))$, where $\sigma(M)$ is $\sigma$ applied to the entries; it is primitive, as $\sigma$ is a ring automorphism of $\F_q[z]$, and
$\det\sigma(M)=\sigma(\det M)$ has the degree of $\det M$.
\end{proof}

\begin{Lemma}\label{M:lem:LYdeg}
Let $r=p^t$ with $t\ge1$, and let $\beta\in E(r,l,a,q)$ have degree at least~$3$ over $\F_q(z)$. Then $D_r(\beta)=r-1$.
\end{Lemma}

\begin{proof}
We have $\beta=C_l(\beta_{l+1})$ with $C_l=\prod_{i=1}^l\left(\begin{smallmatrix}a_i&1\\ 1&0\end{smallmatrix}\right)$, $\det C_l=(-1)^l$, so
$\beta_{l+1}=\adj(C_l)(\beta)$. By~\eqref{M:eq:LY}, $\beta^r=N(\beta_{l+1})$ with $N=\left(\begin{smallmatrix}\varepsilon_1P_a&\varepsilon_2Q_a\\ 0&1\end{smallmatrix}\right)$,
hence $\beta^r=X(\beta)$ with $X=N\adj(C_l)$. The matrix $N$ is primitive (one entry is~$1$) and $\adj(C_l)\in\operatorname{GL}_2(\F_q[z])$, so $X$ is primitive, and
$\det X=\pm\varepsilon_1P_a$ has degree $\deg P_a=r-1$.
\end{proof}

\begin{Theorem}\label{M:th:LY}
Let $k\in\{1,2,3,4\}$, $c\in\F_5^\times$, $\bar\rho=B_k(cx)$, $d=\deg\bar\rho$, and let $\zeta_1$ be as in Lemma~\ref{M:lem:M3eq}, so that $\zeta_1^4=\rho^*(z)/z^{d-4}$.
Let $q$ be a power of~$5$. Then $X^4-\rho^*/z^{d-4}$ is irreducible over $\F_q(z)$, and $\zeta_1\in H(q)$ has all its partial quotients of degree~$1$. There are
no $\beta\in E^*(q)$, $(\lambda,\mu)\in\F_q^\times\times\F_q$ and $f$ given by a matrix in $\operatorname{GL}_2(\F_q[z])$ with $\zeta_1(z)=f(\beta(\lambda z+\mu))$.
So the conjecture of Lasjaunias and Yao is false. The same holds for the three other roots $\varepsilon\zeta_1$, $\varepsilon\in\F_5^\times$, of $X^4-\rho^*/z^{d-4}$.
\end{Theorem}

\begin{proof}
\emph{Irreducibility.} As in the proof of Lemma~\ref{M:lem:M3eq}(a), $\rho^*/z^{d-4}$ is a nonzero constant times $z^{-(d-4)}\ell^*(z)^eQ^*(z)^2$, with $\ell^*,Q^*$ prime to~$z$ and $d-4$ odd, so it is
not a square in $\F_q(z)$; as $-4=1$ in~$\F_5$, the set $-4\F_q(z)^4$ consists of squares, and Capelli's theorem gives the irreducibility over $\F_q(z)$. So
$\zeta_1$ has degree~$4$ over $\F_q(z)$. Its continued fraction in $\cL_q$ is the one in~$\cL$ (the same Euclidean steps), so all its partial quotients have
degree~$1$ by Theorem~\ref{M:th:M3}; and $\zeta_1^5=\zeta_1\rho^*/z^{d-4}$, so $\zeta_1\in H(q)$ with $r=5$.

\emph{The invariant of $\zeta_1$.} Let $r=5^t$ with $t\ge1$ and $e=(r-1)/4$. Then $\zeta_1^r=\zeta_1(\zeta_1^4)^e=M(\zeta_1)$ with
$M=\left(\begin{smallmatrix}\rho^{*e}&0\\ 0&z^{(d-4)e}\end{smallmatrix}\right)$, which is primitive as $\rho^*(0)\ne0$. So $D_r(\zeta_1)=de+(d-4)e=(2d-4)(r-1)/4$.

\emph{Conclusion.} Suppose $\zeta_1(z)=f(\beta(\lambda z+\mu))$ with $\beta\in E^*(r,l,a,q)$. By Lemma~\ref{M:lem:LYinv}, $\beta$ has degree~$4$, like~$\zeta_1$. If $r=1$,
the relation~\eqref{M:eq:LY} makes $\beta$ quadratic, a contradiction; so $r=5^t$ with $t\ge1$, and Lemmas~\ref{M:lem:LYinv} and~\ref{M:lem:LYdeg} give
$(2d-4)(r-1)/4=D_r(\zeta_1)=D_r(\beta)=r-1$, that is $d=4$, whereas $d\in\{5,7\}$. For $\varepsilon\zeta_1$ apply the same argument with $f$ replaced by
$\left(\begin{smallmatrix}\varepsilon&0\\ 0&1\end{smallmatrix}\right)f$, or note that $D_r(\varepsilon\zeta_1)=D_r(\zeta_1)$ by Lemma~\ref{M:lem:LYinv}(a).
\end{proof}

For $\bar\rho=B_1$ the counterexample is the root $\zeta_1=z+\cdots$ of $X^4=(z+1)(z^2+z+1)^2/z$. The invariant also separates the classes: $D_5=6$ for $k=1,2$ ($d=5$)
and $D_5=10$ for $k=3,4$ ($d=7$), so the roots for $k=1,2$ are not related to those for $k=3,4$ by the transformations of the conjecture.

\begin{Remark}\label{M:rem:LY}
(1) \emph{Other primes.} For a prime $p$ and $\rho\in\Z[x]$, the reduction modulo~$p$ of $\prod_k\rho(x^{p^k})$ is $\bar\rho^{-1/(p-1)}$, and $\alpha=z\,\bar\rho(1/z)^{1/(p-1)}$
satisfies $\alpha^{p-1}=\rho^*/z^{d-p+1}$ ($d=\deg\bar\rho$). If $\alpha$ has degree at least~$3$, the same computation gives $D_r(\alpha)=(2d-p+1)(r-1)/(p-1)$ for
$r=p^t$, $t\ge1$, which differs from $r-1$ unless $d=p-1$. So any such $\alpha$ with $d>p-1$ and all partial quotients of degree~$1$ is another counterexample. We do
not know whether one exists for a prime $p\ge7$; for $p=3$, $\bar\rho^{-1/2}$ is quadratic.
(2) \emph{Automaticity.} Lasjaunias and Yao~\cite{LY16} showed that the leading coefficients of the partial quotients of several families of hyperquadratic
continued fractions form automatic sequences, and asked whether this holds for every element of~$H(q)$. For the elements of Theorem~\ref{M:th:M3} the whole
sequence of the partial quotients is $5$-automatic.
(3) \emph{Other degrees.} An exhaustive computation over all $B\in\F_5[x]$ with $B(0)=1$, $1\le\deg B\le8$, $B$ not a square, up to $x\mapsto cx$ ($97660$ classes),
finds that $H_1(\bar G),\dots,H_{100}(\bar G)$ for $\bar G=\prod_kB(x^{5^k})$ are all nonzero only for the classes of $B_1,\dots,B_4$; there is no such $B$ of degree $6$ or~$8$. This is
only a numerical observation (\cite{HanM1}, Remark~6.1).
\end{Remark}

\section{What is not proved}\label{M:sec:open}

The search kept $22408$ polynomials; $11238$ are proved here. \redtext{The laws of the other $11170$ are numerical observations, not proofs.} Every law
``$H_n$ prime to $p$'' of the search was tested again for $n\le2997$ (program \texttt{checkL3.sage}, one $H$-fraction over $\F_p$ per class of $\rho$ modulo~$p$): none
fails.

\begin{center}
\footnotesize\renewcommand{\arraystretch}{1.12}
\begin{tabular}{l|r|l}
law of the search & sequences & an example\\ \hline
$3\nmid H_n$ & $7476$ & $1+x-x^3+x^4$\\
real size of $H_n$ & $2868$ & $1-x-2x^3+3x^4$\\
$11\nmid H_n$ & $552$ & $1-2x-2x^2$\\
$7\nmid H_n$ & $154$ & $1+3x-3x^2-3x^3+x^4$\\
$p\nmid H_n$, $p\in\{13,17,19,23,29,31\}$ & $114$ & $1-2x-x^2$ ($p=29$)\\
$\nu_3(H_n)=n+\mathrm{const}$, $\nu_7(H_n)=n+\mathrm{const}$ & $6$ & $1+4x+x^2-2x^3-8x^4$
\end{tabular}
\end{center}

\begin{Conjecture}\label{M:conj:M3}
\redtext{If $\rho\equiv1+x-x^3+x^4$ or $\rho\equiv1-x+x^3+x^4\pmod3$, then $3\nmid H_n(G)$ for every $n\ge1$.}
\end{Conjecture}

These are the only two classes modulo~$3$ found ($7486$ polynomials, of degree $4$, $5$ and~$6$ with $c_5\equiv c_6\equiv0$; for $10$ of them, which are
also in the classes of Theorem~\ref{M:th:M3}, $H_n\ne0$ is proved, but not $3\nmid H_n$); the two are exchanged by $x\mapsto-x$, which
leaves $H_n(G)$ unchanged up to sign. Checked for $n\le2997$. Modulo~$3$ the series $\bar G$, with $\bar G(x)=\bar\rho(x)\bar G(x^5)$, is $5$-Mahler over $\F_3$ and not
algebraic of low degree, so neither the continued fraction of Section~\ref{M:sec:cf} nor the lifting applies. A $J$-fraction produced by a finite transducer (as for
the prime~$p\ne b$ in base two) is the natural lead.

\begin{itemize}
\item \emph{Other primes.} For $p=7$ the two classes are $\rho\equiv1\pm4x+4x^2\pm3x^3+x^4\pmod7$; for $p=11$ there are $50$ classes. No method is known for $p\ne b$ in base~$5$.
\item \emph{Real laws} ($2868$ polynomials): no method.
\item \emph{$\bar\rho$ a square with a gap.} The automaton of base three (determinants modulo $p^2$ at the gaps) would prove laws $\nu_5(H_n)=[\,n\text{ is a gap}\,]$; the search found no such law in this case ($p=5$, $f=G$).
\end{itemize}

\startcase{O}
\part{Base five, shift one, no zero: Method P and the prime 5 at the gaps}

\section{Setting}\label{O:sec:setting}

Let $\rho(x)=1+c_1x+c_2x^2+\cdots+c_rx^r\in\Z[x]$, with $c_i=0$ for $i>r$, and
\begin{equation}\label{O:eq:G}
G(x)=\prod_{k\ge0}\rho\bigl(x^{5^k}\bigr)=\sum_{n\ge0}g_nx^n,\qquad G(x)=\rho(x)\,G(x^5),\quad G(0)=1 .
\end{equation}
For a power series $F=\sum F_ix^i$ let $H_n(F)=\det(F_{i+j})_{0\le i,j\le n-1}$, $H_0(F)=1$. This part is about the series
$$
f=\frac{G-1}{x}=\sum_{m\ge0}g_{m+1}x^m,\qquad H_n:=H_n(f)=\det\bigl(g_{i+j+1}\bigr)_{0\le i,j\le n-1},
$$
in the case where \emph{no} $H_n$ vanishes. Since $H_1=f_0=g_1=c_1$, this needs $c_1\ne0$. We write $\nu_p$ for the $p$-adic valuation, a bar for the
reduction modulo~$5$, and $[\,P\,]$ for $1$ if $P$ holds and $0$ otherwise.

Both methods work at the prime $5=b$. Modulo~$5$, $\bar G^{\,4}=1/\bar\rho$ (Lemma~\ref{O:lem:root}). We use only the polynomials of \emph{kind~(a)}:
$\bar\rho=\sigma^2$ with $\sigma\in\F_5[x]$, $\sigma(0)=1$, $\sigma$ not a square. Then $\bar G^{\,2}=1/\sigma$, the reduction $\bar f$ is a quadratic irrationality, its
continued fraction over $\F_5(z)$ is periodic, and $5\nmid H_n$ exactly when $n$ is the degree of a convergent denominator (Lemma~\ref{O:lem:hank}). Method O1 is the
case without gaps; Method O2 decides the $5$-adic valuation at the gaps modulo~$25$ by a finite automaton. They are the base-$5$ forms of the methods of the case
$b=3$ (Theorems~\ref{I:th:P} and~\ref{I:th:I2}); Part~X proves both for every odd prime base (Theorems~\ref{X:th:X1} and~\ref{X:th:X2}). To keep this part self-contained, all the lemmas are stated and
proved again. The other kinds, $\bar\rho$ a fourth power (kind (b): $\bar G$ is rational) and $\bar\rho$ not a square (kind (c): $\bar G$ has degree~$4$ over $\F_5(x)$),
are not treated (Section~\ref{O:sec:open}).

\medskip
\begin{center}
\footnotesize\renewcommand{\arraystretch}{1.15}\setlength{\tabcolsep}{2pt}
\begin{tabular}{c|l|l|l}
 & hypothesis on $\rho$ & law, $n\ge1$ & method\\ \hline
O1 & kind (a), all partial quotients of $\hat{\bar f}$ of degree $1$ & $5\nmid H_n$ & periodic cont.\ fraction over $\F_5$\\ \hline
O2 & kind (a), $c_1\ne0$, partial quotients of degree $\le3$, & $\nu_5(H_n)=[\,n\text{ gap}\,]$ $(n\ge2)$ & cont.\ fraction over $\F_5[z]$,\\[-2pt]
   & an automaton mod $25$ never meets $0$ ($\rho$ mod $25$) & & determinants mod $25$, Frobenius
\end{tabular}
\end{center}

\medskip\noindent
\emph{Reach.} In the search (Section~\ref{intro:search} of the introduction; $\deg\rho\le10$, $|c_i|\le10$, $1064052$ polynomials) $4222$ sequences have no zero $H_n$ for $n\le2000$ and a law.
Theorem~O1 proves $H_n\ne0$ for every $n\ge1$ for $3460$ of them. Theorem~O2 proves none: it shows instead that the $256$ recorded laws
$\nu_5(H_n)=(0\,1)^*$, numerical for $n\le500$, are false (Section~\ref{O:sec:per2}). The other $762$ sequences are open (Section~\ref{O:sec:open}).

\section{Known results}\label{O:sec:known}

\begin{Lemma}[{\cite[Thm.~2.1]{p94}}]\label{O:lem:p94}
Let $K$ be a field and $F\in K[[x]]$. The integers $m\ge0$ with $H_m(F)\ne0$ are exactly the indices $s_j$ of the H-fraction of~$F$.
\end{Lemma}

Lemma~\ref{O:lem:hank} below is the form of this lemma that we use; we prove it, in the language of continued fractions over $\F_5(z)$.
Over a finite field, the ultimate periodicity of the continued fraction of a quadratic irrationality goes back to Artin~\cite{Artin}. In this part it is never
used as an assumption: for a given $\rho$ the periodicity is \emph{shown} by the computation, which finds a repeated state.

\section{Continued fractions over \texorpdfstring{$\F_5$}{F5}, and the Hankel determinants modulo 25}\label{O:sec:cf}

\begin{Lemma}\label{O:lem:root}
In $\F_5[[x]]$, $\bar\rho\,\bar G^{\,4}=1$. If $\bar\rho=\sigma^2$ with $\sigma\in\F_5[x]$, $\sigma(0)=1$, then $\sigma\,\bar G^{\,2}=1$.
\end{Lemma}

\begin{proof}
In characteristic~$5$, $\bar G(x^5)=\bar G(x)^5$, so \eqref{O:eq:G} gives $\bar G=\bar\rho\,\bar G^5$; as $\bar G(0)=1$, $\bar G$ is invertible, and $\bar\rho\bar G^4=1$. If
$\bar\rho=\sigma^2$, then $(\sigma\bar G^2)^2=1$, so $\sigma\bar G^2=\pm1$, and the constant terms give~$+1$.
\end{proof}

\subsection{Notation}
Let $K=\F_5$ and $\cL=K((z^{-1}))$. For $0\ne w\in\cL$ let $\deg w$ be the largest $k$ with $[z^k]w\ne0$, and $|w|=5^{\deg w}$, $|0|=0$; this absolute
value is multiplicative and ultrametric. The \emph{polynomial part} $\lfloor w\rfloor\in K[z]$ is the sum of the terms $z^k$, $k\ge0$, of~$w$, and $\Res w$ is
the coefficient of~$z^{-1}$. For a power series $F=\sum_mF_mx^m$ (over $\Z$ or $K$) and a polynomial $Q=\sum_mQ_mz^m$ put
\begin{equation}\label{O:eq:pair}
L_F(Q)=\sum_{m\ge0}Q_mF_m,\qquad\text{so that}\qquad L_{F}(Q)=\Res\bigl(Q\,\hat F\bigr)\ \text{ over }K,\qquad \hat F=\sum_{m\ge0}F_mz^{-m-1} .
\end{equation}
Then $\det\bigl(L_F(z^{i+l})\bigr)_{0\le i,l\le n-1}=H_n(F)$. For the series of this part,
\begin{equation}\label{O:eq:shift}
L_f(Q)=\sum_mQ_m\,g_{m+1}=L_G(zQ)\qquad(Q\in\Z[z]),
\end{equation}
and, over $K$, $\hat{\bar f}=z\,\hat{\bar G}-1$.

\subsection{Continued fractions}
Let $u\in\cL$ with $|u|<1$ and $u\notin K(z)$. Put $\zeta_1=1/u$, $a_j=\lfloor\zeta_j\rfloor$, $\zeta_{j+1}=1/(\zeta_j-a_j)$; then $\deg a_j\ge1$ and $u=[0;a_1,a_2,\dots]$.
With $p_{-1}=1$, $p_0=0$, $q_{-1}=0$, $q_0=1$, $p_j=a_jp_{j-1}+p_{j-2}$, $q_j=a_jq_{j-1}+q_{j-2}$, and $s_j=\deg q_j=d_1+\cdots+d_j$, $d_j=\deg a_j$, one has
$p_jq_{j-1}-p_{j-1}q_j=\pm1$ and
\begin{equation}\label{O:eq:err}
e_j:=q_ju-p_j,\qquad |e_j|=5^{-s_{j+1}}\qquad(j\ge0).
\end{equation}
The \emph{gaps} are the integers $n$ with $s_j<n<s_{j+1}$ for some $j$; they exist after $s_j$ exactly when $d_{j+1}\ge2$.

\begin{Lemma}[best approximation]\label{O:lem:best}
Let $j\ge0$, $Q\in K[z]$ nonzero with $\deg Q<s_{j+1}$, and $P\in K[z]$. Then $|Qu-P|\ge5^{-s_{j+1}}$.
\end{Lemma}

\begin{proof}
Write $Q=\alpha q_j+\beta q_{j+1}$, $P=\alpha p_j+\beta p_{j+1}$ with $\alpha,\beta\in K[z]$ (the determinant is $\pm1$). If $\beta=0$, then $|Qu-P|=|\alpha e_j|\ge|e_j|$. If
$\beta\ne0$, then $|\alpha q_j|=|\beta q_{j+1}|$ (as $\deg Q<s_{j+1}$), so $\alpha\ne0$, $|\alpha e_j|=|\beta|5^{s_{j+1}-s_j}5^{-s_{j+1}}>|\beta e_{j+1}|$, and
$|Qu-P|=|\alpha e_j|\ge5^{-s_{j+1}}$.
\end{proof}

\begin{Lemma}\label{O:lem:hank}
Let $F\in K[[x]]$ with $u=\hat F\notin K(z)$. Then $H_n(F)\ne0$ if and only if $n$ is one of the~$s_j$.
\end{Lemma}

\begin{proof}
$H_n(F)=0$ if and only if some nonzero $Q$ with $\deg Q<n$ has $L_F(z^iQ)=0$ for $0\le i<n$, that is $|Qu-\lfloor Qu\rfloor|\le5^{-n-1}$. Let $s_j<n\le s_{j+1}$.
If $n=s_{j+1}$ there is no such $Q$ by Lemma~\ref{O:lem:best}; if $n<s_{j+1}$, $Q=q_j$ works by~\eqref{O:eq:err}.
\end{proof}

\begin{Lemma}[corank one]\label{O:lem:corank}
Let $A$ be a symmetric $n\times n$ matrix over $\Z_{(5)}$ whose reduction modulo~$5$ has rank~$n-\kappa$. Then $5^\kappa\mid\det A$. If $\kappa=1$ and
$w\in\Z_{(5)}^n$ reduces to a nonzero vector of the kernel of $\bar A$, then $\nu_5(\det A)=1$ if and only if $w^{\mathsf T}Aw\not\equiv0\pmod{25}$.
\end{Lemma}

\begin{proof}
There is $U\in GL_n(\Z_{(5)})$ such that the last $\kappa$ columns of $U$ reduce to a basis of $\ker\bar A$; then the last $\kappa$ columns of
$A'=U^{\mathsf T}AU$ are $\equiv0\pmod5$, and so are its last $\kappa$ rows, as $A'$ is symmetric; so $5^\kappa\mid\det A'=\det A\cdot(\det U)^2$. If $\kappa=1$, take $w$ as the
last column of $U$ (possible, as $\bar w\ne0$). Write $A'=\begin{pmatrix}B&c\\c^{\mathsf T}&\lambda\end{pmatrix}$ with $\lambda=w^{\mathsf T}Aw$; $\bar B$ is invertible and
$c\equiv0\pmod5$, so $\det A'=\det B\,(\lambda-c^{\mathsf T}B^{-1}c)\equiv\det B\cdot\lambda\pmod{25}$, with $\det B$ a unit and $5\mid\lambda$.
\end{proof}

\begin{Lemma}[a gap modulo $25$]\label{O:lem:gap}
Let $F\in\Z[[x]]$, $u=\hat{\bar F}\notin K(z)$, and $j\ge0$ with $d=d_{j+1}\ge2$. Let $Q\in\Z[z]$ with $\bar Q=q_j$ and $\deg Q\le s_j+d-2$, and put
$\Lambda_j=L_F(Q^2)=\sum_{i,l}Q_iQ_lF_{i+l}$. Then $5\mid\Lambda_j$, the class of $\Lambda_j$ modulo $25$ does not depend on the choice of~$Q$, and, with $s=s_j$:
\begin{enumerate}
\item[(i)] $\nu_5(H_{s+r}(F))\ge\min(r,d-r)$ for $1\le r\le d-1$; in particular $\nu_5(H_{s+r}(F))\ge2$ for $2\le r\le d-2$;
\item[(ii)] for $r=1$ and for $r=d-1$: $\nu_5(H_{s+r}(F))=1$ if and only if $\Lambda_j\not\equiv0\pmod{25}$.
\end{enumerate}
\end{Lemma}

\begin{proof}
\emph{The class of $\Lambda_j$.} Modulo~$5$, $\Lambda_j\equiv\Res(q_j^2u)=\Res(q_jp_j)+\Res(q_je_j)=\Res(q_je_j)=0$, since $\deg(q_je_j)=-d\le-2$. If $Q'=Q+5T$ with
$\deg T\le s+d-2$, then $L_F(Q'^2)-L_F(Q^2)=10L_F(QT)+25L_F(T^2)$, and $L_F(QT)\equiv\Res(\bar Tq_ju)=\Res(\bar Te_j)=0\pmod5$, as $\deg(\bar Te_j)\le-2$.

\emph{A basis.} Let $n=s+r$. For $k<j$ let $Q_k\in\Z[z]$ be a lift of $q_k$ of the same degree, and take the polynomials $z^aQ_k$ $(k<j$,
$0\le a<d_{k+1})$ and $z^aQ$ $(0\le a<r)$; we may take $\deg Q=s$. Their degrees are $0,1,\dots,n-1$, once each (as $s_{k+1}=s_k+d_{k+1}$), and their leading coefficients
are units. So the matrix $A=\bigl(L_F(gh)\bigr)_{g,h}$ is $T(L_F(z^{i+l}))T^{\mathsf T}$ with $T$ triangular with unit diagonal, and $\det A=\epsilon H_n(F)$ with $\epsilon$ a unit.

\emph{The reduction of $A$ modulo~$5$.} By~\eqref{O:eq:pair}, $\bar A$ has the entries $\Res(\bar g\bar h u)$. For $k<k'\le j$ and $a<d_{k+1}$, $b<d_{k'+1}$ (or
$b<r$ if $k'=j$): $\Res(z^{a+b}q_kq_{k'}u)=\Res(z^{a+b}q_ke_{k'})$, and $\deg(z^{a+b}q_ke_{k'})\le(d_{k+1}-1)+(d_{k'+1}-1)+s_k-s_{k'+1}\le-2$, so this is~$0$. For
$k=k'$ the entry is $\Res(z^{a+b}\omega_k)$ with $\omega_k=q_ke_k$, $\deg\omega_k=-d_{k+1}$: it is $0$ for $a+b\le d_{k+1}-2$ and a unit for $a+b=d_{k+1}-1$.
So $\bar A$ is block diagonal; the block of $k<j$ is invertible (triangular with respect to the anti-diagonal), and the block of $Q$ is the $r\times r$ Hankel
matrix $(h_{a+b})$ with $h_m=0$ for $m\le d-2$ and $h_{d-1}\ne0$. Its row $a$ is zero for $a<d-r$, and the rows $a\ge d-r$ are independent; so its corank is
$\min(r,d-r)$, and Lemma~\ref{O:lem:corank} gives~(i).

\emph{Corank one.} For $r=1$ and $r=d-1$ the corank is $1$, and the kernel of $\bar A$ is spanned by the basis vector of $Q$ itself ($a=0$): for $r=1$ the block is
$(h_0)=(0)$, and for $r=d-1$ the row $a=0$ of the block is zero. Lemma~\ref{O:lem:corank} with $w$ this vector gives $w^{\mathsf T}Aw=L_F(Q^2)=\Lambda_j$, hence~(ii).
\end{proof}

\section{The continued fraction of \texorpdfstring{$\bar f$}{f} for kind (a)}\label{O:sec:kinda}

Let $\bar\rho=\sigma^2$, $\sigma(0)=1$, $\sigma$ not a square in $\F_5[x]$. By Lemma~\ref{O:lem:root}, $(z\hat{\bar G})^2=\bar G(1/z)^2=1/\sigma(1/z)$. So
$u:=\hat{\bar f}=z\hat{\bar G}-1$ is a quadratic irrationality over $K(z)$: it is not rational, for otherwise $\bar G$ would be a rational function whose square is
$1/\sigma$, and $\sigma$ would be a square (unique factorization, $\sigma(0)=1$). Let $u=[0;a_1,a_2,\dots]$, with $p_j,q_j,s_j,d_j$ as in Section~\ref{O:sec:cf}. The
complete quotients are $(P+\sqrt D)/Q$ with $P,Q\in K[z]$ of bounded degree, so the continued fraction is ultimately periodic \cite{Artin}; for a given $\rho$ the program
\texttt{autoP5.sage} (\texttt{cf\_polys}) finds a repeated state $(P,Q)$, which proves the periodicity and gives the pre-period and the period.
As $\bar G=\bar\rho^{-1/4}$ and $(1+y)^{-1/4}=1-\frac14y+\frac5{32}y^2+\cdots\equiv1+y\pmod{(5,y^3)}$, we have $\bar G\equiv1+c_1x+c_2x^2\pmod{(5,x^3)}$, so $\bar f\equiv c_1+c_2x\pmod{(5,x^2)}$. Hence:
\begin{itemize}
\item if $c_1\not\equiv0\pmod5$, then $\bar f_0\ne0$, $d_1=1$, and $0$ and $1$ are not gaps;
\item if $c_1\equiv0\pmod5$ and $c_2\not\equiv0\pmod 5$, then $\bar f\equiv c_2x\pmod{x^2}$, $u=c_2z^{-2}+\cdots$, $d_1=2$, and the first gap is $\{1\}$;
\item if $c_1\equiv c_2\equiv0\pmod5$, then $d_1\ge3$, and the first gap contains $1$ and $2$.
\end{itemize}
In the second case we say that the gap $j=0$ is \emph{excused}: it contains only $n=1$, where $H_1=c_1$ is known (and $\ne0$ by assumption). In the other cases no gap is excused.
For $j\ge0$ with $d_{j+1}\ge2$ let $\Lambda_j=L_f(Q_j^2)=L_G(zQ_j^2)$, where $Q_j$ is a lift of $q_j$ of degree $s_j$; by Lemma~\ref{O:lem:gap}, $\Lambda_j\bmod25$ is well
defined and divisible by~$5$. Note $\Lambda_0=L_f(1)=f_0=c_1$.

\section{Method O1 (P): no gap}\label{O:sec:P}

\begin{MTheorem}\label{O:th:P}
Let $\rho$ be of kind (a), and suppose that every partial quotient of the continued fraction of $u=\hat{\bar f}$ has degree~$1$. Then
$$
5\nmid H_n\qquad(n\ge1);
$$
in particular $H_n\ne0$ for every $n\ge1$. The hypothesis depends only on $\rho$ modulo~$5$, implies $c_1\not\equiv0\pmod5$, and is decided by a finite computation.
\end{MTheorem}

\begin{proof}
$H_n\bmod5=H_n(\bar f)$, and $s_j=j$ for every $j$; by Lemma~\ref{O:lem:hank}, $H_n(\bar f)\ne0$ for every~$n$. The first partial quotient has degree $-\deg u=1$ if and only if
$\bar f_0=c_1\not\equiv0$. The continued fraction depends only on $\bar\rho$, and its periodicity is certified by a repeated state (Section~\ref{O:sec:kinda}).
\end{proof}

\begin{Example}\label{O:ex:P}
The classes of the search proved by Theorem~\ref{O:th:P} are: $\sigma=1+ax$ ($a=1,2,3,4$; for instance $\rho=1+2x+x^2$, $\sigma=1+x$, and $\rho=1+x-x^2$,
$\sigma=1+3x$), four classes with $\deg\sigma=2$ (for instance $\rho=1+2x+2x^2+x^3-x^4$), and eight with $\deg\sigma=4$. For $\sigma=1+ax$ the continued fraction of $u$ is
$[0;a_1,a,a,a,\dots]$ with a constant partial quotient $a$ of degree~$1$ (period $1$): for $\rho=1+2x+x^2$, $a=3z+4$. The determinants $H_1,\dots,H_{10}$ for
$\rho=1+2x+x^2$ are $2,-1,-2,-4,72,-396,-162,81,72,-36$, all prime to~$5$.
\end{Example}

\section{Method O2: the prime 5 at the gaps}\label{O:sec:O2}

Let $\rho$ be of kind (a), with the continued fraction periodic from the index $j_0$ on, with period $\ell$: $a_{i+\ell}=a_i$ for $i>j_0$. Let
$M=\prod_{i=j_0+1}^{j_0+\ell}\begin{pmatrix}a_i&1\\1&0\end{pmatrix}$, $\tau=\operatorname{tr}M$, $\delta=\det M=(-1)^\ell$, and define $\alpha_k,\beta_k\in K[z]$ by
$M^k=\alpha_kM+\beta_kI$ (Cayley--Hamilton: $\alpha_0=0$, $\beta_0=1$, $\alpha_{k+1}=\tau\alpha_k+\beta_k$, $\beta_{k+1}=-\delta\alpha_k$). Let $A_k,B_k\in\Z[z]$ be
defined by $A_0=0$, $B_0=1$ and, for $k\ge0$ and $e\in\{0,1,2,3,4\}$,
\begin{equation}\label{O:eq:rec}
A_{5k+e}=A_k(z^5)\,\hat\alpha_{5+e}+B_k(z^5)\,\hat\alpha_e,\qquad B_{5k+e}=A_k(z^5)\,\hat\beta_{5+e}+B_k(z^5)\,\hat\beta_e,
\end{equation}
where $\hat\alpha_m,\hat\beta_m$ are the lifts of $\alpha_m,\beta_m$ with coefficients in $\{-2,\dots,2\}$. For each $c$ with $j_0\le c<j_0+\ell$ and $d_{c+1}\ge2$ (a
\emph{gap class}) let $\hat Q_c,\hat Q_{c+\ell}$ be the lifts of $q_c,q_{c+\ell}$ with coefficients in $\{-2,\dots,2\}$.
Let $W=\{t\in\Z:\ t_-\le t\le t_+\}$ with $t_-=-\lfloor r/4\rfloor-2$ and $t_+$ at least a quarter of the degree of every product of two of the $\hat\alpha_m,\hat\beta_m$
$(m\le9)$, and larger than $1+\deg\hat Q_{c+\ell}^2$ for every gap class~$c$. Put
$$
V_k=\Bigl(L_G(z^tA_k^2),\ L_G(z^tA_kB_k),\ L_G(z^tB_k^2)\Bigr)_{t\in W}\in(\Z/25\Z)^{3|W|},
$$
where $L_G(z^tF)=\sum_mF_m\,g_{m+t}$ with $g_m=0$ for $m<0$, and for each gap class $c$ let $\varphi_c$ be the linear form
$$
\varphi_c(V_k)=L_G\bigl(zA_k^2\,\hat Q_{c+\ell}^2\bigr)+2L_G\bigl(zA_kB_k\,\hat Q_{c+\ell}\hat Q_c\bigr)+L_G\bigl(zB_k^2\,\hat Q_c^2\bigr)\bmod25,
$$
a linear combination of the coordinates of $V_k$ (expand $z\hat Q_{c+\ell}^2$, $z\hat Q_{c+\ell}\hat Q_c$, $z\hat Q_c^2$ in powers of~$z$; the exponents are in~$W$).

\begin{MTheorem}\label{O:th:O2}
Let $\rho\in\Z[x]$ with $\rho(0)=1$, $c_1\ne0$, of kind (a); let $f=(G-1)/x$, and $u$, $a_j$, $s_j$, $\Lambda_j$ as above.
\begin{enumerate}
\item[(i)] For $n\ge0$: $5\nmid H_n$ if and only if $n$ is one of the $s_j$.
\item[(ii)] Let $j\ge0$ with $d=d_{j+1}\ge2$. Then $\nu_5(H_{s_j+r})\ge2$ for $2\le r\le d-2$, and for $r\in\{1,d-1\}$:
$\nu_5(H_{s_j+r})=1$ if and only if $\Lambda_j\not\equiv0\pmod{25}$.
\item[(iii)] The law
\begin{equation}\label{O:eq:O2law}
\nu_5\bigl(H_n\bigr)=[\,n\text{ is a gap}\,]\qquad(n\ge2)
\end{equation}
holds if and only if $d_j\le3$ for every $j\ge1$ and $\Lambda_j\not\equiv0\pmod{25}$ for every $j\ge0$ with $d_{j+1}\ge2$ which is not excused. Then $H_n\ne0$ for every $n\ge1$.
\item[(iv)] (The automaton.) There are matrices $M_0,\dots,M_4$ over $\Z/25\Z$ with $V_{5k+e}=M_eV_k$ for all $k\ge0$, $0\le e\le4$; and $\Lambda_{c+\ell k}\equiv\varphi_c(V_k)\pmod{25}$
for every gap class $c$ and every $k\ge0$. Hence the set $\{V_k:k\ge0\}$ is the orbit of $V_0$ under the monoid generated by $M_0,\dots,M_4$; it is finite, and
the condition of~(iii) holds if and only if $d_j\le3$ for all~$j$, $\Lambda_j\not\equiv0\pmod{25}$ for the gaps with $j<j_0$ which are not excused, and $\varphi_c(V_k)\ne0$ for every
gap class~$c$ and every $k\ge0$, except $(c,k)=(0,0)$ when $j_0=0$ and the gap $j=0$ is excused.
\end{enumerate}
Everything depends only on $\rho$ modulo~$25$ (with $c_1\ne0$) and on $r=\deg\rho$, through the size of the window~$W$.
\end{MTheorem}

So, for a given $\rho$, the law~\eqref{O:eq:O2law} is decided by a finite computation: the continued fraction (a repeated state proves the period), then the orbit of
$V_0$, computed through the reduction of Lemma~\ref{O:lem:reduce}. This is the program \texttt{autoP5.sage} (function \texttt{analyse\_P} with \texttt{shift=-1},
and \texttt{zero\_at=1} when the gap $j=0$ is excused), which is part of the proof for each~$\rho$.

\begin{proof}
(i) is Lemma~\ref{O:lem:hank} for $F=\bar f$, since $H_n(f)\bmod 5=H_n(\bar f)$. (ii) is Lemma~\ref{O:lem:gap} for $F=f$, with $L_f(Q^2)=L_G(zQ^2)$ by~\eqref{O:eq:shift}.

(iii) By (i), $\nu_5(H_n)=0$ at the $s_j$. A gap $n\ge2$ lies after some $s_j$, and $j$ is not excused (the excused gap is $\{1\}$). If some $d_{j+1}\ge4$, the integer
$s_j+2\ge2$ is a gap with $\nu_5\ge2$ by~(ii); if all $d_{j}\le3$, every gap is $s_j+1$ or $s_j+d_{j+1}-1$, and (ii) applies. So the law holds if and only if the condition
holds. Then every $\nu_5(H_n)$, $n\ge2$, is finite, and $H_1=c_1\ne0$.

(iv) \emph{The convergents.} For $c\ge j_0$ the matrices $\begin{pmatrix}a_i&1\\1&0\end{pmatrix}$, $c<i\le c+\ell$, multiply to a matrix $M_c$ conjugate to~$M$ (a
cyclic rotation of the same factors), so $M_c^k=\alpha_kM_c+\beta_kI$ with the same $\alpha_k,\beta_k$. As
$(q_{j},q_{j-1})=(q_{j-1},q_{j-2})\begin{pmatrix}a_j&1\\1&0\end{pmatrix}$, we get $(q_{c+\ell k},q_{c+\ell k-1})=(q_c,q_{c-1})M_c^k$, hence
$q_{c+\ell k}=\alpha_k\,q_{c+\ell}+\beta_k\,q_c$ $(k\ge0)$.

\emph{Frobenius.} In characteristic~$5$, $(\alpha M+\beta I)^5=\alpha^5M^5+\beta^5I$, as $M$ and $I$ commute, and $\alpha^5=\alpha(z^5)$ for $\alpha\in K[z]$. So
$M^{5k+e}=\alpha_k(z^5)M^{5+e}+\beta_k(z^5)M^e$, that is, as $M$ is not a scalar matrix (its trace has degree $s_{j_0+\ell}-s_{j_0}\ge1$),
$\alpha_{5k+e}=\alpha_k(z^5)\alpha_{5+e}+\beta_k(z^5)\alpha_e$ and $\beta_{5k+e}=\alpha_k(z^5)\beta_{5+e}+\beta_k(z^5)\beta_e$. By induction on $k$,
$A_k$ and $B_k$ reduce to $\alpha_k$ and~$\beta_k$.

\emph{Degrees.} Let $\lambda=\deg\tau=s_{j_0+\ell}-s_{j_0}\ge1$. Then $\deg\alpha_k=(k-1)\lambda$ for $k\ge1$ and $\deg\beta_k=(k-2)\lambda$ for $k\ge2$, $\beta_1=0$. In
\eqref{O:eq:rec} the first term has the larger degree, so $\deg A_{5k+e}=\deg\alpha_{5k+e}$ and the leading coefficient of $A_k$ is a unit; the same holds for~$B_k$.
Hence $\hat Q:=A_k\hat Q_{c+\ell}+B_k\hat Q_c$ is a lift of $q_{c+\ell k}$ of degree $s_{c+\ell k}$, and by Lemma~\ref{O:lem:gap} and~\eqref{O:eq:shift},
$\Lambda_{c+\ell k}\equiv L_G(z\hat Q^2)=\varphi_c(V_k)\pmod{25}$.

\emph{The transfer.} For $S\in\Z[z]$ and $a\in\Z$, the relation $g_m=\sum_{i\equiv m\ (5)}c_ig_{(m-i)/5}$, which is~\eqref{O:eq:G} (valid for every $m\in\Z$ with $g_m=0$ for $m<0$), gives
\begin{equation}\label{O:eq:transfer}
L_G\bigl(z^aS(z^5)\bigr)=\sum_kS_k\,g_{5k+a}=\sum_{\substack{0\le i\le r\\ i\equiv a\ (5)}}c_i\,L_G\bigl(z^{(a-i)/5}S\bigr).
\end{equation}
Now $A_{5k+e}^2=A_k^2(z^5)\hat\alpha_{5+e}^2+2(A_kB_k)(z^5)\hat\alpha_{5+e}\hat\alpha_e+B_k^2(z^5)\hat\alpha_e^2$, and similarly for
$A_{5k+e}B_{5k+e}$ and $B_{5k+e}^2$. Expanding $z^t\hat\alpha_{5+e}^2$ etc.\ in powers $z^a$ and applying~\eqref{O:eq:transfer}, each coordinate of $V_{5k+e}$ is a fixed
linear combination (coefficients $c_i$ and coefficients of the $\hat\alpha,\hat\beta$, modulo~$25$) of the numbers $L_G(z^{t'}S)$, $S\in\{A_k^2,A_kB_k,B_k^2\}$, with
$t'=(t+a'-i)/5$, $0\le a'\le 4t_+$, $0\le i\le r$. So $(t_--r)/5\le t'\le t_+$, and $(t_--r)/5\ge t_-$ as $t_-\le-r/4$: $t'\in W$, and
$V_{5k+e}=M_eV_k$ with $M_e$ independent of~$k$. Finally $V_k\in(\Z/25\Z)^{3|W|}$, a finite set. The exception $(c,k)=(0,0)$ is the excused gap $\{1\}$; for $k\ge1$ the
gap after $s_{c+\ell k}$ has $d=d_{c+1}$ and is tested.
\end{proof}

\begin{Lemma}[the reduction used by the program]\label{O:lem:reduce}
Let $N=3|W|$, let $O\subset(\Z/25\Z)^N$ (row vectors) be a submodule which contains every $\varphi_c$ and satisfies $OM_e\subset O$ $(0\le e\le4)$, and let
$h_1,\dots,h_D$ generate~$O$. Write $h_iM_e=\sum_lT_e[i,l]h_l$ and $\varphi_c=\sum_iF_c[i]h_i$, and put $y_k=(h_i\cdot V_k)_{1\le i\le D}\in(\Z/25\Z)^D$. Then
$y_{5k+e}=T_ey_k$ and $\varphi_c(V_k)=F_c\cdot y_k$. Hence the condition of Theorem~\ref{O:th:O2}(iv) on the $\varphi_c(V_k)$ holds if and only if $F_c\cdot y\ne0$ for every
$y$ in the orbit of $y_0$ under $T_0,\dots,T_4$ (for $k\ge1$: the words $T_{e_0}\cdots T_{e_m}y_0$ with $e_m\ne0$).
\end{Lemma}

\begin{proof}
$h_i\cdot V_{5k+e}=h_iM_eV_k=\sum_lT_e[i,l]\,h_l\cdot V_k$, and $\varphi_c\cdot V_k=\sum_iF_c[i]\,h_i\cdot V_k$. The base-$5$ digits of $k=\sum_{i\le m}e_i5^i$ ($e_m\ne0$) give
$V_k=M_{e_0}\cdots M_{e_m}V_0$.
\end{proof}

The program takes for $O$ the smallest such module (generated by the $\varphi_cM_{e_1}\cdots M_{e_m}$), stored in Howell form (an echelon basis over $\Z/25\Z$ whose
pivots are $1$ or $5$, in which membership is tested by reduction); the coefficients $T_e$, $F_c$ are found by that reduction, and the identities of Lemma~\ref{O:lem:reduce}
are then exact.

\section{Theorem O2 in practice: the laws of period 2 are false}\label{O:sec:per2}

The search records $256$ sequences with $\nu_5(H_n)=(0\,1)^*$, i.e.\ $\nu_5(H_n)=[\,n\text{ odd}\,]$ for $12\le n\le500$. They are of kind~(a), with $c_1\equiv0\pmod5$,
$c_1\ne0$ and $c_2\not\equiv0\pmod 5$, and every partial quotient of~$u$ has degree~$2$ (for instance $\rho=1-5x+2x^2+5x^3+x^4$, $\bar\rho=(1+x^2)^2$). So the gaps
are the odd~$n$, and the law is exactly~\eqref{O:eq:O2law}.

\begin{Proposition}\label{O:prop:per2}
For each of these $256$ polynomials there is a gap $n\in\{521,781\}$ ($521$ for $128$ of them, $781$ for the other $128$) with $\nu_5(H_n)\ge2$. In particular the law
$\nu_5(H_n)=(0\,1)^*$ is false.
\end{Proposition}

\begin{proof}
At the gap $n=s_j+1$ the integer $\Lambda_j$, computed from the balanced lift of $q_j$ (a finite computation modulo~$25$, done for each $\rho$ by the program \texttt{certO.sage}, which is part of the proof), is $\equiv0\pmod{25}$; Lemma~\ref{O:lem:gap}(ii) gives $\nu_5(H_n)\ne1$, and $\nu_5(H_n)\ge1$ at a gap.
\end{proof}

For instance $\nu_5(H_{521})=3$ for $\rho=1+5x-2x^2+5x^3+x^4$ and $\nu_5(H_{781})=2$ for $\rho=1-10x-9x^2+5x^3-6x^4$ (exact computation; all the other $n\le785$
follow $(0\,1)^*$). The automaton of Theorem~\ref{O:th:O2} finds the same failure, and more: in every class of kind (a) with a gap that we tried ($\deg\sigma\le3$, about
$20$ lifts modulo $25$ each, $112$ classes), some $\Lambda_j\equiv0\pmod{25}$. \redtext{We do not know whether the law~\eqref{O:eq:O2law} ever holds for $b=5$ when there is a
gap;} for $b=3$ it holds in many classes.

\section{What is not proved}\label{O:sec:open}

The $762$ open sequences of the search, by law. \redtext{For none of them is $H_n\ne0$ for all $n$ proved.}

\emph{(a) The $256$ sequences of Section~\ref{O:sec:per2}.} The law is false, but $H_n\ne0$ is still expected: at the gaps where $\Lambda_j\equiv0\pmod{25}$ one needs
$\nu_5(H_n)$ exactly, that is the gap lemma and the automaton modulo~$125$.

\emph{(b) Laws at other primes.} $356$ sequences with $\nu_2(H_n)-n\in\{c,c+1\}$ (a bounded law at $p=2$), all with $\rho\equiv1+x+x^2+x^3+x^4\pmod 2$, so that every
$g_n$ is odd; the lifting lemma at~$2$ reduces the question to the Hankel determinants of a $5$-automatic series over $\F_2$, which our methods do not reach.
$48$ sequences with a bounded law at $p=3$. $100$ sequences with $p\nmid H_n$ at $p=11,13,19,23,29,31$, checked numerically for $12\le n\le1500$. Four covers of the classes of~$n$ by several primes.
These $\rho$ are mostly ($490$ of the $504$ lines) of kind (c) ($\bar\rho$ not a square modulo~$5$), where $\bar G$ has degree~$4$ over $\F_5(x)$ and nothing like Lemma~\ref{O:lem:hank} is available.

\startcase{P}
\part{Base five, shift one, one zero: the zero \texorpdfstring{$H_1=0$}{H1=0} and the prime 5 at the gaps}

\section{Setting}\label{P:sec:setting}

Let $\rho(x)=1+c_1x+c_2x^2+\cdots+c_rx^r\in\Z[x]$, with $c_i=0$ for $i>r$, and
\begin{equation}\label{P:eq:G}
G(x)=\prod_{k\ge0}\rho\bigl(x^{5^k}\bigr)=\sum_{n\ge0}g_nx^n,\qquad G(x)=\rho(x)\,G(x^5),\quad G(0)=1 .
\end{equation}
For a power series $F=\sum F_ix^i$ let $H_n(F)=\det(F_{i+j})_{0\le i,j\le n-1}$, $H_0(F)=1$. This part is about the series
$$
f=\frac{G-1}{x}=\sum_{m\ge0}g_{m+1}x^m,\qquad H_n:=H_n(f)=\det\bigl(g_{i+j+1}\bigr)_{0\le i,j\le n-1},
$$
in the case where \emph{exactly one} $H_m$ vanishes. Since $H_1=f_0=g_1=c_1$, the case $c_1=0$ gives the zero $H_1=0$. We write $\nu_p$ for the $p$-adic
valuation, a bar for the reduction modulo~$5$, and $[\,P\,]$ for $1$ if $P$ holds and $0$ otherwise.

The method works at the prime $5=b$. Modulo~$5$, $\bar G^{\,4}=1/\bar\rho$ (Lemma~\ref{P:lem:root}). We use only the polynomials of \emph{kind~(a)}:
$\bar\rho=\sigma^2$ with $\sigma\in\F_5[x]$, $\sigma(0)=1$, $\sigma$ not a square. Then $\bar G^{\,2}=1/\sigma$, the reduction $\bar f$ is a quadratic irrationality, its
continued fraction over $\F_5(z)$ is periodic, and $5\nmid H_n$ exactly when $n$ is the degree of a convergent denominator (Lemma~\ref{P:lem:hank}). When $c_1=0$ and
$c_2\not\equiv0\pmod5$ the first gap is $\{1\}$, where $H_1=0$; Theorem~P1 decides the $5$-adic valuation at the other gaps modulo~$25$ by a finite automaton. It is the
base-$5$ form of Theorem~\ref{J:th:J1}, for $b=3$; the lemmas are stated and proved again, so that this part is self-contained.

\medskip\noindent
\emph{Reach.} The search (Section~\ref{intro:search} of the introduction; $\deg\rho\le10$, $|c_i|\le10$, $1064052$ polynomials) finds \emph{no} sequence with exactly one zero and a law. Theorem~P1 is
proved, but in every class we tried its condition fails (Section~\ref{P:sec:open}).

\section{Known results}\label{P:sec:known}

\begin{Lemma}[{\cite[Thm.~2.1]{p94}}]\label{P:lem:p94}
Let $K$ be a field and $F\in K[[x]]$. The integers $m\ge0$ with $H_m(F)\ne0$ are exactly the indices $s_j$ of the H-fraction of~$F$.
\end{Lemma}

Lemma~\ref{P:lem:hank} below is the form of this lemma that we use; we prove it, in the language of continued fractions over $\F_5(z)$.
Over a finite field, the ultimate periodicity of the continued fraction of a quadratic irrationality goes back to Artin~\cite{Artin}. In this part it is never
used as an assumption: for a given $\rho$ the periodicity is \emph{shown} by the computation, which finds a repeated state.

\section{Continued fractions over \texorpdfstring{$\F_5$}{F5}, and the Hankel determinants modulo 25}\label{P:sec:cf}

\begin{Lemma}\label{P:lem:root}
In $\F_5[[x]]$, $\bar\rho\,\bar G^{\,4}=1$. If $\bar\rho=\sigma^2$ with $\sigma\in\F_5[x]$, $\sigma(0)=1$, then $\sigma\,\bar G^{\,2}=1$.
\end{Lemma}

\begin{proof}
In characteristic~$5$, $\bar G(x^5)=\bar G(x)^5$, so \eqref{P:eq:G} gives $\bar G=\bar\rho\,\bar G^5$; as $\bar G(0)=1$, $\bar G$ is invertible, and $\bar\rho\bar G^4=1$. If
$\bar\rho=\sigma^2$, then $(\sigma\bar G^2)^2=1$, so $\sigma\bar G^2=\pm1$, and the constant terms give~$+1$.
\end{proof}

\subsection{Notation}
Let $K=\F_5$ and $\cL=K((z^{-1}))$. For $0\ne w\in\cL$ let $\deg w$ be the largest $k$ with $[z^k]w\ne0$, and $|w|=5^{\deg w}$, $|0|=0$; this absolute
value is multiplicative and ultrametric. The \emph{polynomial part} $\lfloor w\rfloor\in K[z]$ is the sum of the terms $z^k$, $k\ge0$, of~$w$, and $\Res w$ is
the coefficient of~$z^{-1}$. For a power series $F=\sum_mF_mx^m$ (over $\Z$ or $K$) and a polynomial $Q=\sum_mQ_mz^m$ put
\begin{equation}\label{P:eq:pair}
L_F(Q)=\sum_{m\ge0}Q_mF_m,\qquad\text{so that}\qquad L_{F}(Q)=\Res\bigl(Q\,\hat F\bigr)\ \text{ over }K,\qquad \hat F=\sum_{m\ge0}F_mz^{-m-1} .
\end{equation}
Then $\det\bigl(L_F(z^{i+l})\bigr)_{0\le i,l\le n-1}=H_n(F)$. For the series of this part,
\begin{equation}\label{P:eq:shift}
L_f(Q)=\sum_mQ_m\,g_{m+1}=L_G(zQ)\qquad(Q\in\Z[z]),
\end{equation}
and, over $K$, $\hat{\bar f}=z\,\hat{\bar G}-1$.

\subsection{Continued fractions}
Let $u\in\cL$ with $|u|<1$ and $u\notin K(z)$. Put $\zeta_1=1/u$, $a_j=\lfloor\zeta_j\rfloor$, $\zeta_{j+1}=1/(\zeta_j-a_j)$; then $\deg a_j\ge1$ and $u=[0;a_1,a_2,\dots]$.
With $p_{-1}=1$, $p_0=0$, $q_{-1}=0$, $q_0=1$, $p_j=a_jp_{j-1}+p_{j-2}$, $q_j=a_jq_{j-1}+q_{j-2}$, and $s_j=\deg q_j=d_1+\cdots+d_j$, $d_j=\deg a_j$, one has
$p_jq_{j-1}-p_{j-1}q_j=\pm1$ and
\begin{equation}\label{P:eq:err}
e_j:=q_ju-p_j,\qquad |e_j|=5^{-s_{j+1}}\qquad(j\ge0).
\end{equation}
The \emph{gaps} are the integers $n$ with $s_j<n<s_{j+1}$ for some $j$; they exist after $s_j$ exactly when $d_{j+1}\ge2$.

\begin{Lemma}[best approximation]\label{P:lem:best}
Let $j\ge0$, $Q\in K[z]$ nonzero with $\deg Q<s_{j+1}$, and $P\in K[z]$. Then $|Qu-P|\ge5^{-s_{j+1}}$.
\end{Lemma}

\begin{proof}
Write $Q=\alpha q_j+\beta q_{j+1}$, $P=\alpha p_j+\beta p_{j+1}$ with $\alpha,\beta\in K[z]$ (the determinant is $\pm1$). If $\beta=0$, then $|Qu-P|=|\alpha e_j|\ge|e_j|$. If
$\beta\ne0$, then $|\alpha q_j|=|\beta q_{j+1}|$ (as $\deg Q<s_{j+1}$), so $\alpha\ne0$, $|\alpha e_j|=|\beta|5^{s_{j+1}-s_j}5^{-s_{j+1}}>|\beta e_{j+1}|$, and
$|Qu-P|=|\alpha e_j|\ge5^{-s_{j+1}}$.
\end{proof}

\begin{Lemma}\label{P:lem:hank}
Let $F\in K[[x]]$ with $u=\hat F\notin K(z)$. Then $H_n(F)\ne0$ if and only if $n$ is one of the~$s_j$.
\end{Lemma}

\begin{proof}
$H_n(F)=0$ if and only if some nonzero $Q$ with $\deg Q<n$ has $L_F(z^iQ)=0$ for $0\le i<n$, that is $|Qu-\lfloor Qu\rfloor|\le5^{-n-1}$. Let $s_j<n\le s_{j+1}$.
If $n=s_{j+1}$ there is no such $Q$ by Lemma~\ref{P:lem:best}; if $n<s_{j+1}$, $Q=q_j$ works by~\eqref{P:eq:err}.
\end{proof}

\begin{Lemma}[corank one]\label{P:lem:corank}
Let $A$ be a symmetric $n\times n$ matrix over $\Z_{(5)}$ whose reduction modulo~$5$ has rank~$n-\kappa$. Then $5^\kappa\mid\det A$. If $\kappa=1$ and
$w\in\Z_{(5)}^n$ reduces to a nonzero vector of the kernel of $\bar A$, then $\nu_5(\det A)=1$ if and only if $w^{\mathsf T}Aw\not\equiv0\pmod{25}$.
\end{Lemma}

\begin{proof}
There is $U\in GL_n(\Z_{(5)})$ such that the last $\kappa$ columns of $U$ reduce to a basis of $\ker\bar A$; then the last $\kappa$ columns of
$A'=U^{\mathsf T}AU$ are $\equiv0\pmod5$, and so are its last $\kappa$ rows, as $A'$ is symmetric; so $5^\kappa\mid\det A'=\det A\cdot(\det U)^2$. If $\kappa=1$, take $w$ as the
last column of $U$ (possible, as $\bar w\ne0$). Write $A'=\begin{pmatrix}B&c\\c^{\mathsf T}&\lambda\end{pmatrix}$ with $\lambda=w^{\mathsf T}Aw$; $\bar B$ is invertible and
$c\equiv0\pmod5$, so $\det A'=\det B\,(\lambda-c^{\mathsf T}B^{-1}c)\equiv\det B\cdot\lambda\pmod{25}$, with $\det B$ a unit and $5\mid\lambda$.
\end{proof}

\begin{Lemma}[a gap modulo $25$]\label{P:lem:gap}
Let $F\in\Z[[x]]$, $u=\hat{\bar F}\notin K(z)$, and $j\ge0$ with $d=d_{j+1}\ge2$. Let $Q\in\Z[z]$ with $\bar Q=q_j$ and $\deg Q\le s_j+d-2$, and put
$\Lambda_j=L_F(Q^2)=\sum_{i,l}Q_iQ_lF_{i+l}$. Then $5\mid\Lambda_j$, the class of $\Lambda_j$ modulo $25$ does not depend on the choice of~$Q$, and, with $s=s_j$:
\begin{enumerate}
\item[(i)] $\nu_5(H_{s+r}(F))\ge\min(r,d-r)$ for $1\le r\le d-1$; in particular $\nu_5(H_{s+r}(F))\ge2$ for $2\le r\le d-2$;
\item[(ii)] for $r=1$ and for $r=d-1$: $\nu_5(H_{s+r}(F))=1$ if and only if $\Lambda_j\not\equiv0\pmod{25}$.
\end{enumerate}
\end{Lemma}

\begin{proof}
\emph{The class of $\Lambda_j$.} Modulo~$5$, $\Lambda_j\equiv\Res(q_j^2u)=\Res(q_jp_j)+\Res(q_je_j)=\Res(q_je_j)=0$, since $\deg(q_je_j)=-d\le-2$. If $Q'=Q+5T$ with
$\deg T\le s+d-2$, then $L_F(Q'^2)-L_F(Q^2)=10L_F(QT)+25L_F(T^2)$, and $L_F(QT)\equiv\Res(\bar Tq_ju)=\Res(\bar Te_j)=0\pmod5$, as $\deg(\bar Te_j)\le-2$.

\emph{A basis.} Let $n=s+r$. For $k<j$ let $Q_k\in\Z[z]$ be a lift of $q_k$ of the same degree, and take the polynomials $z^aQ_k$ $(k<j$,
$0\le a<d_{k+1})$ and $z^aQ$ $(0\le a<r)$; we may take $\deg Q=s$. Their degrees are $0,1,\dots,n-1$, once each (as $s_{k+1}=s_k+d_{k+1}$), and their leading coefficients
are units. So the matrix $A=\bigl(L_F(gh)\bigr)_{g,h}$ is $T(L_F(z^{i+l}))T^{\mathsf T}$ with $T$ triangular with unit diagonal, and $\det A=\epsilon H_n(F)$ with $\epsilon$ a unit.

\emph{The reduction of $A$ modulo~$5$.} By~\eqref{P:eq:pair}, $\bar A$ has the entries $\Res(\bar g\bar h u)$. For $k<k'\le j$ and $a<d_{k+1}$, $b<d_{k'+1}$ (or
$b<r$ if $k'=j$): $\Res(z^{a+b}q_kq_{k'}u)=\Res(z^{a+b}q_ke_{k'})$, and $\deg(z^{a+b}q_ke_{k'})\le(d_{k+1}-1)+(d_{k'+1}-1)+s_k-s_{k'+1}\le-2$, so this is~$0$. For
$k=k'$ the entry is $\Res(z^{a+b}\omega_k)$ with $\omega_k=q_ke_k$, $\deg\omega_k=-d_{k+1}$: it is $0$ for $a+b\le d_{k+1}-2$ and a unit for $a+b=d_{k+1}-1$.
So $\bar A$ is block diagonal; the block of $k<j$ is invertible (triangular with respect to the anti-diagonal), and the block of $Q$ is the $r\times r$ Hankel
matrix $(h_{a+b})$ with $h_m=0$ for $m\le d-2$ and $h_{d-1}\ne0$. Its row $a$ is zero for $a<d-r$, and the rows $a\ge d-r$ are independent; so its corank is
$\min(r,d-r)$, and Lemma~\ref{P:lem:corank} gives~(i).

\emph{Corank one.} For $r=1$ and $r=d-1$ the corank is $1$, and the kernel of $\bar A$ is spanned by the basis vector of $Q$ itself ($a=0$): for $r=1$ the block is
$(h_0)=(0)$, and for $r=d-1$ the row $a=0$ of the block is zero. Lemma~\ref{P:lem:corank} with $w$ this vector gives $w^{\mathsf T}Aw=L_F(Q^2)=\Lambda_j$, hence~(ii).
\end{proof}

\section{The continued fraction of \texorpdfstring{$\bar f$}{f} for kind (a)}\label{P:sec:kinda}

Let $\bar\rho=\sigma^2$, $\sigma(0)=1$, $\sigma$ not a square in $\F_5[x]$. By Lemma~\ref{P:lem:root}, $(z\hat{\bar G})^2=\bar G(1/z)^2=1/\sigma(1/z)$. So
$u:=\hat{\bar f}=z\hat{\bar G}-1$ is a quadratic irrationality over $K(z)$: it is not rational, for otherwise $\bar G$ would be a rational function whose square is
$1/\sigma$, and $\sigma$ would be a square (unique factorization, $\sigma(0)=1$). Let $u=[0;a_1,a_2,\dots]$, with $p_j,q_j,s_j,d_j$ as in Section~\ref{P:sec:cf}. The
complete quotients are $(P+\sqrt D)/Q$ with $P,Q\in K[z]$ of bounded degree, so the continued fraction is ultimately periodic \cite{Artin}; for a given $\rho$ the program
\texttt{autoP5.sage} (\texttt{cf\_polys}) finds a repeated state $(P,Q)$, which proves the periodicity and gives the pre-period and the period.
As $\bar G=\bar\rho^{-1/4}$ and $(1+y)^{-1/4}=1-\frac14y+\frac5{32}y^2+\cdots\equiv1+y\pmod{(5,y^3)}$, we have $\bar G\equiv1+c_1x+c_2x^2\pmod{(5,x^3)}$, so $\bar f\equiv c_1+c_2x\pmod{(5,x^2)}$. Hence:
\begin{itemize}
\item if $c_1\not\equiv0\pmod5$, then $\bar f_0\ne0$, $d_1=1$, and $0$ and $1$ are not gaps;
\item if $c_1\equiv0\pmod5$ and $c_2\not\equiv0\pmod 5$, then $\bar f\equiv c_2x\pmod{x^2}$, $u=c_2z^{-2}+\cdots$, $d_1=2$, and the first gap is $\{1\}$;
\item if $c_1\equiv c_2\equiv0\pmod5$, then $d_1\ge3$, and the first gap contains $1$ and $2$.
\end{itemize}
In the second case we say that the gap $j=0$ is \emph{excused}: it contains only $n=1$, where $H_1=c_1$ is known; in this part $c_1=0$, and $H_1=0$ is the zero.
For $j\ge0$ with $d_{j+1}\ge2$ let $\Lambda_j=L_f(Q_j^2)=L_G(zQ_j^2)$, where $Q_j$ is a lift of $q_j$ of degree $s_j$; by Lemma~\ref{P:lem:gap}, $\Lambda_j\bmod25$ is well
defined and divisible by~$5$. Note $\Lambda_0=L_f(1)=f_0=c_1$.

\section{Theorem P1: the zero \texorpdfstring{$H_1=0$}{H1=0} and the prime 5 at the gaps}\label{P:sec:P1}

Let $\rho$ be of kind (a), with the continued fraction periodic from the index $j_0$ on, with period $\ell$: $a_{i+\ell}=a_i$ for $i>j_0$. Let
$M=\prod_{i=j_0+1}^{j_0+\ell}\begin{pmatrix}a_i&1\\1&0\end{pmatrix}$, $\tau=\operatorname{tr}M$, $\delta=\det M=(-1)^\ell$, and define $\alpha_k,\beta_k\in K[z]$ by
$M^k=\alpha_kM+\beta_kI$ (Cayley--Hamilton: $\alpha_0=0$, $\beta_0=1$, $\alpha_{k+1}=\tau\alpha_k+\beta_k$, $\beta_{k+1}=-\delta\alpha_k$). Let $A_k,B_k\in\Z[z]$ be
defined by $A_0=0$, $B_0=1$ and, for $k\ge0$ and $e\in\{0,1,2,3,4\}$,
\begin{equation}\label{P:eq:rec}
A_{5k+e}=A_k(z^5)\,\hat\alpha_{5+e}+B_k(z^5)\,\hat\alpha_e,\qquad B_{5k+e}=A_k(z^5)\,\hat\beta_{5+e}+B_k(z^5)\,\hat\beta_e,
\end{equation}
where $\hat\alpha_m,\hat\beta_m$ are the lifts of $\alpha_m,\beta_m$ with coefficients in $\{-2,\dots,2\}$. For each $c$ with $j_0\le c<j_0+\ell$ and $d_{c+1}\ge2$ (a
\emph{gap class}) let $\hat Q_c,\hat Q_{c+\ell}$ be the lifts of $q_c,q_{c+\ell}$ with coefficients in $\{-2,\dots,2\}$.
Let $W=\{t\in\Z:\ t_-\le t\le t_+\}$ with $t_-=-\lfloor r/4\rfloor-2$ and $t_+$ at least a quarter of the degree of every product of two of the $\hat\alpha_m,\hat\beta_m$
$(m\le9)$, and larger than $1+\deg\hat Q_{c+\ell}^2$ for every gap class~$c$. Put
$$
V_k=\Bigl(L_G(z^tA_k^2),\ L_G(z^tA_kB_k),\ L_G(z^tB_k^2)\Bigr)_{t\in W}\in(\Z/25\Z)^{3|W|},
$$
where $L_G(z^tF)=\sum_mF_m\,g_{m+t}$ with $g_m=0$ for $m<0$, and for each gap class $c$ let $\varphi_c$ be the linear form
$$
\varphi_c(V_k)=L_G\bigl(zA_k^2\,\hat Q_{c+\ell}^2\bigr)+2L_G\bigl(zA_kB_k\,\hat Q_{c+\ell}\hat Q_c\bigr)+L_G\bigl(zB_k^2\,\hat Q_c^2\bigr)\bmod25,
$$
a linear combination of the coordinates of $V_k$ (expand $z\hat Q_{c+\ell}^2$, $z\hat Q_{c+\ell}\hat Q_c$, $z\hat Q_c^2$ in powers of~$z$; the exponents are in~$W$).

\begin{MTheorem}\label{P:th:P1}
Let $\rho\in\Z[x]$ with $\rho(0)=1$, $c_1=0$, $c_2\not\equiv0\pmod5$, of kind (a); let $f=(G-1)/x$, and $u$, $a_j$, $s_j$, $\Lambda_j$ as above (so $d_1=2$, and the gap
$j=0$, which is $\{1\}$, is excused).
\begin{enumerate}
\item[(i)] $H_1=0$, and for $n\ge0$: $5\nmid H_n$ if and only if $n$ is one of the $s_j$.
\item[(ii)] Let $j\ge1$ with $d=d_{j+1}\ge2$. Then $\nu_5(H_{s_j+r})\ge2$ for $2\le r\le d-2$, and for $r\in\{1,d-1\}$:
$\nu_5(H_{s_j+r})=1$ if and only if $\Lambda_j\not\equiv0\pmod{25}$.
\item[(iii)] The law
\begin{equation}\label{P:eq:P1law}
\nu_5\bigl(H_n\bigr)=[\,n\text{ is a gap}\,]\qquad(n\ge2)
\end{equation}
holds if and only if $d_j\le3$ for every $j\ge1$ and $\Lambda_j\not\equiv0\pmod{25}$ for every $j\ge1$ with $d_{j+1}\ge2$. Then $H_1=0$ is the only zero.
\item[(iv)] (The automaton.) There are matrices $M_0,\dots,M_4$ over $\Z/25\Z$ with $V_{5k+e}=M_eV_k$ for all $k\ge0$, $0\le e\le4$; and $\Lambda_{c+\ell k}\equiv\varphi_c(V_k)\pmod{25}$
for every gap class $c$ and every $k\ge0$. Hence the set $\{V_k:k\ge0\}$ is the orbit of $V_0$ under the monoid generated by $M_0,\dots,M_4$; it is finite, and
the condition of~(iii) holds if and only if $d_j\le3$ for all~$j$, $\Lambda_j\not\equiv0\pmod{25}$ for the gaps with $1\le j<j_0$, and $\varphi_c(V_k)\ne0$ for every
gap class~$c$ and every $k\ge0$, except $(c,k)=(0,0)$ when $j_0=0$.
\end{enumerate}
Everything depends only on $\rho$ modulo~$25$ (with $c_1=0$) and on $r=\deg\rho$, through the size of the window~$W$.
\end{MTheorem}

So, for a given $\rho$, the law~\eqref{P:eq:P1law} is decided by a finite computation: the continued fraction (a repeated state proves the period), then the orbit of
$V_0$, computed through the reduction of Lemma~\ref{P:lem:reduce}. This is the program \texttt{autoP5.sage} (function \texttt{analyse\_P} with \texttt{shift=-1}, \texttt{zero\_at=1}), which is part of the proof for each~$\rho$.

\begin{proof}
(i) $H_1=f_0=c_1=0$; the rest is Lemma~\ref{P:lem:hank} for $F=\bar f$, since $H_n(f)\bmod 5=H_n(\bar f)$. (ii) is Lemma~\ref{P:lem:gap} for $F=f$, with
$L_f(Q^2)=L_G(zQ^2)$ by~\eqref{P:eq:shift}.

(iii) By (i), $\nu_5(H_n)=0$ at the $s_j$. Every gap $n\ge2$ lies after some $s_j$ with $j\ge1$, since the gap after $s_0=0$ is $\{1\}$. If some $d_{j+1}\ge4$ ($j\ge1$), the
integer $s_j+2$ is a gap with $\nu_5\ge2$ by~(ii); if all $d_{j}\le3$, every gap $n\ge2$ is $s_j+1$ or $s_j+d_{j+1}-1$ with $j\ge1$, and (ii) applies. A finite valuation
means $H_n\ne0$.

(iv) \emph{The convergents.} For $c\ge j_0$ the matrices $\begin{pmatrix}a_i&1\\1&0\end{pmatrix}$, $c<i\le c+\ell$, multiply to a matrix $M_c$ conjugate to~$M$ (a
cyclic rotation of the same factors), so $M_c^k=\alpha_kM_c+\beta_kI$ with the same $\alpha_k,\beta_k$. As
$(q_{j},q_{j-1})=(q_{j-1},q_{j-2})\begin{pmatrix}a_j&1\\1&0\end{pmatrix}$, we get $(q_{c+\ell k},q_{c+\ell k-1})=(q_c,q_{c-1})M_c^k$, hence
$q_{c+\ell k}=\alpha_k\,q_{c+\ell}+\beta_k\,q_c$ $(k\ge0)$.

\emph{Frobenius.} In characteristic~$5$, $(\alpha M+\beta I)^5=\alpha^5M^5+\beta^5I$, as $M$ and $I$ commute, and $\alpha^5=\alpha(z^5)$ for $\alpha\in K[z]$. So
$M^{5k+e}=\alpha_k(z^5)M^{5+e}+\beta_k(z^5)M^e$, that is, as $M$ is not a scalar matrix (its trace has degree $s_{j_0+\ell}-s_{j_0}\ge1$),
$\alpha_{5k+e}=\alpha_k(z^5)\alpha_{5+e}+\beta_k(z^5)\alpha_e$ and $\beta_{5k+e}=\alpha_k(z^5)\beta_{5+e}+\beta_k(z^5)\beta_e$. By induction on $k$,
$A_k$ and $B_k$ reduce to $\alpha_k$ and~$\beta_k$.

\emph{Degrees.} Let $\lambda=\deg\tau=s_{j_0+\ell}-s_{j_0}\ge1$. Then $\deg\alpha_k=(k-1)\lambda$ for $k\ge1$ and $\deg\beta_k=(k-2)\lambda$ for $k\ge2$, $\beta_1=0$. In
\eqref{P:eq:rec} the first term has the larger degree, so $\deg A_{5k+e}=\deg\alpha_{5k+e}$ and the leading coefficient of $A_k$ is a unit; the same holds for~$B_k$.
Hence $\hat Q:=A_k\hat Q_{c+\ell}+B_k\hat Q_c$ is a lift of $q_{c+\ell k}$ of degree $s_{c+\ell k}$, and by Lemma~\ref{P:lem:gap} and~\eqref{P:eq:shift},
$\Lambda_{c+\ell k}\equiv L_G(z\hat Q^2)=\varphi_c(V_k)\pmod{25}$.

\emph{The transfer.} For $S\in\Z[z]$ and $a\in\Z$, the relation $g_m=\sum_{i\equiv m\ (5)}c_ig_{(m-i)/5}$, which is~\eqref{P:eq:G} (valid for every $m\in\Z$ with $g_m=0$ for $m<0$), gives
\begin{equation}\label{P:eq:transfer}
L_G\bigl(z^aS(z^5)\bigr)=\sum_kS_k\,g_{5k+a}=\sum_{\substack{0\le i\le r\\ i\equiv a\ (5)}}c_i\,L_G\bigl(z^{(a-i)/5}S\bigr).
\end{equation}
Now $A_{5k+e}^2=A_k^2(z^5)\hat\alpha_{5+e}^2+2(A_kB_k)(z^5)\hat\alpha_{5+e}\hat\alpha_e+B_k^2(z^5)\hat\alpha_e^2$, and similarly for
$A_{5k+e}B_{5k+e}$ and $B_{5k+e}^2$. Expanding $z^t\hat\alpha_{5+e}^2$ etc.\ in powers $z^a$ and applying~\eqref{P:eq:transfer}, each coordinate of $V_{5k+e}$ is a fixed
linear combination (coefficients $c_i$ and coefficients of the $\hat\alpha,\hat\beta$, modulo~$25$) of the numbers $L_G(z^{t'}S)$, $S\in\{A_k^2,A_kB_k,B_k^2\}$, with
$t'=(t+a'-i)/5$, $0\le a'\le 4t_+$, $0\le i\le r$. So $(t_--r)/5\le t'\le t_+$, and $(t_--r)/5\ge t_-$ as $t_-\le-r/4$: $t'\in W$, and
$V_{5k+e}=M_eV_k$ with $M_e$ independent of~$k$. Finally $V_k\in(\Z/25\Z)^{3|W|}$, a finite set. The exception $(c,k)=(0,0)$ is the gap $\{1\}$ of the zero; for $k\ge1$ the
gap after $s_{c+\ell k}$ has $d=d_{c+1}$ and is tested.
\end{proof}

\begin{Lemma}[the reduction used by the program]\label{P:lem:reduce}
Let $N=3|W|$, let $O\subset(\Z/25\Z)^N$ (row vectors) be a submodule which contains every $\varphi_c$ and satisfies $OM_e\subset O$ $(0\le e\le4)$, and let
$h_1,\dots,h_D$ generate~$O$. Write $h_iM_e=\sum_lT_e[i,l]h_l$ and $\varphi_c=\sum_iF_c[i]h_i$, and put $y_k=(h_i\cdot V_k)_{1\le i\le D}\in(\Z/25\Z)^D$. Then
$y_{5k+e}=T_ey_k$ and $\varphi_c(V_k)=F_c\cdot y_k$. Hence the condition of Theorem~\ref{P:th:P1}(iv) on the $\varphi_c(V_k)$ holds if and only if $F_c\cdot y\ne0$ for every
$y$ in the orbit of $y_0$ under $T_0,\dots,T_4$ (for $k\ge1$: the words $T_{e_0}\cdots T_{e_m}y_0$ with $e_m\ne0$).
\end{Lemma}

\begin{proof}
$h_i\cdot V_{5k+e}=h_iM_eV_k=\sum_lT_e[i,l]\,h_l\cdot V_k$, and $\varphi_c\cdot V_k=\sum_iF_c[i]\,h_i\cdot V_k$. The base-$5$ digits of $k=\sum_{i\le m}e_i5^i$ ($e_m\ne0$) give
$V_k=M_{e_0}\cdots M_{e_m}V_0$.
\end{proof}

The program takes for $O$ the smallest such module (generated by the $\varphi_cM_{e_1}\cdots M_{e_m}$), stored in Howell form (an echelon basis over $\Z/25\Z$ whose
pivots are $1$ or $5$, in which membership is tested by reduction); the coefficients $T_e$, $F_c$ are found by that reduction, and the identities of Lemma~\ref{P:lem:reduce}
are then exact.

\section{What the search found, and what is not proved}\label{P:sec:open}

The search finds $151824$ polynomials with exactly one zero for $n\le130$, but none of them has a law; so this part proves nothing about a
sequence of the search.

Theorem~\ref{P:th:P1} needs $c_1=0$ and $\bar\rho=\sigma^2$, so $\sigma=1+s_2x^2+s_3x^3+\cdots$ with $s_2\ne0$. For the $20$ classes with $\deg\sigma\le3$ and $30$ random
lifts $\rho=\sigma^2+5\tau$ of each ($600$ polynomials), the automaton finds some $\Lambda_j\equiv0\pmod{25}$, and the law~\eqref{P:eq:P1law} fails; for six of them the exact
valuations ($n\le80$) show $\nu_5(H_n)=2$ or $3$ at some gaps. \redtext{We do not know whether the condition of Theorem~P1 ever holds.} For $b=3$ the corresponding
Theorem~J1 proves $374$ sequences.

\startcase{X}
\part{An odd prime base: the determinants modulo \texorpdfstring{$p^2$}{p\^{}2} at the gaps}

\section{Setting and results}\label{X:sec:setting}

The methods at the prime $p=b$ of Parts G--K ($p=3$) and of Parts M, O, P ($p=5$) are the same, with~$3$ replaced by~$5$. In this part we prove them
once, for every odd prime~$p$ and for the three series at the same time. Let $p$ be an odd prime, $b=p$, $K=\F_p$, $\rho=1+c_1x+\cdots+c_rx^r\in\Z[x]$, and
$$
G(x)=\prod_{k\ge0}\rho\bigl(x^{p^k}\bigr)=\sum_{m\ge0}g_mx^m,\qquad G(x)=\rho(x)\,G(x^p),
$$
with $g_m=0$ for $m<0$. As in~\cite{HanM4}, we write the three series as
$$
f_0=G,\qquad f_1=\frac{G-1}x,\qquad f_{-1}=xG,\qquad\text{that is}\qquad f_\sigma=\sum_{m\ge0}g_{m+\sigma}x^m\quad(\sigma\in\{0,1,-1\}).
$$
A bar is the reduction modulo~$p$. In characteristic~$p$, $\bar G(x^p)=\bar G(x)^p$, so $\bar G=\bar\rho\,\bar G^{\,p}$ and $\bar\rho\,\bar G^{\,p-1}=1$. We suppose
\begin{enumerate}
\item[(Q)] $\bar\rho=T^{(p-1)/2}$ for some $T\in K[x]$ with $T(0)=1$ which is not a square in $K[x]$.
\end{enumerate}
By Lemma~\ref{X:lem:quad} below, (Q) holds if and only if $\bar G$ is a quadratic irrationality over $K(x)$; then $\bar G^{\,2}=1/T$. For $p=3$, (Q) says that $\bar\rho$ is not a
square; for $p=5$, that $\bar\rho$ is the square of a polynomial which is not a square (kind~(a) of Parts O and~P).

Let $\cL=K((z^{-1}))$, with $\deg w$ the largest $k$ with $[z^k]w\ne0$, $|w|=p^{\deg w}$, $|0|=0$, the polynomial part $\lfloor w\rfloor\in K[z]$, and $\Res w$ the
coefficient of $z^{-1}$. Let
$$
u_\sigma=\sum_{m\ge0}\bar g_{m+\sigma}\,z^{-m-1}\in\cL,
$$
let $u_\sigma=[0;a_1,a_2,\dots]$ be its continued fraction over $K[z]$, $q_j$ the denominator of the $j$-th convergent, $s_j=\deg q_j$ and $d_j=\deg a_j$, so that $s_0=0$ and
$s_j=d_1+\cdots+d_j$. A \emph{gap} is an integer $n$ with $s_j<n<s_{j+1}$ for some $j\ge0$. On Laurent polynomials let
$$
L\Bigl(\sum_tP_tz^t\Bigr)=\sum_tP_t\,g_t .
$$

\begin{MTheorem}\label{X:th:X1}
Let $p$ be an odd prime, let $\rho\in\Z[x]$ with $\rho(0)=1$ satisfy~\textup{(Q)}, and let $\sigma\in\{0,1,-1\}$.
\begin{enumerate}
\item[(i)] For $n\ge0$, $p\nmid H_n(f_\sigma)$ if and only if $n$ is one of the $s_j$. The continued fraction of $u_\sigma$ is ultimately periodic.
\item[(ii)] Let $j\ge0$ with $d=d_{j+1}\ge2$, and let $Q\in\Z[z]$ with $\bar Q=q_j$ and $\deg Q\le s_j+d-2$. The integer
$$
\Lambda_j=L\bigl(z^\sigma Q^2\bigr)=\sum_{i,l\ge0}Q_iQ_l\,g_{i+l+\sigma}
$$
is divisible by~$p$, and its class modulo~$p^2$ does not depend on the choice of~$Q$. Moreover $\nu_p\bigl(H_{s_j+r}(f_\sigma)\bigr)\ge\min(r,d-r)$ for $1\le r\le d-1$, and
for $r\in\{1,d-1\}$
$$
\nu_p\bigl(H_{s_j+r}(f_\sigma)\bigr)=1\iff\Lambda_j\not\equiv0\pmod{p^2} .
$$
\item[(iii)] The law
\begin{equation}\label{X:eq:law}
\nu_p\bigl(H_n(f_\sigma)\bigr)=[\,n\text{ is a gap}\,]\qquad\text{for every }n\ge s_1
\end{equation}
holds if and only if $d_j\le3$ for every $j\ge2$ and $\Lambda_j\not\equiv0\pmod{p^2}$ for every $j\ge1$ with $d_{j+1}\ge2$. When it holds, $H_n(f_\sigma)\ne0$ for every
$n\ge s_1$.
\end{enumerate}
\end{MTheorem}

Here $s_1=d_1$, and $d_1=1$ if $\sigma=0$, $d_1=2$ if $\sigma=-1$ (and $H_1(xG)=0$), $d_1=1$ if $\sigma=1$ and $p\nmid c_1$ (Lemma~\ref{X:lem:quad}). For the gap after $s_0=0$, if
there is one, we may take $Q=1$ in~(ii), so that $\Lambda_0=g_\sigma=H_1(f_\sigma)$. If every $d_j$ $(j\ge2)$ is~$1$, there is no gap after~$s_1$ and (i) alone shows that
$H_n(f_\sigma)$ is prime to~$p$ for every $n\ge s_1$.

\begin{MTheorem}\label{X:th:X2}
Under the hypotheses of Theorem~\ref{X:th:X1}, suppose that $a_{i+\ell}=a_i$ for every $i>j_0$, where $j_0\ge1$ and $\ell\ge1$, and call an integer $c$ with
$j_0\le c<j_0+\ell$ and $d_{c+1}\ge2$ a \emph{gap class}. There are an integer $N$, matrices $M_0,\dots,M_{p-1}\in(\Z/p^2\Z)^{N\times N}$, a vector $V_0\in(\Z/p^2\Z)^N$ and
linear forms $\varphi_c$ on $(\Z/p^2\Z)^N$, all explicit (Section~\ref{X:sec:auto}), such that, for every gap class~$c$,
$$
\Lambda_{c+\ell k}\equiv\varphi_c\bigl(M_{e_0}M_{e_1}\cdots M_{e_m}V_0\bigr)\pmod{p^2}\qquad\text{for }k=e_0+e_1p+\cdots+e_mp^m,\ 0\le e_i\le p-1 .
$$
So the sequence $(\Lambda_{c+\ell k}\bmod p^2)_{k\ge0}$ is $p$-automatic. The law~\eqref{X:eq:law} holds if and only if $d_j\le3$ for $2\le j\le j_0+\ell$,
$\Lambda_j\not\equiv0\pmod{p^2}$ for the $j$ with $1\le j<j_0+\ell$ and $d_{j+1}\ge2$, and $\varphi_c(V)\ne0$ for every gap class~$c$ and every $V$ in the orbit of
$\{M_1V_0,\dots,M_{p-1}V_0\}$ under the monoid generated by $M_0,\dots,M_{p-1}$. This orbit is finite, so the law is decided by a finite computation; it depends
only on $\rho$ modulo~$p^2$.
\end{MTheorem}

\begin{Corollary}\label{X:cor:E}
Under the hypotheses of Theorem~\ref{X:th:X2}, suppose that $d_j\le3$ for every $j\ge2$ and that $\varphi_c(V)\ne0$ for every gap class~$c$ and every $V$ in the orbit. Let $E$ be the
finite set of the integers $n\ge s_1$ which lie in a gap after some $s_j$ with $1\le j<j_0+\ell$ and $\Lambda_j\equiv0\pmod{p^2}$. Then
$\nu_p(H_n(f_\sigma))=[\,n\text{ is a gap}\,]$ for every $n\ge s_1$ with $n\notin E$. If moreover $H_n(f_\sigma)\ne0$ for the $n\in E$, then $H_n(f_\sigma)\ne0$ for every $n\ge s_1$.
\end{Corollary}

\begin{proof}
A gap after $s_j$ with $j\ge j_0+\ell$ is a gap after $s_{c+\ell k}$ with $c$ a gap class and $k\ge1$, so $\Lambda_j\equiv\varphi_c(V_k)\not\equiv0\pmod{p^2}$ by Theorem~\ref{X:th:X2},
and Theorem~\ref{X:th:X1}(ii) gives $\nu_p=1$ at its points, as $d_{j+1}\le3$. The same holds for a gap after $s_j$, $1\le j<j_0+\ell$, with $\Lambda_j\not\equiv0$. At the $s_j$, $\nu_p=0$
by Theorem~\ref{X:th:X1}(i).
\end{proof}

\emph{The special cases.} For $p=3$: Theorems~\ref{G:th:P} and~\ref{G:th:G4} ($\sigma=0$; also Theorem~\ref{H:th:G4} of Part~H), \ref{I:th:P}, \ref{I:th:I2} and~\ref{J:th:J1}
($\sigma=1$), \ref{K:th:P} and~\ref{K:th:K2} ($\sigma=-1$). For $p=5$, under kind~(a): Theorem~\ref{M:th:M1} ($\sigma=0$), \ref{O:th:P}, \ref{O:th:O2} and~\ref{P:th:P1} ($\sigma=1$).
What these theorems say on $\nu_p(H_n)$ is contained in Theorems~\ref{X:th:X1}, \ref{X:th:X2} and Corollary~\ref{X:cor:E}; they differ only in the treatment of the gaps
before~$s_1$ and of the finite set~$E$ (the ``excused'' gaps of Parts G--P). Theorem~\ref{G:th:P} also gives $H_n\bmod3$, by the $J$-fraction of~$\bar f$. The results proved in these parts for given polynomials or classes (for instance Corollaries~\ref{K:cor:L} and~\ref{K:cor:deg4},
Theorem~\ref{G:th:small}) are finite computations on top of the case $p=3$ or $p=5$. For $p\ge7$ the theorems are new; no search was made for $b\ge7$.

\emph{Where $p$ odd is used.} Only in Lemma~\ref{X:lem:quad}: the proofs of Sections~\ref{X:sec:cf}--\ref{X:sec:auto} use only that $u_\sigma$ is a quadratic irrationality
and that the base is the characteristic. For $p=2$, $\bar G=1/\bar\rho$ is always rational, so~(Q) never holds; the base-$2$ analogues (Theorems~\ref{C:th:C2}, \ref{A:th:A52a}
and~\ref{A:th:A52b}) apply the same ideas to a series obtained after a graft, whose reduction is quadratic.

\section{Continued fractions over \texorpdfstring{$\F_p$}{Fp}}\label{X:sec:cf}

For a power series $F=\sum_mF_mx^m$ (over $\Z$ or over $K$) and a polynomial $Q=\sum_mQ_mz^m$ put
$$
L_F(Q)=\sum_mQ_mF_m;\qquad\text{over }K,\quad L_F(Q)=\Res(Q\hat F),\quad\hat F=\sum_mF_mz^{-m-1},
$$
and $H_n(F)=\det(L_F(z^{i+l}))_{0\le i,l\le n-1}$. For the series $f_\sigma$, $L_{f_\sigma}(Q)=L(z^\sigma Q)$, and $\hat{\bar f}_\sigma=u_\sigma$.

Let $u\in\cL$ with $|u|<1$ and $u\notin K(z)$, and $u=[0;a_1,a_2,\dots]$ (complete quotients $\zeta_1=1/u$, $a_j=\lfloor\zeta_j\rfloor$, $\zeta_{j+1}=1/(\zeta_j-a_j)$). With
$p_{-1}=1$, $p_0=0$, $q_{-1}=0$, $q_0=1$, $p_j=a_jp_{j-1}+p_{j-2}$ and $q_j=a_jq_{j-1}+q_{j-2}$, we have $p_jq_{j-1}-p_{j-1}q_j=\pm1$, $s_j=\deg q_j$, and
\begin{equation}\label{X:eq:err}
\eta_j:=q_ju-p_j,\qquad|\eta_j|=p^{-s_{j+1}}\qquad(j\ge0).
\end{equation}

\begin{Lemma}[best approximation]\label{X:lem:best}
Let $j\ge0$, $Q\in K[z]$ nonzero with $\deg Q<s_{j+1}$, and $P\in K[z]$. Then $|Qu-P|\ge p^{-s_{j+1}}$.
\end{Lemma}

\begin{proof}
Write $Q=\alpha q_j+\beta q_{j+1}$ and $P=\alpha p_j+\beta p_{j+1}$ with $\alpha,\beta\in K[z]$ (the determinant is $\pm1$); then $Qu-P=\alpha\eta_j+\beta\eta_{j+1}$. If $\beta=0$,
$|Qu-P|=|\alpha\eta_j|\ge|\eta_j|$. If $\beta\ne0$, then $|\beta q_{j+1}|>|Q|$, so $|\alpha q_j|=|\beta q_{j+1}|$, hence $|\alpha\eta_j|=|\beta|p^{-s_j}>|\beta\eta_{j+1}|$ and
$|Qu-P|=|\beta|p^{-s_j}\ge p^{-s_{j+1}}$.
\end{proof}

\begin{Lemma}[{\cite[Thm.~2.1]{p94}}]\label{X:lem:hank}
Let $F\in K[[x]]$ with $\hat F\notin K(z)$, and let $s_j$ be the degrees of the convergent denominators of $\hat F$. Then $H_n(F)\ne0$ if and only if $n$ is one of the~$s_j$.
\end{Lemma}

\begin{proof}
For $n\ge1$, $H_n(F)=0$ if and only if some nonzero $Q$ with $\deg Q<n$ satisfies $L_F(z^iQ)=0$ for $0\le i<n$, that is, $|Q\hat F-\lfloor Q\hat F\rfloor|\le p^{-n-1}$. Let
$s_j<n\le s_{j+1}$. If $n=s_{j+1}$ there is no such $Q$, by Lemma~\ref{X:lem:best}; if $n<s_{j+1}$, $Q=q_j$ works, by~\eqref{X:eq:err}.
\end{proof}

\begin{Lemma}\label{X:lem:quad}
Let $p$ be an odd prime and $\rho\in\Z[x]$ with $\rho(0)=1$. Then $\bar G$ is a quadratic irrationality over $K(x)$ if and only if~\textup{(Q)} holds, and then $\bar G^{\,2}=1/T$.
In this case, for $\sigma\in\{0,1,-1\}$, $u_\sigma$ is a quadratic irrationality over $K(z)$ with $|u_\sigma|<1$, its continued fraction is ultimately periodic, and $d_1=1$ if
$\sigma=0$, $d_1=2$ if $\sigma=-1$, $d_1=1$ if $\sigma=1$ and $p\nmid c_1$.
\end{Lemma}

\begin{proof}
Put $h=(p-1)/2$. Suppose~(Q). As $T(0)=1$ and $p$ is odd, $T$ has a square root $\sqrt T\in K[[x]]$ with constant term~$1$; let $y=1/\sqrt T$. Then $y^{p-1}=1/T^h=1/\bar\rho=\bar G^{\,p-1}$,
so $e=\bar G/y$ satisfies $e^{p-1}=1$ and $e(0)=1$. If $e\ne1$, write $e=1+x^mk$ with $m\ge1$ and $k(0)\ne0$; then $e^{p-1}=1+(p-1)x^mk+O(x^{2m})$, a contradiction. So
$\bar G=y$ and $\bar G^{\,2}=1/T$. If $\bar G$ were in $K(x)$, then $T=1/\bar G^{\,2}$ would be the square of a rational function, hence $T=\gamma V^2$ with $V\in K[x]$ and
$\gamma\in K^\times$; $T(0)=1$ makes $\gamma$ a square, and $T$ would be a square. So $\bar G$ is quadratic and not rational.

Conversely, suppose that $\bar G$ has degree~$2$ over $K(x)$. Its conjugates are roots of $X^{p-1}-1/\bar\rho$, whose roots are the $\zeta\bar G$, $\zeta\in K^\times$. So the minimal
polynomial is $(X-\bar G)(X-\zeta\bar G)$, and $R=\bar G^{\,2}=\zeta^{-1}\cdot\zeta\bar G^{\,2}\in K(x)$; $R$ is not a square in $K(x)$, and $R(0)=1$. Write $R=A/B$ with coprime
$A,B\in K[x]$; as $R\in K[[x]]$ and $A,B$ are coprime, $B(0)\ne0$, hence $A(0)\ne0$. From $R^h=\bar G^{\,p-1}=1/\bar\rho$ we get $\bar\rho A^h=B^h$; so $A^h$ divides $B^h$, and $A$ is
a constant. Hence $\bar\rho=T^h$ with $T=1/R=B/A\in K[x]$, $T(0)=1$, and $T$ is not a square. This is~(Q).

Now $u_0=z^{-1}\bar G(z^{-1})$, $u_1=zu_0-1$ and $u_{-1}=z^{-1}u_0$, and $u_0^2=z^{-2}/T(z^{-1})$. So the $u_\sigma$ lie in the quadratic extension $K(z)(u_0)$ and not in
$K(z)$, and their continued fractions are ultimately periodic~\cite{Artin} (see also \cite[Thm.~1.1]{p94}). Finally $|u_\sigma|=p^{-d_1}$, and the first coefficients of $u_\sigma$
are $\bar g_\sigma,\bar g_{\sigma+1},\dots$, with $g_{-1}=0$, $g_0=1$ and $g_1=c_1$.
\end{proof}

For a given~$\rho$ the period is found by a computation in the quadratic field: the complete quotients have the form $(P+\sqrt D)/Q$ with $P,Q\in K[z]$, and a repeated pair
$(P,Q)$ proves the periodicity.

\begin{proof}[Proof of Theorem~\textup{\ref{X:th:X1}(i)}]
$H_n(f_\sigma)\bmod p=H_n(\bar f_\sigma)$, and $\hat{\bar f}_\sigma=u_\sigma\notin K(z)$ by Lemma~\ref{X:lem:quad}. Apply Lemma~\ref{X:lem:hank}.
\end{proof}

\section{The determinants modulo \texorpdfstring{$p^2$}{p\^{}2} at a gap}\label{X:sec:gap}

\begin{Lemma}[corank]\label{X:lem:corank}
Let $A$ be a symmetric $n\times n$ matrix over $\Z_{(p)}$ whose reduction modulo~$p$ has rank $n-\kappa$. Then $p^\kappa\mid\det A$. If $\kappa=1$ and $w\in\Z_{(p)}^n$ reduces
to a nonzero vector of $\ker\bar A$, then $p\mid w\T Aw$, and $\nu_p(\det A)=1$ if and only if $w\T Aw\not\equiv0\pmod{p^2}$.
\end{Lemma}

\begin{proof}
There is $U\in\operatorname{GL}_n(\Z_{(p)})$ whose last $\kappa$ columns reduce to a basis of $\ker\bar A$. The last $\kappa$ columns of $A'=U\T AU$ are $\equiv0\pmod p$, so
$p^\kappa\mid\det A'=\det A\,(\det U)^2$. If $\kappa=1$, take $w$ as the last column of~$U$; then $A'=\left(\begin{smallmatrix}B&c\\ c\T&\theta\end{smallmatrix}\right)$ with
$\theta=w\T Aw$, $c\equiv0$ and $\theta\equiv0\pmod p$. As $\bar A'$ has rank $n-1$, $\bar B$ is invertible, and $\det A'=\det B\,(\theta-c\T B^{-1}c)$ with
$c\T B^{-1}c\equiv0\pmod{p^2}$. So $\det A'\equiv\det B\cdot\theta\pmod{p^2}$, with $\det B$ a unit.
\end{proof}

\begin{Lemma}[a gap modulo $p^2$]\label{X:lem:gap}
Let $F\in\Z[[x]]$ with $u=\hat{\bar F}\notin K(z)$, and let $q_j,s_j,d_j$ be the data of the continued fraction of~$u$. Let $j\ge0$ with $d=d_{j+1}\ge2$, let $Q\in\Z[z]$ with
$\bar Q=q_j$ and $\deg Q\le s_j+d-2$, and put $\Lambda=L_F(Q^2)$. Then $p\mid\Lambda$, the class of $\Lambda$ modulo~$p^2$ does not depend on the choice of~$Q$, and, with $s=s_j$:
\emph{(i)} $\nu_p(H_{s+r}(F))\ge\min(r,d-r)$ for $1\le r\le d-1$; \emph{(ii)} for $r\in\{1,d-1\}$, $\nu_p(H_{s+r}(F))=1$ if and only if $\Lambda\not\equiv0\pmod{p^2}$.
\end{Lemma}

\begin{proof}
\emph{The class of $\Lambda$.} Modulo~$p$, $\Lambda\equiv\Res(q_j^2u)=\Res(q_jp_j)+\Res(q_j\eta_j)=0$, as $\deg(q_j\eta_j)=-d\le-2$. If $Q'=Q+pT$ with $\deg T\le s+d-2$, then
$L_F(Q'^2)-L_F(Q^2)=2p\,L_F(QT)+p^2L_F(T^2)$, and $L_F(QT)\equiv\Res(\bar Tq_ju)=\Res(\bar Tp_j)+\Res(\bar T\eta_j)=0\pmod p$, as $\deg(\bar T\eta_j)\le s+d-2-s_{j+1}=-2$.

\emph{A basis.} Let $n=s+r$, $1\le r\le d-1$. For $k<j$ let $Q_k\in\Z[z]$ be a lift of $q_k$ of degree $s_k$, and take $Q$ of degree~$s$ (this does not change $\Lambda$
modulo~$p^2$). The polynomials $z^aQ_k$ $(0\le k<j,\ 0\le a<d_{k+1})$ and $z^aQ$ $(0\le a<r)$ have the degrees $0,1,\dots,n-1$, each once, and their leading coefficients are units
of~$\Z_{(p)}$. So the matrix $A=(L_F(gh))_{g,h}$ indexed by them is $S\,(L_F(z^{i+l}))_{i,l}\,S\T$ with $S$ triangular with unit diagonal, and $\det A=\epsilon H_n(F)$ with
$\epsilon$ a unit.

\emph{The reduction of $A$.} $\bar A$ has the entries $\Res(\bar g\bar hu)$. For $k<k'\le j$, $a<d_{k+1}$ and $b<d_{k'+1}$ (or $b<r$ if $k'=j$),
$\Res(z^{a+b}q_kq_{k'}u)=\Res(z^{a+b}q_k\eta_{k'})$, and $\deg(z^{a+b}q_k\eta_{k'})\le(d_{k+1}-1)+(d_{k'+1}-1)+s_k-s_{k'+1}=s_{k+1}-s_{k'}-2\le-2$, so this entry is~$0$. For
$k=k'$ the entry is $\Res(z^{a+b}q_k\eta_k)$, where $\deg(q_k\eta_k)=-d_{k+1}$: it is $0$ for $a+b\le d_{k+1}-2$ and nonzero for $a+b=d_{k+1}-1$. So $\bar A$ is block
diagonal; the block of $k<j$ is a Hankel matrix which vanishes above the antidiagonal and not on it, hence is invertible; the block of $Q$ is the $r\times r$ Hankel matrix
$(h_{a+b})$ with $h_m=0$ for $m\le d-2$ and $h_{d-1}\ne0$, whose rows $a<d-r$ vanish and whose other rows are independent. Its corank is $\min(r,d-r)$, and so is that
of~$\bar A$; Lemma~\ref{X:lem:corank} gives~(i).

\emph{Corank one.} For $r\in\{1,d-1\}$ the corank is $1$, and the coordinate vector $w$ of the basis element $Q$ ($a=0$) lies in $\ker\bar A$: for $r=1$ the block of $Q$ is $(0)$,
and for $r=d-1$ its row $a=0$ vanishes, hence so does its column. As $w\T Aw=L_F(Q^2)=\Lambda$, Lemma~\ref{X:lem:corank} gives~(ii).
\end{proof}

\begin{proof}[Proof of Theorem~\textup{\ref{X:th:X1}(ii), (iii)}]
(ii) is Lemma~\ref{X:lem:gap} for $F=f_\sigma$, since $L_{f_\sigma}(Q^2)=L(z^\sigma Q^2)$. (iii) By~(i), $\nu_p(H_n)=0$ at the $s_j$. A gap $n\ge s_1$ satisfies $s_j<n<s_{j+1}$
with $j\ge1$. If $d_{j+1}\ge4$ for some $j\ge1$, then $s_j+2$ is a gap with $\nu_p(H_{s_j+2})\ge2$ by~(ii). If $\Lambda_j\equiv0\pmod{p^2}$ for some $j\ge1$ with $d_{j+1}\ge2$, then
$\nu_p(H_{s_j+1})\ge2$. Conversely, if $d_{j+1}\le3$ for every $j\ge1$, every gap $n\ge s_1$ is $s_j+1$ or $s_j+d_{j+1}-1$ for some $j\ge1$, and (ii) gives $\nu_p(H_n)=1$ when
$\Lambda_j\not\equiv0\pmod{p^2}$. A finite valuation means $H_n\ne0$.
\end{proof}

\section{The automaton}\label{X:sec:auto}

In this section $u=u_\sigma=[0;a_1,a_2,\dots]$ with $a_{i+\ell}=a_i$ for $i>j_0$, $j_0\ge1$, as in Theorem~\ref{X:th:X2}.

\subsection{The convergents in a period}
Let
$$
M=\prod_{i=j_0+1}^{j_0+\ell}\begin{pmatrix}a_i&1\\1&0\end{pmatrix},\qquad\tau=\operatorname{tr}M,\qquad\Delta=\det M=(-1)^\ell,\qquad\lambda=s_{j_0+\ell}-s_{j_0}.
$$
The $(1,1)$ entry of $M$ has degree $\lambda$ and the others smaller degrees, so $\deg\tau=\lambda\ge1$, and $M$ is not a scalar matrix. Let $\alpha_0=0$, $\beta_0=1$,
$\alpha_{k+1}=\tau\alpha_k+\beta_k$, $\beta_{k+1}=-\Delta\alpha_k$. By Cayley--Hamilton, $M^k=\alpha_kM+\beta_kI$ $(k\ge0)$; and $\deg\alpha_k=(k-1)\lambda$ $(k\ge1)$,
$\deg\beta_k=(k-2)\lambda$ $(k\ge2)$, $\beta_1=0$.

\begin{Lemma}\label{X:lem:pell}
For $j_0\le c<j_0+\ell$ and $k\ge0$: $q_{c+\ell k}=\alpha_kq_{c+\ell}+\beta_kq_c$, $s_{c+\ell k}=s_c+k\lambda$ and $d_{c+\ell k+1}=d_{c+1}$.
\end{Lemma}

\begin{proof}
$(q_{c+\ell k},q_{c+\ell k-1})=(q_c,q_{c-1})(M^{(c)})^k$ with $M^{(c)}=\prod_{i=c+1}^{c+\ell}\left(\begin{smallmatrix}a_i&1\\1&0\end{smallmatrix}\right)$, by periodicity. With
$X=\prod_{i=j_0+1}^{c}$ and $Y=\prod_{i=c+1}^{j_0+\ell}$ we have $M=XY$ and $M^{(c)}=YX=X^{-1}MX$, so $(M^{(c)})^k=\alpha_kM^{(c)}+\beta_kI$. Take the first coordinate. The
degrees $d_i$ have period~$\ell$ for $i>j_0$, with sum~$\lambda$ over a period.
\end{proof}

\subsection{Frobenius}
In characteristic~$p$, $(\alpha M+\beta I)^p=\alpha^pM^p+\beta^pI$, as $M$ and $I$ commute, and $\alpha^p=\alpha(z^p)$ for $\alpha\in K[z]$. Hence
$M^{pk+e}=\alpha_k(z^p)M^{p+e}+\beta_k(z^p)M^e$, and as $M$ is not scalar ($M$ and $I$ are linearly independent over $K(z)$),
\begin{equation}\label{X:eq:frob}
\alpha_{pk+e}=\alpha_k(z^p)\,\alpha_{p+e}+\beta_k(z^p)\,\alpha_e,\qquad\beta_{pk+e}=\alpha_k(z^p)\,\beta_{p+e}+\beta_k(z^p)\,\beta_e\qquad(k\ge0,\ 0\le e\le p-1).
\end{equation}
For $\gamma\in K[z]$ let $\hat\gamma\in\Z[z]$ be its lift with coefficients in $\{0,1,\dots,p-1\}$. Define $A_k,B_k\in\Z[z]$ by $A_0=0$, $B_0=1$ and
\begin{equation}\label{X:eq:rec}
A_{pk+e}=A_k(z^p)\,\hat\alpha_{p+e}+B_k(z^p)\,\hat\alpha_e,\qquad B_{pk+e}=A_k(z^p)\,\hat\beta_{p+e}+B_k(z^p)\,\hat\beta_e\qquad(k\ge0,\ 0\le e\le p-1),
\end{equation}
which is consistent for $k=0$ and defines $A_k,B_k$ by induction, as $pk+e>k$ when $pk+e\ge1$.

\begin{Lemma}\label{X:lem:lifts}
For every $k\ge0$, $A_k$ and $B_k$ reduce to $\alpha_k$ and $\beta_k$, $\deg A_k\le(k-1)\lambda$ $(k\ge1)$, $B_1=0$ and $\deg B_k\le(k-2)\lambda$ $(k\ge2)$. Consequently, for every gap
class~$c$, with $\hat Q_c=\widehat{q_c}$ and $\hat Q_{c+\ell}=\widehat{q_{c+\ell}}$,
\begin{equation}\label{X:eq:LamAB}
\Lambda_{c+\ell k}\equiv L\bigl(z^\sigma(A_k\hat Q_{c+\ell}+B_k\hat Q_c)^2\bigr)\pmod{p^2}\qquad(k\ge0).
\end{equation}
\end{Lemma}

\begin{proof}
The reduction follows from~\eqref{X:eq:frob} by induction on~$k$. For $1\le k\le p-1$, $A_k=\hat\alpha_k$ and $B_k=\hat\beta_k$, which have the degrees of $\alpha_k,\beta_k$. Let
$k=pk'+e$ with $k'\ge1$. The first term of $A_k$ has degree at most $p(k'-1)\lambda+(p+e-1)\lambda=(k-1)\lambda$; the second is $0$ if $k'=1$ (as $B_1=0$) or if $e=0$, and has
degree at most $p(k'-2)\lambda+(e-1)\lambda<(k-1)\lambda$ otherwise. The first term of $B_k$ has degree at most $p(k'-1)\lambda+(p+e-2)\lambda=(k-2)\lambda$, and the second
is $0$ if $k'=1$ or $e=1$, and has degree at most $p(k'-2)\lambda+\max(0,e-2)\lambda\le(k-2)\lambda$ otherwise. So $A_k\hat Q_{c+\ell}+B_k\hat Q_c$ reduces to $q_{c+\ell k}$ by
Lemma~\ref{X:lem:pell}, and has degree at most $\max\bigl((k-1)\lambda+s_{c+\ell},(k-2)\lambda+s_c\bigr)=s_{c+\ell k}$ for $k\ge1$ (it is $\hat Q_c$ for $k=0$). As
$d_{c+\ell k+1}=d_{c+1}\ge2$, \eqref{X:eq:LamAB} is Theorem~\ref{X:th:X1}(ii) with this lift.
\end{proof}

\subsection{The functional equation}
Let $U_p$ be the operator $\sum_tP_tz^t\mapsto\sum_tP_{pt}z^t$ on Laurent polynomials, and
$$
C(P)=U_p\bigl(P(z)\,\rho(z^{-1})\bigr)=\sum_t\Bigl(\sum_{i=0}^rc_iP_{pt+i}\Bigr)z^t\qquad(P\in\Z[z,z^{-1}],\ c_0=1).
$$

\begin{Lemma}[transfer]\label{X:lem:transfer}
For all Laurent polynomials $P,S\in\Z[z,z^{-1}]$, $L\bigl(P(z)\,S(z^p)\bigr)=L\bigl(C(P)\,S\bigr)$.
\end{Lemma}

\begin{proof}
By $G(x)=\rho(x)G(x^p)$, $g_m=\sum_{i\equiv m\ (p)}c_i\,g_{(m-i)/p}$ for every $m\in\Z$ (both sides vanish for $m<0$). Hence
$L(P(z)S(z^p))=\sum_{a,k}P_aS_kg_{a+pk}=\sum_{a,k}P_aS_k\sum_{i\equiv a\ (p)}c_ig_{k+(a-i)/p}=\sum_{k,t}S_k\bigl(\sum_{a-i=pt}P_ac_i\bigr)g_{k+t}=L(C(P)S)$.
\end{proof}

\subsection{The automaton}
Let $t_-\le t_+$ be integers with
\begin{equation}\label{X:eq:window}
t_-\le\min\Bigl(\sigma,\,-\frac r{p-1}\Bigr),\qquad t_+\ge\sigma+2s_{c+\ell}\ \text{ for every gap class }c,\qquad t_+\ge4\lambda ,
\end{equation}
let $W=\{t\in\Z:t_-\le t\le t_+\}$, $N=3|W|$, and
$$
V_k=\Bigl(L(z^tA_k^2),\ L(z^tA_kB_k),\ L(z^tB_k^2)\Bigr)_{t\in W}\bmod p^2\ \in(\Z/p^2\Z)^N\qquad(k\ge0);
$$
so $V_0=(0,0,(g_t)_{t\in W})\bmod p^2$. For a gap class $c$ write $\hat Q_{c+\ell}^2=\sum_tX_{1,t}z^t$, $2\hat Q_{c+\ell}\hat Q_c=\sum_tX_{2,t}z^t$, $\hat Q_c^2=\sum_tX_{3,t}z^t$, and
$$
\varphi_c(V_k)=\sum_t\bigl(X_{1,t}\,L(z^{t+\sigma}A_k^2)+X_{2,t}\,L(z^{t+\sigma}A_kB_k)+X_{3,t}\,L(z^{t+\sigma}B_k^2)\bigr)\bmod p^2 ;
$$
as $0\le t\le2s_{c+\ell}$, the exponents $t+\sigma$ lie in~$W$, and $\varphi_c$ is a linear form in the coordinates of~$V_k$.

\begin{Proposition}\label{X:prop:auto}
There are matrices $M_0,\dots,M_{p-1}$ over $\Z/p^2\Z$, which depend only on $\rho$ modulo~$p^2$, on $M$ and on~$W$, such that $V_{pk+e}=M_eV_k$ for all $k\ge0$ and $0\le e\le p-1$.
For every gap class~$c$ and every $k\ge0$, $\Lambda_{c+\ell k}\equiv\varphi_c(V_k)\pmod{p^2}$.
\end{Proposition}

\begin{proof}
The second statement is~\eqref{X:eq:LamAB}, expanded. Fix $e$ and write $\hat\alpha'=\hat\alpha_{p+e}$, $\hat\beta'=\hat\beta_{p+e}$, $\hat\alpha=\hat\alpha_e$, $\hat\beta=\hat\beta_e$. By~\eqref{X:eq:rec},
\begin{align*}
A_{pk+e}^2&=(A_k^2)(z^p)\,\hat\alpha'^2+(A_kB_k)(z^p)\,2\hat\alpha'\hat\alpha+(B_k^2)(z^p)\,\hat\alpha^2,\\
A_{pk+e}B_{pk+e}&=(A_k^2)(z^p)\,\hat\alpha'\hat\beta'+(A_kB_k)(z^p)\,(\hat\alpha'\hat\beta+\hat\alpha\hat\beta')+(B_k^2)(z^p)\,\hat\alpha\hat\beta,\\
B_{pk+e}^2&=(A_k^2)(z^p)\,\hat\beta'^2+(A_kB_k)(z^p)\,2\hat\beta'\hat\beta+(B_k^2)(z^p)\,\hat\beta^2 .
\end{align*}
Each of the nine polynomials $Y$ multiplying an $S(z^p)$ here is a product of two of $\hat\alpha_m,\hat\beta_m$ with $m\le2p-1$, so $\deg Y\le2(2p-2)\lambda=4(p-1)\lambda\le(p-1)t_+$ by~\eqref{X:eq:window}.
Multiply by $z^t$, $t\in W$, and apply~$L$: by Lemma~\ref{X:lem:transfer}, $L\bigl(z^tY\,S(z^p)\bigr)=L\bigl(C(z^tY)\,S\bigr)$ for $S\in\{A_k^2,A_kB_k,B_k^2\}$. The exponents of
$C(z^tY)$ lie between $(t_--r)/p\ge t_-$ (as $(p-1)t_-\le-r$) and $(t_++\deg Y)/p\le t_+$. So $L(C(z^tY)S)$ is a linear combination, with integer coefficients independent of~$k$
(they depend on $\rho$, on the $\hat\alpha_m,\hat\beta_m$ and on~$t$), of the coordinates of~$V_k$; and every coordinate of $V_{pk+e}$ is such a combination.
\end{proof}

\begin{proof}[Proof of Theorem~\textup{\ref{X:th:X2}}]
By Proposition~\ref{X:prop:auto} and induction on the number of digits,
$$
V_k=M_{e_0}M_{e_1}\cdots M_{e_m}V_0\quad\text{for }k=\sum_ie_ip^i,\qquad\text{and}\qquad\Lambda_{c+\ell k}\equiv\varphi_c(V_k)\pmod{p^2}.
$$
So
$k\mapsto\Lambda_{c+\ell k}\bmod p^2$ is computed by a finite automaton whose states are vectors of $(\Z/p^2\Z)^N$, reading the digits of $k$ from the most significant one; as
$M_0V_0=V_0$, leading zeros do not matter, and the sequence is $p$-automatic~\cite{AS03}. For $k\ge1$ the leading digit is nonzero, so $\{V_k:k\ge1\}$ is the orbit of
$\{M_1V_0,\dots,M_{p-1}V_0\}$, a subset of the finite set $(\Z/p^2\Z)^N$. Every $j\ge j_0+\ell$ is $c+\ell k$ with $j_0\le c<j_0+\ell$ and $k\ge1$, and $d_{j+1}=d_{c+1}$ by
Lemma~\ref{X:lem:pell}; so the condition of Theorem~\ref{X:th:X1}(iii) is the condition stated. Finally the continued fraction depends only on~$\bar\rho$, and if
$\rho\equiv\rho'\pmod{p^2}$ then $G\equiv G'\pmod{p^2}$, so the $\Lambda_j$ agree modulo~$p^2$.
\end{proof}

\begin{Remark}[the computation]\label{X:rem:reduce}
Only the values $\varphi_c(V_k)$ matter. If $h_1,\dots,h_{N'}$ generate the submodule of row vectors spanned by the forms $\varphi_cM_{e_1}\cdots M_{e_m}$ $(m\ge0)$, which is
stable under right multiplication by the $M_e$, and $h_iM_e=\sum_lT_e[i,l]h_l$, $\varphi_c=\sum_iF_c[i]h_i$, then $y_k=(h_i\cdot V_k)_i$ satisfies $y_{pk+e}=T_ey_k$ and
$\varphi_c(V_k)=F_c\cdot y_k$. This is how the programs of Parts G--P reduce the automaton; in the examples the reduced orbit has a few elements only.
\end{Remark}

\clearpage
\part*{Conjectures}
\setcounter{section}{0}

\section{The open polynomials}\label{conj:open}

By the definitions of Section~\ref{intro:search}, an open $\rho$ satisfies, in its case: the zeros of $H_n$ for $n\le130$ are those required by the case,
a law holds for $12\le n\le500$, and $H_n$ has no other zero for $n\le2000$. So each of the $6577+2502+11932=21011$ open $\rho$ supports the conjecture
that the condition of its case holds for every~$n$: \redtext{$H_n(f)\ne0$ for every $n\ge1$ (every $n\ge2$ for $f=xG$), respectively $H_n(f)=0$ for exactly
one~$n$}, which is checked for $n\le2000$. These conjectures are not stated one by one. Three remarks:
\begin{enumerate}
\item The law is a weaker evidence than the nonvanishing, and some of the recorded laws are false: the two laws of case~B (beyond $n=300$), $24$ laws
``$H_n$ prime to~$p$'' in case~K ($7\mid H_{301}$, respectively $17\mid H_{19683}$), and $256$ laws $\nu_5(H_n)=[\,n\text{ odd}\,]$ in case~O ($\nu_5(H_n)\ge2$ at
$n=521$ or $n=781$). Tested further, more laws are false: the laws ``$13\nmid H_n$'' of $36$ polynomials in case~G ($32$ of them open; $8$
classes modulo~$13$, and $13\mid H_n$ for $n=541$, $547$ or~$820$), of $16$ in case~I ($14$ open; $13\mid H_{820}$) and of $8$ in case~O (all open;
$13\mid H_{19531}$); and in case~I the law of period~$27$ of $\nu_3(H_n)$ of two polynomials ($\nu_3(H_{742})=3$) and the law of period~$9$ of $\nu_{13}(H_n)$ of
two others ($\nu_{13}(H_{508})=2$). For these $\rho$ the nonvanishing may still hold, but the law does not. All the other laws ``$H_n$ prime to~$p$''
with $p\ne b$ of the search hold for $n\le20000$ (for $2\le n\le20000$ when $f=xG$), by an exact computation over~$\F_p$, one for each class of $\rho$
modulo~$p$.
\item Only some of the open $\rho$ are stated as conjectures in the parts: Conjectures~\ref{B:conj:stern}--\ref{B:conj:part} of Part~B,
Conjectures~\ref{F:conj:one} and~\ref{F:conj:class} of Part~F, and Conjecture~\ref{M:conj:M3} of Part~M. In the other parts the open
$\rho$ are counted and described in the section on what is not proved, where the unproved statements are printed in red. Section~\ref{conj:cases}
states more of them, of several kinds, for every part.
\item A $\rho$ whose zeros are as required for $n\le130$, but with no law, is not found, and nothing is claimed about it here. Most $\rho$ are of this
kind (for instance $930933-19608=911325$ in case~A); for them only $n\le130$ was checked. The base-$3$ polynomials $\rho=1+x+x^2+x^3$ (for $f=xG$) and
$\rho=1+x+x^2+x^3+x^4$ are of this kind; they are discussed in Parts~H and~K, and again below (Conjectures~\ref{conj:H1} and~\ref{conj:b3}).
\end{enumerate}

\section{Conjectures in the eighteen cases}\label{conj:cases}

For each part, we state some of the open laws as conjectures, of different kinds: an infinite family of polynomials, a class modulo a power of a
prime, a law at a prime $p\ne b$, a law which is not periodic, and the nonvanishing alone, when the law is on the real size of~$H_n$ or when no law is seen.
They are numerical observations. In each part $H_n=H_n(f)$, with the series $f$ of the part, and
$$
\|n\|_m=\min\bigl(n\bmod m,\;(-n)\bmod m\bigr)
$$
is the distance from $n$ to the nearest multiple of~$m$. For a conjecture on a class $\rho\equiv\rho_0\pmod q$, \emph{checked} means: the formula holds for $\rho=\rho_0$ and
$n\le1000$ (base~$2$), respectively $n\le900$ (bases $3$ and~$5$), and for $40$ polynomials $\rho=\rho_0+q\tau$, with $\tau\in x\Z[x]$ random of degree at most~$40$ and
coefficients in $[-5,5]$, and $n\le200$; the $H_n$ are computed exactly. A \emph{zero test} up to~$N$ means that $H_n\not\equiv0$ modulo the prime $2^{61}-1$
for the $n\le N$ in question, which proves $H_n\ne0$ for these~$n$. The $J$-fraction of a series $F$ with $F(0)\ne0$ is
$F=F(0)/\bigl(1-u_0x-v_1x^2/(1-u_1x-v_2x^2/(1-\cdots))\bigr)$; when it exists, $H_n(F)=F(0)^n\prod_{k=1}^{n-1}v_k^{\,n-k}$, so that $v_n=H_{n+1}H_{n-1}/H_n^2$.

\subsection*{Base two}

\paragraph{Part A ($f=G$).}

\begin{Conjecture}[an infinite family]\label{conj:A1}
\redtext{Let $m\ge4$ be a power of~$2$, let $t,u\ge1$, and let $\rho\equiv1+2^{t+u}a\,x+2^tc\,x^m\pmod{2^{t+u+1}}$ with $a$ and $c$ odd. Then
$\nu_2(H_n)=t(n-1)+u\min\bigl(\|n\|_m,\|n-1\|_m\bigr)$ for every $n\ge1$.}
\end{Conjecture}

Checked for $100$ random polynomials of this kind ($m\le32$, $t,u\le4$, degree at most~$40$, $n\le160$), and for trinomials with $m\le64$. The condition on~$m$
is needed: for $m=3,5,6,7,9,12$ the formula fails. The search contains $124$ polynomials of the family, all with $m=4$: the $108$ with $t=u=1$ are proved in
Part~A, and $12$ of the $16$ others are open, for instance $\rho=1+8x+2x^4$.

\begin{Conjecture}[excess $3$]\label{conj:A3}
\redtext{If $\rho\equiv1+8x+2x^2-x^4\pmod{16}$, then $\nu_2(H_n)=n-4+E(n)$ for every $n\ge1$, where $E(n)$ depends on $n\bmod12$ and equals
$3,3,3,2,0,0,1,1,0,0,2,3$ for $n\equiv0,1,\dots,11$.}
\end{Conjecture}

Checked; modulo~$8$ the congruence is not sufficient. This is one of the laws of excess~$3$ with $\bar\rho=1+x^4$ of Section~\ref{A:sec:open} of Part~A (period~$12$,
$180$ sequences).

\begin{Conjecture}[a law at $p=3$]\label{conj:A4}
\redtext{If $\rho\equiv1+6x+6x^3+3x^4\pmod9$, then $\nu_3(H_n)=n-1$ for every $n\ge1$.}
\end{Conjecture}

Checked. The class contains $\rho=1-3x-3x^3-6x^4$, one of the open sequences of Section~\ref{A:sec:open} of Part~A with a law of excess~$0$ at $p=3$, to which
Theorem~\ref{A:th:A20a} does not apply.

\begin{Conjecture}[a law on the real size]\label{conj:A5}
\redtext{For $\rho=1-2x+3x^2-5x^3$, $H_n\ne0$ for every $n\ge1$.}
\end{Conjecture}

Zero test up to $n=8000$. For odd $n\le999$, $-4.45\le v_n\le-1.24$. This is the example given in Section~\ref{A:sec:open} of Part~A for the $60$ sequences with a law on the real
size of~$H_n$.

\paragraph{Part B ($f=G$, one zero).} The open cases are stated in Part~B as Conjectures~\ref{B:conj:stern}--\ref{B:conj:part}; the first one is the
conjecture of~\cite{HanStern} on Stern's diatomic sequence. A zero test up to $n=8000$ agrees with Conjecture~\ref{B:conj:stern} and with
Conjecture~\ref{B:conj:part} for its first polynomial.

\paragraph{Part C ($f=(G-1)/x$).}

\begin{Conjecture}[an infinite family]\label{conj:C1}
\redtext{Let $m=3$ or let $m$ be a power of~$2$, let $t,u\ge1$, and let $\rho\equiv1+2^{t+u}a\,x+2^tc\,x^m\pmod{2^{t+u+1}}$ with $a$ and $c$ odd. Then
$\nu_2(H_n)=tn+u\,\|n\|_m$ for every $n\ge1$.}
\end{Conjecture}

Checked for $60$ random polynomials of this kind ($m\le32$, $t,u\le4$, degree at most~$40$, $n\le160$), $128$ more with $m\in\{3,4,8,16\}$ ($n\le130$), and for trinomials with
$m\le64$. For $u=1$ and $m\in\{2,3\}$ this is Theorem~\ref{C:th:C3}(iii), and for $u=1$ Theorem~\ref{C:th:C3}(ii) gives the formula when $\|n\|_m\le1$. For
$m=5,6,7,9,12$ the formula fails. The search contains $372$ polynomials of the family; the $24$ open ones have $u=2$ and $m\in\{3,4\}$, for instance
$\rho=1+8x+2x^3$, which is mentioned in Section~\ref{C:sec:open} of Part~C.

\begin{Conjecture}[$\bar\rho=1+x^2$]\label{conj:C2}
\redtext{If $\rho\equiv1-2x-x^2\pmod{16}$, then $\nu_2(H_n)=n-2+E(n)$ for every $n\ge1$, where $E(n)$ depends on $n\bmod6$ and equals $2,2,0,1,0,2$ for
$n\equiv0,1,\dots,5$.}
\end{Conjecture}

Checked; modulo~$8$ the congruence is not sufficient. The kind $\bar\rho=1+x^2$ has $808$ open polynomials (Section~\ref{C:sec:open} of Part~C), and this law is observed
for $195$ polynomials of the search.

\begin{Conjecture}[after a graft]\label{conj:C3}
\redtext{If $\rho\equiv1-4x-4x^2\pmod{64}$, then $\nu_2(H_n)=3n-1+E(n)$ for every $n\ge1$, where $E(n)$ equals $1,0,2,0$ for $n\equiv0,1,2,3\pmod4$.}
\end{Conjecture}

Checked; modulo~$32$ the congruence is not sufficient. Here $\rho=1+4\sigma$ with $\bar\sigma=x+x^2$: this is the kind ``$\psi$ a polynomial'' of
Section~\ref{C:sec:open} of Part~C, where a graft is needed.

\paragraph{Part D ($f=(G-1)/x$, $c_1=0$, so that $H_1=0$).}

\begin{Conjecture}[the family I]\label{conj:D1}
\redtext{If $c_1=0$ and $\rho\equiv1-3x^2+4x^3\pmod{64}$, then $\nu_2(H_n)=2n-4+E(n)$ for every $n\ge2$, where $E(n)$ depends on $n\bmod8$ and equals
$2,3,0,1,2,1,0,3$ for $n\equiv0,1,\dots,7$. In particular $H_1$ is the only zero.}
\end{Conjecture}

Checked, with $c_1=0$ kept in the random polynomials; modulo~$32$ the congruence is not sufficient.

\begin{Conjecture}[an infinite family]\label{conj:D2}
\redtext{For every $t\ge2$ and $\varepsilon=\pm1$, the polynomial $\rho=1+(1-\varepsilon2^t)x^2+\varepsilon2^tx^3$ has $H_n\ne0$ for every $n\ge2$.}
\end{Conjecture}

Zero test up to $n=3000$ for $2\le t\le12$ ($\varepsilon=1$) and for $2\le t\le8$ ($\varepsilon=-1$). These are the polynomials $\rho=1+x^2+2^t\sigma$ with
$\sigma=-\varepsilon(x^2-x^3)$ of the family~I discussed in Section~\ref{D:sec:open} of Part~D. For $\varepsilon=1$ a law of slope~$t$ is observed for $t=2,3,4$ (periods
$8,16,32$); for $\varepsilon=-1$ Section~\ref{D:sec:open} of Part~D reports a law for $t=2,3$ and none for $4\le t\le7$. With Theorem~\ref{D:th:D1}, this conjecture
would give a second infinite family of polynomials with exactly one zero.

\paragraph{Part E ($f=xG$, so that $H_1=0$).}

\begin{Conjecture}\label{conj:E1}
\redtext{If $\rho\equiv1-x+4x^2-2x^4-2x^5\pmod8$, then $\nu_2(H_n)=n-2+E(n)$ for every $n\ge2$, where $E(n)$ depends on $n\bmod 8$ and equals
$0,1,0,0,1,2,1,0$ for $n\equiv0,1,\dots,7$.}
\end{Conjecture}

Checked. This is the open periodic law of case~E with the most polynomials ($72$ in the search).

\begin{Conjecture}[slope $2$]\label{conj:E2}
\redtext{If $\rho\equiv1+3x+9x^2\pmod{16}$, then $\nu_2(H_n)=2n-4+[\,n\equiv1\pmod4\,]$ for every $n\ge2$.}
\end{Conjecture}

Checked; modulo~$8$ the congruence is not sufficient. Theorem~\ref{E:E5:th} proves another law of slope~$2$.

\begin{Conjecture}[a family with a law on the real size]\label{conj:E3}
\redtext{For every integer $c\ge2$ and $\rho=1+2x+cx^2$, $H_n\ne0$ for every $n\ge2$.}
\end{Conjecture}

Zero test up to $n=8000$ for $c=2$, up to $n=2500$ for $c\le16$, and up to $n=960$ for $c\le200$. For $c\le200$, $v_n<0$ for every odd $n$ with $3\le n\le119$
($3\le n\le399$ if $c\le16$); for $c=2$, $-2.56\le v_n\le-1$ for odd $n$, $5\le n\le499$. The polynomials with $2\le c\le10$ are in the search, with a law on
the real size of~$H_n$, and are not proved.

\paragraph{Part F ($f=xG$, one zero).} The only polynomial of case~F is the subject of Conjectures~\ref{F:conj:one} and~\ref{F:conj:class} of Part~F.

\subsection*{Base three}

\paragraph{Part G ($f=G$).}

\begin{Conjecture}[excess $2$ at $p=3$]\label{conj:G1}
\redtext{If $\rho\equiv1-2x^2+2x^3+2x^5\pmod9$, then $\nu_3(H_n)=[\,n\equiv4,6\pmod9\,]+2\,[\,n\equiv5\pmod9\,]$ for every $n\ge1$.}
\end{Conjecture}

Checked. This is the open law of case~G with the most polynomials ($528$ in the search, with a partial quotient of degree~$4$; Section~\ref{G:sec:open} of Part~G).

\begin{Conjecture}[a law at $p=7$, and an automatic $J$-fraction]\label{conj:G2}
\redtext{Let $b=3$, let $\rho\equiv1+cx\pmod7$ with $c\in\{2,3,4,5\}$, and let $f=G$ or $f=(G-1)/x$. Then $7\nmid H_n(f)$ for every $n\ge1$. Moreover the
sequence $(u_k,v_{k+1})_{k\ge0}$ of the coefficients of the $J$-fraction of $\bar f$ over~$\F_7$ is $3$-automatic.}
\end{Conjecture}

Here $H_n$ modulo~$7$ depends only on $\rho$ modulo~$7$, and $c=4,5$ reduce to $c=3,2$ by $x\mapsto-x$. For $c=2,3$ and both series, $7\nmid H_n$ for $n\le50000$
(computation over~$\F_7$). The $3$-kernel of $(u_k,v_{k+1})$, computed on the first $30000$ terms (and cut at $8$, $16$, $32$ or $64$ terms), has $14$ elements, for
$f=G$ with $c=2,3$ and for $f=(G-1)/x$ with $c=2$. A proof of the second statement by an explicit automaton, all of whose values $v$ are nonzero, would give the first one;
this is the method of Theorem~\ref{E:E4:th}. These classes contain $324$ polynomials of the search in case~G ($242$ open) and $324$ in case~I ($304$ open, Section~\ref{I:sec:open} of Part~I). The other
ten classes modulo~$7$ with a law ``$7\nmid H_n$'' in case~G also have $7\nmid H_n$ for $n\le20000$.

\paragraph{Parts H and K}

\begin{Conjecture}[$\rho=1+x+x^2+x^3+x^4$]\label{conj:H1}
\redtext{Let $b=3$ and $\rho=1+x+x^2+x^3+x^4$. Then $H_n(G)=0$ only for $n=2$, and $H_n(xG)=0$ only for $n=1$.}
\end{Conjecture}

Zero test up to $n=8000$ for both series. No law is seen: $\nu_3(H_n)$ is irregular at the gaps (the sections on what is not proved of Parts~H and~K). Compare
Conjecture~\ref{conj:b3} for $\rho=1+x+x^2+x^3$.

\begin{Conjecture}\label{conj:H2}
\redtext{For $b=3$ and $\rho=1+3x^3+x^4+2x^6$, $H_n(G)=0$ only for $n=2$.}
\end{Conjecture}

Zero test up to $n=8000$. This $\rho$ is in a class modulo~$9$ for which the law of Theorem~\ref{H:th:H2} fails (Section~\ref{H:sec:open} of Part~H).

\paragraph{Part I ($f=(G-1)/x$).} Conjecture~\ref{conj:G2} contains the open polynomials of Part~I with a law at $p=7$.

\begin{Conjecture}\label{conj:I1}
\redtext{For $\rho=1-x-2x^2+x^3+3x^5-3x^6$ and for $\rho=1+x+2x^2+7x^3$, $H_n\ne0$ for every $n\ge1$.}
\end{Conjecture}

Zero test up to $n=8000$. For the first polynomial the search observed a law of period~$27$ for $\nu_3(H_n)$ (Section~\ref{I:sec:open} of Part~I); it fails at $n=742$, where
$\nu_3(H_{742})=3$ instead of~$2$. The second one has a law on the real size of~$H_n$: for $4\le n\le499$, $v_n>0$ if $n\equiv1\pmod3$ and $v_n<0$ if
$n\equiv2\pmod3$.

\paragraph{Part J ($f=(G-1)/x$, $c_1=0$).}

\begin{Conjecture}\label{conj:J1}
\redtext{For the four polynomials $\rho=1-2x^2+\varepsilon x^3+cx^4+\varepsilon x^5$ with $\varepsilon=\pm1$ and $c\in\{-3,6\}$, $H_n\ne0$ for every $n\ge2$.}
\end{Conjecture}

Zero test up to $n=8000$. These are the four open polynomials of Part~J; for $2\le n\le900$, $0\le\nu_3(H_n)\le3$, without period (Section~\ref{J:sec:open} of Part~J).

\paragraph{Part K ($f=xG$).}

\begin{Conjecture}[excess $2$ at $p=3$]\label{conj:K1}
\redtext{If $\rho\equiv1-x+x^4+3x^5+2x^6\pmod{27}$, then for every $n\ge2$: $\nu_3(H_n)=2$ if $n\equiv1\pmod{27}$, $\nu_3(H_n)=1$ if $n\equiv10,19\pmod{27}$,
and $\nu_3(H_n)=0$ otherwise.}
\end{Conjecture}

Checked; modulo~$9$ the congruence is not sufficient. This law of period~$27$ is observed for $34$ polynomials of the search (Section~\ref{K:sec:open} of Part~K).
Conjecture~\ref{conj:H1} is also about $f=xG$.

\subsection*{Base five}

\paragraph{Part M ($f=G$).} For Conjecture~\ref{M:conj:M3} of Part~M we checked further that $3\nmid H_n$ for $n\le50000$ (computation over~$\F_3$; the
second class is the image of the first under $x\mapsto-x$), and that the $5$-kernel of the coefficients $(u_k,v_{k+1})$ of the $J$-fraction of $\bar G$ over
$\F_3$, computed on $30000$ terms, has $7$ elements; this supports the approach by a finite transducer suggested there. Every law ``$H_n$ prime to~$p$'' of
case~M holds for $n\le20000$.

\begin{Conjecture}[a law at $p=11$]\label{conj:M1}
\redtext{Let $b=5$, let $\rho\equiv1\pm3x+x^2\pmod{11}$, and let $f=G$ or $f=(G-1)/x$. Then $11\nmid H_n(f)$ for every $n\ge1$, and the sequence $(u_k,v_{k+1})_{k\ge0}$
of the coefficients of the $J$-fraction of $\bar f$ over~$\F_{11}$ is $5$-automatic.}
\end{Conjecture}

For $\rho\equiv1+3x+x^2$ (the other sign is $x\mapsto-x$), $11\nmid H_n$ for $n\le50000$ ($f=G$) and $n\le20000$ ($f=(G-1)/x$), and the $5$-kernel, computed as
for Conjecture~\ref{conj:G2}, has $13$ elements for both series. The classes contain $8$ polynomials of the search in each of the cases M and~O ($4$ open in each).

\begin{Conjecture}[slope $1$ at $p=3$ and at $p=7$]\label{conj:M2}
\redtext{Let $b=5$. If $\rho\equiv1-4x+x^2+2x^3-8x^4\pmod9$, then $\nu_3(H_n(G))=n-1$ for every $n\ge1$. If $\rho\equiv1+x-6x^2+8x^3-6x^4\pmod{49}$, then
$\nu_7(H_n(G))=n-1$ for every $n\ge1$.}
\end{Conjecture}

Checked; modulo~$3$, respectively modulo~$7$, the congruences are not sufficient. The two classes contain three of the six sequences of the last line of
the table of Section~\ref{M:sec:open} of Part~M.

\paragraph{Part O ($f=(G-1)/x$).} Conjecture~\ref{conj:M1} contains four open polynomials of Part~O.

\begin{Conjecture}[a bounded $2$-adic law]\label{conj:O1}
\redtext{Let $b=5$. If $\rho\equiv1-3x-x^2+x^3+x^4\pmod8$, then $n-1\le\nu_2(H_n)\le n$ for every $n\ge1$.}
\end{Conjecture}

Checked (for this inequality); $\nu_2(H_n)-n$ is not periodic, and modulo~$4$ the congruence is not sufficient. The class contains $54$ polynomials of the search;
the kind of Section~\ref{O:sec:open}(b) of Part~O with a bounded law at $p=2$ has $356$.

\begin{Conjecture}\label{conj:O2}
\redtext{For $\rho=1+5x-2x^2+5x^3+x^4$ and for $\rho=1-10x-9x^2+5x^3-6x^4$, $H_n\ne0$ for every $n\ge1$.}
\end{Conjecture}

Zero test up to $n=8000$. These are two of the $256$ polynomials of Section~\ref{O:sec:per2} of Part~O, whose observed law is false: $\nu_5(H_{521})=3$, respectively
$\nu_5(H_{781})=2$ (Proposition~\ref{O:prop:per2} of Part~O).

\paragraph{Part P ($f=(G-1)/x$, $c_1=0$).} No polynomial of the search has a law, and we state no conjecture. The question of Section~\ref{P:sec:open} of Part~P
remains open: is there a $\rho$ with $c_1=0$ for which the condition of Theorem~\ref{P:th:P1} holds? For $600$ more random polynomials $\rho=\sigma^2+5\tau$ with
$c_1=0$ ($\deg\sigma\le4$, degree of $\rho$ at most~$11$), Theorem~\ref{P:th:P1} applies to $485$, and its program finds that the condition fails for all of them.

\section{Two conjectures outside the eighteen cases}\label{conj:two}

The following two conjectures are outside the cases: in the first one $H_n(G)$ has more than one zero (only its part on $xG$ belongs to case~K, with
no law), and the second one has base~$4$.

\begin{Conjecture}[$b=3$, $\rho=1+x+x^2+x^3$]\label{conj:b3}
Let $G(x)=\prod_{k\ge0}\bigl(1+x^{3^k}+x^{2\cdot3^k}+x^{3\cdot3^k}\bigr)$. \redtext{Then $H_n(G)=0$ if and only if $n=(3^k+1)/2$ for some $k\ge1$.
Moreover $H_n(xG)\ne0$ for every $n\ge2$.}
\end{Conjecture}

Here $g_n$ is the number of ways of writing $n$ as a sum of powers of~$3$, each power being used at most three times. For $n\le400$ the zeros of $H_n(G)$
are $n=2,5,14,41,122,365$, and $H_1(xG)$ is the only zero of $H_n(xG)$. Since $H_n(G)$ has more than one zero, $\rho$ belongs to neither case~G nor case~H.
The series $xG$ belongs to case~K, but no law is observed: $\nu_3(H_n(xG))$ is positive exactly at the gaps $n\equiv1\pmod 3$, where it is irregular (it equals~$3$ at
$n=13$), and Theorem~K2 shows that it is at least~$2$ at some gap (Part~K, the section on what is not proved).

\begin{Conjecture}[$b=4$, $\rho=1+x+\cdots+x^6$]\label{conj:b4}
Let $G(x)=\prod_{k\ge0}\bigl(1+x^{4^k}+x^{2\cdot4^k}+\cdots+x^{6\cdot4^k}\bigr)$. \redtext{Then $H_n(G)=0$ if and only if $n=2\cdot4^k$ or $n=2\cdot4^k+1$ for
some $k\ge0$, and $H_n(xG)=0$ if and only if $n=1$, $n=2\cdot4^k+1$ or $n=5\cdot4^k+1$ for some $k\ge0$.}
\end{Conjecture}

Here $g_n$ is the number of ways of writing $n$ as a sum of powers of~$4$, each power being used at most six times. For $n\le400$ the zeros of $H_n(G)$ are
$n=2,3,8,9,32,33,128,129$, and those of $H_n(xG)$ are $n=1,3,6,9,21,33,81,129,321$. The base~$4$ is not treated in this document.

\clearpage
\part*{Concluding Remarks}
\setcounter{section}{0}
\setcounter{Lemma}{0}\renewcommand{\theLemma}{\arabic{Lemma}}

\section*{Nine sequences of the OEIS}

The theorems of the parts apply to whole classes of polynomials~$\rho$. In this part we state what they say for nine sequences of the On-Line Encyclopedia of
Integer Sequences \cite{OEIS} which have a name of their own. Each corollary follows from one theorem above, once the sequence has been written as the
coefficients of $G$ or of~$xG$. Here $s_2(n)$ is the number of $1$'s in the binary expansion of~$n$, and, for a sequence $(a_n)_{n\ge0}$,
$H_n(a)=\det(a_{i+j})_{0\le i,j\le n-1}$.

Stern's sequence was introduced in \cite{Stern1858}; the quotients $s(n)/s(n+1)$, $n\ge1$, run through the positive rational numbers, each one exactly once (Calkin
and Wilf \cite{CW00}).

\begin{Corollary}[Stern's diatomic sequence, \oeis{A002487}]\label{oeis:stern}
Let $a_n=s(n)$ be defined by $s(0)=0$, $s(1)=1$, $s(2n)=s(n)$ and $s(2n+1)=s(n)+s(n+1)$. Then, for every $n\ge2$,
$\nu_2(H_n(a))=n-2+[\,n\equiv1\pmod4\,]$, and in particular $H_n(a)\ne0$.
\end{Corollary}

\begin{proof}
Here $\sum_na_nx^n=xG$ with $b=2$ and $\rho=1+x+x^2$. This is Theorem~\ref{E:E1:th} with $\tau=0$; the statement is Theorem~1.1 of \cite{HanStern}.
\end{proof}

For the Thue--Morse sequence see Morse \cite{Morse21}, the survey of Allouche and Shallit \cite{AS99}, and the books \cite{AS03,Fogg02}.

\begin{Corollary}[the $\pm1$ Thue--Morse sequence, \oeis{A106400}]\label{oeis:tm}
Let $a_n=(-1)^{s_2(n)}$. Then $\nu_2(H_n(a))=n-1$ for every $n\ge1$, and in particular $H_n(a)\ne0$.
\end{Corollary}

\begin{proof}
Here $\sum_na_nx^n=G$ with $b=2$ and $\rho=1-x$; apply Theorem~\ref{A:th:A1} (or Theorem~\ref{A:th:A3} with $c=-1$). This is the theorem of Allouche,
Peyri\`ere, Wen and Wen \cite{APWW}.
\end{proof}

The number of binomial coefficients $\binom nm$, $0\le m\le n$, which are not divisible by a given prime was determined by Fine \cite{Fine47}; for the prime~$2$ and the
geometry of Pascal's triangle modulo~$2$ see also Wolfram \cite{Wolf84}.

\begin{Corollary}[Gould's sequence, \oeis{A001316}]\label{oeis:gould}
Let $a_n=2^{s_2(n)}$ be the number of odd entries in row~$n$ of Pascal's triangle. Then, for every $n\ge1$, $\nu_2(H_n(a))=n-1$ and $H_n(a)$ is prime to~$5$; in
particular $H_n(a)\ne0$.
\end{Corollary}

\begin{proof}
Here $\sum_na_nx^n=G$ with $b=2$ and $\rho=1+2x$. Apply Theorem~\ref{A:th:A3} with $c=2$, and Theorem~\ref{A:th:A4} with $p=5$, since $2^2\equiv-1\pmod5$.
The nonvanishing is due to Badziahin \cite[Thm.~1.6]{Bad}.
\end{proof}

The growth of the next sequence was studied by Stolarsky \cite{Stol77}, and by Flajolet, Grabner, Kirschenhofer, Prodinger and Tichy \cite[Section~6]{FGKPT}.

\begin{Corollary}[the odd entries in the first rows of Pascal's triangle, \oeis{A006046}]\label{oeis:pascal2}
Let $a_n$ be the number of odd entries in the first $n+1$ rows of Pascal's triangle, that is, $a_n=\sum_{m=0}^{n}2^{s_2(m)}$ (the term of index $n+1$ of
\oeis{A006046}). Then $\nu_2(H_n(a))=n-1+[\,n\equiv2\pmod3\,]$ for every $n\ge1$, and in particular $H_n(a)\ne0$.
\end{Corollary}

\begin{proof}
We have $\sum_na_nx^n=\frac1{1-x}\prod_{k\ge0}(1+2x^{2^k})$ and $\frac1{1-x}=\prod_{k\ge0}(1+x^{2^k})$, so this series is~$G$ with $b=2$ and
$\rho=(1+x)(1+2x)=1+3x+2x^2$. Now $\rho=\rho_0+4\tau$ with $\rho_0=1-x-2x^2$ (the class A6a) and $\tau=x+x^2$, and $\tau$ satisfies the
condition~\eqref{A:A51:eq:condiii} (with $\tau^*=0$; a finite computation, \texttt{gmethod.sage}). Apply Corollary~\ref{A:A51:cor:old}.
\end{proof}

The next sequence is the case $p=3$ of the theorem of Fine \cite{Fine47}; it is $3$-regular in the sense of Allouche and Shallit \cite{AS92}.

\begin{Corollary}[the entries of Pascal's triangle not divisible by $3$, \oeis{A006047}]\label{oeis:pascal3}
Let $a_n$ be the number of entries in row~$n$ of Pascal's triangle which are not divisible by~$3$. Then $H_n(a)$ is prime to~$3$ for every $n\ge1$, and
in particular $H_n(a)\ne0$.
\end{Corollary}

\begin{proof}
By Lucas's theorem~\cite{Lucas78}, $a_n$ is the product of the $d+1$ over the digits~$d$ of $n$ in base~$3$. Hence $\sum_na_nx^n=G$ with $b=3$ and $\rho=1+2x+3x^2$.
Put $F(z)=\sum_{m\ge0}a_mz^{-m-1}$, reduced modulo~$3$. Its continued fraction is
$$
F=[\,0;\ z+1,\ \overline{z+1,\ 2z+2}\,]\qquad\text{over }\F_3,
$$
the bar marking the period. All the partial quotients have degree~$1$, so Theorem~\ref{G:th:P} applies.
This is also a consequence of the theorem of Badziahin and Eggins \cite[Thm.~1.1]{BE22}, with $(u,v)=(2,3)$ and $p=3$ (Remark~\ref{G:rem:Pknown}).
\end{proof}

The integers with no digit~$2$ in base~$3$ contain no three terms in arithmetic progression; they appear in this context in the paper of Erd\H os and Tur\'an \cite{ET36}.

\begin{Corollary}[the integers with no digit $2$ in base $3$, \oeis{A081611}]\label{oeis:no2}
Let $a_n$ be the number of integers $m$ with $0\le m\le n$ whose expansion in base~$3$ has no digit~$2$. Then $H_n(a)$ is prime to~$3$ for every $n\ge1$,
and in particular $H_n(a)\ne0$.
\end{Corollary}

\begin{proof}
We have $\sum_na_nx^n=\frac1{1-x}\prod_{k\ge0}(1+x^{3^k})$ and $\frac1{1-x}=\prod_{k\ge0}(1+x^{3^k}+x^{2\cdot3^k})$, so this series is $G$ with $b=3$ and
$\rho=(1+x)(1+x+x^2)=1+2x+2x^2+x^3$. With $F$ as in the proof of Corollary~\ref{oeis:pascal3},
$$
F=[\,0;\ z+1,\ \overline{2z,\ 2z+2}\,]\qquad\text{over }\F_3,
$$
so Theorem~\ref{G:th:P} applies.
\end{proof}

The Sierpi\'nski carpet was introduced in \cite{Sier16}; for its generalizations and their Hausdorff dimension see McMullen \cite{McM84}.

\begin{Corollary}[the antidiagonals of the Sierpi\'nski carpet, \oeis{A293974}]\label{oeis:carpet}
Let $\kappa(i,j)$, $i,j\ge0$, be $0$ if for some~$k$ the $k$-th digits of $i$ and of $j$ in base~$3$ are both equal to~$1$, and $1$ otherwise (the
Sierpi\'nski carpet, \oeis{A153490}), and let $a_n=\sum_{i+j=n}\kappa(i,j)$. Then $H_n(a)$ is prime to~$3$ for every $n\ge1$, and in particular $H_n(a)\ne0$.
\end{Corollary}

\begin{proof}
The pairs of digits $(d,e)\ne(1,1)$ have the sums $d+e=0,1,2,3,4$ with the multiplicities $1,2,2,2,1$. Hence $\sum_na_nx^n=G$ with $b=3$ and
$\rho=1+2x+2x^2+2x^3+x^4$. With $F$ as above,
$$
F=[\,0;\ z+1,\ \overline{2z+1,\ z+1,\ 2z+1,\ 2z+2}\,]\qquad\text{over }\F_3,
$$
so Theorem~\ref{G:th:P} applies.
\end{proof}

The P-positions of Nim were determined by Bouton \cite{Bouton}; the next sequence comes from the work of Khovanova and Xiong \cite{KX14}.

\begin{Corollary}[the P-positions of Nim with four piles, \oeis{A237711}]\label{oeis:nim}
Let $a_n$ be the number of quadruples of nonnegative integers with sum $2n$ whose Nim-sum is~$0$ (the P-positions of Nim with up to four piles), and put
$a_{-1}=0$. Then $\det(a_{i+j-1})_{0\le i,j\le n-1}$ is prime to~$11$ for every $n\ge2$, and in particular it is not~$0$.
\end{Corollary}

\begin{proof}
The Nim-sum is $0$ if and only if, for every~$k$, the number of piles whose $k$-th binary digit is~$1$ is $0$, $2$ or~$4$; these cases occur in $1$, $6$
and $1$ ways and add $0$, $2\cdot2^k$ and $4\cdot2^k$ to the sum of the piles. Hence $\sum_na_nx^n=G$ with $b=2$ and $\rho=1+6x+x^2$. Since
$6^2\equiv3\pmod{11}$, Theorem~\ref{E:E4:th} applies to~$xG$.
\end{proof}

\begin{Corollary}[a reversible cellular automaton, \oeis{A244643}]\label{oeis:ca}
Let $\sum_{n\ge0}a_nx^n=xG$ with $b=2$ and $\rho=1+4x+x^2$. Then $H_n(a)$ is prime to~$13$ for every $n\ge2$, and in particular $H_n(a)\ne0$.
\end{Corollary}

\begin{proof}
Since $4^2\equiv3\pmod{13}$, this is Theorem~\ref{E:E4:th}.
\end{proof}

The sequence \oeis{A244643} counts the cells with state~$1$ at the successive stages of a two-dimensional reversible second order cellular automaton, which starts from
a single cell with state~$1$; for reversible cellular automata see the review of Toffoli and Margolus \cite{TM90}. Let $R(n)$ be the number of cells with state~$2$ at the
stage~$n$; for $n\ge1$ it is also the number of cells with state~$1$ at the stage~$n-1$. Vlasov \cite[Eq.~(12)]{Vlasov14} proved that $R(0)=0$, $R(1)=1$, $R(2n)=4R(n)$ and
$R(2n+1)=R(n)+R(n+1)$. The sequence $(a_n)$ of Corollary~\ref{oeis:ca} satisfies the same relations: the series $f=xG$ satisfies $xf(x)=(1+4x+x^2)f(x^2)$, and it is
enough to compare the coefficients. Hence $a_n=R(n)$ for every $n\ge0$.

\section*{Use of AI}

The questions studied in this paper were raised by the author, who also chose the cases to be considered. The AI assistant Claude (Anthropic) was used extensively, under the author's direction: to
write the programs of the search and of the finite computations, to explore proof strategies, to find and to write first versions of many of the statements and of their proofs, and to organize and
edit the text.

\section*{Publication of the results}

This long paper will remain on arXiv as it is; it will not be published in a journal. Results issued from it will appear in the following six small self-contained papers, named M1--M6 in the order of their priority.

\begin{enumerate}
\item[M1.] \emph{Quartic power series over $\F_5$ and a conjecture of Lasjaunias and Yao}, 10~pages (from Part~M);
  \url{https://github.com/GuoniuHan/m1lasjaunias}.
\item[M2.] \emph{Continued fractions over $\F_2$ and Hankel determinants modulo~$4$ of $2$-Mahler products}, 16~pages (from Part~C);
  \url{https://github.com/GuoniuHan/m2cfmod4}.
\item[M3.] \emph{Lifting modulo~$4$ and the Hankel determinants of Mahler products}, 18~pages (from Part~A);
  \url{https://github.com/GuoniuHan/m3lifting}.
\item[M4.] \emph{A finite automaton for the Hankel determinants modulo~$9$ of $3$-Mahler products}, 13~pages (from Parts~G, I, J and~K);
  \url{https://github.com/GuoniuHan/m4mod9}.
\item[M5.] \emph{Hankel determinants in the class of Stern's diatomic sequence}, 9~pages (from Part~E);
  \url{https://github.com/GuoniuHan/m5sternclass}.
\item[M6.] \emph{Hankel determinants of $2$-Mahler products with a rational reduction modulo~$2$}, 16~pages (from Part~C; a sequel of~M2);
  \url{https://github.com/GuoniuHan/m6onegraft}.
\end{enumerate}
In the parts these papers are cited as \cite{HanM1}--\cite{HanM6}. The parts keep the full proofs of the results taken into them, and contain the new results and the
improved proofs found while writing them; a few finite computations are done by their programs.

\end{document}